\pdfoutput=1
\documentclass[11pt]{article}

\usepackage[T1]{fontenc}
\usepackage[utf8]{inputenc}
\usepackage[english]{babel}
\usepackage{lmodern}
\usepackage{microtype}
\usepackage[margin=1in]{geometry}
\usepackage{xcolor}

\usepackage{amsmath,amssymb,amsthm,mathtools}
\usepackage{mathrsfs}
\usepackage{amscd}
\usepackage{enumitem}
\usepackage{tikz-cd}
\usepackage{graphicx}
\usepackage{hyperref}
\usepackage{bookmark}
\usepackage{fancyhdr}
\definecolor{linkink}{HTML}{173F66}
\newcommand{\wideparen}[1]{\mathord{\mathpalette\DcapAccent{#1}}}
\newcommand{\DcapAccent}[2]{\begingroup
  \setbox0=\hbox{$\mathsurround=0pt #1#2$}%
  \vbox{\offinterlineskip
    \hbox to \wd0{\hss\resizebox{.97\wd0}{.28\ht0}{$\frown$}\hss}%
    \kern.07\ht0\box0}%
  \endgroup}

\hypersetup{
	colorlinks=true,
	linkcolor=linkink,
	citecolor=linkink,
	urlcolor=linkink,
	linktoc=all,
	pdfdisplaydoctitle=true,
	pdflang={en},
	pdftitle={Analytic Kernel Convolution and Braid Actions on Rigid-Analytic Flag Varieties},
	pdfauthor={Andr\'es Sarrazola-Alzate},
	pdfkeywords={completed differential operators, analytic convolution,
	  flag varieties, gallery kernels, braid actions, Kummer connections},
	pdfsubject={p-adic representation theory and coadmissible D-modules}
}
\allowdisplaybreaks[2]
\bookmarksetup{numbered,open,openlevel=1,depth=3}
\ExplSyntaxOn
\tl_new:N \l_article_outline_tl
\cs_new_protected:Npn \ResultOutline #1#2#3
  {
    \tl_if_blank:nF {#2}
      {
        \tl_set:Nn \l_article_outline_tl {#3}
        \exp_args:NNx \tl_replace_all:Nnn \l_article_outline_tl
          { \char_generate:nn {95}{8} 2 } { \unichar{8322} }
        \tl_replace_all:Nnn \l_article_outline_tl {$\mathbb P^1$} {P\unichar{185}}
        \tl_replace_all:Nnn \l_article_outline_tl {$\mathcal C$} {C}
        \tl_remove_all:Nn \l_article_outline_tl {$}
        \bookmark[level=\int_compare:nNnTF {\value{subsection}}={0}{2}{3},
                  dest=\CurrentResultAnchor]{#1~#2.\c_space_tl \l_article_outline_tl}
      }
  }
\ExplSyntaxOff
\makeatletter
\AddToHook{begindocument/end}{%
  \let\ArticleBeginTheorem\@begintheorem
  \def\@begintheorem#1#2[#3]{%
    \let\CurrentResultAnchor\@currentHref
    \ResultOutline{#1}{#2}{#3}%
    \ArticleBeginTheorem{#1}{#2}[{#3}]}%
}
\makeatother

\fancypagestyle{paper}{%
  \fancyhf{}
  \fancyhead[L]{\footnotesize\scshape Andr\'es Sarrazola-Alzate}
  \fancyhead[R]{\footnotesize\itshape\hyperlink{papercontents}{\nouppercase{\leftmark}}}
  \fancyfoot[C]{\thepage}
}

\newcommand{\MainResultEntry}[1]{%
  \ifcsname r@#1\endcsname
    \contentsline{subsection}{\numberline{\ref*{#1}}\nameref*{#1}}%
      {\pageref*{#1}}{\hyperget{anchor}{#1}}%
  \fi
}

\theoremstyle{plain}
\newtheorem{theorem}{Theorem}[section]
\newtheorem{proposition}[theorem]{Proposition}
\newtheorem{lemma}[theorem]{Lemma}
\newtheorem{corollary}[theorem]{Corollary}

\theoremstyle{definition}
\newtheorem{definition}[theorem]{Definition}

\theoremstyle{remark}
\newtheorem{remark}[theorem]{Remark}
\newtheorem*{unremark}{Remark}

\newcommand{\sD}{\mathcal D}
\newcommand{\Dcap}{\wideparen{\sD}}

\newtheorem{example}[theorem]{Example}
\theoremstyle{plain}
\newtheorem{maintheorem}{Theorem}

\newcommand{\Czero}{\mathscr C_0}
\newcommand{\Chol}{\mathscr C_{\mathrm{hol}}}
\newcommand{\Braid}{\mathbb B_W}
\title{Analytic Kernel Convolution and Braid Actions\\
	on Rigid-Analytic Flag Varieties}
\author{Andr\'es Sarrazola-Alzate\\
	\small Physics-Mathematics Department, STEAM School\\
	\small Universidad EIA, Envigado, Colombia\\
	\small \href{mailto:andres.sarrazola@eia.edu.co}{andres.sarrazola@eia.edu.co}
}
\date{}
\begin{document}
	\pdfbookmark[1]{Abstract}{summaries}
	\maketitle
	\begin{abstract}
	    Let $X$ be the rigid analytic flag variety of a split connected
	    reductive group over a finite extension of $\mathbb Q_p$. We study
	    the intertwining functors on $X$ by means of kernels on $X\times X$.
	    We first show that concatenating two galleries amounts to
	    convolving their kernels. For a simple reflection, the ordinary
	    and extraordinary direct images of the structure sheaf of the
	    corresponding orbit, shifted by $[-1]$ and $[1]$, respectively,
	    are inverse to each other under convolution. By evaluating the
	    functors on the constant connection, we normalize the isomorphisms
	    giving the braid relations. We thus obtain a coherent action of
	    the braid group of the Weyl group on the category of globally
	    bounded $0$-holonomic complexes of $\Dcap_X$-modules. This action
	    preserves holonomic complexes and extends to integral twists.

	    If $\dim X>0$, we prove that the holonomic complexes form a
	    proper subcategory of the $0$-holonomic complexes. We also
	    construct two $0$-holonomic modules on $X$ whose exterior
	    product fails to be $0$-holonomic.
	    Both assertions follow from a criterion for Kummer connections.
	    A bounded $\mathcal C$-complex on the closed unit disc extending
	    a Kummer connection of exponent $\mu$ on the punctured disc is
	    $0$-holonomic if and only if $m\mu$ has positive type for every
	    integer $m\geq1$.
	\end{abstract}

	\smallskip
	\begingroup\small
	\noindent\textit{Mathematics Subject Classification (2020).}
	Primary 14G22. Secondary 14F10, 22E50.\par
	\smallskip
	\noindent\textit{Keywords.} Completed differential operators, analytic
	convolution, flag varieties, gallery kernels, braid actions, Kummer connections.\par
	\endgroup
	\raggedbottom

	\hypertarget{papercontents}{}
	\pdfbookmark[1]{Contents}{contents}
	\begingroup\small
	\tableofcontents
	\endgroup
	\pagestyle{paper}
	\markboth{Introduction}{}
	\section*{Introduction}
	\addcontentsline{toc}{section}{Introduction}
	\addtocontents{toc}{\protect\MainResultEntry{thm:main-calculus}}
	\addtocontents{toc}{\protect\MainResultEntry{thm:main-braid}}
	\addtocontents{toc}{\protect\MainResultEntry{thm:main-coefficients}}
	
	In their work on the localization of modules over the enveloping
	algebra of a complex semisimple Lie algebra, A.~Beilinson and
	J.~Bernstein \cite{BeilinsonBernstein1981} established, for a
	dominant regular weight, an equivalence between the category of
	modules over the corresponding central reduction of this algebra
	and the category of twisted $\mathcal D$-modules on the flag
	variety which are quasi-coherent over its structure sheaf
	\cite[pp.~39--41]{BeilinsonBernstein1983}.
	In order to pass from one twisting parameter to another, they
	introduced the intertwining functors
	\cite[Sections~10 and~11]{BeilinsonBernstein1983}.
	In this work we study the analogues of these functors on the
	rigid analytic flag variety.

	Let us first recall the geometric construction of Beilinson and
	Bernstein. Let $G_{\mathbb C}$ be a complex semisimple algebraic
	group, $B_{\mathbb C}$ a Borel subgroup and
	$X_{\mathbb C}=G_{\mathbb C}/B_{\mathbb C}$ the classical complex
	flag variety.
	To each element $w$ of the Weyl group there corresponds an orbit $O_w$
	for the diagonal action of $G_{\mathbb C}$ on
	$X_{\mathbb C}\times X_{\mathbb C}$.  We have the two projections
	\[
	\begin{tikzcd}[column sep=large]
		& O_w \arrow[dl,"p_0"'] \arrow[dr,"p_1"] & \\
		X_{\mathbb C} && X_{\mathbb C},
	\end{tikzcd}
	\]
	and the intertwining functor $\Phi_w$ associated to $w$
	is obtained by taking the inverse image along one of
	the projections and the direct image along the other.
	In other words,
	\[
	\Phi_w:=p_{1,+}p_0^\dagger,
	\]
	where $p_0^\dagger$ is the inverse image in the normalization
	recalled below.
	Interchanging the two projections amounts to replacing
	$w$ by $w^{-1}$, since the transposition of the factors
	of $X_{\mathbb C}\times X_{\mathbb C}$ identifies the
	corresponding orbits, so that
	\[
	\Phi_{w^{-1}}\simeq p_{0,+}p_1^\dagger.
	\]
	For a simple reflection, Beilinson and Bernstein showed that
	the derived intertwining functor is an equivalence
	\cite[Section~13, p.~51]{BeilinsonBernstein1983}.
	We shall be particularly interested in two properties of these
	functors. If $\ell(vw)=\ell(v)+\ell(w)$, the functor associated
	to $vw$ is obtained by composing those associated to $v$ and $w$.
	To obtain the inverse functor, we interchange $p_0$ and $p_1$,
	thus replacing $w$ by $w^{-1}$, and exchange the ordinary and
	extraordinary direct images.
	For the corresponding statements for sheaves on the flag variety,
	see \cite[Section~2.2, Fact~(a),(b)]{BBMTilting}.  K.~Yahiro studied
	these questions for twisted differential modules on partial flag
	varieties \cite[Proposition~3.6 and Theorem~3.7]{Yahiro2017}.
	
	Let us express these two properties in terms of convolution.
	For universal monodromic sheaves on the base affine space of
	a complex reductive group with connected centre, J.~Taylor
	\cite[Propositions~2.7 and~2.8]{TaylorTilting} obtains, in his notation,
	\[
	\Delta_v*\Delta_w\simeq\Delta_{vw},\qquad
	\nabla_v*\nabla_w\simeq\nabla_{vw}
	\qquad\text{if }\ell(vw)=\ell(v)+\ell(w),
	\]
	and
	\[
	\Delta_w*\nabla_{w^{-1}}\simeq\Delta_1
	\simeq\nabla_{w^{-1}}*\Delta_w .
	\]
	In particular, the product associated to a reduced expression
	depends, up to isomorphism, only on the element of the Weyl group.
	In order to obtain an action of the braid group one has to make
	a compatible choice of these isomorphisms.  P.~Deligne
	\cite[Sections~1.3--1.5]{Deligne1997} studied this problem for
	length-additive products.  Using his result, R.~Rouquier constructed an action of
	the braid group on the bounded derived category of constructible
	sheaves on the complex flag variety
	\cite[Sections~5.1--5.2, Theorem~5.1]{RouquierBraid}.
	For the bounded derived category of the principal block of
	category~$\mathcal O$, Rouquier obtains the action using complexes
	of graded bimodules \cite[Theorem~4.4]{RouquierBraid}.
	
	Braid group actions of this kind also occur in other geometric
	settings. In positive characteristic, under the hypotheses of
	\cite[Theorem~2.1.4]{BMRSingular}, R.~Bezrukavnikov,
	I.~Mirkovi\'c and D.~Rumynin associate to the orbit of a regular
	integral weight a weak action of the extended affine braid group on the
	bounded derived category of the corresponding block of modules
	over the enveloping algebra. Moreover, R.~Bezrukavnikov and
	S.~Riche constructed an action
	of the affine braid group on the derived categories of coherent
	sheaves on the Springer and Grothendieck resolutions by
	convolution of kernels on the corresponding products.
	Over $\mathbb Z[1/h!]$, with $h$ the Coxeter number in their
	notation, the convolution along a reduced expression of $w$
	is the structure sheaf of the corresponding closed subscheme
	\cite[Theorem~2.1.1]{BezrukavnikovRiche}. Over an algebraically closed field
	of characteristic $p>h$, see \cite[Theorem~2.2.1]{BezrukavnikovRiche}.
	On the Grothendieck resolution they exhibit the inverse of the
	graded simple kernel $\mathcal O_{Z_s}\langle1\rangle$
	\cite[Proposition~1.10.3(2)]{BezrukavnikovRiche}. In type $A$,
	M.~Khovanov and R.~Thomas described such kernels on the cotangent
	bundle of the flag variety \cite[Section~4]{KhovanovThomas}. Finally,
	for free-monodromic sheaves R.~Bezrukavnikov and Z.~Yun computed
	the length-additive products of standard objects and of costandard
	objects \cite[Lemma~4.3.3]{BezrukavnikovYun}.
	
	For a diagrammatic description of the compatibility of the
	relation maps, we refer to the presentations of braid $2$-groups
	given by B.~Elias and G.~Williamson \cite{EliasWilliamsonBraid}.
	In the finite and affine Hecke $\infty$-categories, J.~Tao and
	R.~Travkin \cite[Corollary~3.4.2]{TaoTravkin} construct braid
	group actions using reduced lifts.

	Let us now turn to localization in mixed characteristic.
	By considering sheaves of arithmetic differential operators
	on a family of formal models of the rigid analytic flag
	variety, C.~Huyghe, D.~Patel, T.~Schmidt and M.~Strauch
	\cite{HPSS} established a localization theorem for admissible
	locally analytic representations with trivial infinitesimal
	character. In order to incorporate more general infinitesimal
	characters into this geometric setting, in \cite{SarrazolaBB}
	we used the torus torsor over the flag variety to construct
	twisted sheaves of arithmetic differential operators and
	established the corresponding localization theorem under
	dominance and regularity conditions. We subsequently extended
	this study in \cite{SarrazolaPadova} to the equivariant setting
	on formal models when the twisting parameter arises from an
	algebraic character. As for the behaviour of arithmetic
	$\mathcal D$-modules under closed immersions, we refer to
	the version of Kashiwara's theorem established by
	C.~Huyghe and T.~Schmidt \cite{HuygheSchmidtKashiwara}.
	On the representation-theoretic side of localization,
	A.~Jena, A.~Lahiri and M.~Strauch \cite{JLSTranslation}
	constructed translation functors for locally analytic
	representations, allowing one to pass between categories
	with different infinitesimal characters.
	
	By means of geometric induction, K.~Ardakov and T.~Schmidt
	\cite{ArdakovSchmidtInd} obtain irreducibility results for
	equivariant coadmissible modules, with applications to Schubert
	varieties and to representations of Orlik and Strauch. For locally
	analytic representations of $\mathrm{GL}_n(K)$, Y.~Ding
	\cite{DingWallCrossing} studies translation to singular blocks
	and formulates questions concerning wall-crossing functors.

	In the present work we consider differential operators
	on the rigid analytic flag variety itself. Let $K$ be
	a finite extension of $\mathbb Q_p$ and let $G$ be a
	split connected reductive group over $K$. We fix a
	Borel subgroup $B$ of $G$ containing a split maximal
	torus $T\subset B$ and put
	\[
	X=(G/B)^{\mathrm{rig}},\qquad
	W=N_G(T)(K)/T(K),
	\]
	where $W$ is the Weyl group of $(G,T)$ and $X$ is the
	rigid analytic flag variety. Throughout this paper,
	we denote by $\Dcap_X$ the sheaf of completed differential
	operators introduced by K.~Ardakov and S.~J.~Wadsley
	\cite{AWI}. In the equivariant setting, let $L$ be a finite
	extension of $\mathbb Q_p$ in $K$ and let $\mathbf H$ be an
	affine algebraic group over $L$ such that $\mathbf H_K$ is
	connected and split semisimple. For an open subgroup of
	$\mathbf H(L)$, K.~Ardakov proved a localization theorem for
	admissible locally $L$-analytic representations over $K$ with
	trivial infinitesimal central character
	\cite[Theorem~C]{ArdakovEquivariant}. R.~Mathers
	\cite[Theorem~F]{MathersThesis} obtained a twisted version for $G$
	simply connected and semisimple, in which the weight is $\rho$-dominant
	and $\rho$-regular but need not be integral. Here we construct
	the intertwining functors for $\Dcap_X$ and for its twists by
	algebraic characters of $T$.
	
	We denote again by $O_w$ the orbit of relative position $w$ in
	$X\times X$. To see which coefficients we may allow, let us examine
	the composition of two intertwining functors. To a kernel $A$,
	that is, a complex of $\Dcap_{X^2}$-modules, we associate the
	transform
	\[
	\Phi_A(M)=p_{1,+}\bigl(
	A\widetilde\otimes^{\mathbf L}_{\mathcal O_{X^2}}
	p_0^\dagger M\bigr).
	\]
	Here $p_0,p_1$ are the projections of $X^2$ onto $X$ and
	$f^\dagger=f^![\dim Z-\dim Y]$ for $f:Y\to Z$. If we now apply a second kernel $A'$, the two correspondences
	have an intermediate flag in common. Writing
	$q_{ij}\colon X^3\to X^2$ for the projection onto the factors
	$i,j$, numbered from $0$ to $2$, we eliminate the intermediate
	flag by taking the direct image along $q_{02}$ of the derived
	tensor product of the inverse images of the two kernels.
	We thus put
	\[
	A'\star A=q_{02,+}\bigl(
	q_{12}^\dagger A'
	\widetilde\otimes^{\mathbf L}_{\mathcal O_{X^3}}
	q_{01}^\dagger A\bigr).
	\]  
	With this convention $A$ acts first.
	Our aim is to construct an isomorphism
	\[
	\Phi_{A'}\bigl(\Phi_A(M)\bigr)\simeq\Phi_{A'\star A}(M)
	\]
	natural in the two kernels and in $M$.  For kernel transforms of
	complexes of sheaves on varieties, R.~Rouquier constructs such
	isomorphisms and proves their compatibility with associativity
	\cite[Section~6, Theorem~6.2]{RouquierBraid}.

	For $\Dcap$-modules we use the operations constructed by
	A.~Bode \cite{BodeSixOps}. Let $\Czero(X)$ be the category
	of globally bounded $0$-holonomic complexes of $\Dcap_X$-modules
	in the sense of \cite[Definition~4.1]{BodeHolonomic}. We wish to
	allow an arbitrary $M\in\Czero(X)$. To apply the base change
	theorem we must first show that the exterior products occurring
	in the calculation are $0$-holonomic.
	
	To see how the geometry of the correspondences enters
	into this question, let us first consider the kernels
	associated to simple reflections.
	
	Let $s$ be a simple reflection, $P_s$ the corresponding
	minimal parabolic subgroup containing $B$ and $X_s=(G/P_s)^{\mathrm{rig}}$.
	Consider the diagram
	\[
	\begin{tikzcd}[column sep=large]
		O_s \arrow[r,hook,"j_s"]&
		Z_s=X\times_{X_s}X \arrow[r,hook,"i_s"]&
		X\times X .
	\end{tikzcd}
	\]
	The complement of $O_s$ in $Z_s$ is the diagonal copy of $X$.
	Given a word $\mathbf s=(s_1,\ldots,s_r)$ in the simple
	reflections, we form the fibre product
	\[
	C=Z_{s_1}\times_X Z_{s_2}\times_X\cdots\times_X Z_{s_r},
	\]
	where each fibre product is taken with respect to the
	second projection of the preceding correspondence and
	the first projection of the following one.
	Thus $C$ parametrizes galleries $(x_0,\ldots,x_r)$ of
	type $\mathbf s$. By considering the first and last flags
	of such a gallery, we obtain two morphisms
	\begin{align*}
		a_C\colon C&\longrightarrow X,
		& (x_0,\ldots,x_r)&\longmapsto x_0,\\
		b_C\colon C&\longrightarrow X,
		& (x_0,\ldots,x_r)&\longmapsto x_r.
	\end{align*}
	Since both projections $Z_s\to X$ are $\mathbb P^1$-bundles,
	forgetting the flags successively from either end of the
	gallery expresses $a_C$ and $b_C$ as compositions of
	$\mathbb P^1$-bundles. By taking the direct image of the
	constant connection along the endpoint morphism
	$(a_C,b_C)$ and shifting by the relative dimension of
	$a_C$, we associate to $C$ the kernel
	\[
	Q_C=((a_C,b_C)_+\mathcal O_C)[r].
	\]
	For the empty word this gives $I=\Delta_+\mathcal O_X$.
	Let $\mathscr H_{\rm geom}$ be the thick subcategory generated by
	these kernels in the derived category of $\Dcap_{X^2}$-modules.
	
	Given $r\geq 1$, $A_1,\ldots,A_r\in\mathscr H_{\rm geom}$
	and $M\in\Czero(X)$, we consider the exterior products
	\[
	A_1\boxtimes\cdots\boxtimes A_r,\qquad
	A_1\boxtimes\cdots\boxtimes A_r\boxtimes M.
	\]
	In Lemma~\ref{lem:geometric-exterior-admissibility} we shall
	show that these products belong to $\Czero(X^{2r})$ and
	$\Czero(X^{2r+1})$, respectively. To explain why we may
	allow an arbitrary coefficient $M$, suppose first that
	$A_i=Q_{C_i}$, where $C_i$ is a gallery variety with
	endpoint maps $a_{C_i}$ and $b_{C_i}$. By taking the product
	of the corresponding gallery varieties, we obtain a smooth
	rigid analytic variety
	\[
	\mathbf C=C_1\times\cdots\times C_r
	\]
	together with the projective morphism
	\[
	F=\prod_{i=1}^r(a_{C_i},b_{C_i})
	\colon\mathbf C\longrightarrow X^{2r}.
	\]
	Denoting by $d_{C_i}$ the relative dimension of $a_{C_i}$
	and putting $d=\sum_{i=1}^r d_{C_i}$, the
	K\"unneth isomorphism of Bode
	\cite[Section~3.2, Proposition~3.9]{BodeHolonomic}
	gives
	\[
	A_1\boxtimes\cdots\boxtimes A_r
	\simeq (F_+\mathcal O_{\mathbf C})[d].
	\]
	To incorporate the coefficient $M$, we consider the
	correspondence
	\[
	\begin{tikzcd}[column sep=large]
		& \mathbf C\times X
		\arrow[dl,"\operatorname{pr}_X"']
		\arrow[dr,"F\times\operatorname{id}_X"] &\\
		X && X^{2r+1}.
	\end{tikzcd}
	\]
	Since $\mathcal O_{\mathbf C}\boxtimes M\simeq
	\operatorname{pr}_X^\dagger M$, a further application
	of the K\"unneth isomorphism yields
	\begin{align*}
		A_1\boxtimes\cdots\boxtimes A_r\boxtimes M
		&\simeq ((F_+\mathcal O_{\mathbf C})\boxtimes M)[d]\\
		&\simeq ((F\times\operatorname{id}_X)_+
		(\mathcal O_{\mathbf C}\boxtimes M))[d]\\
		&\simeq ((F\times\operatorname{id}_X)_+
		\operatorname{pr}_X^\dagger M)[d].
	\end{align*}
	Now $\operatorname{pr}_X$ is smooth since $\mathbf C$ is smooth,
	whereas $F\times\operatorname{id}_X$ is projective
	as a base change of $F$. We may therefore apply
	\cite[Corollary~4.9 and Proposition~4.11]{BodeHolonomic}
	to deduce the $0$-holonomicity of the resulting complex.
	Let us pass from gallery kernels to arbitrary objects of
	$\mathscr H_{\rm geom}$.  We fix all factors but one.  Since the
	exterior product is exact and preserves direct summands in each
	variable and $\Czero$ is thick, the kernels for which the product
	lies in $\Czero$ form a thick subcategory.  It contains the gallery
	kernels, hence all of $\mathscr H_{\rm geom}$.  We then treat the
	factors one after the other
	(Lemma~\ref{lem:geometric-exterior-admissibility}(ii),(iii)).
	
	We shall examine in Theorem~\ref{thm:main-coefficients}
	to what extent this argument can be extended when two
	arbitrary coefficients are allowed.
	
	Let $\jmath_w\colon O_w\hookrightarrow X^2$ denote the
	inclusion of the orbit associated to $w$, so that
	$\jmath_s=i_sj_s$ for each simple reflection $s$.
	By considering the ordinary and extraordinary direct
	images of the constant connection along $j_s$, we
	define the costandard and standard kernels
	\begin{align*}
		R_s^-&=(i_{s,+}j_{s,+}\mathcal O_{O_s})[-1],\\
		R_s^+&=(i_{s,+}j_{s,!}\mathcal O_{O_s})[1],
	\end{align*}
	where $j_{s,!}=\mathbb D j_{s,+}\mathbb D$.
	With these notations, we may state our first theorem.
	
	\begin{maintheorem}[Convolution and galleries]\label{thm:main-calculus}
		Convolution endows $\mathscr H_{\rm geom}$ with the structure of
		a monoidal category with unit $I$.  It is exact in each variable
		and acts on $\Czero(X)$.  For galleries $C,D$ and kernels
		$A,A'\in\mathscr H_{\rm geom}$ we have isomorphisms
		\[
		Q_D\star Q_C\simeq Q_{C\times_XD},\qquad
		\Phi_{Q_C}\simeq b_{C,+}a_C^!,\qquad
		\Phi_{A'\star A}\simeq\Phi_{A'}\Phi_A .
		\]
		The last two isomorphisms are natural in the coefficient, and the third is
		also natural in $A$ and $A'$.  The associativity and unit constraints
		for convolution and its action satisfy the pentagon and triangle identities.
		
		For a simple reflection $s$ we have $Q_s\star Q_s\simeq Q_s[2]\oplus Q_s$.
		If $w=s_1\cdots s_r$ is a reduced expression with $r\geq1$, then
		\[
		R_{s_r}^-\star\cdots\star R_{s_1}^-
		\simeq ((\jmath_w)_+\mathcal O_{O_w})[-\ell(w)]
		\]
		and $R_{s_r}^+\star\cdots\star R_{s_1}^+$ is a two-sided inverse of
		$((\jmath_{w^{-1}})_+\mathcal O_{O_{w^{-1}}})[-\ell(w)]$.
		In particular each of the two families satisfies the positive braid
		relations up to isomorphism of kernels.  Convolution and its action
		extend to integral twists as in Section~\ref{sec:integral}.
	\end{maintheorem}
	\begin{proof}
		Let us compose the galleries $C$ and $D$ by identifying the
		last flag of $C$ with the first one of $D$.  Put
		$E=C\times_{b_C,X,a_D}D$ and denote by $d_C,d_D$ the relative
		dimensions of $a_C,a_D$.  Since $E\to C$ is obtained from
		$a_D$ by base change, $a_E$ is smooth of relative dimension
		$d_C+d_D$.  By Theorems~\ref{thm:general-gallery-comparison}
		and~\ref{thm:analytic-evaluation} we have
		\[
		Q_D\star Q_C\simeq ((a_E,b_E)_+\mathcal O_E)[d_C+d_D]=Q_E,
		\qquad \Phi_{Q_C}(M)\simeq b_{C,+}a_C^!M .
		\]
		The second isomorphism is natural in $M\in\Czero(X)$.
		For fixed $Q_C$, the kernels $B$ for which $B\star Q_C$
		belongs to $\mathscr H_{\rm geom}$ form a thick subcategory
		containing all $Q_D$.  Fixing now $B\in\mathscr H_{\rm geom}$
		and arguing in the other variable gives closure under
		convolution.

		To compare the different ways of forming a product, we use
		Lemma~\ref{lem:geometric-exterior-admissibility} for the exterior
		product of the kernels, with or without a coefficient $M$.
		For each parenthesization $P$, Lemma~\ref{lem:simultaneous-integration}
		gives a comparison $c_P$ with the same simultaneous product.
		By Theorem~\ref{thm:monoidal-geometric-action}, both paths of the
		pentagon from $P$ to $P'$ are $c_{P'}^{-1}c_P$.  With $M$ as
		the rightmost factor, the associator takes the form
		\[
		\mathsf a_{A',A,M}:\Phi_{A'\star A}(M)
		\xrightarrow{\ \sim\ }\Phi_{A'}\bigl(\Phi_A(M)\bigr).
		\]
		Its inverse is the action comparison $\chi_{A',A}(M)$,
		natural in all three variables.  The same theorem gives
		exactness, the unit constraints and the triangle identities.

		The quadratic relation is Theorem~\ref{thm:global-simple-quadratic}.
		For the reduced word $(s_1,\ldots,s_r)$,
		Corollary~\ref{cor:positive-open-braid}(i) identifies the
		costandard product with $K_w^-=((\jmath_w)_+\mathcal O_{O_w})[-r]$.
		Applying the same corollary to $(s_r,\ldots,s_1)$ gives
		\[
		K_{w^{-1}}^-\simeq R_{s_1}^-\star\cdots\star R_{s_r}^- .
		\]
		We can now contract successive pairs by
		Theorem~\ref{thm:open-inverses}, starting with $s_1$ when
		the standard product is on the left and with $s_r$ when it
		is on the right.  These are the two maps of
		\eqref{eq:standard-reduced} in Theorem~\ref{thm:standard-gallery}.
		Corollary~\ref{cor:costandard-braids} gives the braid relations
		for both families.  Finally, in the twisted product the two
		line bundles at the intermediate flag cancel by evaluation,
		giving the comparisons of
		Theorem~\ref{thm:integral-analytic-convolution}.
	\end{proof}
	
	Do the closed correspondences $Z_s$ themselves give rise to the
	braid relations? Let us consider the case of type $A_2$. Write
	$T_x$ for the standard basis elements of the Hecke
	algebra, with $T_s^2=(q-1)T_s+q$. In the notation of
	\cite{KazhdanLusztig1979}, we have
	\[
	C'_s=q^{-1/2}(T_s+1),\qquad
	(C'_s)^2=(q^{1/2}+q^{-1/2})C'_s.
	\]
	Let $s,t$ be the two simple reflections. Multiplying out and
	using $sts=tst$, we obtain
	\begin{align*}
	 (T_s+1)(T_t+1)(T_s+1)&=\sum_{x\in W}T_x+q(T_s+1),\\
	 (T_t+1)(T_s+1)(T_t+1)&=\sum_{x\in W}T_x+q(T_t+1).
	\end{align*}
	Subtracting and multiplying by $q^{-3/2}$ gives
	\[
	C'_sC'_tC'_s-C'_tC'_sC'_t=C'_s-C'_t.
	\]
	To understand this difference geometrically, we consider
	the flag variety of $G=\mathrm{SL}_3$ and examine the fibres
	of the endpoint maps for galleries of types $(s,t,s)$ and
	$(t,s,t)$. In Proposition~\ref{prop:closed-A2-failure},
	we shall exhibit a pair of flags for which the former
	fibre is a projective line, whereas the latter consists
	of a single point, and deduce that
	\[
	Q_s\star Q_t\star Q_s
	\not\simeq
	Q_t\star Q_s\star Q_t.
	\]
	Let us now remove the diagonal from $Z_s$.  The two extensions
	from the complement occur in the localization triangles
	\[
	\begin{tikzcd}[column sep=large]
		I \arrow[r,"a_s"] & Q_s \arrow[r] & R_s^-[2] \arrow[r] & I[1],\\
		R_s^+ \arrow[r] & Q_s \arrow[r,"b_s"] & I[2] \arrow[r] & R_s^+[1].
	\end{tikzcd}
	\]
	In order to compare the two extensions, we will determine the
	components of the morphisms induced by $a_s$ and $b_s$ on the
	square of the closed kernel.  Put $Q=Q_s$ and let
	$\nu:E=Z_s\times_X Z_s\to Z_s$ be the projection which forgets
	the middle flag.  The classes $1$ and
	$\tfrac12 c_1^{\rm dR}(\omega_{E/Z_s}^{-1})$ give the
	decomposition
	\[
	Q\star Q\simeq Q[2]\oplus Q
	\]
	of Theorems~\ref{thm:relative-chern-splitting}
	and~\ref{thm:global-simple-quadratic}.
	Denoting by $\mathsf i_0,\mathsf i_2$ the corresponding
	inclusions and by $\mathsf q_2$ the projection onto
	the second summand, we use the unit and shift
	isomorphisms to consider the composites
	\[
	Q\xrightarrow{\,1_Q\star a_s\,}Q\star Q
	\xrightarrow{\,\mathsf q_2\,}Q,\qquad
	Q[2]\xrightarrow{\,\mathsf i_0\,}Q\star Q
	\xrightarrow{\,b_s\star1_Q\,}Q[2].
	\]
	We shall show that there is a unique rescaling of $a_s$
	and $b_s$ for which both composites are the identity
	morphisms. With this normalization, putting
	\[
	u=1_Q\star a_s,\qquad v=b_s\star1_Q,
	\]
	we obtain
	\[
	\mathsf q_2u=1_Q,\qquad
	v\mathsf i_0=1_{Q[2]}.
	\]
	Consequently, composing the morphism
	\[
	\binom{v}{\mathsf q_2}\colon
	Q\star Q\longrightarrow Q[2]\oplus Q
	\]
	with the isomorphism
	$(\mathsf i_0,\mathsf i_2)\colon Q[2]\oplus Q
	\xrightarrow{\sim}Q\star Q$ of the above decomposition,
	we obtain an automorphism of $Q[2]\oplus Q$ which, together
	with its inverse, is given by
	\[
	\begin{pmatrix}
		1_{Q[2]} & v\mathsf i_2\\
		0 & 1_Q
	\end{pmatrix},
	\qquad
	\begin{pmatrix}
		1_{Q[2]} & -v\mathsf i_2\\
		0 & 1_Q
	\end{pmatrix},
	\]
	respectively. Let us distinguish the roles of the two identities.
	The triangular matrix uses only $v\mathsf i_0=1_{Q[2]}$.
	We shall use $\mathsf q_2u=1_Q$ to identify the first arrow
	after convolving the first triangle on the left by $R_s^+$.
	Together they give the hypotheses needed to apply
	Lemma~\ref{lem:two-arrow-cancellation} to the
	localization triangles.
	
	There remains the question of choosing the isomorphisms which
	give the braid relations.  For complexes of bimodules, Rouquier makes
	this choice by passing to the derived category
	\cite[Section~3.3.1]{RouquierBraid}. Tao and Travkin
	\cite[Corollary~3.4.2(ii)]{TaoTravkin} normalize the reduced
	multiplication maps by the identity on the corresponding Schubert
	cell. In our case, let us evaluate the intertwining functors on
	the constant connection. In Lemma~\ref{lem:constant-normalization}
	we construct isomorphisms
	\[
	\Phi_{R_s^-}(\mathcal O_X)\simeq\mathcal O_X,\qquad
	\Phi_{R_s^+}(\mathcal O_X)\simeq\mathcal O_X .
	\]
	Since $\operatorname{End}(I)=\operatorname{End}(\mathcal O_X)=K$,
	these identifications determine the scalar in each relation.
	Denote by $\Braid$ the Artin braid group associated to $W$.
	
	\begin{maintheorem}[Invertible open kernels and coherent braid actions]
		\label{thm:main-braid}
		For every simple reflection $s$ we have isomorphisms of kernels
		\[
		R_s^+\star R_s^-\simeq I,\qquad R_s^-\star R_s^+\simeq I .
		\]
		Sending the Artin generator $\mathsf b_s$ to $\Phi_{R_s^-}$ and
		its inverse to $\Phi_{R_s^+}$ defines a coherent ordinary action
		of $\Braid$ on $\Czero(X)$.  Each isomorphism of kernels giving a
		braid or inverse relation has a unique scalar multiple compatible
		with the chosen identifications on $\mathcal O_X$.  All composites
		of these normalized isomorphisms agree whenever their sources
		and targets agree as kernels equipped with the chosen
		identifications on $\mathcal O_X$.
		
		For each $\lambda\in X^*(T)$ the same assertions hold after twisting
		by the line bundle $\mathcal L_\lambda$.  The two inversion formulas
		also hold between the categories corresponding to two distinct
		characters, with the respective units.
	\end{maintheorem}
	\begin{proof}
		Let us apply Lemma~\ref{lem:two-arrow-cancellation} to the two
		triangles of Proposition~\ref{prop:intrinsic-open-triangles}.
		With the rescalings of Theorem~\ref{thm:local-arrows}(i),
		Lemma~\ref{lem:residue-components} gives
		\[
		\mathsf q_2u=1_Q,\qquad
		(v,\mathsf q_2)^{\mathsf t}:Q\star Q\xrightarrow{\sim}Q[2]\oplus Q .
		\]
		Taking $p=\mathsf q_2$, $A=R_s^-[2]$ and $B=R_s^+$ in the
		lemma, we obtain
		\[
		(R_s^+\star R_s^-)[2]\simeq R_s^+\star(R_s^-[2])\simeq I[2].
		\]
		Shifting by $[-2]$ gives $\varepsilon_s^+$.  Transposition
		preserves each of $R_s^+$ and $R_s^-$ and reverses the order
		of convolution, giving $\varepsilon_s^-$
		(Theorem~\ref{thm:open-inverses}).

		Let us see how the choice of the identifications on the
		constant connection enters the two inverse relations.  Write
		$\mathsf n_A:\Phi_A(\mathcal O_X)\xrightarrow{\sim}\mathcal O_X$
		for the identification obtained by composing those of
		Lemma~\ref{lem:constant-normalization}(iii) along a product,
		using the action comparison of
		Theorem~\ref{thm:monoidal-geometric-action}.  For the empty
		product we take the action unit at $\mathcal O_X$.
		Given a relation map $f:A\to B$, we have
		\[
		\mathsf n_B\,\Phi_f(\mathcal O_X)=c_f\,\mathsf n_A,\qquad
		\widehat f=c_f^{-1}f,\qquad c_f\in K^\times .
		\]
		By Theorem~\ref{thm:normalized-braid-action}(i),(ii),
		$\widehat f$ is the unique isomorphism respecting the two
		identifications.  In particular, the definition of
		$\mathsf n_s^+$ in Lemma~\ref{lem:constant-normalization}(iii) gives
		\[
		\mathsf u_{\mathcal O_X}\Phi_{\varepsilon_s^+}(\mathcal O_X)
		=\mathsf n_s^+\,\Phi_{R_s^+}(\mathsf n_s^-)\,
		\chi_{R_s^+,R_s^-}(\mathcal O_X)^{-1}
		=\mathsf n_{R_s^+\star R_s^-},
		\]
		that is, $c_{\varepsilon_s^+}=1$, and the two
		normalized contractions are
		\[
		\varepsilon_s^+:R_s^+\star R_s^-\longrightarrow I,\qquad
		c_{\varepsilon_s^-}^{-1}\varepsilon_s^-:
		R_s^-\star R_s^+\longrightarrow I .
		\]

		By Corollary~\ref{cor:costandard-braids}, the class of the
		product representing a braid $g$ depends only on $g$.
		Choosing one such product $A_g$ for each $g$, with
		$A_1=I$, $A_{\mathsf b_s}=R_s^-$ and
		$A_{\mathsf b_s^{-1}}=R_s^+$, we thus obtain a unique
		normalized comparison $A_g\star A_h\to A_{gh}$.
		The two maps from $(A_g\star A_h)\star A_k$ to $A_{ghk}$
		agree by the same uniqueness, as do the unit comparisons.
		Composing with the action on coefficients gives the action
		of Theorem~\ref{thm:normalized-braid-action}(iii).

		For a fixed character $\lambda$, tensoring with
		$\mathcal L_\lambda$ transports the constant connection to
		$\mathsf T_\lambda\mathcal O_X$.  The normalizations and the
		action transport along this equivalence by
		Corollary~\ref{cor:integral-braid-action}(iii),(iv).
		For two characters $\lambda,\mu$, write
		$R_s^{\pm,\mu\leftarrow\lambda}$ for the kernel with source
		$\lambda$ and target $\mu$, and $I_\lambda,I_\mu$ for the
		respective units.  Part (i) of the same corollary gives
		\[
		R_s^{+,\mu\leftarrow\lambda}\star^{\rm tw}
		R_s^{-,\lambda\leftarrow\mu}\simeq I_\mu,\qquad
		R_s^{-,\lambda\leftarrow\mu}\star^{\rm tw}
		R_s^{+,\mu\leftarrow\lambda}\simeq I_\lambda .
		\]
	\end{proof}
	
    Let us return to the exterior products used in the composition of
    the transforms. Theorem~\ref{thm:main-coefficients} below shows that
    the $0$-holonomicity of the factors does not ensure that of their
    exterior product.
    The gallery presentation of the kernels gives us instead the
    smooth inverse images and projective direct images used in
    Theorem~\ref{thm:main-calculus}. To invert the open kernels we
    describe the two summands of $Q_s\star Q_s$ by de~Rham classes and
    compute the components of the localization morphisms entering
    Lemma~\ref{lem:two-arrow-cancellation}. For the products of the
    kernels $R_s^+$, we compare duality with inverse image along a
    transverse subspace (Theorem~\ref{thm:localization-cubes}) and with
    projective direct images (Theorem~\ref{thm:bounded-projective-duality}).

	Let us indicate how to compute the two products when the word
	$\mathbf s$ is arbitrary.  Suppose that $r\geq1$ and let
	$v_{\mathbf s}:U_{\mathbf s}\hookrightarrow C$ be the open subset of galleries
	$(x_0,\ldots,x_r)$ with $x_{j-1}\ne x_j$ for every $1\leq j\leq r$.
	Putting $\beta=(a_C,b_C)$, we obtain
	(Theorems~\ref{thm:open-gallery-comparison} and~\ref{thm:standard-gallery})
	\begin{align*}
		R_{s_r}^-\star\cdots\star R_{s_1}^-&\simeq
		(\beta_+v_{\mathbf s,+}\mathcal O_{U_{\mathbf s}})[-r],\\
		R_{s_r}^+\star\cdots\star R_{s_1}^+&\simeq
		(\beta_+v_{\mathbf s,!}\mathcal O_{U_{\mathbf s}})[r].
	\end{align*}
	If $\mathbf s$ is a reduced expression of $w$, the restriction of
	$\beta$ to $U_{\mathbf s}$ identifies this open set with $O_w$.
	To write the second product as
	$((\jmath_w)_!\mathcal O_{O_w})[\ell(w)]$ we need to commute
	$\beta_+$ with duality (Corollary~\ref{cor:standard-orbit}).
	
	Projective duality for $\mathcal C$-complexes is stated by Bode
	in \cite[Proposition~3.13]{BodeHolonomic}.  In
	Theorem~\ref{thm:bounded-projective-duality} we give a proof for
	globally bounded complexes.  Once we fix a projective embedding,
	the question reduces to proving the adjunction $q_+\dashv q^!$ for
	the projection $q:\mathbb P^d\times Y\to Y$.  Comparing this
	adjunction with $q_!\dashv q^!$ of
	\cite[Theorem~6.27]{BodeAuslander}, we obtain $q_+\simeq q_!$.
	In particular, we recover the bounded projective case of
	\cite[Theorem~5.10(iii)]{BodeHolonomic}.  Since smooth inverse images
	preserve holonomicity \cite[Lemma~5.4]{BodeHolonomic}, and since
	projective direct images preserve globally bounded holonomic complexes
	(Corollary~\ref{cor:holonomic-images}), the functor
	$\Phi_{Q_{\mathbf s}}\simeq b_{\mathbf s,+}a_{\mathbf s}^!$ preserves
	$\Chol(X)$ for every word $\mathbf s$.  By thickness, the convolution
	action and the braid group action restrict to the full subcategory
	$\Chol(X)$ of globally bounded holonomic complexes
	(Corollary~\ref{cor:holonomic-action}).
	
    In the arithmetic theory, Caro and Tsuzuki \cite{CaroTsuzuki}
    establish overholonomicity for overconvergent $F$-isocrystals and
    stability of overholonomicity under tensor products. Bode
    \cite{BodeHolonomic} adapts the notion of overholonomicity to
    completed differential operators on rigid analytic spaces.
    The tensor stability question for holonomic complexes in this
    latter setting is distinct from the question for $0$-holonomic
    complexes that we examine here.

	It remains to compare the two categories of coefficients
	$\Czero(X)$ and $\Chol(X)$.
	To this end, let us first consider connections on the
	complement of the origin in the closed unit disc
	$D=\operatorname{Sp}K\langle t\rangle$.
	Let $j:U=D\setminus\{0\}\hookrightarrow D$ be the inclusion.
	For $\mu\in K$ let $L_\mu$ be the connection on $U$ given by
	$t\partial_t e=\mu e$.  T.~Bitoun and A.~Bode
	\cite[Theorem~5.2]{BitounBode} proved that the module $L_\mu(U)$ of
	sections over $U$ is a coadmissible $\Dcap(D)$-module if and only if
	$\mu$ has positive type.  In particular, if $j_*L_\mu$ is coadmissible,
	then $\mu$ has positive type \cite[Proposition~5.1]{BitounBode}.
	Bode observed that the substitution $t=x^p$ can destroy this
	property.  He asked for which $\mu$ the cyclic module
	\[
	M_\mu=\Dcap_D/\Dcap_D(t\partial_t-\mu)
	\]
	is $0$-holonomic and for which $\mu$ it is holonomic
	\cite[Lemma~6.2 and Question~6.3]{BodeHolonomic}.
	
	In Proposition~\ref{prop:kummer-criterion} we answer the first
	question for an arbitrary bounded $\mathcal C$-complex $M$ on $D$
	such that $j^!M\simeq L_\mu$.  More precisely, we will show that
	\[
	M\in\Czero(D)\quad\Longleftrightarrow\quad
	m\mu\text{ has positive type for every integer }m\geq1.
	\]
	To see why all the multiples occur, it suffices to consider
	the coverings $t=x^m$ of the disc.  For the converse, the definition
	of $0$-holonomicity requires us to consider a smooth morphism to
	$D$ and an arbitrary divisor on its source.  After resolving the
	union of this divisor with the inverse image of the origin, we
	encounter the integers $m$ again, this time as the positive orders
	of vanishing of the pullback of $t$.
	
	Since duality replaces $L_\mu$ by $L_{-\mu}$, we look for an
	exponent $\mu$ such that every positive multiple of $\mu$ has
	positive type and $-\mu$ has type zero. Let $\alpha$ be the
	number of type zero due to Le Bras and considered in
	\cite[example following Definition~3.1 and Lemma~B.2]{BitounBode}.
	We show that $-m\alpha$ has positive type for every $m\geq1$.
	A connection on the projective line with residues $-\alpha,\alpha$
	at zero and infinity would still have a pole with exponent of type
	zero.  We therefore write $\alpha=b+c$, where $mb$ and $mc$ have
	positive type for every $m\geq1$, and prescribe the three
	residues $-\alpha,b,c$ at $0,1,\infty$, respectively.

	\begin{maintheorem}[The two categories of coefficients]
		\label{thm:main-coefficients}
		If $\dim X>0$, then $\Chol(X)\subsetneq\Czero(X)$.  For each simple
		reflection $s$ there is a $0$-holonomic module supported on the
		Schubert curve $P_s/B$ whose dual fails to be $0$-holonomic.
		
		For $P=\mathbb P^{1,\mathrm{rig}}_K$ there exist $A,B\in\Czero(P)$
		such that $A\boxtimes B$ fails to be $0$-holonomic on $P\times P$.
		If $\dim X>0$, there are two $0$-holonomic modules on $X$ whose
		exterior product fails to be $0$-holonomic on $X\times X$.
	\end{maintheorem}
	\begin{proof}
		By Proposition~\ref{prop:schubert-coefficient} the module supported on
		each Schubert curve is $0$-holonomic and its dual fails to be
		$0$-holonomic.  Taking the identity for the smooth map in the
		definition of $1$-holonomicity \cite[Definition~5.1]{BodeHolonomic},
		we see that the dual of a holonomic complex is $0$-holonomic.
		This excludes the module from
		$\Chol(X)$.  For the second assertion we permute the residues
		so that the two exponents at zero are $b$ and $c$.  If
		$A\boxtimes B$ were $0$-holonomic, then so would be
		$\Delta_P^\dagger(A\boxtimes B)=\Delta_P^!(A\boxtimes B)[1]$
		by \cite[Corollary~4.9]{BodeHolonomic} and stability under shifts,
		where $\Delta_P:P\to P\times P$ is the diagonal.
		On a punctured disc about zero this complex restricts to
		$L_b\otimes_{\mathcal O}L_c\simeq L_{b+c}=L_\alpha$.
		As $\alpha$ does not have positive type, this contradicts the
		necessity argument of Proposition~\ref{prop:kummer-criterion} with $m=1$.
		Corollary~\ref{cor:two-coefficients} carries out this calculation.
		For the last assertion we push $A$ and $B$ forward along the
		inclusion of a Schubert curve. We do this in the paragraph
		\emph{From a Schubert curve to $X$} after that corollary.
	\end{proof}
	
	When $\dim X>0$, the action of Theorem~\ref{thm:main-braid}
	therefore extends beyond the holonomic subcategory. Let us
	return to the exterior products of
	Lemma~\ref{lem:geometric-exterior-admissibility}(i).
	Already for a single kernel and a single coefficient on the
	projective line, we cannot replace $\mathscr H_{\rm geom}$ by
	$\Czero(P\times P)$ (Corollary~\ref{cor:two-coefficients}).
	The same obstruction occurs on every flag variety of positive
	dimension. Since the duals of the two modules $A$ and $B$ in
	the example fail to be $0$-holonomic, this construction leaves open
	the question of stability under exterior products for holonomic
	complexes.
	
	Why can we allow an arbitrary coefficient in $\Czero(X)$?
	We use its $0$-holonomicity to apply the base change theorem
	\cite[Theorem~4.10]{BodeHolonomic}. In constructing the action
	we apply duality to the kernels and never to the coefficient.
	If we also require stability under duality, we can restrict the
	action to $\Chol(X)$ (Corollary~\ref{cor:holonomic-action}).
	This category is stable under duality by
	\cite[Theorem~5.10(i)]{BodeHolonomic} and
	Lemma~\ref{lem:bounded-duality}(i).
	
	On the closed disc, J.~Reichardt \cite[Corollary~6.2]{Reichardt} gives
	a weakly holonomic module of finite length which is not holonomic.  The
	example comes from \cite[Lemma~6.2]{BodeHolonomic} and it is not
	$0$-holonomic \cite[Lemma~6.2(iii)]{BodeHolonomic}, whereas the modules of
	Theorem~\ref{thm:main-coefficients} are $0$-holonomic. For the
	question of the relation between weak holonomicity and
	$0$-holonomicity, see \cite[Question~6.4]{BodeHolonomic}.
	
	As for Bode's second question, holonomicity of $M_\mu$ requires
	that $-m\mu$ also have positive type for every $m\geq1$.
	For $\mu\in\mathbb Q$ we prove holonomicity by means of a finite
	covering of the punctured disc (Example~\ref{ex:rational-kummer}).
	For arbitrary $\mu\in K$ we leave aside the question of whether
	the two conditions suffice.

	\subsection*{Structure of the paper}

	Let us follow a gallery from its initial flag to its final flag.
	In Section~\ref{sec:categories} we describe the choices of the
	intermediate flags and show that, for a reduced word, the two
	endpoints determine the open gallery. We also introduce the
	transfer bimodules and construct resolutions which retain the
	differential actions at both ends of a correspondence.

	In Section~\ref{sec:galleries} we show that concatenating two
	galleries amounts to convolving their kernels. To compare the
	different ways of parenthesizing a product, we impose all the
	matching conditions at once. This gives us the associativity
	isomorphisms of Theorem~\ref{thm:main-calculus}. By allowing
	one further factor, an arbitrary coefficient in $\Czero(X)$,
	we obtain the action of $\mathscr H_{\rm geom}$ on $\Czero(X)$.

	Let us distinguish the two normalizations that enter into the
	proof of Theorem~\ref{thm:main-braid}. In Section~\ref{sec:open}
	we consider a gallery of type $(s,s)$. As the intermediate flag
	varies in a projective line, we use the unit class and half
	the first Chern class of the relative anticanonical bundle
	to split the convolution square
	\[
	  Q_s\star Q_s\simeq Q_s[2]\oplus Q_s.
	\]
	We then compute, in this decomposition, one component of
	$1_{Q_s}\star a_s$ and one of $b_s\star 1_{Q_s}$. After rescaling $a_s$ and $b_s$, we
	deduce from the localization triangles that $R_s^-$ and $R_s^+$
	are inverse to each other.

	In Section~\ref{sec:braids} we express the products of the
	$R_{s_j}^-$ and of the $R_{s_j}^+$ in terms of the ordinary and
	extraordinary extensions, respectively, from the open gallery.
	To pass to the extraordinary extension we use the compatibility
	of duality with inverse image transverse to the boundary divisors
	and with projective direct image, studied in Section~\ref{sec:open}.
	For two reduced expressions of $w$, we identify both open
	galleries with $O_w$ and thus obtain isomorphisms between the
	corresponding products. How do we choose these isomorphisms
	compatibly? For our second normalization we require that, on
	evaluating at $\mathcal O_X$, each relation map induce the
	identity under the chosen identifications with $\mathcal O_X$.
	This determines each map uniquely and gives us the coherent
	action of $\Braid$.

	In Section~\ref{sec:integral} we twist the kernels at their two
	endpoints by algebraic characters and compute examples in ranks
	one and two. By comparing the fibres of $\beta_{(s,t,s)}$ and
	$\beta_{(t,s,t)}$ over the same pair of flags in type~$A_2$, we show that the closed kernels
	fail to satisfy the braid relation.

	In Section~\ref{sec:kummer} we return to the exterior products
	of Section~\ref{sec:galleries}. Can we allow two arbitrary
	$0$-holonomic coefficients? We first give a criterion for an
	extension of a Kummer connection on the disc to be $0$-holonomic.
	Applying it on a Schubert curve, we show that
	$\Chol(X)\subsetneq\Czero(X)$ whenever $\dim X>0$.
	By permuting the residues of the same connection on
	$P=\mathbb P^{1,\mathrm{rig}}_K$, we then obtain
	$A,B\in\Czero(P)$ with $A\boxtimes B\notin\Czero(P^2)$.
	Indeed, restriction to the diagonal adds the two residues at
	the origin. Taking the direct images of $A$ and $B$ along the
	inclusion of a Schubert curve gives the example on $X$ and
	completes the proof of Theorem~\ref{thm:main-coefficients}.

	In Appendix~\ref{app:projective-line} we give the bounded homotopy
	for the \v Cech--de~Rham complex of the projective line used in
	the splitting above. In Appendix~\ref{app:local-inverses} we explain why the \'etale
	charts used in the comparison with duality in
	Section~\ref{subsec:normal-duality} admit local inverses at
	rational points.

	\section{Differential operators and correspondences on the flag variety}
	\label{sec:categories}
	
	Given two composable correspondences, we shall have to compare
	the direct and inverse images along a composite morphism with
	the successive direct and inverse images. For three
	correspondences we must also compare the isomorphisms obtained
	from the two ways of forming the composite.

	Let us first specify the categories of differential modules and
	the transfer bimodules used to define these operations.
	In Section~\ref{subsec:flag-galleries} we describe the varieties
	of galleries on $X$. Their kernels generate the category
	$\mathscr H_{\rm geom}$ of Definition~\ref{def:gallery-kernels},
	which we shall endow with a monoidal structure in the next
	section. In Section~\ref{subsec:joint-localization} we construct
	resolutions which retain the module structures at both ends
	of a correspondence. This will allow us to make the comparisons
	on explicit complexes.
	
	\subsection{Categories of differential modules}
	\label{subsec:coefficient-categories}
	Throughout this paper $K$ will denote a finite extension of $\mathbb Q_p$.
	Unless otherwise specified, the rigid analytic spaces under consideration
	are smooth, separated, quasi-paracompact and of pure dimension over $K$.
	We strengthen the quasi-separatedness assumption in
	\cite[Conventions and notation]{BodeSixOps} to separatedness.
	The flag varieties and the
	spaces of closed galleries are projective.  We use cohomological
	grading, so $H^i(A[j])=H^{i+j}(A)$, and the Koszul rule for signs. More precisely, if $a\in A^p$ and $b\in B^q$ are homogeneous
	elements of the complexes $A^\bullet$ and $B^\bullet$,
	respectively, the symmetry of the tensor product is
	given by
	\[
	a\otimes b\longmapsto (-1)^{pq}b\otimes a,
	\]
	and the differential on the tensor product complex
	is defined by
	\[
	d(a\otimes b)
	=d_A(a)\otimes b+(-1)^p a\otimes d_B(b).
	\]
	In particular, for homogeneous morphisms $f$ and $g$
	of degrees $r$ and $s$, respectively, we put
	\[
	(f\otimes g)(a\otimes b)
	=(-1)^{sp}f(a)\otimes g(b).
	\]
	
	For a smooth rigid analytic space $Y$, let $\Dcap_Y$ be
	the sheaf of completed differential operators constructed
	by Ardakov and Wadsley \cite{AWI}. Recall that, for a
	quasi-abelian category $\mathcal E$, Schneiders constructs
	a fully faithful embedding
	\[
	I_{\mathcal E}\colon\mathcal E\longrightarrow
	\operatorname{LH}(\mathcal E),
	\qquad V\longmapsto[0\longrightarrow V],
	\]
	where $\operatorname{LH}(\mathcal E)$ denotes the left
	heart of the derived category of $\mathcal E$ and $V$
	is placed in degree zero
	\cite[Proposition~1.2.27 and Corollary~1.2.28]{Schneiders1999}.
	We use the following size convention for the category
	$\mathcal E$ of complete bornological $K$-spaces. Fix
	Grothendieck universes $\mathbb U\in\mathbb V$ with $K$,
	the spaces and their chosen sites in $\mathbb U$.
	We take Banach spaces in $\mathbb U$ and allow filtered
	systems of them indexed in $\mathbb V$. In bornological
	terms we use spaces in $\mathbb V$ admitting a cofinal
	family of bounded completant discs whose associated Banach
	spaces are isomorphic to ones in $\mathbb U$. Thus the
	dissection of such a space is a diagram of the indicated
	size. We make this convention explicit in
	Lemma~\ref{lem:coefficient-category}.

	We regard $\Dcap_Y$, via this embedding, as a
	sheaf of algebras in $\operatorname{LH}(\mathcal E)$
	\cite[Lemma~2.2]{BodeHolonomic},
	\cite[Theorems~6.4 and~3.24]{BodeSixOps}.
	Denoting by $\mathcal A_Y$ the abelian category of sheaves
	of left $\Dcap_Y$-modules in this heart, we define the
	ambient derived category by
	\[
	\mathscr D_{\rm amb}(Y):=D(\mathcal A_Y).
	\]
	Throughout this paper, we denote by
	$\widetilde\otimes^{\mathbf L}$ the derived completed
	tensor product.
	
	Following Bode \cite{BodeHolonomic}, we denote by $D_{\mathcal C}(\Dcap_Y)$
	the category of $\mathcal C$-complexes
	\cite[Definition~2.5]{BodeHolonomic};
	see also \cite[Proposition~8.5]{BodeSixOps}.
	Let $D^b_{\mathcal C}(\Dcap_Y)$ be its full subcategory
	of globally bounded complexes. By considering the
	$0$-holonomic and holonomic objects of the latter,
	we obtain the full subcategories $\Czero(Y)$ and
	$\Chol(Y)$, respectively. It follows from
	\cite[Definitions~4.1 and~5.1]{BodeHolonomic} that
	\[
	\Chol(Y)\subset\Czero(Y)
	\subset D^b_{\mathcal C}(\Dcap_Y)
	\subset\mathscr D_{\rm amb}(Y).
	\]
	
	To see that these are thick triangulated subcategories
	of $\mathscr D_{\rm amb}(Y)$, recall from
	\cite[Proposition~8.5]{BodeSixOps} that the local
	characterization of $\mathcal C$-complexes is given
	in terms of coadmissibility of their cohomology modules
	and boundedness of cohomology at each Banach level.
	Both conditions are preserved under direct summands
	and hence, by \cite[Definition~8.8]{BodeSixOps}, so is
	the property of being a $\mathcal C$-complex.
	Let us extend this to $n$-holonomic complexes by induction on $n$.
	The functors entering
	\cite[Definitions~4.1 and~5.1]{BodeHolonomic} are $f^!$ for $f$
	smooth, $R\underline\Gamma_Z$ for a divisor $Z$, and $\mathbb D$.
	They are additive, so they send a direct summand to a direct summand.
	Let $N$ be a direct summand of an $n$-holonomic complex $M$.  For
	$n=0$, each $R\underline\Gamma_Z(f^!N)$ is a direct summand of the
	$\mathcal C$-complex $R\underline\Gamma_Z(f^!M)$, hence a
	$\mathcal C$-complex, and $N$ is $0$-holonomic.  For $n>0$, the
	complexes $\mathbb Df^!N$ and $\mathbb DR\underline\Gamma_Z(f^!N)$
	are direct summands of the corresponding complexes for $M$, which are
	$(n-1)$-holonomic.  By induction they are $(n-1)$-holonomic, and $N$
	is $n$-holonomic.
	
	The stability under shifts and cones follows from
	the corresponding property of $\mathcal C$-complexes
	and \cite[Lemmas~4.2 and~5.2]{BodeHolonomic}.
	Since holonomicity is defined by imposing
	$n$-holonomicity for every $n\geq 0$, and global
	boundedness is preserved under shifts, cones and
	direct summands, the three subcategories are thick.
	
	We construct the braid group action on $\Czero(X)$
	and establish in Corollary~\ref{cor:holonomic-action}
	that it restricts to an action on $\Chol(X)$.
	
	Among the operations on these categories, the
	compatibility between direct and inverse images
	will play a central role in the composition of
	correspondences. Consider a Cartesian square of
	smooth rigid analytic spaces
	\[
	\begin{tikzcd}
		Y' \arrow[r,"g'"] \arrow[d,"f'"'] &
		Y \arrow[d,"f"] \\
		Z' \arrow[r,"g"'] & Z.
	\end{tikzcd}
	\]
	Assume that $f$ is projective and let $M\in\Czero(Y)$.
	By \cite[Proposition~4.11 and Corollary~4.9]{BodeHolonomic},
	$f_+M$ and then $g^!f_+M$ are $0$-holonomic.  In particular,
	$g^!f_+M$ is a $\mathcal C$-complex.  We may therefore apply
	\cite[Theorem~4.10]{BodeHolonomic} to obtain
	\[
	g^!f_+M\simeq f'_+g'^!M.
	\]
	Let us write this comparison in terms of the unshifted inverse
	images.  Working on pieces of pure dimension, put
	\[
	r=\dim Z'-\dim Z,\qquad r'=\dim Y'-\dim Y .
	\]
	Shifting by $[-r]$ gives
	\[
	g^\dagger f_+M\simeq (f'_+g'^!M)[-r]
	\simeq (f'_+g'^\dagger M)[r'-r].
	\]
	Thus the shift vanishes when the fibre product has the expected
	dimension, in particular when $g$ is smooth of constant relative
	dimension.

	For a smooth rigid analytic space $T$ of dimension
	$m$, we denote by $\mathbb D_T$ the duality functor
	of \cite[Section~7.2]{BodeSixOps}, given by
	\[
	\mathbb D_TM
	=
	\mathbf R\mathcal Hom_{\Dcap_T}(M,\Dcap_T)
	\widetilde\otimes^{\mathbf L}_{\mathcal O_T}
	\Omega_T^{\otimes-1}[m],
	\]
	where $\Omega_T$ is the sheaf of differential forms
	of top degree on $T$. Tensoring with
	$\Omega_T^{\otimes-1}$ converts the right
	$\Dcap_T$-module structure of the derived Hom
	into a left $\Dcap_T$-module structure
	\cite[Lemma~2.3]{BodeHolonomic},
	\cite[Theorem~6.11]{BodeSixOps}.
	We omit the subscript $T$ when the underlying space
	is clear from the context.
	
	For the construction on $\Czero$ we use
	\cite[Theorem~2.6, Definition~2.7 and Proposition~2.8(ii)]{BodeHolonomic}
	for $\mathcal C$-complexes, the localization and exterior product
	formulas of \cite[Section~3]{BodeHolonomic}, and the stability
	results of \cite[Section~4]{BodeHolonomic}.  In particular, if
	$p_Y,p_Z$ are the projections of $Y\times Z$, then
	\cite[Lemma~3.7]{BodeHolonomic} gives
	\begin{align*}
		\mathcal O_Y\boxtimes M
		&\simeq
		\bigl(p_Y^!\mathcal O_Y\widetilde\otimes^{\mathbf L}_{\mathcal O_{Y\times Z}}
		p_Z^! M\bigr)[-\dim Y-\dim Z]\\
		&\simeq
		\bigl(\mathcal O_{Y\times Z}\widetilde\otimes^{\mathbf L}_{\mathcal O_{Y\times Z}}
		p_Z^!M\bigr)[\dim Z-\dim Y-\dim Z]\\
		&\simeq p_Z^!M[-\dim Y].
	\end{align*}
	In the second line we used $p_Y^!\mathcal O_Y=\mathcal O_{Y\times Z}[\dim Z]$.
	The shift is therefore minus the relative dimension of $p_Z$.
	
	For a morphism $f:Y\to Z$, Lemma~\ref{lem:unshifted-duality-comparison}
	gives us a morphism
	\[
	\mathrm{du}_{f,M}:\mathbb D_Y f^\dagger M\longrightarrow
	f^\dagger\mathbb D_ZM,\qquad M\in\mathcal K_f ,
	\]
	where $\mathcal K_f$ consists of the bounded $\mathcal C$-complexes
	$M$ for which $f^\dagger M$ and $f^\dagger\mathbb D_ZM$ are bounded
	$\mathcal C$-complexes.  We will see that the transversality of the
	boundary strata of a gallery allows us to invert this morphism.
	For direct images the case of a closed immersion
	(Lemma~\ref{lem:closed-immersion-duality}) will serve to reduce
	projective duality to the case of a projection
	(Theorem~\ref{thm:bounded-projective-duality}).
	
	\subsection{Transfers and analytic coefficient extension}
	Let $f\colon Y\to Z$ be a morphism of smooth rigid
	analytic spaces. Following \cite[Section~7.3]{BodeSixOps},
	we associate to $f$ the transfer bimodule
	\[
	T_f
	:=
	\mathcal O_Y
	\widetilde\otimes_{f^{-1}\mathcal O_Z}
	f^{-1}\Dcap_Z,
	\]
	which carries a left $\Dcap_Y$-module structure and
	a right $f^{-1}\Dcap_Z$-module structure
	\cite[Lemma~7.4]{BodeSixOps}.
	By applying the equivalence between left and right
	modules of \cite[Theorem~6.11]{BodeSixOps} to both
	module structures, we obtain the
	$(f^{-1}\Dcap_Z,\Dcap_Y)$-bimodule
	\[
	B_f
	:=
	\Omega_Y
	\widetilde\otimes_{\mathcal O_Y}
	T_f
	\widetilde\otimes_{f^{-1}\mathcal O_Z}
	f^{-1}\Omega_Z^{\otimes-1}.
	\]
	With these notations, the direct image of
	$N\in\mathscr D_{\rm amb}(Y)$ is given by
	\[
	f_+N
	\simeq
	Rf_*\bigl(
	B_f\widetilde\otimes^{\mathbf L}_{\Dcap_Y}N
	\bigr)
	\]
	\cite[Lemma~7.6]{BodeSixOps}.
	
	In particular, for the structure morphism
	$p_Y\colon Y\to\operatorname{Sp}K$, we have
	$T_{p_Y}\simeq\mathcal O_Y$ and
	$B_{p_Y}\simeq\Omega_Y$.
	Using the Spencer resolution of $\mathcal O_Y$
	\cite[Theorem~6.12]{BodeSixOps}, we obtain
	\begin{align*}
		p_{Y,+}\mathcal O_Y
		&\simeq
		R\Gamma\bigl(
		Y,\Omega_Y
		\widetilde\otimes^{\mathbf L}_{\Dcap_Y}
		\mathcal O_Y
		\bigr)\\
		&\simeq
		R\Gamma(Y,\Omega^\bullet_{Y/K})[\dim Y],
	\end{align*}
	where $\Omega^\bullet_{Y/K}$ denotes the de Rham
	complex with $\mathcal O_Y$ in degree zero
	\cite[Theorem~9.12]{BodeSixOps}.
	We write $R\Gamma_{\rm dR}(Y)$ for
	$R\Gamma(Y,\Omega^\bullet_{Y/K})$, computed in
	the derived category of the left heart of complete
	bornological $K$-spaces.
	
	\begin{definition}[Unshifted analytic inverse image]
		\label{def:analytic-pullback}
		For $f:Y\to Z$, put
		\begin{equation}\label{eq:dagger-definition}
			f^\dagger M
			:=T_f\widetilde\otimes^{\mathbf L}_{f^{-1}\Dcap_Z}f^{-1}M
			=f^!M[-(\dim Y-\dim Z)].
		\end{equation}
		With this convention $f^\dagger$ has no dimension shift.
		We put $f^+=\mathbb D_Yf^!\mathbb D_Z$ and
		$f_!=\mathbb D_Zf_+\mathbb D_Y$, with the duality of
		Section~\ref{subsec:coefficient-categories}.
	\end{definition}
	
	The reason for introducing the unshifted inverse image is that,
	on the underlying modules over the structure sheaf, it amounts
	to an extension of scalars.  Let us also describe the composition
	isomorphism under this identification.
	\begin{lemma}[Analytic extension of coefficients]
		\label{lem:analytic-coefficients}
		After forgetting the differential action, there is a natural
		equivalence
		\begin{equation}\label{eq:dagger-coefficients}
			f^\dagger M\simeq
			\mathcal O_Y\widetilde\otimes^{\mathbf L}_{f^{-1}\mathcal O_Z}
			f^{-1}M.
		\end{equation}
		In particular there is an isomorphism
		$\mathrm{so}_f:f^\dagger\mathcal O_Z\xrightarrow{\sim}\mathcal O_Y$, with the standard left
		differential action on $\mathcal O_Y$.  For $g:Z\to W$ let
		$\pi_{f,g}:f^\dagger g^\dagger\xrightarrow{\sim}(gf)^\dagger$ be the composition
		isomorphism of \cite[Proposition~7.5]{BodeSixOps} in the unshifted form of
		Definition~\ref{def:analytic-pullback}.  These identifications are compatible with
		restriction and composition.  After forgetting the actions, with
		$R=f^{-1}\mathcal O_Z$ and $S=(gf)^{-1}\mathcal O_W$, the isomorphism
		$\pi_{f,g}$ at $M$ is the composite
		\begin{equation}\label{eq:pullback-composition}
			f^\dagger g^\dagger M
			\simeq\mathcal O_Y\widetilde\otimes_R^{\mathbf L}
			\bigl(R\widetilde\otimes_S^{\mathbf L}(gf)^{-1}M\bigr)
			\xrightarrow{\ \mu_M\ }
			\mathcal O_Y\widetilde\otimes_S^{\mathbf L}(gf)^{-1}M
			\simeq(gf)^\dagger M
		\end{equation}
		of the equivalences \eqref{eq:dagger-coefficients} for $g$ and $f$, the
		associativity and unit equivalence $\mu_M$, and
		\eqref{eq:dagger-coefficients} for $gf$.  On a coordinate affinoid of
		$Z$ with coordinates $z_1,\ldots,z_d$ and dual vector fields
		$\partial_j$, a vector field $v$ on $Y$ acts on $T_f$ and on
		representatives $a\otimes m$ of \eqref{eq:dagger-coefficients} by
		\begin{equation}\label{eq:transfer-action}
			\begin{aligned}
				v\cdot(a\otimes P)
				&=v(a)\otimes P+\sum_j a\,v(f^*z_j)\otimes\partial_jP,\\
				v\cdot(a\otimes m)
				&=v(a)\otimes m+\sum_j a\,v(f^*z_j)\otimes\partial_jm.
			\end{aligned}
		\end{equation}
	\end{lemma}
	\begin{proof}
		We put $R=f^{-1}\mathcal O_Z$, $D=f^{-1}\Dcap_Z$
		and $M_f=f^{-1}M$. On a coordinate affinoid
		$U\subset Z$, we have, by the proof of
		\cite[Lemma~6.5]{BodeSixOps}, an isomorphism
		\[
		\Dcap_Z|_U
		\simeq
		\mathcal O_U\widetilde\otimes_K K\{\partial\},
		\qquad
		a\otimes\partial^\alpha\longmapsto a\partial^\alpha,
		\]
		where $K\{\partial\}$ is the strongly flat space of
		constant-coefficient operator series. Since the
		inverse image of sheaves is exact and commutes with
		the completed tensor product, we have
		$D\simeq R\widetilde\otimes_K K\{\partial\}$
		on $f^{-1}(U)$. The constant factor is flat in the coefficient
		category by Lemma~\ref{lem:coefficient-category}(ii). Tensoring with
		its constant sheaf preserves monomorphisms, since we may tensor
		sectionwise with the constant presheaf and then sheafify exactly.
		Right exactness follows from the tensor adjunction.
		Thus, for an acyclic
		complex $A$ of right $R$-modules,
		\begin{align*}
			A\widetilde\otimes_R D
			&\simeq
			A\widetilde\otimes_R
			(R\widetilde\otimes_K K\{\partial\})\\
			&\simeq
			A\widetilde\otimes_K K\{\partial\}.
		\end{align*}
		By the strong flatness of $K\{\partial\}$, the
		last complex is acyclic. As acyclicity can be
		checked locally, we deduce that tensoring with
		$D$ over $R$ preserves acyclic complexes on $Y$.
		
		By Lemma~\ref{lem:coefficient-category}(iii), $R$ and $D$ are flat
		over $K_Y$, so Lemma~\ref{lem:homotopically-flat-resolutions}(i)
		gives homotopically flat resolutions over $R$ and over $D$.
		Taking such a resolution
		$P\to\mathcal O_Y$ over $R$ and applying this
		observation to its cone, we obtain an isomorphism
		\[
		\mathcal O_Y\widetilde\otimes_R^{\mathbf L}D
		\simeq
		P\widetilde\otimes_R D
		\xrightarrow{\sim}
		\mathcal O_Y\widetilde\otimes_R D
		=T_f
		\]
		in the derived category of right $D$-modules,
		after forgetting the left differential action.
		Moreover, if $F$ is a homotopically flat left
		$D$-resolution of $M_f$, then for every acyclic
		complex $A$ of right $R$-modules we have
		\[
		A\widetilde\otimes_R F
		\simeq
		(A\widetilde\otimes_R D)
		\widetilde\otimes_D F.
		\]
		Since $A\widetilde\otimes_R D$ is acyclic and
		$F$ is homotopically flat over $D$, the complex
		on the right is acyclic. We may therefore regard
		$F$ as a homotopically flat resolution of $M_f$
		over $R$ and compute the derived tensor products
		over both rings using this resolution. By
		associativity and the unit isomorphism of the
		derived completed tensor product, we have
		\begin{align*}
			f^\dagger M
			&=T_f\widetilde\otimes_D^{\mathbf L}M_f\\
			&\simeq
			(\mathcal O_Y\widetilde\otimes_R^{\mathbf L}D)
			\widetilde\otimes_D^{\mathbf L}M_f\\
			&\simeq
			\mathcal O_Y\widetilde\otimes_R^{\mathbf L}
			(D\widetilde\otimes_D^{\mathbf L}M_f)\\
			&\simeq
			\mathcal O_Y\widetilde\otimes_R^{\mathbf L}M_f,
		\end{align*}
		which gives \eqref{eq:dagger-coefficients};
		see also \cite[Section~7.3]{BodeSixOps}.
		
		In particular, for $M=\mathcal O_Z$, the preceding
		calculation gives
		\[
		f^\dagger\mathcal O_Z
		\simeq
		\mathcal O_Y\widetilde\otimes_R^{\mathbf L}R
		\simeq
		\mathcal O_Y.
		\]
		Since $R$ is flat over itself, the canonical morphism
		\[
		T_f\widetilde\otimes_D^{\mathbf L}R
		\longrightarrow
		T_f\widetilde\otimes_D R
		\]
		corresponds, under the derived and ordinary
		associativity isomorphisms, to
		\[
		\mathcal O_Y\widetilde\otimes_R^{\mathbf L}R
		\xrightarrow{\sim}
		\mathcal O_Y\widetilde\otimes_R R.
		\]
		We may thus identify the differential action on
		$f^\dagger\mathcal O_Z$ by means of the ordinary
		tensor product. The balancing relation
		\[
		(a\otimes P)\otimes h
		=
		(a\otimes 1)\otimes P(h)
		\]
		gives rise to the augmentation
		\begin{align*}
			\mathrm{au}\colon
			T_f\widetilde\otimes_D R
			&\longrightarrow\mathcal O_Y,\\
			(a\otimes P)\otimes h
			&\longmapsto a f^*(P(h)).
		\end{align*}
		Let $z_1,\ldots,z_d$ be coordinates on an affinoid
		of $Z$ and $\partial_1,\ldots,\partial_d$ the
		corresponding dual vector fields. Recall from
		\cite[Lemma~7.4]{BodeSixOps} that a vector field
		$v$ on $Y$ acts on the transfer bimodule by
		\[
		v\cdot(a\otimes P)
		=
		v(a)\otimes P+
		\sum_{j=1}^d a\,v(f^*z_j)\otimes\partial_jP.
		\]
		Under \eqref{eq:dagger-coefficients}, the class of
		$(a\otimes P)\otimes m$ corresponds to $a\otimes Pm$.
		By taking $P=1$, we obtain
		\[
		v\cdot(a\otimes m)
		=
		v(a)\otimes m+
		\sum_{j=1}^d a\,v(f^*z_j)\otimes\partial_jm,
		\]
		as in \eqref{eq:transfer-action}. Applying the
		augmentation and using the chain rule, we have
		\begin{align*}
			\mathrm{au}\bigl(
			v\cdot((a\otimes P)\otimes h)
			\bigr)
			&=
			v(a)f^*(P(h))
			+\sum_{j=1}^d
			a\,v(f^*z_j)f^*(\partial_j(P(h)))\\
			&=
			v(a)f^*(P(h))+a\,v(f^*(P(h)))\\
			&=
			v\bigl(a f^*(P(h))\bigr)\\
			&=
			v\bigl(\mathrm{au}((a\otimes P)\otimes h)\bigr).
		\end{align*}
		Since $\mathrm{au}$ also commutes with multiplication
		by functions, it is compatible with the action of
		finite-order differential operators. On a coordinate
		affinoid $V\subset Y$, the two bounded maps
		\[
		\Dcap_Y(V)\longrightarrow\mathcal O_Y(V),
		\qquad
		Q\longmapsto\mathrm{au}(Q\cdot x),
		\qquad
		Q\longmapsto Q\cdot\mathrm{au}(x),
		\]
		associated to a section $x$ of
		$T_f\widetilde\otimes_D R$ over $V$, coincide on
		finite-order operators. Write $Q=\sum_\alpha a_\alpha\partial^\alpha$
		and let $Q_N$ be its truncation through order $N$. Let $\varpi$ be a
		uniformizer of $K$. For $\rho\geq1$
		put $q_\rho(Q)=\sup_\alpha\|a_\alpha\|\rho^{|\alpha|}$.
		By the coordinate description in \cite[Lemma~6.5]{BodeSixOps},
		\[
		q_\rho\bigl(\varpi^{-N}(Q-Q_N)\bigr)
		\leq q_{\rho/|\varpi|}(Q)<\infty.
		\]
		Thus the rescaled tails form a bounded set. Let $L$ denote
		the difference of the two maps. Then $L(Q_N)=0$, so
		$L(Q)=\varpi^NL\bigl(\varpi^{-N}(Q-Q_N)\bigr)$. As $L$ is bounded,
		there is $C_Q$ with $\|L(\varpi^{-N}(Q-Q_N))\|\leq C_Q$ for all $N$,
		hence $\|L(Q)\|\leq C_Q|\varpi|^N$ for all $N$ and $L(Q)=0$.
		Moreover, under the
		associativity isomorphism
		$T_f\widetilde\otimes_D R\simeq\mathcal O_Y\widetilde\otimes_R R$,
		the map $\mathrm{au}$ becomes the multiplication
		$a\otimes h\mapsto af^*(h)$, which is an isomorphism.
		The augmentation
		therefore induces an isomorphism
		\[
		\mathrm{so}_f\colon
		f^\dagger\mathcal O_Z
		\xrightarrow{\sim}\mathcal O_Y
		\]
		of left $\Dcap_Y$-modules, and its local
		expressions show that it commutes with restriction.
		
		For a second morphism $g\colon Z\to W$, we put
		$S=(gf)^{-1}\mathcal O_W$. By applying
		\eqref{eq:dagger-coefficients} successively to
		$g$ and $f$, and using the compatibility of
		inverse image with the derived completed tensor
		product, we have, after forgetting the
		differential actions,
		\begin{align*}
			f^\dagger g^\dagger M
			&\simeq
			\mathcal O_Y\widetilde\otimes_R^{\mathbf L}
			f^{-1}\!\left(
			\mathcal O_Z
			\widetilde\otimes^{\mathbf L}_{g^{-1}\mathcal O_W}
			g^{-1}M
			\right)\\
			&\simeq
			\mathcal O_Y\widetilde\otimes_R^{\mathbf L}
			\left(
			R\widetilde\otimes_S^{\mathbf L}(gf)^{-1}M
			\right)\\
			&\xrightarrow{\ \mu_M\ }
			\mathcal O_Y\widetilde\otimes_S^{\mathbf L}
			(gf)^{-1}M\\
			&\simeq
			(gf)^\dagger M,
		\end{align*}
		where $\mu_M$ is obtained by composing the
		associativity isomorphism with the unit
		isomorphism
		$\mathcal O_Y\widetilde\otimes_R^{\mathbf L}R
		\simeq\mathcal O_Y$.
		
		On the other hand, the comparison of transfer
		bimodules of \cite[Proposition~7.5]{BodeSixOps}
		induces the composition isomorphism $\pi_{f,g}$,
		the shifts being compatible with our convention
		by the identity
		\[
		(\dim Y-\dim Z)+(\dim Z-\dim W)
		=\dim Y-\dim W.
		\]
		Let us compare the two maps before tensoring with $M$.
		Write $D_W'=(gf)^{-1}\Dcap_W$. After restriction of
		scalars the contraction is obtained from
		\[
		\mathcal O_Y\widetilde\otimes_R^{\mathbf L}
		\bigl(R\widetilde\otimes_S^{\mathbf L}D_W'\bigr)
		\longrightarrow
		\mathcal O_Y\widetilde\otimes_S^{\mathbf L}D_W'.
		\]
		Indeed,
		the transfer map of \cite[Proposition~7.5]{BodeSixOps} is the composite
		\[
		T_f\widetilde\otimes_D f^{-1}T_g
		=(\mathcal O_Y\widetilde\otimes_R D)\widetilde\otimes_D
		(R\widetilde\otimes_S D_W')
		\xrightarrow{\ \sim\ }
		\mathcal O_Y\widetilde\otimes_R(R\widetilde\otimes_S D_W')
		\longrightarrow
		\mathcal O_Y\widetilde\otimes_S D_W'.
		\]
		The first map uses the balancing relation
		$(a\otimes P)\otimes y=(a\otimes1)\otimes Py$, so that $D$ cancels
		against its left action on $f^{-1}T_g$.  The second map sends
		$a\otimes(b\otimes Q)$ to $af^*(b)\otimes Q$, that is, it is induced
		by the right $R$-action on $\mathcal O_Y$.  After restriction of
		scalars, this second map is the contraction displayed above.
		Here $D_W'$ is flat on the left over $S$ by the same
		coordinate calculation as above. For an acyclic right $R$-complex $A$,
		\[
		 A\widetilde\otimes_R(R\widetilde\otimes_S D_W')
		 \simeq A\widetilde\otimes_S D_W'
		\]
		is acyclic. Thus $R\widetilde\otimes_S D_W'$ is flat on the left
		over $R$. Applying the preceding restriction-of-scalars argument to
		$f^{-1}T_g$ identifies the derived contraction with the displayed
		ordinary contraction after forgetting the left differential action.
		Taking the derived tensor product over $D_W'$ with $(gf)^{-1}M$
		now gives $\mu_M$.
		This proves \eqref{eq:pullback-composition} by associativity
		and the unit law in the derived category.

		Finally, taking $M=\mathcal O_W$ and applying the
		augmentations associated to $f$, $g$ and $gf$,
		we have
		\begin{align*}
			(\mathrm{so}_{gf}\circ\pi_{f,g})
			(a\otimes(b\otimes c))
			&=a f^*(b)(gf)^*(c),\\
			(\mathrm{so}_f\circ f^\dagger(\mathrm{so}_g))
			(a\otimes(b\otimes c))
			&=a f^*(b\,g^*(c))
			=a f^*(b)(gf)^*(c).
		\end{align*}
		Both maps are thus induced by the same multiplication of
		coefficients, and we get the commutative diagram
		\[
		\begin{tikzcd}[column sep=large]
			f^\dagger g^\dagger\mathcal O_W
			\arrow[r,"\pi_{f,g}"]
			\arrow[d,"f^\dagger(\mathrm{so}_g)"']
			&
			(gf)^\dagger\mathcal O_W
			\arrow[d,"\mathrm{so}_{gf}"]
			\\
			f^\dagger\mathcal O_Z
			\arrow[r,"\mathrm{so}_f"']
			&
			\mathcal O_Y.
		\end{tikzcd}
		\]
	\end{proof}
	
	Let us now pass from morphisms to kernels.
	Let $X$ be a smooth projective rigid analytic space
	of pure dimension $n$. For copies $X_i$ of $X$, we
	denote by
	\[
	p_i\colon X_0\times X_1\longrightarrow X_i,
	\qquad
	q_{ij}\colon X_0\times X_1\times X_2
	\longrightarrow X_i\times X_j
	\]
	the canonical projections.
	
	\begin{definition}[Ambient analytic convolution]
		\label{def:analytic-convolution}
		Given $Q_{01}\in\mathscr D_{\rm amb}(X_0\times X_1)$
		and $Q_{12}\in\mathscr D_{\rm amb}(X_1\times X_2)$,
		we endow the derived completed tensor product of
		$q_{12}^\dagger Q_{12}$ and $q_{01}^\dagger Q_{01}$
		with the diagonal left differential action of
		\cite[Proposition~7.2]{BodeSixOps}. By taking its
		direct image along $q_{02}$, we define the
		convolution
		\begin{equation}\label{eq:analytic-convolution}
			Q_{12}\star Q_{01}
			:=
			q_{02,+}\left(
			q_{12}^\dagger Q_{12}
			\widetilde\otimes^{\mathbf L}_{\mathcal O_{X_0\times X_1\times X_2}}
			q_{01}^\dagger Q_{01}
			\right)
		\end{equation}
		in $\mathscr D_{\rm amb}(X_0\times X_2)$. We call an object of
		$\mathscr D_{\rm amb}(X_i\times X_j)$
		an analytic kernel from $X_i$ to $X_j$.
		
		To each kernel
		$Q\in\mathscr D_{\rm amb}(X_0\times X_1)$
		we associate the functor
		\[
		\Phi_Q\colon
		\mathscr D_{\rm amb}(X_0)
		\longrightarrow
		\mathscr D_{\rm amb}(X_1),
		\]
		defined, for $M\in\mathscr D_{\rm amb}(X_0)$, by
		\begin{equation}\label{eq:analytic-transform}
			\Phi_Q(M)
			:=
			p_{1,+}\left(
			Q\widetilde\otimes^{\mathbf L}_{\mathcal O_{X_0\times X_1}}
			p_0^\dagger M
			\right),
		\end{equation}
		where we use the same differential action on
		the tensor product as above.
		
		Given a correspondence of smooth rigid analytic
		spaces
		\[
		X\xleftarrow{a}C\xrightarrow{b}X,
		\]
		with $a$ smooth of constant relative dimension $d$
		and $b$ projective, we denote by
		$\beta=(a,b)\colon C\to X\times X$ the morphism
		determined by its two projections. By taking the
		direct image of the constant connection along
		$\beta$ and shifting by $d$, we obtain the
		associated geometric kernel
		\begin{equation}\label{eq:geometric-analytic-kernel}
			Q_C:=(\beta_+\mathcal O_C)[d]
			\in\mathscr D_{\rm amb}(X\times X).
		\end{equation}
	\end{definition}
	
	In the sequel we establish boundedness, $0$-holonomicity and,
	for a second smooth correspondence $D$, the identification
	$Q_D\star Q_C\simeq Q_{C\times_XD}$ of
	Theorem~\ref{thm:general-gallery-comparison}.
	The map $\beta$ in \eqref{eq:geometric-analytic-kernel} is
	projective.  Write $b=\operatorname{pr}i$ with
	$i:C\hookrightarrow\mathbb P^{N_b}\times X$ a closed immersion.
	Then $\beta$ is the composite
	\[
	C\xrightarrow{\ (a,\operatorname{id}_C)\ }X\times C
	\xrightarrow{\ \operatorname{id}_X\times i\ }
	X\times\mathbb P^{N_b}\times X
	\xrightarrow{\ \operatorname{pr}_{13}\ }X^2,
	\]
	which sends $c$ to $(a(c),c)$, then to $(a(c),i(c))$, then to
	$(a(c),b(c))=\beta(c)$.  The first map is the graph of $a$, which is a closed
	immersion because $X$ is separated, and the second is a closed
	immersion by assumption.  Hence $\beta$ is a closed immersion into
	$X\times\mathbb P^{N_b}\times X$ followed by the projection
	$\operatorname{pr}_{13}$ onto the two outer factors.
	
	\begin{lemma}[Endpoint actions by partial side-changing]
		\label{lem:partial-sidechange}
		An analytic kernel
		$Q\in\mathscr D_{\rm amb}(X_0\times X_2)$
		has a canonical partial side-change
		\[
		\operatorname{SC}_0(Q)
		:=
		p_0^*\omega_{X_0}
		\widetilde\otimes_{\mathcal O_{X_0\times X_2}}Q,
		\]
		endowed with commuting left
		$p_2^{-1}\Dcap_{X_2}$- and right
		$p_0^{-1}\Dcap_{X_0}$-actions.
		Here $\omega_{X_0}=\Omega_{X_0}$ is the sheaf of differential
		forms of top degree on $X_0$.
		This construction is exact and functorial in $Q$.
	\end{lemma}
	
	\begin{proof}
		We will turn the left action of the operators on $X_0$ into
		a right action by means of a local transpose. We first define
		this transpose on operators of finite order, with respect to a
		local generator of $\omega_{X_0}$, and we extend it to the
		completion by estimating the coefficients. We then check that
		the resulting action commutes with the action of the operators
		on $X_2$ and does not depend on the chosen generator. The two
		actions are therefore defined on the whole product. Finally, we show that
		the construction is exact, which allows us to pass to the
		derived category.
		
		Put $Y=X_0\times X_2$. From the canonical decomposition
		\[
		\mathcal T_Y
		\simeq
		p_0^*\mathcal T_{X_0}
		\oplus
		p_2^*\mathcal T_{X_2},
		\]
		we see that the differential actions coming from the
		two factors can be considered separately. Let us first
		examine how the left action coming from $X_0$ can be
		converted into a right action by means of the sheaf
		$\omega_{X_0}$.
		
		Let $U_0$ be an admissible open subset of $X_0$ on
		which $\omega_{X_0}$ admits a nonvanishing section
		$\theta_0$. For a vector field $v$ on $U_0$, we denote
		by $\delta_v$ its divergence with respect to $\theta_0$,
		so that
		\[
		\mathcal L_v\theta_0=\delta_v\theta_0.
		\]
		Here $\mathcal L_v\theta_0$ denotes the Lie derivative
		of $\theta_0$ along $v$, which turns out to be a multiple of
		$\theta_0$ since the latter generates
		$\omega_{X_0}|_{U_0}$.
		Given a left $\Dcap_Y$-module $N$, we consider on
		$p_0^{-1}(U_0)$ the sheaf
		\[
		S(N):=
		p_0^*\omega_{X_0}
		\widetilde\otimes_{\mathcal O_Y}N.
		\]
		Identifying functions, forms and vector fields on
		$U_0$ with their pullbacks along $p_0$, we put
		\begin{equation}\label{eq:partial-action}
			(\theta_0\otimes m)\cdot v
			=
			-\theta_0\otimes vm
			-\delta_v\theta_0\otimes m,
		\end{equation}
		whereas functions on $U_0$ act by multiplication.
		
		In order to see that these formulas define a right
		differential action, consider the assignment
		\[
		\mathrm{ts}_{\theta_0}(f)=f,
		\qquad
		\mathrm{ts}_{\theta_0}(v)=-v-\delta_v.
		\]
		Applying the identity
		$[\mathcal L_v,\mathcal L_w]=\mathcal L_{[v,w]}$
		to $\theta_0$, we get
		\begin{align*}
			\delta_{[v,w]}\theta_0
			&=
			\mathcal L_v(\delta_w\theta_0)
			-
			\mathcal L_w(\delta_v\theta_0)\\
			&=
			\bigl(v(\delta_w)+\delta_w\delta_v
			-w(\delta_v)-\delta_v\delta_w\bigr)\theta_0\\
			&=
			\bigl(v(\delta_w)-w(\delta_v)\bigr)\theta_0.
		\end{align*}
		Consequently,
		\begin{align*}
			\mathrm{ts}_{\theta_0}(f)
			\mathrm{ts}_{\theta_0}(v)
			-
			\mathrm{ts}_{\theta_0}(v)
			\mathrm{ts}_{\theta_0}(f)
			&=
			vf-fv\\
			&=
			v(f),\\
			\mathrm{ts}_{\theta_0}(w)
			\mathrm{ts}_{\theta_0}(v)
			-
			\mathrm{ts}_{\theta_0}(v)
			\mathrm{ts}_{\theta_0}(w)
			&=
			-[v,w]+w(\delta_v)-v(\delta_w)\\
			&=
			-[v,w]-\delta_{[v,w]}\\
			&=
			\mathrm{ts}_{\theta_0}([v,w]).
		\end{align*}
		Moreover, for a local function $a$, the identity
		$\delta_{av}=a\delta_v+v(a)$ gives us
		\begin{align*}
			\mathrm{ts}_{\theta_0}(av)
			&=
			-av-a\delta_v-v(a)\\
			&=
			(-v-\delta_v)a\\
			&=
			\mathrm{ts}_{\theta_0}(v)
			\mathrm{ts}_{\theta_0}(a).
		\end{align*}
		Together with multiplicativity on functions, these identities
		show that the images of functions and vector fields satisfy
		Rinehart's relations \cite[Section~2]{Rinehart} in the opposite algebra of
		$\mathcal D_{X_0}|_{U_0}$. By the universal
		property recalled in \cite[Section~2.1]{AWI}, we obtain
		an anti-homomorphism
		\[
		\mathrm{ts}_{\theta_0}\colon
		\mathcal D_{X_0}|_{U_0}
		\longrightarrow
		\mathcal D_{X_0}|_{U_0}.
		\]
		
		Having obtained the transpose on $\mathcal D_{X_0}$,
		we need to examine its behaviour with respect to the
		completion defining $\Dcap_{X_0}$. For this purpose,
		we may work on a coordinate affinoid
		$U_0=\operatorname{Sp}A$ with coordinates
		$z_1,\ldots,z_n$ and put
		\[
		\theta_0=dz_1\wedge\cdots\wedge dz_n.
		\]
		If $\partial_1,\ldots,\partial_n$ are the corresponding
		coordinate derivations, then
		$\mathrm{ts}_{\theta_0}(\partial_i)=-\partial_i$.
		Writing
		\[
		P=\sum_\alpha a_\alpha\partial^\alpha
		\in\Dcap_{X_0}(U_0),
		\]
		we use the description of $\Dcap_{X_0}|_{U_0}$ recalled in the proof
		of Lemma~\ref{lem:analytic-coefficients}, from the proof of
		\cite[Lemma~6.5]{BodeSixOps}.  It shows that $P$ belongs to
		$\Dcap_{X_0}(U_0)$ if and only if $\|a_\alpha\|\rho^{|\alpha|}\to0$
		for every $\rho\geq1$, and that the topology is given by the
		seminorms
		\[
		q_\rho(P)
		=
		\sup_\alpha\|a_\alpha\|\rho^{|\alpha|},
		\qquad \rho\geq1.
		\]
		Since the coordinate derivations are bounded on $A$,
		we may choose $C\geq1$ such that
		\[
		\|\partial^\beta(a)\|
		\leq C^{|\beta|}\|a\|
		\]
		for every multi-index $\beta$ and every $a\in A$.
		For a finite-order operator $P$, the Leibniz formula
		gives
		\begin{align*}
			\mathrm{ts}_{\theta_0}(P)
			&=
			\sum_\alpha(-1)^{|\alpha|}
			\partial^\alpha a_\alpha\\
			&=
			\sum_\alpha
			\sum_{\beta\leq\alpha}
			(-1)^{|\alpha|}
			\binom{\alpha}{\beta}
			\partial^\beta(a_\alpha)
			\partial^{\alpha-\beta}\\
			&=
			\sum_\gamma b_\gamma\partial^\gamma,
		\end{align*}
		where
		\[
		b_\gamma
		=
		\sum_\beta
		(-1)^{|\gamma+\beta|}
		\binom{\gamma+\beta}{\beta}
		\partial^\beta(a_{\gamma+\beta}).
		\]
		In order to use the same expression for a completed
		differential operator, we must establish the convergence
		of the coefficient series and the decay of the resulting
		coefficients. Since the absolute value of a binomial
		coefficient is at most one, we have
		\begin{align*}
			\left\|
			\binom{\gamma+\beta}{\beta}
			\partial^\beta(a_{\gamma+\beta})
			\right\|\rho^{|\gamma|}
			&\leq
			C^{|\beta|}
			\|a_{\gamma+\beta}\|\rho^{|\gamma|}\\
		&\leq
		 \max\{C,\rho\}^{|\gamma+\beta|}
		 \|a_{\gamma+\beta}\|.
		\end{align*}
		As $P$ belongs to $\Dcap_{X_0}(U_0)$, the last
		expression tends to zero as $|\gamma+\beta|\to\infty$.
		Since there are only finitely many pairs
		$(\gamma,\beta)$ with a prescribed sum $\gamma+\beta$,
		the family occurring in the Leibniz expansion is
		summable with respect to each defining seminorm.
		In particular, the non-archimedean triangle inequality
		yields
		\[
		\sup_{|\gamma|\geq N}
		\|b_\gamma\|\rho^{|\gamma|}
		\leq
		\sup_{|\alpha|\geq N}
		\|a_\alpha\|\max\{C,\rho\}^{|\alpha|}
		\xrightarrow{N\to\infty}0.
		\]
		We deduce that
		$\mathrm{ts}_{\theta_0}(P)$ belongs to
		$\Dcap_{X_0}(U_0)$ and that
		\[
		q_\rho(\mathrm{ts}_{\theta_0}(P))
		\leq q_{\max\{C,\rho\}}(P)\leq q_{C\rho}(P).
		\]
		The transpose is therefore continuous and bounded
		for the von Neumann bornology of the completed
		operator algebra. By density of the finite-order
		operators and continuity of multiplication, we obtain
		a bounded algebra homomorphism
		\[
		\mathrm{ts}_{\theta_0}\colon
		\Dcap_{X_0}(U_0)^{\mathrm{op}}
		\longrightarrow
		\Dcap_{X_0}(U_0),
		\]
		since for the product in the opposite algebra we have
		\[
		\mathrm{ts}_{\theta_0}(P\cdot_{\rm op}Q)
		=\mathrm{ts}_{\theta_0}(QP)
		=\mathrm{ts}_{\theta_0}(P)\mathrm{ts}_{\theta_0}(Q).
		\]
		Applying the transpose twice fixes functions and coordinate
		derivations, hence also the completed algebra by continuity.
		This is the local transpose underlying the
		side-changing construction of
		\cite[Proposition~6.10 and Theorem~6.11]{BodeSixOps}.
		
		Let us now return to the decomposition of $\mathcal T_Y$.
		By pulling back functions and lifting vector fields
		along the corresponding factor directions, we obtain
		morphisms of sheaves of finite-order differential
		operator algebras
		\[
		p_a^{-1}\mathcal D_{X_a}
		\longrightarrow\mathcal D_Y,
		\qquad a=0,2.
		\]
		On product coordinate affinoids these morphisms send
		the coefficients to their pullbacks and retain the
		coordinate derivations in the corresponding factor.
		More precisely, if $U_a\subset X_a$ are coordinate
		affinoids and
		\[
		P=\sum_\alpha a_\alpha\partial_a^\alpha
		\in\Dcap_{X_a}(U_a),
		\]
		then the corresponding operator on $U_0\times U_2$
		is given by
		\[
		\mathrm{inc}_a(P)
		=
		\sum_\alpha p_a^*(a_\alpha)\partial_a^\alpha.
		\]
		By boundedness of the pullback on coefficients, there
		exists a constant $C_a>0$ such that
		\begin{align*}
			q_\rho^Y(\mathrm{inc}_a(P))
			&=
			\sup_\alpha
			\|p_a^*(a_\alpha)\|\rho^{|\alpha|}\\
			&\leq
			C_a\sup_\alpha\|a_\alpha\|\rho^{|\alpha|}\\
			&=
			C_a q_\rho^{X_a}(P).
		\end{align*}
		The morphisms on finite-order differential operators
		therefore extend to bounded morphisms
		\[
		\mathrm{inc}_a\colon
		p_a^{-1}\Dcap_{X_a}
		\longrightarrow\Dcap_Y,
		\qquad a=0,2.
		\]
		For a coordinate affinoid $U_a$ we cover $p_a^{-1}U_a$ by its products with
		coordinate affinoids of the other factor, with $U_a$ in the
		$a$th factor.
		The maps to the sections of $\Dcap_Y$ on these products agree on
		overlaps. Indeed, on an affinoid subdomain of an overlap the
		two restrictions agree on finite-order operators. Both are
		continuous in the operator on $U_a$, so they agree on its
		completion. The sheaf equalizer gives a bounded map
		\[
		 \Dcap_{X_a}(U_a)\longrightarrow
		 \Dcap_Y(p_a^{-1}U_a).
		\]
		The same argument after restriction in $U_a$ gives a morphism
		$\Dcap_{X_a}\to p_{a,*}\Dcap_Y$, hence $\mathrm{inc}_a$ by
		adjunction.

		Since functions and vector fields pulled back from
		different factors commute, the images of the two
		finite-order operator algebras commute in
		$\mathcal D_Y$. Passing to the completions, we obtain
		\[
		[\mathrm{inc}_0(P),\mathrm{inc}_2(R)]=0
		\]
		for local sections $P$ of $p_0^{-1}\Dcap_{X_0}$
		and $R$ of $p_2^{-1}\Dcap_{X_2}$.
		
		We may now use the local transpose to endow $S(N)$
		with the desired endpoint actions. In the trivialization
		determined by $\theta_0$, we put
		\begin{align*}
			(\theta_0\otimes m)\cdot P
			&=
			\theta_0\otimes
			\mathrm{inc}_0
			\bigl(\mathrm{ts}_{\theta_0}(P)\bigr)m,\\
			R\cdot(\theta_0\otimes m)
			&=
			\theta_0\otimes\mathrm{inc}_2(R)m.
		\end{align*}
		These actions are obtained by restriction of the
		$\Dcap_Y$-action along the bounded algebra morphisms
		$\mathrm{inc}_0\mathrm{ts}_{\theta_0}$ and
		$\mathrm{inc}_2$, respectively. In particular, their
		commutation follows from
		\begin{align*}
			R\cdot((\theta_0\otimes m)\cdot P)
			&=
			\theta_0\otimes
			\mathrm{inc}_2(R)
			\mathrm{inc}_0
			\bigl(\mathrm{ts}_{\theta_0}(P)\bigr)m\\
			&=
			\theta_0\otimes
			\mathrm{inc}_0
			\bigl(\mathrm{ts}_{\theta_0}(P)\bigr)
			\mathrm{inc}_2(R)m\\
			&=
			(R\cdot(\theta_0\otimes m))\cdot P.
		\end{align*}
		
		It remains to see how these actions behave under a
		change of trivialization of $\omega_{X_0}$. Suppose
		that $\theta'_0=g\theta_0$ on an overlap, where $g$
		is an invertible analytic function on the source.
		Applying $\mathcal L_v$ to $\theta'_0$, we find
		\begin{align*}
			\mathcal L_v\theta'_0
			&=
			v(g)\theta_0+g\mathcal L_v\theta_0\\
			&=
			\bigl(g^{-1}v(g)+\delta_v\bigr)\theta'_0.
		\end{align*}
		Hence
		\begin{align*}
			\mathrm{ts}_{\theta'_0}(v)
			&=
			-v-\delta_v-g^{-1}v(g)\\
			&=
			g^{-1}(-v-\delta_v)g\\
			&=
			g^{-1}\mathrm{ts}_{\theta_0}(v)g.
		\end{align*}
		The same identity holds for functions and, since
		both transposes reverse the order of multiplication, for all
		finite-order differential operators. By boundedness
		of multiplication by $g$ and $g^{-1}$ on affinoid
		overlaps, we deduce that
		\[
		\mathrm{ts}_{\theta'_0}(P)
		=
		g^{-1}\mathrm{ts}_{\theta_0}(P)g
		\]
		for every completed differential operator $P$.
		
		Writing a local representative of $S(N)$ as
		$\theta_0\otimes m=\theta'_0\otimes g^{-1}m$,
		we obtain
		\begin{align*}
			(\theta'_0\otimes g^{-1}m)\cdot P
			&=
			g\theta_0\otimes
			\mathrm{inc}_0
			\bigl(g^{-1}\mathrm{ts}_{\theta_0}(P)g\bigr)
			g^{-1}m\\
			&=
			g\theta_0\otimes
			g^{-1}\mathrm{inc}_0
			\bigl(\mathrm{ts}_{\theta_0}(P)\bigr)m\\
			&=
			\theta_0\otimes
			\mathrm{inc}_0
			\bigl(\mathrm{ts}_{\theta_0}(P)\bigr)m\\
			&=
			(\theta_0\otimes m)\cdot P.
		\end{align*}
		On the other hand, since $g$ is pulled back from
		$X_0$, multiplication by $g$ commutes with the
		operators coming from $X_2$. Thus
		\begin{align*}
			R\cdot(\theta'_0\otimes g^{-1}m)
			&=
			g\theta_0\otimes
			\mathrm{inc}_2(R)(g^{-1}m)\\
			&=
			\theta_0\otimes\mathrm{inc}_2(R)m\\
			&=
			R\cdot(\theta_0\otimes m).
		\end{align*}
		Both actions are therefore compatible with the
		transition morphisms of $p_0^*\omega_{X_0}$ and
		descend to the sheaf $S(N)$ on $Y$.
		
		We have thus far described the actions in local
		trivializations of $p_0^*\omega_{X_0}$. Since the
		algebra morphisms and the transition morphisms used
		in their construction are bounded, the preceding
		formulas are identities of action morphisms in
		$\operatorname{Shv}(Y,\operatorname{LH}(\mathcal E))$.
		Let us write out the right action on an open $V$ where
		$\theta_0$ trivializes $p_0^*\omega_{X_0}$. We obtain
		\[
		\begin{aligned}
		S(N)|_V\widetilde\otimes_K p_0^{-1}\Dcap_{X_0}|_V
		&\simeq N|_V\widetilde\otimes_K p_0^{-1}\Dcap_{X_0}|_V\\
		&\xrightarrow{\ \mathrm{sw}\ }
		p_0^{-1}\Dcap_{X_0}|_V\widetilde\otimes_K N|_V\\
		&\xrightarrow{\ \mathrm{inc}_0\mathrm{ts}_{\theta_0}\otimes1\ }
		\Dcap_Y|_V\widetilde\otimes_K N|_V
		\longrightarrow N|_V\simeq S(N)|_V,
		\end{aligned}
		\]
		where the outer isomorphisms are given by $\theta_0$ and the last
		arrow is the action.  The left action is the same composite with
		$\mathrm{inc}_2$ and without the symmetry $\mathrm{sw}$.  The
		identities above are identities between such composites.
		Consequently, the construction applies to every
		object of $\mathcal A_Y$.
		
		Denote by $\mathcal B_{02}$ the category of sheaves
		in $\operatorname{LH}(\mathcal E)$ on $Y$ endowed
		with commuting left $p_2^{-1}\Dcap_{X_2}$- and
		right $p_0^{-1}\Dcap_{X_0}$-actions. To each object
		$N\in\mathcal A_Y$ we have associated an object
		\[
		S(N)=
		p_0^*\omega_{X_0}
		\widetilde\otimes_{\mathcal O_Y}N
		\in\mathcal B_{02}.
		\]
		Given a morphism $h\colon N\to N'$ in $\mathcal A_Y$,
		we consider the morphism
		\[
		S(h):=
		\operatorname{id}_{p_0^*\omega_{X_0}}
		\widetilde\otimes h.
		\]
		Since $h$ commutes with the $\Dcap_Y$-action,
		it follows from the local descriptions of the
		endpoint actions that
		\begin{align*}
			S(h)((\theta_0\otimes m)\cdot P)
			&=
			\theta_0\otimes
			h\bigl(\mathrm{inc}_0
			(\mathrm{ts}_{\theta_0}(P))m\bigr)\\
			&=
			\theta_0\otimes
			\mathrm{inc}_0
			(\mathrm{ts}_{\theta_0}(P))h(m)\\
			&=
			S(h)(\theta_0\otimes m)\cdot P,
		\end{align*}
		and, since $h$ commutes with $\mathrm{inc}_2(R)$,
		\[
		S(h)(R\cdot(\theta_0\otimes m))
		=\theta_0\otimes h(\mathrm{inc}_2(R)m)
		=\theta_0\otimes\mathrm{inc}_2(R)h(m)
		=
		R\cdot S(h)(\theta_0\otimes m).
		\]
		We therefore obtain an additive functor
		\[
		S\colon\mathcal A_Y\longrightarrow\mathcal B_{02}.
		\]
		
		In order to extend this functor to the ambient
		derived category, let us consider a short exact
		sequence
		\[
		0\longrightarrow N'
		\longrightarrow N
		\longrightarrow N''
		\longrightarrow0
		\]
		in $\mathcal A_Y$. Since $p_0^*\omega_{X_0}$ is
		an invertible $\mathcal O_Y$-module, we may choose
		an admissible covering $(V_\lambda)_\lambda$ of $Y$
		on which it is trivial. On each member of this
		covering, the sequence
		\[
		0\longrightarrow S(N')|_{V_\lambda}
		\longrightarrow S(N)|_{V_\lambda}
		\longrightarrow S(N'')|_{V_\lambda}
		\longrightarrow0
		\]
		identifies, after forgetting the endpoint actions,
		with the restriction of the original sequence of
		underlying sheaves. It is therefore exact.
		For a morphism of bimodules the two actions restrict to
		the kernel by its universal property and descend to the
		cokernel by right exactness of the tensor product in each
		variable. Their commutation follows by the kernel inclusion
		and the cokernel projection, respectively. Thus the forgetful
		functor from $\mathcal B_{02}$ creates kernels and cokernels.
		Exactness is local on the underlying sheaves, so $S$ is exact.
		
		Now let $N^\bullet$ be a complex in $\mathcal A_Y$.
		Applying $S$ to the exact sequences
		\[
		0\longrightarrow Z^i(N^\bullet)
		\longrightarrow N^i
		\longrightarrow B^{i+1}(N^\bullet)
		\longrightarrow0
		\]
		and
		\[
		0\longrightarrow B^i(N^\bullet)
		\longrightarrow Z^i(N^\bullet)
		\longrightarrow H^i(N^\bullet)
		\longrightarrow0,
		\]
		we obtain
		\begin{align*}
			Z^i(S(N^\bullet))
			&\simeq S(Z^i(N^\bullet)),\\
			B^i(S(N^\bullet))
			&\simeq S(B^i(N^\bullet)),
		\end{align*}
		and hence a natural isomorphism
		\[
		H^i(S(N^\bullet))
		\simeq S(H^i(N^\bullet)),
		\qquad i\in\mathbb Z.
		\]
		In particular, if $h\colon N^\bullet\to M^\bullet$
		is a quasi-isomorphism, then so is $S(h)$.
		By passing to the localization of the homotopy
		categories with respect to quasi-isomorphisms,
		we obtain the functor
		\[
		\operatorname{SC}_0\colon
		\mathscr D_{\rm amb}(Y)
		=D(\mathcal A_Y)
		\longrightarrow D(\mathcal B_{02}).
		\]
		Since the degreewise construction commutes with
		shifts and mapping cones, the resulting functor
		is exact as a functor of triangulated categories.
		Moreover, the preceding cohomology calculation
		holds for every $i\in\mathbb Z$, without any
		boundedness assumption on the complexes involved.
		
		Thus, for an arbitrary analytic kernel
		$Q\in\mathscr D_{\rm amb}(Y)$, choosing a complex
		$N^\bullet$ representing $Q$ gives
		\[
		\operatorname{SC}_0(Q)
		=
		\left[
		p_0^*\omega_{X_0}
		\widetilde\otimes_{\mathcal O_Y}N^\bullet
		\right]
		\in D(\mathcal B_{02}),
		\]
		independently, up to canonical isomorphism, of
		the chosen representative. The two endpoint
		actions and their functoriality are inherited
		from the corresponding construction on
		$\mathcal A_Y$.
	\end{proof}
	
	\subsection{Flag varieties and gallery geometry}
	\label{subsec:flag-galleries}
	Let $G,B,T,X$ and $W$ be as in the introduction.  From now on we
	will denote by $S$ the set of simple reflections in $W$ and put
	$n=\dim X$.  Recall that the Artin braid group $\Braid$ has a generator
	$\mathsf b_s$ for every $s\in S$.  For $s\ne t$ the defining relation
	equates the two alternating products of $\mathsf b_s$ and
	$\mathsf b_t$ of length equal to the order of $st$. In other words,
	\[
	\Braid=
	\left\langle
	\mathsf b_s,\ s\in S
	\ \middle|\
	\underbrace{\mathsf b_s\mathsf b_t\mathsf b_s
		\cdots}_{m_{st}\text{ factors}}
	=
	\underbrace{\mathsf b_t\mathsf b_s\mathsf b_t
		\cdots}_{m_{st}\text{ factors}},
	\quad s,t\in S,\ s\ne t
	\right\rangle.
	\]
	For $s\in S$ let $\alpha_s$ be the corresponding simple root relative to $B$,
	let $P_s\supset B$ be the parabolic subgroup of type $s$, whose roots
	are the positive roots and $-\alpha_s$, and let $X_s=(G/P_s)^{\rm rig}$ be the partial rigid analytic flag variety associated with $s$.
	Write $Z_s=X\times_{X_s}X$, with closed inclusion
	$i_s:Z_s\hookrightarrow X^2$ and diagonal section
	$\delta_s:X\hookrightarrow Z_s$.
	
	Given a word $\mathbf s=(s_1,\ldots,s_r)$ in $S$,
	we consider the iterated fibre product
	\[
	E_{\mathbf s}
	=Z_{s_1}\times_X\cdots\times_X Z_{s_r},
	\]
	where we identify the second projection of each factor
	with the first projection of the next. We may thus regard
	a point of $E_{\mathbf s}$ as a gallery $(x_0,\ldots,x_r)$
	of flags satisfying $(x_{j-1},x_j)\in Z_{s_j}$ for
	$j=1,\ldots,r$. By retaining the initial and final flags
	of such a gallery, we obtain the endpoint map
	\[
	\beta_{\mathbf s}\colon E_{\mathbf s}\longrightarrow X^2,
	\qquad
	(x_0,\ldots,x_r)\longmapsto(x_0,x_r).
	\]
	For the empty word $\varnothing$, we put
	$E_{\varnothing}=X$ and $\beta_{\varnothing}=\Delta$.
	
	Since each $Z_{s_j}$ contains the diagonal of $X^2$,
	two consecutive flags of a gallery may coincide. If we
	denote by
	\[
	D'_j=\{(x_0,\ldots,x_r)\in E_{\mathbf s}
	\mid x_{j-1}=x_j\}
	\]
	the divisor corresponding to a stationary step at
	position $j$, then the galleries in which no two
	consecutive flags coincide form the open subspace
	\[
	U_{\mathbf s}
	:=E_{\mathbf s}\setminus\bigcup_{j=1}^r D'_j.
	\]
	
	In order to describe the relative position of the
	endpoints of a gallery, let us recall the decomposition
	of $X^2$ into Bruhat orbits. Since $T$ is split, for
	each $w\in W$ we may choose a representative
	$\dot w\in N_G(T)(K)$. We denote by $O_w$ the
	analytification of the orbit $G\cdot(B,\dot wB)$
	under the diagonal action of $G$ on $(G/B)^2$.
	As $T\subset B$, replacing $\dot w$ by another
	representative leaves the coset $\dot wB$ unchanged.
	We thus obtain the Bruhat orbit of relative position
	$w$, whose inclusion we denote by
	\[
	\jmath_w\colon O_w\hookrightarrow X^2.
	\]
	
	\begin{lemma}[Smooth galleries and boundary intersections]
		\label{lem:gallery-geometry}
		Let $s\in S$ and let $\mathbf s=(s_1,\ldots,s_r)$ be a word.
		\begin{enumerate}
			\item[(i)] There is a cocharacter $y_s$ of $T$ with
			$\langle\alpha_s,y_s\rangle=0$ and
			$\langle\alpha,y_s\rangle>0$ for every other simple root
			$\alpha$.  For every such $y_s$ one has $s(y_s)=y_s$
			and $P_s=P(y_s)$, and the centralizer
			$L_s=C_G(y_s(\mathbb G_m))$ is split reductive of semisimple
			rank one and contained in $P_s$.  Moreover $P_s/B\simeq\mathbb P^1_K$,
			and the map $X\to X_s$ is an analytically locally trivial
			$\mathbb P^1$-bundle.
			\item[(ii)] If $r\geq1$ and $\mathbf s'=(s_1,\ldots,s_{r-1})$, the map
			$E_{\mathbf s}\to E_{\mathbf s'}$ that forgets $x_r$ is the base change
			of the first endpoint of $Z_{s_r}$ along the last endpoint of
			$E_{\mathbf s'}$.  It is a projective $\mathbb P^1$-bundle.
			\item[(iii)] Each endpoint of $E_{\mathbf s}$ is smooth projective of relative
			dimension $r$, and $E_{\mathbf s}$ is smooth of dimension $n+r$.
			\item[(iv)] For each step $j$, the divisor $D'_j$ is the pullback of
			$\delta_{s_j}$ along the $j$th projection $E_{\mathbf s}\to Z_{s_j}$,
			and $D'_j\simeq E_{\mathbf s\smallsetminus j}$.  The divisors $D'_j$
			have simple normal crossings.  For every subset $J$ of steps,
			$\bigcap_{j\in J}D'_j\simeq E_{\mathbf s\smallsetminus J}$, and this
			intersection has codimension $|J|$.
			\item[(v)] Assertions (i)--(iv) hold for the $K$-schemes $G/B$, $G/P_s$,
			$Z_s$ and $E_{\mathbf s}$ and the $K$-morphisms whose rigid
			analytifications are the spaces and maps above, with ``analytically
			locally trivial'' replaced by ``Zariski locally trivial''.
		\end{enumerate}
	\end{lemma}
	\begin{proof}
		We remark for the reader that the fibre over the flag $B$ of the map
		$E_{\mathbf s}\to X$, $(x_0,\ldots,x_r)\mapsto x_0$, is the
		Bott--Samelson variety of $\mathbf s$. For complete flags in a
		complex vector space, compare
		\cite[Propositions~2.2.1 and~2.2.6]{BrionLectures} for the successive
		bundles, their boundary and the open cell in the reduced case.
		Here we keep track of the field $K$ and allow the initial flag to vary.
		We prove (i)--(iv) for the $K$-schemes, which is (v), and analytify at
		the end of each step.
		
		\emph{(i).} Let us choose a cocharacter $y_s$ of $T$ with
		$\langle\alpha_s,y_s\rangle=0$ and
		$\langle\alpha,y_s\rangle>0$ for every other simple root;
		such a cocharacter exists, since the simple roots are linearly
		independent in $X^*(T)\otimes\mathbb Q$: a linear form on this space,
		that is an element of $X_*(T)\otimes\mathbb Q$, taking the value $0$
		on $\alpha_s$ and $1$ on the other simple roots has a positive integer
		multiple in $X_*(T)$; and
		$y_s=0$ is allowed in semisimple rank one.  As
		$\langle\alpha_s,y_s\rangle=0$, we have
		$s(y_s)=y_s-\langle\alpha_s,y_s\rangle\alpha_s^\vee=y_s$.
		The root-space description gives $P(y_s)=P_s$, generated by $T$ and
		the root subgroups $U_\alpha$ with $\langle\alpha,y_s\rangle\ge0$, and
		$U(-y_s)=U_s^-$, the unipotent radical of the parabolic opposite to
		$P_s$ containing $T$, generated by the $U_\alpha$ with
		$\langle\alpha,y_s\rangle<0$.
		The multiplication map $U(-y_s)\times P(y_s)\to G$ is the big-cell
		open immersion \cite[Theorem~13.33(d)]{MilneGroups2022}.
		This gives us the trivialization
		\[
		U_s^-\times P_s/B\xrightarrow{\sim}
		p_s^{-1}(U_s^-P_s/P_s),\qquad(u,pB)\longmapsto upB,
		\]
		where $p_s:G/B\to G/P_s$.
		By the root-space description we know that
		$L_s=C_G(y_s(\mathbb G_m))$ is split reductive of semisimple
		rank one and is a Levi subgroup of $P_s$. Therefore the decomposition $P_s=R_u(P_s)\rtimes L_s$, with
		$R_u(P_s)\subset B$, gives
		$P_s/B\simeq L_s/(L_s\cap B)\simeq\mathbb P^1_K$
		\cite[Theorem~13.33(b,c), Corollary~17.59, Proposition~17.60,
		and Theorem~20.22]{MilneGroups2022}. Let us now show that the translates
		$\dot wU_s^-P_s/P_s$, with $w\in W$, cover $G/P_s$.
		Since $T$ normalizes $U_s^-$ and each $\dot w$ normalizes
		$T$, these open subsets are $T$-stable, and so is their
		closed complement. If the latter were nonempty, then,
		by applying the fixed-point theorem for connected
		solvable groups acting on complete varieties
		\cite[Corollary~17.3]{MilneGroups2022} after extending
		scalars to $\overline K$, we would obtain a $T$-fixed
		point in this complement. On the other hand, every
		$T$-fixed point of $G/P_s$ is of the form $\dot wP_s$,
		with $w\in W$. Indeed, if $gP_s$ is fixed by $T$, then
		$g^{-1}Tg\subset P_s$. As the maximal tori of $P_s$ are
		conjugate, we have $g^{-1}Tg=pTp^{-1}$ for some $p\in P_s$.
		Thus $gp\in N_G(T)(\overline K)$. As $T$ is split, the Weyl group
		scheme $N_G(T)/T$ is constant, so
		$N_G(T)(\overline K)=\bigsqcup_{w\in W}\dot wT(\overline K)$ and
		$gP_s=gpP_s=\dot wP_s$ for some $w\in W$. Each point $\dot wP_s$ belongs
		to the corresponding open subset $\dot wU_s^-P_s/P_s$.
		We thus obtain the desired covering
		\[
		G/P_s=\bigcup_{w\in W}\dot wU_s^-P_s/P_s.
		\]
		By translating the trivialization constructed above
		along each $\dot w$, we obtain a Zariski local
		trivialization of $G/B\to G/P_s$ over this covering.
		Passing to the associated rigid analytic spaces,
		we conclude that $X\to X_s$ is an analytically locally trivial
		$\mathbb P^1$-bundle.
		
		\emph{(ii) and (iii).} Put $\mathbf s'=(s_1,\ldots,s_{r-1})$
		and consider the Cartesian diagram
		\[
		\begin{tikzcd}
			E_{\mathbf s}
			\arrow[r]\arrow[d]
			& Z_{s_r}\arrow[d,"p_0"]\\
			E_{\mathbf s'}
			\arrow[r,"b_{\mathbf s'}"']
			& X,
		\end{tikzcd}
		\]
		where $b_{\mathbf s'}$ denotes the last endpoint map of
		$E_{\mathbf s'}$. Since $Z_{s_r}=X\times_{X_{s_r}}X$,
		its first projection $p_0$ is itself obtained by base
		change from $X\to X_{s_r}$. It follows from (i) that
		$p_0$, and hence $E_{\mathbf s}\to E_{\mathbf s'}$,
		is a projective $\mathbb P^1$-bundle, which proves (ii).
		
		By successively forgetting the last flag of a gallery,
		we obtain a sequence of projective $\mathbb P^1$-bundles
		\[
		E_{\mathbf s}
		\longrightarrow E_{(s_1,\ldots,s_{r-1})}
		\longrightarrow\cdots
		\longrightarrow E_{(s_1)}
		\longrightarrow E_{\varnothing}=X,
		\]
		whose composite is the first endpoint map
		$a_{\mathbf s}\colon E_{\mathbf s}\to X$. We deduce
		that $a_{\mathbf s}$ is smooth and projective of
		relative dimension $r$, so that
		\[
		\dim E_{\mathbf s}=\dim X+r=n+r.
		\]
		To obtain the corresponding assertion for the last
		endpoint map, let us consider the reversed word
		$\mathbf s^{\mathrm{rev}}=(s_r,\ldots,s_1)$. Since
		each $Z_s$ is invariant under the transposition of
		the two factors of $X^2$, reversing the flags defines
		an isomorphism
		\[
		\iota_{\mathbf s}\colon E_{\mathbf s}
		\xrightarrow{\sim}E_{\mathbf s^{\mathrm{rev}}},
		\qquad
		(x_0,\ldots,x_r)\longmapsto(x_r,\ldots,x_0).
		\]
		As
		$b_{\mathbf s}=a_{\mathbf s^{\mathrm{rev}}}
		\circ\iota_{\mathbf s}$, the last endpoint map is
		also smooth and projective of relative dimension $r$.
		This proves (iii).
		
		\emph{(iv).} Let us first examine the divisor corresponding
		to a stationary step at a fixed position $j$. Writing
		$\mathbf s=(\mathbf a,s_j,\mathbf b)$, we obtain the
		Cartesian diagram
		\[
		\begin{tikzcd}
			E_{\mathbf s}
			\arrow[r,"\operatorname{pr}_j"]
			\arrow[d]
			& Z_{s_j}
			\arrow[d,hookrightarrow]\\
			E_{\mathbf a}\times E_{\mathbf b}
			\arrow[r,"b_{\mathbf a}\times a_{\mathbf b}"']
			& X\times X,
		\end{tikzcd}
		\]
		where the left vertical arrow forgets the middle factor
		$Z_{s_j}$. By (iii), both $b_{\mathbf a}$ and
		$a_{\mathbf b}$ are smooth, and hence so is their
		product. It follows by base change that
		$\operatorname{pr}_j$ is smooth.
		
		Recall that the stationary-step condition at position
		$j$ is given by $x_{j-1}=x_j$. We may therefore regard
		$D'_j$ as the scheme-theoretic inverse image of the
		diagonal section $\delta_{s_j}\colon X\hookrightarrow Z_{s_j}$.
		Since both endpoint maps of $Z_{s_j}$ restrict to the
		identity along $\delta_{s_j}$, we obtain
		\begin{align*}
			D'_j
			&\simeq E_{\mathbf a}\times_X X\times_XE_{\mathbf b}\\
			&\simeq E_{\mathbf a}\times_XE_{\mathbf b}\\
			&=E_{\mathbf s\smallsetminus j}.
		\end{align*}
		Under this identification, the inclusion of $D'_j$ into
		$E_{\mathbf s}$ is given by
		\[
		(x_0,\ldots,x_{r-1})
		\longmapsto
		(x_0,\ldots,x_{j-1},x_{j-1},x_j,\ldots,x_{r-1}).
		\]
		In particular, by (iii), $D'_j$ is smooth of dimension
		$n+r-1$.
		
		To examine the intersections of these divisors, we observe
		that deleting a stationary step at position $j$ preserves
		the stationary-step equations at positions $i<j$, whereas
		those at positions $i>j$ become the corresponding
		equations at position $i-1$ in the shorter word. More
		precisely, under the preceding identification, for
		$i\ne j$ we have
		\[
		D'_i\cap D'_j
		\simeq
		\begin{cases}
			D'_i(\mathbf s\smallsetminus j), & i<j,\\
			D'_{i-1}(\mathbf s\smallsetminus j), & i>j.
		\end{cases}
		\]
		By successively deleting the stationary steps indexed
		by a subset $J\subseteq\{1,\ldots,r\}$, we obtain the
		scheme-theoretic identification
		\[
		\bigcap_{j\in J}D'_j
		\simeq E_{\mathbf s\smallsetminus J}.
		\]
		The previous argument applies equally when $J$ contains consecutive
		indices, since each deletion identifies precisely the two
		flags involved in the corresponding stationary step.
		Applying (iii) to the word $\mathbf s\smallsetminus J$,
		we deduce that
		\begin{align*}
			\dim\bigcap_{j\in J}D'_j
			&=n+r-|J|,\\
			\operatorname{codim}_{E_{\mathbf s}}
			\bigcap_{j\in J}D'_j
			&=|J|.
		\end{align*}
		Thus every scheme-theoretic intersection of the divisors
		$D'_j$ is smooth of the expected codimension.
		
		Let us now see how these identifications give the local
		normal-crossing equations. Working on the algebraic
		gallery variety before analytification, let $x$ be a
		point and denote by $J_x$ the set of indices $j$ for
		which $x\in D'_j$. For each $j\in J_x$, we choose a local
		equation $f_j$ of $D'_j$ at $x$. Since the
		scheme-theoretic intersection
		\[
		\bigcap_{j\in J_x}D'_j
		\]
		is smooth of codimension $|J_x|$, the quotient
		\[
		\mathcal O_{E_{\mathbf s},x}/
		(f_j\mid j\in J_x)
		\]
		is a regular local ring of dimension
		$\dim\mathcal O_{E_{\mathbf s},x}-|J_x|$.
		Writing $\mathfrak m_x$ for the maximal ideal of
		$\mathcal O_{E_{\mathbf s},x}$, we see that the classes
		\[
		f_j+\mathfrak m_x^2,
		\qquad j\in J_x,
		\]
		are linearly independent in
		$\mathfrak m_x/\mathfrak m_x^2$.  Indeed, by
		\cite[Tag~00NR]{Stacks} the ideal
		$I=(f_j\mid j\in J_x)$ is generated by part $x_1,\ldots,x_c$ of a
		regular system of parameters, and
		$c=\dim\mathcal O_{E_{\mathbf s},x}-\dim(\mathcal O_{E_{\mathbf s},x}/I)=|J_x|$.
		The image of $I$ in $\mathfrak m_x/\mathfrak m_x^2$ is spanned by the
		classes of $x_1,\ldots,x_c$, so it has dimension $c$.  It is also
		spanned by the $|J_x|=c$ classes of the $f_j$, which are therefore
		linearly independent.  We may therefore
		complete the family $(f_j)_{j\in J_x}$ to a regular
		system of parameters of $\mathcal O_{E_{\mathbf s},x}$, which
		proves that the reduced divisor
		\[
		D'=\bigcup_{j=1}^rD'_j
		\]
		has simple normal crossings.
		
		Finally, passing to the associated rigid analytic spaces,
		the smooth intersections and their local defining equations
		are preserved under analytification, including those points
		whose residue fields are proper extensions of $K$;
		see \cite[Lemma~5.1.2 and Theorem~5.2.1]{ConradAnalytification}.
	\end{proof}
	
    The algebraic identification of the endpoints of a reduced gallery
    occurs in Digne, Michel and Rouquier
    \cite[Proposition~2.2.16(iii), arXiv version]{DigneMichelRouquier}.
    We give the coordinate argument over $K$ before passing to rigid
    analytic spaces.

	\begin{lemma}[Open galleries of reduced words]
		\label{lem:open-gallery-orbit}
		Let $\mathbf s=(s_1,\ldots,s_r)$ be a reduced expression of $w\neq1$,
		and let $v:U_{\mathbf s}\to E_{\mathbf s}$ be the inclusion.  The endpoint
		map $\beta=\beta_{\mathbf s}$ restricts to an isomorphism
		$\beta^\circ:U_{\mathbf s}\to O_w$ with $\beta v=\jmath_w\beta^\circ$.
	\end{lemma}
	\begin{proof}
		We shall recover the intermediate flags from the two endpoints.
		For this purpose we first fix the initial flag $B$ and give
		coordinates for each successive choice of a flag.  Reducedness
		enters when we ask whether the last flag determines all these
		coordinates.
		
		In this proof we work over $K$ with the algebraic
		flag variety $X=G/B$ and with the $K$-schemes and
		$K$-morphisms of Lemma~\ref{lem:gallery-geometry}(v),
		retaining the notation of the statement. For each
		$s\in S$, we denote by $p_s\colon X\to G/P_s$ the
		canonical projection and, for each root $\gamma$,
		by $U_\gamma$ the corresponding root subgroup of $G$.
		
		Suppose first that the gallery has just one step $s$.  The next
		flag belongs to the fibre of $p_s$ over $p_s(B)$ and must differ
		from $B$.  We claim that it can be written uniquely as $c\dot sB$
		with $c\in U_{\alpha_s}$, and that this gives coordinates over $K$.
		Indeed, the Levi decomposition used in
		Lemma~\ref{lem:gallery-geometry}(i) identifies $P_s/B$ with
		$L_s/(L_s\cap B)$.  Since $s(y_s)=y_s$, our representative $\dot s$
		belongs to $C_G(y_s(\mathbb G_m))=L_s$. Since the Weyl group of $L_s$ is $\{1,s\}$ and
		$\alpha_s$ is its only positive root, the subgroup
		$U^s$ introduced in \cite[Definition~21.76]{MilneGroups2022}
		is precisely $U_{\alpha_s}$, as follows from
		\cite[Proposition~21.77]{MilneGroups2022}.
		By applying the Bruhat decomposition of
		\cite[Theorem~21.80(a)]{MilneGroups2022} to $L_s$,
		we obtain a decomposition of $P_s/B$ into two cells,
		one consisting of the point $B$ and the other being
		its open complement. Endowing the latter with its
		reduced scheme structure, we obtain from
		\cite[Proposition~21.79(b)]{MilneGroups2022}
		the isomorphism of schemes
		\[
		U_{\alpha_s}\xrightarrow{\sim}(P_s/B)\setminus\{B\},
		\qquad c\longmapsto c\dot sB.
		\]
		
		To apply this description repeatedly we need a representative
		in $G$ of the flag at which each new step starts.  Put
		\[
		\mathsf Y_j=\prod_{a=1}^j U_{\alpha_{s_a}},\qquad
		h_j(c)=c_1\dot s_1\cdots c_j\dot s_j,
		\]
		with $\mathsf Y_0=\operatorname{Spec}K$ and $h_0=1$.  We let $F_j$
		denote the scheme of open galleries of type $(s_1,\ldots,s_j)$
		starting at $B$.  For $j=0$ we have $F_0=\mathsf Y_0$.  Let us assume that
		we have identified $F_{j-1}$ with $\mathsf Y_{j-1}$ and its last
		flag with $h_{j-1}(c)B$.  By Lemma~\ref{lem:gallery-geometry}(ii),
		\[
		F_j=F_{j-1}\times_X(Z_{s_j}\setminus\delta_{s_j}(X)),
		\]
		where we use this last flag and the first projection of $Z_{s_j}$.
		To describe the possible choices of the last flag $x_j$,
		we use the action of $h_{j-1}(c)^{-1}$ to bring the
		preceding flag $h_{j-1}(c)B$ to $B$. More precisely,
		we consider the automorphism of $\mathsf Y_{j-1}\times X$
		given by
		\[
		(c,x_j)\longmapsto(c,x'),
		\qquad x'=h_{j-1}(c)^{-1}x_j,
		\]
		whose inverse sends $(c,x')$ to $(c,h_{j-1}(c)x')$.
		By equivariance of $p_{s_j}$, we have
		\begin{align*}
			p_{s_j}(x_j)=p_{s_j}(h_{j-1}(c)B)
			&\iff p_{s_j}(x')=p_{s_j}(B),\\
			x_j\ne h_{j-1}(c)B
			&\iff x'\ne B.
		\end{align*}
		Since the fibre of $p_{s_j}$ over $p_{s_j}(B)$ is
		$P_{s_j}/B$, the above automorphism identifies the
		closed incidence scheme with
		$\mathsf Y_{j-1}\times P_{s_j}/B$. By removing the
		constant section corresponding to $B$, we obtain
		\[
		F_j\simeq
		\mathsf Y_{j-1}\times
		\bigl((P_{s_j}/B)\setminus\{B\}\bigr).
		\]
		We may now use the parametrization of the open cell
		established above to write $x'=c_j\dot s_jB$, with
		$c_j\in U_{\alpha_{s_j}}$. In terms of the representatives
		chosen in Section~\ref{subsec:flag-galleries}, the last
		flag of the resulting gallery is therefore
		\[
		x_j=h_{j-1}(c)x'
		=h_{j-1}(c)c_j\dot s_jB
		=h_j(c)B.
		\]
		We thus obtain the isomorphism
		\[
		F_j\simeq
		\mathsf Y_{j-1}\times U_{\alpha_{s_j}}
		=\mathsf Y_j.
		\]
		Starting with the flag $B$ and applying this construction
		successively for $j=1,\ldots,r$, we obtain the desired
		parametrization
		\[
		\mathrm{par}\colon
		\mathsf Y_r\xrightarrow{\sim}U_{\mathbf s,B}:=F_r,
		\qquad
		c\longmapsto(B,h_1(c)B,\ldots,h_r(c)B).
		\]
		
		We can now read the parameters from the last flag.  For the
		successive prefixes put $\dot w_0=1$, $\dot w_j=\dot s_1\cdots\dot s_j$
		and take $\dot w=\dot w_r$.  Moving the representatives to the
		right in $h_j(c)$ replaces $c_j$ by
		\[
		z_j=\dot w_{j-1}c_j\dot w_{j-1}^{-1}
		\in U_{\gamma_j},\qquad
		\gamma_j=s_1\cdots s_{j-1}(\alpha_{s_j}).
		\]
		Indeed, starting with the empty product, we have
		\begin{align*}
			z_1\cdots z_j\dot w_j
			&=(z_1\cdots z_{j-1}\dot w_{j-1})
			(\dot w_{j-1}^{-1}z_j\dot w_{j-1})\dot s_j\\
			&=h_{j-1}(c)c_j\dot s_j=h_j(c).
		\end{align*}
		Each conjugation is an isomorphism of root groups. We denote their
		product by $\mathrm{ad}:(c_j)_j\mapsto(z_j)_j$.
		
		Let us determine the roots which occur in this product.
		For $\tau\in W$ put $N(\tau)=\Phi^+\cap\tau\Phi^-$ and write
		$w_j=s_1\cdots s_j$, with $w_0=1$ in this proof only. With this notation,
		the description of $N(w)$ in terms of the $\gamma_j$ follows
		from \cite[Ch.~VI, \S1, no.~6, Corollary~2 to Proposition~17]{BourbakiLie}
		applied to $w^{-1}=s_r\cdots s_1$. Let us see this directly.
		If $\gamma_i=\pm\gamma_j$ for $i<j$, we obtain
		\[
		 w_{i-1}s_iw_{i-1}^{-1}=w_{j-1}s_jw_{j-1}^{-1}
		\]
		since the two roots give the same reflection. Multiplying on the right by $w_{j-1}$ gives
		$w_j=w_{i-1}s_{i+1}\cdots s_{j-1}$, contrary to
		reducedness. Suppose that $N(w_{j-1})$ consists of the
		first $j-1$ roots. If $\gamma_j$ were negative, then
		$-\gamma_j$ would belong to $N(w_{j-1})$, which we have
		just excluded. Since $s_j$ permutes the positive roots
		other than $\alpha_{s_j}$ by Corollary~1 to the same proposition,
		we have $s_j\Phi^-=(\Phi^-\smallsetminus\{-\alpha_{s_j}\})\cup\{\alpha_{s_j}\}$.
		We apply $w_{j-1}$ and intersect with $\Phi^+$. As $-\gamma_j$ is negative
		and $\gamma_j$ is positive,
		we obtain
		\[
		 N(w_j)=N(w_{j-1})\sqcup\{\gamma_j\}.
		\]
		The union is disjoint because $w_{j-1}^{-1}(\gamma_j)=\alpha_{s_j}$ is positive.
		Starting with $N(1)=\varnothing$ we deduce that the
		$\gamma_j$ are distinct and form
		$\{\gamma\in\Phi^+\mid w^{-1}(\gamma)\in\Phi^-\}$.
		
		To relate these roots to the Bruhat cell associated
		with $w$, we denote by $U=B_u$ the unipotent radical
		of $B$ and by $U^-$ the unipotent radical of the
		opposite Borel subgroup relative to $T$. Consider
		the subgroup
		\[
		U^w:=U\cap\dot wU^-\dot w^{-1}.
		\]
		By \cite[Proposition~21.77]{MilneGroups2022}, the
		weights of $T$ on $\operatorname{Lie}(U^w)$ are
		precisely the roots $\gamma_1,\ldots,\gamma_r$.
		They form the closed subset $\Phi^+\cap w(\Phi^-)$
		of $\Phi$, being the intersection of two closed subsets.
		We may therefore apply
		\cite[Theorem~21.68(c)]{MilneGroups2022} to obtain
		the isomorphism
		\[
		\prod_{j=1}^r U_{\gamma_j}
		\xrightarrow{\sim} U^w,
		\qquad
		(z_1,\ldots,z_r)\longmapsto z_1\cdots z_r.
		\]
		On the other hand, by
		\cite[Theorem~21.80 and Remark~21.74]{MilneGroups2022},
		the Bruhat cell $B\dot wB$ admits the parametrization
		\[
		U^w\times B\xrightarrow{\sim}B\dot wB,
		\qquad
		(u,b)\longmapsto u\dot wb.
		\]
		Combining these two isomorphisms, we obtain
		\[
		\Bigl(\prod_{j=1}^r U_{\gamma_j}\Bigr)\times B
		\xrightarrow{\sim}B\dot wB,
		\qquad
		((z_j)_j,b)\longmapsto z_1\cdots z_r\dot wb.
		\]
		Since this isomorphism is equivariant for the right
		action of $B$, we may pass to the quotient by $B$
		in the restriction of the torsor $G\to X$ to
		$B\dot wB$. We thus obtain the parametrization
		\[
		\mathrm{cel}_w\colon
		\prod_{j=1}^r U_{\gamma_j}
		\xrightarrow{\sim}B\dot wB/B,
		\qquad
		(z_j)_j\longmapsto z_1\cdots z_r\dot wB.
		\]
		
		Let us now compare this parametrization with that
		of the open galleries having initial flag $B$.
		From the expression for $h_r$ obtained above, we
		see that taking the last flag of such a gallery
		amounts to applying $\mathrm{ad}$ followed by
		$\mathrm{cel}_w$. In other words, we have the
		commutative diagram
		\[
		\begin{tikzcd}
			\mathsf Y_r
			\arrow[r,"\mathrm{ad}","\sim"']
			\arrow[d,"\mathrm{par}"',"\sim"]
			& \displaystyle\prod_{j=1}^r U_{\gamma_j}
			\arrow[d,"\mathrm{cel}_w","\sim"']\\
			U_{\mathbf s,B}
			\arrow[r,"\beta_B"']
			& B\dot wB/B.
		\end{tikzcd}
		\]
		In particular,
		\begin{align*}
			\beta_B
			&=\mathrm{cel}_w\circ\mathrm{ad}
			\circ\mathrm{par}^{-1},\\
			\beta_B^{-1}
			&=\mathrm{par}\circ\mathrm{ad}^{-1}
			\circ\mathrm{cel}_w^{-1}.
		\end{align*}
		Hence the last endpoint map identifies the open
		galleries of type $\mathbf s$ starting at $B$
		with the Bruhat cell $B\dot wB/B$.
		
		To extend this identification to galleries with
		arbitrary initial flag, we use the diagonal action
		of $G$ on the gallery variety. Since this action
		preserves both the incidence conditions and the
		condition that consecutive flags be distinct, it
		restricts to an action on $U_{\mathbf s}$. Moreover,
		taking the endpoints of a gallery commutes with
		this action. In particular, the isomorphism
		$\beta_B$ is equivariant for the action of $B$,
		the stabilizer of the initial flag $B$.
		
		Using the first endpoint maps of $U_{\mathbf s}$
		and $O_w$, we identify these varieties with the
		bundles associated to the torsor $G\to X$:
		\begin{align*}
			G\times^B U_{\mathbf s,B}
			&\xrightarrow{\sim}U_{\mathbf s},\\
			G\times^B(B\dot wB/B)
			&\xrightarrow{\sim}O_w.
		\end{align*}
		Indeed, the torsor $G\to X$ admits sections over the
		translates $\dot w'U^-B/B$, with $w'\in W$, of the big
		cell, which cover $X$ by the argument in the proof of
		Lemma~\ref{lem:gallery-geometry}(i). The associated
		bundles therefore exist, and the above morphisms are
		induced by $(g,y)\mapsto gy$. If $\sigma$ is a local
		section of $G\to X$ and $x$ denotes the first endpoint
		of $y$, their inverses are given locally by
		$y\mapsto[\sigma(x),\sigma(x)^{-1}y]$.
		Applying $G\times^B(-)$ to $\beta_B$, we obtain
		the commutative diagram
		\[
		\begin{tikzcd}
			G\times^B U_{\mathbf s,B}
			\arrow[r,"G\times^B\beta_B","\sim"']
			\arrow[d,"\sim"']
			& G\times^B(B\dot wB/B)
			\arrow[d,"\sim"]\\
			U_{\mathbf s}
			\arrow[r,"\beta^\circ"']
			& O_w,
		\end{tikzcd}
		\]
		which defines the required isomorphism
		$\beta^\circ$ over $X$. By construction,
		\[
		\beta^\circ(x_0,\ldots,x_r)=(x_0,x_r),
		\]
		and hence, denoting by $v\colon U_{\mathbf s}
		\hookrightarrow E_{\mathbf s}$ the open inclusion,
		we have
		\[
		\beta\circ v=\jmath_w\circ\beta^\circ.
		\]
		Passing to the associated rigid analytic spaces
		gives the assertion.
	\end{proof}
	
	Recall that, for a word $\mathbf s=(s_1,\ldots,s_r)$
	in $S$, we have the correspondence
	\[
	X\xleftarrow{a_{\mathbf s}}E_{\mathbf s}
	\xrightarrow{b_{\mathbf s}}X
	\]
	with endpoint morphism
	$\beta_{\mathbf s}=(a_{\mathbf s},b_{\mathbf s})$.
	Since both endpoint maps are smooth and projective
	of relative dimension $r$ by Lemma~\ref{lem:gallery-geometry}(iii),
	we may associate to this
	correspondence the geometric kernel of
	Definition~\ref{def:analytic-convolution}.
	With this notation, we make the following definition.
	
	\begin{definition}[The geometric kernel category]
		\label{def:gallery-kernels}
		For each word $\mathbf s=(s_1,\ldots,s_r)$ in $S$,
		we define the associated gallery kernel by
		\[
		Q_{\mathbf s}
		:=(\beta_{\mathbf s,+}
		\mathcal O_{E_{\mathbf s}})[r].
		\]
		In particular, for the empty word and for a
		single simple reflection $s$, we write
		\[
		I:=Q_{\varnothing}=\Delta_+\mathcal O_X,
		\qquad
		Q_s:=Q_{(s)}=(i_{s,+}\mathcal O_{Z_s})[1].
		\]
		We denote by $\mathscr H_{\rm geom}$ the smallest
		full thick triangulated subcategory of
		$\mathscr D_{\rm amb}(X^2)$ containing the kernels
		$Q_{\mathbf s}$ for all words $\mathbf s$ in $S$,
		including the empty word.
	\end{definition}
	
	\subsection{Resolutions and comparison morphisms}
	\label{subsec:joint-localization}
	For a smooth rigid space $Y$, A.~Soor
	\cite[Theorem~1.7]{SoorDescent2025} constructs a fully faithful functor
	from the category of $\mathcal C$-complexes, defined there by Kan
	extension, to the category of stratifications on $Y$.  For an affinoid
	\'etale over a polydisc, see also
	\cite[Corollary~1.5 and Theorem~1.6(iv)]{SoorDescent2025} for the
	local construction and descent in the weak topology.  For the analytic
	de Rham stack we refer to J.~E.~Rodr\'iguez Camargo
	\cite{RodriguezCamargoDeRham}. For a morphism of qfd arc-stacks
	over $\mathbb Q_p$, J.~Ansch\"utz, G.~Bosco, A.-C.~Le~Bras,
	J.~E.~Rodr\'iguez Camargo and P.~Scholze
	\cite[Theorem~1.3.2(1),(2)]{ABLRS} study the induced morphism
	of analytic de Rham stacks. It is $!$-able if the given morphism
	is lqfd arc-locally on the target, and cohomologically smooth
	if the given morphism is smooth. See also the announcement
	\cite{OWRArcStacks}. We shall use explicit resolutions in the
	left heart. In comparing two contractions we first retain both
	module structures on the resolutions. This will allow us to
	compare the resulting maps before we forget either action.

	To compare the maps obtained by applying change of base
	before and after composing two direct images, we work
	directly with the transfer bimodules. We first construct
	resolutions which retain the module structures at both
	ends of a correspondence and allow us to compute the
	derived tensor products entering these comparisons.
	
	For the category $\mathcal A_Y$ of
	Section~\ref{subsec:coefficient-categories} put
	\[
	\mathcal D_\infty(Y)=
	\operatorname{Ch}(\mathcal A_Y)[\mathrm{qis}^{-1}]_\infty;
	\]
	its homotopy category is $\mathscr D_{\rm amb}(Y)$.
	For smooth $Y,Z$, with projections $p_Y,p_Z$ from $Y\times Z$, and for
	$A$ on $Y$ and $B$ on $Z$, the exterior product is the one constructed in
	\cite[Section~3.2]{BodeHolonomic}. Its underlying coefficient object is
	\begin{gather*}
		\mathcal R_{Y,Z}
		=p_Y^{-1}\mathcal O_Y\widetilde\otimes_Kp_Z^{-1}\mathcal O_Z,\\
		A\boxtimes B
		=\mathcal O_{Y\times Z}\widetilde\otimes^{\mathbf L}_{\mathcal R_{Y,Z}}
		(p_Y^{-1}A\widetilde\otimes_K^{\mathbf L}p_Z^{-1}B).
	\end{gather*}
	We retain the completed differential action from that construction.
		
	To construct the resolutions entering the comparison morphisms,
	we first examine the projective objects of the coefficient category
	$\mathcal V=\operatorname{LH}(\mathcal E)$ and the flatness of the
	coefficient algebras occurring in the definition of the exterior
	product. Write $\operatorname{Ban}_K$ for a skeleton of the
	$\mathbb U$-small Banach spaces, and take Ind-objects,
	coproducts and other small diagrams relative to $\mathbb V$.
	Smallness of a projective object refers to these coproducts.
	For $J\in\mathbb U$, let $c_0(J)$ denote the Banach space
	of families $(a_j)_{j\in J}$ of elements of $K$ tending to zero,
	endowed with the supremum norm. We put $P_J=I_{\mathcal E}(c_0(J))$.
	
	\begin{lemma}[The coefficient category and flatness over $K$]
		\label{lem:coefficient-category}
		There is an equivalence of closed symmetric monoidal categories
		\[
		\mathcal V\simeq
		\operatorname{LH}(\operatorname{Ind}(\operatorname{Ban}_K)).
		\]
		Moreover, the following assertions hold.
		\begin{enumerate}
			\item[(i)] The objects $P_J$ form a generating family of
			small flat projective objects of $\mathcal V$, and the
			functors $\operatorname{Hom}_{\mathcal V}(P_J,-)$ preserve
			small colimits. We have
			\[
			P_J\widetilde\otimes_K P_L\simeq P_{J\times L},
			\qquad P_{\{*\}}\simeq K.
			\]
			There exists a set $\mathscr P$ of small flat projective
			generators containing the unit and closed, up to
			isomorphism, under finite direct sums, retracts and
			tensor products. Every projective object of $\mathcal V$
			is flat.
			
			\item[(ii)] For each $E\in\mathcal E$, the object $I_{\mathcal E}(E)$
			is flat in $\mathcal V$.
			
			\item[(iii)] Let $h\colon T\to Y$ be a morphism of smooth
			rigid analytic spaces. The sheaves $h^{-1}\Dcap_Y$ and
			$h^{-1}\mathcal O_Y$ are flat over $K_T$. The same
			assertion holds for their opposite algebras and for
			finite tensor products of such sheaves over $K_T$.
		\end{enumerate}
	\end{lemma}
	
	\begin{proof}
		Put $\mathcal B=\operatorname{Ind}(\operatorname{Ban}_K)$
		and denote by
		\[
		I_{\mathcal B}\colon\mathcal B\longrightarrow
		\operatorname{LH}(\mathcal B)
		\]
		the canonical embedding. By
		\cite[Proposition~4.22(v)]{BodeSixOps}, the dissection
		functor induces an equivalence of closed symmetric
		monoidal categories
		\[
		F\colon\mathcal V\xrightarrow{\sim}
		\operatorname{LH}(\mathcal B)
		\]
		together with a natural isomorphism
		\[
		F\circ I_{\mathcal E}\simeq I_{\mathcal B}\circ\operatorname{diss}.
		\]
		Let us spell out how the two sizes enter this
		identification. A monomorphic filtered system in
		$\mathcal B$ gives the union of its stages with the
		bornology generated by their bounded discs. The images
		of the unit balls and their scalar multiples are cofinal,
		so dissection recovers the system. Conversely, the
		completant discs in our convention give such a system
		for every object of $\mathcal E$. These are the two
		constructions of \cite[Proposition~4.22(i)]{BodeSixOps}.
		A coproduct of Banach spaces is represented by its
		finite subsums. In particular it belongs to this image,
		and so do its subobjects by
		\cite[Corollary~4.23]{BodeSixOps}. Thus the presentations
		used in \cite[Proposition~4.22(v)]{BodeSixOps} may be
		taken with these sizes. Indeed, every Ind-object receives
		a strict epimorphism from the coproduct of its stages,
		and the kernel belongs to the monomorphic systems.
		Let us verify the assertion about the epimorphism with our
		choice of universes. If $B=\varinjlim_\alpha B_\alpha$ is an
		Ind-object, let $D=\bigoplus_\alpha B_\alpha$ and let $q:D\to B$
		be induced by the structure maps. For every $C$ in $\mathcal B$
		we have
		\[
		\operatorname{Hom}_{\mathcal B}(B,C)
		=\varprojlim_\alpha\operatorname{Hom}_{\mathcal B}(B_\alpha,C).
		\]
		A family of maps from the stages belongs to this limit precisely
		when the corresponding map from $D$ kills all the differences
		$\iota_\alpha-\iota_\beta B(\alpha\to\beta)$, where the $\iota$
		are the coproduct inclusions. Thus $q$ is the cokernel of the
		map from the coproduct over the arrows of the indexing category
		given by these differences. Both coproducts are $\mathbb V$-small.
		In particular $q$ is a strict epimorphism.
		Let us check that the two categories give the same left heart
		with these size conventions. Write $\mathcal P_0$ for the full
		additive category of $\mathbb V$-small coproducts of the $c_0(J)$,
		$J\in\mathbb U$. We identify it with its image under dissection.
		Its objects are projective for strict epimorphisms in $\mathcal B$
		by \cite[proof of Proposition~4.21(ii)]{BodeSixOps}, and hence in
		$\mathcal E$ by exactness and full faithfulness of dissection.
		Let us also check this directly. Let $\pi\colon X\to Y$ be a strict
		epimorphism in $\mathcal E$ and let $u\colon c_0(J)\to Y$ be bounded.
		The images $u(e_j)$ of the unit vectors form a bounded subset of $Y$.
		Since $\pi$ is a bornological quotient map, we may choose
		$x_j\in X$ with $\pi(x_j)=u(e_j)$, all in one bounded completant
		disc $D$ of $X$. For $(a_j)_j\in c_0(J)$ the series
		$\sum_ja_jx_j$ converges in the Banach space $X_D$. This defines a
		bounded lift of $u$ through $\pi$. On a coproduct we lift summand
		by summand.
		In $\mathcal E$ the family of completant discs gives a strict
		epimorphism from the coproduct of the associated Banach spaces.
		Indeed every bounded set lifts to a bounded set in one summand.
		Each summand is isomorphic to some $c_0(J)$ by
		\cite[\S1, Proposition~1 and its corollary]{SerreBanach}.
		The presentation by stages above gives enough such projectives
		in $\mathcal B$ as well.

		To see what happens to the upper bound of a resolution, let
		$\mathcal A$ be either category and suppose that $M^j=0$ for
		$j>b$. Compare the abelian case in \cite[Tag~0643]{Stacks}.
		Starting with $P^j=0$ for $j>b$, we construct $p:P^\bullet\to
		M^\bullet$ downwards. Having reached degree $i+1$, choose a
		strict epimorphism
		\[
		P^i\twoheadrightarrow M^i\times_{M^{i+1}}\ker(d_P^{i+1}),
		\qquad P^i\in\mathcal P_0,
		\]
		where the maps to $M^{i+1}$ are $d_M^i$ and the restriction of
		$p^{i+1}$. Its projections give $p^i$ and $d_P^i$. Up to a
		change of sign on the second factor, the fibre product is the
		object of cycles in degree $i$ of $\operatorname{Cone}(p)$.
		The differential onto these cycles is a strict epimorphism
		since its restriction to $P^i$ already is one. Thus the cone is
		strictly exact. Conversely, a chain map from a bounded above
		complex of these projectives to a strictly exact complex is
		null-homotopic. In descending degree the difference left after
		the preceding homotopy factors through the cycles. Projectivity
		lifts it through the strict epimorphism onto them. We obtain
		equivalences
		\[
		D^-(\mathcal E)\ \xleftarrow{\ \sim\ }\
		K^-(\mathcal P_0)\ \xrightarrow{\ \sim\ }\ D^-(\mathcal B).
		\]
		The aisles of the left $t$-structures correspond since the
		construction preserves the upper bound $b=0$. Their right
		orthogonals therefore correspond as well. Restriction to the
		hearts gives $F$, since dissection identifies the two copies of
		$\mathcal P_0$.
		Let us check the tensor comparison on these presentations.
		For $A$ in the heart choose a presentation $P_1\to P_0\to A\to0$
		by images of objects of $\mathcal P_0$, using the projective
		generators verified in (i) below. The verification of projectivity
		and generation there uses only the additive equivalence.
		On two such projectives, the comparison is the coproduct of
		the Banach comparisons. Fixing one projective and taking the
		cokernel of the presentation in the other variable gives the
		comparison with $A$. Repeating this in the first variable gives
		the comparison for two arbitrary objects, since both tensor
		products preserve coproducts and cokernels in each variable.
		The unit, symmetry and associativity diagrams commute on Banach
		spaces and hence on these presentations.

		We can now identify the internal Hom. Write $[\, ,\,]_{\mathcal B}$
		for the internal Hom in $\operatorname{LH}(\mathcal B)$. For
		$A,B,C\in\mathcal V$ the natural bijections
		\[
		\begin{aligned}
		\operatorname{Hom}_{\mathcal V}(C\widetilde\otimes_K A,B)
		&\simeq\operatorname{Hom}_{\operatorname{LH}(\mathcal B)}
		(FC\widetilde\otimes_K FA,FB)\\
		&\simeq\operatorname{Hom}_{\mathcal V}
		(C,F^{-1}[FA,FB]_{\mathcal B})
		\end{aligned}
		\]
		show that $F^{-1}[FA,FB]_{\mathcal B}$ represents it.

		In particular, the dissection of a Banach space being
		isomorphic to the corresponding constant Ind-object,
		we have $F(P_J)\simeq I_{\mathcal B}(c_0(J))$.
		
		\emph{(i).}
		By \cite[Lemma~4.20 and Proposition~4.21(ii)]{BodeSixOps},
		the category $\mathcal B$ is elementary and the spaces
		$c_0(J)$ form a strictly generating family of tiny
		projective objects.
		
		Let us examine how these objects give rise to projective
		generators of the left heart. For this purpose, we use
		the relation between projective objects of a quasi-abelian
		category and those of its left heart established by
		Schneiders \cite[Proposition~1.3.24(a)]{Schneiders1999}: an
		object $P$ of $\mathcal B$ is projective if and only if
		$I_{\mathcal B}(P)$ is projective in $\operatorname{LH}(\mathcal B)$.
		For the reader's convenience we check this directly for $c_0(J)$.
		Given $A\in\operatorname{LH}(\mathcal B)$, we represent
		it by a monomorphism $E^{-1}\to E^0$ in $\mathcal B$,
		viewed as a complex concentrated in degrees $-1$ and $0$.
		Since $c_0(J)$ is projective in $\mathcal B$, the complex
		$c_0(J)[0]$ is homotopically projective with respect to
		strictly exact complexes. We thus obtain
		\begin{align*}
			\operatorname{Ext}^1_{\operatorname{LH}(\mathcal B)}
			(I_{\mathcal B}(c_0(J)),A)
			&\simeq
			\operatorname{Hom}_{D(\mathcal B)}
			(c_0(J)[0],A[1])\\
			&\simeq
			H^1\operatorname{Hom}_{\mathcal B}
			(c_0(J),[E^{-1}\to E^0])\\
			&=0,
		\end{align*}
		which proves that $I_{\mathcal B}(c_0(J))$ is projective
		in $\operatorname{LH}(\mathcal B)$.
		
		Applying the functor
		$\operatorname{Hom}_{\operatorname{LH}(\mathcal B)}
		(I_{\mathcal B}(c_0(J)),-)$ to the exact sequence
		\[
		0\longrightarrow I_{\mathcal B}(E^{-1})
		\longrightarrow I_{\mathcal B}(E^0)
		\longrightarrow A\longrightarrow0,
		\]
		we obtain
		\begin{align*}
			&\operatorname{Hom}_{\operatorname{LH}(\mathcal B)}
			(I_{\mathcal B}(c_0(J)),A)\\
			&\qquad\simeq
			\operatorname{coker}\bigl(
			\operatorname{Hom}_{\mathcal B}(c_0(J),E^{-1})
			\longrightarrow
			\operatorname{Hom}_{\mathcal B}(c_0(J),E^0)\bigr).
		\end{align*}
		As $I_{\mathcal B}$ preserves coproducts
		\cite[proof of Lemma~3.22]{BodeSixOps}, we may apply
		this identification to coproducts of such presentations.
		The smallness of $c_0(J)$ in $\mathcal B$ then gives
		\begin{align*}
			&\operatorname{Hom}_{\operatorname{LH}(\mathcal B)}
			\left(I_{\mathcal B}(c_0(J)),\bigoplus_\lambda A_\lambda\right)\\
			&\qquad\simeq
			\bigoplus_\lambda
			\operatorname{Hom}_{\operatorname{LH}(\mathcal B)}
			(I_{\mathcal B}(c_0(J)),A_\lambda).
		\end{align*}
		Thus $I_{\mathcal B}(c_0(J))$ is small.
		
		By choosing a strict epimorphism
		\[
		\bigoplus_{\lambda\in\Lambda}c_0(J_\lambda)
		\longrightarrow E^0
		\]
		and composing its image under $I_{\mathcal B}$ with
		the epimorphism $I_{\mathcal B}(E^0)\to A$, we see
		that the objects $I_{\mathcal B}(c_0(J))$ generate
		$\operatorname{LH}(\mathcal B)$. Transporting these
		properties along $F$, we obtain a generating family
		of small projective objects $P_J$ in $\mathcal V$.
		Their Hom functors preserve coproducts by smallness
		and cokernels by projectivity, hence preserve all
		small colimits.
		
		Recall from \cite[Lemma~4.19(v)]{BodeSixOps} that
		$\mathcal V$ has enough flat projectives. Given a
		projective object $P$ of $\mathcal V$, we choose an
		epimorphism $Q\to P$ with $Q$ flat and projective.
		This epimorphism splits, so that $P$ is a retract
		of $Q$ and is therefore flat.
		
		To describe the tensor products of the generators,
		we use the strong symmetric monoidal structure of
		$I_{\mathcal B}$ and the tensor product calculation
		in \cite[Proposition~4.21(ii)]{BodeSixOps}. We obtain
		\begin{align*}
			F(P_J\widetilde\otimes_K P_L)
			&\simeq
			I_{\mathcal B}(c_0(J))
			\widetilde\otimes_K I_{\mathcal B}(c_0(L))\\
			&\simeq
			I_{\mathcal B}(c_0(J\times L))\\
			&\simeq F(P_{J\times L}).
		\end{align*}
		The equivalence $F$ therefore yields
		$P_J\widetilde\otimes_K P_L\simeq P_{J\times L}$,
		while $c_0(\{*\})\simeq K$ gives $P_{\{*\}}\simeq K$.
		
		For each cardinal $\lambda$ in $\mathbb U$ choose
		one set $J_\lambda\in\mathbb U$ of cardinality $\lambda$.
		Then
		\[
		\mathscr P_0=\{P_{J_\lambda}\mid
		\lambda\text{ a cardinal in }\mathbb U\}
		\]
		is a set in $\mathbb V$. By the preceding argument it
		generates $\mathcal V$. In particular the coproduct
		\[
		\bigoplus_{P\in\mathscr P_0}
		\ \bigoplus_{\varphi\in\operatorname{Hom}_{\mathcal V}(P,L)}
		P\longrightarrow L
		\]
		is indexed in $\mathbb V$ for every $L\in\mathcal V$.
		The same holds when taking the coproducts over the
		opens of a chosen site in the cellular resolutions below.

		Every small projective object $P$ of $\mathcal V$
		is a retract of a finite direct sum of objects $P_J$.
		Indeed, projectivity gives a section of an epimorphism
		\[
		q\colon\bigoplus_{\lambda\in\Lambda}P_{J_\lambda}
		\longrightarrow P,
		\]
		and smallness implies that this section factors
		through a finite subcoproduct. Consequently, if
		$P$ and $Q$ are small projective objects, then
		$P\widetilde\otimes_K Q$ is a retract of a finite
		direct sum of objects of the form
		\[
		P_J\widetilde\otimes_K P_L\simeq P_{J\times L}.
		\]
		In particular, it is again small and projective.

		Starting with $\mathscr P_0\cup\{K\}$, we successively
		adjoin finite direct sums, tensor products and chosen
		representatives of retracts of the objects already
		obtained. Since the retracts of an object are determined,
		up to isomorphism, by its idempotent endomorphisms,
		each stage of this construction yields a set of objects.
		Taking the union over all finite stages, we obtain
		a set $\mathscr P$ of small flat projective generators
		containing the unit and closed, up to isomorphism,
		under finite direct sums, tensor products and retracts.
		
		\medskip
		\emph{(ii).}
		Let $E\in\mathcal E$. By considering the bounded
		completant discs of $E$, we obtain a filtered system
		of $\mathbb U$-small Banach spaces $(W_i)_i$ such that
		\[
		\operatorname{diss}(E)
		\simeq\varinjlim_i^{\mathcal B}W_i.
		\]
		Since $I_{\mathcal B}$ preserves filtered colimits
		\cite[Section~4.2, after Proposition~4.22]{BodeSixOps},
		we have
		\begin{align*}
			F(I_{\mathcal E}(E))
			&\simeq I_{\mathcal B}(\operatorname{diss}(E))\\
			&\simeq I_{\mathcal B}
			\left(\varinjlim_i^{\mathcal B}W_i\right)\\
			&\simeq\varinjlim_i I_{\mathcal B}(W_i)\\
			&\simeq\varinjlim_i F(I_{\mathcal E}(W_i)).
		\end{align*}
		Applying a quasi-inverse of $F$, we obtain
		\[
		I_{\mathcal E}(E)\simeq\varinjlim_i I_{\mathcal E}(W_i)
		\]
		in $\mathcal V$.
				
		Since $K$ is discretely valued, every $K$-Banach space is
		isomorphic, as a topological vector space, to a space of the
		form $c_0(J)$ \cite[\S1, Proposition~1 and its corollary]{SerreBanach}.
		As $W_i$ is $\mathbb U$-small, we obtain an isomorphism
		$W_i\simeq c_0(J_i)$ for some $J_i\in\mathbb U$. It follows
		from (i) that $I_{\mathcal E}(W_i)$ is flat in $\mathcal V$.
		
		To pass from these Banach spaces to $E$, we use
		the exactness of filtered colimits in $\mathcal V$. It follows
		from (i): the functors $\operatorname{Hom}_{\mathcal V}(P_J,-)$
		are exact, preserve colimits and detect nonzero objects, and
		filtered colimits of abelian groups are exact, so the kernel of
		a filtered colimit of monomorphisms has no nonzero morphism from
		any $P_J$ and vanishes. We also use
		the fact that the tensor product commutes
		with colimits in each variable. We thus obtain
		an isomorphism of functors
		\[
		I_{\mathcal E}(E)\widetilde\otimes_K-
		\simeq
		\varinjlim_i(I_{\mathcal E}(W_i)\widetilde\otimes_K-),
		\]
		where the functor on the right is exact. Hence $I_{\mathcal E}(E)$ is flat.
		
		\medskip
		\emph{(iii).}
		Let $\mathcal R$ denote either $\Dcap_Y$ or
		$\mathcal O_Y$, regarded as a sheaf of algebras
		in $\mathcal V$. Since $I_{\mathcal E}$ preserves limits,
		the sections $\mathcal R(V)$ over an admissible
		open $V$ of $Y$ are images under $I_{\mathcal E}$ of complete
		bornological $K$-spaces and are therefore flat
		by (ii).
		
		To pass to the inverse image of $\mathcal R$,
		we consider the presheaf $\mathcal P$ on $T$
		defined by
		\[
		\mathcal P(U):=
		\varinjlim_{U\subseteq h^{-1}(V)}\mathcal R(V),
		\]
		where $V$ ranges over the admissible opens of $Y$
		and the transition morphisms are given by restriction.
		The indexing family contains $Y$ and is closed
		under finite intersections, since
		\[
		h^{-1}(V_1\cap V_2)
		=h^{-1}(V_1)\cap h^{-1}(V_2).
		\]
		It is thus filtered with respect to reverse inclusion,
		and $\mathcal P(U)$ is a filtered colimit of flat
		objects of $\mathcal V$. By the argument of (ii),
		$\mathcal P(U)$ is flat.
		
		Denote by $a$ the sheafification functor and by $i$
		the inclusion of sheaves into presheaves. We have
		$h^{-1}\mathcal R=a(\mathcal P)$ and, for each
		sheaf $\mathcal F$ of objects of $\mathcal V$ on $T$,
		it follows from
		\cite[Lemmas~3.20 and~3.21]{BodeSixOps} that
		\begin{align*}
			\mathcal F\widetilde\otimes_{K_T}h^{-1}\mathcal R
			&\simeq
			a(i\mathcal F)\widetilde\otimes_{K_T}a(\mathcal P)\\
			&\simeq
			a(i\mathcal F\widetilde\otimes_K\mathcal P).
		\end{align*}
		
		Given a monomorphism $\mathcal F'\hookrightarrow\mathcal F$,
		the flatness of $\mathcal P(U)$ gives a monomorphism
		\[
		\mathcal F'(U)\widetilde\otimes_K\mathcal P(U)
		\longrightarrow
		\mathcal F(U)\widetilde\otimes_K\mathcal P(U)
		\]
		for each admissible open $U$ of $T$. Applying the
		exact sheafification functor
		\cite[proof of Theorem~3.24(ii)]{BodeSixOps}, we obtain
		a monomorphism
		\[
		\mathcal F'\widetilde\otimes_{K_T}h^{-1}\mathcal R
		\longrightarrow
		\mathcal F\widetilde\otimes_{K_T}h^{-1}\mathcal R.
		\]
		Together with the right exactness of the tensor
		product, this proves the flatness of $h^{-1}\mathcal R$
		over $K_T$.
		
		Finally, passing to the opposite algebra leaves the
		underlying sheaf unchanged, while tensoring with a
		finite tensor product of flat sheaves amounts to
		composing the corresponding exact tensor functors.
		This proves (iii).
	\end{proof}
	
	Having examined the projective objects of $\mathcal V$
	and the flatness of the coefficient algebras, we now
	construct resolutions of complexes of modules over these
	algebras. In the composition of transfer bimodules, we
	will have to compute tensor products over different
	algebras while retaining the actions at the two ends.
	This leads us to consider resolutions of bimodules
	which are homotopically flat with respect to each of
	their module structures.
	
	\begin{lemma}[Homotopically flat resolutions]
		\label{lem:homotopically-flat-resolutions}
		Let $T$ be a smooth rigid analytic space and let $R$
		and $S$ be sheaves of algebras in $\mathcal V$ on $T$,
		flat over $K_T$.
		\begin{enumerate}
			\item[(i)] Every complex $M$ of left $R$-modules
			admits a functorial quasi-isomorphism $QM\to M$,
			where $QM$ is homotopically flat over both $R$
			and $K_T$.
			
			\item[(ii)] Every complex $N$ of $(R,S)$-bimodules
			admits a functorial quasi-isomorphism $QN\to N$
			of complexes of bimodules, where $QN$ is
			homotopically flat as a left $R$-module, as a
			right $S$-module and over $K_T$.
			
			\item[(iii)] For each smooth rigid analytic space
			$Y$, every complex
			$M\in\operatorname{Ch}(\mathcal A_Y)$ admits a
			functorial quasi-isomorphism $QM\to M$ in
			$\operatorname{Ch}(\mathcal A_Y)$, where $QM$
			is homotopically flat over both $\Dcap_Y$
			and $\mathcal O_Y$.
		\end{enumerate}
		In each case, the functor $Q$ preserves
		quasi-isomorphisms.
	\end{lemma}
	
	\begin{proof}

		Throughout the proof, we form tensor products of
		complexes using direct-sum totalization.
			
		We retain the set $\mathscr P$ of small flat projective
		generators of $\mathcal V$ constructed in
		Lemma~\ref{lem:coefficient-category} and fix a small
		admissible site of $T$.
			
		To construct the corresponding
		generators at the level of presheaves, we associate
		with each $P\in\mathscr P$ and each admissible open
		$U$ of $T$ the presheaf $P_U$ given by
		\[
		P_U(V)=
		\begin{cases}
			P & \text{if } V\subseteq U,\\
			0 & \text{otherwise},
		\end{cases}
		\]
		with identity restriction morphisms between nonzero
		values and zero restriction morphisms otherwise.
		For each presheaf $\mathcal F$ of objects of
		$\mathcal V$, we have a natural isomorphism
		\[
		\operatorname{Hom}_{\mathrm{PSh}}(P_U,\mathcal F)
		\simeq
		\operatorname{Hom}_{\mathcal V}(P,\mathcal F(U)).
		\]
		Since evaluation at $U$ is exact and preserves
		colimits, we deduce that the $P_U$ form a set of
		small projective generators of the category of
		presheaves. Moreover, as the tensor product of
		presheaves is computed sectionwise, the flatness
		of $P$ implies that of $P_U$.
		
		Let us examine what becomes of these objects after
		sheafification. We denote by $a$ the sheafification
		functor, by $i$ the inclusion of sheaves into
		presheaves and by $K_T$ the sheaf associated with
		the constant presheaf with value $K$.
		Given a monomorphism
		$\mathcal F'\hookrightarrow\mathcal F$ of coefficient
		sheaves, the flatness of $P_U$ gives a monomorphism
		\[
		i\mathcal F'\widetilde\otimes_K P_U
		\longrightarrow
		i\mathcal F\widetilde\otimes_K P_U.
		\]
		Applying sheafification and using its compatibility
		with tensor products
		\cite[Lemmas~3.20 and~3.21 and Theorem~3.24]
		{BodeSixOps}, we obtain a monomorphism
		\[
		\mathcal F'\widetilde\otimes_{K_T}aP_U
		\longrightarrow
		\mathcal F\widetilde\otimes_{K_T}aP_U.
		\]
		Together with the right exactness of the tensor
		product, this shows that $aP_U$ is flat over $K_T$.
		
		\medskip
		\emph{(i).}
		Regarding $iR$ as a presheaf of algebras, we associate
		with each of the generators $P_U$ the free left
		$iR$-module
		\[
		L_{P,U}:=iR\widetilde\otimes_K P_U.
		\]
		If $U_R$ denotes the forgetful functor from presheaves
		of left $iR$-modules to presheaves of objects of
		$\mathcal V$, the free-module adjunction gives
		\begin{align*}
			\operatorname{Hom}_{iR}(L_{P,U},L)
			&\simeq
			\operatorname{Hom}_{\mathrm{PSh}}(P_U,U_RL)\\
			&\simeq
			\operatorname{Hom}_{\mathcal V}(P,(U_RL)(U)).
		\end{align*}
		As $U_R$ is exact and preserves colimits, the
		$L_{P,U}$ form a set of small projective generators
		of the category of presheaves of left $iR$-modules.
		
		To construct the desired resolution, we use the
		cellular construction for complexes of modules, in the form of
		the small object argument. For K-flat resolutions on ringed spaces
		and ringed sites, compare \cite[Tags~06YF and~06YL]{Stacks}.
		Here we must also check what happens to the cells when we forget
		one of the two module structures.
		The smallness of the generators $L_{P,U}$ allows
		us to carry out this construction in countably
		many steps. We describe these steps, as the
		resulting filtration will also enable us to
		establish the homotopical flatness of the resolution.
		
		For a module $L$, let $S^n(L)$ denote the complex
		consisting of $L$ in degree $n$, and let $D^n(L)$
		denote the complex $[L\xrightarrow{1}L]$ concentrated
		in degrees $n$ and $n+1$. We consider the set
		$\mathscr I_R$ of morphisms
		\[
		S^{n+1}(L_{P,U})
		\longrightarrow D^n(L_{P,U}),
		\qquad
		P\in\mathscr P,\quad n\in\mathbb Z,
		\]
		where $U$ runs through the objects of the chosen
		admissible site.
		
		Starting with the zero morphism $q_0(iM)=0\to iM$,
		we construct inductively a sequence of complexes
		over $iM$. Suppose that $q_m(iM)\to iM$ has been
		constructed and denote by $\Sigma_m$ the set of
		commutative squares
		\[
		\begin{CD}
			A_\sigma @>>> q_m(iM)\\
			@V{j_\sigma}VV @VVV\\
			B_\sigma @>>> iM,
		\end{CD}
		\qquad j_\sigma\in\mathscr I_R.
		\]
		We attach the cells corresponding to all these
		squares simultaneously by forming the pushout
		\[
		\begin{CD}
			\displaystyle\bigoplus_{\sigma\in\Sigma_m}
			A_\sigma @>>> q_m(iM)\\
			@VVV @VVV\\
			\displaystyle\bigoplus_{\sigma\in\Sigma_m}
			B_\sigma @>>> q_{m+1}(iM).
		\end{CD}
		\]
		The morphisms $B_\sigma\to iM$ induce a morphism
		$q_{m+1}(iM)\to iM$ compatible with the augmentation
		at the preceding stage. 
		Given a morphism $v\colon M\to M'$, composition
		with $iv$ sends the lifting problems for $iM$
		to those for $iM'$. Starting with the zero
		complexes, the universal property of the pushouts
		thus gives compatible morphisms
		\[
		q_m(iM)\longrightarrow q_m(iM')
		\]
		at every stage of the construction. Passing to
		the colimit, we obtain the functorial augmentation
		\[
		\varepsilon_M\colon
		q(iM):=\varinjlim_{m\geq0}q_m(iM)
		\longrightarrow iM.
		\]
		
		Let us first show that $\varepsilon_M$ is a
		quasi-isomorphism. Given one of the generators
		$L=L_{P,U}$, the exactness of filtered colimits
		and the smallness and projectivity of $L$ give
		\begin{align*}
			\operatorname{Hom}_{\operatorname{Ch}}
			(S^{n+1}(L),q(iM))
			&\simeq
			\operatorname{Hom}_{iR}(L,Z^{n+1}(q(iM)))\\
			&\simeq
			\operatorname{Hom}_{iR}
			\left(L,\varinjlim_m Z^{n+1}(q_m(iM))\right)\\
			&\simeq
			\varinjlim_m
			\operatorname{Hom}_{\operatorname{Ch}}
			(S^{n+1}(L),q_m(iM)).
		\end{align*}
		Thus every morphism from $S^{n+1}(L)$ to $q(iM)$
		factors through some $q_m(iM)$. If this morphism
		occurs in a lifting problem for $\varepsilon_M$
		with respect to $S^{n+1}(L)\to D^n(L)$, the
		compatibility of the augmentations gives the
		corresponding lifting problem at the $m$-th stage.
		By construction, it admits a solution at the
		following stage. Passing to the colimit, we see
		that $\varepsilon_M$ has the right lifting property
		with respect to the morphisms in $\mathscr I_R$.
		
		We can express this property in terms of complexes
		of $K$-vector spaces by applying
		$\operatorname{Hom}_{iR}(L,-)$ degreewise.
		Writing
		\[
		p_L\colon
		\operatorname{Hom}_{iR}(L,q(iM))
		\longrightarrow
		\operatorname{Hom}_{iR}(L,iM),
		\]
		we obtain a morphism having the right lifting
		property with respect to $S^{n+1}(K)\to D^n(K)$
		for every $n\in\mathbb Z$.
		
		Denote by $C$ and $D$ the source and target of
		$p_L$, respectively. Given a cocycle $y\in Z^n(D)$,
		we consider the lifting problem determined by the
		zero morphism $S^{n+1}(K)\to C$ and the morphism
		$D^n(K)\to D$ corresponding to $y$. A lift gives
		a cocycle $x\in Z^n(C)$ such that $p_L(x)=y$.
		More generally, given $y\in D^n$, we first lift
		the cocycle $d_Dy$ to a cocycle $z\in Z^{n+1}(C)$.
		Applying the lifting property to the square
		determined by $z$ and $y$, we obtain an element
		$x\in C^n$ satisfying
		\[
		p_L(x)=y,\qquad d_Cx=z.
		\]
		Hence $p_L$ is degreewise surjective.
		
		To examine its kernel, we take a cocycle
		$z\in Z^{n+1}(\ker p_L)$ and consider the lifting
		problem determined by $z$ and the zero morphism
		$D^n(K)\to D$. The resulting lift gives an element
		$x\in C^n$ such that
		\[
		d_Cx=z,\qquad p_L(x)=0.
		\]
		We deduce that $\ker p_L$ is acyclic, and hence
		that $p_L$ is a quasi-isomorphism. Let us pass from the
		$p_L$ to $\varepsilon_M$. Suppose that the cokernel $C'$ of
		$\varepsilon_M$ in some degree $n$ is nonzero. Since the
		$L_{P,U}$ generate, there is a nonzero morphism
		$L_{P,U}\to C'$. By projectivity it lifts to $(iM)^n$, and by
		the surjectivity of $p_L$ it lifts further to $q(iM)^n$, so its
		composite with $(iM)^n\to C'$ vanishes. This is absurd, and
		$\varepsilon_M$ is a degreewise epimorphism. Moreover
		$\operatorname{Hom}_{iR}(L,-)$ is exact, so
		$\operatorname{Hom}_{iR}(L,H^j(\ker\varepsilon_M))\simeq
		H^j(\ker p_L)=0$ for every generator $L$ and every $j$. Hence
		$\ker\varepsilon_M$ is acyclic, and $\varepsilon_M$ is a
		quasi-isomorphism.
		
		We now pass from presheaves to sheaves by putting
		\[
		QM:=a(q(iM)).
		\]
		By exactness of sheafification, the augmentation
		$\varepsilon_M$ induces a quasi-isomorphism
		\[
		QM\longrightarrow aiM\simeq M.
		\]
		To study the homotopical flatness of $QM$, we
		return to the filtration arising from the cellular
		construction. The compatibility of sheafification
		with tensor products gives
		\[
		aL_{P,U}
		\simeq R\widetilde\otimes_{K_T}aP_U.
		\]
		Thus, writing $Q_mM:=a(q_m(iM))$, we obtain a
		filtration
		\[
		0=Q_0M\longrightarrow Q_1M\longrightarrow
		\cdots\longrightarrow QM
		=\varinjlim_m Q_mM.
		\]
		Since each inclusion
		$S^{n+1}(L_{P,U})\to D^n(L_{P,U})$ is split on
		the underlying graded modules, the same holds
		for the successive inclusions in this filtration.
		Moreover, the quotient at each stage is a direct
		sum of shifts of modules of the form
		$R\widetilde\otimes_{K_T}aP_U$.
		
		Let $A$ be an acyclic complex of right $R$-modules.
		For each of the modules occurring in these
		quotients, we have
		\begin{align*}
			A\widetilde\otimes_R
			(R\widetilde\otimes_{K_T}aP_U)
			&\simeq
			(A\widetilde\otimes_R R)
			\widetilde\otimes_{K_T}aP_U\\
			&\simeq
			A\widetilde\otimes_{K_T}aP_U.
		\end{align*}
		The flatness of $aP_U$ over $K_T$ implies that
		the last complex is acyclic. Putting
		$C_m:=A\widetilde\otimes_R Q_mM$, the splitting
		of the successive inclusions on the underlying
		graded modules gives exact sequences of complexes
		\[
		0\longrightarrow C_m
		\longrightarrow C_{m+1}
		\longrightarrow
		A\widetilde\otimes_R(Q_{m+1}M/Q_mM)
		\longrightarrow0.
		\]
		By the preceding calculation and the exactness
		of coproducts, the last complex is acyclic.
		Starting with $C_0=0$, we deduce inductively that
		each $C_m$ is acyclic. Since the tensor product
		commutes with colimits and filtered colimits
		are exact, we obtain
		\begin{align*}
			H^j(A\widetilde\otimes_R QM)
			&\simeq
			H^j\left(\varinjlim_m C_m\right)\\
			&\simeq
			\varinjlim_m H^j(C_m)=0.
		\end{align*}
		Hence $QM$ is homotopically flat over $R$.
		
		Before considering bimodules, let us examine the
		behaviour of homotopically flat complexes under
		restriction of scalars. Given a morphism $C\to R$
		of sheaves of algebras such that $R$ is flat as
		a left $C$-module, we consider an acyclic complex
		$A$ of right $C$-modules. We then have
		\begin{align*}
			A\widetilde\otimes_C QM
			&\simeq
			A\widetilde\otimes_C
			(R\widetilde\otimes_R QM)\\
			&\simeq
			(A\widetilde\otimes_C R)
			\widetilde\otimes_R QM.
		\end{align*}
		Since $R$ is flat over $C$, the complex
		$A\widetilde\otimes_C R$ is acyclic. The
		homotopical flatness of $QM$ over $R$ implies
		that the last complex is acyclic as well.
		We may therefore regard $QM$ as a homotopically
		flat complex over $C$. In particular, taking
		$C=K_T$, we obtain the desired homotopical
		flatness over $K_T$.
		
		\medskip
		\emph{(ii).}
		To retain both actions in the resolution of an
		$(R,S)$-bimodule, we consider the sheaf of algebras
		\[
		E:=R\widetilde\otimes_{K_T}S^{\mathrm{op}}.
		\]
		We identify $(R,S)$-bimodules with left $E$-modules
		through the action determined by
		\[
		(r\otimes s^{\mathrm{op}})n=rns.
		\]
		Since $R$ and $S$ are flat over $K_T$, so is $E$.
		Applying (i) to $N$ as a complex of left $E$-modules,
		we obtain a functorial quasi-isomorphism $QN\to N$
		which respects both actions.
		
		To examine the homotopical flatness of $QN$ with
		respect to the individual actions, we use the
		canonical morphisms of algebras
		\[
		R\longrightarrow E,\qquad
		S^{\mathrm{op}}\longrightarrow E,
		\]
		given by $r\mapsto r\otimes1$ and
		$s^{\mathrm{op}}\mapsto1\otimes s^{\mathrm{op}}$,
		respectively. For a right $R$-module $A$ and a
		right $S^{\mathrm{op}}$-module $B$, we have
		\begin{align*}
			A\widetilde\otimes_R E
			&\simeq
			A\widetilde\otimes_{K_T}S^{\mathrm{op}},\\
			B\widetilde\otimes_{S^{\mathrm{op}}}E
			&\simeq
			B\widetilde\otimes_{K_T}R.
		\end{align*}
		It follows from the flatness of $R$ and $S$ over
		$K_T$ that $E$ is flat as a left module over both
		$R$ and $S^{\mathrm{op}}$. We may therefore apply
		the restriction of scalars argument of (i) to
		the two canonical morphisms. In this way, we
		obtain the homotopical flatness of $QN$ as a left
		$R$-module and as a left $S^{\mathrm{op}}$-module,
		or equivalently as a right $S$-module. Its
		homotopical flatness over $K_T$ follows directly
		from (i).
		
		\medskip
		\emph{(iii).}
		By Lemma~\ref{lem:coefficient-category}(iii),
		$\Dcap_Y$ is flat over $K_Y$. We may therefore
		apply (i) with $R=\Dcap_Y$ to obtain a functorial
		quasi-isomorphism $QM\to M$ of complexes of
		$\Dcap_Y$-modules.
		
		To pass from homotopical flatness over $\Dcap_Y$
		to homotopical flatness over $\mathcal O_Y$, we
		use the restriction of scalars argument of (i).
		Let us first establish the flatness of $\Dcap_Y$
		as a left $\mathcal O_Y$-module.
		
		We work locally on an admissible affinoid open
		$V$ of $Y$ on which the tangent sheaf admits a
		basis $\partial_1,\ldots,\partial_d$, and put
		\[
		W:=I_{\mathcal E}(K\{\partial\}),
		\]
		where $K\{\partial\}=K\{\partial_1,\ldots,\partial_d\}$ is the
		space of constant-coefficient operator series of the proof of
		Lemma~\ref{lem:analytic-coefficients}.  It is a complete
		bornological space, so Lemma~\ref{lem:coefficient-category}(ii)
		shows that $W$ is flat in $\mathcal V$.  We use this space
		directly, so that the local description of $\Dcap_Y$ in
		\cite[proof of Lemma~6.5]{BodeSixOps} applies as it stands.
		
		Denote by $\underline W_V$ the sheaf associated
		with the constant presheaf with value $W$.
		As in the case of the sheaves $aP_U$ considered
		above, the exactness of sheafification and its
		compatibility with tensor products imply that
		$\underline W_V$ is flat over $K_V$.
		
		To relate $\underline W_V$ to the sheaf of
		differential operators, we use the equivalence
		of coefficient categories of
		Lemma~\ref{lem:coefficient-category} and work
		with coefficients in
		$\operatorname{Ind}(\operatorname{Ban}_K)$.
		In this setting, the canonical embedding into
		the left heart commutes with sheafification and
		with the sheaf tensor product
		\cite[Lemmas~3.18 and~3.33]{BodeSixOps}.
		In particular, it identifies the sheaf associated
		with a constant presheaf with the sheaf associated
		with its image under the canonical embedding.
		Applying these identifications to the local
		description of $\Dcap_Y$ in the proof of
		\cite[Lemma~6.5]{BodeSixOps}, we obtain an
		isomorphism of left $\mathcal O_V$-modules
		\[
		\Dcap_Y|_V
		\simeq
		\mathcal O_V\widetilde\otimes_{K_V}\underline W_V.
		\]
		Thus, for each right $\mathcal O_V$-module $A$,
		we have
		\begin{align*}
			A\widetilde\otimes_{\mathcal O_V}\Dcap_Y|_V
			&\simeq
			A\widetilde\otimes_{\mathcal O_V}
			(\mathcal O_V\widetilde\otimes_{K_V}\underline W_V)\\
			&\simeq
			A\widetilde\otimes_{K_V}\underline W_V.
		\end{align*}
		The flatness of $\underline W_V$ over $K_V$
		implies that $\Dcap_Y|_V$ is flat over
		$\mathcal O_V$. Covering $Y$ by such admissible
		affinoid opens, we deduce that $\Dcap_Y$ is flat
		as a left $\mathcal O_Y$-module. The restriction
		of scalars argument of (i), applied to the
		morphism $\mathcal O_Y\to\Dcap_Y$, now gives
		the homotopical flatness of $QM$ over
		$\mathcal O_Y$.
		
		Finally, given a quasi-isomorphism $v\colon M\to M'$,
		the naturality of the augmentations gives the
		commutative diagram
		\[
		\begin{CD}
			QM @>{Qv}>> QM'\\
			@VVV @VVV\\
			M @>{v}>> M'.
		\end{CD}
		\]
		Since the vertical morphisms and $v$ are
		quasi-isomorphisms, so is $Qv$. The same argument
		applies to the resolutions of bimodules, completing
		the proof.
	\end{proof}
	
	Having constructed resolutions which are homotopically flat
	over the sheaf of differential operators and over the
	structure sheaf, we now examine their behaviour under
	tensor products and inverse images. We shall use the
	cellular construction of these resolutions to describe a
	common category of models for both operations. This will
	allow us to obtain the associativity and symmetry
	isomorphisms of exterior products from the corresponding
	isomorphisms of tensor products over the structure sheaf.
	
	\begin{lemma}[Derived completed tensor products]
		\label{lem:derived-completed-tensor-products}
		Let $Y$ and $Z$ be smooth rigid analytic spaces.
		\begin{enumerate}
			\item[(i)] The derived completed tensor product
			over $\mathcal O_Y$, endowed with the diagonal
			action of $\Dcap_Y$, defines a symmetric monoidal
			structure on $\mathcal D_\infty(Y)$ with unit
			$\mathcal O_Y$. Its induced tensor product on
			$\mathscr D_{\rm amb}(Y)$ is the derived tensor
			product of \cite[Proposition~7.2]{BodeSixOps}.
			
			\item[(ii)] For every morphism $f:Y\to Z$,
			the unshifted inverse image $f^\dagger$ is
			symmetric monoidal. Its tensor comparison
			\begin{equation}\label{eq:derived-pullback-tensor}
				\mathrm{tc}_f:
				f^\dagger M
				\widetilde\otimes^{\mathbf L}_{\mathcal O_Y}
				f^\dagger N
				\xrightarrow{\sim}
				f^\dagger
				\left(
				M\widetilde\otimes^{\mathbf L}_{\mathcal O_Z}N
				\right)
			\end{equation}
			is compatible with the unit isomorphism
			$\mathrm{so}_f$ and with the composition
			isomorphisms $\pi_{f,g}$ of
			Lemma~\ref{lem:analytic-coefficients}.
			
			\item[(iii)] Denoting by $p_Y$ and $p_Z$ the
			projections of $Y\times Z$, the exterior product
			introduced at the beginning of
			Section~\ref{subsec:joint-localization} is naturally
			identified with
			\[
			M\boxtimes N\simeq
			p_Y^\dagger M
			\widetilde\otimes^{\mathbf L}_{\mathcal O_{Y\times Z}}
			p_Z^\dagger N
			\]
			and is exact in each variable. Under this
			identification, its associativity,
			symmetry and unit isomorphisms are induced by
			those of the internal tensor product and the
			monoidal structures of the inverse images.
		\end{enumerate}
	\end{lemma}
	
	\begin{proof}
		Let $\mathscr W_Y$ denote the class of
		quasi-isomorphisms in $\operatorname{Ch}(\mathcal A_Y)$.
		We consider the full subcategory $\mathcal F_Y$ of
		complexes $M$ such that, for every morphism $h:T\to Y$
		of smooth rigid analytic spaces, the complex $h^{-1}M$
		is homotopically flat over $h^{-1}\mathcal O_Y$.
		
		Let us first examine the resolutions constructed in
		Lemma~\ref{lem:homotopically-flat-resolutions}.
		Given an admissible open subset $U$ of $Y$ and an
		object $P\in\mathscr P$, we have, for every sheaf
		$\mathcal G$ of objects of $\mathcal V$ on $T$,
		\begin{align*}
			\operatorname{Hom}(h^{-1}a_YP_U,\mathcal G)
			&\simeq
			\operatorname{Hom}(a_YP_U,h_*\mathcal G)\\
			&\simeq
			\operatorname{Hom}_{\mathcal V}
			(P,\mathcal G(h^{-1}(U)))\\
			&\simeq
			\operatorname{Hom}
			(a_TP_{h^{-1}(U)},\mathcal G).
		\end{align*}
		Since these identifications are natural in $\mathcal G$,
		the Yoneda lemma gives
		\[
		h^{-1}a_YP_U\simeq a_TP_{h^{-1}(U)}.
		\]
		In particular, $h^{-1}a_YP_U$ is flat over $K_T$.
		
		Put $D=h^{-1}\Dcap_Y$ and $R=h^{-1}\mathcal O_Y$.
		The inverse image of sheaves is exact and strong
		symmetric monoidal
		\cite[discussion preceding Lemma~3.39 and Lemma~3.40]{BodeSixOps}.
		Since it also preserves coproducts,
		the cellular filtration of $QM$ induces a filtration
		of $h^{-1}QM$ whose successive quotients are direct
		sums of shifts of modules of the form
		\[
		D\widetilde\otimes_{K_T}a_TP_{h^{-1}(U)}.
		\]
		The argument of
		Lemma~\ref{lem:homotopically-flat-resolutions}(i)
		therefore shows that $h^{-1}QM$ is homotopically
		flat over $D$.
		
		To pass from $D$ to $R$, recall from the proof of
		Lemma~\ref{lem:homotopically-flat-resolutions}(iii) that locally on an
		affinoid open subset $V$ of $Y$ with free tangent
		sheaf we have an isomorphism of left
		$\mathcal O_V$-modules
		\[
		\Dcap_Y|_V\simeq
		\mathcal O_V\widetilde\otimes_{K_V}
		\underline W_V,
		\]
		where $W$ is flat in $\mathcal V$.
		The preceding calculation uses no property of $P$, so it holds for $W$.
		Applying it with $U=V$
		to the restriction of $h$ over $V$, we obtain
		\[
		D|_{h^{-1}(V)}
		\simeq
		R|_{h^{-1}(V)}
		\widetilde\otimes_{K_{h^{-1}(V)}}
		\underline W_{h^{-1}(V)}.
		\]
		Thus $D$ is flat as a left $R$-module.
		For an acyclic complex $A$ of right $R$-modules,
		the isomorphism
		\[
		A\widetilde\otimes_R h^{-1}QM
		\simeq
		(A\widetilde\otimes_R D)
		\widetilde\otimes_D h^{-1}QM
		\]
		shows that the complex on the left is acyclic.
		We have proved that $QM$ belongs to $\mathcal F_Y$.

		We shall also use this calculation for bimodules. Let
		$R_1,R_2$ be two sheaves of algebras on $Y$ and put
		$R'_i=h^{-1}R_i$. Suppose that $R_i$ and $R'_i$ are flat
		over $K_Y$ and $K_T$, respectively. The cells in the resolution
		of Lemma~\ref{lem:homotopically-flat-resolutions}(ii) become,
		up to shifts,
		\[
			R'_1\widetilde\otimes_{K_T}a_TP_{h^{-1}(U)}
			\widetilde\otimes_{K_T}R'_2 .
		\]
		Tensoring on the left with an acyclic right $R'_1$-complex
		leaves the last two factors, both flat over $K_T$.
		The same calculation on the right uses the first two factors.
		Since the filtration is split in each degree and filtered
		colimits are exact, the inverse image of the resolution
		is homotopically flat on either side.
		
		Denote by $\iota_Y$ the inclusion of $\mathcal F_Y$
		into $\operatorname{Ch}(\mathcal A_Y)$.
		The functorial augmentations of the resolutions
		give natural transformations
		\[
		\iota_YQ_Y\longrightarrow\operatorname{id},
		\qquad
		Q_Y\iota_Y\longrightarrow\operatorname{id},
		\]
		whose components are quasi-isomorphisms.
		Consequently the inclusion induces an equivalence
		of localizations
		\[
		\mathcal F_Y[\mathscr W_Y^{-1}]
		\simeq\mathcal D_\infty(Y),
		\]
		where on the left we restrict $\mathscr W_Y$ to
		the morphisms of $\mathcal F_Y$.
		
		\smallskip
		\noindent
		\emph{(i).}
		We endow the completed tensor product over
		$\mathcal O_Y$ with the diagonal differential action
		of \cite[Lemma~7.1 and Proposition~7.2]{BodeSixOps}.
		The associativity, symmetry and unit morphisms of
		the underlying coefficient tensor product respect
		this action.
		
		Indeed, locally on an affinoid with free tangent
		sheaf, the compatibility of these morphisms with
		the action of a tangent field $\partial$ follows from
		the Leibniz rule
		$\partial(l\otimes m)=\partial l\otimes m+l\otimes\partial m$.
		This formula is symmetric in the two factors, and
		both ways of iterating it on $l\otimes m\otimes n$
		give the sum of the three terms in which $\partial$
		acts on one factor. The unit morphism
		$a\otimes m\mapsto am$ takes
		$\partial(a)\otimes m+a\otimes\partial m$ to
		$\partial(am)$. To pass to completed operators on complete
		bornological modules, let us fix the tensor on which we
		evaluate the two actions. Their difference is a bounded
		linear map $\Lambda$ in the operator variable. If $\theta_N$ is the
		truncation of a completed operator $\theta$ through order $N$, the elements
		$\varpi^{-N}(\theta-\theta_N)$ form a bounded set, as in the proof of
		Lemma~\ref{lem:analytic-coefficients}. Since $\Lambda(\theta_N)=0$,
		the elements $\varpi^{-N}\Lambda(\theta)$ lie in a single bounded
		Banach disc. Thus $\Lambda(\theta)=0$. The universal property of
		the completed tensor product gives the desired identities.

		Let us explain how these compatibilities pass to the
		left heart. On an affinoid open subset $V$ with free
		tangent sheaf, put
		\[
		A=\mathcal O_Y(V),\qquad D=\Dcap_Y(V).
		\]
		By the construction of the diagonal action in
		\cite[Lemma~7.1]{BodeSixOps}, the tensor product of
		$D$-modules in the left heart is obtained by extending
		the corresponding tensor product of complete
		bornological modules. To extend the associativity
		constraint, we consider the two functors
		\[
		(L,M,N)\longmapsto
		(L\widetilde\otimes_A M)\widetilde\otimes_A N,
		\qquad
		(L,M,N)\longmapsto
		L\widetilde\otimes_A(M\widetilde\otimes_A N).
		\]
		Both preserve direct sums and cokernels in each
		variable. Moreover, the free modules
		\[
		L_J=D\widetilde\otimes_K I_{\mathcal E}(c_0(J))
		\]
		form a generating family and arise from complete
		bornological modules. By the proof of
		\cite[Lemma~6.5]{BodeSixOps}, $D\simeq A\widetilde\otimes_K K\{\partial\}$,
		and $K\{\partial\}$ is strongly flat over $K$, as recalled in the
		proof of Lemma~\ref{lem:analytic-coefficients}. Hence
		$N\widetilde\otimes_A D\simeq N\widetilde\otimes_K K\{\partial\}$
		for every complete bornological $A$-module $N$, and $D$ is
		strongly flat over $A$. The same holds for $L_J$ and
		for their iterated products over $A$, since the spaces
		$c_0(J)$ are strongly flat over $K$.

		Let us verify the two hypotheses of
		\cite[Lemma~3.13]{BodeSixOps} for $A$. The images of the
		monomials in a Tate presentation of $A$ have dense linear
		span. Thus $A$ is a Banach space of countable type over $K$.
		By \cite[Proposition~4.31 and the paragraph following it]{BodeSixOps},
		the derived tensor product of $A$ with itself over $K$ is
		strict and concentrated in degree zero, and the natural functor
		\[
			\operatorname{LH}\bigl(\operatorname{Mod}_{\mathcal E}(A)\bigr)
			\longrightarrow
			\operatorname{Mod}_{\mathcal V}(I_{\mathcal E}(A))
		\]
		is an equivalence. To see the comparison on our generators,
		put $W_J=I_{\mathcal E}(K\{\partial\}\widetilde\otimes_K c_0(J))$.
		Writing $A$ also for its image in $\mathcal V$, we have
		\begin{align*}
			L_J&\simeq A\widetilde\otimes_K W_J,\\
			L_J\widetilde\otimes_A L_{J'}
			&\simeq A\widetilde\otimes_K W_J\widetilde\otimes_K W_{J'}.
		\end{align*}
		Applying the comparison first to two factors and then to
		their product and the third factor identifies both
		parenthesizations with the image of the same bornological
		product. On elementary tensors each identification multiplies
		the three coefficients in $A$ and leaves the other factors
		in their given order.

		The associativity morphism on such triples is
		therefore $D$-linear by the preceding calculation.
		Taking presentations in each variable, we deduce
		the $D$-linearity of the associativity morphism
		for arbitrary modules. The same argument applies
		to the symmetry morphism, on pairs of generators,
		and to the unit morphism, on a single generator.
		
		These constructions commute with restriction,
		and sheafification is compatible with the tensor
		product by
		\cite[Lemmas~3.20 and~3.21]{BodeSixOps}.
		We thus obtain the corresponding constraints on
		$\mathcal A_Y$. Since the forgetful functor to
		$\mathcal O_Y$-modules is faithful, their coherence
		identities follow from those of the underlying
		coefficient tensor product.
		
		We now check that this tensor product restricts
		to $\mathcal F_Y$. Given $M,N\in\mathcal F_Y$
		and a morphism $h:T\to Y$, put
		$R=h^{-1}\mathcal O_Y$. We have
		\[
		h^{-1}
		(M\widetilde\otimes_{\mathcal O_Y}N)
		\simeq
		h^{-1}M\widetilde\otimes_R h^{-1}N.
		\]
		For every acyclic complex $A$ of right $R$-modules,
		the complex
		\[
		A\widetilde\otimes_R
		(h^{-1}M\widetilde\otimes_R h^{-1}N)
		\simeq
		(A\widetilde\otimes_R h^{-1}M)
		\widetilde\otimes_R h^{-1}N
		\]
		is acyclic. Hence
		$M\widetilde\otimes_{\mathcal O_Y}N\in\mathcal F_Y$.
		Moreover, $\mathcal O_Y$ belongs to $\mathcal F_Y$,
		since $h^{-1}\mathcal O_Y$ is flat over itself.
		
		If $u:M\to M'$ is a quasi-isomorphism in
		$\mathcal F_Y$, then
		\[
		\operatorname{Cone}
		(u\widetilde\otimes 1_N)
		\simeq
		\operatorname{Cone}(u)
		\widetilde\otimes_{\mathcal O_Y}N
		\]
		is acyclic for every $N\in\mathcal F_Y$.
		The same argument applies to the second variable.
		
		We may therefore localize the symmetric monoidal
		category $\mathcal F_Y$ at its quasi-isomorphisms
		as a symmetric monoidal category in the
		$\infty$-categorical sense
		\cite[Proposition~3.2.2]{HinichDK2016}.
		Transporting this structure along the equivalence
		above gives the symmetric monoidal structure
		on $\mathcal D_\infty(Y)$.
		
		On the homotopy category, the tensor product is
		computed by
		\[
		QM\widetilde\otimes_{\mathcal O_Y}QN.
		\]
		The augmentations of the resolutions identify
		this construction with the total left derived
		functor of the tensor product of differential
		modules of \cite[Proposition~7.2]{BodeSixOps}.
		
		\smallskip
		\noindent
		\emph{(ii).}
		Let $f:Y\to Z$ and write
		\[
		R=f^{-1}\mathcal O_Z,\qquad
		D=f^{-1}\Dcap_Z,\qquad B=\mathcal O_Y.
		\]
		Consider the functor on complexes
		\[
		F_f(M):=
		T_f\widetilde\otimes_D f^{-1}M.
		\]
		After forgetting the differential action, the
		definition of $T_f$ and the associativity of the
		ordinary relative tensor product give
		\begin{equation}\label{eq:ordinary-pullback-model}
			F_f(M)\simeq B\widetilde\otimes_R f^{-1}M.
		\end{equation}
		
		We first show that $F_f$ takes $\mathcal F_Z$
		into $\mathcal F_Y$. For a morphism $h:T\to Y$,
		applying $h^{-1}$ to
		\eqref{eq:ordinary-pullback-model} gives
		\[
		h^{-1}F_f(M)
		\simeq
		h^{-1}B
		\widetilde\otimes_{(fh)^{-1}\mathcal O_Z}
		(fh)^{-1}M.
		\]
		If $M\in\mathcal F_Z$, the last factor is
		homotopically flat over $(fh)^{-1}\mathcal O_Z$.
		Extension of scalars preserves homotopical flatness. Indeed,
		put $R_h=(fh)^{-1}\mathcal O_Z$ and $B_h=h^{-1}B$. For every acyclic
		complex $A$ of $B_h$-modules,
		$A\widetilde\otimes_{B_h}(B_h\widetilde\otimes_{R_h}(fh)^{-1}M)\simeq
		A\widetilde\otimes_{R_h}(fh)^{-1}M$ is acyclic. We deduce that
		$F_f(M)\in\mathcal F_Y$.
		
		Let $u:M\to N$ be a quasi-isomorphism in
		$\mathcal F_Z$. Its inverse image $f^{-1}u$
		is a quasi-isomorphism between homotopically
		flat $R$-complexes. Put
		\[
		C=\operatorname{Cone}(f^{-1}u).
		\]
		The complex $C$ is acyclic and homotopically
		flat over $R$. Taking a homotopically flat
		resolution $B'\to B$ of right $R$-modules,
		we obtain a quasi-isomorphism
		\[
		B'\widetilde\otimes_R C
		\longrightarrow
		B\widetilde\otimes_R C.
		\]
		Its source is acyclic by the homotopical flatness
		of $B'$. Thus its target is acyclic as well.
		The existence of $B'$ follows from
		Lemma~\ref{lem:homotopically-flat-resolutions}(i)
		applied to $R$, which is flat over $K_Y$ by
		Lemma~\ref{lem:coefficient-category}(iii) with $h=f$.
		
		By \eqref{eq:ordinary-pullback-model} and the
		exactness of the forgetful functor, $F_f(u)$
		is a quasi-isomorphism. We obtain in this way
		a functor of relative categories
		\[
		F_f:\mathcal F_Z\longrightarrow\mathcal F_Y.
		\]
		Since $f^{-1}QM$ is homotopically flat over $D$,
		the complex $F_f(QM)$ computes $f^\dagger M$.
		Hence the localization of $F_f$ identifies with
		the unshifted derived inverse image.
		
		Let us describe its monoidal structure.
		Under \eqref{eq:ordinary-pullback-model}, the
		ordinary tensor comparison is the coefficient
		isomorphism
		\begin{align*}
			&(B\widetilde\otimes_R f^{-1}M)
			\widetilde\otimes_B
			(B\widetilde\otimes_R f^{-1}N)\\
			&\qquad\xrightarrow{\sim}
			B\widetilde\otimes_R
			(f^{-1}M\widetilde\otimes_R f^{-1}N).
		\end{align*}
		On bornological modules it is given by
		\[
		(a\otimes m)\otimes(b\otimes n)
		\longmapsto ab\otimes(m\otimes n),
		\]
		with inverse
		\[
		a\otimes(m\otimes n)
		\longmapsto(a\otimes m)\otimes(1\otimes n).
		\]
		
		To check compatibility with the differential
		actions, let $z_1,\ldots,z_d$ be local coordinates
		on $Z$, and let $v$ be a tangent field on $Y$.
		Put $c_j=v(f^*z_j)$. By the formula for the
		transfer action, the image of
		$v((a\otimes m)\otimes(b\otimes n))$ under
		the tensor comparison is
		\begin{align*}
			&v(ab)\otimes(m\otimes n)\\
			&\quad+\sum_j abc_j
			\otimes(\partial_jm\otimes n)\\
			&\quad+\sum_j abc_j
			\otimes(m\otimes\partial_jn).
		\end{align*}
		This is precisely the action of $v$ on
		$ab\otimes(m\otimes n)$.
		Applying the estimate of (i) to the difference of the
		two actions, we obtain the same compatibility for completed
		operators on complete bornological modules.
		
		To pass to the left heart, let us consider the
		two bifunctors
		\begin{align*}
			G_f(M,N)
			&:=
			F_f(M)\widetilde\otimes_{\mathcal O_Y}F_f(N),\\
			H_f(M,N)
			&:=
			F_f(M\widetilde\otimes_{\mathcal O_Z}N).
		\end{align*}
		Both preserve direct sums and cokernels in each
		variable. Indeed, the inverse image of sheaves is
		exact and preserves colimits, whereas the relative
		tensor products are left adjoints.
		
		The coefficient comparison defines a natural
		isomorphism between the underlying
		$\mathcal O_Y$-modules of $G_f(M,N)$ and $H_f(M,N)$.
		To verify that it respects the differential actions,
		we compare the two morphisms
		\[
		\Dcap_Y\widetilde\otimes_{K_Y}G_f(M,N)
		\rightrightarrows H_f(M,N)
		\]
		obtained by applying the differential action before
		or after the coefficient comparison.
		
		These morphisms are natural in both variables,
		and their source and target preserve direct sums
		and cokernels in each variable. Consequently, their
		equality can be checked on a generating family.
		We take the generators
		\[
		\Dcap_Z\widetilde\otimes_{K_Z}a_ZP_U,
		\qquad P\in\mathscr P,
		\]
		introduced in
		Lemma~\ref{lem:homotopically-flat-resolutions},
		where $U$ runs through the admissible open subsets
		of $Z$.
		
		Let us take two such generators, indexed by $(P,U)$ and
		$(P',U')$. Set $V=f^{-1}(U\cap U')$. Since inverse image
		takes $a_ZP_U$ to $a_YP_{f^{-1}(U)}$, the common source
		of our two action morphisms has the form
		\[
		 E\widetilde\otimes_{K_Y}a_Y(P\widetilde\otimes_K P')_V,
		 \qquad
		 E=\Dcap_Y\widetilde\otimes_{K_Y}
		      (T_f\widetilde\otimes_B T_f).
		\]
		Here we have used
		\cite[Lemmas~3.20 and~3.21]{BodeSixOps}.
		Writing $P''=P\widetilde\otimes_K P'$ and $H=H_f(M,N)$,
		the tensor--Hom adjunction gives
		\[
			\operatorname{Hom}(E\widetilde\otimes_{K_Y}a_Y(P'')_V,H)
			\simeq\operatorname{Hom}_{\mathcal V}
			\bigl(P'',\mathcal Hom_{K_Y}(E,H)(V)\bigr).
		\]
		Thus it suffices to compare the two morphisms over $V$.

		On $V$ choose coordinate affinoids mapping into coordinate
		affinoids of $U\cap U'$. Write $W=I_{\mathcal E}(K\{\partial\})$
		for the constant-coefficient series on the latter chart.
		By the local description of $\Dcap_Z$ used above,
		$T_f\simeq B\widetilde\otimes_{K_Y}\underline W$ as a left
		$B$-module on the chosen chart. Hence
		the two coefficient modules being compared are obtained
		from the same expression
		\[
		 B\widetilde\otimes_{K_Y}
		 \underline{W\widetilde\otimes_K P\widetilde\otimes_K
		             W\widetilde\otimes_K P'} .
		\]
		In the second expression one first tensors the two free
		modules over $\mathcal O_Z$ and then extends scalars.
		We may take $P=P_J$ and $P'=P_{J'}$, since the other
		generators are retracts of finite sums of these.
		By the strong flatness of $K\{\partial\}$ and of the
		$c_0(J)$, the presheaf presentations of these displayed
		products on the coordinate basis come from completed
		bornological products, as in (i). The two actions on
		these presentations agree by the calculation with $v$
		above. Passing to the associated sheaves gives the
		desired equality on $V$ and hence on $Y$.
		Taking presentations in each variable, we obtain
		the same equality for arbitrary objects of
		$\mathcal A_Z$. Hence the coefficient comparison
		is an isomorphism of $\Dcap_Y$-modules.
		
		The unit comparison is the canonical
		isomorphism
		\[
		B\widetilde\otimes_R R\xrightarrow{\sim}B.
		\]
		The associativity, symmetry and unit identities
		of these comparisons are those of extension
		of scalars. They therefore hold in the
		differential-module category.
		
		For composable morphisms $f:Y\to Z$ and
		$g:Z\to W$, the composition comparison on
		these models is induced by
		\[
		a\otimes(b\otimes m)
		\longmapsto af^*(b)\otimes m.
		\]
		Denote this composition comparison by
		\[
		\gamma_{f,g}:F_fF_g\xrightarrow{\sim}F_{gf}.
		\]
		Let us identify its localization with the
		composition isomorphism constructed in
		Lemma~\ref{lem:analytic-coefficients}.
		
		Given $M\in\operatorname{Ch}(\mathcal A_W)$,
		we choose the functorial resolution
		$\varepsilon_M:QM\to M$ of
		Lemma~\ref{lem:homotopically-flat-resolutions}.
		Since $QM$ belongs to $\mathcal F_W$ and
		$F_g$ takes $\mathcal F_W$ into $\mathcal F_Z$,
		the augmentation
		\[
		\varepsilon_{F_g(QM)}:
		Q(F_g(QM))\longrightarrow F_g(QM)
		\]
		is a quasi-isomorphism between objects of
		$\mathcal F_Z$. Applying $F_f$ and composing
		with $\gamma_{f,g}(QM)$, we obtain
		\[
		\begin{tikzcd}[column sep=large]
			F_f(Q(F_g(QM)))
			\arrow[r,"F_f(\varepsilon_{F_g(QM)})"]
			&
			F_f(F_g(QM))
			\arrow[r,"\gamma_{f,g}(QM)"]
			&
			F_{gf}(QM).
		\end{tikzcd}
		\]
		The first morphism is a quasi-isomorphism
		by the preceding construction of $F_f$,
		whereas the second is an isomorphism.
		
		The complexes at the two ends represent
		$f^\dagger g^\dagger M$ and $(gf)^\dagger M$.
		To identify the arrow between them, choose a cellular
		bimodule resolution $\widetilde T_g\to T_g$ on $Z$ and put
		\[
		 L=\widetilde T_g\widetilde\otimes_{g^{-1}\Dcap_W}g^{-1}QM.
		\]
		Write $\lambda:L\to F_g(QM)$ for the augmentation.
		It is a quasi-isomorphism since $g^{-1}QM$ is homotopically
		flat over $g^{-1}\Dcap_W$. Let us check that $L\in\mathcal F_Z$.
		For $h:T\to Z$ put $D_h=h^{-1}\Dcap_Z$ and
		$D'_h=(gh)^{-1}\Dcap_W$. Both algebras are flat over $K_T$
		by Lemma~\ref{lem:coefficient-category}(iii). For an acyclic
		complex $A$ of right $D_h$-modules we have
		\[
			A\widetilde\otimes_{D_h}h^{-1}L
			\simeq
			\bigl(A\widetilde\otimes_{D_h}h^{-1}\widetilde T_g\bigr)
			\widetilde\otimes_{D'_h}(gh)^{-1}QM .
		\]
		The term in parentheses is acyclic by the calculation with
		bimodule cells at the beginning of the proof. The last tensor
		preserves acyclicity by the same calculation for left modules.
		Restriction of scalars from $D_h$ to $h^{-1}\mathcal O_Z$
		now gives the assertion.

		By naturality of $\varepsilon$ the square
		\[
		\begin{tikzcd}
			QL\arrow[r,"Q\lambda"]\arrow[d,"\varepsilon_L"']&
			Q(F_g(QM))\arrow[d,"\varepsilon_{F_g(QM)}"]\\
			L\arrow[r,"\lambda"']&F_g(QM)
		\end{tikzcd}
		\]
		commutes in $\operatorname{Ch}(\mathcal A_Z)$. All four arrows
		are quasi-isomorphisms in $\mathcal F_Z$ and remain so after
		applying $F_f$. We may therefore compute the preceding composite
		on $F_f(L)$. Writing $D'=(gf)^{-1}\Dcap_W$, we obtain
		\[
		 \bigl(T_f\widetilde\otimes_D f^{-1}\widetilde T_g\bigr)
		 \widetilde\otimes_{D'}(gf)^{-1}QM
		 \longrightarrow
		 T_{gf}\widetilde\otimes_{D'}(gf)^{-1}QM .
		\]
		It is the augmentation on $f^{-1}\widetilde T_g$ followed by the
		ordinary transfer contraction of
		Lemma~\ref{lem:analytic-coefficients}, tensored with the identity
		of $(gf)^{-1}QM$. Indeed $f^{-1}\widetilde T_g$ is homotopically flat on
		the left over $D$, and the last factor is homotopically flat
		on the left over $D'$. The contraction is a morphism of
		$(\Dcap_Y,D')$-bimodules. Thus this arrow represents $\pi_{f,g}$ in the
		differential-module category itself. To see its effect
		on coefficients, put
		\[
		R=f^{-1}\mathcal O_Z,\qquad
		S=(gf)^{-1}\mathcal O_W,\qquad
		B=\mathcal O_Y.
		\]
		The underlying coefficient complex of
		$F_fF_g(QM)$ is canonically identified with
		\[
		B\widetilde\otimes_R
		\bigl(R\widetilde\otimes_S(gf)^{-1}QM\bigr).
		\]
		Under this identification, the composition
		comparison is the composite of the associativity
		and unit morphisms
		\begin{align*}
			B\widetilde\otimes_R
			\bigl(R\widetilde\otimes_S(gf)^{-1}QM\bigr)
			&\xrightarrow{\sim}
			(B\widetilde\otimes_R R)
			\widetilde\otimes_S(gf)^{-1}QM\\
			&\xrightarrow{\sim}
			B\widetilde\otimes_S(gf)^{-1}QM.
		\end{align*}
		These morphisms represent the coefficient
		comparison $\mu_M$ of
		\eqref{eq:pullback-composition}, since
		$(gf)^{-1}QM$ is homotopically flat over $S$
		and $F_g(QM)$ belongs to $\mathcal F_Z$.
		
		For the unit comparison, the same construction
		applied to $\mathcal O_Z$ gives
		\[
		F_f(Q\mathcal O_Z)
		\xrightarrow{F_f(\varepsilon_{\mathcal O_Z})}
		F_f(\mathcal O_Z)
		\xrightarrow{\sim}\mathcal O_Y.
		\]
		The first morphism is a quasi-isomorphism
		because $\mathcal O_Z$ belongs to $\mathcal F_Z$,
		and the second is induced by coefficient
		multiplication. We recover in this way the
		isomorphism $\mathrm{so}_f$ of
		Lemma~\ref{lem:analytic-coefficients}.
		
		For three composable morphisms $f,g,h$, both
		compositions of these comparisons are induced
		by the map
		\[
		a\otimes(b\otimes(c\otimes m))
		\longmapsto
		af^*(b)(gf)^*(c)\otimes m.
		\]
		Moreover, the compatibility between composition
		and the tensor comparisons follows from
		\[
		(af^*(b))(a'f^*(b'))
		=aa'f^*(bb').
		\]
		Together with the corresponding identity for
		the unit, these calculations give the coherence
		of the monoidal inverse images with composition.
		
		Localizing the monoidal functors $F_f$ and
		their composition comparisons gives
		\eqref{eq:derived-pullback-tensor}, with the
		asserted compatibilities.
		
		\smallskip
		\noindent
		\emph{(iii).}
		Put $R_Y=p_Y^{-1}\mathcal O_Y$ and
		$R_Z=p_Z^{-1}\mathcal O_Z$, so that
		$\mathcal R_{Y,Z}=R_Y\widetilde\otimes_KR_Z$.
		Given $M\in\mathcal F_Y$ and $N\in\mathcal F_Z$,
		the complexes $p_Y^{-1}M$ and $p_Z^{-1}N$ are
		homotopically flat over $R_Y$ and $R_Z$,
		respectively, and hence over $K_{Y\times Z}$.
		For an acyclic complex $A$ of
		$\mathcal R_{Y,Z}$-modules, the complex
		\[
		A\widetilde\otimes_{\mathcal R_{Y,Z}}
		(p_Y^{-1}M\widetilde\otimes_Kp_Z^{-1}N)
		\simeq
		(A\widetilde\otimes_{R_Y}p_Y^{-1}M)
		\widetilde\otimes_{R_Z}p_Z^{-1}N
		\]
		is acyclic. Thus $M\boxtimes N$ is represented by
		$\mathcal O_{Y\times Z}
		\widetilde\otimes_{\mathcal R_{Y,Z}}
		(p_Y^{-1}M\widetilde\otimes_Kp_Z^{-1}N)$,
		and the associativity of the relative tensor
		products gives the isomorphism
		\begin{align*}
			F_{p_Y}(M)
			\widetilde\otimes_{\mathcal O_{Y\times Z}}
			F_{p_Z}(N)
			&\xrightarrow{\sim}
			\mathcal O_{Y\times Z}
			\widetilde\otimes_{\mathcal R_{Y,Z}}
			(p_Y^{-1}M\widetilde\otimes_Kp_Z^{-1}N),\\
			(a\otimes m)\otimes(b\otimes n)
			&\longmapsto ab\otimes(m\otimes n).
		\end{align*}
		In local coordinates $y_i$ on $Y$ and $z_j$ on $Z$,
		a tangent field $v$ on $Y\times Z$ acts on the
		right-hand side by
		\begin{align*}
			v\bigl(c\otimes(m\otimes n)\bigr)
			&=v(c)\otimes(m\otimes n)
			+\sum_i c\,v(p_Y^*y_i)\otimes(\partial_{y_i}m\otimes n)\\
			&\quad+\sum_j c\,v(p_Z^*z_j)\otimes(m\otimes\partial_{z_j}n),
		\end{align*}
		which corresponds to the diagonal action on the
		left-hand side. The passage to completed operators
		and to the left heart is the one of (ii). This is the
		comparison of \cite[Lemma~3.7]{BodeHolonomic},
		written with unshifted inverse images.
		
		On the categories of models the exterior product
		is therefore given by
		\[
		(M,N)\longmapsto
		F_{p_Y}(M)
		\widetilde\otimes_{\mathcal O_{Y\times Z}}
		F_{p_Z}(N).
		\]
		This construction preserves quasi-isomorphisms
		and mapping cones in each variable, and hence
		induces an exact functor in each variable on
		the derived categories.
		
		For three smooth rigid analytic spaces
		$Y_1,Y_2,Y_3$, put $T=Y_1\times Y_2\times Y_3$ and denote
		by $q_1,q_2,q_3$ the projections onto the
		respective factors. Using the tensor and
		composition comparisons of (ii), we identify
		the two parenthesizations of the exterior
		product of $L,M,N$ with
		\[
		q_1^\dagger L
		\widetilde\otimes^{\mathbf L}_{\mathcal O_T}
		q_2^\dagger M
		\widetilde\otimes^{\mathbf L}_{\mathcal O_T}
		q_3^\dagger N,
		\]
		using the associativity of the internal tensor
		product. This gives the exterior associator.
		
		Similarly, if
		$\tau:Y\times Z\to Z\times Y$ interchanges
		the factors, the symmetry isomorphism
		\[
		M\boxtimes N
		\xrightarrow{\sim}
		\tau^\dagger(N\boxtimes M)
		\]
		is induced by the Koszul symmetry on complexes.
		The unit isomorphisms are obtained by taking
		the exterior product with
		$\mathcal O_{\operatorname{Sp}K}$.
		
		Since the comparisons of (ii) are compatible
		with composition and with the monoidal
		structures, the coherence identities for
		these exterior products are induced by those
		of the internal tensor products on the
		categories of models. They are preserved
		by localization.
	\end{proof}

	Having described the tensor product over the
	structure sheaf, we turn to relative tensor products
	over sheaves of algebras. Our aim is to describe the
	associativity isomorphisms that will intervene in the
	composition of transfer bimodules. To this end, we
	associate a simplicial object with each relative
	tensor product and examine how its realization
	behaves when several intermediate algebras occur.
	
	\begin{lemma}[Associativity of relative tensor products]
		\label{lem:relative-tensor-associativity}
		Let $T$ be a smooth rigid analytic space and let
		$A,R,S,B$ be sheaves of algebras in $\mathcal V$,
		flat over $K_T$.
		
		\begin{enumerate}
			\item[(i)]
			For complexes $M$ and $N$ of $(A,R)$-
			and $(R,B)$-bimodules, respectively, there
			is a natural equivalence
			\begin{equation}
				\label{eq:derived-relative-bar}
				M\widetilde\otimes_R^{\mathbf L}N
				\simeq
				\left|
				[q]\longmapsto
				M\widetilde\otimes_{K_T}^{\mathbf L}
				R^{\widetilde\otimes_{K_T}^{\mathbf L}q}
				\widetilde\otimes_{K_T}^{\mathbf L}N
				\right|
			\end{equation}
			in the derived category of
			$(A,B)$-bimodules. Here the realization is computed on
			homotopically flat models of $M$ and $N$, by the direct-sum
			totalization of the normalized complex described in the proof.
			It does not depend on the choice of models.
			
			\item[(ii)]
			Given complexes $M,N,P$ of $(A,R)$-,
			$(R,S)$- and $(S,B)$-bimodules,
			respectively, there is a natural
			equivalence
			\begin{equation}
				\label{eq:relative-tensor-associativity}
				\begin{aligned}
					(M\widetilde\otimes_R^{\mathbf L}N)
					\widetilde\otimes_S^{\mathbf L}P
					\xrightarrow{\sim}
					M\widetilde\otimes_R^{\mathbf L}
					(N\widetilde\otimes_S^{\mathbf L}P).
				\end{aligned}
			\end{equation}
			These equivalences respect the exterior
			actions, commute with restriction and
			satisfy the associativity and unit
			coherences for iterated relative tensor
			products.
			
			\item[(iii)]
			When $R$ comes from a sheaf of algebras in the
			quasi-abelian category of \cite[Proposition~3.35]{BodeSixOps},
			\eqref{eq:derived-relative-bar} computes the functor
			of that proposition after forgetting the exterior actions.
			Under the hypotheses of
			\cite[Proposition~3.36]{BodeSixOps},
			this identification is compatible with
			the comparison with the bounded-above
			quasi-abelian derived tensor product.
		\end{enumerate}
	\end{lemma}
	
	\begin{proof}
		By
		Lemma~\ref{lem:homotopically-flat-resolutions},
		we may choose functorial quasi-isomorphisms
		\[
		QM\longrightarrow M,\qquad
		QN\longrightarrow N
		\]
		in the respective categories of bimodules,
		with $QM$ and $QN$ homotopically flat over
		$K_T$ and over the algebras acting on either
		side. In particular, the complex
		\[
		QM\widetilde\otimes_R QN
		\]
		represents the derived relative tensor
		product and carries the induced exterior
		$A$- and $B$-actions.
		
		\smallskip
		\noindent
		\emph{(i).}
		Let us consider the simplicial complex
		\[
		\operatorname{Bar}_q(QM,R,QN)
		:=
		QM\widetilde\otimes_{K_T}
		R^{\widetilde\otimes_{K_T}q}
		\widetilde\otimes_{K_T}QN,
		\qquad q\geq 0,
		\]
		where the zeroth tensor power of $R$ is
		$K_T$. The two exterior face morphisms
		are induced by the right $R$-action on
		$QM$ and the left $R$-action on $QN$,
		while the intermediate face morphisms
		are induced by multiplication in $R$.
		Inserting the unit of $R$ gives the
		degeneracy morphisms. Since the two
		exterior actions commute with the
		$R$-actions, this is a simplicial object
		in complexes of $(A,B)$-bimodules.
		
		We use the direct-sum totalization of
		the normalized simplicial chain complex
		to compute its realization. More precisely,
		if $C_\bullet$ is a simplicial cochain
		complex and $\mathrm N_q(C_\bullet)$
		denotes its normalized complex in
		simplicial degree $q$, we put
		\[
		|C_\bullet|^n
		=
		\bigoplus_{q\geq 0}
		\mathrm N_q(C_\bullet)^{n+q}.
		\]
		On the summand of simplicial degree $q$,
		the total differential is
		\[
		d_{\mathrm{tot}}
		=
		(-1)^q d_{\mathrm{int}}
		+d_{\mathrm{simp}},
		\]
		where $d_{\mathrm{simp}}$ is induced by
		the alternating sum of the face morphisms.
		
		The normalization in each simplicial
		degree is a natural direct summand.
		Consequently, a degreewise quasi-isomorphism
		of simplicial complexes induces a
		quasi-isomorphism on realizations. Indeed,
		the filtration of the realization by
		simplicial degree has successive quotients
		given by the shifted normalized complexes.
		The assertion follows first for each
		finite stage and then for their union,
		since filtered colimits are exact in
		the coefficient categories under
		consideration.
		
		To identify the realization of the bar
		construction, we first consider the
		augmented simplicial complex
		\[
		\operatorname{Bar}_q(R,R,QN)
		=
		R\widetilde\otimes_{K_T}
		R^{\widetilde\otimes_{K_T}q}
		\widetilde\otimes_{K_T}QN
		\longrightarrow QN
		\]
		in $(R,B)$-bimodules. Its augmentation
		is induced by the left $R$-action on
		$QN$. After forgetting the left
		$R$-action, inserting the unit in the
		first position gives an extra degeneracy.
		The resulting contraction of the augmented
		simplicial chain complex commutes with
		the internal differentials and therefore
		gives a contraction of its augmented
		total complex with the above sign
		convention.
		
		Since the forgetful functor is exact
		and conservative, the augmentation
		\[
		\left|\operatorname{Bar}_\bullet(R,R,QN)\right|
		\longrightarrow QN
		\]
		is a quasi-isomorphism of complexes
		of $(R,B)$-bimodules.
		
		Applying $QM\widetilde\otimes_R(-)$,
		which preserves quasi-isomorphisms by
		the homotopical flatness of $QM$, we
		obtain a quasi-isomorphism
		\[
		QM\widetilde\otimes_R
		\left|\operatorname{Bar}_\bullet(R,R,QN)\right|
		\longrightarrow
		QM\widetilde\otimes_R QN.
		\]
		The relative tensor product commutes
		with direct sums and with the split
		projections defining normalization.
		Moreover, for a complex $L$ with a
		right $B$-action, the unit equivalence
		gives
		\[
		QM\widetilde\otimes_R
		(R\widetilde\otimes_{K_T}L)
		\simeq
		QM\widetilde\otimes_{K_T}L.
		\]
		On the summand of simplicial degree $q$, the map
		from $QM\widetilde\otimes_R|\operatorname{Bar}_\bullet(R,R,QN)|$
		to the realization with $QM$ in the first position
		uses the sign $(-1)^{q|m|}$ on a homogeneous element $m$
		of $QM$. Indeed, the sign changes by $(-1)^q$ on replacing $m$
		by $dm$, and by $(-1)^{|m|}$ on passing from $q$ to $q-1$.
		These are precisely the signs of the internal differential
		in the realization and of the second differential in the
		tensor product, respectively. We thus obtain the quasi-isomorphism
		\[
		\Theta_R:
		\left|\operatorname{Bar}_\bullet(QM,R,QN)\right|
		\longrightarrow
		QM\widetilde\otimes_R QN.
		\]
		
		The simplicial augmentation inducing
		$\Theta_R$ is given in degree $q$ by
		the balanced morphism
		\[
		m\otimes r_1\otimes\cdots\otimes r_q
		\otimes n
		\longmapsto
		(mr_1\cdots r_q)\otimes_R n.
		\]
		On the normalized total complex,
		$\Theta_R$ is induced by the balanced
		quotient in simplicial degree zero
		and vanishes in positive simplicial
		degrees. In particular, it respects
		both exterior actions.
		
		The flatness of $R$ over $K_T$ and
		the homotopical flatness of $QM$ and
		$QN$ over $K_T$ allow us to identify
		each term of the simplicial complex
		with the corresponding derived tensor
		product over $K_T$. These identifications
		are compatible with the face and
		degeneracy morphisms. The inverse of
		the equivalence induced by $\Theta_R$
		in the derived category is therefore
		the equivalence \eqref{eq:derived-relative-bar}.
		For another such resolution $M'\to M$, the two arrows
		$M'\leftarrow Q(M')\to QM$ are quasi-isomorphisms, by
		naturality of the augmentation. The same holds for $N$.
		In each simplicial degree tensoring these arrows with the
		remaining factors preserves quasi-isomorphisms over $K_T$.
		On the balanced products the same assertion follows from
		flatness in the homotopical sense over $R$ of the opposite
		factor. The augmentations commute with these comparisons.
		Thus the identification is independent of the models.
		
		\smallskip
		\noindent
		\emph{(ii).}
		Given $M,N,P$ as in the statement,
		we choose homotopically flat resolutions
		in the three categories of bimodules
		and form the bisimplicial complex
		\begin{align*}
			C_{p,q}
			&:=
			QM\widetilde\otimes_{K_T}
			R^{\widetilde\otimes_{K_T}p}
			\widetilde\otimes_{K_T}QN\\
			&\qquad\widetilde\otimes_{K_T}
			S^{\widetilde\otimes_{K_T}q}
			\widetilde\otimes_{K_T}QP.
		\end{align*}
		The simplicial structures in the first
		and second variables are induced by
		the bar constructions over $R$ and
		$S$, respectively. They commute because
		the left $R$-action and the right
		$S$-action on $QN$ commute.
		
		Before realizing this object, let us
		examine the homotopical flatness of
		the intermediate relative tensor
		products. For an acyclic complex $L$
		of left $S$-modules, ordinary
		associativity gives
		\[
		(QM\widetilde\otimes_R QN)
		\widetilde\otimes_S L
		\simeq
		QM\widetilde\otimes_R
		(QN\widetilde\otimes_S L).
		\]
		The complex $QN\widetilde\otimes_S L$
		is an acyclic complex of left
		$R$-modules, so the right-hand side
		is acyclic by the homotopical flatness
		of $QM$ over $R$. Hence
		$QM\widetilde\otimes_R QN$ is
		homotopically flat as a right
		$S$-module. The same argument shows
		that $QN\widetilde\otimes_S QP$ is
		homotopically flat as a left
		$R$-module.
		
		The intermediate relative tensor
		products are also homotopically flat
		over $K_T$. Indeed, for an acyclic
		complex $E$ of $K_T$-modules we have
		\[
		(QM\widetilde\otimes_R QN)
		\widetilde\otimes_{K_T}E
		\simeq
		QM\widetilde\otimes_R
		(QN\widetilde\otimes_{K_T}E),
		\]
		and the right-hand side is acyclic.
		The same argument applies to
		$QN\widetilde\otimes_S QP$.
		
		We may now apply the augmentation of
		(i) in the first simplicial direction.
		For each $q$, the complex
		\[
		S^{\widetilde\otimes_{K_T}q}
		\widetilde\otimes_{K_T}QP
		\]
		is homotopically flat over $K_T$.
		Tensoring $\Theta_R$ with this complex
		therefore gives a quasi-isomorphism
		\[
		|C_{\bullet,q}|_p
		\longrightarrow
		(QM\widetilde\otimes_R QN)
		\widetilde\otimes_{K_T}
		S^{\widetilde\otimes_{K_T}q}
		\widetilde\otimes_{K_T}QP.
		\]
		These quasi-isomorphisms commute with
		the simplicial structure in the
		$q$-direction. Realizing in that
		direction and applying $\Theta_S$,
		we obtain
		\[
		\left||C_{\bullet,\bullet}|_p\right|_q
		\simeq
		(QM\widetilde\otimes_R QN)
		\widetilde\otimes_S QP.
		\]
		Interchanging the roles of the two
		simplicial directions gives
		\[
		\left||C_{\bullet,\bullet}|_q\right|_p
		\simeq
		QM\widetilde\otimes_R
		(QN\widetilde\otimes_S QP).
		\]
		
		To compare these two realizations,
		we consider the double normalization
		of $C_{\bullet,\bullet}$. With the
		first order of realization, its
		total differential on the summand
		of bidegree $(p,q)$ is
		\[
		(-1)^{p+q}d_{\mathrm{int}}
		+(-1)^q d_p+d_q.
		\]
		With the second order, it is
		\[
		(-1)^{p+q}d_{\mathrm{int}}
		+d_p+(-1)^p d_q.
		\]
		Multiplication by $(-1)^{pq}$ on the
		summand of bidegree $(p,q)$ identifies
		the two total complexes. This is the
		usual interchange of the two
		simplicial directions in the
		realization over
		$\Delta^{\mathrm{op}}\times
		\Delta^{\mathrm{op}}$.
		
		Both augmentations vanish on the
		normalized summands of positive
		simplicial degree. On the summand
		of bidegree $(0,0)$, they are the
		two balanced quotient morphisms
		\begin{align*}
			m\otimes n\otimes z
			&\longmapsto
			(m\otimes_R n)\otimes_S z,\\
			m\otimes n\otimes z
			&\longmapsto
			m\otimes_R(n\otimes_S z).
		\end{align*}
		The ordinary associativity morphism
		identifies these quotient morphisms.
		Consequently, the equivalence obtained
		by interchanging the two realizations
		is represented by
		\[
		(QM\widetilde\otimes_R QN)
		\widetilde\otimes_S QP
		\xrightarrow{\sim}
		QM\widetilde\otimes_R
		(QN\widetilde\otimes_S QP).
		\]
		Passing to the derived category gives
		\eqref{eq:relative-tensor-associativity}.
		
		For a sequence of bimodules over
		several intermediate algebras, we
		introduce one simplicial direction
		for each intermediate algebra.
		Repeating the preceding argument,
		every parenthesization of the
		relative tensor product is obtained
		from the realization of this common
		multisimplicial object. On a summand of multidegree
		$(q_1,\ldots,q_s)$, an adjacent interchange of directions
		$i,j$ contributes $(-1)^{q_iq_j}$. Each pair reversed by
		a permutation contributes once modulo two, so the total
		sign does not depend on the chain of adjacent interchanges
		that realizes the permutation. The composites of the
		augmentations in all directions vanish away from multidegree
		zero. In multidegree zero they induce the same quotient by the balancing relations.
		Consequently, on the resolved bimodules the pentagon is
		the pentagon for ordinary relative tensor products.
		
		The unit equivalences are induced by
		the action morphisms
		\[
		M\widetilde\otimes_R R
		\xrightarrow{\sim}M,
		\qquad
		R\widetilde\otimes_R N
		\xrightarrow{\sim}N.
		\]
		Since the regular bimodule is
		homotopically flat over $R$ on
		either side, these morphisms compute
		the derived unit equivalences.
		Their compatibility with the
		associativity equivalences follows
		from the corresponding identities
		on the complexes of bimodules.
		
		Let us finally consider restriction
		to an admissible open subset $V$
		of $T$. Restriction is exact and
		commutes with relative tensor
		products and direct sums. Moreover,
		the restriction of a cellular
		resolution constructed in
		Lemma~\ref{lem:homotopically-flat-resolutions}
		retains its cellular filtration:
		a cell associated with an admissible
		open subset $U$ restricts to the
		corresponding cell associated with
		$U\cap V$. The restricted resolution
		is therefore homotopically flat over
		the restricted algebras.
		
		We may consequently use the
		restrictions of $QM,QN,QP$ as models
		for the restricted complexes.
		The simplicial structures and their
		augmentations restrict to the
		corresponding structures and
		augmentations over $V$. This gives
		the compatibility with restriction,
		independently of the choice of
		homotopically flat models on $V$.
		
		\smallskip
		\noindent
		\emph{(iii).}
		To compare the functors, first forget the exterior actions.
		For a quasi-isomorphism between homotopically flat right
		$R$-complexes, tensoring with a homotopically flat left
		$R$-complex preserves its cone and its acyclicity. The same
		holds in the other variable. Every pair admits the functorial
		replacement of Lemma~\ref{lem:homotopically-flat-resolutions},
		and its augmentation on a pair of such models is already a
		quasi-isomorphism between them. Restriction to these pairs
		therefore computes the total left derived functor. When
		$R=I(R_0)$ as in \cite[Proposition~3.35]{BodeSixOps}, uniqueness
		of the derived functor identifies it with the functor there.
		The bimodule resolutions in (i) compute the same underlying
		product and $\Theta_R$ is itself a bimodule map.

		For the bounded-above comparison of
		\cite[Proposition~3.36]{BodeSixOps}, take the resolutions
		from the classes $\mathcal F^r,\mathcal F^l$ used in its
		proof. For these terms the comparison with the image of
		the ordinary quasi-abelian product is an isomorphism by
		the defining property of the classes. In each total degree
		only finitely many pairs occur. The derived comparison of
		that proposition, followed by \eqref{eq:derived-relative-bar},
		gives the assertion.
	\end{proof}

	The description of relative tensor products given
	above allows us to examine the composition of
	transfer bimodules. Given two composable morphisms,
	we first construct a contraction of the corresponding
	transfer bimodules and then use the projection
	morphism to compare the successive direct images
	with the direct image along the composite morphism.
	By considering three composable morphisms, we will
	see how the associativity of the contractions
	induces the associativity of the direct-image
	comparisons.
	
	\begin{lemma}[Composition of transfer bimodules]
		\label{lem:transfer-composition}
		Let $f:Y\to Z$ and $g:Z\to W$ be morphisms
		of smooth rigid analytic spaces.
		
		\begin{enumerate}
			\item[(i)]
			There is a natural contraction
			\begin{equation}
				\label{eq:transfer-contraction}
				c_{g,f}:
				T_f
				\widetilde\otimes^{\mathbf L}_{f^{-1}\Dcap_Z}
				f^{-1}T_g
				\longrightarrow T_{gf}
			\end{equation}
			in the derived category of
			$(\Dcap_Y,(gf)^{-1}\Dcap_W)$-bimodules,
			and it is an isomorphism.
			These contractions are compatible with
			restriction, composition and the regular
			transfer bimodules associated with identity
			morphisms.
			
			\item[(ii)]
			The contraction \eqref{eq:transfer-contraction}
			induces a natural transformation
			\begin{equation}
				\label{eq:direct-compositor}
				u_{g,f}:g_+f_+\longrightarrow(gf)_+.
			\end{equation}
			This is the direct-image comparison of
			\cite[Lemma~7.7]{BodeSixOps}.
			It is an isomorphism under the hypotheses
			of \cite[Lemma~7.8 and Corollary~9.8]{BodeSixOps}.
			
			\item[(iii)]
			For three composable morphisms
			\[
			Y\xrightarrow{f}Z\xrightarrow{g}W
			\xrightarrow{h}V,
			\]
			the direct-image comparisons satisfy
			\begin{equation}
				\label{eq:direct-image-associativity}
				u_{h,gf}\circ h_+(u_{g,f})
				=
				u_{hg,f}\circ(u_{h,g}f_+).
			\end{equation}
			For an identity morphism, the corresponding
			comparisons are the unit isomorphisms
			of the direct-image functors.
		\end{enumerate}
	\end{lemma}
	
	\begin{proof}
		\emph{(i).}
		Recall that the transfer bimodule associated
		with $f$ is
		\[
		T_f=
		\mathcal O_Y
		\widetilde\otimes_{f^{-1}\mathcal O_Z}
		f^{-1}\Dcap_Z.
		\]
		The right $f^{-1}\Dcap_Z$-action on $T_f$
		is induced by multiplication, while its
		left $\Dcap_Y$-action is the transfer action
		described in
		Lemma~\ref{lem:analytic-coefficients}.
		
		Let us first consider the ordinary relative
		tensor product. The action of $f^{-1}\Dcap_Z$
		on $f^{-1}T_g$ gives the morphism
		\[
		(a\otimes P)\otimes t
		\longmapsto a\otimes Pt.
		\]
		Using the coefficient description of $T_g$,
		we obtain the identifications
		\begin{align*}
			T_f
			\widetilde\otimes_{f^{-1}\Dcap_Z}
			f^{-1}T_g
			&\simeq
			\mathcal O_Y
			\widetilde\otimes_{f^{-1}\mathcal O_Z}
			f^{-1}T_g\\
			&\simeq
			\mathcal O_Y
			\widetilde\otimes_{f^{-1}\mathcal O_Z}
			\left(
			f^{-1}\mathcal O_Z
			\widetilde\otimes_{(gf)^{-1}\mathcal O_W}
			(gf)^{-1}\Dcap_W
			\right)\\
			&\simeq
			\mathcal O_Y
			\widetilde\otimes_{(gf)^{-1}\mathcal O_W}
			(gf)^{-1}\Dcap_W\\
			&=T_{gf}.
		\end{align*}
		Denote the resulting ordinary comparison by
		$\overline c_{g,f}$. On elementary tensors,
		it is induced by
		\[
		(a\otimes P)\otimes(b\otimes Q)
		\longmapsto a\otimes P(b\otimes Q),
		\]
		followed by the coefficient identification
		\[
		a\otimes(b\otimes Q)
		\longmapsto af^*(b)\otimes Q.
		\]
		
		The right $(gf)^{-1}\Dcap_W$-linearity of
		$\overline c_{g,f}$ follows from the
		commutation of the two actions on $T_g$.
		For the left action, the coefficient
		identification is the ordinary composition
		comparison for the transfer inverse images.
		Let us verify this. Let $z_1,\ldots,z_d$ and $w_1,\ldots,w_e$ be
		coordinates on $Z$ and $W$, and let $v$ be a vector field on $Y$.
		By \eqref{eq:transfer-action} for $f$ and then for $g$,
		\begin{align*}
		v\cdot\bigl(a\otimes(b\otimes Q)\bigr)
		&=v(a)\otimes(b\otimes Q)
		+\sum_j a\,v(f^*z_j)\otimes\bigl(\partial_{z_j}(b)\otimes Q\bigr)\\
		&\quad+\sum_{j,k}a\,v(f^*z_j)\otimes
		\bigl(b\,\partial_{z_j}(g^*w_k)\otimes\partial_{w_k}Q\bigr).
		\end{align*}
		We apply $a\otimes(b\otimes Q)\mapsto af^*(b)\otimes Q$ and the
		chain rule $\sum_jv(f^*z_j)f^*(\partial_{z_j}h)=v(f^*h)$ for $h=b$
		and $h=g^*w_k$. We obtain
		\[
		v\bigl(af^*(b)\bigr)\otimes Q
		+\sum_k af^*(b)\,v\bigl((gf)^*w_k\bigr)\otimes\partial_{w_k}Q,
		\]
		which is the action of $v$ on $af^*(b)\otimes Q$ given by
		\eqref{eq:transfer-action} for $gf$. By boundedness and density,
		as in the proof of Lemma~\ref{lem:analytic-coefficients}, the
		identity extends to the completed operators. Hence
		$\overline c_{g,f}$ respects both exterior actions.
		
		We now choose homotopically flat resolutions
		of the two transfer bimodules, retaining
		their exterior actions, as in
		Lemma~\ref{lem:homotopically-flat-resolutions}.
		The augmentations give a morphism
		\[
		T_f
		\widetilde\otimes^{\mathbf L}_{f^{-1}\Dcap_Z}
		f^{-1}T_g
		\longrightarrow
		T_f
		\widetilde\otimes_{f^{-1}\Dcap_Z}
		f^{-1}T_g.
		\]
		Composing with $\overline c_{g,f}$ gives
		\eqref{eq:transfer-contraction}. In fact this contraction
		is invertible. Put $R=f^{-1}\mathcal O_Z$,
		$D=f^{-1}\Dcap_Z$, $S=(gf)^{-1}\mathcal O_W$ and
		$D'=(gf)^{-1}\Dcap_W$. If $E\to f^{-1}T_g$ is the
		bimodule resolution just chosen, we may first remove
		the resolution of $T_f$ since $E$ is homotopically flat
		on the left over $D$. The remaining augmentation, on
		coefficients, is
		\[
		 \mathcal O_Y\widetilde\otimes_R E\longrightarrow
		 \mathcal O_Y\widetilde\otimes_R(R\widetilde\otimes_S D').
		\]
		Here $E$ is homotopically flat over $R$ by restriction
		of scalars, since $D$ is flat on the left over $R$.
		The left $R$-module $R\widetilde\otimes_S D'$ is flat
		by extension of scalars from the flat left $S$-module $D'$.
		For the flatness of $D$ over $R$ and of $D'$ over $S$
		we use the coordinate description in the proof of
		Lemma~\ref{lem:analytic-coefficients}. Resolving $\mathcal O_Y$ on the right
		over $R$ now shows that the displayed map is a quasi-isomorphism.
		The forgetful functor detects quasi-isomorphisms, so the
		conclusion holds with both exterior actions.
		
		To examine the compatibility of these
		contractions with composition, consider
		three composable morphisms $f,g,h$.
		By Lemma~\ref{lem:relative-tensor-associativity},
		the two parenthesizations of
		\[
		T_f
		\widetilde\otimes^{\mathbf L}_{f^{-1}\Dcap_Z}
		f^{-1}T_g
		\widetilde\otimes^{\mathbf L}_{(gf)^{-1}\Dcap_W}
		(gf)^{-1}T_h
		\]
		are canonically identified.
		
		The two successive contractions are induced
		on the ordinary transfer bimodules by the
		same coefficient multiplication. Indeed,
		after the balancing relations have been
		applied, the tensor
		\[
		(a\otimes1)\otimes(b\otimes1)
		\otimes(c\otimes P)
		\]
		has image
		\[
		af^*(b)(gf)^*(c)\otimes P
		\]
		under either contraction. The balancing
		relations move the intermediate differential
		operators to the transfer bimodules on
		their right, so the same equality holds
		for the ordinary balanced morphisms.
		
		To see the equality in the derived category, the common
		source can be computed with bounded-above bimodule resolutions
		in nonpositive degrees. Indeed, the sums of free modules on
		$aP_U$ of Lemma~\ref{lem:homotopically-flat-resolutions}
		surject onto every module, and we resolve the successive
		kernels in the same way. These resolutions are homotopically
		flat on either side by filtering by the finite upper tails.
		This remains true after inverse image by the calculation
		with the cells in Lemma~\ref{lem:derived-completed-tensor-products}.
		The common source $C$ is thus in degrees at most zero
		and $H^0C$ is the ordinary balanced product by right
		exactness. Since $T_{hgf}$ is in the heart, truncation gives
		\[
		 \operatorname{Hom}(H^0C,T_{hgf})
		 \xrightarrow{\sim}\operatorname{Hom}(C,T_{hgf})
		\]
		with both actions retained. The two contractions on
		$H^0C$ are exactly the two maps just computed. Hence
		\begin{equation}
			\label{eq:transfer-contraction-associativity}
			c_{h,gf}\circ(c_{g,f}\widetilde\otimes^{\mathbf L}1)
			=
			c_{hg,f}\circ(1\widetilde\otimes^{\mathbf L}
			f^{-1}c_{h,g}),
		\end{equation}
		where we use the associativity equivalence
		to identify the domains of the two morphisms.
		
		For the identity morphism of $Y$, the
		transfer bimodule is $\Dcap_Y$ with its
		regular bimodule structure. The contractions
		involving this bimodule are the unit
		equivalences for the relative tensor product.
		Compatibility with restriction follows
		from the corresponding compatibility
		of the transfer actions and the relative
		tensor products.
		
		\smallskip
		\noindent
		\emph{(ii).}
		Let us first work with right differential
		modules and write
		\[
		f_+^rM=
		Rf_*\left(
		M\widetilde\otimes_{\Dcap_Y}^{\mathbf L}T_f
		\right).
		\]
		Put
		\[
		H=
		M\widetilde\otimes_{\Dcap_Y}^{\mathbf L}T_f.
		\]
		This is a complex of right
		$f^{-1}\Dcap_Z$-modules.
		
		For a complex $L$ of left $\Dcap_Z$-modules,
		the counit of the sheaf-theoretic adjunction
		$f^{-1}\dashv Rf_*$ gives a morphism
		\begin{align*}
			f^{-1}\left(
			Rf_*H
			\widetilde\otimes_{\Dcap_Z}^{\mathbf L}L
			\right)
			&\simeq
			f^{-1}Rf_*H
			\widetilde\otimes_{f^{-1}\Dcap_Z}^{\mathbf L}
			f^{-1}L\\
			&\xrightarrow{\varepsilon_H
				\widetilde\otimes^{\mathbf L}1}
			H
			\widetilde\otimes_{f^{-1}\Dcap_Z}^{\mathbf L}
			f^{-1}L.
		\end{align*}
		Its adjoint is the projection morphism
		\begin{equation}
			\label{eq:transfer-projection-morphism}
			\begin{aligned}
				\operatorname{pr}_{f,H,L}:
				Rf_*H
				\widetilde\otimes_{\Dcap_Z}^{\mathbf L}L
				\longrightarrow
				Rf_*\left(
				H\widetilde\otimes_{f^{-1}\Dcap_Z}^{\mathbf L}
				f^{-1}L
				\right).
			\end{aligned}
		\end{equation}
		When $L$ carries a further commuting right
		action, this construction retains that
		action.
		
		Applying the projection morphism to $T_g$
		and then using the contraction of (i), we
		obtain the composite
		\begin{align*}
			g_+^rf_+^rM
			&=
			Rg_*\left(
			Rf_*H
			\widetilde\otimes_{\Dcap_Z}^{\mathbf L}T_g
			\right)\\
			&\xrightarrow{Rg_*(\operatorname{pr}_{f,H,T_g})}
			Rg_*Rf_*\left(
			H
			\widetilde\otimes_{f^{-1}\Dcap_Z}^{\mathbf L}
			f^{-1}T_g
			\right)\\
			&\simeq
			R(gf)_*\left(
			M\widetilde\otimes_{\Dcap_Y}^{\mathbf L}
			\left(
			T_f
			\widetilde\otimes_{f^{-1}\Dcap_Z}^{\mathbf L}
			f^{-1}T_g
			\right)
			\right)\\
			&\xrightarrow{R(gf)_*(1
				\widetilde\otimes^{\mathbf L}c_{g,f})}
			R(gf)_*\left(
			M\widetilde\otimes_{\Dcap_Y}^{\mathbf L}
			T_{gf}
			\right)\\
			&=(gf)_+^rM.
		\end{align*}
		The intermediate equivalence is the
		associativity equivalence of
		Lemma~\ref{lem:relative-tensor-associativity},
		together with the composition equivalence
		for derived sheaf-theoretic direct images.
		
		This construction uses the projection
		morphism and the transfer contraction
		defining the direct-image comparison in
		\cite[Lemma~7.7]{BodeSixOps}. Under the hypotheses of
		\cite[Lemma~7.8 and Corollary~9.8]{BodeSixOps},
		the resulting morphism is an isomorphism.
		
		To return to left differential modules,
		we use the side-changing equivalences
		associated with the canonical sheaves
		$\Omega_Y$ and $\Omega_Z$. These equivalences
		identify the direct images of right modules
		with the direct images of left modules
		defined using $B_f$. The preceding composite
		thus induces the transformation
		\eqref{eq:direct-compositor}.
		
		\smallskip
		\noindent
		\emph{(iii).}
		Consider the two transformations from
		$h_+^rg_+^rf_+^rM$ to $(hgf)_+^rM$.
		In order to compare them, we first separate
		the projection morphisms from the transfer
		contractions.
		
		Put
		\[
		H=M\widetilde\otimes_{\Dcap_Y}^{\mathbf L}T_f,
		\qquad
		J=Rf_*H
		\widetilde\otimes_{\Dcap_Z}^{\mathbf L}T_g.
		\]
		The common source of the two transformations
		is
		\[
		Rh_*\left(
		Rg_*J
		\widetilde\otimes_{\Dcap_W}^{\mathbf L}T_h
		\right).
		\]
		Applying the projection morphism first
		along $g$ and then along $f$ gives a
		morphism from this object to
		\begin{equation}
			\label{eq:threefold-transfer-direct-image}
			\begin{aligned}
				R(hgf)_*\bigl(
				M
				&\widetilde\otimes_{\Dcap_Y}^{\mathbf L}T_f
				\widetilde\otimes_{f^{-1}\Dcap_Z}^{\mathbf L}
				f^{-1}T_g\\
				&\widetilde\otimes_{(gf)^{-1}\Dcap_W}^{\mathbf L}
				(gf)^{-1}T_h
				\bigr).
			\end{aligned}
		\end{equation}
		
		Let us explain why this morphism also
		represents the projection part of the
		other composite. Under the adjunction
		$(gf)^{-1}\dashv R(gf)_*$, the counit
		for the composite is obtained from
		the successive counits by
		\[
		f^{-1}g^{-1}Rg_*Rf_*H
		\xrightarrow{f^{-1}\varepsilon_{g,Rf_*H}}
		f^{-1}Rf_*H
		\xrightarrow{\varepsilon_{f,H}}
		H.
		\]
		Tensoring these morphisms with the
		inverse images of the remaining transfer
		bimodules and using the associativity
		equivalences of the relative tensor
		products gives the adjoint of the
		projection morphism for the composite.
		In the other composite, $\operatorname{pr}_{f,H,T_g}$ is applied
		before the projection morphism along $gf$. Since
		$\operatorname{pr}_{f,H,T_g}$ is adjoint to
		$\varepsilon_{f,H}\widetilde\otimes^{\mathbf L}1$, both projection
		parts are adjoint, under $(gf)^{-1}\dashv R(gf)_*$, to
		$(\varepsilon_{f,H}\widetilde\otimes^{\mathbf L}1\widetilde\otimes^{\mathbf L}1)
		\circ(f^{-1}\varepsilon_{g,J}\widetilde\otimes^{\mathbf L}1)$.
		Let us check this for the composite in which
		$\operatorname{pr}_{f,H,T_g}$ comes first. Put
		$X=H\widetilde\otimes^{\mathbf L}_{f^{-1}\Dcap_Z}f^{-1}T_g$. Its
		projection part has the adjoint
		\begin{align*}
		&(\varepsilon_{gf,X}\widetilde\otimes^{\mathbf L}1)\circ
		\bigl(f^{-1}g^{-1}Rg_*\operatorname{pr}_{f,H,T_g}
		\widetilde\otimes^{\mathbf L}1\bigr)\\
		&\quad=(\varepsilon_{f,X}\widetilde\otimes^{\mathbf L}1)\circ
		(f^{-1}\varepsilon_{g,Rf_*X}\widetilde\otimes^{\mathbf L}1)\circ
		\bigl(f^{-1}g^{-1}Rg_*\operatorname{pr}_{f,H,T_g}
		\widetilde\otimes^{\mathbf L}1\bigr)\\
		&\quad=(\varepsilon_{f,X}\widetilde\otimes^{\mathbf L}1)\circ
		(f^{-1}\operatorname{pr}_{f,H,T_g}\widetilde\otimes^{\mathbf L}1)
		\circ(f^{-1}\varepsilon_{g,J}\widetilde\otimes^{\mathbf L}1)\\
		&\quad=(\varepsilon_{f,H}\widetilde\otimes^{\mathbf L}1
		\widetilde\otimes^{\mathbf L}1)\circ
		(f^{-1}\varepsilon_{g,J}\widetilde\otimes^{\mathbf L}1).
		\end{align*}
		The first equality is the description of the counit for $gf$
		given above, the second is the naturality of $\varepsilon_g$, and
		the third is the definition of $\operatorname{pr}_{f,H,T_g}$ as an
		adjoint. For the other composite the adjoint is the same composite
		of counits by the definition of the projection morphism along
		$g$ followed by that along $f$.
		
		The projection morphisms are natural
		in both variables. Consequently, a
		contraction of two transfer bimodules
		can be moved past the projection
		morphisms involving the other factors.
		Both composites under consideration
		therefore factor through
		\eqref{eq:threefold-transfer-direct-image},
		with the same projection morphism.
		
		Their remaining morphisms are induced
		by the two contractions
		\begin{align*}
			c_{h,gf}\circ
			(c_{g,f}\widetilde\otimes^{\mathbf L}1),
			\qquad
			c_{hg,f}\circ
			(1\widetilde\otimes^{\mathbf L}f^{-1}c_{h,g}).
		\end{align*}
		These coincide by
		\eqref{eq:transfer-contraction-associativity}.
		Hence the two transformations from
		$h_+^rg_+^rf_+^rM$ to $(hgf)_+^rM$
		coincide.
		
		If $f$ is an identity, its counit is the identity and the
		contraction is the left unit. If $g$ is an identity, $T_g$
		is the regular bimodule. After the right unit identifications,
		$\operatorname{pr}_{f,H,T_g}$ is the adjoint of
		$\varepsilon_{f,H}$, hence the identity of $Rf_*H$ by
		the triangle identity. This gives both unit comparisons.
		
		Finally, transporting these identities
		through the side-changing equivalences
		gives \eqref{eq:direct-image-associativity}
		and the corresponding unit identities
		for the left direct images.
	\end{proof}

	We now examine the behaviour of direct images
	under exterior products. The comparisons constructed
	in the preceding lemma allow us to relate the
	exterior product of two successive direct images
	to the direct image along the product of the
	composite morphisms.
	
	\begin{lemma}[Compatibility of exterior direct images]
		\label{lem:exterior-direct-images}
		Let $f:Y\to Y'$ and $g:Z\to Z'$ be morphisms
		of smooth rigid analytic spaces.
		
		\begin{enumerate}
			\item[(i)]
			There is a natural morphism
			\[
			K_{f,g}:
			(f_+M)\boxtimes(g_+N)
			\longrightarrow
			(f\times g)_+(M\boxtimes N).
			\]
			These morphisms are compatible with the
			associativity and unit equivalences of
			exterior products and with restriction to
			admissible open subsets of $Y'$ and $Z'$.
			They commute with the
			interchange of the two factors up to the sign
			$(-1)^{\dim Y\dim Z+\dim Y'\dim Z'}$.
			
			\item[(ii)]
			If $f$ is projective and $g=\operatorname{id}_Z$,
			then $K_{f,g}$ is an isomorphism for
			bounded $\mathcal C$-complexes $M$ and $N$,
			by \cite[Proposition~3.9]{BodeHolonomic}.
			The analogous assertion holds when
			$f=\operatorname{id}_Y$ and $g$ is projective.
			
			\item[(iii)]
			For composable morphisms
			\[
			X_i\xrightarrow{f_i}Y_i
			\xrightarrow{g_i}Z_i,
			\qquad i=1,2,
			\]
			the exterior direct-image comparisons
			satisfy
			\begin{equation}
				\label{eq:exterior-direct-composition}
				\begin{aligned}
					&K_{g_1f_1,g_2f_2}
					\circ
					(u_{g_1,f_1}\boxtimes u_{g_2,f_2})\\
					&\quad =
					u_{g_1\times g_2,f_1\times f_2}
					\circ
					(g_1\times g_2)_+
					(K_{f_1,f_2})
					\circ
					K_{g_1,g_2}(f_{1,+},f_{2,+}).
				\end{aligned}
			\end{equation}
		\end{enumerate}
	\end{lemma}
	
	\begin{proof}
		\emph{(i).}
		We first work with right modules. We shall use two
		exterior products, according as we retain the actions of
		the operators coming from the two factors or extend them
		to the operators on the product.

		\emph{Extension of scalars.}
		Let $S=Y\times Z$, with projections $p_Y,p_Z$, and put
		\[
		A=\mathcal R_{Y,Z},\quad
		R=p_Y^{-1}\Dcap_Y\widetilde\otimes_Kp_Z^{-1}\Dcap_Z,
		\qquad O=\mathcal O_S,\quad D=\Dcap_S.
		\]
		The two factor inclusions commute by the calculation
		in the proof of Lemma~\ref{lem:partial-sidechange},
		applied to the coordinates of $Y$ and $Z$ separately.
		We write $\mathrm{inc}_1\colon p_Y^{-1}\Dcap_Y\to D$ and
		$\mathrm{inc}_2\colon p_Z^{-1}\Dcap_Z\to D$ for the two factor
		inclusions. We thus have an algebra map $R\to D$,
		$P\otimes Q\mapsto\mathrm{inc}_1(P)\,\mathrm{inc}_2(Q)$. For right
		modules write
		\[
		M\boxtimes_K N=
		p_Y^{-1}M\widetilde\otimes^{\mathbf L}_{K_S}p_Z^{-1}N.
		\]
		This is a complex of right $R$-modules. Let us show that
		\begin{equation*}
		M\boxtimes N\simeq
		(M\boxtimes_K N)\widetilde\otimes_R^{\mathbf L}D
		\end{equation*}
		as right $D$-modules, where on the left we use the
		exterior product transported by side-changing.

		Consider first the two multiplication maps
		\[
		O\widetilde\otimes_A R\longrightarrow D,\quad
		a\otimes P\longmapsto aP,\qquad
		R\widetilde\otimes_A O\longrightarrow D,\quad
		P\otimes a\longmapsto Pa.
		\]
		On a product of coordinate affinoids let $W_Y,W_Z$ be
		the spaces of constant-coefficient series used in
		Lemma~\ref{lem:homotopically-flat-resolutions}(iii).
		Denote by $W$ the constant sheaf associated with
		$W_Y\widetilde\otimes_K W_Z$ on this product. The local
		descriptions of $\Dcap_Y$ and $\Dcap_Z$ in
		Lemma~\ref{lem:homotopically-flat-resolutions}(iii) identify $R$,
		as a left coefficient module, with $A\widetilde\otimes_{K_S}W$.
		The first map is the isomorphism
		$\Dcap_{Y\times Z}\simeq\Dcap_Y\boxtimes\Dcap_Z$ of
		\cite[Section~3.2, remark after Lemma~3.4]{BodeHolonomic},
		which Bode obtains by choosing local coordinates. Thus
		$D\simeq O\widetilde\otimes_{K_S}W$ as left coefficient modules,
		and the first map becomes the identity on
		$O\widetilde\otimes_{K_S}W$.
		For the product volume form, transposition on $D$
		restricts along $R\to D$ to the tensor product of the
		two transpositions. Indeed this holds on functions and
		coordinate derivations, hence on the completed operator
		algebras by the estimates of
		Lemma~\ref{lem:partial-sidechange}. The second map is
		therefore an isomorphism as well, now of $(R,O)$-bimodules.
		These local identifications give the asserted
		isomorphisms globally since both maps are multiplication.
		Moreover $R$ is flat on either side over $A$, by the
		flatness of $W$ over $K_S$.

		For a right $R$-complex $L$ put
		$\mathrm{Ind}_S L=L\widetilde\otimes_R^{\mathbf L}D$
		and write $\mathrm{Res}_S$ for restriction to $R$.
		If $P\to L$ is a homotopically flat resolution over $R$,
		then $P$ is homotopically flat over $A$ by the restriction
		argument in Lemma~\ref{lem:homotopically-flat-resolutions}(i)
		applied to opposite algebras. Thus, as right $O$-complexes,
		\[
		P\widetilde\otimes_R D
		\simeq P\widetilde\otimes_R
		(R\widetilde\otimes_A O)
		\simeq P\widetilde\otimes_A O .
		\]
		In these coordinates the action of a coordinate derivation is
		\[
		(x\otimes a)\partial
		=(x\partial)\otimes a-x\otimes\partial(a),
		\]
		by $a\partial=\partial a-\partial(a)$ in $D$.

		To compare the full actions, choose left modules $M',N'$
		corresponding to $M,N$ and take their cellular resolutions.
		After inverse image the cells are again free modules on
		the sheaves $aP_U$ pulled back to the product, as in the
		first part of the proof of
		Lemma~\ref{lem:derived-completed-tensor-products}, before (i).
		Hence the two inverse images are homotopically flat over
		the respective inverse-image operator algebras. Their
		tensor over $K_S$ is homotopically flat over $R$,
		since testing it against an acyclic right $R$-complex
		amounts to tensoring successively over these two algebras.
		The same argument works on the right after trivializing
		the volume forms and applying transposition.

		Write $L'=M'\boxtimes_K N'$ on these models. For left
		modules the first multiplication map above identifies
		$D\widetilde\otimes_R L'$ with
		$O\widetilde\otimes_A L'$, with the action of
		\cite[Section~3.2]{BodeHolonomic}. In the frames
		$\theta_Y,\theta_Z$, put $\theta=p_Y^*\theta_Y\wedge p_Z^*\theta_Z$.
		The comparison from the induced right module to the
		side-change of the induced left module is
		\[
		\bigl((\theta_Y\otimes m)\otimes(\theta_Z\otimes n)\bigr)
		\otimes P\longmapsto
		\theta\otimes\bigl(\mathrm{ts}_\theta(P)\otimes(m\otimes n)\bigr).
		\]
		The restriction identity for transposition makes this
		map balanced over $R$ and reversal of multiplication
		makes it right $D$-linear. The inverse uses the same
		involution. Replacing $\theta$ by $a\theta$ for the
		product $a$ of the two changes of frame replaces the
		transpose by $a^{-1}\mathrm{ts}_\theta(-)a$.
		The factor $a$ moves to $L'$ by balancing, so the
		maps agree on overlaps. These are maps of the indicated
		tensor products induced by algebra and module morphisms,
		and the formulas therefore apply in the left heart.
		This proves the identification of $M\boxtimes N$.

		\emph{The comparison on right modules.}
		For any right $D$-complex $B$ we have a natural bijection
		\[
		\operatorname{Hom}_{D(\operatorname{Mod}\text{-}D)}
		(\mathrm{Ind}_S L,B)
		\simeq
		\operatorname{Hom}_{D(\operatorname{Mod}\text{-}R)}
		(L,\mathrm{Res}_S B).
		\]
		Indeed restriction is exact. On the resolution $P$ the
		unit is $x\mapsto x\otimes1$. The counit is induced
		by the action on $B$ after resolving $\mathrm{Res}_S B$.
		Extension carries homotopically flat complexes to
		homotopically flat complexes, since restriction takes
		acyclic complexes to acyclic complexes. Let us check the first
		triangle without assuming flatness after restriction.
		Write $F(P)=P\widetilde\otimes_R D$ on homotopically flat
		complexes and let $q_C:Q(C)\to C$ be our functorial resolution
		over $R$. For the unit $\eta_P:P\to\mathrm{Res}_S F(P)$ we have
		\[
		q_{\mathrm{Res}_S F(P)}\,Q(\eta_P)=\eta_P\,q_P.
		\]
		Thus $F(Q(\eta_P))$ followed by the counit at $F(P)$ sends
		$x\otimes d$ to $(q_P(x)\otimes1)d=q_P(x)\otimes d$.
		This is $F(q_P)$ by the right unit law. Since $Q(P)$ and $P$
		are homotopically flat, $F(q_P)$ is invertible in the derived
		category. Cancelling it gives the first triangle.
		For the other triangle,
		write $q:Q\to\mathrm{Res}_S B$ for the augmentation.
		The map $x\mapsto x\otimes1$ followed by
		$x\otimes d\mapsto q(x)d$ is $q$. Inverting $q$ gives
		the identity of $\mathrm{Res}_S B$. Both computations
		are compatible with replacement by the functorial
		resolutions, by naturality of the augmentations.

		Put $h=f\times g$, $S'=Y'\times Z'$, and use primes
		for the algebras just defined on $S'$. Write
		\[
		H=M\widetilde\otimes_{\Dcap_Y}^{\mathbf L}T_f,\qquad
		L=N\widetilde\otimes_{\Dcap_Z}^{\mathbf L}T_g,\qquad
		B=(M\boxtimes N)\widetilde\otimes_D^{\mathbf L}T_h.
		\]
		We construct the adjoint of the desired morphism.
		The transfer map
		\[
		\tau_{f,g}:T_f\boxtimes_K T_g\longrightarrow T_h,\qquad
		(a\otimes P)\otimes(b\otimes Q)
		\longmapsto ab\otimes\mathrm{inc}_1(P)\mathrm{inc}_2(Q)
		\]
		uses the two factor inclusions on the target, with
		pullbacks understood. The balancing relations for
		$f^{-1}\mathcal O_{Y'}$ and $g^{-1}\mathcal O_{Z'}$
		are sent to the two corresponding relations in $T_h$.
		The map is right $h^{-1}R'$-linear since the two images
		commute. For the left $R$-action, a derivation from
		$Y$ kills the coefficient from $Z$ and the coordinates
		from $Z'$. Thus \eqref{eq:transfer-action} on $T_h$
		acts on the first transfer factor alone. The other
		derivations act on the second factor. This proves
		linearity for finite-order operators and then for their
		completions by continuity on the transfer bimodules.
		Here the transfer sheaves are flat over the ground
		field by their local description as the tensor product
		of the source structure sheaf with constant operator
		series. Equivalently one may first apply the augmentations
		of the bimodule resolutions to the ordinary transfer map.

		In the derived category of right $h^{-1}R'$-modules
		we now take the composite
		\begin{align*}
		h^{-1}(Rf_*H\boxtimes_K Rg_*L)
		&\xrightarrow{\ \varepsilon_f\boxtimes_K\varepsilon_g\ }
		H\boxtimes_K L\\
		&\simeq (M\boxtimes_K N)\widetilde\otimes_R^{\mathbf L}
		(T_f\boxtimes_K T_g)\\
		&\xrightarrow{\ 1\widetilde\otimes\tau_{f,g}\ }
		(M\boxtimes_K N)\widetilde\otimes_R^{\mathbf L}T_h\\
		&\simeq \mathrm{Res}_{h^{-1}R'} B .
		\end{align*}
		The first isomorphism interchanges the middle factors
		with sign $(-1)^{|t||n|}$ on $(m\otimes t)\otimes(n\otimes s)$.
		It follows by balancing successively over the two
		inverse-image algebras on the cellular models.
		The last isomorphism cancels the regular factor $D$ by
		Lemma~\ref{lem:relative-tensor-associativity}.

		To pass back to the product of the targets, we use the
		natural bijections
		\begin{align*}
		\operatorname{Hom}_{D'}(\mathrm{Ind}_{S'}C,Rh_*B)
		&\simeq\operatorname{Hom}_{h^{-1}D'}
		(h^{-1}\mathrm{Ind}_{S'}C,B)\\
		&\simeq\operatorname{Hom}_{h^{-1}R'}
		(h^{-1}C,\mathrm{Res}_{h^{-1}R'}B),
		\end{align*}
		where the Hom sets are taken in the derived categories
		of right modules and $C=Rf_*H\boxtimes_K Rg_*L$.
		Indeed $h^{-1}$ commutes with derived extension of
		scalars by the description of inverse images of the
		cellular resolutions above. Thus we extend the composite
		along $h^{-1}R'\to h^{-1}D'$ by the derived bijection
		and then use $h^{-1}\dashv Rh_*$. We obtain a unique
		morphism
		\[
		(Rf_*H)\boxtimes(Rg_*L)\longrightarrow Rh_*B
		\]
		of right $D'$-complexes in the derived category.

		Let us compare the two bracketings of three factors under the
		same two adjunctions. For the block $(1,2)$ the induction unit
		inserts the regular factor, and the action removes it by the
		first triangle identity above. The counit for the product map
		then recovers the adjoint defining the comparison for $(1,2)$.
		Starting with the block $(2,3)$ gives the same three individual
		counits. Write $m_a\otimes t_a$ for the resulting factors on
		the tensor models. To bring the three module factors to the
		left we obtain the exponents
		\[
		\begin{aligned}
		(12)3:\quad & |t_1||m_2|+(|t_1|+|t_2|)|m_3|,\\
		1(23):\quad & |t_2||m_3|+|t_1|(|m_2|+|m_3|).
		\end{aligned}
		\]
		They agree. After augmentation, either bracketing sends the
		three transfers $a_j\otimes P_j$ to
		\[
		 a_1a_2a_3\otimes
		 \mathrm{inc}_1(P_1)\mathrm{inc}_2(P_2)\mathrm{inc}_3(P_3).
		\]
		Indeed the two iterated inclusions of each operator agree on
		functions and vector fields and hence on the completions.
		This proves equality of the two adjoints. The same calculation
		with the factors interchanged gives symmetry for right modules,
		and the regular transfer of the identity gives the unit law.

		The side-changing equivalences, together
		with the canonical identification
		\[
		\Omega_Y\boxtimes\Omega_Z
		\simeq\Omega_{Y\times Z},
		\]
		give the corresponding comparison
		$K_{f,g}$ for left modules. The associativity
		and unit identities are preserved, since the
		exterior product of differential forms is
		associative. Interchanging the factors in the
		above identification introduces the sign
		$(-1)^{\dim Y\dim Z}$, and similarly
		$(-1)^{\dim Y'\dim Z'}$ on the target spaces.
		The symmetry identity for right modules thus
		holds for left modules up to the product of
		these two signs. Finally, the counits, the transfer
		bimodules and the extensions of scalars commute with
		restriction to admissible open subsets of the
		target spaces, and hence so do the morphisms
		$K_{f,g}$.
		
		\smallskip
		\noindent
		\emph{(iii).}
		We prove the composition formula before treating
		projective morphisms. Write $h=f_1\times f_2$,
		$k=g_1\times g_2$, and denote by $R_X,R_Y,R_Z$
		the algebras of operators from the separate factors
		on the three products. For right modules $M_i$ put
		\[
		H_i=M_i\widetilde\otimes_{\Dcap_{X_i}}^{\mathbf L}T_{f_i},
		\qquad
		J_i=Rf_{i,*}H_i\widetilde\otimes_{\Dcap_{Y_i}}^{\mathbf L}T_{g_i}.
		\]
		Apply the two adjunctions of (i) for $kh$ to the two
		sides of \eqref{eq:exterior-direct-composition}.
		Their common source after adjunction is
		$(kh)^{-1}(Rg_{1,*}J_1\boxtimes_K Rg_{2,*}J_2)$.
		On the left the counit for $g_i f_i$ and the adjoint
		description of \eqref{eq:transfer-projection-morphism}
		give, in each factor,
		\begin{align*}
		f_i^{-1}g_i^{-1}Rg_{i,*}J_i
		&\xrightarrow{f_i^{-1}\varepsilon_{g_i}} f_i^{-1}J_i\\
		&\xrightarrow{\varepsilon_{f_i}\widetilde\otimes 1}
		H_i\widetilde\otimes_{f_i^{-1}\Dcap_{Y_i}}^{\mathbf L}
		f_i^{-1}T_{g_i}.
		\end{align*}
		One then contracts by $c_{g_i,f_i}$ and applies
		$\tau_{g_1 f_1,g_2 f_2}$.

		On the right the counits for $g_1,g_2$ occur first.
		To see what happens at the intermediate product, put
		$C_Y=Rf_{1,*}H_1\boxtimes_K Rf_{2,*}H_2$ and
		$B_h=(M_1\boxtimes M_2)\widetilde\otimes^{\mathbf L}_{\Dcap_{X_1\times X_2}}T_h$.
		Let $K_h^r$ be the right-module comparison of (i) and
		$\eta$ the unit of induction from $R_Y$. Before
		contracting with $h^{-1}T_k$, the map on the first
		factor is
		\[
		h^{-1}C_Y\xrightarrow{h^{-1}\eta}
		h^{-1}\mathrm{Res}\,\mathrm{Ind}\,C_Y
		\xrightarrow{h^{-1}\mathrm{Res}\,K_h^r}
		h^{-1}\mathrm{Res}\,Rh_*B_h
		\xrightarrow{\mathrm{Res}\,\varepsilon_h}
		\mathrm{Res}\,B_h .
		\]
		Here restriction after inverse image is along
		$h^{-1}R_Y\to h^{-1}\Dcap_{Y_1\times Y_2}$.
		Indeed the identification
		$\mathrm{Ind}\,C_Y\widetilde\otimes^{\mathbf L}_{\Dcap_{Y_1\times Y_2}}T_k
		\simeq C_Y\widetilde\otimes^{\mathbf L}_{R_Y}T_k$
		has inverse induced by $x\otimes t\mapsto(x\otimes1)\otimes t$.
		Naturality of the projection morphism moves $K_h^r$
		past this projection. The displayed composite is now
		precisely the adjoint defining $K_h^r$. Consequently
		we obtain the same two pairs of counits as on the left.
		The remaining maps apply $\tau_{f_1,f_2}$ and
		$h^{-1}\tau_{g_1,g_2}$ before contracting by $c_{k,h}$.

		On the common model of the iterated
		relative tensor products, both composites
		are induced by the permutation
		\[
		m\otimes t\otimes u\otimes
		n\otimes s\otimes v
		\longmapsto
		m\otimes n\otimes t\otimes s
		\otimes u\otimes v,
		\]
		followed by the transfer contractions,
		where $t,u$ belong to the transfer
		factors for $f_1,g_1$, and $s,v$ to
		those for $f_2,g_2$.
		
		The sign of this permutation is
		\[
		(-1)^{|n|(|t|+|u|)+|u||s|}.
		\]
		To compare the contractions, augment the transfer
		resolutions as in Lemma~\ref{lem:transfer-composition}(i).
		Write $t=a\otimes P$, $s=b\otimes Q$ in the ordinary
		transfers for $f_1,f_2$. On the remaining transfers
		the two action maps satisfy
		\[
		\mathrm{inc}_1(P)\mathrm{inc}_2(Q)\,
		\tau_{g_1,g_2}(u\otimes v)
		=\tau_{g_1,g_2}(Pu\otimes Qv)
		\]
		by the left linearity proved in (i). Multiplying by
		$ab$ after pulling the coefficients back by $h$ gives
		the two ordinary contractions. This identity is one
		of bimodule maps, since it uses the two action maps
		and multiplication of the pulled-back functions.
		On the common resolutions both maps are induced by
		this identity and the same augmentations. In the
		double bar description of
		Lemma~\ref{lem:relative-tensor-associativity}, the
		interchange of the simplicial degrees $p,q$ contributes
		$(-1)^{pq}$ in the comparison of totalizations and
		the augmentations factor through bidegree $(0,0)$.
		Thus the two adjoints agree as morphisms of right
		$(kh)^{-1}R_Z$-complexes in the derived category.
		The two bijections in (i) give equality of the original
		morphisms for right modules. Applying the side-changing
		equivalences gives \eqref{eq:exterior-direct-composition}.
		The product volume forms occur in the same order on
		both sides, and the intermediate change of side cancels
		against its inverse.

		\smallskip
		\noindent
		\emph{(ii).}
		Let $g=\operatorname{id}_Z$. Its transfer is the
		regular bimodule. In the adjoint of (i), the second
		counit is the identity and the second transfer
		contraction is the unit map. Thus the comparison is
		induced by the projection morphism and the universal
		tensor map, as in \cite[Proposition~3.9]{BodeHolonomic}.
		Let us check the map in the two cases used there.

		For a closed immersion with normal coordinates
		$\mathbf t$, the unit sends $n$ to $n\otimes1$.
		After side-changing the normal operator $P$ remains
		in the first factor, and the map in normal coordinates
		is $(P\otimes m)\otimes n\mapsto P\otimes(m\otimes n)$.
		On coadmissible modules this map is bijective, since it only
		reassociates the completed tensor product with the normal
		operator series. This is the closed embedding case of the
		proof of \cite[Proposition~3.9]{BodeHolonomic}. The passage
		to bounded complexes below applies to it as well.
		For a projective space projection let $C^\bullet$ denote the
		relative Spencer model and $L^\bullet$ its total \v Cech
		resolution for the standard finite covering of projective space.
		Let us identify the counit, first for a
		coadmissible module. Work over a coordinate affinoid $V$
		of the base. For an intersection $U_I$ of standard charts,
		write $j_I:U_I\times V\hookrightarrow\mathbb P^d\times V$,
		where $d$ is the relative dimension, and let $E$ be a term
		of $C^\bullet$. For every affinoid subdomain $W'$ of
		$\mathbb P^d\times V$, the intersection
		$W'\cap(U_I\times V)$ is affinoid by separatedness.
		On this intersection $E$ is a finite sum of copies of the
		underlying coefficient sheaf. The affinoid calculation in
		Lemma~\ref{lem:bounded-diagrams}(iv) thus gives
		$Rj_{I,*}j_I^{-1}E\simeq j_{I,*}j_I^{-1}E$.
		Applying the same calculation on $U_I\times V'$ for affinoid
		subdomains $V'\subset V$ gives
		$R^t(fj_I)_*j_I^{-1}E=0$ for $t>0$. By composition each
		$j_{I,*}j_I^{-1}E$ is therefore $f_*$-acyclic.
		These checks may be made on coefficients since the
		operator algebra pulled back from the base is flat over
		the ground field, so the forgetful functor has an exact
		left adjoint and preserves injectives.
		The finite \v Cech resolution now computes
		$\mathbf Rf_*C^\bullet$ by $f_*L^\bullet$.
		The derived counit is represented by
		\[
		f^{-1}f_*L^\bullet\longrightarrow L^\bullet
		\xleftarrow{\ \sim\ }C^\bullet .
		\]
		Indeed, mapping $L^\bullet$ to an injective resolution gives
		the same roof by naturality of the ordinary counit and the
		comparison just described. The first arrow restricts sections
		on each intersection.
		The exterior transfer map leaves the relative wedges
		in their given order. We thus tensor each relative
		Spencer term with the identity on the second module. The relative derivations
		annihilate the second factor, so the resulting map
		commutes with the Spencer differentials as well as
		the \v Cech restrictions. Over D-regular affinoids $V\subset Y'$
		and $W\subset Z$, write $C_V^\bullet$ for the resulting complex
		of sections for $f$ and $C_{V,W}^\bullet$ for that for
		$f\times\operatorname{id}_Z$. The map just constructed on these
		models is
		\[
		 C_V^\bullet\widetilde\otimes_K N(W)
		 \longrightarrow C_{V,W}^\bullet,\qquad
		 (\omega_I\otimes m_I)_I\otimes n
		 \longmapsto (\omega_I\otimes(m_I\otimes n))_I,
		\]
		where $I$ indexes the intersections. On each intersection this
		is the exterior product identification on coadmissible sections
		of \cite[Lemma~3.5 and proof of Proposition~3.9]{BodeHolonomic}.
		The cover is finite, and tensoring with $N(W)$ is exact by
		Lemma~\ref{lem:coefficient-category}(ii). As in the proof of
		\cite[Proposition~3.9]{BodeHolonomic}, on $V\times W$ the
		cohomology modules on both sides are coadmissible and are
		the localizations of the cohomology of these two complexes
		of sections. Hence the comparison is an isomorphism on
		this product. Such products give an admissible covering.

		To pass to bounded complexes, let us check compatibility with
		suspension in the second variable on the right-module models.
		For $m,t,n,s$ as in (i), shifting $n$ by one and interchanging
		$t$ with it gives the exponent $|t|(|n|-1)$. Removing the shift
		after the interchange contributes $|m|$. Removing it before
		the interchange contributes $|m|+|t|$, so the two exponents
		differ by $-2|t|$. In the first variable the shift passes no
		preceding factor. The counits commute with suspension on shifted
		injective resolutions, and the transfer map has degree zero.
		Thus the comparisons give morphisms of the truncation triangles
		in each variable. Induction on the two amplitudes proves the claim.

		Finally factor $f$ as a closed immersion followed by
		a projective space projection. By (iii) the comparison
		for $f$ is the composite of the two comparisons just
		considered, via the direct-image compositors. Write
		$f=p i$ with $i$ closed and $p$ the projection. The
		outer maps $p$ and $p\times\operatorname{id}_Z$ are
		smooth, so both compositors are invertible by
		\cite[Lemma~7.8]{BodeSixOps}. To apply the projection
		case to $i_+M$ and $N$, observe that $i_+M$ is a
		$\mathcal C$-complex by \cite[Theorem~2.6(i)]{BodeHolonomic}.
		It is bounded since $H^k(i_+M)\simeq i_+H^k(M)$ by the
		closed-immersion calculation in the proof of
		Lemma~\ref{lem:bounded-diagrams}(iv).
		Suppose now that $f=\operatorname{id}_Y$ and that
		$g$ is projective. By the symmetry identity in (i),
		the interchanges of the two factors on the source
		and on the target identify
		$K_{\operatorname{id}_Y,g}(M,N)$ with
		$K_{g,\operatorname{id}_Y}(N,M)$ up to the sign
		$(-1)^{\dim Y(\dim Z+\dim Z')}$. The latter is an
		isomorphism by the case just treated, and hence so
		is the former.
	\end{proof}

	\begin{lemma}[Operations along isomorphisms]
		\label{lem:iso-operations}
		Let $f:Y'\to Y$ be an isomorphism of smooth spaces, and write $f^{-1}M$
		for the sheaf inverse image of a complex $M$ on $Y$, with the action of
		$\Dcap_{Y'}\simeq f^{-1}\Dcap_Y$ induced by $f$.
		\begin{enumerate}
			\item[(i)] $f^\dagger=f^!$, and $f^\dagger M\simeq f^{-1}M\simeq(f^{-1})_+M$,
			naturally in $M$.
			\item[(ii)] For $g':Y_1\to Y_2$ and $g:Y_2\to Y_3$ with $g$ or $g'$ an
			isomorphism, the composition morphism
			$u_{g,g'}:g_+g'_+\to(gg')_+$ of \cite[Lemma~7.7]{BodeSixOps} is an
			isomorphism.
			\item[(iii)] Let $h:Y\to W$ and $h':Y'\to W'$ be morphisms and
			$f':W'\to W$ an isomorphism with $hf=f'h'$.  Then
			\begin{equation}\label{eq:iso-base-change}
				f'^\dagger h_+
				\simeq(f'^{-1})_+h_+
				\xrightarrow{u_{f'^{-1},h}}(f'^{-1}h)_+
				=(h'f^{-1})_+
				\xleftarrow{u_{h',f^{-1}}}h'_+(f^{-1})_+
				\simeq h'_+f^\dagger
			\end{equation}
			is a natural isomorphism $f'^\dagger h_+\simeq h'_+f^\dagger$.
		\end{enumerate}
	\end{lemma}
	\begin{proof}
		(i) As $\dim Y'=\dim Y$, \eqref{eq:dagger-definition} gives
		$f^\dagger=f^!$.  Since $f^{-1}\mathcal O_Y=\mathcal O_{Y'}$,
		\[
		T_f\simeq f^{-1}\Dcap_Y,\qquad
		f^\dagger M
		=T_f\widetilde\otimes^{\mathbf L}_{f^{-1}\Dcap_Y}f^{-1}M
		\simeq f^{-1}\Dcap_Y\widetilde\otimes^{\mathbf L}_{f^{-1}\Dcap_Y}f^{-1}M
		=f^{-1}M .
		\]
		Likewise $B_{f^{-1}}\simeq\Dcap_Y$ is free of rank one, and
		$\mathbf R(f^{-1})_*$ is the sheaf inverse image along $f$, so
		$(f^{-1})_+M=\mathbf R(f^{-1})_*(B_{f^{-1}}
		\widetilde\otimes^{\mathbf L}_{\Dcap_Y}M)\simeq f^{-1}M$.
		
		(ii) By Lemma~\ref{lem:transfer-composition}, $u_{g,g'}$ is the
		composite \eqref{eq:direct-compositor} of the balanced projection map and
		the transfer contraction $c_{g,g'}$.  We check the two maps separately
		according to the position of the isomorphism.
		
		If $g'$ is an isomorphism, $\mathbf Rg'_*$ is a sheaf inverse
		image.  It commutes with tensor products, so the projection
		map is invertible.  Since $T_{g'}\simeq g'^{-1}\Dcap_{Y_2}$,
		$c_{g,g'}$ is the unit isomorphism
		$g'^{-1}\Dcap_{Y_2}\widetilde\otimes^{\mathbf L}_{g'^{-1}\Dcap_{Y_2}}
		g'^{-1}T_g\simeq g'^{-1}T_g\simeq T_{gg'}$.
		
		If $g$ is an isomorphism, the transfer
		$T_g\simeq g^{-1}\Dcap_{Y_3}\simeq\Dcap_{Y_2}$ is free of rank one.
		Under the unit identifications the projection map is the identity
		and $c_{g,g'}$ is the identification $T_{g'}\simeq T_{gg'}$
		induced by $g$.
		
		(iii) From $hf=f'h'$ we get $f'^{-1}h=h'f^{-1}$.  The outer
		isomorphisms in \eqref{eq:iso-base-change} are (i) for $f'$ and $f$, and
		the two composition morphisms are invertible by (ii), since $f'^{-1}$
		and $f^{-1}$ are isomorphisms.
	\end{proof}
	
	\begin{lemma}[Operations along open immersions]
		\label{lem:open-operations}
		Let $j:U'\to Y'$ be an open immersion of smooth spaces, and write
		$\mathrm{rst}_M:M\to j_*j^{-1}M$ for the restriction map.
		\begin{enumerate}
			\item[(i)] Through the unit isomorphisms
			$\Dcap_{U'}\widetilde\otimes^{\mathbf L}_{\Dcap_{U'}}N\simeq N$,
			\[
			j^!M\simeq j^\dagger M\simeq j^{-1}M=M|_{U'},\qquad
			j_+N\simeq Rj_*N
			\]
			for $M\in D(\Dcap_{Y'})$ and $N\in D(\Dcap_{U'})$; we identify $j^!$
			with $j^{-1}$ and $j_+$ with $Rj_*$ along them.  There is an
			adjunction $j^!\dashv j_+$ with invertible counit and with unit
			\begin{equation}\label{eq:open-unit}
				\rho_j(M)=j_*(\mathrm{in}_{j^{-1}M})\,\mathrm{rst}_M:
				M\longrightarrow j_*J_{j^{-1}M}=j_+j^!M,
			\end{equation}
			where $\mathrm{in}_N:N\to J_N$ is a K-injective resolution.  For
			$j=\operatorname{id}$, $\rho_{\operatorname{id}}(M)=\mathrm{in}_M$ is an
			isomorphism.
			\item[(ii)] For a second open immersion $j':U''\to U'$, there is a
			unique isomorphism $\mathrm{cmp}_{j,j'}:j_+j'_+\to(jj')_+$ with
			\begin{equation}\label{eq:composite-localization-unit}
				\rho_{jj'}(M)
				=\mathrm{cmp}_{j,j'}\bigl((jj')^!M\bigr)\;
				j_+\bigl(\rho_{j'}(j^!M)\bigr)\;\rho_j(M)
			\end{equation}
			for every $M$ on $Y'$.
			\item[(iii)] Let $Z\subset Y'$ be Zariski closed with
			$U'=Y'\setminus Z$; the image of a closed immersion is such a $Z$.
			For every $N\in D(\Dcap_{Y'})$, $\rho_j(N)$ is the middle arrow of the
			localization triangle of \cite[Proposition~3.2(i)]{BodeHolonomic}
			\[
			R\underline\Gamma_ZN\longrightarrow N
			\xrightarrow{\ \rho_j(N)\ }j_+j^!N\xrightarrow{+1}.
			\]
		\end{enumerate}
	\end{lemma}
	\begin{proof}
	(i) For $U'=\varnothing$ the unit is $M\to0$ and the counit
		is the identity of zero.  In (iii) we then have $Z=Y'$ and the
		triangle is $N\xrightarrow{\operatorname{id}_N}N\to0\xrightarrow{+1}$.
		Suppose now that $U'\ne\varnothing$.  We have $\dim U'=\dim Y'$ and
		$T_j=j^{-1}\Dcap_{Y'}=\Dcap_{U'}=B_j$, so
		\eqref{eq:dagger-definition} and the definition of direct image give
		the displayed isomorphisms.  Write $\mathrm K(\Dcap_{Y'})$ for the
		homotopy category of complexes of $\Dcap_{Y'}$-modules.  Sheaf
		restriction $j^{-1}$ is exact, with right adjoint $j_*$.  For complexes
		$C$ on $Y'$ and $J$ on $U'$,
		$\operatorname{Hom}_{\mathrm K(\Dcap_{Y'})}(C,j_*J)
		=\operatorname{Hom}_{\mathrm K(\Dcap_{U'})}(j^{-1}C,J)$.
		If $J$ is K-injective and $C$ is acyclic, the group on the right
		vanishes because $j^{-1}C$ is acyclic.  Thus $j_*J$ is K-injective.
		With the K-injective resolutions used in the proof of
		\cite[Proposition~3.2(i)]{BodeHolonomic}, $Rj_*N=j_*J_N$ and
		\begin{align*}
			&\operatorname{Hom}_{D(\Dcap_{U'})}(j^{-1}M,N) \\
			&\quad =\operatorname{Hom}_{\mathrm K(\Dcap_{U'})}(j^{-1}M,J_N) \\
			&\quad =\operatorname{Hom}_{\mathrm K(\Dcap_{Y'})}(M,j_*J_N) \\
			&\quad =\operatorname{Hom}_{D(\Dcap_{Y'})}(M,Rj_*N).
		\end{align*}
		The unit is the image of $1_{j^{-1}M}$, which is
		\eqref{eq:open-unit}.  The counit is the image of $1_{Rj_*N}$, namely
		\[
		j^{-1}Rj_*N=j^{-1}j_*J_N=J_N\xrightarrow{\ \mathrm{in}_N^{-1}\ }N,
		\]
		an isomorphism.
		
		(ii) $(jj')^{-1}=j'^{-1}j^{-1}$ on sheaves, so $(jj')^!=j'^!j^!$.  The
		functor $(jj')^!$ has the two right adjoints $(jj')_+$ and $j_+j'_+$,
		the second with the unit $j_+\bigl(\rho_{j'}(j^!M)\bigr)\,\rho_j(M)$ of
		the composite adjunction.  Uniqueness of right adjoints gives
		$\mathrm{cmp}_{j,j'}$ and \eqref{eq:composite-localization-unit}.
		
		(iii) We must identify the arrow in the localization triangle
		with the unit computed in (i).  We can compute both arrows on
		the same resolution.  Choose $\mathrm{in}_N:N\to J_N$ with $J_N$ a K-injective complex
		of injective objects.  Restriction $j^{-1}$ has the exact left adjoint
		$j^{\rm sh}_!$, the extension by zero of sheaves, so $j^{-1}J_N$ is K-injective, and we take
		$J_{j^{-1}N}=j^{-1}J_N$ and $\mathrm{in}_{j^{-1}N}=j^{-1}\mathrm{in}_N$.
		Then \eqref{eq:open-unit} and naturality of $\mathrm{rst}$ give
		\[
		\rho_j(N)=j_*(j^{-1}\mathrm{in}_N)\,\mathrm{rst}_N
		=\mathrm{rst}_{J_N}\,\mathrm{in}_N .
		\]
		The map $\mathrm{rst}_{J_N}:J_N\to j_*j^{-1}J_N$ is the surjection of
		the exact sequence
		$0\to\underline\Gamma_Z(J_N)\to J_N\to j_*j^{-1}J_N\to0$ by which the
		proof of \cite[Proposition~3.2(i)]{BodeHolonomic} constructs the
		triangle.
	\end{proof}
	
	\begin{lemma}[Laurent exhaustion]
		\label{lem:laurent-exhaustion}
		Let $X'$ be an affinoid, let $w_1,\ldots,w_r\in\mathcal O(X')$, let
		$\varpi$ be a uniformizer of $K$, and put $X'^\circ=X'\setminus
		V(w_1,\ldots,w_r)$ and
		\[
		X'_m=\bigcup_{b=1}^r\{x\in X':|w_b(x)|\geq|\varpi|^m\},\qquad m\geq0.
		\]
		Each $X'_m$ is a finite union of Laurent domains, and
		$X'_m\subseteq X'_{m+1}$.  The set $X'^\circ$ is an admissible open of
		$X'$, and the Laurent domains $\{|w_b|\geq|\varpi|^m\}$, $1\leq b\leq r$,
		$m\geq0$, and with them the sets $X'_m$, form an admissible covering of
		$X'^\circ$.
	\end{lemma}
	\begin{proof}
		For each $x\in X'^\circ$ some $w_b(x)$ is nonzero, so $x$
		belongs to $\{|w_b|\geq|\varpi|^m\}$ for $m$ large enough.
		To prove admissibility we need a single $m$ that works on the
		image of a test affinoid, allowing $b$ to vary with the point.
		Let $\varphi:A\to X'$ be a morphism from a nonempty affinoid
		$A$ with $\varphi(A)\subseteq X'^\circ$.  The
		functions $\varphi^*w_b$ have no common zero on $A$; as the points of $A$
		are the maximal ideals of $\mathcal O(A)$, they generate the unit ideal,
		so $\sum_b c_b\,\varphi^*w_b=1$ with $c_b\in\mathcal O(A)$.  For
		$\kappa=\max_b\|c_b\|_{\sup}$ and $x\in A$,
		\[
		1=\Bigl|\sum_{b=1}^r c_b(x)\,w_b(\varphi(x))\Bigr|
		\leq\kappa\,\max_b|w_b(\varphi(x))|,
		\]
		so $\kappa>0$, and $\varphi(A)\subseteq X'_m$ once $|\varpi|^m\leq
		\kappa^{-1}$.  Hence the affinoid subdomains
		$\varphi^{-1}\{|w_b|\geq|\varpi|^m\}$, $b=1,\ldots,r$, form a finite
		covering of $A$ that refines the pullback of the covering of $X'^\circ$
		by the Laurent domains $\{|w_b|\geq|\varpi|^{m'}\}$.  This
		verifies the affinoid criterion for admissibility.  The same
		finite covering refines the pullback of the covering by the
		$X'_m$, since all its members map into a single $X'_m$.
	\end{proof}
	
	We shall also use a locally finite covering of $X'^\circ$.
	Put $|w|=\max_b|w_b|$ and consider the Laurent domains
	\[
	\begin{aligned}
	S_{0,b}&=\{|w_b|\geq1\},\\
	S_{\ell,b}&=\{|\varpi|^\ell\leq|w_b|,
	                 \ |w|\leq|\varpi|^{\ell-1}\}\qquad(\ell\geq1).
	\end{aligned}
	\]
	For $x\in X'_m$ choose $b$ with $|w_b(x)|=|w(x)|$ and take
	the least $\ell\geq0$ for which $|w(x)|\geq|\varpi|^\ell$.
	Then $\ell\leq m$ and $x\in S_{\ell,b}$. Thus the domains
	with $\ell\leq m$ give a finite affinoid covering of $X'_m$.
	By the lemma the $S_{\ell,b}$ thus form an admissible affinoid covering
	of $X'^\circ$. A domain of index $\ell$ meets only domains of
	indices $\ell-1,\ell,\ell+1$, so the covering is locally
	finite. Thus $X'^\circ$ is paracompact in the sense of
	\cite[Definition~2.5.6]{dJvdP}.

	Following \cite[Definition~2.7]{BodeHolonomic}, we call a separated
	morphism $f:X\to Y$ of smooth spaces \emph{manageable} if $Y$ has an admissible
	covering $(Y_\alpha)$ by D-regular affinoids such that
	each $f^{-1}Y_\alpha$ has countably many connected components and, for
	the projection $p_\alpha:f^{-1}Y_\alpha\times Y_\alpha\to Y_\alpha$, the
	functor $p_{\alpha,*}$ has finite cohomological dimension.  Cohomological
	dimension refers to sheaves with values in the abelian category
	$\mathcal V$ of Lemma~\ref{lem:coefficient-category}.
	
	\begin{lemma}[Manageable morphisms]
		\label{lem:managable}
		Let $f:X\to Y$ be a separated morphism of smooth spaces satisfying one
		of the following conditions.
		\begin{enumerate}
			\item[(M1)] The preimage under $f$ of each affinoid is quasi-compact.
			\item[(M2)] $f$ is the open immersion $Y\setminus Z\hookrightarrow Y$ of
			the complement of a closed analytic subvariety $Z$.
		\end{enumerate}
		Projective morphisms satisfy (M1).
		\begin{enumerate}
			\item[(i)] $Y$ has an admissible covering by D-regular affinoids
			$Y_\alpha$ with the following property. Put $X_\alpha=f^{-1}Y_\alpha$
			and $p_\alpha:X_\alpha\times Y_\alpha\to Y_\alpha$.
			If $X_\alpha=\varnothing$, then $\mathbf R p_{\alpha,*}=0$.
			Otherwise put $n_\alpha=\dim X_\alpha+\dim Y_\alpha$ and
			$\mathrm{cd}_\alpha=n_\alpha$. Then
			$X_\alpha$ has finitely many connected components in (M1) and countably
			many in (M2), and $\mathbf R^q p_{\alpha,*}\mathcal F=0$ for
			$q>\mathrm{cd}_\alpha$ and every sheaf $\mathcal F$ on
			$X_\alpha\times Y_\alpha$ with values in $\mathcal V$.  In particular
			$f$ is manageable.
			\item[(ii)] For every morphism $g:Y\to Y'$ of smooth spaces, the
			composition morphism $u_{g,f}:g_+f_+\to(gf)_+$ of
			Lemma~\ref{lem:transfer-composition} is an isomorphism on
			$\mathcal C$-complexes.
		\end{enumerate}
	\end{lemma}
	\begin{proof}
		A projective morphism $f$ is a closed immersion into $\mathbb P^N\times Y$
		followed by the projection, and the preimage of an affinoid $W$ is a
		closed analytic subvariety of the quasi-compact space $\mathbb P^N\times
		W$.
		
		(i) The space $Y$ has an admissible covering by D-regular affinoids
		$Y_\alpha$ \cite[Theorem~1.1, Definition~5.25 and the remark after
		it]{BodeAuslander}. We may assume $X_\alpha\ne\varnothing$.
		The dimension $n_\alpha$ is finite, since
		$X_\alpha$ is quasi-compact in (M1) and open in $Y_\alpha$ in (M2).
		
		In (M2), let $w_1,\ldots,w_r$ generate the ideal of $Z\cap Y_\alpha$ in
		the noetherian ring $\mathcal O(Y_\alpha)$ and fix a uniformizer
		$\varpi$.  With the notation of Lemma~\ref{lem:laurent-exhaustion} for
		$X'=Y_\alpha$, we have $X_\alpha=Y_\alpha^\circ$, and we put
		$X_{\alpha,m}=(Y_\alpha)_m$; by that lemma $(X_{\alpha,m})_m$ is an
		admissible covering of $X_\alpha$.
		
		An affinoid has finitely many connected components, its affinoid algebra
		being noetherian, and a connected affinoid subdomain of $X_\alpha$ lies
		in exactly one connected component of $X_\alpha$.  In (M1) $X_\alpha$ is
		covered by finitely many affinoid subdomains, in (M2) by the countably
		many Laurent domains forming the $X_{\alpha,m}$, and every connected
		component of $X_\alpha$ meets, hence contains, a connected component of
		one of them.  Therefore $X_\alpha$ has finitely many connected components in
		(M1), and countably many in (M2).
		
		It remains to bound the cohomological dimension of
		$p_{\alpha,*}$. We reduce the bound to sheaves of abelian groups by
		the functors $\mathsf h_P$ below, and then we use the bound of
		de Jong and van der Put.
		We use the set $\mathscr P$ of small flat projective generators of
		Lemma~\ref{lem:coefficient-category}(i). Every object of
		$\mathcal V$ is a quotient of a direct sum of members of $\mathscr P$. For
		$P\in\mathscr P$, the functor $\operatorname{Hom}_{\mathcal V}(P,-)$ preserves
		direct sums by smallness and cokernels by projectivity, hence all small colimits,
		as in the proof of Lemma~\ref{lem:coefficient-category}(i).  For $P\in\mathscr P$ and a rigid space $T$ define
		\[
		\mathsf h_P\colon\operatorname{Shv}(T,\mathcal V)\to\operatorname{Shv}(T,\mathrm{Ab}),
		\qquad
		\mathsf h_P(\mathcal G)(U)=\operatorname{Hom}_{\mathcal V}(P,\mathcal G(U)),
		\]
		and by the same formula on presheaves.
		\begin{enumerate}
			\item $\mathsf h_P(\mathcal G)$ is a sheaf, because
			$\operatorname{Hom}_{\mathcal V}(P,-)$ preserves limits.
			\item $\mathsf h_P$ is exact.  The sheaf associated to a presheaf $\mathcal G$
			is $\mathcal G^{\#}=h(h(\mathcal G))$, where
			$h(\mathcal G)(U)=\operatorname{colim}_{\mathfrak U}
			\check H^0(\mathfrak U,\mathcal G)$ is a colimit over the filtered system
			of admissible coverings $\mathfrak U$ of $U$ of equalizers of products.
			Since $\operatorname{Hom}_{\mathcal V}(P,-)$ preserves limits and
			colimits, $\mathsf h_P(\mathcal G^{\#})=(\mathsf h_P\mathcal G)^{\#}$.  Kernels in
			$\operatorname{Shv}(T,\mathcal V)$ are computed sectionwise and cokernels
			are the sheaves associated to sectionwise cokernels;
			$\operatorname{Hom}_{\mathcal V}(P,-)$ is exact, so $\mathsf h_P$ preserves
			kernels and cokernels.
			\item $\mathsf h_P$ preserves injective objects.  For a $K$-vector space $L$
			let $L\otimes_KP$ be the object representing
			$Q\mapsto\operatorname{Hom}_K(L,\operatorname{Hom}_{\mathcal V}(P,Q))$;
			for a basis $J$ of $L$, $L\otimes_KP\simeq\bigoplus_JP$.  Since
			$\mathcal V$ is $K$-linear, for an abelian group $B$ and
			$Q\in\mathcal V$,
			\[
			\begin{aligned}
				&\operatorname{Hom}_{\mathcal V}\bigl((B\otimes_{\mathbb Z}K)\otimes_KP,Q\bigr)\\
				&\quad=\operatorname{Hom}_K\bigl(B\otimes_{\mathbb Z}K,
				\operatorname{Hom}_{\mathcal V}(P,Q)\bigr)\\
				&\quad=\operatorname{Hom}_{\mathbb Z}\bigl(B,\operatorname{Hom}_{\mathcal V}(P,Q)\bigr),
			\end{aligned}
			\tag{$*$}
			\]
			naturally in $B$ and $Q$.  Let
			$\iota\colon\operatorname{Shv}(T,\mathrm{Ab})\to\operatorname{PSh}(T,\mathrm{Ab})$
			be the inclusion, $L_P(\mathcal H)(U)=(\mathcal H(U)\otimes_{\mathbb Z}K)
			\otimes_KP$ and $\mathsf e_P=(-)^{\#}\circ L_P\circ\iota$.  For
			$\mathcal H\in\operatorname{Shv}(T,\mathrm{Ab})$ and
			$\mathcal G\in\operatorname{Shv}(T,\mathcal V)$,
			\[
			\operatorname{Hom}(\mathsf e_P\mathcal H,\mathcal G)
			=\operatorname{Hom}_{\operatorname{PSh}}(L_P\iota\mathcal H,\mathcal G)
			=\operatorname{Hom}_{\operatorname{PSh}}(\iota\mathcal H,\iota\mathsf h_P\mathcal G)
			=\operatorname{Hom}(\mathcal H,\mathsf h_P\mathcal G),
			\]
			by the universal property of $(-)^{\#}$, by $(*)$ for each $U$, and
			because $\iota$ is fully faithful.  As a left adjoint, $\mathsf e_P$ is
			right exact.  It is left exact: $\iota$ is left exact, $L_P$ is exact
			sectionwise ($-\otimes_{\mathbb Z}K$ is exact as $K$ is torsion free, and
			$L\mapsto L\otimes_KP$ is additive while every short exact sequence of
			$K$-vector spaces splits), and $(-)^{\#}$ is exact.  Hence $\mathsf e_P$ is
			exact, and its right adjoint $\mathsf h_P$ preserves injective objects.
			\item $\mathsf h_P\circ p_{\alpha,*}=p_{\alpha,*}\circ\mathsf h_P$: both send $\mathcal G$ to
			$W\mapsto\operatorname{Hom}_{\mathcal V}(P,\mathcal G(X_\alpha\times W))$ and
			a morphism $\varphi$ to composition with $\varphi_{X_\alpha\times W}$.
		\end{enumerate}
		Let $\mathcal F\to\mathcal I^\bullet$ be an injective resolution in
		$\operatorname{Shv}(X_\alpha\times Y_\alpha,\mathcal V)$.  By (2) and (3),
		$\mathsf h_P\mathcal F\to\mathsf h_P\mathcal I^\bullet$ is an injective resolution,
		so
		\begin{align*}
			&\mathsf h_P\bigl(\mathbf R^q p_{\alpha,*}\mathcal F\bigr) \\
			&\quad =\mathsf h_P\,\mathcal H^q\bigl(p_{\alpha,*}\mathcal I^\bullet\bigr) \\
			&\quad \overset{(2)}{\simeq}\mathcal H^q\bigl(\mathsf h_Pp_{\alpha,*}\mathcal I^\bullet\bigr) \\
			&\quad \overset{(4)}{=}\mathcal H^q\bigl(p_{\alpha,*}\mathsf h_P\mathcal I^\bullet\bigr) \\
			&\quad =\mathbf R^q p_{\alpha,*}(\mathsf h_P\mathcal F).
		\end{align*}
		The sheaf $\mathbf R^q p_{\alpha,*}(\mathsf h_P\mathcal F)$ is associated to
		the presheaf $W\mapsto H^q(X_\alpha\times W,\mathsf h_P\mathcal F)$
		\cite[Lemma~21.7.4, Tag~072W]{Stacks}, applied to the morphism of sites
		$W\mapsto p_\alpha^{-1}W$ with structure sheaves $\mathbb Z$.  Let
		$Y'_\alpha\subseteq Y_\alpha$ be an affinoid subdomain and $\mathcal G$
		an abelian sheaf on $\Omega=X_\alpha\times Y'_\alpha$.
		We compute its cohomology in the strong G-topology.
		The special G-topology of \cite[Sections~2.1 and~2.2]{dJvdP}
		gives the same category of sheaves. Indeed, the affinoid
		opens form a basis for both topologies and a covering of
		an affinoid by affinoids is admissible in either precisely
		when it admits a finite affinoid refinement.

		In (M1), $\Omega$ is quasi-compact of dimension at most
		$n_\alpha$. Hence $H^q(\Omega,\mathcal G)=0$ for $q>n_\alpha$
		by \cite[Proposition~2.5.8]{dJvdP}.

		In (M2) we apply the construction following
		Lemma~\ref{lem:laurent-exhaustion} to $X'=Y_\alpha\times Y'_\alpha$
		and the pullbacks of the generators of the ideal of
		$Z\cap Y_\alpha$ by the first projection. Then $X'^\circ=\Omega$.
		Since $\dim\Omega\leq n_\alpha$, \cite[Corollary~2.5.10]{dJvdP}
		gives $H^q(\Omega,\mathcal G)=0$ for $q>n_\alpha$.

		In both cases every admissible open of $Y_\alpha$ is covered by affinoid
		subdomains $Y'_\alpha$, and
		$H^q(X_\alpha\times Y'_\alpha,\mathsf h_P\mathcal F)=
		H^q(X_\alpha\times Y'_\alpha,(\mathsf h_P\mathcal F)|_{X_\alpha\times
			Y'_\alpha})$ \cite[Lemma~21.7.1, Tag~03F3]{Stacks}; so every section of
		the presheaf $W\mapsto H^q(X_\alpha\times W,\mathsf h_P\mathcal F)$ is locally
		zero for $q>\mathrm{cd}_\alpha$, and
		$\mathbf R^q p_{\alpha,*}(\mathsf h_P\mathcal F)=0$.  Thus
		$\operatorname{Hom}_{\mathcal V}\bigl(P,(\mathbf R^q p_{\alpha,*}\mathcal F)(W)\bigr)=0$
		for all $P\in\mathscr P$ and every admissible open $W\subseteq Y_\alpha$.  If
		$Q\in\mathcal V$ is nonzero, an epimorphism $\bigoplus_jP_j\to Q$ with
		$P_j\in\mathscr P$ is nonzero, so some $P_j\to Q$ is nonzero.  Hence
		$(\mathbf R^q p_{\alpha,*}\mathcal F)(W)=0$ for every $W$, that is,
		$\mathbf R^q p_{\alpha,*}\mathcal F=0$ for $q>\mathrm{cd}_\alpha$.
		With the count of connected components, $f$ is manageable.
		
		(ii) By (i) the inner morphism $f$ is manageable. Applying
		\cite[Proposition~2.8(ii)]{BodeHolonomic} to $f$ and $g$ gives
		the invertibility of $u_{g,f}$ on $\mathcal C$-complexes.
	\end{proof}
	
	\begin{example}[Differentiation on a closed disc]\label{ex:disc-heart}
		Let $D=\operatorname{Sp}K\langle t\rangle$ and $B=K\langle t\rangle$.
		The bounded injection $d:tB\to B\,dt$ has dense image, since every
		polynomial differential has a polynomial primitive.  On the other hand,
		\[
		\omega=\sum_{r\geq1}p^rt^{p^r-1}\,dt\in B\,dt,\qquad
		\int_0^t\omega=\sum_{r\geq1}t^{p^r}\notin B .
		\]
		Indeed the coefficients of the formal primitive along the subsequence
		$p^r$ are all equal to one.  The Banach cokernel of $d$ is zero.
		In the category $\mathcal V$ of Lemma~\ref{lem:coefficient-category},
		$I_{\mathcal E}(d)$ is a monomorphism, since $I_{\mathcal E}$ preserves
		kernels and $d$ is injective.  If its cokernel were zero, its inverse
		would give a bounded inverse to $d$ by full faithfulness of $I_{\mathcal E}$.
		Then $d$ would be onto, which $\omega$ excludes.  Hence the cokernel of
		$I_{\mathcal E}(d)$ in $\mathcal V$ is nonzero, although the Banach
		cokernel of $d$ vanishes.
		
		The completion in Lemma~\ref{lem:analytic-coefficients} can also be
		seen on this disc.  Let $D'=\{|t|\leq|\varpi|\}$ for a uniformizer
		$\varpi$, set $B'=K\langle t/\varpi\rangle$ and put $F=\operatorname{Frac}B$.
		We claim that the map
		\[
		B'\otimes_B\Dcap_D(D)\longrightarrow\Dcap_{D'}(D'),
		\qquad b\otimes P\longmapsto bP|_{D'}
		\]
		with algebraic tensor product is not onto.  Put $m_r=pr+1$ and
		\[
		b_r=(1-t)^{1/m_r}=\sum_{j\geq0}\binom{1/m_r}{j}(-t)^j,\qquad
		P=\sum_{r\geq1}\varpi^{r^2}b_r\partial_t^r .
		\]
		Since $1/m_r\in\mathbb Z_p$, approximation by nonnegative integers
		shows that each binomial coefficient lies in $\mathbb Z_p$.  Thus
		$b_r\in B'$ has norm one.  In the coordinate $u=t/\varpi$ one has
		$\partial_t=\varpi^{-1}\partial_u$.  At level $n$, in powers of
		$\varpi^n\partial_u$, the coefficient norms of $P$ are
		$|\varpi|^{r^2-(n+1)r}\to0$.  This gives a section on $D'$ by the
		coordinate description in \cite[proof of Lemma~6.5]{BodeSixOps}.
		
		If $P=\sum_{\nu=1}^N c_\nu P_\nu|_{D'}$ with $c_\nu\in B'$ and
		$P_\nu\in\Dcap_D(D)$, comparison of the coefficients of $\partial_t^r$
		would put all $b_r$ in $\sum_\nu Fc_\nu\subset\operatorname{Frac}B'$.
		Their $F$-span would then have a finite basis chosen among the $b_r$.
		These basis elements are algebraic over $F$, so they generate a finite
		field extension containing every $b_r$.  But the order of vanishing
		at $t=1$ is a discrete valuation on $F$ with uniformizer $1-t$.
		Eisenstein's criterion applied to $Z^{m_r}-(1-t)$ gives
		$[F(b_r):F]=m_r$, which is unbounded.
	\end{example}
	
	\begin{example}[Two open immersions]\label{ex:disc-open}
		In the coordinate $u=t^{-1}$ the complement of $0$ in $\mathbb P^1$
		is the increasing union, for $m\geq0$, of the discs
		\[
		\{|u|\leq|\varpi|^{-m}\}
		=\{|u|\leq1\}\cup\{|\varpi|^m\leq |t|\leq1\}.
		\]
		The annuli on the right are the Laurent domains of
		Lemma~\ref{lem:laurent-exhaustion}.  On every affinoid mapping to
		the complement, $u$ is bounded, so the image lies in a single disc.
		
		Now take $D=\operatorname{Sp}K\langle t\rangle$ and let $j:U=\{|t|<1\}\hookrightarrow D$ be the open unit disc in the
		closed disc.  Its complement $A=\{|t|=1\}$ is an affinoid domain,
		Zariski dense in $D$ by uniqueness of Laurent expansions.  We claim that
		$H^0(j_+\mathcal O_U)=j_*\mathcal O_U$ is not coadmissible.
		Indeed, suppose it were.  The tangent sheaf of $D$ has the free Lie
		lattice generated by $\partial_t$ over $\mathcal O_K\langle t\rangle$.
		On global sections, the restriction morphism
		$\mathcal O_D\to j_*\mathcal O_U$ is the $\Dcap_D(D)$-linear map
		$K\langle t\rangle\to\mathcal O(U)$. It is injective, as we see by
		restricting a power series to $|t|\leq|\varpi|$.
		By \cite[Theorems~8.2 and~9.5 of the preprint]{AWI},
		the two coadmissible sheaves are obtained from their global
		sections by localization, and this functor is exact.
		The restriction morphism would thus be a monomorphism
		of sheaves. Taking sections on $A$, we would obtain
		an injection
		\[
		K\langle t,t^{-1}\rangle\longrightarrow\mathcal O(U\cap A)=0,
		\]
		which is absurd.
		Thus coadmissibility already fails in degree zero, independently of
		any bound on the higher direct images.
	\end{example}
	
	\begin{example}[The middle flags of a gallery]\label{ex:middle-flags}
		For $\mathrm{SL}_2$ the fibre of $U_{(s,s)}\to X^2$ over $(x,z)$
		is the set of possible middle flags
		\[
		\{y\in\mathbb P^1:y\ne x,\ y\ne z\}
		\simeq
		\begin{cases}
			\mathbb A^1,&x=z,\\
			\mathbb G_m,&x\ne z
		\end{cases}
		\]
		over the residue field of the pair, with analytification understood.
		In particular the image meets the diagonal and neither type of fibre
		is a point.  This explains the reducedness assumption in
		Lemma~\ref{lem:open-gallery-orbit}.
		
		For $\mathrm{SL}_3$ write $x_i=(L_i\subset V_i)$ and let $s$ change
		the line and $t$ the plane.  For the upper triangular Borel the
		cocharacters of Lemma~\ref{lem:gallery-geometry}(i) may be taken to be
		\[
		y_s(z)=\operatorname{diag}(z,z,z^{-2}),\qquad
		y_t(z)=\operatorname{diag}(z^2,z^{-1},z^{-1}).
		\]
		Their pairings with the two simple roots are $(0,3)$ and $(3,0)$.
		The two steps of $(s,t)$ have the form
		\[
		(L_0\subset V_0)\xrightarrow{\ s\ }(L_2\subset V_0)
		\xrightarrow{\ t\ }(L_2\subset V_2).
		\]
		Thus $\beta_{(s,t)}$ identifies $E_{(s,t)}$ with the closed
		incidence locus $L_2\subset V_0$.  The displayed middle flag defines
		the inverse in families.  The equations $L_2=L_0$ and $V_2=V_0$
		cut out $D'_1$ and $D'_2$, respectively, and their intersection is
		the diagonal.  For $(s,t,s)$ and opposite endpoints one obtains
		\[
		L_1=L_2=V_0\cap V_3,\qquad V_1=V_0,\qquad V_2=V_3 .
		\]
		Indeed $L_0\not\subset V_3$ and $L_3\not\subset V_0$, so each of
		these three steps changes the flag.
	\end{example}
	
	\begin{example}[A singular orbit closure in type $C_2$]\label{ex:lagrangian}
		For $\mathrm{Sp}_4$ the planes $V_i$ in a flag are Lagrangian.
		Keep the preceding convention for $s,t$.  The closed gallery of type
		$(s,t,s)$ adds to its endpoints a line $M$ with
		\[
		(L_0\subset V_0)\longrightarrow(M\subset V_0)
		\longrightarrow(M\subset V_3)\longrightarrow(L_3\subset V_3).
		\]
		Its image is the locus of pairs with $\dim(V_0\cap V_3)\geq1$.  As $m_{st}=4$, the word is
		reduced.  By Lemma~\ref{lem:open-gallery-orbit} the open gallery maps
		onto $O_{sts}$, and by density and properness the image of the closed
		gallery is its closure.  Over the locus of intersection dimension one,
		$M=\ker(V_0\to K^4/V_3)$ gives the inverse in families.
		
		Choose a pair of complementary Lagrangians.  On the chart of planes
		transverse to the second, $V_0,V_3$ are graphs of symmetric matrices
		$A_0,A_3$.  Writing
		\[
		A_3-A_0=\begin{pmatrix}a&b\\ b&c\end{pmatrix},
		\qquad \dim(V_0\cap V_3)=\dim\ker(A_3-A_0),
		\]
		we obtain the reduced equation $ac-b^2=0$, with the coordinates of
		$A_0$ and the two choices of lines free.  Its gradient $(c,-2b,a)$
		vanishes at equal planes.  The smooth gallery resolves this singularity,
		with fibre $\mathbb P(V_0)$ there.
	\end{example}
	
	\section{Gallery composition and the coefficient action}
	\label{sec:galleries}
	
	In this section we endow $\mathscr H_{\rm geom}$ with a
	monoidal structure and construct its action on $\Czero(X)$
	(Theorem~\ref{thm:monoidal-geometric-action}). The kernel
	relations of Section~\ref{sec:braids} will be established
	in this monoidal category.

	We begin with a smooth correspondence
	$X\xleftarrow{a}C\xrightarrow{b}X$ as in
	Definition~\ref{def:analytic-convolution}, with kernel $Q_C$.
	By the projection formula
	(Proposition~\ref{prop:internal-projection}), the action
	of $Q_C$ on coefficients is given by the functor $b_+a^!$
	(Theorem~\ref{thm:analytic-evaluation}). For two such
	correspondences $C$ and $D$, the inverse image along the
	matching diagonal identifies the intermediate points and
	leads to the description of $Q_D\star Q_C$ as the kernel
	of the composite correspondence
	(Theorem~\ref{thm:general-gallery-comparison}).

	The category $\mathscr H_{\rm geom}$ is generated by the
	kernels $Q_{\mathbf s}$ under shifts, cones and direct
	summands. To extend the preceding constructions to this
	category, we need to control the exterior products of its
	objects, both among themselves and with coefficients
	$M\in\Czero(X)$. Indeed, the exterior product of two objects
	of $\Czero(\mathbb P^{1,\mathrm{rig}}_K)$ may fail to be
	$0$-holonomic (Corollary~\ref{cor:two-coefficients}).
	For the geometric kernels, we establish the required
	stability by reducing to the generators
	(Lemma~\ref{lem:geometric-exterior-admissibility}).

	We then compare each parenthesization of an iterated product
	with the simultaneous convolution of its factors
	(Lemma~\ref{lem:simultaneous-integration}). These comparisons
	give the associativity isomorphisms and their compatibility
	with the pentagon identity.

	We close the section with two duality lemmas, which will be
	used in Section~\ref{sec:open}, and with two examples. The first
	shows that the bounds of Lemma~\ref{lem:bounded-diagrams}(ii) are
	attained. The second shows that the convolution of two generators
	depends on the order of the factors.
	
	\subsection{Exterior products and composition of correspondences}
	\label{subsec:gallery-evaluation}
	
	Let $X\xleftarrow{a} C\xrightarrow{b}X$ be a correspondence as in
	Definition~\ref{def:analytic-convolution}.  Our first task is to
	identify $\Phi_{Q_C}(M)$ with $b_+a^!M$.  For this we need the
	projection formula for $(a,b):C\to X^2$.  We will deduce it from
	the comparison for exterior products by taking the inverse image
	along the diagonal.  Since in this calculation we pass from
	extraordinary to unshifted inverse images, let us specify the
	isomorphisms we use to move the shifts through a tensor product.
	
	\emph{Shift conventions.}
	We use the cohomological convention for complexes, so that
	$E[r]^q=E^{q+r}$ and $d_{E[r]}=(-1)^rd_E$. For a homogeneous element
	$x$ of $E$, we denote by $|x|$ its degree before shifting. Given two
	complexes $E,F$ and integers $r,s$, we consider the suspension
	isomorphism
	\begin{equation}\label{eq:suspension}
		\mathrm{su}_{r,s}:E[r]\widetilde\otimes F[s]\longrightarrow
		(E\widetilde\otimes F)[r+s],\qquad
		x\otimes y\longmapsto(-1)^{s|x|}x\otimes y.
	\end{equation}
	This is the sign rule of \cite[Tag~0FNG]{Stacks}.
	Indeed, for $x\in E^q$, the compatibility with the differentials
	follows from the identity
	\begin{align*}
		&(-1)^{r+s(q+1)}d_Ex\otimes y
		+(-1)^{q-r+s+sq}x\otimes d_Fy\\
		&\qquad=(-1)^{r+s+sq}
		\bigl(d_Ex\otimes y+(-1)^qx\otimes d_Fy\bigr).
	\end{align*}
	Since the actions of the coefficient algebras preserve degrees,
	the same formula applies to completed balanced tensor products
	and, using the coefficient objects of
	Section~\ref{subsec:joint-localization}, to exterior products
	\[
		E[r]\boxtimes F[s]\longrightarrow(E\boxtimes F)[r+s].
	\]
	We bracket iterated products from the left and define the corresponding
	suspension isomorphisms recursively by $\mathrm{su}_{t_1}=\operatorname{id}$
	and
	\begin{equation}\label{eq:iterated-suspension}
		\mathrm{su}_{t_1,\ldots,t_k}
		=\mathrm{su}_{t_1+\cdots+t_{k-1},t_k}\,
		(\mathrm{su}_{t_1,\ldots,t_{k-1}}\otimes\operatorname{id}).
	\end{equation}
	The last step of \eqref{eq:iterated-suspension} contributes the sign
	$(-1)^{t_k(|x_1|+\cdots+|x_{k-1}|)}$, since the degree of
	$x_1\otimes\cdots\otimes x_{k-1}$ before shifting is
	$|x_1|+\cdots+|x_{k-1}|$. By induction on $k$, on a homogeneous tensor
	$x_1\otimes\cdots\otimes x_k$ the sign introduced by the suspensions is
	$(-1)^{\sum_{i<j}t_j|x_i|}$. We use these isomorphisms together
	with the Koszul symmetry
	\[
		\mathrm{sym}:E\widetilde\otimes F\longrightarrow
		F\widetilde\otimes E,\qquad
		x\otimes y\longmapsto(-1)^{|x||y|}y\otimes x.
	\]
	
	Let $f:Y\to Z$ be a morphism of smooth spaces and put
	$c=\dim Z-\dim Y$. Recall from Definition~\ref{def:analytic-pullback}
	that $f^\dagger=f^![c]$. The suspension isomorphisms induce the
	corresponding comparisons for the direct and inverse image functors.
	More precisely, for $L$ on $Y$ and $k\in\mathbb Z$, we denote by
	\begin{equation}\label{eq:direct-shift}
		\sigma_{f,L,k}:f_+(L[k])\xrightarrow{\ \sim\ }(f_+L)[k]
	\end{equation}
	the isomorphism obtained by applying $Rf_*$ to
	\[
		\mathrm{su}_{0,k}:
		B^\bullet\widetilde\otimes_{\Dcap_Y}L[k]
		\longrightarrow
		(B^\bullet\widetilde\otimes_{\Dcap_Y}L)[k],
		\qquad
		t\otimes\ell\longmapsto(-1)^{k|t|}t\otimes\ell,
	\]
	where $B^\bullet$ is a homotopically flat representative of the
	transfer bimodule $B_f$. Here we use the shift identification for
	$Rf_*$, which is termwise the identity on shifted injective
	resolutions.
	
	Similarly, applying $\mathrm{su}_{0,k}$ to
	$T_f\widetilde\otimes^{\mathbf L}f^{-1}L$, for $L$ on $Z$, gives
	\begin{equation}\label{eq:inverse-shift}
		\begin{aligned}
			\sigma^\dagger_{f,L,k}:f^\dagger(L[k])
			&\xrightarrow{\ \sim\ }(f^\dagger L)[k],\\
			\sigma^!_{f,L,k}=\sigma^\dagger_{f,L,k}[-c]:
			f^!(L[k])&\xrightarrow{\ \sim\ }(f^!L)[k].
		\end{aligned}
	\end{equation}
	In the second line we identify $[k][-c]$ and $[-c][k]$
	with $[k-c]$ by the identity of complexes. This specifies
	the comparison of shifts used here. These isomorphisms
	respect the module structures and are natural in $L$. We omit $L$ and $k$ from the notation whenever they are
	determined by the context.
	
	\emph{Exterior and tensor comparisons.}
	Let $Y,Z$ be smooth spaces of dimensions $d_Y,d_Z$, respectively,
	and denote by $p_Y,p_Z$ the projections from $Y\times Z$.
	We first express the exterior product in terms of the unshifted
	inverse images. For $A\in\mathscr D_{\rm amb}(Y)$ and
	$B\in\mathscr D_{\rm amb}(Z)$, the comparison of
	\cite[Lemma~3.7]{BodeHolonomic}, together with
	Definition~\ref{def:analytic-pullback}, gives the isomorphism
	\begin{equation}\label{eq:exterior-comparison}
		\begin{aligned}
			\mathrm{ex}_{A,B}:A\boxtimes B
			&\xrightarrow{\ \sim\ }
			\bigl(p_Y^!A\widetilde\otimes^{\mathbf L}_{\mathcal O_{Y\times Z}}
			p_Z^!B\bigr)[-d_Y-d_Z]\\
			&=\bigl(p_Y^\dagger A[d_Z]
			\widetilde\otimes^{\mathbf L}_{\mathcal O_{Y\times Z}}
			p_Z^\dagger B[d_Y]\bigr)[-d_Y-d_Z]\\
			&\xrightarrow{\ \mathrm{su}_{d_Z,d_Y}[-d_Y-d_Z]\ }
			p_Y^\dagger A\widetilde\otimes^{\mathbf L}_{\mathcal O_{Y\times Z}}
			p_Z^\dagger B.
		\end{aligned}
	\end{equation}
	When both factors are defined on $Y$, restriction along the
	diagonal $\Delta_Y:Y\to Y\times Y$ relates the exterior product
	to the internal tensor product. The comparison of
	\cite[Lemma~3.6]{BodeHolonomic} already carries the shift
	$[d_Y]$. Inverting it, we obtain
	\begin{equation}\label{eq:diagonal-comparison}
		\mathrm{dg}_{A,C}:\Delta_Y^\dagger(A\boxtimes C)
		=\Delta_Y^!(A\boxtimes C)[d_Y]
		\xrightarrow{\ \sim\ }
		A\widetilde\otimes^{\mathbf L}_{\mathcal O_Y}C
	\end{equation}
	for $A,C\in\mathscr D_{\rm amb}(Y)$.
	
	Taking $A=\mathcal O_Y$ in \eqref{eq:exterior-comparison} and using
	the coefficient isomorphism $\mathrm{so}_{p_Y}$ of
	Lemma~\ref{lem:analytic-coefficients}, we obtain the exterior
	unit comparison $\upsilon_B$. Applying the same construction
	to the structure sheaf of $Z$ gives $\xi_{Y,Z}$. Explicitly,
	these are the composites
	\begin{equation}\label{eq:exterior-unit}
		\begin{aligned}
			\upsilon_B:\mathcal O_Y\boxtimes B
			&\xrightarrow{\ \mathrm{ex}_{\mathcal O_Y,B}\ }
			p_Y^\dagger\mathcal O_Y
			\widetilde\otimes^{\mathbf L}_{\mathcal O_{Y\times Z}}
			p_Z^\dagger B\\
			&\xrightarrow{\ \mathrm{so}_{p_Y}\otimes1\ }
			\mathcal O_{Y\times Z}
			\widetilde\otimes^{\mathbf L}_{\mathcal O_{Y\times Z}}
			p_Z^\dagger B
			\xrightarrow{\ \sim\ }p_Z^\dagger B,\\
			\xi_{Y,Z}:\mathcal O_Y\boxtimes\mathcal O_Z
			&\xrightarrow{\ \upsilon_{\mathcal O_Z}\ }
			p_Z^\dagger\mathcal O_Z
			\xrightarrow{\ \mathrm{so}_{p_Z}\ }\mathcal O_{Y\times Z}.
		\end{aligned}
	\end{equation}
	The last arrow in the definition of $\upsilon_B$ is the unit
	isomorphism for the internal tensor product.
	
	To interchange the factors, consider the isomorphism
	$\mathrm{sw}:Y\times Z\to Z\times Y$. By
	Lemma~\ref{lem:iso-operations}(i), its unshifted inverse image
	is identified with the sheaf inverse image. The symmetry of
	the coefficient objects of Section~\ref{subsec:joint-localization}
	therefore induces
	\begin{equation}\label{eq:exterior-swap}
		\mathrm{tw}_{A,B}:A\boxtimes B\xrightarrow{\ \sim\ }
		\mathrm{sw}^\dagger(B\boxtimes A),\qquad
		h\otimes(a\otimes b)\longmapsto
		(-1)^{|a||b|}h\otimes(b\otimes a).
	\end{equation}
	For a permutation of several factors we use the composites
	of these isomorphisms, with the Koszul signs determined by
	the permutation.
	
	Let now $h:V\to W$ be a morphism of smooth spaces and put
	$d=\dim V-\dim W$. For $L_1,L_2\in\mathscr D_{\rm amb}(W)$,
	we express the tensor comparison of
	\cite[Lemma~3.10]{BodeHolonomic} in terms of $h^\dagger$.
	Since $h^!=h^\dagger[d]$, the suspension convention gives
	\begin{equation}\label{eq:tensor-comparison}
		\begin{aligned}
			\mathrm{tc}_h:
			h^\dagger L_1
			\widetilde\otimes^{\mathbf L}_{\mathcal O_V}
			h^\dagger L_2
			&\xrightarrow{\ \mathrm{su}_{d,d}^{-1}[-2d]\ }
			\bigl(h^!L_1
			\widetilde\otimes^{\mathbf L}_{\mathcal O_V}
			h^!L_2\bigr)[-2d]\\
			&\xrightarrow{\ \sim\ }
			h^!\bigl(L_1
			\widetilde\otimes^{\mathbf L}_{\mathcal O_W}
			L_2\bigr)[-d]\\
			&=h^\dagger\bigl(L_1
			\widetilde\otimes^{\mathbf L}_{\mathcal O_W}L_2\bigr).
		\end{aligned}
	\end{equation}
	Here the second arrow is the comparison of the cited lemma,
	shifted by $[-d]$. Lemma~\ref{lem:exterior-toolkit}(i) shows that
	$\mathrm{tc}_h$ is the comparison \eqref{eq:derived-pullback-tensor}
	of Lemma~\ref{lem:derived-completed-tensor-products}(ii), so the
	two uses of the notation agree.
	
	It remains to introduce the comparisons between exterior
	products and direct images. For a projective morphism
	$f:Y\to Y'$ and bounded $\mathcal C$-complexes $A,B$ on
	$Y,Z$, respectively, we denote by
	\begin{equation}\label{eq:exterior-direct-first}
		\kappa_f(A,B):(f_+A)\boxtimes B
		\longrightarrow(f\times\operatorname{id}_Z)_+(A\boxtimes B)
	\end{equation}
	the morphism $K_{f,\operatorname{id}_Z}(A,B)$ of
	Lemma~\ref{lem:exterior-direct-images}. Its adjoint is the
	universal tensor map used in \cite[Proposition~3.9]{BodeHolonomic}.
	This is the comparison in the first variable. We
	obtain the corresponding morphism in the second variable
	by interchanging the factors.
	
	More precisely, given a projective morphism $g:Z\to Z'$,
	let $\mathrm{sw}:Y\times Z'\to Z'\times Y$ and
	$\mathrm{sw}':Y\times Z\to Z\times Y$ be the factor swaps.
	The identity
	\[
		(g\times\operatorname{id}_Y)\,\mathrm{sw}'
		=\mathrm{sw}\,(\operatorname{id}_Y\times g)
	\]
	allows us to use the base change isomorphism
	\eqref{eq:iso-base-change}. Together with
	\eqref{eq:exterior-swap}, it gives the composite
	\begin{equation}\label{eq:exterior-direct-second}
		\begin{aligned}
			\kappa'_g(A,B):A\boxtimes(g_+B)
			&\xrightarrow{\ \mathrm{tw}_{A,g_+B}\ }
			\mathrm{sw}^\dagger\bigl((g_+B)\boxtimes A\bigr)\\
			&\xrightarrow{\ \mathrm{sw}^\dagger\kappa_g(B,A)\ }
			\mathrm{sw}^\dagger(g\times\operatorname{id}_Y)_+
			(B\boxtimes A)\\
			&\xrightarrow{\ \sim\ }
			(\operatorname{id}_Y\times g)_+
			\mathrm{sw}'^\dagger(B\boxtimes A)\\
			&\xrightarrow{\ (\operatorname{id}_Y\times g)_+
			\mathrm{tw}_{A,B}^{-1}\ }
			(\operatorname{id}_Y\times g)_+(A\boxtimes B).
		\end{aligned}
	\end{equation}
	
	The composition of correspondences will involve exterior
	products, restriction along diagonals and projective direct
	images. To relate these operations, we examine the preceding
	comparisons on homotopically flat representatives, using the
	derived tensor constructions established in
	Lemmas~\ref{lem:derived-completed-tensor-products}
	and~\ref{lem:exterior-direct-images}.
	
	\begin{lemma}[Exterior, diagonal and tensor comparisons]
		\label{lem:exterior-toolkit}
		Let $Y,Z$ be smooth spaces of dimensions $d_Y,d_Z$.
	
		\begin{enumerate}
			\item[(i)]
			For a morphism $h:V\to W$ of smooth spaces,
			the tensor comparison $\mathrm{tc}_h$ is an
			isomorphism, natural in $L_1$ and $L_2$.
			Put $R=h^{-1}\mathcal O_W$, $S=\mathcal O_V$
			and let $P_1,P_2$ be homotopically flat
			$h^{-1}\Dcap_W$-resolutions of
			$h^{-1}L_1,h^{-1}L_2$, respectively.
			The complexes
			\[
				S\widetilde\otimes_R P_1,\qquad
				S\widetilde\otimes_R P_2,\qquad
				S\widetilde\otimes_R
				(P_1\widetilde\otimes_R P_2)
			\]
			represent $h^\dagger L_1$, $h^\dagger L_2$
			and
			$h^\dagger(L_1\widetilde\otimes^{\mathbf L}L_2)$
			with their transfer actions. On these
			representatives, we have
			\begin{align*}
				\mathrm{tc}_h
				\bigl((a\otimes p)\otimes(b\otimes q)\bigr)
				&=ab\otimes(p\otimes q),\\
				\mathrm{tc}_h^{-1}
				\bigl(s\otimes(p\otimes q)\bigr)
				&=(s\otimes p)\otimes(1\otimes q).
			\end{align*}
	
			\item[(ii)]
			The maps $\mathrm{ex}_{A,B}$,
			$\mathrm{dg}_{A,C}$, $\upsilon_B$,
			$\xi_{Y,Z}$ and $\mathrm{tw}_{A,B}$
			are isomorphisms, natural in $A,B,C$.
			On homotopically flat coefficient
			resolutions, $\mathrm{ex}_{A,B}^{-1}$
			is given by
			\[
				(u\otimes a)\otimes(v\otimes b)
				\longmapsto uv\otimes(a\otimes b).
			\]
			The underlying coefficient map of
			$\mathrm{dg}_{A,C}$ is
			\begin{align*}
				\Delta_Y^\dagger(A\boxtimes C)
				&\simeq
				\mathcal O_Y
				\widetilde\otimes^{\mathbf L}_{
					\mathcal O_Y\widetilde\otimes_K\mathcal O_Y}
				(A\widetilde\otimes_K^{\mathbf L}C)\\
				&\longrightarrow
				A\widetilde\otimes^{\mathbf L}_{\mathcal O_Y}C,
			\end{align*}
			given on representatives by
			$h\otimes(a\otimes c)\mapsto ha\otimes c$.
			Through this identification, a tangent
			field $v$ on $Y$ acts by
			\[
				v(a\otimes c)=va\otimes c+a\otimes vc.
			\]
	
			\item[(iii)]
			If $f:Y\to Y'$ and $g:Z\to Z'$ are
			projective and $A,B$ are bounded
			$\mathcal C$-complexes, then
			$\kappa_f(A,B)$ and $\kappa'_g(A,B)$
			are isomorphisms. For morphisms
			$\alpha:A\to A'$ and $\beta:B\to B'$
			of bounded $\mathcal C$-complexes,
			we have
			\begin{align*}
				\kappa_f(A',B')
				\bigl((f_+\alpha)\boxtimes\beta\bigr)
				&=(f\times\operatorname{id}_Z)_+
				(\alpha\boxtimes\beta)\,
				\kappa_f(A,B),\\
				\kappa'_g(A',B')
				\bigl(\alpha\boxtimes(g_+\beta)\bigr)
				&=(\operatorname{id}_Y\times g)_+
				(\alpha\boxtimes\beta)\,
				\kappa'_g(A,B).
			\end{align*}
		\end{enumerate}
	\end{lemma}
	
	\begin{proof}
		\emph{(i).}
		Put $D=h^{-1}\Dcap_W$. By the flatness
		calculation of Lemma~\ref{lem:analytic-coefficients},
		the complexes $P_1,P_2$ are homotopically flat
		over $R$. The same holds for their tensor
		product, whereas extension of scalars makes
		$S\widetilde\otimes_R P_i$ homotopically flat
		over $S$.
	
		To compute the transfer inverse image of
		$P_1\widetilde\otimes_R P_2$, we take a
		homotopically flat $D$-resolution
		$G\to P_1\widetilde\otimes_R P_2$.
		Since both complexes are homotopically flat
		over $R$, we obtain the quasi-isomorphism
		\[
			T_h\widetilde\otimes_D G
			\simeq S\widetilde\otimes_R G
			\xrightarrow{\sim}
			S\widetilde\otimes_R
			(P_1\widetilde\otimes_R P_2).
		\]
		We may therefore compute both sides of
		$\mathrm{tc}_h$ using these representatives.
		By Lemma~\ref{lem:derived-completed-tensor-products}(ii),
		whose calculation applies to all $D$-modules,
		the comparison and its inverse are induced
		by multiplication and the unit of $S$,
		respectively, giving the formulas in (i)
		with their transfer actions. The resulting
		comparison is that of
		\cite[Lemma~3.10]{BodeHolonomic},
		expressed in our unshifted convention
		through \eqref{eq:tensor-comparison}. On the
		representatives $(S\widetilde\otimes_RP_a)[d]$ of
		$h^!L_a$, an element $x\otimes y$ with $x$ of unshifted
		degree $i$ has differential
		$(-1)^d\,dx\otimes y+(-1)^ix\otimes dy$ in
		$(h^!L_1\widetilde\otimes h^!L_2)[-2d]$, whereas the target
		$h^!(L_1\widetilde\otimes L_2)[-d]$ has differential
		$dx\otimes y+(-1)^ix\otimes dy$. We take the
		comparison induced by multiplication, with the
		suspension \eqref{eq:suspension}. Thus the second
		arrow on these elements is multiplication with the
		factor $(-1)^{di}$. Indeed,
		\[
		(-1)^{d}(-1)^{d(i+1)}\,dx\otimes y+(-1)^{i}(-1)^{di}\,x\otimes dy
		=(-1)^{di}\bigl(dx\otimes y+(-1)^ix\otimes dy\bigr).
		\]
		The inverse suspension $\mathrm{su}_{d,d}^{-1}[-2d]$
		contributes the same sign. The two signs cancel.
	
		\emph{(ii).}
		To compute $\mathrm{ex}_{A,B}^{-1}$, put
		$P=p_Y^\dagger A$, $Q=p_Z^\dagger B$ and
		\[
			M=(P[d_Z]\widetilde\otimes Q[d_Y])
			[-d_Y-d_Z].
		\]
		We work on the homotopically flat
		representatives of
		Lemma~\ref{lem:homotopically-flat-resolutions}.
		For $x\in P^i$ and $y\in Q$, the differential
		of $M$, written on unshifted elements, is
		\begin{align*}
			d_M(x\otimes y)
			&=(-1)^{d_Y+d_Z}
			\bigl((-1)^{d_Z}dx\otimes y
			+(-1)^{i-d_Z+d_Y}x\otimes dy\bigr)\\
			&=(-1)^{d_Y}dx\otimes y
			+(-1)^ix\otimes dy.
		\end{align*}
		Thus the second arrow of
		\eqref{eq:exterior-comparison} is given by
		$x\otimes y\mapsto(-1)^{d_Yi}x\otimes y$,
		in accordance with \eqref{eq:suspension}.
		For the inverse of the first arrow we use multiplication
		in degree zero and the same suspension convention.
		As in (i), with $d$ replaced by $d_Y$, this gives
		\[
			(u\otimes a)\otimes(v\otimes b)
			\longmapsto
			(-1)^{d_Y|a|}uv\otimes(a\otimes b).
		\]
		Since $u$ and $v$ have degree zero, the
		two signs cancel when we compose the
		inverse arrows, giving the asserted
		formula for $\mathrm{ex}_{A,B}^{-1}$.
	
		Let us now restrict to the diagonal.
		Since $\Delta_Y^{-1}p_i^{-1}\mathcal O_Y
		=\mathcal O_Y$ for $i=1,2$, the two
		coefficient actions are identified through
		multiplication
		\[
			\mathcal O_Y\widetilde\otimes_K\mathcal O_Y
			\longrightarrow\mathcal O_Y,
			\qquad u\otimes v\longmapsto uv.
		\]
		On free resolutions, the resulting
		coefficient comparison and its inverse
		are given by
		\[
			h\otimes(a\otimes c)\longmapsto ha\otimes c,
			\qquad
			a\otimes c\longmapsto1\otimes(a\otimes c).
		\]
		These maps are inverse by the balancing
		relations over the two coefficient factors.
		To check the comparison for arbitrary complexes,
		we may also apply $\Delta_Y^\dagger$ to
		$\mathrm{ex}_{A,C}$ and use (i). The two structure maps
		$p_1\Delta_Y$ and $p_2\Delta_Y$ are the identity. Thus
		\[
		 \Delta_Y^\dagger(A\boxtimes C)
		 \simeq\Delta_Y^\dagger p_1^\dagger A
		 \widetilde\otimes^{\mathbf L}_{\mathcal O_Y}
		 \Delta_Y^\dagger p_2^\dagger C
		 \simeq A\widetilde\otimes^{\mathbf L}_{\mathcal O_Y}C .
		\]
		On simultaneous flat resolutions as in
		Lemma~\ref{lem:homotopically-flat-resolutions} the
		composite multiplies the two coefficients on the
		diagonal. This is the balanced map just described.
		As the diagonal transfer sends $v$ to
		$v^{(1)}+v^{(2)}$, the induced differential
		action is
		\[
			v(a\otimes c)=va\otimes c+a\otimes vc.
		\]
		The underlying coefficient map is the
		isomorphism of \cite[Lemma~3.4]{BodeHolonomic}.
		The comparisons $\mathrm{ex}$ and
		$\mathrm{dg}$ are therefore those of
		\cite[Lemmas~3.6--3.7]{BodeHolonomic}.
		Together with the unit and symmetry
		isomorphisms of
		Lemma~\ref{lem:derived-completed-tensor-products},
		they give the remaining natural
		isomorphisms of (ii).
	
		\emph{(iii).}
		The first comparison is
		$\kappa_f(A,B)=K_{f,\operatorname{id}_Z}(A,B)$.
		It is invertible by
		Lemma~\ref{lem:exterior-direct-images}(ii), which
		identifies this map with the exterior comparison of
		\cite[Proposition~3.9]{BodeHolonomic} for a projective
		morphism. For the first naturality identity it is
		enough to take the adjoints used to construct $K$.
		Restriction of sections and exterior multiplication
		commute with the two coefficient maps. Hence these
		adjoints agree, and the identity follows. In other words, the
		first naturality identity is the naturality of
		$K_{f,\operatorname{id}_Z}$ in
		Lemma~\ref{lem:exterior-direct-images}(i), once we
		identify $\operatorname{id}_{Z,+}$ with the identity
		functor by the unit equivalences of
		Lemma~\ref{lem:relative-tensor-associativity}.
	
		To pass to $\kappa'_g$, we use
		\eqref{eq:exterior-direct-second}.
		The first and last arrows are isomorphisms
		by (ii), the second by the preceding
		argument applied to $g$, and the third by
		Lemma~\ref{lem:iso-operations}(iii).
		Since each arrow is natural in $A,B$,
		their composite gives the second
		naturality identity of (iii).
	\end{proof}
	
	\begin{lemma}[Cohomological bounds for the analytic operations]
		\label{lem:bounded-diagrams}
		For a complex $L$, write $\operatorname{amp}(L)\subseteq[u,v]$
		when $H^j(L)=0$ for $j\notin[u,v]$, the cohomology being taken in the
		ambient abelian heart.  Let $M$ be a bounded $\mathcal C$-complex with
		$\operatorname{amp}(M)\subseteq[a,b]$.
		\begin{enumerate}
			\item[(i)] If $f:Y\to Z$ is smooth of relative dimension $r$ and $M$ is
			on $Z$, then $\operatorname{amp}(f^\dagger M)\subseteq[a,b]$ and
			$\operatorname{amp}(f^!M)\subseteq[a-r,b-r]$.
			\item[(ii)] If $i:T\hookrightarrow Y$ is a closed immersion of
			codimension $c$ and $M$ is on $Y$, then
			$\operatorname{amp}(i^\dagger M)\subseteq[a-c,b]$ and
			$\operatorname{amp}(i^!M)\subseteq[a,b+c]$.
			\item[(iii)] If $f:Y\to Z$ is a morphism, $d=\dim Y$, $d'=\dim Z$ and $M$
			is on $Z$, then $\operatorname{amp}(f^\dagger M)\subseteq[a-d',b]$ and
			$\operatorname{amp}(f^!M)\subseteq[a-d,b-d+d']$.
			\item[(iv)] If $f:C\to Y$ is projective, $f=\operatorname{pr}\,i$ with
			$i:C\hookrightarrow\mathbb P^N\times Y$ a closed immersion and
			$\operatorname{pr}$ the projection, and $M$ is on $C$, then
			$\operatorname{amp}(f_+M)\subseteq[a-N,b+N]$.
			\item[(v)] If $g$ is smooth of relative dimension $r$, $h$ is projective
			with a projective embedding into $\mathbb P^{N_h}$ over its target,
			and $s\in\mathbb Z$, then
			\[
			\begin{aligned}
				\operatorname{amp}\bigl(h_+(g^\dagger M)[s]\bigr)&\subseteq
				[a-N_h-s,b+N_h-s],\\
				\operatorname{amp}\bigl(h_+(g^!M)[s]\bigr)&\subseteq
				[a-N_h-s-r,b+N_h-s-r].
			\end{aligned}
			\]
		\end{enumerate}
		If $M$ is $0$-holonomic, in each case the complex obtained is bounded
		$0$-holonomic.  In particular the projective direct images and inverse images of bounded
		$0$-holonomic complexes used below are bounded $0$-holonomic, and so are
		the exterior products exhibited as projective direct images of smooth
		pullbacks.
	\end{lemma}
	\begin{proof}
		By \cite[Corollary~4.9 and Proposition~4.11]{BodeHolonomic},
		$f^!$ preserves $0$-holonomicity for every $f$ and $f_+$ does so
		for projective $f$.  Shifting gives the assertion for $f^\dagger$.
		Let us explain how to reduce the bounds on cohomology to the case
		of a single coadmissible module.
		
		Suppose that $\operatorname{amp}(M)\subseteq[a,b]$ and that an
		exact derived functor $F$ sends each coadmissible module to degrees
		$[u,v]$.  Put $M_k=\tau^{\leq k}M$.  For $a\leq k\leq b$ we have
		the triangles
		\[
		M_{k-1}\longrightarrow M_k\longrightarrow H^k(M)[-k]
		\longrightarrow M_{k-1}[1],
		\qquad M_{a-1}=0,\quad M_b=M.
		\]
		Applying $F$ gives the exact sequence
		\[
		H^j(FM_{k-1})\longrightarrow H^j(FM_k)
		\longrightarrow H^{j-k}(F H^k(M)).
		\]
		The last term vanishes outside $[k+u,k+v]$ as a function of $j$.
		Starting with $FM_{a-1}=0$, induction therefore gives
		\[
		\operatorname{amp}(FM_k)\subseteq[a+u,k+v],
		\qquad \operatorname{amp}(FM)\subseteq[a+u,b+v].
		\]
		The modules $H^k(M)$ are coadmissible because $M$ is a
		$\mathcal C$-complex.
		
		\emph{(i).} Let $f:Y\to Z$ be smooth of relative dimension $r$.
		For a coadmissible module $N$, \cite[Theorem~9.11]{BodeSixOps} gives
		\[
		f^\dagger N\simeq
		T_f\widetilde\otimes_{f^{-1}\Dcap_Z}f^{-1}N
		\in\mathcal A_Y.
		\]
		The preceding argument with $u=v=0$, followed by the shift $[r]$,
		yields
		\[
		\operatorname{amp}(f^\dagger M)\subseteq[a,b],\qquad
		\operatorname{amp}(f^!M)\subseteq[a-r,b-r].
		\]
		
		\emph{(ii).} Let $i:T\hookrightarrow Y$ be a closed immersion of
		codimension $c$.  In (i) we used flatness to keep the same
		cohomological bounds.  Here we can measure the change in the
		lower bound by the length of a resolution of $i_*\mathcal O_T$
		over $\mathcal O_Y$.  Locally the ideal of $T$ is generated by a
		regular sequence $t_1,\ldots,t_c$.  We use the augmented Koszul
		complex with terms and maps
		\begin{gather*}
			K^{-k}=\bigwedge^k\mathcal O_Y^c\quad(0\leq k\leq c),\\
			\mathrm{au}:K^0=\mathcal O_Y\longrightarrow i_*\mathcal O_T,
			\qquad a\longmapsto a\bmod(t_1,\ldots,t_c),\\
			d_K(e_{i_1}\wedge\cdots\wedge e_{i_k})
			=\sum_{\ell=1}^k(-1)^{\ell-1}t_{i_\ell}
			e_{i_1}\wedge\cdots\wedge\widehat e_{i_\ell}
			\wedge\cdots\wedge e_{i_k}.
		\end{gather*}
		For each pair $\ell<j$, the two terms of $d_K^2$ have the same
		coefficient $t_{i_\ell}t_{i_j}$ and signs
		$(-1)^{\ell+j-3}$ and $(-1)^{\ell+j-2}$, whose sum is zero.
		Regularity of the sequence makes the augmentation a resolution,
		since a regular sequence is Koszul regular
		\cite[Tag~062F]{Stacks}.
		On affinoids its terms, kernels and images are finite modules with
		their canonical Banach topologies. Coherent exactness is strict
		there. By \cite[Lemma~4.4]{BodeSixOps} these sequences stay strictly
		exact as complete bornological spaces, hence are exact in the
		left heart \cite[Section~3.1]{BodeSixOps}.
		
		This finite free resolution is homotopically flat. Indeed, for an
		acyclic coefficient complex $E$, put
		$F_k(K\widetilde\otimes E)=(\mathrm{bt}^{\geq-k}K)\widetilde\otimes E$, where $\mathrm{bt}^{\geq-k}K$ is the brutal truncation of $K$ to degrees $\geq-k$;
		then $F_{-1}=0$ and $F_c=K\widetilde\otimes E$.
		The inclusions of truncated Koszul complexes split degreewise;
		after tensoring they give short exact sequences of complexes with quotients
		\[
		\operatorname{gr}_k(K\widetilde\otimes E)
		=E^{\oplus\binom ck}[k],\qquad 0\leq k\leq c.
		\]
		Every quotient is acyclic, and the finite sequence of triangles
		for this filtration makes $K\widetilde\otimes E$ acyclic.
		Since $i^{-1}$ is exact and preserves finite free modules,
		$i^{-1}K\to\mathcal O_T$ is a homotopically flat resolution over
		$i^{-1}\mathcal O_Y$. Hence Lemma~\ref{lem:analytic-coefficients}
		gives, after forgetting the differential action,
		\[
		i^\dagger M\simeq
		\mathcal O_T\widetilde\otimes^{\mathbf L}_{i^{-1}\mathcal O_Y}i^{-1}M
		\simeq i^{-1}K\widetilde\otimes_{i^{-1}\mathcal O_Y}i^{-1}M,
		\]
		that is,
		\[
		i^\dagger M\simeq
		i^{-1}(K\widetilde\otimes_{\mathcal O_Y}M).
		\]
		For $x\in K^{-k}$ the total differential is
		$d(x\otimes m)=d_Kx\otimes m+(-1)^k x\otimes d_Mm$.
		The same finite filtration now has quotients
		$(i^{-1}M)^{\oplus\binom ck}[k]$, and
		\[
		H^j\bigl((i^{-1}M)[k]\bigr)=i^{-1}H^{j+k}(M)=0
		\quad\text{if }j\notin[a-k,b-k].
		\]
		Taking the union of these intervals and then using
		$i^!=i^\dagger[-c]$ gives
		\[
		\operatorname{amp}(i^\dagger M)\subseteq[a-c,b],\qquad
		\operatorname{amp}(i^!M)\subseteq[a,b+c].
		\]
		The exact forgetful functor to coefficient sheaves reflects zero
		objects and commutes with cohomology. These vanishing bounds therefore
		hold in the differential-module category as well.
		
		\emph{(iii).} Let us combine the two calculations.  For an arbitrary
		$f:Y\to Z$ put $d=\dim Y$ and $d'=\dim Z$.  We factor $f$ through
		its graph $j=(\operatorname{id}_Y,f):Y\hookrightarrow Y\times Z$.
		Since $Z$ is separated, $j$ is a closed immersion of codimension
		$d'$.  For the projection $q:Y\times Z\to Z$ we have $f=qj$,
		and $q$ is smooth of relative dimension $d$.  Applying (i) to $q$
		and then (ii) to $j$, we obtain by
		\cite[Proposition~7.5]{BodeSixOps}
		\begin{align*}
			f^\dagger M&\simeq j^\dagger q^\dagger M,
			&\operatorname{amp}(f^\dagger M)&\subseteq[a-d',b],\\
			f^!M&\simeq j^!q^!M,
			&\operatorname{amp}(f^!M)&\subseteq[a-d,b-d+d'].
		\end{align*}
		In the first line only the graph changes the bounds.  In the
		second we start with the interval $[a-d,b-d]$ for $q^!M$ and
		add $[0,d']$ on applying $j^!$.
		
		\emph{(iv).} For a projective $f:C\to Y$, choose
		\[
		C\xrightarrow{\ i\ }\mathbb P^N\times Y
		\xrightarrow{\ \operatorname{pr}\ }Y,
		\qquad f=\operatorname{pr}i,
		\]
		with $i$ closed and a single finite $N$, as in the definition
		preceding \cite[Corollary~9.16]{BodeSixOps}.
		Since $\operatorname{pr}$ is smooth,
		\cite[Lemma~7.8]{BodeSixOps} gives
		$f_+M\simeq\operatorname{pr}_+i_+M$.
		Locally on the target the closed immersion $i$ is cut out by part
		of a system of coordinates.  Factor it by setting these coordinates
		equal to zero one at a time.  For each factor,
		\cite[Lemma~9.3(i)]{BodeSixOps} gives exactness on coadmissible
		right modules, and the exact change of side
		\cite[Theorem~6.11]{BodeSixOps} gives the assertion for left modules.
		The direct images compose by \cite[Corollary~9.8]{BodeSixOps},
		since our complexes are bounded and the inverse image of an affinoid
		under a closed immersion is affinoid.  Induction on the codimension
		therefore gives
		\[
		H^k(i_+M)\simeq i_+H^k(M),
		\qquad\operatorname{amp}(i_+M)\subseteq[a,b].
		\]
		
		It remains to bound $\operatorname{pr}_+P$ for a coadmissible
		module $P$ on $\mathbb P^N\times Y$. The relative Spencer resolution
		$\mathsf S^\bullet\to B_{\operatorname{pr}}$ has finite locally
		free right differential-module terms
		\[
		\mathsf S^{q-N}
		=\Omega^q_{\mathbb P^N\times Y/Y}
		\widetilde\otimes_{\mathcal O}\Dcap_{\mathbb P^N\times Y},
		\qquad 0\leq q\leq N.
		\]
		To specify its maps, write $e_J=dx_{j_1}\wedge\cdots\wedge dx_{j_q}$
		and $\theta=dx_1\wedge\cdots\wedge dx_N$ on a relative coordinate chart.
		The differential and augmentation are
		\begin{gather*}
			d_{\mathsf S}(e_J\otimes Q)
			=(-1)^N\sum_{i=1}^N dx_i\wedge e_J\otimes\partial_iQ,\\
			\mathrm{au}(\theta\otimes Q)=b_\theta\cdot Q,
			\qquad b_\theta\cdot\partial_i=0.
		\end{gather*}
		Here $b_\theta$ is the corresponding local generator of the direct-image
		transfer. The operator $\partial_i$ multiplies $Q$ on the left, so
		$d_{\mathsf S}$ is right $\Dcap$-linear. Each summand in
		$\mathrm{au} d_{\mathsf S}$ is a signed multiple of
		$(b_\theta\cdot\partial_i)Q=0$.
		The exact Spencer resolution of
		\cite[Section~9.3 and Theorem~9.12]{BodeSixOps} then identifies
		\begin{align*}
			B_{\operatorname{pr}}\widetilde\otimes_{\Dcap}^{\mathbf L}P
			&\simeq\mathsf S^\bullet\widetilde\otimes_{\Dcap}P
			\simeq\bigl(\Omega^\bullet_{\mathbb P^N\times Y/Y}
			\widetilde\otimes_{\mathcal O}P\bigr)[N],\\
			\operatorname{pr}_+P
			&\simeq R\operatorname{pr}_*
			\bigl((\Omega^\bullet_{\mathbb P^N\times Y/Y}
			\widetilde\otimes_{\mathcal O}P)[N]\bigr).
		\end{align*}
		In relative coordinates $x_1,\ldots,x_N$, the unshifted differential is
		\[
		\nabla(\omega\otimes m)
		=d_{\rm rel}\omega\otimes m
		+\sum_{j=1}^N dx_j\wedge\omega\otimes\partial_jm.
		\]
		The relation $\partial_j(am)=\partial_j(a)m+a\partial_jm$
		makes this formula balanced over $\mathcal O$. Commutativity of
		the coordinate derivatives gives
		$\nabla^2(\omega\otimes m)
		=\sum_{i<j}dx_i\wedge dx_j\wedge\omega\otimes
		[\partial_i,\partial_j]m=0$.
		The shifted differential is $(-1)^N\nabla$.
		For a vector field $v$ pulled back from $Y$, the horizontal action is
		$v(e_J\otimes m)=e_J\otimes vm$. The equalities
		$v(dx_i)=0$ and $[v,\partial_i]=0$ give $v\nabla=\nabla v$.
		This is the horizontal action on the completed transfer resolution
		in the cited construction, and tensoring with $P$ preserves it.
		
		To bound the degrees contributed by the direct image, choose an affinoid $V\subset Y$ with free
		tangent sheaf.  The $N+1$ affinoids
		\[
		U_i=\{[T_0:\cdots:T_N]: |T_j|\leq|T_i|\text{ for every }j\}
		\simeq\operatorname{Sp}K\langle T_j/T_i:j\ne i\rangle
		\]
		cover $\mathbb P^N$ and have affinoid intersections
		$U_I=\bigcap_{i\in I}U_i$.
		Fixing $i\in I$ and writing $x_j=T_j/T_i$, their products with $V$
		have rings
		\[
		\mathcal O(U_I\times V)
		=\mathcal O(V)\langle x_j\ (j\ne i),\ x_k^{-1}\ (k\in I\setminus\{i\})\rangle.
		\]
		In these coordinates the relative $q$-forms have basis
		$dx_{j_1}\wedge\cdots\wedge dx_{j_q}$, so, as coefficient sheaves,
		\[
		(\Omega^q_{\mathbb P^N\times Y/Y}\widetilde\otimes_{\mathcal O}P)|_{U_I\times V}
		\simeq(P|_{U_I\times V})^{\oplus\binom Nq}.
		\]
		The tangent sheaf of every such product affinoid is free.
		Every affinoid subdomain of $U_I\times V$ inherits the restricted
		tangent and form frames, and the restriction of $P$ is coadmissible.
		These subdomains form the affinoid basis used below.
		The bornological acyclicity theorem for coadmissible modules in
		\cite[Section~6.2, immediately before Theorem~6.4]{BodeSixOps}
		applies on this affinoid basis. It is obtained there from the
		bornological Mittag--Leffler theorem (Theorem~5.26) and the sheaf
		extension of Proposition~6.1. Let us pass from this
		\v Cech calculation to cohomology in the left heart.
		Put $\mathcal F^q=\Omega^q_{\mathbb P^N\times Y/Y}
		\widetilde\otimes_{\mathcal O}P$. For a small projective
		generator $G$ of Lemma~\ref{lem:coefficient-category}, put
		$\mathsf h_G\mathcal F(W)=
		\operatorname{Hom}_{\mathcal V}(G,\mathcal F(W))$.
		As shown in the proof of Lemma~\ref{lem:managable}(i),
		$\mathsf h_G$ is exact and preserves injectives.
		For any affinoid subdomain $U$ of $U_I\times V$,
		an injective resolution therefore gives
		\[
		 \operatorname{Hom}_{\mathcal V}(G,H^t(U,\mathcal F^q))
		 \simeq H^t(U,\mathsf h_G\mathcal F^q).
		\]
		Every admissible covering of an affinoid subdomain of $U$
		admits a finite affinoid refinement. The intersections
		in such a refinement are affinoid by separatedness.
		The functor $\operatorname{Hom}_{\mathcal V}(G,-)$ takes
		the exact augmented \v Cech complexes above to exact
		complexes of abelian groups. Hence
		\cite[Tag~03F9]{Stacks} gives vanishing on the right for
		$t>0$. Since the generators detect zero objects, taking $U=U_I\times V$
		we obtain
		\[
		H^t(U_I\times V,\mathcal F^q)=
		\begin{cases}
			P(U_I\times V)^{\oplus\binom Nq},&t=0,\\
			0,&t>0.
		\end{cases}
		\]
		These equalities hold in the left heart. For each $q$, the
		\v Cech spectral sequence is
		\[
		E_1^{p,t}=\bigoplus_{i_0<\cdots<i_p}
		H^t(U_{i_0\cdots i_p}\times V,\mathcal F^q)
		\ \Longrightarrow\ H^{p+t}(\mathbb P^N\times V,\mathcal F^q).
		\]
		All rows $t>0$ vanish. Totalizing also in $q$ therefore represents
		the derived sections of $\operatorname{pr}_+P$ on $V$ by
		\begin{gather*}
			C^{p,q}=\bigoplus_{i_0<\cdots<i_p}
			\Gamma(U_{i_0\cdots i_p}\times V,\mathcal F^q),
			\qquad 0\leq p,q\leq N,\\
			\operatorname{Tot}^mC=\bigoplus_{p+q-N=m}C^{p,q}.
		\end{gather*}
		The differentials, including their signs, are
		\begin{align*}
			(\delta c)_{i_0\ldots i_{p+1}}
			&=\sum_{\ell=0}^{p+1}(-1)^\ell
			c_{i_0\ldots\widehat i_\ell\ldots i_{p+1}}
			|_{U_{i_0\ldots i_{p+1}}\times V},\\
			d_{\operatorname{Tot}}|_{C^{p,q}}
			&=\delta+(-1)^{p+N}\nabla.
		\end{align*}
		Restriction commutes with the relative connection, so
		$\delta\nabla=\nabla\delta$. Since $\delta^2=\nabla^2=0$,
		\[
		d_{\operatorname{Tot}}^2|_{C^{p,q}}
		=\bigl((-1)^{p+N}+(-1)^{p+N+1}\bigr)\delta\nabla=0.
		\]
		We have $0\leq p\leq N$ from the covering and $0\leq q\leq N$
		from the relative forms.  Taking the shift into account, we get
		$-N\leq p+q-N\leq N$.  In particular $\operatorname{Tot}^mC=0$
		outside $[-N,N]$.  On every base affinoid $V$ with free tangent
		sheaf we therefore have
		\[
		H^mR\Gamma\bigl(\mathbb P^N\times V,
		\mathsf S^\bullet\widetilde\otimes_{\Dcap}P\bigr)
		\simeq H^m(\operatorname{Tot}C)=0
		\qquad(m\notin[-N,N]).
		\]
		The sheaf associated to these cohomology presheaves is
		$H^m(\operatorname{pr}_+P)$, so
		\[
		H^m(\operatorname{pr}_+P)=0\qquad(m\notin[-N,N]).
		\]
		The finite truncation calculation at the start, now with
		$F=\operatorname{pr}_+$ and $u=-N$, $v=N$, gives
		\[
		\operatorname{amp}(f_+M)
		=\operatorname{amp}(\operatorname{pr}_+i_+M)
		\subseteq[a-N,b+N].
		\]
		The same $N$ works on every affinoid of $Y$.
		
		\emph{(v).} By (i) and (iv), the successive bounds for
		$h_+(g^\dagger M)[s]$ are
		\[
		[a,b]\xrightarrow{\ g^\dagger\ }[a,b]
		\xrightarrow{\ h_+\ }[a-N_h,b+N_h]
		\xrightarrow{\ [s]\ }[a-N_h-s,b+N_h-s].
		\]
		Each operation preserves $0$-holonomicity by the results cited at
		the start. As $g^!=g^\dagger[r]$, the bound for $h_+(g^!M)[s]$ is the
		one for $h_+(g^\dagger M)[s+r]$.
	\end{proof}
	
	\emph{Closed counits.}  Write $u_{g,f}:g_+f_+\to(gf)_+$ for the natural
	composition morphism of \cite[Lemma~7.7]{BodeSixOps}.  Let
	$i:S\hookrightarrow Y$ be a closed immersion of smooth spaces and
	$j:U=Y\setminus S\hookrightarrow Y$ the complementary open immersion,
	with the adjunction $j^!\dashv j_+$, its unit $\rho_j$ and its invertible
	counit of Lemma~\ref{lem:open-operations}(i).  For $N\in D(\Dcap_Y)$,
	\cite[Proposition~3.2(i)]{BodeHolonomic} and
	Lemma~\ref{lem:open-operations}(iii) give the localization triangle
	\begin{equation}\label{eq:closed-localization-triangle}
		R\underline\Gamma_SN\xrightarrow{\ \varsigma_N\ }N
		\xrightarrow{\ \rho_j(N)\ }j_+j^!N\xrightarrow{+1},
	\end{equation}
	natural in $N$.  Let $N\in\Czero(Y)$.  Then $j^!N$ is a
	$\mathcal C$-complex on $U$, and $R\underline\Gamma_SN$ and $j_+j^!N$ are
	$0$-holonomic \cite[Corollary~4.13]{BodeHolonomic}, in particular
	$\mathcal C$-complexes.  These are the hypotheses of
	\cite[Proposition~3.2(ii)]{BodeHolonomic}, which gives $i^!j_+j^!N=0$; so
	$i^!$ of \eqref{eq:closed-localization-triangle} shows that
	$i^!\varsigma_N$ is an isomorphism.  By
	\cite[Proposition~9.5 and Theorem~9.6]{BodeSixOps}, $i_+$ is left
	adjoint to $i^!$ between $D_{\mathcal C}(\Dcap_S)$ and the
	$\mathcal C$-complexes on $Y$ supported on $S$, and its unit and counit
	$\epsilon^{\rm K}$ are isomorphisms; for $i=\operatorname{id}_Y$ we take
	the identity adjunction.  For $N\in\Czero(Y)$, the complex
	$R\underline\Gamma_SN$ is $0$-holonomic and supported on $S$
	\cite[Corollary~4.13]{BodeHolonomic}, and we define
	\begin{equation}\label{eq:closed-counit}
		\epsilon_i(N):i_+i^!N
		\xrightarrow{i_+(i^!\varsigma_N)^{-1}}i_+i^!R\underline\Gamma_SN
		\xrightarrow{\epsilon^{\rm K}(R\underline\Gamma_SN)}R\underline\Gamma_SN
		\xrightarrow{\ \varsigma_N\ }N,
	\end{equation}
	and write $\mathsf v_N=\epsilon^{\rm K}(R\underline\Gamma_SN)\,
	i_+(i^!\varsigma_N)^{-1}$ for the isomorphism formed by its first two
	arrows. Bode obtains an isomorphism
	$R\underline\Gamma_SN\simeq i_+i^!N$ in
	\cite[Proposition~3.2(iii) and Corollary~4.13]{BodeHolonomic}. We use
	the explicit isomorphism $\mathsf v_N$, because it is built from the
	counit $\epsilon^{\rm K}$.
	
	The composition and exterior comparisons for direct images allow us to
	construct the corresponding exchange morphisms for extraordinary inverse
	images along closed immersions. We first establish the adjunction on bounded
	$0$-holonomic complexes and then use its counit to characterize the exchange
	morphisms. In this way, the compatibilities with composition and exterior
	products will follow from those of the direct-image comparisons.
	
	\begin{lemma}[Closed adjunctions and compatible exchange maps]
		\label{lem:closed-exchange-pasting}
		\begin{enumerate}
			\item[(i)] Let $i:S\hookrightarrow Y$ be a closed immersion of smooth
			spaces. The functors
			\[
				i_+:\Czero(S)\longrightarrow\Czero(Y),
				\qquad
				i^!:\Czero(Y)\longrightarrow\Czero(S)
			\]
			form an adjoint pair $i_+\dashv i^!$, with counit $\epsilon_i$ given
			by \eqref{eq:closed-counit} and invertible unit $\eta_i$.
			Moreover, for the complementary open immersion
			$j:Y\setminus S\hookrightarrow Y$, the functor $j_+j^!$ preserves
			$\Czero(Y)$.
	
			\item[(ii)] Consider a Cartesian square of smooth spaces
			\[
				\begin{tikzcd}
					V_S\arrow[r,"i'"]\arrow[d,"F_S"']&V\arrow[d,"F"]\\
					S\arrow[r,"i"']&Y
				\end{tikzcd}
			\]
			with $i$ a closed immersion and $F$ projective. The composition
			morphisms give an isomorphism
			\[
				c_{i,F}=u_{F,i'}^{-1}u_{i,F_S}:
				i_+F_{S,+}\xrightarrow{\sim}F_+i'_+
			\]
			on $\Czero(V_S)$. For $A\in\Czero(V)$, let
			\begin{equation}\label{eq:closed-exchange-mate}
				\mathsf B_{i,F}:F_{S,+}i'^!A\longrightarrow i^!F_+A
			\end{equation}
			be the morphism adjoint to
			\[
				F_+\epsilon_{i'}(A)\,c_{i,F}(i'^!A):
				i_+F_{S,+}i'^!A\longrightarrow F_+A.
			\]
			Then $\mathsf B_{i,F}$ is an isomorphism, natural in $A$.
	
			\item[(iii)] For closed immersions $T\xrightarrow{k}S\xrightarrow{i}Y$,
			there is a unique isomorphism
			$\mathrm{ci}_{k,i}:k^!i^!\to(ik)^!$ characterized by
			\begin{equation}\label{eq:closed-counit-transitivity}
				\epsilon_{ik}\,(ik)_+\mathrm{ci}_{k,i}\,u_{i,k}(k^!i^!)
				=\epsilon_i\,i_+\epsilon_k(i^!).
			\end{equation}
			For a further closed immersion $l:T'\hookrightarrow T$, we have
			\begin{equation}\label{eq:closed-composition-associativity}
				\mathrm{ci}_{kl,i}\,\mathrm{ci}_{l,k}(i^!)
				=\mathrm{ci}_{l,ik}\,l^!\mathrm{ci}_{k,i}.
			\end{equation}
	
			Consider now the Cartesian squares
			\[
				\begin{tikzcd}
					V_T\arrow[r,"k'"]\arrow[d,"F_T"']&
					V_S\arrow[r,"i'"]\arrow[d,"F_S"]&
					V\arrow[d,"F"]\\
					T\arrow[r,"k"']&S\arrow[r,"i"']&Y
				\end{tikzcd}
			\]
			obtained by base change along $i$ and $k$, as in (ii). The exchange
			isomorphisms satisfy
			\begin{equation}\label{eq:closed-exchange-nested}
				\mathsf B_{ik,F}\,F_{T,+}\mathrm{ci}_{k',i'}
				=\mathrm{ci}_{k,i}(F_+)\,k^!\mathsf B_{i,F}\,
				\mathsf B_{k,F_S}(i'^!).
			\end{equation}
			Similarly, for a further projective morphism $G:V'\to V$, with
			base changes $i'':V'_S\hookrightarrow V'$ and
			$G_S:V'_S\to V_S$ of $i'$ and $G$, we have
			\begin{equation}\label{eq:projective-exchange-pasting}
				i^!(u_{F,G})\,\mathsf B_{i,F}(G_+)\,F_{S,+}\mathsf B_{i',G}
				=\mathsf B_{i,FG}\,u_{F_S,G_S}(i''^!).
			\end{equation}
	
			In particular, let $e:C\hookrightarrow Y$ and $h:D\hookrightarrow Y$
			be closed immersions with $C\times_YD$ smooth, and denote their
			base changes by $h':C\times_YD\hookrightarrow C$ and
			$e_D:C\times_YD\hookrightarrow D$. The resulting square is of
			the form considered in (ii), with
			$(i,i',F,F_S)=(e,e_D,h,h')$. Writing
			\[
				\mathrm{cx}:h'^!e^!
				\xrightarrow{\mathrm{ci}_{h',e}}(eh')^!
				=(he_D)^!
				\xrightarrow{\mathrm{ci}_{e_D,h}^{-1}}e_D^!h^!,
			\]
			we have, for $N\in\Czero(Y)$,
			\begin{equation}\label{eq:closed-exchange-counit}
				e^!(\epsilon_hN)\,\mathsf B_{e,h}(h^!N)
				=\epsilon_{h'}(e^!N)\,h'_+(\mathrm{cx}_N^{-1}).
			\end{equation}
	
			\item[(iv)] Let $K_{f,g}$ be the exterior direct-image comparison
			of Lemma~\ref{lem:exterior-direct-images}. For closed immersions
			$i_a:S_a\hookrightarrow Y_a$ and $A_a\in\Czero(Y_a)$, $a=1,2$,
			suppose that $A_1\boxtimes A_2$ and
			$i_1^!A_1\boxtimes i_2^!A_2$ are bounded $0$-holonomic complexes.
			Then $K_{i_1,i_2}(i_1^!A_1,i_2^!A_2)$ is an isomorphism.
	
			We denote by
			\[
				\mathrm{ce}_{i_1,i_2}(A_1,A_2):
				i_1^!A_1\boxtimes i_2^!A_2
				\longrightarrow(i_1\times i_2)^!(A_1\boxtimes A_2)
			\]
			the morphism adjoint to
			\[
				(\epsilon_{i_1}(A_1)\boxtimes\epsilon_{i_2}(A_2))\,
				K_{i_1,i_2}(i_1^!A_1,i_2^!A_2)^{-1}.
			\]
			Thus $\mathrm{ce}_{i_1,i_2}$ is characterized by
			\begin{equation}\label{eq:closed-product-counit}
				\begin{aligned}
					&\epsilon_{i_1\times i_2}(A_1\boxtimes A_2)\,
					(i_1\times i_2)_+\mathrm{ce}_{i_1,i_2}(A_1,A_2)\\
					&\qquad\qquad K_{i_1,i_2}(i_1^!A_1,i_2^!A_2)
					=\epsilon_{i_1}(A_1)\boxtimes\epsilon_{i_2}(A_2).
				\end{aligned}
			\end{equation}
			It is an isomorphism.
	
			For a third such pair $(i_3,A_3)$, suppose that the exterior
			products of $A_1,A_2$, of $A_1,A_2,A_3$, of $A_2,A_3$ and of their inverse
			images are bounded $0$-holonomic. We identify iterated exterior
			products through the associativity isomorphisms of
			Lemma~\ref{lem:derived-completed-tensor-products}. Then
			\begin{equation}\label{eq:closed-product-associativity}
				\begin{aligned}
					&\mathrm{ce}_{i_1\times i_2,i_3}
					(\mathrm{ce}_{i_1,i_2}\boxtimes\operatorname{id})\\
					&\qquad=
					\mathrm{ce}_{i_1,i_2\times i_3}
					(\operatorname{id}\boxtimes\mathrm{ce}_{i_2,i_3}).
				\end{aligned}
			\end{equation}
			Any two bracketings of $r$ factors are joined by a finite chain of
			reassociations of three consecutive blocks. Each such move is an
			instance of \eqref{eq:closed-product-associativity}, and the usual
			coherence argument for the structure maps of a monoidal functor
			then shows that the $r$-fold comparisons built from $\mathrm{ce}$
			are independent of the bracketing whenever the intermediate
			exterior products occurring in the bracketings and reassociations
			in question are bounded $0$-holonomic complexes.
	
			For closed immersions $k_a:S'_a\hookrightarrow S_a$, suppose
			further that $k_1^!i_1^!A_1\boxtimes k_2^!i_2^!A_2$ is bounded
			$0$-holonomic. Then
			\begin{equation}\label{eq:closed-product-composition}
				\begin{aligned}
					&\mathrm{ce}_{i_1k_1,i_2k_2}
					(\mathrm{ci}_{k_1,i_1}\boxtimes\mathrm{ci}_{k_2,i_2})\\
					&\qquad=
					\mathrm{ci}_{k_1\times k_2,i_1\times i_2}\,
					(k_1\times k_2)^!\mathrm{ce}_{i_1,i_2}\,
					\mathrm{ce}_{k_1,k_2}(i_1^!,i_2^!).
				\end{aligned}
			\end{equation}
	
			Finally, consider two squares as in (ii), indexed by $a=1,2$,
			with maps $i_a,i'_a,F_a$ and $F'_a=F_{a,S_a}$. Put
			\[
				c_a=c_{i_a,F_a},\qquad
				i=i_1\times i_2,\qquad i'=i'_1\times i'_2,\qquad
				F=F_1\times F_2,\qquad F'=F'_1\times F'_2.
			\]
			Their product is again a square as in (ii). For
			$A_a\in\Czero(V_a)$ such that $A_1\boxtimes A_2$ and
			$i_1'^!A_1\boxtimes i_2'^!A_2$ are bounded $0$-holonomic,
			\begin{equation}\label{eq:closed-exchange-exterior}
				\begin{aligned}
					&\mathsf B_{i,F}\,F'_+\mathrm{ce}_{i'_1,i'_2}\,
					K_{F'_1,F'_2}\\
					&\qquad=
					i^!K_{F_1,F_2}\,
					\mathrm{ce}_{i_1,i_2}(F_{1,+},F_{2,+})\,
					(\mathsf B_{i_1,F_1}\boxtimes\mathsf B_{i_2,F_2}),
				\end{aligned}
			\end{equation}
			both sides mapping
			$F'_{1,+}i_1'^!A_1\boxtimes F'_{2,+}i_2'^!A_2$ to
			$i^!F_+(A_1\boxtimes A_2)$.
	
			Identity maps give identity comparisons $\mathrm{ci}$ and
			$\mathsf B$.
	
			\item[(v)] The composition morphism $u_{g,f}$ is an isomorphism
			on $\mathcal C$-complexes when $f$ satisfies (M1) or (M2) of
			Lemma~\ref{lem:managable}, in particular when $f$ is a closed
			immersion, or when $g$ is smooth. The exterior product of two
			bounded $\mathcal C$-complexes is again a bounded
			$\mathcal C$-complex.
	
			For projective morphisms $f:Y\to Y'$ and $g:Z\to Z'$, we have on
			bounded $\mathcal C$-complexes
			\[
				K_{f,\operatorname{id}}=\kappa_f,\qquad
				K_{\operatorname{id}_Y,g}
				=(-1)^{\dim Y(\dim Z'-\dim Z)}\kappa'_g.
			\]
			The iterated maps built from $K$ are independent of the
			bracketing under the associativity identifications of
			Lemma~\ref{lem:derived-completed-tensor-products}. For
			projective maps and bounded $\mathcal C$-complexes these
			comparisons, including $K_{f,g}(A,B)$, are isomorphisms.
		\end{enumerate}
	\end{lemma}
	
	\begin{proof}
		We compose natural transformations from right to left and begin with
		the direct-image comparisons of (v), which will be used throughout
		the proof. Once the closed adjunction has been established, we will
		express the remaining comparisons in terms of their adjuncts.
	
		For the composition morphism $u_{g,f}$ we apply
		Lemma~\ref{lem:managable}(ii) when $f$ satisfies (M1) or (M2).
		When $g$ is smooth we use \cite[Lemma~7.8]{BodeSixOps}. By \cite[Lemma~3.5]{BodeHolonomic}, the exterior product is
		exact on coadmissible modules and preserves bounded above
		$\mathcal C$-complexes. It remains to bound it below. Let
		$\operatorname{amp}(A)\subseteq[a,b]$ and
		$\operatorname{amp}(B)\subseteq[a',b']$. For a coadmissible module $P$,
		the functor $P\boxtimes-$ is exact and sends coadmissible modules to
		degree $0$, so the truncation argument at the start of the proof of
		Lemma~\ref{lem:bounded-diagrams} gives
		$\operatorname{amp}(P\boxtimes B)\subseteq[a',b']$. The same argument,
		now for the exact functor $-\boxtimes B$ with $u=a'$ and $v=b'$, gives
		\[
		\operatorname{amp}(A\boxtimes B)\subseteq[a+a',b+b'].
		\]
		Hence $A\boxtimes B$ is a bounded $\mathcal C$-complex.
	
		Using the unit equivalences of
		Lemma~\ref{lem:relative-tensor-associativity}, we identify
		$\operatorname{id}_+$ and $\operatorname{id}^!$ with the identity
		functor. The composition morphisms then satisfy
		\[
			u_{f,\operatorname{id}}=u_{\operatorname{id},f}
			=\operatorname{id}
		\]
		and \eqref{eq:direct-image-associativity} by
		Lemma~\ref{lem:transfer-composition}. Likewise,
		Lemma~\ref{lem:exterior-direct-images} gives
		\eqref{eq:exterior-direct-composition} and the associativity of the
		exterior direct-image comparisons.
	
		Let us compare these morphisms with $\kappa_f$ and $\kappa'_g$ of
		\eqref{eq:exterior-direct-first} and \eqref{eq:exterior-direct-second}.
		By \eqref{eq:exterior-direct-first} we have
		$K_{f,\operatorname{id}}=\kappa_f$. We checked its two local
		descriptions in Lemma~\ref{lem:exterior-direct-images}(ii).
	
		For the second comparison, put $d_Y=\dim Y$, $d_Z=\dim Z$ and
		$d_{Z'}=\dim Z'$. In right-module notation, the transfer formula of
		Lemma~\ref{lem:exterior-direct-images} gives
		\[
			(m\otimes1)\otimes(n\otimes s)
			\longmapsto(m\otimes n)\otimes(1\otimes s).
		\]
		On the other hand, $\kappa'_g$ is obtained from
		$K_{g,\operatorname{id}}$ by conjugating with the factor swaps of
		\eqref{eq:exterior-swap}. Under the identification
		$\Omega_V\boxtimes\Omega_W\simeq\Omega_{V\times W}$ induced by the
		exterior product of differential forms, interchanging the factors
		introduces the sign $(-1)^{\dim V\dim W}$.
	
		Thus, on the same tensor, the three comparisons occurring in the
		construction of $\kappa'_g$ contribute the signs
		\[
			\begin{aligned}
				\mathrm{tw}_{A,g_+B}:&
				\quad(-1)^{|m|(|n|+|s|)+d_Yd_{Z'}},\\
				K_{g,\operatorname{id}}:&
				\quad(-1)^{|s||m|},\\
				\mathrm{tw}_{A,B}^{-1}:&
				\quad(-1)^{|m||n|+d_Yd_Z}.
			\end{aligned}
		\]
		Here the regular transfers of the swaps are identified by
		Lemma~\ref{lem:iso-operations}(iii). The two volume signs
		above account for passing between the ordered product forms
		and the pulled-back forms. The remaining transfer identification
		is of degree zero and preserves the unit. The Koszul signs cancel,
		leaving
		\[
			(-1)^{d_Yd_{Z'}+d_Yd_Z}
			=(-1)^{d_Y(d_{Z'}-d_Z)}.
		\]
		We obtain
		\[
		K_{\operatorname{id}_Y,g}
		=(-1)^{d_Y(d_{Z'}-d_Z)}\kappa'_g.
		\]
		We remark for the reader that this sign agrees with the interchange
		sign $(-1)^{d_Yd_Z+d_Yd_{Z'}}$ of
		Lemma~\ref{lem:exterior-direct-images}(i) for the pair
		$(\operatorname{id}_Y,g)$.
	
		Applying \eqref{eq:exterior-direct-composition} to the factorization
		$f\times g=(f\times\operatorname{id})(\operatorname{id}\times g)$,
		we consequently have
		\[
			\begin{aligned}
				K_{f,g}(A,B)
				={}&(-1)^{d_Y(d_{Z'}-d_Z)}
				u_{f\times\operatorname{id},\operatorname{id}\times g}\\
				&\quad(f\times\operatorname{id})_+\kappa'_g(A,B)\,
				\kappa_f(A,g_+B).
			\end{aligned}
		\]
		Let $A,B$ be bounded $\mathcal C$-complexes. By
		\cite[Theorem~2.6(iii)]{BodeHolonomic} and
		Lemma~\ref{lem:bounded-diagrams}(iv), $g_+B$ is again a bounded
		$\mathcal C$-complex. Thus Lemma~\ref{lem:exterior-toolkit}(iii)
		applies to $\kappa_f(A,g_+B)$ and $\kappa'_g(A,B)$.
		The inner morphism $\operatorname{id}_Y\times g$ is projective
		by base change, so it satisfies (M1). The amplitude calculation
		above places $A\boxtimes B$ in the bounded $\mathcal C$-category.
		Consequently $u_{f\times\operatorname{id},\operatorname{id}\times g}$
		is invertible on this product, proving the assertion for $K_{f,g}$.

		For the independence of the bracketing, a reassociation of three consecutive blocks leaves the comparison
		unchanged by Lemma~\ref{lem:exterior-direct-images}(i).
		Naturality gives the same equality inside any larger product.
		Successive reassociations take every bracketing to the left-associated
		one. For projective maps and bounded $\mathcal C$-complexes,
		the map of each block is projective by base change and
		composition, and the exterior product of its inputs is a
		bounded $\mathcal C$-complex. Applying the binary assertion
		at each vertex now proves (v).
	
		We turn to (i). Recall the localization triangle
		\eqref{eq:closed-localization-triangle}, from which we will use two
		consequences. If $Q$ is supported on $S$, then $j^!Q=0$ and
		$\varsigma_Q$ is an isomorphism. Moreover,
		\[
			\operatorname{Hom}(Q,j_+j^!N[m])
			\simeq\operatorname{Hom}(j^!Q,j^!N[m])=0
		\]
		for every $m$. Applying $\operatorname{Hom}(Q,-)$ to the localization
		triangle, we obtain the bijection
		\[
			\varsigma_N\circ-:
			\operatorname{Hom}(Q,R\underline\Gamma_SN)
			\xrightarrow{\sim}\operatorname{Hom}(Q,N).
		\]
		The same triangle, applied to $j_+M$, gives
		$R\underline\Gamma_S(j_+M)=0$, since $\rho_j(j_+M)$ is an isomorphism.
	
		By \cite[Proposition~4.11 and Corollary~4.9]{BodeHolonomic} and
		Lemma~\ref{lem:bounded-diagrams}, the functors $i_+$ and $i^!$ preserve
		bounded $0$-holonomic complexes. For $N\in\Czero(Y)$, the isomorphism
		$\mathsf v_N$ identifies $R\underline\Gamma_SN$ with
		$i_+i^!N\in\Czero(Y)$. The complex $j_+j^!N$ is $0$-holonomic by
		\cite[Corollary~4.13]{BodeHolonomic}. It is bounded, because the
		other two vertices $N$ and $R\underline\Gamma_SN$ of the localization
		triangle are bounded. Hence $j_+j^!N\in\Czero(Y)$.
	
		For $M\in\Czero(S)$, the morphism $\epsilon_i(N)$ of
		\eqref{eq:closed-counit} induces the composite
		\[
			\begin{aligned}
				\operatorname{Hom}(M,i^!N)
				&\xrightarrow{(i^!\varsigma_N)^{-1}\circ-}
				\operatorname{Hom}(M,i^!R\underline\Gamma_SN)\\
				&\xrightarrow{\epsilon^{\rm K}\circ i_+(-)}
				\operatorname{Hom}(i_+M,R\underline\Gamma_SN)\\
				&\xrightarrow{\varsigma_N\circ-}
				\operatorname{Hom}(i_+M,N).
			\end{aligned}
		\]
		The first arrow is invertible, the second is the adjunction
		bijection associated with $\epsilon^{\rm K}$, and the last is the
		bijection just obtained, since $i_+M$ is supported on $S$. Thus
		$\epsilon_i$ is the counit of an adjunction $i_+\dashv i^!$ on
		$\Czero$, whose unit we denote by $\eta_i$.
	
		If $N$ is supported on $S$, then $\varsigma_N$, and hence
		$\epsilon_i(N)$, is invertible. Taking $N=i_+M$ in the triangle
		identity
		\[
			\epsilon_i(i_+M)\,i_+\eta_i(M)=\operatorname{id}_{i_+M},
		\]
		we see that $i_+\eta_i(M)$ is invertible. Since the Kashiwara
		equivalence \cite[Theorem~2.6(i)]{BodeHolonomic} makes $i_+$
		conservative on $\Czero(S)$, the unit
		$\eta_i(M)$ is invertible. In particular, $i_+$ is fully faithful.
	
		Consider next the square of (ii). The morphisms $F_S$ and $i'$ are
		projective and closed, respectively, so the composition comparisons
		occurring in $c_{i,F}$ are invertible by (v) and
		Lemma~\ref{lem:managable}. Furthermore, $F_+A$, $i'^!A$ and
		$F_{S,+}i'^!A$ are bounded $0$-holonomic by
		\cite[Corollary~4.9 and Proposition~4.11]{BodeHolonomic} and
		Lemma~\ref{lem:bounded-diagrams}. We can therefore form the morphism
		\[
			\begin{aligned}
				\mathsf B_{i,F}(A):F_{S,+}i'^!A
				&\xrightarrow{\eta_i}i^!i_+F_{S,+}i'^!A\\
				&\xrightarrow{i^!c_{i,F}}i^!F_+i'_+i'^!A\\
				&\xrightarrow{i^!F_+\epsilon_{i'}(A)}i^!F_+A,
			\end{aligned}
		\]
		characterized by the identity
		\begin{equation}\label{eq:closed-exchange-defining}
			\epsilon_i(F_+A)\,i_+\mathsf B_{i,F}(A)
			=F_+\epsilon_{i'}(A)\,c_{i,F}(i'^!A).
		\end{equation}
		Its naturality follows from that of the counits and composition
		morphisms.
	
		To establish its invertibility, we consider the complementary open
		immersions $j':V\setminus V_S\hookrightarrow V$ and
		$j:U=Y\setminus S\hookrightarrow Y$, together with the projective
		morphism $F^\circ:V\setminus V_S\to U$ obtained by base change.
		The morphisms $j'$ and $F^\circ$ satisfy (M2) and (M1), respectively,
		of Lemma~\ref{lem:managable}. For $L=j'^!A$, the composition
		comparisons thus give
		\[
			F_+j'_+L
			\xrightarrow{u_{F,j'}}(Fj')_+L
			=(jF^\circ)_+L
			\xrightarrow{u_{j,F^\circ}^{-1}}j_+F^\circ_+L.
		\]
		By the vanishing established above,
		\[
			R\underline\Gamma_S(F_+j'_+j'^!A)=0.
		\]
	
		Write $\varsigma'$, $\delta'$ and $\mathsf v'$ for the support map,
		the connecting morphism and the Kashiwara identification associated
		with $V_S\subseteq V$. Replacing the first term of the localization
		triangle through $\mathsf v'_A$, we obtain the distinguished triangle
		\[
			i'_+i'^!A\xrightarrow{\epsilon_{i'}(A)}A
			\xrightarrow{\rho_{j'}(A)}j'_+j'^!A
			\xrightarrow{\mathsf v'_A[1]^{-1}\delta'_A}i'_+i'^!A[1].
		\]
		Put
		\[
			N=F_+A,\qquad P=i_+F_{S,+}i'^!A,\qquad
			a=F_+\epsilon_{i'}(A)\,c_{i,F}(i'^!A).
		\]
		Applying $R\underline\Gamma_S F_+$ to this triangle and using the
		preceding vanishing, we see that
		$R\underline\Gamma_S(a)$ is invertible. Since $P$ is supported on
		$S$, naturality of the support map gives
		\[
			a=\varsigma_N\,R\underline\Gamma_S(a)\,\varsigma_P^{-1}.
		\]
		On the other hand, by \eqref{eq:closed-exchange-defining} and
		\eqref{eq:closed-counit},
		\[
			a=\varsigma_N\,\mathsf v_N\,i_+\mathsf B_{i,F}(A).
		\]
		Both expressions factor through $R\underline\Gamma_SN$. The
		uniqueness of this factorization, established in the proof of (i),
		gives
		\[
			\mathsf v_N\,i_+\mathsf B_{i,F}(A)
			=R\underline\Gamma_S(a)\,\varsigma_P^{-1}.
		\]
		The right-hand side is an isomorphism, as is $\mathsf v_N$.
		Full faithfulness of $i_+$ now implies that $\mathsf B_{i,F}(A)$
		is an isomorphism, proving (ii). We remark for the reader that an
		isomorphism $F_{S,+}i'^!A\simeq i^!F_+A$ is also given by the base
		change theorem \cite[Theorem~4.10]{BodeHolonomic}, whose hypothesis
		holds because $i^!F_+A$ is bounded $0$-holonomic. We need the explicit
		morphism $\mathsf B_{i,F}$, since the compatibilities in (iii) and (iv)
		are expressed through its adjunct \eqref{eq:closed-exchange-defining}.
	
		Having established the closed adjunction and the exchange
		isomorphism, we examine their behaviour under composition.
		For closed immersions $T\xrightarrow{k}S\xrightarrow{i}Y$,
		the adjunctions
		\[
			i_+k_+\dashv k^!i^!,
			\qquad
			(ik)_+\dashv(ik)^!
		\]
		and the invertible comparison $u_{i,k}$ give a unique isomorphism
		$\mathrm{ci}_{k,i}:k^!i^!\to(ik)^!$ satisfying
		\eqref{eq:closed-counit-transitivity}. Explicitly, its component at
		$N$ is the composite
		\[
			\begin{aligned}
				k^!i^!N
				&\xrightarrow{\eta_{ik}}(ik)^!(ik)_+k^!i^!N\\
				&\xrightarrow{(ik)^!u_{i,k}^{-1}}(ik)^!i_+k_+k^!i^!N\\
				&\xrightarrow{(ik)^!i_+\epsilon_k(i^!N)}(ik)^!i_+i^!N\\
				&\xrightarrow{(ik)^!\epsilon_i(N)}(ik)^!N.
			\end{aligned}
		\]
		This is the mate of $u_{i,k}^{-1}$ under the two adjunctions.
		The compatibility with the two directions of pasting is the
		mates correspondence of Kelly and Street \cite{KellyStreet},
		recalled in \cite[Theorem~2.1]{HazratpourRiehl}. Let us compute
		the adjuncts in our notation.
	
		For three closed immersions $l,k,i$, the adjuncts of the two sides
		of \eqref{eq:closed-composition-associativity}, precomposed with
		\[
			u_{i,kl}\,i_+(u_{k,l})
			=u_{ik,l}\,(u_{i,k})l_+,
		\]
		are both equal to
		\[
			\epsilon_i\,i_+\epsilon_k(i^!)\,
			i_+k_+\epsilon_l(k^!i^!).
		\]
		Indeed, the displayed equality of the precompositions is
		\eqref{eq:direct-image-associativity}, while the expression for
		the common adjunct follows by applying
		\eqref{eq:closed-counit-transitivity} twice and using naturality
		of the counits and of the composition morphisms. Since the precomposition is invertible,
		\eqref{eq:closed-composition-associativity} follows.
	
		The same argument allows us to compare the exchange morphisms
		for nested closed immersions. Applying
		\eqref{eq:direct-image-associativity} to the triples
		$(i,k,F_T)$, $(F,i',k')$ and $(i,F_S,k')$, we obtain
		\[
			c_{ik,F}\,u_{i,k}(F_{T,+})
			=F_+(u_{i',k'})\,c_{i,F}(k'_+)\,i_+c_{k,F_S}.
		\]
		Let us take the adjunct of the left-hand side of
		\eqref{eq:closed-exchange-nested} under $(ik)_+\dashv(ik)^!$
		and precompose it with $u_{i,k}$. By
		\eqref{eq:closed-exchange-defining} and
		\eqref{eq:closed-counit-transitivity}, it becomes
		\[
			\begin{aligned}
				&F_+\bigl(\epsilon_{i'}\,i'_+\epsilon_{k'}(i'^!)\bigr)\,
				F_+(u_{i',k'}^{-1})\,c_{ik,F}\,u_{i,k}\\
				&\qquad=
				F_+\bigl(\epsilon_{i'}\,i'_+\epsilon_{k'}(i'^!)\bigr)\,
				c_{i,F}\,i_+c_{k,F_S}.
			\end{aligned}
		\]
		For the right-hand side, transitivity of the counit and its
		naturality give the adjunct
		\[
			\begin{aligned}
				&\epsilon_i\,i_+\mathsf B_{i,F}\,
				i_+\bigl(\epsilon_k(F_{S,+}i'^!)\,
				k_+\mathsf B_{k,F_S}(i'^!)\bigr)\\
				&\qquad=
				\epsilon_i\,i_+\mathsf B_{i,F}\,
				i_+F_{S,+}\epsilon_{k'}(i'^!)\,i_+c_{k,F_S}.
			\end{aligned}
		\]
		Using \eqref{eq:closed-exchange-defining} for $(i,F)$ and naturality
		of $c_{i,F}$, the latter expression identifies with the former.
		This proves \eqref{eq:closed-exchange-nested}.
	
		To compose the exchange morphisms in the projective direction,
		we use \eqref{eq:direct-image-associativity} for the triples
		$(F,G,i'')$, $(F,i',G_S)$ and $(i,F_S,G_S)$, which gives
		\[
			u_{F,G}(i''_+)\,F_+c_{i',G}\,c_{i,F}(G_{S,+})
			=c_{i,FG}\,i_+u_{F_S,G_S}.
		\]
		Taking the adjunct of the left-hand side of
		\eqref{eq:projective-exchange-pasting} and applying
		\eqref{eq:closed-exchange-defining} successively to $(i,F)$
		and $(i',G)$, we obtain
		\[
			\begin{aligned}
				&u_{F,G}\,F_+
				\bigl(\epsilon_{i'}(G_+)\,i'_+\mathsf B_{i',G}\bigr)\,
				c_{i,F}\\
				&\qquad=(FG)_+\epsilon_{i''}\,
				u_{F,G}(i''_+)\,F_+c_{i',G}\,c_{i,F}\\
				&\qquad=(FG)_+\epsilon_{i''}\,c_{i,FG}\,i_+u_{F_S,G_S}.
			\end{aligned}
		\]
		By \eqref{eq:closed-exchange-defining} for $(i,FG)$, this is also
		the adjunct of the right-hand side of
		\eqref{eq:projective-exchange-pasting}.
	
		In the square formed by two closed immersions $e$ and $h$, both
		sides of \eqref{eq:closed-exchange-counit} map
		$h'_+e_D^!h^!N$ to $e^!N$. Their comparison is again reduced to
		transitivity of the counit. Indeed, taking the adjunct of the
		left-hand side under $e_+\dashv e^!$, we obtain
		\[
			\begin{aligned}
				&\epsilon_e(N)\,
				e_+\bigl(e^!(\epsilon_hN)\,\mathsf B_{e,h}(h^!N)\bigr)\\
				&\quad=\epsilon_h(N)\,h_+\epsilon_{e_D}(h^!N)\,
				c_{e,h}(e_D^!h^!N)\\
				&\quad=\epsilon_{eh'}(N)\,(eh')_+
				\mathrm{ci}_{e_D,h}(N)\,u_{e,h'}\\
				&\quad=\epsilon_{eh'}(N)\,(eh')_+
				\mathrm{ci}_{h',e}(N)\,u_{e,h'}\,
				e_+h'_+(\mathrm{cx}_N^{-1})\\
				&\quad=\epsilon_e(N)\,e_+\epsilon_{h'}(e^!N)\,
				e_+h'_+(\mathrm{cx}_N^{-1}).
			\end{aligned}
		\]
		Here the first equality follows from naturality of $\epsilon_e$
		and \eqref{eq:closed-exchange-defining}; the second uses
		\eqref{eq:closed-counit-transitivity} and
		$c_{e,h}=u_{h,e_D}^{-1}u_{e,h'}$, with $eh'=he_D$. The remaining
		equalities follow from the definition of $\mathrm{cx}$ and
		transitivity of the counit for $(h',e)$. The last expression is
		the adjunct of the right-hand side, completing the proof of (iii).
	
		We now extend these comparisons to exterior products. Put
		$i=i_1\times i_2$. By (v),
		$K_{i_1,i_2}(i_1^!A_1,i_2^!A_2)$ is invertible, and the closed
		exterior comparison of (iv) can be written as
		\[
			\mathrm{ce}_{i_1,i_2}
			=i^!(\epsilon_{i_1}\boxtimes\epsilon_{i_2})\,
			i^!K_{i_1,i_2}^{-1}\,\eta_i.
		\]
		Both $\eta_i$ and $K_{i_1,i_2}$ are invertible. To examine the
		remaining factor, we use the natural isomorphism
		\[
			\mathsf p_{M_1,M_2}:
			i^!(M_1\boxtimes M_2)
			\xrightarrow{\sim}i_1^!M_1\boxtimes i_2^!M_2
		\]
		of \cite[Proposition~3.11]{BodeHolonomic}. Its naturality gives
		\[
			\begin{aligned}
				&i^!(\epsilon_{i_1}(A_1)\boxtimes\epsilon_{i_2}(A_2))\\
				&\quad=
				\mathsf p_{A_1,A_2}^{-1}\,
				\bigl(i_1^!\epsilon_{i_1}(A_1)
				\boxtimes i_2^!\epsilon_{i_2}(A_2)\bigr)\,
				\mathsf p_{i_{1,+}i_1^!A_1,\,i_{2,+}i_2^!A_2}.
			\end{aligned}
		\]
		By the triangle identities of the closed adjunctions,
		$i_a^!\epsilon_{i_a}(A_a)$ is inverse to
		$\eta_{i_a}(i_a^!A_a)$. Thus the displayed morphism is invertible,
		and so is $\mathrm{ce}_{i_1,i_2}$.
	
		For three factors, Lemma~\ref{lem:exterior-direct-images} gives
		the common exterior direct-image comparison
		\[
			K_{i_1\times i_2,i_3}(K_{i_1,i_2}\boxtimes\operatorname{id})
			=K_{i_1,i_2\times i_3}(\operatorname{id}\boxtimes K_{i_2,i_3}).
		\]
		After precomposition with this isomorphism, the adjuncts of
		both sides of \eqref{eq:closed-product-associativity} identify
		with
		\[
			\epsilon_{i_1}\boxtimes\epsilon_{i_2}\boxtimes\epsilon_{i_3},
		\]
		by naturality of $K$ and two applications of
		\eqref{eq:closed-product-counit}. Indeed, put $i_{12}=i_1\times i_2$
		and $i_{123}=i_{12}\times i_3$. Naturality of $K_{i_{12},i_3}$, then
		\eqref{eq:closed-product-counit} for $(i_{12},i_3)$ and for
		$(i_1,i_2)$, give
		\[
		\begin{aligned}
		&\epsilon_{i_{123}}\,i_{123,+}\bigl(\mathrm{ce}_{i_{12},i_3}
		(\mathrm{ce}_{i_1,i_2}\boxtimes\operatorname{id})\bigr)\,
		K_{i_{12},i_3}(K_{i_1,i_2}\boxtimes\operatorname{id})\\
		&\quad=\epsilon_{i_{123}}\,i_{123,+}\mathrm{ce}_{i_{12},i_3}\,K_{i_{12},i_3}\,
		\bigl((i_{12,+}\mathrm{ce}_{i_1,i_2}\,K_{i_1,i_2})
		\boxtimes\operatorname{id}\bigr)\\
		&\quad=\bigl(\epsilon_{i_{12}}\,i_{12,+}\mathrm{ce}_{i_1,i_2}\,
		K_{i_1,i_2}\bigr)\boxtimes\epsilon_{i_3}
		=\epsilon_{i_1}\boxtimes\epsilon_{i_2}\boxtimes\epsilon_{i_3}.
		\end{aligned}
		\]
		The right-hand side is treated in the same way with
		$i_{23}=i_2\times i_3$. This proves
		\eqref{eq:closed-product-associativity}. For $r$ factors let us
		group three consecutive blocks and apply this equality to their
		products. The hypotheses of (iv) place each intermediate product
		and the corresponding product of inverse images in $\Czero$.
		By naturality we may perform this reassociation inside the full
		product. Repeating the argument along the indicated chain gives
		the independence of the bracketing.
	
		To compare exterior products with composition, put
		$M_a=k_a^!i_a^!A_a$ and $k=k_1\times k_2$. The compatibility
		\eqref{eq:exterior-direct-composition} gives the isomorphism
		\[
			\begin{aligned}
				\mathcal J
				&=K_{i_1k_1,i_2k_2}
				(u_{i_1,k_1}\boxtimes u_{i_2,k_2})\\
				&=u_{i,k}\,i_+K_{k_1,k_2}\,
				K_{i_1,i_2}(k_{1,+},k_{2,+})
			\end{aligned}
		\]
		from $(i_{1,+}k_{1,+}M_1)\boxtimes(i_{2,+}k_{2,+}M_2)$ to
		$(ik)_+(M_1\boxtimes M_2)$.
	
		Precomposing with $\mathcal J$, the adjunct of the left-hand
		side of \eqref{eq:closed-product-composition} becomes
		\[
			\begin{aligned}
				&\bigl(\epsilon_{i_1k_1}\,(i_1k_1)_+
				\mathrm{ci}_{k_1,i_1}\,u_{i_1,k_1}\bigr)\\
				&\qquad\boxtimes
				\bigl(\epsilon_{i_2k_2}\,(i_2k_2)_+
				\mathrm{ci}_{k_2,i_2}\,u_{i_2,k_2}\bigr)\\
				&\quad=
				\bigl(\epsilon_{i_1}\,i_{1,+}\epsilon_{k_1}(i_1^!)\bigr)
				\boxtimes
				\bigl(\epsilon_{i_2}\,i_{2,+}\epsilon_{k_2}(i_2^!)\bigr).
			\end{aligned}
		\]
		Here we have used naturality of $K$,
		\eqref{eq:closed-product-counit} for $(i_1k_1,i_2k_2)$ and
		transitivity of the counit in each factor.
	
		Using instead the second expression for $\mathcal J$, the
		adjunct of the right-hand side of
		\eqref{eq:closed-product-composition} becomes
		\[
			\begin{aligned}
				&\epsilon_i\,i_+\epsilon_k\,
				i_+k_+\bigl(k^!\mathrm{ce}_{i_1,i_2}\,
				\mathrm{ce}_{k_1,k_2}\bigr)\,
				i_+K_{k_1,k_2}\,K_{i_1,i_2}\\
				&\quad=
				\epsilon_i\,i_+\mathrm{ce}_{i_1,i_2}\,
				i_+\bigl(\epsilon_k\,k_+\mathrm{ce}_{k_1,k_2}\,
				K_{k_1,k_2}\bigr)\,K_{i_1,i_2}\\
				&\quad=
				\epsilon_i\,i_+\mathrm{ce}_{i_1,i_2}\,K_{i_1,i_2}\,
				(i_{1,+}\epsilon_{k_1}\boxtimes
				i_{2,+}\epsilon_{k_2}).
			\end{aligned}
		\]
		The first equality uses naturality of $\epsilon_k$, and the
		second follows from \eqref{eq:closed-product-counit} for
		$(k_1,k_2)$ and naturality of $K_{i_1,i_2}$. Applying
		\eqref{eq:closed-product-counit} once more, now for $(i_1,i_2)$,
		we recover the preceding expression for the adjunct of the
		left-hand side. This proves \eqref{eq:closed-product-composition}.
	
		It remains to compare the exchange morphism of a product square
		with the exterior product of the individual exchange morphisms.
		The product square is Cartesian, its horizontal morphisms are
		closed immersions, and $F$ is projective, being the composite
		of the base changes $F_1\times\operatorname{id}$ and
		$\operatorname{id}\times F_2$.
	
		Let us first verify the bounded $0$-holonomicity required to form
		\[
			\mathrm{ce}_{i_1,i_2}(F_{1,+}A_1,F_{2,+}A_2).
		\]
		The isomorphisms
		$K_{F_1,F_2}$ and
		\[
			K_{F'_1,F'_2}
			(\mathsf B_{i_1,F_1}^{-1}\boxtimes
			\mathsf B_{i_2,F_2}^{-1})
		\]
		identify the two relevant exterior products with
		\[
			F_+(A_1\boxtimes A_2),\qquad
			F'_+(i_1'^!A_1\boxtimes i_2'^!A_2),
		\]
		respectively. Both are bounded $0$-holonomic by
		\cite[Proposition~4.11]{BodeHolonomic} and
		Lemma~\ref{lem:bounded-diagrams}.
	
		Applying \eqref{eq:exterior-direct-composition} to the pairs
		$(F'_a,i_a)$ and $(i'_a,F_a)$, and using $i_aF'_a=F_ai'_a$,
		we obtain
		\[
			\begin{aligned}
				&c_{i,F}\,i_+K_{F'_1,F'_2}\,
				K_{i_1,i_2}(F'_{1,+},F'_{2,+})\\
				&\qquad=
				F_+K_{i'_1,i'_2}\,
				K_{F_1,F_2}(i'_{1,+},i'_{2,+})\,
				(c_1\boxtimes c_2).
			\end{aligned}
		\]
		Let us make explicit which map we shall cancel. Write
		$B_a=F'_{a,+}i_a'^!A_a$. The two adjuncts in
		\eqref{eq:closed-exchange-exterior} have source
		$i_+(B_1\boxtimes B_2)$ and target $F_+(A_1\boxtimes A_2)$.
		We precompose both with
		\[
		 K_{i_1,i_2}(B_1,B_2):
		 i_{1,+}B_1\boxtimes i_{2,+}B_2
		 \xrightarrow{\sim}i_+(B_1\boxtimes B_2).
		\]
		Each $B_a$ belongs to $\Czero(S_a)$ by (i) and projectivity
		of $F'_a$, so (v) applies.
	
		For the left-hand side, \eqref{eq:closed-exchange-defining}
		and naturality of $c_{i,F}$ give
		\[
			F_+\bigl(\epsilon_{i'}\,i'_+\mathrm{ce}_{i'_1,i'_2}\bigr)\,
			c_{i,F}\,i_+K_{F'_1,F'_2}\,K_{i_1,i_2}.
		\]
		Substituting the preceding compatibility of the direct-image
		comparisons and applying \eqref{eq:closed-product-counit}
		for $(i'_1,i'_2)$, this expression becomes
		\[
			\begin{aligned}
				&F_+(\epsilon_{i'_1}\boxtimes\epsilon_{i'_2})\,
				K_{F_1,F_2}(i'_{1,+},i'_{2,+})\,
				(c_1\boxtimes c_2)\\
				&\qquad=
				K_{F_1,F_2}\bigl(
				(F_{1,+}\epsilon_{i'_1}\,c_1)
				\boxtimes(F_{2,+}\epsilon_{i'_2}\,c_2)\bigr),
			\end{aligned}
		\]
		where the last equality is naturality of $K_{F_1,F_2}$.
	
		For the right-hand side, naturality of $\epsilon_i$ and
		$K_{i_1,i_2}$ gives the adjunct
		\[
			\begin{aligned}
				&K_{F_1,F_2}\,\epsilon_i\,i_+\mathrm{ce}_{i_1,i_2}\,
				K_{i_1,i_2}\\
				&\qquad\qquad
				(i_{1,+}\mathsf B_{i_1,F_1}\boxtimes
				i_{2,+}\mathsf B_{i_2,F_2})\\
				&\quad=
				K_{F_1,F_2}\bigl(
				(\epsilon_{i_1}\,i_{1,+}\mathsf B_{i_1,F_1})
				\boxtimes
				(\epsilon_{i_2}\,i_{2,+}\mathsf B_{i_2,F_2})\bigr),
			\end{aligned}
		\]
		the equality being \eqref{eq:closed-product-counit}. By
		\eqref{eq:closed-exchange-defining} for the two individual
		squares, this is precisely the expression obtained for the
		left-hand side. Since $K_{i_1,i_2}$ is invertible, we obtain
		\eqref{eq:closed-exchange-exterior}.
	
		Finally, for identity maps the unit, counit and composition
		comparisons are identities. The characterizations
		\eqref{eq:closed-counit-transitivity} and
		\eqref{eq:closed-exchange-defining} therefore give
		\[
			\mathrm{ci}_{\operatorname{id},i}
			=\mathrm{ci}_{i,\operatorname{id}}=\operatorname{id},
			\qquad
			\mathsf B_{\operatorname{id},F}
			=\mathsf B_{i,\operatorname{id}}=\operatorname{id}.
		\]
		This completes the proof.
	\end{proof}
	
	\begin{proposition}[An internal analytic projection formula]
		\label{prop:internal-projection}
		Let $f:C\to Y$ be projective between smooth spaces, and let
		$N\in \Czero(Y)$.
		There is a natural equivalence
		\begin{equation}\label{eq:internal-projection-unit}
			\mathrm{pf}_{f,N}:(f_+\mathcal O_C)
			\widetilde\otimes^{\mathbf L}_{\mathcal O_Y}N
			\xrightarrow{\ \sim\ }f_+(f^\dagger N).
		\end{equation}
		More generally, for a bounded $\mathcal C$-complex $A$ on $C$ such
		that $A\boxtimes N$ is a bounded $0$-holonomic complex, there is a
		natural comparison isomorphism
		\begin{equation}\label{eq:internal-projection-general}
			\Pi_{A,N}:(f_+A)\widetilde\otimes^{\mathbf L}_{\mathcal O_Y}N
			\xrightarrow{\ \sim\ }
			f_+\left(A\widetilde\otimes^{\mathbf L}_{\mathcal O_C}
			f^\dagger N\right),
		\end{equation}
		and $\mathrm{pf}_{f,N}$ is $\Pi_{\mathcal O_C,N}$ followed by $f_+$ of
		the coefficient unit
		$\mathcal O_C\widetilde\otimes^{\mathbf L}_{\mathcal O_C}f^\dagger N
		\to f^\dagger N$.  The tensor product in these formulas is balanced over $\mathcal O$.
	\end{proposition}
	\begin{proof}
		We prove the general assertion first.  The tensor product on
		the left of the formula is obtained by restricting an exterior
		product to the diagonal of $Y$.  If we take the direct image in
		the first factor only, the inverse image of this diagonal is
		precisely the graph of $f$.  Restriction to the graph will thus
		give the tensor product on $C$.
		
		Put $m=\dim Y$, $F=f\times\operatorname{id}_Y$ and
		$E=A\boxtimes N$, and suppose that $E$ is bounded and $0$-holonomic.  Denote
		by $e:C\to C\times Y$ the graph of $f$.  We have the Cartesian square
		\[
		\begin{tikzcd}
			C\arrow[r,"e"]\arrow[d,"f"']&C\times Y\arrow[d,"F"]\\
			Y\arrow[r,"\Delta_Y"']&Y\times Y.
		\end{tikzcd}
		\]
		The graph and the diagonal are closed because $Y$ is separated.
		Both have codimension $m$, and all four spaces are smooth.
		Projectivity of $f$ gives projectivity of $F$.
		By \cite[Proposition~4.11 and Corollary~4.9]{BodeHolonomic},
		$F_+E$, $\Delta_Y^!F_+E$ and $e^!E$ are $0$-holonomic, and
		Lemma~\ref{lem:bounded-diagrams} makes these complexes bounded.
		
		Put $Q=f_+e^!E$ and $R_0=F_+E$; the complex $Q$ is bounded
		$0$-holonomic by projective preservation and
		Lemma~\ref{lem:bounded-diagrams}.  Let
		\[
		\mathsf B_E=\mathsf B_{\Delta_Y,F}(E):Q\longrightarrow\Delta_Y^!R_0
		\]
		be the exchange of Lemma~\ref{lem:closed-exchange-pasting} for the
		square above, with $(i,i',F_S)=(\Delta_Y,e,f)$.  It is an isomorphism
		by Lemma~\ref{lem:closed-exchange-pasting}(ii).
		
		Let $r_C,r_Y$ be the projections from $C\times Y$.
		Using $r_Ce=\operatorname{id}_C$, $r_Ye=f$ and
		\cite[Proposition~7.5]{BodeSixOps}, define $\mathrm{gt}_{A,N}$ by
		\begin{align*}
			e^!E[m]&=e^\dagger E\\
			&\xrightarrow{e^\dagger\mathrm{ex}_{A,N}} e^\dagger\bigl(r_C^\dagger A
			\widetilde\otimes^{\mathbf L}_{\mathcal O_{C\times Y}}
			r_Y^\dagger N\bigr)\\
			&\xrightarrow{\mathrm{tc}_e^{-1}}
			e^\dagger r_C^\dagger A
			\widetilde\otimes^{\mathbf L}_{\mathcal O_C}
			e^\dagger r_Y^\dagger N\\
			&\simeq(r_Ce)^\dagger A
			\widetilde\otimes^{\mathbf L}_{\mathcal O_C}(r_Ye)^\dagger N\\
			&=A\widetilde\otimes^{\mathbf L}_{\mathcal O_C}f^\dagger N.
		\end{align*}
		The first equality is \eqref{eq:dagger-definition}, as $e$ has
		codimension $m$, and $\mathrm{tc}_e$ is
		the tensor comparison \eqref{eq:tensor-comparison} for the graph $e$.
		
		The comparison $\kappa_f(A,N):(f_+A)\boxtimes N\to F_+E$ of
		\eqref{eq:exterior-direct-first} is an isomorphism by
		Lemma~\ref{lem:exterior-toolkit}(iii), because $A,N$ are bounded
		$\mathcal C$-complexes and $f$ is projective.
		The projection comparison is the composite
		\begin{align*}
			(f_+A)\widetilde\otimes^{\mathbf L}_{\mathcal O_Y}N
			&\xrightarrow{\mathrm{dg}_{f_+A,N}^{-1}}
			\Delta_Y^\dagger((f_+A)\boxtimes N)\\
			&\xrightarrow{\Delta_Y^\dagger\kappa_f(A,N)}
			\Delta_Y^\dagger F_+E
			=\Delta_Y^!F_+E[m]\\
			&\xrightarrow{\mathsf B_E^{-1}[m]}
			(f_+e^!E)[m] \\
			&\xrightarrow{\ \sigma_{f,e^!E,m}^{-1}\ }
			f_+(e^!E[m]) \\
			&\xrightarrow{\ f_+\mathrm{gt}_{A,N}\ }
			f_+(A\widetilde\otimes^{\mathbf L}_{\mathcal O_C}f^\dagger N),
		\end{align*}
		with $\sigma_{f,e^!E,m}$ the shift isomorphism \eqref{eq:direct-shift}.
		Every arrow is an isomorphism: $\mathrm{dg}$ and $\mathrm{ex}$ by
		Lemma~\ref{lem:exterior-toolkit}(ii), $\mathrm{tc}_e$ by
		Lemma~\ref{lem:exterior-toolkit}(i), the composition isomorphisms
		in $\mathrm{gt}_{A,N}$ by Lemma~\ref{lem:analytic-coefficients},
		and $\kappa_f(A,N)$ and $\mathsf B_E$ as shown above.
		This composite is the map $\Pi_{A,N}$, which proves
		\eqref{eq:internal-projection-general}.
		
		Let $\alpha:A\to A'$ and $\nu:N\to N'$ be morphisms between
		pairs $(A,N)$, $(A',N')$ satisfying the hypothesis of the proposition, and put $w=\alpha\boxtimes\nu:E\to E'$.  By naturality of
		$\mathsf B_{\Delta_Y,F}$ (Lemma~\ref{lem:closed-exchange-pasting}(ii))
		we have
		\[
		\mathsf B_{E'}\,f_+e^!(w)
		=\Delta_Y^!F_+(w)\,\mathsf B_E,
		\qquad
		\mathsf B_{E'}^{-1}\,\Delta_Y^!F_+(w)
		=f_+e^!(w)\,\mathsf B_E^{-1}.
		\]
		The formulas of Lemma~\ref{lem:exterior-toolkit}(i) for
		$\mathrm{tc}_e$ commute with the maps of resolutions, and thus give
		\begin{align*}
			&\mathrm{gt}_{A',N'}\,e^\dagger(\alpha\boxtimes\nu) \\
			&\quad =(\alpha\widetilde\otimes^{\mathbf L}f^\dagger\nu)
			\,\mathrm{gt}_{A,N}.
		\end{align*}
		These equations and the naturality of $\mathrm{dg}$, $\kappa_f$
		(Lemma~\ref{lem:exterior-toolkit}(ii),(iii)) and of $\sigma_f$
		(paragraph \emph{Shift conventions}) give
		\[
		\Pi_{A',N'}\bigl((f_+\alpha)\widetilde\otimes^{\mathbf L}\nu\bigr)
		=f_+\bigl(\alpha\widetilde\otimes^{\mathbf L}f^\dagger\nu\bigr)
		\,\Pi_{A,N}.
		\]
		
		Finally take $A=\mathcal O_C$. The isomorphism $\upsilon_N$ of
		\eqref{eq:exterior-unit} gives
		$\mathcal O_C\boxtimes N\simeq r_Y^\dagger N$.
		Since $r_Y$ is smooth, Lemma~\ref{lem:bounded-diagrams} makes this
		a bounded $0$-holonomic complex. Applying the comparison just constructed
		and the coefficient unit gives
		\[
		(f_+\mathcal O_C)\widetilde\otimes^{\mathbf L}_{\mathcal O_Y}N
		\xrightarrow{\Pi_{\mathcal O_C,N}}
		f_+(\mathcal O_C\widetilde\otimes^{\mathbf L}_{\mathcal O_C}f^\dagger N)
		\xrightarrow{\sim}f_+f^\dagger N,
		\]
		which is $\mathrm{pf}_{f,N}$ and proves
		\eqref{eq:internal-projection-unit}.
	\end{proof}
	
	Let us now apply the projection formula to the
	kernel associated with a smooth correspondence.
	By pulling the coefficient back to the space of
	the correspondence, we shall express the associated
	transform in terms of the two endpoint maps.
	
	\begin{theorem}[Evaluation on bounded $0$-holonomic coefficients]
		\label{thm:analytic-evaluation}
		Let $X$ be smooth projective of pure dimension $n$,
		and let $X\xleftarrow{a}C\xrightarrow{b}X$ be a
		smooth correspondence as in
		Definition~\ref{def:analytic-convolution},
		with kernel $Q_C$ given by
		\eqref{eq:geometric-analytic-kernel}.
		For $M\in \Czero(X)$
		there is an isomorphism, natural in $M$,
		\begin{equation}
			\label{eq:analytic-evaluation}
			\Phi_{Q_C}(M)\simeq b_+a^!M.
		\end{equation}
		The functor $\Phi_{Q_C}$ preserves
		$\Czero(X)$.
	\end{theorem}
	
	\begin{proof}
		The proof has three steps. We apply the projection formula on $X^2$,
		we identify $\beta^\dagger p_0^\dagger$ with $a^\dagger$, and we
		compose the direct images along $\beta$ and $p_1$.
		Let $\beta=(a,b)$ be the endpoint morphism
		and denote by $d$ the relative dimension of $a$.
		We have the commutative diagram
		\[
			\begin{tikzcd}[column sep=large]
				& C \arrow[dl,"a"']
					\arrow[d,"\beta"]
					\arrow[dr,"b"] &\\
				X & X^2 \arrow[l,"p_0"]
						\arrow[r,"p_1"'] & X,
			\end{tikzcd}
		\]
		in which $\beta$ is projective by the
		factorization following
		Definition~\ref{def:analytic-convolution}.
		Since $p_0$ is smooth of relative dimension $n$,
		the complex $N_M:=p_0^\dagger M$ is bounded
		$0$-holonomic by Lemma~\ref{lem:bounded-diagrams}.
		We may therefore apply
		Proposition~\ref{prop:internal-projection}
		to obtain the isomorphism
		\[
			P_M:=\mathrm{pf}_{\beta,N_M}\colon
			(\beta_+\mathcal O_C)
			\widetilde\otimes^{\mathbf L}_{\mathcal O_{X^2}}
			N_M
			\xrightarrow{\sim}
			\beta_+\beta^\dagger N_M
		\]
		of \eqref{eq:internal-projection-unit}.
		More precisely, $P_M$ is obtained by composing
		$\Pi_{\mathcal O_C,N_M}$ with the direct image
		under $\beta$ of the coefficient unit.
	
		Substituting the expression
		$Q_C=(\beta_+\mathcal O_C)[d]$ into
		\eqref{eq:analytic-transform}, we consider,
		before taking the direct image along $p_1$,
		the composite
		\begin{align*}
			\mathrm{qm}_M\colon
			Q_C\widetilde\otimes^{\mathbf L}_{\mathcal O_{X^2}}N_M
			&=
			(\beta_+\mathcal O_C)[d]
			\widetilde\otimes^{\mathbf L}_{\mathcal O_{X^2}}N_M\\
			&\xrightarrow{\ \mathrm{su}_{d,0}\ }
			\bigl(
				(\beta_+\mathcal O_C)
				\widetilde\otimes^{\mathbf L}_{\mathcal O_{X^2}}N_M
			\bigr)[d]\\
			&\xrightarrow{\ P_M[d]\ }
			(\beta_+\beta^\dagger N_M)[d]\\
			&\xrightarrow{\ \sigma_{\beta,\beta^\dagger N_M,d}^{-1}\ }
			\beta_+(\beta^\dagger N_M[d]).
		\end{align*}
		Here the suspension isomorphism
		$\mathrm{su}_{d,0}$ of \eqref{eq:suspension}
		introduces no sign, since the second tensor
		factor is unshifted, and the last arrow is
		the inverse of the direct-image shift
		isomorphism of \eqref{eq:direct-shift}.
	
		To identify the complex occurring on the
		right, we use the composition isomorphism
		of Lemma~\ref{lem:analytic-coefficients}
		\[
			\pi_{\beta,p_0}\colon
			\beta^\dagger p_0^\dagger M
			\xrightarrow{\sim}a^\dagger M.
		\]
		Putting $R=\beta^{-1}\mathcal O_{X^2}$
		and $S=a^{-1}\mathcal O_X$, we recover,
		after forgetting the differential actions,
		the coefficient comparison
		\begin{align*}
			\beta^\dagger N_M
			&\simeq
			\mathcal O_C
			\widetilde\otimes_R^{\mathbf L}
			\bigl(
				R\widetilde\otimes_S^{\mathbf L}a^{-1}M
			\bigr)\\
			&\xrightarrow{\ \mu_M\ }
			\mathcal O_C
			\widetilde\otimes_S^{\mathbf L}a^{-1}M
			\simeq a^\dagger M.
		\end{align*}
		On the homotopically flat representatives
		of \eqref{eq:pullback-composition}, this
		comparison and its inverse are given by
		\[
			c\otimes(r\otimes m)
			\longmapsto c\beta^*(r)\otimes m,
			\qquad
			c\otimes m
			\longmapsto c\otimes(1\otimes m).
		\]
		Their compatibility with the transfer
		actions follows from the composition
		calculation in
		Lemma~\ref{lem:analytic-coefficients},
		in accordance with
		\cite[Proposition~7.5]{BodeSixOps}.
		Since $a$ is smooth of relative dimension $d$,
		Definition~\ref{def:analytic-pullback} gives
		\[
			\beta^\dagger N_M[d]
			\xrightarrow{\ \pi_{\beta,p_0}[d]\ }
			a^\dagger M[d]=a^!M.
		\]
	
		It remains to compose the direct images
		along $\beta$ and $p_1$. In the notation of
		Lemma~\ref{lem:closed-exchange-pasting},
		we have the comparison
		\[
			u_{p_1,\beta}\colon
			p_{1,+}\beta_+\longrightarrow
			(p_1\beta)_+=b_+,
		\]
		which is an isomorphism by
		\cite[Lemma~7.8]{BodeSixOps},
		since $p_1$ is smooth.
		Denoting its component at $a^!M$ by $u_M$,
		we define $\operatorname{ev}_{C,M}$ by
		the commutative diagram
		\[
			\begin{tikzcd}[column sep=large,row sep=large]
				\Phi_{Q_C}(M)
				\arrow[r,"{p_{1,+}\mathrm{qm}_M}"]
				\arrow[d,"{\operatorname{ev}_{C,M}}"']&
				p_{1,+}\beta_+(\beta^\dagger N_M[d])
				\arrow[d,"{p_{1,+}\beta_+(\pi_{\beta,p_0}[d])}"]\\
				b_+a^!M&
				p_{1,+}\beta_+a^!M
				\arrow[l,"u_M"'],
			\end{tikzcd}
		\]
		so that
		\[
			\operatorname{ev}_{C,M}
			=
			u_M\,
			p_{1,+}\beta_+(\pi_{\beta,p_0}[d])\,
			p_{1,+}(\mathrm{qm}_M).
		\]
		As its three factors are isomorphisms,
		this proves \eqref{eq:analytic-evaluation}.
	
		Let $\alpha:M\to M'$ be a morphism of
		bounded $0$-holonomic complexes and put
		$\nu_\alpha=p_0^\dagger\alpha$.
		The naturality of the projection and shift
		isomorphisms, together with that of the
		inverse- and direct-image composition
		isomorphisms, gives
		\begin{align*}
			\mathrm{qm}_{M'}
			(\operatorname{id}_{Q_C}
			\widetilde\otimes^{\mathbf L}\nu_\alpha)
			&=
			\beta_+((\beta^\dagger\nu_\alpha)[d])
			\,\mathrm{qm}_M,\\
			\pi_{\beta,p_0}(M')\,\beta^\dagger\nu_\alpha
			&=
			(a^\dagger\alpha)\,\pi_{\beta,p_0}(M),\\
			u_{M'}\,p_{1,+}\beta_+(a^!\alpha)
			&=
			(b_+a^!\alpha)\,u_M.
		\end{align*}
		Applying these identities successively to
		the defining composite of
		$\operatorname{ev}_{C,M'}$, we obtain
		\[
			\operatorname{ev}_{C,M'}\,
			\Phi_{Q_C}(\alpha)
			=
			(b_+a^!\alpha)\,
			\operatorname{ev}_{C,M}.
		\]
		Finally, since $a$ is smooth and $b$ is
		projective, Lemma~\ref{lem:bounded-diagrams}
		shows that $b_+a^!M$ is bounded $0$-holonomic.
		The same therefore holds for $\Phi_{Q_C}(M)$.
	\end{proof}
	
	\emph{Matching diagonals.}
	In composing correspondences, we identify the second
	endpoint of each correspondence with the first endpoint
	of the next one. Let us describe this identification
	geometrically, allowing also the first factor to be a
	coefficient.
	
	Let $X$ be a smooth projective rigid space of pure
	dimension $n$, let $X_0$ be either $X$ or a point, and put
	$X_j=X$ for $j\geq1$. For $r\geq1$, we write
	\[
		X^{r+1}=X_0\times X_1\times\cdots\times X_r,
		\qquad
		(X^2)^r=\prod_{j=1}^r(X_{j-1}\times X_j).
	\]
	We denote by $p_i$ and $p_{ij}$ the projections of
	$X^{r+1}$ onto $X_i$ and $X_i\times X_j$,
	respectively, and by $\operatorname{pr}_j$ and
	$\operatorname{pr}_{<r}$ the projections of $(X^2)^r$
	onto its $j$th factor and its first $r-1$ factors.
	
	The matching of consecutive endpoints is encoded by
	the morphism
	\begin{equation}\label{eq:matching-diagonal}
		\begin{aligned}
			d_r:X^{r+1}&\longrightarrow(X^2)^r,\\
			(x_0,\ldots,x_r)&\longmapsto
			((x_0,x_1),\ldots,(x_{r-1},x_r)),
		\end{aligned}
	\end{equation}
	which we call the matching diagonal. To describe
	its geometry, consider the morphism
	\[
		\begin{aligned}
			(X^2)^r&\longrightarrow (X_1\times\cdots\times X_{r-1})^2,\\
			((u_1,v_1),\ldots,(u_r,v_r))
			&\longmapsto
			((v_1,\ldots,v_{r-1}),(u_2,\ldots,u_r)).
		\end{aligned}
	\]
	The conditions $v_j=u_{j+1}$, for $1\leq j<r$,
	identify $d_r$ with the base change of the diagonal
	of $X_1\times\cdots\times X_{r-1}$ along this morphism. Since the latter
	morphism is smooth, we obtain a closed immersion
	of codimension
	\[
		c_r=(r-1)n.
	\]
	In particular, \eqref{eq:matching-diagonal} and
	Definition~\ref{def:analytic-pullback} give
	\[
		d_r^\dagger=d_r^![c_r],
		\qquad
		\operatorname{pr}_jd_r=p_{j-1,j}.
	\]
	
	Once the intermediate endpoints have been identified,
	the projection
	\[
		b_r=p_{0r}:X^{r+1}\longrightarrow X_0\times X_r
	\]
	retains only the first and last endpoints.
	It is projective since $X$ is projective.
	
	For $r=1$, both $b_1$ and $d_1$ are identities.
	When $r=2$ and $X_0=X$, we recover the projections
	$q_{ij}$ of Definition~\ref{def:analytic-convolution},
	with
	\[
		b_2=q_{02},\qquad
		d_2(x_0,x_1,x_2)=(x_0,x_1,x_1,x_2).
	\]
	
	\emph{Iterated exterior comparisons.}  We bracket exterior products from the left and identify
	the other bracketings with this one through the associativity
	isomorphisms of Lemma~\ref{lem:derived-completed-tensor-products}.
	Using the unit equivalences of
	Lemma~\ref{lem:relative-tensor-associativity},
	we identify $\operatorname{id}_+$, $\operatorname{id}^!$
	and $\operatorname{id}^\dagger$ with the identity functor.  The transfers of identities lie in
	degree $0$, so the shift isomorphisms $\sigma_{\operatorname{id}}$ and
	$\sigma^\dagger_{\operatorname{id}}$ of \eqref{eq:direct-shift} and
	\eqref{eq:inverse-shift} are identities, and the composition isomorphism
	$\pi_{f,f'}$ of Lemma~\ref{lem:analytic-coefficients} is the identity when
	$f$ or $f'$ is an identity.  For morphisms $f_a:Y_a\to T_a$ of smooth
	spaces and complexes $N_a$ on $Y_a$, $a=1,\ldots,k$, let
	\begin{equation}\label{eq:iterated-exterior-direct}
		K_{f_1,\ldots,f_k}(N_1,\ldots,N_k):
		f_{1,+}N_1\boxtimes\cdots\boxtimes f_{k,+}N_k\longrightarrow
		\Bigl(\prod_af_a\Bigr)_+(N_1\boxtimes\cdots\boxtimes N_k)
	\end{equation}
	be the identity for $k=1$ and, for $k\geq2$, the composite
	\begin{align*}
		K_{f_1,\ldots,f_k}(N_1,\ldots,N_k)
		&=K_{f_{<k},f_k}(N_1\boxtimes\cdots\boxtimes N_{k-1},N_k)\\*
		&\qquad\bigl(K_{f_1,\ldots,f_{k-1}}(N_1,\ldots,N_{k-1})\boxtimes
		\operatorname{id}\bigr),
	\end{align*}
	with $f_{<k}=\prod_{a<k}f_a$ and $K_{f,g}$ the exterior direct-image comparison of
	Lemma~\ref{lem:exterior-direct-images}. For smooth spaces
	$Y_1,\ldots,Y_k$, let
	$\xi_{Y_1,\ldots,Y_k}:\mathcal O_{Y_1}\boxtimes\cdots\boxtimes
	\mathcal O_{Y_k}\to\mathcal O_{Y_1\times\cdots\times Y_k}$ be the identity
	for $k=1$ and, for $k\geq2$, the composite
	$\xi_{Y_1\times\cdots\times Y_{k-1},Y_k}\,
	(\xi_{Y_1,\ldots,Y_{k-1}}\boxtimes\operatorname{id})$, with $\xi_{Y,Z}$ of
	\eqref{eq:exterior-unit}.
	
	\emph{Products and composites of correspondences.}  In the geometric
	product of correspondences we take $X_0=X$.  Let
	$X\xleftarrow{a_{C_j}}C_j\xrightarrow{b_{C_j}}X$, $1\leq j\leq r$, be smooth
	correspondences as in Definition~\ref{def:analytic-convolution}, with
	$a_{C_j}$ of relative dimension $d_{C_j}$ and
	$\beta_{C_j}=(a_{C_j},b_{C_j})$, and put $d_{C_\bullet}=d_{C_1}+\cdots+d_{C_r}$.  Their product is
	\[
	C=C_1\times\cdots\times C_r,\qquad
	F=\beta_{C_1}\times\cdots\times\beta_{C_r}:C\longrightarrow(X^2)^r,
	\]
	and their product comparison is the composite
	\begin{equation}\label{eq:product-comparison}
		\begin{aligned}
			\kappa_r:Q_{C_1}\boxtimes\cdots\boxtimes Q_{C_r}
			&\xrightarrow{\ \mathrm{su}_{d_{C_1},\ldots,d_{C_r}}\ }
			\bigl(\beta_{C_1,+}\mathcal O_{C_1}\boxtimes\cdots\boxtimes
			\beta_{C_r,+}\mathcal O_{C_r}\bigr)[d_{C_\bullet}]\\
			&\xrightarrow{\ K_{\beta_{C_1},\ldots,\beta_{C_r}}
				(\mathcal O_{C_1},\ldots,\mathcal O_{C_r})[d_{C_\bullet}]\ }
			\bigl(F_+(\mathcal O_{C_1}\boxtimes\cdots\boxtimes
			\mathcal O_{C_r})\bigr)[d_{C_\bullet}]\\
			&\xrightarrow{\ F_+\xi_{C_1,\ldots,C_r}[d_{C_\bullet}]\ }(F_+\mathcal O_C)[d_{C_\bullet}].
		\end{aligned}
	\end{equation}
	Here $\mathrm{su}_{d_{C_1},\ldots,d_{C_r}}$ is the iterated suspension
	identification \eqref{eq:iterated-suspension}, with $|x_i|$ the degree in
	$\beta_{C_i,+}\mathcal O_{C_i}$.  With $X_0=X$, their composite is the fibre
	product $C_\bullet=C\times_{F,(X^2)^r,d_r}X^{r+1}$, with projections
	$j_r:C_\bullet\to C$ and $h_r:C_\bullet\to X^{r+1}$, so that the square
	\begin{equation}\label{eq:composite-square}
		\begin{tikzcd}
			C_\bullet\arrow[r,"{j_r}"]\arrow[d,"{h_r}"']&C\arrow[d,"{F}"]\\
			X^{r+1}\arrow[r,"{d_r}"']&(X^2)^r
		\end{tikzcd}
	\end{equation}
	is Cartesian, and with endpoint maps $a_{C_\bullet}=p_0h_r$ and
	$b_{C_\bullet}=p_rh_r$, so that $\beta_{C_\bullet}=(a_{C_\bullet},b_{C_\bullet})=b_rh_r$.
	A point of $C_\bullet$ with values in a rigid space is a family
	$(c_1,\ldots,c_r)$ with $b_{C_j}(c_j)=a_{C_{j+1}}(c_{j+1})$ for $j<r$, and
	$h_r$ sends it to the point
	$(a_{C_1}(c_1),b_{C_1}(c_1),\ldots,b_{C_r}(c_r))$; thus
	$C_\bullet=C_1\times_XC_2\times_X\cdots\times_XC_r$, each fibre product
	being taken over $b_{C_j}$ and $a_{C_{j+1}}$.  For $r=1$, $C_\bullet=C_1$, $j_1$ is the
	identity and $h_1=\beta_{C_1}$.  For $r=2$, $j_2$ is the pair of projections
	of $C_1\times_XC_2$ and
	$h_2=(a_{C_1}\operatorname{pr}_{C_1},b_{C_1}\operatorname{pr}_{C_1},
	b_{C_2}\operatorname{pr}_{C_2})$.
	
	\emph{The matching tensor formula.}  Let $X_0$ be $X$ or a point.  For a
	morphism $f$ of smooth spaces let
	$\mathrm{tc}^{(s)}_f:\bigotimes_{j=1}^sf^\dagger L_j\to
	f^\dagger\bigl(\bigotimes_{j=1}^sL_j\bigr)$ be the iterate of the tensor
	comparison $\mathrm{tc}_f$ of \eqref{eq:tensor-comparison}, with
	$\mathrm{tc}^{(1)}_f=\operatorname{id}$; on representatives it is
	$(a_1\otimes p_1)\otimes\cdots\otimes(a_s\otimes p_s)\mapsto
	a_1\cdots a_s\otimes(p_1\otimes\cdots\otimes p_s)$.  For
	$A_1\in\mathscr D_{\rm amb}(X_0\times X_1)$ and
	$A_j\in\mathscr D_{\rm amb}(X_{j-1}\times X_j)$, $2\leq j\leq r$, put
	$\mathrm{ex}_1=\operatorname{id}$ and let
	$\mathrm{ex}_r:A_1\boxtimes\cdots\boxtimes A_r\to
	\bigotimes_{j=1}^r\operatorname{pr}_j^\dagger A_j$ be the composite
	\begin{align*}
		(A_1\boxtimes\cdots\boxtimes A_{r-1})\boxtimes A_r
		&\xrightarrow{\ \mathrm{ex}_{A_1\boxtimes\cdots\boxtimes A_{r-1},A_r}\ }
		\operatorname{pr}_{<r}^\dagger(A_1\boxtimes\cdots\boxtimes A_{r-1})
		\widetilde\otimes^{\mathbf L}\operatorname{pr}_r^\dagger A_r\\
		&\xrightarrow{\ \operatorname{pr}_{<r}^\dagger\mathrm{ex}_{r-1}\otimes1\ }
		\operatorname{pr}_{<r}^\dagger\Bigl(\bigotimes_{j<r}
		\operatorname{pr}_j'^\dagger A_j\Bigr)
		\widetilde\otimes^{\mathbf L}\operatorname{pr}_r^\dagger A_r\\
		&\xrightarrow{\ (\mathrm{tc}^{(r-1)}_{\operatorname{pr}_{<r}})^{-1}\otimes1\ }
		\Bigl(\bigotimes_{j<r}\operatorname{pr}_{<r}^\dagger
		\operatorname{pr}_j'^\dagger A_j\Bigr)
		\widetilde\otimes^{\mathbf L}\operatorname{pr}_r^\dagger A_r\\
		&\xrightarrow{\ \otimes_j\pi_{\operatorname{pr}_{<r},\operatorname{pr}'_j}
			\otimes1\ }
		\bigotimes_{j=1}^r\operatorname{pr}_j^\dagger A_j,
	\end{align*}
	in which $\mathrm{ex}_{A_1\boxtimes\cdots\boxtimes A_{r-1},A_r}$ is
	\eqref{eq:exterior-comparison} and $\operatorname{pr}'_j$ are the
	projections of $(X^2)^{r-1}$.  Let $\zeta_r$ be the composite
	\begin{equation}\label{eq:matching-tensor}
		\begin{aligned}
			\zeta_r:d_r^\dagger(A_1\boxtimes\cdots\boxtimes A_r)
			&\xrightarrow{\ d_r^\dagger\mathrm{ex}_r\ }
			d_r^\dagger\Bigl(\bigotimes_{j=1}^r\operatorname{pr}_j^\dagger A_j\Bigr)
			\xrightarrow{\ (\mathrm{tc}^{(r)}_{d_r})^{-1}\ }
			\bigotimes_{j=1}^rd_r^\dagger\operatorname{pr}_j^\dagger A_j\\
			&\xrightarrow{\ \otimes_j\pi_{d_r,\operatorname{pr}_j}\ }
			\bigotimes_{j=1}^rp_{j-1,j}^\dagger A_j
			\xrightarrow{\ \mathrm{rev}\ }
			\mathop{\widetilde\bigotimes}^{\mathbf L}_{j=r,\ldots,1}
			p_{j-1,j}^\dagger A_j,
		\end{aligned}
	\end{equation}
	where $\mathrm{rev}(x_1\otimes\cdots\otimes x_r)
	=(-1)^{\sum_{i<j}|x_i||x_j|}x_r\otimes\cdots\otimes x_1$.  For $r=2$,
	the projection $\operatorname{pr}'_1$ of $(X^2)^1=X_0\times X_1$ is the
	identity, so $\mathrm{ex}_2=\mathrm{ex}_{A_1,A_2}$, and $\mathrm{rev}$ is
	the Koszul symmetry.  The closed model and its transport are
	\begin{gather}
		\mathcal P_r(A_r,\ldots,A_1)=b_{r,+}d_r^!(A_1\boxtimes\cdots\boxtimes A_r),
		\label{eq:closed-model}\\
		\begin{aligned}
			\mathrm{tm}_r:\mathcal P_r(A_r,\ldots,A_1)[c_r]
			&\xrightarrow{\ \sigma_{b_r}^{-1}\ }
			b_{r,+}d_r^\dagger(A_1\boxtimes\cdots\boxtimes A_r)\\
			&\xrightarrow{\ b_{r,+}\zeta_r\ }
			b_{r,+}\Bigl(\mathop{\widetilde\bigotimes}^{\mathbf L}_{j=r,\ldots,1}
			p_{j-1,j}^\dagger A_j\Bigr),
		\end{aligned}
		\label{eq:simultaneous-model-transport}
	\end{gather}
	with $d_r^\dagger=d_r^![c_r]$ and $\sigma_{b_r}$ the shift isomorphism
	\eqref{eq:direct-shift}; thus $\mathrm{tm}_1=\operatorname{id}$.  For $r=2$ and
	$X_0=X$, the target of $\mathrm{tm}_2$ is $A_2\star A_1$ by
	\eqref{eq:analytic-convolution}.
	
	The matching diagonals allow us to pass from a product
	of independent correspondences to their composite.
	We first examine the exterior product of their kernels
	and then the geometry of the fibre product obtained by
	imposing the matching conditions. For galleries, the
	latter construction amounts to concatenating the
	corresponding words.
	
	\begin{lemma}[Products and composites of correspondences]
		\label{lem:correspondence-products}
		Let $X$, $X_0$ and $r$ be as in the paragraph
		\emph{Matching diagonals}, and let $C_1,\ldots,C_r$
		be smooth correspondences as in the paragraph
		\emph{Products and composites of correspondences}.
		In (ii), (iii) and (v) we take $X_0=X$, whereas
		in (iv) we allow either $X_0=X$ or $X_0=\mathrm{pt}$.
	
		\begin{enumerate}
			\item[(i)] For projective morphisms
			$f_a:Y_a\to T_a$ of smooth spaces,
			$a=1,\ldots,k$, we have
			\[
				\mathcal O_{Y_1}\boxtimes\cdots\boxtimes
				\mathcal O_{Y_k}
				\in\Czero(Y_1\times\cdots\times Y_k),
			\]
			and the maps $\xi_{Y_1,\ldots,Y_k}$ and
			$K_{f_1,\ldots,f_k}
			(\mathcal O_{Y_1},\ldots,\mathcal O_{Y_k})$
			are isomorphisms.
	
			\item[(ii)] The space $C$ is smooth,
			$F$ is projective, $\mathcal O_C\in\Czero(C)$,
			and $\kappa_r$ is an isomorphism.
	
			\item[(iii)] The map $j_r$ is a closed
			immersion of codimension $c_r$,
			$h_r$ is projective, and $C_\bullet$
			is smooth of dimension $n+d_{C_\bullet}$.
			Moreover,
			\[
				X\xleftarrow{a_{C_\bullet}}
				C_\bullet\xrightarrow{b_{C_\bullet}}X
			\]
			is a smooth correspondence as in
			Definition~\ref{def:analytic-convolution},
			with $a_{C_\bullet}$ of relative dimension
			$d_{C_\bullet}$, and hence
			\[
				Q_{C_\bullet}
				=(\beta_{C_\bullet,+}\mathcal O_{C_\bullet})
				[d_{C_\bullet}].
			\]
	
			\item[(iv)] The maps $\zeta_r$ and
			$\mathrm{tm}_r$ are isomorphisms, natural
			in $A_1,\ldots,A_r$.
	
			\item[(v)] Let $X$ be the flag variety of
			Section~\ref{subsec:flag-galleries}, and let
			$\mathbf s_\bullet=(\mathbf s_1,\ldots,\mathbf s_r)$
			be words, possibly empty, with concatenation
			$\mathbf s=\mathbf s_1\cdots\mathbf s_r$.
			For $C_j=E_{\mathbf s_j}$ with its endpoint
			maps, we have a smooth correspondence as
			above with $d_{C_j}=\ell(\mathbf s_j)$ and
			$Q_{C_j}=Q_{\mathbf s_j}$.
			Concatenation of galleries induces an
			isomorphism
			\[
				\varphi_{\mathbf s_\bullet}:
				C_\bullet\xrightarrow{\sim}E_{\mathbf s},
				\qquad
				\beta_{\mathbf s}\varphi_{\mathbf s_\bullet}
				=\beta_{C_\bullet},
			\]
			which identifies $Q_{C_\bullet}$ with
			$Q_{\mathbf s}$.
		\end{enumerate}
	\end{lemma}
	
	\begin{proof}
		\emph{(i).}
		We proceed by induction on the number of factors,
		putting
		\[
			Y_{<k}=\prod_{a<k}Y_a,\qquad
			A_{<k}=\mathcal O_{Y_1}\boxtimes\cdots
			\boxtimes\mathcal O_{Y_{k-1}}.
		\]
		By the induction hypothesis and
		Lemma~\ref{lem:exterior-toolkit}(ii), the composite
		\[
			A_{<k}\boxtimes\mathcal O_{Y_k}
			\xrightarrow{\ \xi_{Y_1,\ldots,Y_{k-1}}\boxtimes1\ }
			\mathcal O_{Y_{<k}}\boxtimes\mathcal O_{Y_k}
			\xrightarrow{\ \xi_{Y_{<k},Y_k}\ }
			\mathcal O_{Y_{<k}\times Y_k}
		\]
		is an isomorphism. Since the trivial connection
		on a smooth space is $0$-holonomic by
		\cite[Proposition~4.3]{BodeHolonomic}, we obtain
		at each step
		\[
			A_{<k}\in\Czero(Y_{<k}),\qquad
			A_{<k}\boxtimes\mathcal O_{Y_k}
			\in\Czero(Y_{<k}\times Y_k).
		\]
	
		Write $f_{<k}=\prod_{a<k}f_a$. The factorization
		\[
			f_{<k}\times f_k
			=(f_{<k}\times\operatorname{id})
			(\operatorname{id}\times f_k)
		\]
		expresses the product as a composite of
		projective morphisms, since projectivity is
		preserved by base change and composition.
		For the latter property we use the Segre embedding
		$\mathbb P^N\times\mathbb P^M
		\hookrightarrow\mathbb P^{NM+N+M}$.
		We may thus apply
		Lemma~\ref{lem:closed-exchange-pasting}(v)
		to the pair $(A_{<k},\mathcal O_{Y_k})$.
		The resulting isomorphism
		$K_{f_{<k},f_k}(A_{<k},\mathcal O_{Y_k})$,
		composed with the exterior product of the
		comparison for the first $k-1$ factors and
		the identity, is precisely
		$K_{f_1,\ldots,f_k}
		(\mathcal O_{Y_1},\ldots,\mathcal O_{Y_k})$.
	
		\emph{(ii).}
		We apply (i) to $Y_j=C_j$ and
		$f_j=\beta_{C_j}$, which is projective by the
		factorization following
		Definition~\ref{def:analytic-convolution}.
		The product $C$ of smooth spaces is smooth. As in the proof
		of (i), the product $F$ of the projective morphisms
		$\beta_{C_j}$ is projective. By (i), $\xi_{C_1,\ldots,C_r}$
		identifies $\mathcal O_C$ with an object of $\Czero(C)$, so
		$\mathcal O_C\in\Czero(C)$.
		In the construction of $\kappa_r$ in
		\eqref{eq:product-comparison}, we collect the
		shifts by \eqref{eq:iterated-suspension} and
		apply the two comparisons of (i), obtaining
		\[
			Q_{C_1}\boxtimes\cdots\boxtimes Q_{C_r}
			\xrightarrow{\ \sim\ }
			(F_+\mathcal O_C)[d_{C_\bullet}].
		\]
		Each of the maps entering this composite is
		an isomorphism, and hence so is $\kappa_r$.
	
		\emph{(iii).}
		To determine the geometry of $C_\bullet$,
		we form the fibre product one correspondence
		at a time. Starting with
		$C_{\bullet\leq1}=C_1$, we have, for $k\geq2$,
		the Cartesian square
		\[
			\begin{tikzcd}[column sep=6em]
				C_{\bullet\leq k}
				\arrow[r]\arrow[d]&
				C_k\arrow[d,"a_{C_k}"]\\
				C_{\bullet\leq k-1}
				\arrow[r,"b_{C_{k-1}}
				\operatorname{pr}_{C_{k-1}}"']&
				X.
			\end{tikzcd}
		\]
		The left vertical arrow is smooth of relative
		dimension $d_{C_k}$, being a base change of
		$a_{C_k}$. Composing these projections with
		$a_{C_1}$, we obtain the smooth morphism
		$a_{C_\bullet}$ of relative dimension
		\[
			d_{C_\bullet}=\sum_{k=1}^r d_{C_k},
			\qquad
			\dim C_\bullet=n+d_{C_\bullet}.
		\]
		Since $X$ is smooth and $a_{C_\bullet}$ is smooth, $C_\bullet$ is
		smooth.
		As $j_r$ is obtained by base change from
		the closed immersion $d_r$, its codimension
		is given by
		\begin{align*}
			\dim C-\dim C_\bullet
			&=\sum_{j=1}^r(n+d_{C_j})
			  -(n+d_{C_\bullet})\\
			&=(r-1)n=c_r.
		\end{align*}
		Here we use the convention that the empty
		space is smooth of every dimension and its
		inclusion has every codimension; if
		$C_\bullet$ is empty, all complexes on it
		are zero.
	
		Similarly, $h_r$ is projective as a base
		change of $F$. The endpoint maps satisfy
		\[
			\beta_{C_\bullet}=b_rh_r,\qquad
			b_{C_\bullet}=p_rh_r.
		\]
		Since $b_r$ and $p_r$ are projective, so are
		these composites. Thus $C_\bullet$, together
		with its endpoint maps, is a smooth
		correspondence in the sense of
		Definition~\ref{def:analytic-convolution},
		with the asserted kernel.
	
		\emph{(iv).}
		Let us follow the factor $A_j$ through
		\eqref{eq:matching-tensor}. The exterior
		comparison places it on $(X^2)^r$ by means
		of $\operatorname{pr}_j^\dagger$, and the
		inverse tensor comparison for $d_r^\dagger$
		allows us to identify its pullback through
		the isomorphism
		\[
			d_r^\dagger\operatorname{pr}_j^\dagger A_j
			\xrightarrow{\ \pi_{d_r,\operatorname{pr}_j}\ }
			(\operatorname{pr}_jd_r)^\dagger A_j
			=p_{j-1,j}^\dagger A_j.
		\]
		By Lemmas~\ref{lem:analytic-coefficients}
		and~\ref{lem:exterior-toolkit}(i),(ii),
		the maps entering $\mathrm{ex}_r$ and
		$\mathrm{tc}^{(r)}_{d_r}$ are natural
		isomorphisms. Reversing the order of the
		factors then introduces the Koszul sign
		\[
			(-1)^{\sum_{i<j}|x_i||x_j|},
		\]
		since each pair is interchanged exactly once.
		This gives the natural isomorphism $\zeta_r$
		for either choice of $X_0$.
	
		To obtain $\mathrm{tm}_r$, we use
		$d_r^\dagger=d_r^![c_r]$ and move the shift
		inside the direct image:
		\[
			\mathcal P_r(A_r,\ldots,A_1)[c_r]
			\xrightarrow{\ \sigma_{b_r}^{-1}\ }
			b_{r,+}d_r^\dagger
			(A_1\boxtimes\cdots\boxtimes A_r).
		\]
		Composing with $b_{r,+}\zeta_r$ gives
		precisely \eqref{eq:simultaneous-model-transport},
		and proves the assertion for $\mathrm{tm}_r$.
	
		\emph{(v).}
		By Lemma~\ref{lem:gallery-geometry}, each
		$E_{\mathbf s_j}$ with its endpoint maps is
		a smooth correspondence of relative dimension
		$\ell(\mathbf s_j)$; for the empty word this
		is the diagonal correspondence of $X$.
		Definition~\ref{def:gallery-kernels} then gives
		$Q_{E_{\mathbf s_j}}=Q_{\mathbf s_j}$.
	
		Since the spaces $E_{\mathbf s_j}$ are
		iterated fibre products of the $Z_s$, we
		obtain, by associativity of fibre products,
		the isomorphism
		\[
			\varphi_{\mathbf s_\bullet}:
			E_{\mathbf s_1}\times_X\cdots\times_X
			E_{\mathbf s_r}
			\xrightarrow{\ \sim\ }E_{\mathbf s}.
		\]
		To describe this map, put
		$\ell_j=\ell(\mathbf s_j)$,
		$m_0=0$ and $m_j=\ell_1+\cdots+\ell_j$.
		A family of galleries
		$(x^j_0,\ldots,x^j_{\ell_j})$ with matching
		endpoints $x^j_{\ell_j}=x^{j+1}_0$ determines
		the gallery $(x_0,\ldots,x_{m_r})$ by
		\[
			x_{m_{j-1}+i}=x^j_i,
			\qquad 0\leq i\leq\ell_j.
		\]
		Conversely, cutting a gallery at the indices
		$m_j$ gives the blocks
		$(x_{m_{j-1}},\ldots,x_{m_j})$.
		When $\ell_j=0$, the corresponding block
		consists of a single flag, as required for
		the empty word. These constructions are
		inverse on families and commute with change
		of the parameter space.
	
		Since concatenation preserves the first and
		last flags, we have
		\[
			\beta_{\mathbf s}\varphi_{\mathbf s_\bullet}
			=\beta_{C_\bullet},\qquad
			d_{C_\bullet}=m_r=\ell(\mathbf s).
		\]
		The induced identification over $X^2$ therefore
		respects the shifts and identifies
		\[
			Q_{C_\bullet}
			=(\beta_{C_\bullet,+}\mathcal O_{C_\bullet})
			[d_{C_\bullet}]
			\simeq
			(\beta_{\mathbf s,+}\mathcal O_{E_{\mathbf s}})
			[\ell(\mathbf s)]
			=Q_{\mathbf s}.
		\]
	\end{proof}
	
	\begin{theorem}[Composition of gallery kernels]
		\label{thm:general-gallery-comparison}
		Let $X$ be smooth projective of pure dimension $n$, let
		$X\xleftarrow{a_C}C\xrightarrow{b_C}X$ and
		$X\xleftarrow{a_D}D\xrightarrow{b_D}X$
		be smooth correspondences as in
		Definition~\ref{def:analytic-convolution}, with $a_C$ and $a_D$ of
		relative dimensions $d_C$ and $d_D$, and let
		$E=C\times_{b_C,X,a_D}D$ be their composite, with endpoint map
		$\beta_E=\beta_{C_\bullet}$, for $(C_1,C_2)=(C,D)$ in the paragraph
		\emph{Products and composites of correspondences}.  There is an isomorphism
		in $\mathscr D_{\rm amb}(X^2)$
		\begin{equation}\label{eq:general-gallery-comparison}
			\Lambda_{C,D}:Q_D\star Q_C\xrightarrow{\sim}
			(\beta_{E,+}\mathcal O_E)[d_C+d_D]=Q_E.
		\end{equation}
		Its partial side-change $\operatorname{SC}_0(\Lambda_{C,D})$ is an
		isomorphism for both endpoint actions.  When $X$ is the flag variety
		of Section~\ref{subsec:flag-galleries}, for words $\mathbf s,\mathbf t$,
		possibly empty, with concatenation $\mathbf s\mathbf t$,
		$Q_{\mathbf t}\star Q_{\mathbf s}\simeq Q_{\mathbf s\mathbf t}$.
	\end{theorem}
	\begin{proof}
		Before imposing the condition on the intermediate flag we
		have two independent pairs of flags.  Thus we start with the
		product of the two endpoint maps.  The condition that the last
		flag of $C$ agree with the first flag of $D$ will be imposed by
		change of base.  We use the notation preceding
		Lemma~\ref{lem:correspondence-products} for
		$r=2$, $X_0=X$ and $(C_1,C_2)=(C,D)$, so that
		$F=\beta_C\times\beta_D:C\times D\to X^4$, and put $j=j_2$, $h=h_2$ and
		$m=d_C+d_D$.  By
		Lemma~\ref{lem:correspondence-products}(iii), $E$ is a smooth
		correspondence as in Definition~\ref{def:analytic-convolution} with
		$a_{C_\bullet}$ of relative dimension $m$, so $Q_E$ is defined and equals
		$(\beta_{E,+}\mathcal O_E)[m]$; the square \eqref{eq:composite-square}
		reads $Fj=d_2h$, and $q_{02}h=b_2h=\beta_E$.  By
		Definition~\ref{def:analytic-pullback},
		$d_2^\dagger L=(d_2^!L)[n]$ and $j^\dagger L'=(j^!L')[n]$, since $d_2$ and
		$j$ have codimension $c_2=n$.  Let
		$\mathrm{so}_j:j^\dagger\mathcal O_{C\times D}\xrightarrow{\sim}\mathcal O_E$
		be the identification of Lemma~\ref{lem:analytic-coefficients}.  By
		\eqref{eq:analytic-convolution},
		$Q_D\star Q_C=q_{02,+}\bigl(q_{12}^\dagger Q_D
		\widetilde\otimes^{\mathbf L}_{\mathcal O_{X^3}}q_{01}^\dagger Q_C\bigr)$,
		the target of $q_{02,+}\zeta_2$ at $(A_1,A_2)=(Q_C,Q_D)$.  We define
		$\Lambda_{C,D}$ as the composite
		\begin{align*}
			Q_D\star Q_C
			&\xrightarrow{q_{02,+}\zeta_2^{-1}}
			q_{02,+}d_2^\dagger(Q_C\boxtimes Q_D)\\*
			&\xrightarrow{q_{02,+}d_2^\dagger\kappa_2}
			q_{02,+}d_2^\dagger\bigl((F_+\mathcal O_{C\times D})[m]\bigr)\\*
			&\xrightarrow{q_{02,+}\sigma^\dagger_{d_2,F_+\mathcal O_{C\times D},m}}
			q_{02,+}\bigl((d_2^!F_+\mathcal O_{C\times D})[m+n]\bigr)\\*
			&\xrightarrow{q_{02,+}(\mathsf B_{d_2,F}^{-1}[m+n])}
			q_{02,+}\bigl((h_+j^!\mathcal O_{C\times D})[m+n]\bigr)\\*
			&\xrightarrow{q_{02,+}(\sigma_{h,j^!\mathcal O_{C\times D},n}^{-1}[m])}
			q_{02,+}\bigl((h_+j^\dagger\mathcal O_{C\times D})[m]\bigr)\\*
			&\xrightarrow{q_{02,+}((h_+\mathrm{so}_j)[m])}
			q_{02,+}\bigl((h_+\mathcal O_E)[m]\bigr)\\*
			&\xrightarrow{\sigma_{q_{02},h_+\mathcal O_E,m}}
			(q_{02,+}h_+\mathcal O_E)[m]
			\xrightarrow{u_{q_{02},h}[m]}(\beta_{E,+}\mathcal O_E)[m]=Q_E.
		\end{align*}
		Here $\zeta_2$ and $\kappa_2$ are \eqref{eq:matching-tensor} and
		\eqref{eq:product-comparison}, isomorphisms by
		Lemma~\ref{lem:correspondence-products}(iv) and~(ii).  The maps
		$\sigma^\dagger_{d_2,L,m}$, for $L=F_+\mathcal O_{C\times D}$, and
		$\sigma_{f,L,k}$ are the shift isomorphisms \eqref{eq:inverse-shift} and
		\eqref{eq:direct-shift}, and $(d_2^\dagger L)[m]=(d_2^!L)[m+n]$.  In the
		fifth arrow, $(h_+j^!\mathcal O_{C\times D})[m+n]
		=\bigl((h_+j^!\mathcal O_{C\times D})[n]\bigr)[m]$ and
		$h_+\bigl((j^!\mathcal O_{C\times D})[n]\bigr)
		=h_+j^\dagger\mathcal O_{C\times D}$.
		
		The map $\mathsf B_{d_2,F}:h_+j^!\mathcal O_{C\times D}\to
		d_2^!F_+\mathcal O_{C\times D}$ is the exchange map
		\eqref{eq:closed-exchange-mate} of
		Lemma~\ref{lem:closed-exchange-pasting} for the Cartesian square
		\eqref{eq:composite-square}, with $(i,i',F_S)=(d_2,j,h)$.  It is an
		isomorphism by Lemma~\ref{lem:closed-exchange-pasting}(ii): $d_2$ is a
		closed immersion, $F$ is projective, the four spaces are smooth, and
		$\mathcal O_{C\times D}$ is bounded $0$-holonomic, by
		Lemma~\ref{lem:correspondence-products}(ii) and~(iii).  The arrow
		$u_{q_{02},h}$ is direct-image composition along $q_{02}h=\beta_E$; it
		is an isomorphism by \cite[Lemma~7.8]{BodeSixOps}, because $q_{02}$ is
		smooth.  Every arrow of the composite is an isomorphism in
		$\mathscr D_{\rm amb}(X^2)$, so $\Lambda_{C,D}$ is an isomorphism, and
		Lemma~\ref{lem:partial-sidechange} makes
		$\operatorname{SC}_0(\Lambda_{C,D})$ an isomorphism for both endpoint
		actions.
		
		Finally let $X$ be the flag variety and let $\mathbf s,\mathbf t$ be
		words, possibly empty.  By Lemma~\ref{lem:correspondence-products}(v)
		for $\mathbf s_\bullet=(\mathbf s,\mathbf t)$, the galleries
		$C=E_{\mathbf s}$ and $D=E_{\mathbf t}$, with their endpoint maps, are
		smooth correspondences as above with $Q_C=Q_{\mathbf s}$ and
		$Q_D=Q_{\mathbf t}$, and $\varphi_{(\mathbf s,\mathbf t)}$ identifies $Q_E$
		with $Q_{\mathbf s\mathbf t}$.  Then
		\eqref{eq:general-gallery-comparison} gives
		$Q_{\mathbf t}\star Q_{\mathbf s}\simeq Q_{\mathbf s\mathbf t}$.
	\end{proof}
	
	\subsection{Associativity of convolution and the action on coefficients}
	\label{subsec:coherent-kernel-category}
	
	Let us consider three kernels $A_1,A_2,A_3$ on $X^2$.  In computing
	$(A_3\star A_2)\star A_1$ and $A_3\star(A_2\star A_1)$ we eliminate
	the two intermediate flags in opposite orders.  We can also
	eliminate both flags at once by taking the direct image from $X^4$
	to the product of its first and last factors.  We will compare
	each of the two products with this third expression.
	
	For the pentagon we will need the same comparison for four
	kernels.  It is convenient to make the construction for an
	arbitrary number of factors, allowing the first to be a coefficient.
	Let us first check that the exterior products which occur in the
	construction are $0$-holonomic, including the case of an arbitrary
	$M\in\Czero(X)$.
	
	\begin{lemma}[Exterior products of geometric kernels and coefficients]
		\label{lem:geometric-exterior-admissibility}
		Let $X$ be the flag variety of Section~\ref{subsec:flag-galleries}, let
		$\mathscr H_{\rm geom}$ be the thick subcategory of
		Definition~\ref{def:gallery-kernels}, and let $r\geq1$.
		\begin{enumerate}
			\item[(i)] For $A_1,\ldots,A_r\in\mathscr H_{\rm geom}$ and
			$M\in\Czero(X)$,
			\[
			A_1\boxtimes\cdots\boxtimes A_r\in\Czero(X^{2r}),
			\qquad
			A_1\boxtimes\cdots\boxtimes A_r\boxtimes M\in\Czero(X^{2r+1}).
			\]
			\item[(ii)] For smooth spaces $Y_1,\ldots,Y_m$, the exterior product
			\[
			\mathscr D_{\rm amb}(Y_1)\times\cdots\times\mathscr D_{\rm amb}(Y_m)
			\longrightarrow\mathscr D_{\rm amb}(Y_1\times\cdots\times Y_m)
			\]
			is exact in each variable and preserves direct summands in each
			variable.
			\item[(iii)] Let $\Psi$ be a functor of $r$ variables from
			$\mathscr D_{\rm amb}(X^2)$ to a triangulated category $\mathscr D$,
			exact in each variable, and let $\mathscr T\subset\mathscr D$ be a thick
			subcategory.  If $\Psi(A_1,\ldots,A_r)\in\mathscr T$ whenever each $A_j$
			is a generator $Q_{\mathbf s_j}$ of Definition~\ref{def:gallery-kernels},
			then $\Psi(A_1,\ldots,A_r)\in\mathscr T$ for all
			$A_1,\ldots,A_r\in\mathscr H_{\rm geom}$.
		\end{enumerate}
	\end{lemma}
	\begin{proof}
		To prove (i) we will reduce each kernel in turn to a gallery
		kernel, keeping the coefficient fixed when one is present.  Let us justify this reduction before
		computing the exterior product of the generators.  Recall from
		Section~\ref{subsec:coefficient-categories} that $\Czero$ is a thick
		triangulated subcategory of $\mathscr D_{\rm amb}$.
		
		\emph{(ii).} By Lemma~\ref{lem:derived-completed-tensor-products}, applied repeatedly,
		the exterior product is exact in each variable and hence
		preserves direct summands.
		
		\emph{(iii).}  For $0\leq k\leq r$ let $(T_k)$ be the assertion that
		$\Psi(A_1,\ldots,A_r)\in\mathscr T$ whenever
		$A_1,\ldots,A_k\in\mathscr H_{\rm geom}$ and $A_{k+1},\ldots,A_r$ are
		generators.  The hypothesis is $(T_0)$.  Assume $(T_{k-1})$, and fix
		$A_j\in\mathscr H_{\rm geom}$ for $j<k$ and generators $A_j$ for $j>k$.
		As a functor of $A_k$, $\Psi$ is exact, hence additive, so it preserves
		shifts, triangles and direct summands.  Since $\mathscr T$ is thick, the
		objects $A_k$ with $\Psi(A_1,\ldots,A_r)\in\mathscr T$ form a thick
		subcategory of $\mathscr D_{\rm amb}(X^2)$.  By $(T_{k-1})$ it contains
		the generators, hence $\mathscr H_{\rm geom}$.  This proves $(T_k)$, and
		$(T_r)$ is (iii).
		
		\emph{(i) for generators.}  Let each $A_j$ be a generator $Q_{\mathbf s_j}$ of
		Definition~\ref{def:gallery-kernels}.  By
		Lemma~\ref{lem:correspondence-products}(v), $C_j=E_{\mathbf s_j}$ with its
		endpoint maps is a smooth correspondence as in
		Definition~\ref{def:analytic-convolution}, with $d_{C_j}=\ell(\mathbf s_j)$
		and $A_j=Q_{C_j}$; the empty word gives $C_j=X$, $\beta_{C_j}=\Delta$ and
		$d_{C_j}=0$.  Let $C$, $F$ and $\kappa_r$ be as in the paragraph
		\emph{Products and composites of correspondences} for $C_1,\ldots,C_r$, and
		put $d=d_{C_\bullet}$.  By
		Lemma~\ref{lem:correspondence-products}(ii),
		$\kappa_r:A_1\boxtimes\cdots\boxtimes A_r\to(F_+\mathcal O_C)[d]$ is an
		isomorphism, $F$ is projective and $\mathcal O_C\in\Czero(C)$.  Hence
		$F_+\mathcal O_C$ is $0$-holonomic \cite[Proposition~4.11]{BodeHolonomic} and
		bounded by Lemma~\ref{lem:bounded-diagrams}; so the target of $\kappa_r$,
		and with it $A_1\boxtimes\cdots\boxtimes A_r$, lies in $\Czero(X^{2r})$.
		
		For $M\in\Czero(X)$ we have the isomorphisms
		\begin{align*}
			A_1\boxtimes\cdots\boxtimes A_r\boxtimes M
			&\xrightarrow{\ \kappa_r\boxtimes\operatorname{id}_M\ }
			\bigl((F_+\mathcal O_C)[d]\bigr)\boxtimes M
			\xrightarrow{\ \mathrm{su}_{d,0}\ }
			\bigl((F_+\mathcal O_C)\boxtimes M\bigr)[d]\\
			&\xrightarrow{\ K_{F,\operatorname{id}_X}(\mathcal O_C,M)[d]\ }
			\bigl((F\times\operatorname{id}_X)_+
			(\mathcal O_C\boxtimes M)\bigr)[d]\\
			&\xrightarrow{\ (F\times\operatorname{id}_X)_+\upsilon_M[d]\ }
			\bigl((F\times\operatorname{id}_X)_+
			\operatorname{pr}_X^\dagger M\bigr)[d].
		\end{align*}
		The suspension identification $\mathrm{su}_{d,0}$ has sign $+1$, since $M$ is not
		shifted.  The comparison $K_{F,\operatorname{id}_X}(\mathcal O_C,M)$, which is $\kappa_F(\mathcal O_C,M)$ of \eqref{eq:exterior-direct-first} by Lemma~\ref{lem:closed-exchange-pasting}(v),
		is an isomorphism by Lemma~\ref{lem:exterior-toolkit}(iii), because $F$ is projective and $\mathcal O_C$, $M$ are
		bounded $\mathcal C$-complexes;
		$\upsilon_M:\mathcal O_C\boxtimes M\to\operatorname{pr}_X^\dagger M$
		is \eqref{eq:exterior-unit} for $Y=C$ and $Z=X$, with
		$\operatorname{pr}_X:C\times X\to X$.  The complex
		$\operatorname{pr}_X^\dagger M$ lies in $\Czero(C\times X)$ by
		\cite[Corollary~4.9]{BodeHolonomic} and
		Lemma~\ref{lem:bounded-diagrams}, and $F\times\operatorname{id}_X$, a
		base change of $F$, is projective; hence the target, and with it
		$A_1\boxtimes\cdots\boxtimes A_r\boxtimes M$, lies in
		$\Czero(X^{2r+1})$ by \cite[Proposition~4.11]{BodeHolonomic} and
		Lemma~\ref{lem:bounded-diagrams}.
		
		\emph{(i) in general.}  Fix $M$.  By (ii), the functors
		$(A_1,\ldots,A_r)\mapsto A_1\boxtimes\cdots\boxtimes A_r$ and
		$(A_1,\ldots,A_r)\mapsto A_1\boxtimes\cdots\boxtimes A_r\boxtimes M$ are
		exact in each variable, with values in $\mathscr D_{\rm amb}(X^{2r})$ and
		$\mathscr D_{\rm amb}(X^{2r+1})$.  The case of generators and (iii), with
		$\mathscr T=\Czero(X^{2r})$ and $\Czero(X^{2r+1})$, give (i).
	\end{proof}
	
	\begin{lemma}[Convolution of consecutive blocks of kernels]
		\label{lem:simultaneous-integration}
		For $r\geq1$ and $A_1,\ldots,A_r\in\mathscr H_{\rm geom}$, indexed in
		geometric order ($A_1$ acts first), put
		\[
		\mathcal N_r(A_r,\ldots,A_1):=
		p_{0r,+}\left(
		\mathop{\widetilde\bigotimes}^{\mathbf L}_{j=r,\ldots,1;
			\mathcal O_{X^{r+1}}}p_{j-1,j}^\dagger A_j\right),
		\]
		where $p_{ij}:X^{r+1}\to X^2$ and $p_i:X^{r+1}\to X$ are the
		projections to $(x_i,x_j)$ and to $x_i$.  For every decomposition
		$\mathbf r=(r_1,\ldots,r_k)$ of $r$ into nonempty consecutive blocks
		there is a natural isomorphism
		\[
		\mathsf g_{\mathbf r}:\mathcal N_k(\mathcal N_{r_k},\ldots,\mathcal N_{r_1})
		\xrightarrow{\ \sim\ }\mathcal N_r,
		\]
		the inner functors being evaluated on the blocks.  If each block $r_a$
		is decomposed further by $\mathbf r_a=(r_{a1},\ldots,r_{ak_a})$ into $k_a$ blocks, with
		concatenation $\mathbf r_{\rm f}$ and $\mathbf k=(k_1,\ldots,k_k)$, then
		\[
		\mathsf g_{\mathbf r}\,
		\mathcal N_k(\mathsf g_{\mathbf r_k},\ldots,\mathsf g_{\mathbf r_1})
		=\mathsf g_{\mathbf r_{\rm f}}\,
		\mathsf g_{\mathbf k}(\mathcal N_{r_{kk_k}},\ldots,\mathcal N_{r_{11}}),
		\]
		and $\mathsf g_{(r)}$ and $\mathsf g_{(1,\ldots,1)}$ are identities.  For a
		parenthesized iteration $\star_P$ of $\star$ on
		$A_r,\ldots,A_1$ define the natural isomorphism
		$c_P:\star_P\to\mathcal N_r$ by $c_P=\operatorname{id}$ for $r=1$ and
		$c_P=\mathsf g_{(r_1,r_2)}(c_{P_2}\star c_{P_1})$ for
		$P=(P_2,P_1)$, where $P_1$ and $P_2$ have lengths $r_1$ and $r_2$.  The same holds, for
		$r\geq0$, with a coefficient $M\in\Czero(X)$ in the first position and
		\[
		\mathcal N_{r+1}(A_r,\ldots,A_1,M):=
		p_{r,+}\left(
		\mathop{\widetilde\bigotimes}^{\mathbf L}_{j=r,\ldots,1}
		p_{j-1,j}^\dagger A_j
		\widetilde\otimes^{\mathbf L}p_0^\dagger M\right)
		\in\Czero(X);
		\]
		in particular $\mathcal N_1(M)=M$ and $\mathcal N_2(A,M)=\Phi_A(M)$.
		The closed model $\mathcal P_r$ of \eqref{eq:closed-model} is exact in
		each variable and preserves direct summands in each variable.  For
		$X_0=X$ it takes values in $\mathscr H_{\rm geom}$ when all its arguments
		lie in $\mathscr H_{\rm geom}$, and for $X_0$ a point and $A_1=M\in\Czero(X)$ it
		takes values in $\Czero(X)$.
	\end{lemma}
	\begin{proof}
		We begin with the closed models and introduce the shifts at the
		end of the calculation.  To prove associativity we will subdivide
		each block of consecutive flags and compare the two ways of
		composing the resulting correspondences.  We read compositions
		from right to left and put $n=\dim X$.
		
		\emph{Flags.}  We treat kernels and coefficients together, with $X_0$,
		$X^{r+1}$, $(X^2)^r$, $p_{ij}$, $b_r$, $d_r$ and $c_r$ as in the paragraph
		\emph{Matching diagonals} before Lemma~\ref{lem:correspondence-products}.
		For $X_0=X$ all the $A_j$ belong to $\mathscr H_{\rm geom}$.
		For $X_0=\operatorname{pt}$ we set $A_1=M\in\Czero(X)$ and take
		$A_j\in\mathscr H_{\rm geom}$ for $2\leq j\leq r$.  Thus the first
		factor in each product of flag varieties is $X_0$.  Every block
		which omits $A_1$ begins at a copy of $X$.  In the case of a
		coefficient we renumber the list
		$(A_r,\ldots,A_1,M)$ of the statement as
		$(A_{r+1},\ldots,A_2,A_1)$, so that $M=A_1$ lives on
		$X_0\times X_1=X_1$ and the flags are $x_1,\ldots,x_{r+1}$.  We will return
		to the numbering of the statement in the paragraph \emph{The coefficient}.
		
		\emph{Boundedness.}  We write $E=A_1\boxtimes\cdots\boxtimes A_r$, with
		exterior products bracketed as in the paragraph \emph{Iterated exterior
			comparisons}; we write $u$ for the composition morphisms of
		Lemma~\ref{lem:transfer-composition} and $\mathrm{ci}$ for the closed
		composition comparisons \eqref{eq:closed-counit-transitivity}.
		
		Let $\mathscr G$ be the class of complexes isomorphic to
		$\omega(A_{j_1}\boxtimes\cdots\boxtimes A_{j_s})$, where
		$j_1,\ldots,j_s$ are distinct indices and $\omega$ is a composite of
		inverse images along closed immersions and direct images along
		projective maps of smooth spaces.  Such a product lies in $\Czero$: by
		Lemma~\ref{lem:geometric-exterior-admissibility} if all factors are
		kernels, and otherwise because it is the inverse image along a factor
		permutation (composites of \eqref{eq:exterior-swap}) of a product
		with $M$ in the last place.  By
		\cite[Corollary~4.9 and Proposition~4.11]{BodeHolonomic} and
		Lemma~\ref{lem:bounded-diagrams}, $\mathscr G\subset\Czero$.  The
		exterior product of two members of $\mathscr G$ built on disjoint sets
		of indices $I,I'$ lies in $\mathscr G$: by induction on the number of
		operations,
		$\omega(A_I)\boxtimes\omega'(A_{I'})\simeq(\omega\times\omega')
		(A_I\boxtimes A_{I'})$, where $\omega\times\omega'$ applies each
		operation to its own factor, through the comparisons
		$K_{f,\operatorname{id}}$ and $K_{\operatorname{id},g}$, invertible on
		$\Czero$ by Lemma~\ref{lem:closed-exchange-pasting}(v), and the isomorphisms
		$(c\times c')^!(Y\boxtimes Y')\simeq c^!Y\boxtimes c'^!Y'$, with $c$ or
		$c'$ an identity, of \cite[Proposition~3.11]{BodeHolonomic}.  From the
		paragraph \emph{Two comparisons} on, every complex to which we apply
		$K$, $\mathrm{ce}$, $\mathsf B$, $\mathrm{ci}$ or $u$ is obtained from $E$, or from an
		exterior product of complexes built on disjoint blocks, by inverse images
		along the closed immersions $d_\bullet$, $e_\bullet$, $g_\bullet$ and direct
		images along the projective maps $b_\bullet$, $q_\bullet$, $F_\bullet$ of the
		paragraph \emph{Substitution for the closed models}.  Concretely, the
		comparisons are evaluated at $E$, at the block products $E_a$ and
		$E_{aj}$, at the complexes $\widetilde\Psi_a$, $D$ and
		$F_{\mathbf r_{\rm f},+}W$ of Steps~3 and~4, and at their images under
		$d_\bullet^!$, $e_\bullet^!$, $g_\bullet^!$, $b_{\bullet,+}$,
		$q_{\bullet,+}$ and $F_{\bullet,+}$.  The first fact puts
		each block product in $\mathscr G$, and the second keeps us in $\mathscr G$
		when we form exterior products of disjoint blocks.  So all of them lie in
		$\mathscr G$, and the hypotheses of
		Lemma~\ref{lem:closed-exchange-pasting}, including those of its part (v),
		hold throughout.
		
		\emph{The closed models.}  Put
		$\widehat{\mathcal N}_r=\mathcal P_r[c_r]$, with $\mathcal P_r$ of
		\eqref{eq:closed-model}.  The functor $\mathcal P_r$ is exact in each variable and preserves
		direct summands, since $b_{r,+}$ and $d_r^!$ are exact and the exterior
		product is exact in each variable
		(Lemma~\ref{lem:geometric-exterior-admissibility}(ii)).  It lies in
		$\mathscr G$, and for $X_0=X$ it takes values in $\mathscr H_{\rm geom}$.
		For gallery generators $A_j=Q_{\mathbf s_j}$, let $C_j=E_{\mathbf s_j}$, let
		$C$, $F$, $\kappa_r$, $C_\bullet$, $j_r$ and $h_r$ be as in the paragraph
		\emph{Products and composites of correspondences} for $C_1,\ldots,C_r$, and
		let $\mathbf s_\bullet=(\mathbf s_1,\ldots,\mathbf s_r)$ and
		$\mathbf s=\mathbf s_1\cdots\mathbf s_r$, of length $\ell(\mathbf s)=d_{C_\bullet}$, so
		that $\kappa_r$ has target $(F_+\mathcal O_C)[\ell(\mathbf s)]$.  By
		Lemma~\ref{lem:correspondence-products}(iii) and~(v), $j_r$ has codimension
		$c_r$, $h_r$ is projective, $\beta_\bullet=b_rh_r$, and
		$Q_{C_\bullet}=(\beta_{\bullet,+}\mathcal O_{C_\bullet})[\ell(\mathbf s)]
		\simeq Q_{\mathbf s}$.  The composite
		\begin{equation}\label{eq:closed-model-generators}
			\begin{aligned}
				\mu_{\mathbf s_\bullet}:\mathcal P_r(A_r,\ldots,A_1)
				&\xrightarrow{\ b_{r,+}d_r^!\kappa_r\ }
				b_{r,+}d_r^!\bigl((F_+\mathcal O_C)[\ell(\mathbf s)]\bigr)\\
				&\xrightarrow{\ \sigma_{b_r}\,b_{r,+}\sigma^!_{d_r}\ }
				(b_{r,+}d_r^!F_+\mathcal O_C)[\ell(\mathbf s)]\\
				&\xrightarrow{\ b_{r,+}\mathsf B_{d_r,F}(\mathcal O_C)^{-1}[\ell(\mathbf s)]\ }
				(b_{r,+}h_{r,+}j_r^!\mathcal O_C)[\ell(\mathbf s)]\\
				&\xrightarrow{\ (\sigma_{b_r}\,b_{r,+}\sigma_{h_r}\,b_{r,+}h_{r,+}
					\mathrm{so}_{j_r}[-c_r])[\ell(\mathbf s)]\ }
				(b_{r,+}h_{r,+}\mathcal O_{C_\bullet})[\ell(\mathbf s)-c_r]\\
				&\xrightarrow{\ u_{b_r,h_r}[\ell(\mathbf s)-c_r]\ }
				Q_{C_\bullet}[-c_r]
			\end{aligned}
		\end{equation}
		is an isomorphism.  Here $\sigma_f$ and
		$\sigma^!_{d_r}=\sigma^\dagger_{d_r}[-c_r]$ are the shift isomorphisms
		\eqref{eq:direct-shift} and \eqref{eq:inverse-shift};
		$\mathrm{so}_{j_r}:j_r^!\mathcal O_C[c_r]=j_r^\dagger\mathcal O_C\simeq
		\mathcal O_{C_\bullet}$ is the identification of
		Lemma~\ref{lem:analytic-coefficients}.  The exchange
		$\mathsf B_{d_r,F}(\mathcal O_C)$ is invertible by
		Lemma~\ref{lem:closed-exchange-pasting}(ii), as $\mathcal O_C\in\Czero(C)$
		(Lemma~\ref{lem:correspondence-products}(ii)), and
		$u_{b_r,h_r}$ by Lemma~\ref{lem:managable}(ii), its inner map $h_r$ being
		projective and $\mathcal O_{C_\bullet}$ a bounded
		$\mathcal C$-complex.  Lemma~\ref{lem:geometric-exterior-admissibility}(iii),
		for $\Psi=\mathcal P_r$ with $X_0=X$ and $\mathscr T=\mathscr H_{\rm geom}$,
		extends membership to all $A_j\in\mathscr H_{\rm geom}$.  With
		$\mathscr G\subset\Czero$, this proves the assertions on $\mathcal P_r$
		in the statement.
		
		\emph{The tensor formula.}  By Lemma~\ref{lem:correspondence-products}(iv),
		the transport $\mathrm{tm}_r$ of \eqref{eq:simultaneous-model-transport} is a
		natural isomorphism $\widehat{\mathcal N}_r(A_r,\ldots,A_1)\to
		\mathcal N_r(A_r,\ldots,A_1)$ with $\mathrm{tm}_1=\operatorname{id}$, where
		$\mathcal N_r$ is given by the formula of the statement with $p_{0r}=b_r$;
		for $X_0=X$, $\mathcal N_2(A_2,A_1)=A_2\star A_1$.
		
		\emph{Two comparisons.}  When we group the flags into blocks,
		we first have an exterior product of direct images, one for
		each block.  We have to write it as a single direct image and
		then impose the incidences between successive blocks.  Let us
		describe the change of base needed for the latter operation
		first.  A \emph{square datum} $\mathfrak S$ is a
		Cartesian square as in Lemma~\ref{lem:closed-exchange-pasting}(ii),
		with $i:S\hookrightarrow Y$, $F:V\to Y$, $i':V_S\hookrightarrow V$ and
		$F_S:V_S\to S$, together with a projective map $b:S\to T$ and a closed
		immersion $g:V\hookrightarrow Z$; we write it as the tuple
		$(i,F,i',F_S,b,g)$.  For $N\in\Czero(Z)$ we define the natural isomorphism
		$\Sigma_{\mathfrak S}(N)$ as the composite
		\begin{align*}
			&b_+i^!F_+g^!N \\
			&\quad \xrightarrow{\ b_+\mathsf B_{i,F}(g^!N)^{-1}\ }
			b_+F_{S,+}i'^!g^!N \\
			&\quad \xrightarrow{\ b_+F_{S,+}\mathrm{ci}_{i',g}(N)\ }
			b_+F_{S,+}(gi')^!N \\
			&\quad \xrightarrow{\ u_{b,F_S}\ }(bF_S)_+(gi')^!N.
		\end{align*}
		Products of square data, formed factorwise, are square data: the
		product square is Cartesian with projective vertical map by
		Lemma~\ref{lem:closed-exchange-pasting}(iv), and products of projective maps
		and of closed immersions are projective and closed.  Second, for
		projective maps $f_a:S_a\to T_a$ and closed immersions
		$i_a:S_a\hookrightarrow U_a$, $a=1,\ldots,k$, take $N_a\in\Czero(U_a)$
		such that the exterior products used in the following comparisons
		and their intermediate stages are bounded $0$-holonomic complexes.
		Put
		\begin{gather*}
			\Xi_{f,i}(N_1,\ldots,N_k):=
			\Bigl(\prod_af_a\Bigr)_+\mathrm{ce}_i(N_1,\ldots,N_k)\,
			K_f(i_1^!N_1,\ldots,i_k^!N_k),\\
			\Xi_{f,i}(N_1,\ldots,N_k):
			\mathop{\boxtimes}_af_{a,+}i_a^!N_a\longrightarrow
			\Bigl(\prod_af_a\Bigr)_+\Bigl(\prod_ai_a\Bigr)^!
			(N_1\boxtimes\cdots\boxtimes N_k),
		\end{gather*}
		where $K_f=K_{f_1,\ldots,f_k}$ is the iterated comparison
		\eqref{eq:iterated-exterior-direct} and $\mathrm{ce}_i$ the one built
		from $\mathrm{ce}$ of Lemma~\ref{lem:closed-exchange-pasting};
		$\Xi_{f,i}$ is the identity for $k=1$.  Since iterated comparisons
		are bracketed from the left, naturality of $K$ gives, for $k\geq2$,
		\begin{equation}\label{eq:theta-recursion}
			\begin{aligned}
				\Xi_{f,i}(N_1,\ldots,N_k)&=
				\Xi_{(f_{<k},f_k),(i_{<k},i_k)}
				(N_1\boxtimes\cdots\boxtimes N_{k-1},N_k)\,\\
				&\quad{}\circ \bigl(\Xi_{(f_a)_{a<k},(i_a)_{a<k}}(N_1,\ldots,N_{k-1})
				\boxtimes\operatorname{id}\bigr),
			\end{aligned}
		\end{equation}
		with $f_{<k}=\prod_{a<k}f_a$ and $i_{<k}=\prod_{a<k}i_a$.
		
		\emph{Substitution for the closed models.}  Let us keep track of
		the flags which occur twice when we cut a gallery into blocks.
		Fix $\mathbf r=(r_1,\ldots,r_k)$ and put $s_0=0$ and
		$s_a=r_1+\cdots+r_a$.  Let
		$E_a=A_{s_{a-1}+1}\boxtimes\cdots\boxtimes A_{s_a}$, so that
		$E=E_1\boxtimes\cdots\boxtimes E_k$.  Let $V_{\mathbf r}=\prod_a
		X^{r_a+1}$, the factors of block $a$ being those of the flags
		$s_{a-1},\ldots,s_a$, and
		\begin{gather*}
			e_{\mathbf r}:X^{r+1}\hookrightarrow V_{\mathbf r},\quad
			\mathbf x\mapsto\bigl((x_{s_{a-1}},\ldots,x_{s_a})\bigr)_a,
			\\
			q_{\mathbf r}:X^{r+1}\to X^{k+1},\quad
			\mathbf x\mapsto(x_{s_0},\ldots,x_{s_k}),\\
			F_{\mathbf r}=\prod_a b_{r_a}:V_{\mathbf r}\to(X^2)^k, \\
			g_{\mathbf r}=\prod_a d_{r_a}:V_{\mathbf r}\hookrightarrow(X^2)^r.
		\end{gather*}
		If we first cut the gallery and then record all consecutive
		pairs, we obtain $g_{\mathbf r}e_{\mathbf r}=d_r$.  Keeping
		only the endpoints gives $b_kq_{\mathbf r}=b_r$.  Recording
		the endpoints of each block instead gives
		$F_{\mathbf r}e_{\mathbf r}=d_kq_{\mathbf r}$.  The projection
		$q_{\mathbf r}$ is projective since the omitted factors are
		projective.
		
		Let us verify that the last square is Cartesian.  On points
		with values in any rigid space, a pair $(z,y)\in V_{\mathbf r}\times X^{k+1}$ with
		$F_{\mathbf r}(z)=d_k(y)$ has blocks $z^{(a)}$ with first point
		$y_{a-1}$ and last point $y_a$, so consecutive blocks share their
		endpoints, and $e_{\mathbf r}$, $q_{\mathbf r}$ identify such pairs with
		$X^{r+1}$.  This gives the square datum
		$\mathfrak S_{\mathbf r}=(d_k,F_{\mathbf r},e_{\mathbf r},q_{\mathbf r},
		b_k,g_{\mathbf r})$.  Write $\Sigma_{\mathbf r}=\Sigma_{\mathfrak
			S_{\mathbf r}}$, $K_{\mathbf r}=K_{(b_{r_a})}$,
		$\mathrm{ce}_{\mathbf r}=\mathrm{ce}_{(d_{r_a})}$ and
		$\Xi_{\mathbf r}=\Xi_{(b_{r_a}),(d_{r_a})}$.  The
		natural isomorphism
		\begin{align*}
			&\mathsf g^0_{\mathbf r}:=\Sigma_{\mathbf r}(E)\, \\
			&\quad b_{k,+}d_k^!\Xi_{\mathbf r}(E_1,\ldots,E_k): \\
			&\quad \mathcal P_k(\mathcal P_{r_k},\ldots,\mathcal P_{r_1}) \\
			&\quad =b_{k,+}d_k^!\Bigl(\mathop{\boxtimes}_a b_{r_a,+}d_{r_a}^!E_a\Bigr) \\
			&\quad \longrightarrow b_{r,+}d_r^!E=\mathcal P_r
		\end{align*}
		is defined.
		
		\emph{Associativity.}  Subdivide block $a$ into $k_a$ nonempty blocks of
		lengths $r_{a1},\ldots,r_{ak_a}$.  Let
		$\mathbf r_a=(r_{a1},\ldots,r_{ak_a})$, $\mathbf k=(k_1,\ldots,k_k)$,
		$m=\sum_ak_a$, and let $\mathbf r_{\rm f}$ be the concatenation of the
		$\mathbf r_a$.  Write $E_{aj}$ for the products of the fine blocks and
		$\Psi_{aj}=\mathcal P_{r_{aj}}$ evaluated on them.  We prove
		\begin{equation}\label{eq:closed-substitution-associativity}
			\mathsf g^0_{\mathbf r}\,
			\mathcal P_k(\mathsf g^0_{\mathbf r_k},\ldots,\mathsf g^0_{\mathbf r_1})
			=\mathsf g^0_{\mathbf r_{\rm f}}\,
			\mathsf g^0_{\mathbf k}(\Psi_{kk_k},\ldots,\Psi_{11}).
		\end{equation}
		The product of the $\mathfrak S_{\mathbf r_a}$ is the square datum
		\[
		\mathfrak S_\boxtimes=(g_{\mathbf k},F_{\mathbf r_{\rm f}},e_\boxtimes,
		q_\boxtimes,F_{\mathbf k},g_{\mathbf r_{\rm f}}),
		\qquad e_\boxtimes=\prod_ae_{\mathbf r_a},\quad
		q_\boxtimes=\prod_aq_{\mathbf r_a},
		\]
		with $F_{\mathbf k}q_\boxtimes=F_{\mathbf r}$ and
		$g_{\mathbf r_{\rm f}}e_\boxtimes=g_{\mathbf r}$.  Moreover
		$e_{\mathbf r_{\rm f}}=e_\boxtimes e_{\mathbf r}$,
		$q_{\mathbf r}=q_{\mathbf k}q_{\mathbf r_{\rm f}}$, $d_m=g_{\mathbf
			k}e_{\mathbf k}$ and $b_m=b_kq_{\mathbf k}$, and the three squares of
		\[
		\begin{tikzcd}[column sep=large]
			X^{r+1}\arrow[r,"e_{\mathbf r}"]\arrow[d,"q_{\mathbf r_{\rm f}}"']&
			V_{\mathbf r}\arrow[r,"e_\boxtimes"]\arrow[d,"q_\boxtimes"']&
			V_{\mathbf r_{\rm f}}\arrow[d,"F_{\mathbf r_{\rm f}}"]\\
			X^{m+1}\arrow[r,"e_{\mathbf k}"]\arrow[d,"q_{\mathbf k}"']&
			V_{\mathbf k}\arrow[r,"g_{\mathbf k}"]\arrow[d,"F_{\mathbf k}"']&
			(X^2)^m\\
			X^{k+1}\arrow[r,"d_k"']&(X^2)^k
		\end{tikzcd}
		\]
		are Cartesian.  The upper right square is the product of the squares
		of the $\mathfrak S_{\mathbf r_a}$, and the lower one is that of
		$\mathfrak S_{\mathbf k}$.  To see that the upper left square is
		Cartesian, consider a point of
		$V_{\mathbf r}\times_{V_{\mathbf k}}X^{m+1}$.  Within each coarse
		block the endpoints of the finer blocks are prescribed by the
		corresponding entries of the tuple in $X^{m+1}$.  In particular,
		the last flag of a coarse block is the first flag of the next one.
		Concatenating the blocks gives a point of $X^{r+1}$, and cutting
		the resulting tuple at the prescribed indices recovers the
		original blocks.  These two operations on points with values in
		an arbitrary rigid analytic space are inverse to one another and
		commute with change of the test space.
		
		\emph{Step 1. Grouping the factors.}  We first compare the
		exterior product maps before and after subdivision.  We claim that
		\begin{equation}\label{eq:theta-grouping}
			\Xi_{(F_{\mathbf r_a}),(g_{\mathbf r_a})}(E_1,\ldots,E_k)\,
			\Bigl(\mathop{\boxtimes}_a\Xi_{\mathbf r_a}(E_{a1},\ldots,E_{ak_a})\Bigr)
			=\Xi_{\mathbf r_{\rm f}}(E_{11},\ldots,E_{kk_k}).
		\end{equation}
		Indeed, naturality of $K$ moves each $F_{\mathbf r_a,+}\mathrm{ce}_{\mathbf
			r_a}$ past $K_{(F_{\mathbf r_a})}$, and the left side becomes
		\[
		F_{\mathbf r_{\rm f},+}\Bigl(\mathrm{ce}_{(g_{\mathbf r_a})}
		\mathop{\boxtimes}_a\mathrm{ce}_{\mathbf r_a}\Bigr)\,
		K_{(F_{\mathbf r_a})}\Bigl(\mathop{\boxtimes}_aK_{\mathbf r_a}\Bigr).
		\]
		The two composites are $m$-fold comparisons built from $\mathrm{ce}$ and from
		$K$ in another bracketing.  The $m$-fold comparisons built from $K$ and
		from $\mathrm{ce}$ do not depend on the bracketing, by
		Lemma~\ref{lem:closed-exchange-pasting}(iv) and~(v); so they equal
		$\mathrm{ce}_{\mathbf r_{\rm f}}$ and $K_{\mathbf r_{\rm f}}$.
		
		\emph{Step 2. Exterior products of the exchange maps.}  We have
		grouped the factors within each block.  We now have to compare
		the exchange performed separately in each block with the
		exchange for the product square.  Let
		$\mathfrak S_1,\ldots,\mathfrak S_k$ be square data, with
		$\mathfrak S_a=(i_a,F_a,i'_a,F_{S_a},b_a,g_a)$ and product
		$\mathfrak S=(i,F,i',F_S,b,g)$, and let $N_a\in\mathscr G$ be built on
		disjoint sets of indices, with $L_a=F_{a,+}g_a^!N_a$ and
		$N=N_1\boxtimes\cdots\boxtimes N_k$.  Then
		\begin{equation}\label{eq:sigma-exterior}
			\Xi_{(b_aF_{S_a}),(g_ai'_a)}(N_\bullet)\,
			\Bigl(\mathop{\boxtimes}_a\Sigma_{\mathfrak S_a}(N_a)\Bigr)
			=\Sigma_{\mathfrak S}(N)\,
			b_+i^!\Xi_{(F_a),(g_a)}(N_\bullet)\,
			\Xi_{(b_a),(i_a)}(L_\bullet).
		\end{equation}
		We begin with $k=2$.  Each factor involves a comparison for
		direct images, a comparison for inverse images and an exchange
		map.  Write $U_a=u_{b_a,F_{S_a}}$, $\Gamma_a=\mathrm{ci}_{i'_a,g_a}$
		and $\mathsf B_a=\mathsf B_{i_a,F_a}$.  By
		\eqref{eq:exterior-direct-composition} for the pairs $(F_{S_a},b_a)$,
		\[
		K_{b_1F_{S_1},b_2F_{S_2}}(U_1\boxtimes U_2)
		=u_{b,F_S}\,b_+K_{F_{S_1},F_{S_2}}\,K_{b_1,b_2}(F_{S_1,+},F_{S_2,+}),
		\]
		and by \eqref{eq:closed-product-composition} for the pairs $(g_a,i'_a)$,
		\[
		\mathrm{ce}_{g_1i'_1,g_2i'_2}(\Gamma_1\boxtimes\Gamma_2)
		=\mathrm{ci}_{i',g}\,i'^!\mathrm{ce}_{g_1,g_2}\,\mathrm{ce}_{i'_1,i'_2}(g_1^!,g_2^!).
		\]
		With naturality of $u$ and $K$, the left side of
		\eqref{eq:sigma-exterior} becomes
		\[
		u_{b,F_S}\,b_+F_{S,+}\bigl(\mathrm{ci}_{i',g}\,i'^!\mathrm{ce}_{g_1,g_2}\,
		\mathrm{ce}_{i'_1,i'_2}\bigr)\,b_+K_{F_{S_1},F_{S_2}}\,
		b_+(\mathsf B_1^{-1}\boxtimes\mathsf B_2^{-1})\,
		K_{b_1,b_2}(i_1^!L_1,i_2^!L_2),
		\]
		while the right side is
		\begin{align*}
			&u_{b,F_S}\,b_+F_{S,+}\mathrm{ci}_{i',g}\, \\
			&\quad b_+\mathsf B_{i,F}(g^!N)^{-1}\,b_+i^!\bigl(F_+\mathrm{ce}_{g_1,g_2}\, \\
			&\quad K_{F_1,F_2}\bigr)\,b_+\mathrm{ce}_{i_1,i_2}(L_1,L_2)\, \\
			&\quad K_{b_1,b_2}(i_1^!L_1,i_2^!L_2).
		\end{align*}
		They agree if
		\[
		\begin{aligned}
			&\mathsf B_{i,F}(g^!N)\,F_{S,+}i'^!\mathrm{ce}_{g_1,g_2}\,
			F_{S,+}\mathrm{ce}_{i'_1,i'_2}\,K_{F_{S_1},F_{S_2}}\\
			&\quad=i^!F_+\mathrm{ce}_{g_1,g_2}\,i^!K_{F_1,F_2}\,\mathrm{ce}_{i_1,i_2}(L_1,L_2)\,
			(\mathsf B_1\boxtimes\mathsf B_2).
		\end{aligned}
		\]
		Naturality of $\mathsf B_{i,F}$ moves $i'^!\mathrm{ce}_{g_1,g_2}$ to the left as
		$i^!F_+\mathrm{ce}_{g_1,g_2}$, and what remains is the exterior exchange
		identity \eqref{eq:closed-exchange-exterior} for
		$A_a=g_a^!N_a$.  For $k\geq3$, let $\mathfrak S^<=\prod_{a<k}\mathfrak
		S_a=(i^<,F^<,i'^<,F_S^<,b^<,g^<)$, $N^<=N_1\boxtimes\cdots\boxtimes
		N_{k-1}$ and $L^<=F^<_+(g^<)^!N^<$, and write $\Xi^<_{F,g}$ and
		$\Xi^<_{b,i}$ for the $(k-1)$-fold comparisons
		$\Xi_{(F_a)_{a<k},(g_a)_{a<k}}(N_1,\ldots,N_{k-1})$ and
		$\Xi_{(b_a)_{a<k},(i_a)_{a<k}}(L_1,\ldots,L_{k-1})$.  By
		\eqref{eq:theta-recursion} and the identity for $k-1$ factors, the left
		side of \eqref{eq:sigma-exterior} is
		\[
		\begin{aligned}
			&\Xi_{(b^<F_S^<,b_kF_{S_k}),(g^<i'^<,g_ki'_k)}(N^<,N_k)\,
			\bigl(\Sigma_{\mathfrak S^<}(N^<)\boxtimes\Sigma_{\mathfrak
				S_k}(N_k)\bigr)\,\\
			&\qquad \bigl((b^<_+(i^<)^!\Xi^<_{F,g}\,\Xi^<_{b,i})\boxtimes\operatorname{id}\bigr).
		\end{aligned}
		\]
		The case $k=2$ for $(\mathfrak S^<,\mathfrak S_k)$ rewrites the first two
		factors as
		\[
		\Sigma_{\mathfrak S}(N)\,b_+i^!\Xi_{(F^<,F_k),(g^<,g_k)}(N^<,N_k)\,
		\Xi_{(b^<,b_k),(i^<,i_k)}(L^<,L_k).
		\]
		Naturality of
		$\Xi_{(b^<,b_k),(i^<,i_k)}$ in its first variable moves
		$b^<_+(i^<)^!\Xi^<_{F,g}$ inside as $b_+i^!(\Xi^<_{F,g}\boxtimes
		\operatorname{id})$, and \eqref{eq:theta-recursion} for the families
		$(F_a),(g_a)$ and $(b_a),(i_a)$ gives the right side.
		
		\emph{Step 3. Pasting the squares.}  Put $W=g_{\mathbf r_{\rm f}}^!E$.
		We now compare the exchanges for the outer rectangle with those
		for its constituent squares.  The equality we need is
		\begin{equation}\label{eq:sigma-pasting}
			\Sigma_{\mathbf r}(E)\,b_{k,+}d_k^!\Sigma_{\mathfrak S_\boxtimes}(E)
			=\Sigma_{\mathbf r_{\rm f}}(E)\,
			\Sigma_{\mathbf k}(F_{\mathbf r_{\rm f},+}W).
		\end{equation}
		The projective pasting law \eqref{eq:projective-exchange-pasting} for the
		closed immersion $d_k$ and the projective maps $F_{\mathbf k}$ and
		$q_\boxtimes$, whose base changes are $e_{\mathbf k}$, $q_{\mathbf k}$,
		$e_{\mathbf r}$ and $q_{\mathbf r_{\rm f}}$, gives at
		$g_{\mathbf r}^!E$
		\[
		\mathsf B_{d_k,F_{\mathbf r}}^{-1}\,d_k^!u_{F_{\mathbf k},q_\boxtimes}
		=u_{q_{\mathbf k},q_{\mathbf r_{\rm f}}}(e_{\mathbf r}^!)\,
		q_{\mathbf k,+}\mathsf B_{e_{\mathbf k},q_\boxtimes}^{-1}\,
		\mathsf B_{d_k,F_{\mathbf k}}(q_{\boxtimes,+})^{-1}.
		\]
		Substitute this in the left side of \eqref{eq:sigma-pasting}.  Then move
		$q_{\boxtimes,+}\mathrm{ci}_{e_\boxtimes,g_{\mathbf r_{\rm f}}}\,
		\mathsf B_{g_{\mathbf k},F_{\mathbf r_{\rm f}}}^{-1}$ past
		$\mathsf B_{d_k,F_{\mathbf k}}^{-1}$, and
		$\mathrm{ci}_{e_\boxtimes,g_{\mathbf r_{\rm f}}}$ past
		$\mathsf B_{e_{\mathbf k},q_\boxtimes}^{-1}$, by naturality of these
		exchanges.  The nested pasting law \eqref{eq:closed-exchange-nested} for
		the inner closed immersion $e_{\mathbf k}$, the outer closed immersion
		$g_{\mathbf k}$ and the projective map $F_{\mathbf r_{\rm f}}$, whose
		base changes are $e_\boxtimes$, $q_\boxtimes$, $e_{\mathbf r}$ and
		$q_{\mathbf r_{\rm f}}$, gives at $W$
		\begin{align*}
			&\mathsf B_{e_{\mathbf k},q_\boxtimes}(e_\boxtimes^!W)^{-1}\,
			e_{\mathbf k}^!\mathsf B_{g_{\mathbf k},F_{\mathbf r_{\rm f}}}(W)^{-1} \\
			&\quad =q_{\mathbf r_{\rm f},+}\mathrm{ci}_{e_{\mathbf r},e_\boxtimes}(W)^{-1}\,
			\mathsf B_{d_m,F_{\mathbf r_{\rm f}}}(W)^{-1}\, \\
			&\quad \mathrm{ci}_{e_{\mathbf k},g_{\mathbf k}}(F_{\mathbf r_{\rm f},+}W),
		\end{align*}
		and \eqref{eq:closed-composition-associativity} for the closed
		immersions $e_{\mathbf r}$, $e_\boxtimes$ and $g_{\mathbf r_{\rm f}}$
		gives
		\[
		\mathrm{ci}_{e_{\mathbf r},g_{\mathbf r}}(E)\,
		e_{\mathbf r}^!\mathrm{ci}_{e_\boxtimes,g_{\mathbf r_{\rm f}}}(E)\,
		\mathrm{ci}_{e_{\mathbf r},e_\boxtimes}(W)^{-1}
		=\mathrm{ci}_{e_{\mathbf r_{\rm f}},g_{\mathbf r_{\rm f}}}(E).
		\]
		After these substitutions and naturality of $u_{q_{\mathbf
				k},q_{\mathbf r_{\rm f}}}$, the left side of \eqref{eq:sigma-pasting} is
		$u_{b_k,q_{\mathbf r}}\,b_{k,+}u_{q_{\mathbf k},q_{\mathbf r_{\rm f}}}\,
		\Upsilon$, where
		\begin{multline*}
			\Upsilon=b_{k,+}q_{\mathbf k,+}\bigl(q_{\mathbf r_{\rm f},+}
			\mathrm{ci}_{e_{\mathbf r_{\rm f}},g_{\mathbf r_{\rm f}}}(E)\,
			\mathsf B_{d_m,F_{\mathbf r_{\rm f}}}(W)^{-1}\,
			\mathrm{ci}_{e_{\mathbf k},g_{\mathbf k}}(F_{\mathbf r_{\rm f},+}W)\bigr)\\
			b_{k,+}\mathsf B_{d_k,F_{\mathbf k}}(g_{\mathbf k}^!F_{\mathbf r_{\rm f},+}W)^{-1}.
		\end{multline*}
		Naturality of $u_{b_k,q_{\mathbf k}}$ writes the right side as
		$u_{b_m,q_{\mathbf r_{\rm f}}}\,u_{b_k,q_{\mathbf k}}(q_{\mathbf
			r_{\rm f},+})\,\Upsilon$, and
		\eqref{eq:direct-image-associativity} for
		$(b_k,q_{\mathbf k},q_{\mathbf r_{\rm f}})$ identifies the two prefixes.
		
		\emph{Step 4. Comparison of the two composites.}  Since
		$\mathcal P_k(f_k,\ldots,f_1)=b_{k,+}d_k^!(f_1\boxtimes\cdots\boxtimes
		f_k)$ on morphisms, the left side of \eqref{eq:closed-substitution-associativity}
		is
		\[
		\Sigma_{\mathbf r}(E)\,b_{k,+}d_k^!\Bigl(\Xi_{\mathbf r}(E_\bullet)\,
		\bigl(\mathop{\boxtimes}_a\Sigma_{\mathbf r_a}(E_a)\bigr)\,
		\bigl(\mathop{\boxtimes}_ab_{k_a,+}d_{k_a}^!\Xi_{\mathbf r_a}(E_{a\bullet})\bigr)\Bigr).
		\]
		Here $\Xi_{\mathbf r}=\Xi_{(b_{k_a}q_{\mathbf r_a}),(g_{\mathbf
				r_a}e_{\mathbf r_a})}$, so \eqref{eq:sigma-exterior} applies with
		$\mathfrak S_a=\mathfrak S_{\mathbf r_a}$ and
		$\Xi_{(b_a),(i_a)}=\Xi_{\mathbf k}$.  Naturality of
		$\Xi_{\mathbf k}$ and \eqref{eq:theta-grouping} then give
		\begin{align*}
			&\Sigma_{\mathbf r}(E)\,b_{k,+}d_k^!\Sigma_{\mathfrak S_\boxtimes}(E)\, \\
			&\quad b_{k,+}d_k^!F_{\mathbf k,+}g_{\mathbf k}^! \\
			&\quad \Xi_{\mathbf r_{\rm f}}(E_{\bullet\bullet})\, \\
			&\quad b_{k,+}d_k^!\Xi_{\mathbf k}(\widetilde\Psi_\bullet), \\
			&\quad \qquad\widetilde\Psi_a=\Psi_{a1}\boxtimes\cdots\boxtimes\Psi_{ak_a}.
		\end{align*}
		The right side of \eqref{eq:closed-substitution-associativity} is
		$\Sigma_{\mathbf r_{\rm f}}(E)\,b_{m,+}d_m^!\Xi_{\mathbf r_{\rm
				f}}(E_{\bullet\bullet})\,\Sigma_{\mathbf k}(\widetilde\Psi_1\boxtimes
		\cdots\boxtimes\widetilde\Psi_k)\,b_{k,+}d_k^!\Xi_{\mathbf
		k}(\widetilde\Psi_\bullet)$. Put
		$D=\widetilde\Psi_1\boxtimes\cdots\boxtimes\widetilde\Psi_k$
		and $x=\Xi_{\mathbf r_{\rm f}}(E_{\bullet\bullet})$.
		We have $x:D\to F_{\mathbf r_{\rm f},+}W$.
		Let us write the naturality square of $\Sigma_{\mathbf k}$
		at precisely this arrow. It gives
		\[
		\begin{aligned}
		 b_{m,+}d_m^!(x)\,\Sigma_{\mathbf k}(D)
		 &=\Sigma_{\mathbf k}(F_{\mathbf r_{\rm f},+}W)\\
		 &\quad{}\circ b_{k,+}d_k^!F_{\mathbf k,+}g_{\mathbf k}^!(x).
		\end{aligned}
		\]
		Substituting this expression leaves the same two rightmost
		factors on both paths. The remaining equality is
		\eqref{eq:sigma-pasting}. This proves
		\eqref{eq:closed-substitution-associativity}.
		
		For instance, take four kernels and cut them after the second.
		Refine only the second block, so that $\mathbf r=(2,2)$,
		$\mathbf k=(1,2)$ and $\mathbf r_{\rm f}=(2,1,1)$. Write
		$B=\mathcal P_2(A_2,A_1)$. The identity just proved reads
		\[
		 \mathsf g^0_{(2,2)}\,
		 \mathcal P_2(\mathsf g^0_{(1,1)},\mathsf g^0_{(2)})
		 =
		 \mathsf g^0_{(2,1,1)}\,
		 \mathsf g^0_{(1,2)}(A_4,A_3,B).
		\]
		Here the two paths start at
		$\mathcal P_2(\mathcal P_2(A_4,A_3),B)$, with the unary
		functors identified with the identity. The two inner
		comparisons on the left, $\mathsf g^0_{(1,1)}$ and
		$\mathsf g^0_{(2)}$, are identities by the next paragraph. So in
		this case the identity says that
		$\mathsf g^0_{(2,2)}=\mathsf g^0_{(2,1,1)}\,
		\mathsf g^0_{(1,2)}(A_4,A_3,B)$.

		\emph{Units.}  For $\mathbf r=(r)$ we have $d_1=b_1=e_{\mathbf
			r}=\operatorname{id}$, $q_{\mathbf r}=F_{\mathbf r}=b_r$ and $g_{\mathbf
			r}=d_r$; for $\mathbf r=(1,\ldots,1)$ we have $q_{\mathbf r}=F_{\mathbf
			r}=g_{\mathbf r}=\operatorname{id}$ and $e_{\mathbf r}=d_r$.  Identity
		maps give identity $u$, $\mathrm{ci}$ and $\mathsf B$
		(Lemmas~\ref{lem:transfer-composition}
		and~\ref{lem:closed-exchange-pasting}); $K_{\operatorname{id},
			\operatorname{id}}$ is the identity by the formula of
		Lemma~\ref{lem:exterior-direct-images}, the transfers of identities being
		in degree $0$, and then $\mathrm{ce}_{\operatorname{id},\operatorname{id}}$ is
		the identity by \eqref{eq:closed-product-counit}.  Hence
		$\mathsf g^0_{(r)}$ and $\mathsf g^0_{(1,\ldots,1)}$ are identities.
		
		\emph{Shifts.}  We remark for the reader that so far all the identities
		concern the closed models $\mathcal P_r$.  It remains to transport them to
		$\mathcal N_r$.  We shift each kernel by $[n]$ and leave the
		coefficient unchanged.  If the result is a kernel, we shift it
		by $[-n]$.  More precisely, put
		\[
		\mathcal P^{\rm sh}_r(A_r,\ldots,A_1):=
		\begin{cases}
			\mathcal P_r(A_r[n],\ldots,A_1[n])[-n],& X_0=X,\\
			\mathcal P_r(A_r[n],\ldots,A_2[n],A_1),& X_0=\operatorname{pt},
		\end{cases}
		\]
		and let $\mathsf g^{\rm sh}_{\mathbf r}$ be $\mathsf g^0_{\mathbf r}$ at the
		correspondingly shifted inputs, followed by $[-n]$ when $X_0=X$.  As
		$[n][-n]=\operatorname{id}$, the source of $\mathsf g^{\rm sh}_{\mathbf r}$
		is $\mathcal P^{\rm sh}_k(\mathcal P^{\rm sh}_{r_k},\ldots,\mathcal
		P^{\rm sh}_{r_1})$, and \eqref{eq:closed-substitution-associativity} and
		the unit identities at the shifted inputs give the same identities for
		$\mathsf g^{\rm sh}$.  For $X_0=X$ let
		\begin{align*}
			J_r:\mathcal P^{\rm sh}_r(A_r,\ldots,A_1)
			&\xrightarrow{\ (b_{r,+}d_r^!\mathrm{su}_{n,\ldots,n})[-n]\ }
			\bigl(b_{r,+}d_r^!(E[rn])\bigr)[-n]\\
			&\xrightarrow{\ (\sigma_{b_r}\,b_{r,+}\sigma^!_{d_r})[-n]\ }
			\bigl((b_{r,+}d_r^!E)[rn]\bigr)[-n]
			=\widehat{\mathcal N}_r(A_r,\ldots,A_1),
		\end{align*}
		and for $X_0=\operatorname{pt}$ let $J_r$ be the same composite with
		$\mathrm{su}_{0,n,\ldots,n}$, the shift $(r-1)n$ and no $[-n]$.  Here
		$\mathrm{su}_{t_1,\ldots,t_r}$ is the iterated suspension identification
		\eqref{eq:iterated-suspension}, of sign $(-1)^{\sum_{i<j}t_j|x_i|}$.  Then $J_1=\operatorname{id}$.
		
		We transport substitutions as follows.  Let $\mathcal U'_r$ and
		$\mathcal U''_r$ be families of functors, indexed by $X_0$ and $r$, with
		$\mathcal U'_1=\mathcal U''_1=\operatorname{Id}$, natural isomorphisms
		$\theta_r:\mathcal U'_r\to\mathcal U''_r$ with
		$\theta_1=\operatorname{id}$, and natural substitutions
		$\mathsf g'_{\mathbf r}$ for $\mathcal U'$ satisfying
		\eqref{eq:closed-substitution-associativity} and the unit identities,
		the inner functors of each substitution being those of the first flags
		of the blocks.  Put
		\[
		\mathsf g''_{\mathbf r}:=\theta_r\,\mathsf g'_{\mathbf r}\,
		\mathcal U'_k(\theta_{r_k}^{-1},\ldots,\theta_{r_1}^{-1})\,\theta_k^{-1},
		\]
		with $\theta_k^{-1}$ evaluated at
		$(\mathcal U''_{r_k},\ldots,\mathcal U''_{r_1})$.  Naturality of
		$\theta_k$ gives $\theta_k^{-1}\,\mathcal U''_k(\mathsf g''_{\mathbf
			r_\bullet})=\mathcal U'_k(\mathsf g''_{\mathbf r_\bullet})\,\theta_k^{-1}$,
		so the left side of the associativity identity for $\mathsf g''$ is
		\[
		\theta_r\,\mathsf g'_{\mathbf r}\,\mathcal U'_k(\mathsf g'_{\mathbf
			r_\bullet})\,\mathcal U'_k\bigl(\mathcal U'_{k_\bullet}
		(\theta^{-1}_{r_{\bullet\bullet}})\,
		\theta^{-1}_{k_\bullet}\bigr)\,\theta_k^{-1}.
		\]
		After cancelling $\theta_m^{-1}\theta_m$, naturality of
		$\mathsf g'_{\mathbf k}$ gives
		$\mathcal U'_m(\theta^{-1}_{r_{\bullet\bullet}})\,\mathsf g'_{\mathbf k}
		=\mathsf g'_{\mathbf k}\,\mathcal U'_k(\mathcal
		U'_{k_\bullet}(\theta^{-1}_{r_{\bullet\bullet}}))$, so the right side is
		\[
		\theta_r\,\mathsf g'_{\mathbf r_{\rm f}}\,\mathsf g'_{\mathbf k}\,
		\mathcal U'_k\bigl(\mathcal U'_{k_\bullet}
		(\theta^{-1}_{r_{\bullet\bullet}})\bigr)\,
		\mathcal U'_k(\theta^{-1}_{k_\bullet})\,\theta_k^{-1}.
		\]
		The two agree by associativity of $\mathsf g'$.  The unit identities for
		$\mathsf g''$ follow from those of $\mathsf g'$ and
		$\theta_1=\operatorname{id}$.  We apply this to
		$(\mathcal P^{\rm sh},\mathcal N,\mathrm{tm} J)$, with
		$(\mathrm{tm} J)_r=\mathrm{tm}_rJ_r$.  The resulting substitutions
		\[
		\mathsf g_{\mathbf r}:=\mathrm{tm}_rJ_r\,\mathsf g^{\rm sh}_{\mathbf r}\,
		\mathcal P^{\rm sh}_k\bigl((\mathrm{tm}_{r_k}J_{r_k})^{-1},\ldots,
		(\mathrm{tm}_{r_1}J_{r_1})^{-1}\bigr)\,(\mathrm{tm}_kJ_k)^{-1}
		\]
		are those of the statement.  The comparisons $c_P$ are composites of the
		natural isomorphisms $\mathsf g_{(r_1,r_2)}$ and of
		$\star=\mathcal N_2$ on morphisms, hence natural isomorphisms.
		
		\emph{The coefficient.}  Let $X_0$ be a point.  We can then
		regard $M$ as the first kernel, from the point to $X$.
		After renumbering we have flags $0,\ldots,r$, and the outside
		endpoint map is $p_r$.  The factor of $M$ is $p_0^\dagger M$,
		whereas for $A_j$ we have $p_{j-1,j}^\dagger A_j$.
		Consequently the target of $\mathrm{tm}_{r+1}$ is the
		displayed formula for $\mathcal N_{r+1}(A_r,\ldots,A_1,M)$.  It lies in
		$\Czero(X)$ since $\mathcal P_{r+1}$ lies in $\mathscr G$.  For $r=0$,
		$\mathcal N_1(M)=p_{0,+}p_0^\dagger M=M$, as $p_0=\operatorname{id}_X$, and
		$\mathcal N_2(A,M)=p_{1,+}(A\widetilde\otimes^{\mathbf L}p_0^\dagger
		M)=\Phi_A(M)$ by \eqref{eq:analytic-transform}.
	\end{proof}
	
	\begin{theorem}[The geometric monoidal category and its action]
		\label{thm:monoidal-geometric-action}
		The category $\mathscr H_{\rm geom}$ is closed under
		$\star$.  With unit $I=\Delta_+\mathcal O_X$, the associator
		$\mathsf a$ and the unit constraints $\mathsf l,\mathsf r$ constructed below, it
		is a monoidal category with exact tensor bifunctor.  For every
		parenthesization $P$ of a list of kernels, or of kernels followed by one
		coefficient, the comparison $c_P$ of
		Lemma~\ref{lem:simultaneous-integration} satisfies $c_{P'}f=c_P$ for
		every composite $f:\star_P\to\star_{P'}$ of components of $\mathsf a$
		whiskered by identities.  The category acts on $\Czero(X)$ by the
		functors $\Phi_A$, with natural isomorphisms
		\[
		\chi_{B,A}:\Phi_B\circ\Phi_A\xrightarrow{\ \sim\ }\Phi_{B\star A},
		\qquad \mathsf u:\Phi_I\xrightarrow{\ \sim\ }\operatorname{Id},
		\]
		satisfying the associativity and unit axioms of an action.  On every
		gallery generator $Q_C$ the functor $\Phi_{Q_C}$ is naturally isomorphic
		to $b_{C,+}a_C^!$ (Theorem~\ref{thm:analytic-evaluation}).
	\end{theorem}
	\begin{proof}
		On $X^3$ the projections $q_{ij}$ of
		Definition~\ref{def:analytic-convolution} are the projections $p_{ij}$
		of the paragraph \emph{Matching diagonals} before
		Lemma~\ref{lem:correspondence-products}, and $p_0,p_1$ are the
		projections of $X^2$.
		
		\emph{Closure.}  Lemma~\ref{lem:correspondence-products}(iv)
		gives the isomorphism $\mathrm{tm}_2:\mathcal P_2[n]\to\mathcal N_2=\star$.
		By Lemma~\ref{lem:simultaneous-integration}, $\mathcal P_2$ takes
		pairs of objects of $\mathscr H_{\rm geom}$ to $\mathscr H_{\rm geom}$
		and is exact and preserves direct summands in each variable.
		The same holds for the restriction of $\star$ to $\mathscr H_{\rm geom}$
		by the preceding isomorphism.
		Taking $X_0$ to be a point in the same lemma, we find that
		$\Phi_A=\mathcal N_2(A,-)\simeq\mathcal P_2(A,-)[n]$ maps
		$\Czero(X)$ to $\Czero(X)$ and is exact.
		
		\emph{Associator and pentagon.}  For a kernel $B$ and a coefficient $M$ we
		write $B\star M=\mathcal N_2(B,M)=\Phi_B(M)$.  For kernels
		$B_3,B_2$ and a kernel or coefficient $B_1$ put
		\[
		\mathsf a_{B_3,B_2,B_1}:=\mathsf g_{(2,1)}^{-1}\,\mathsf g_{(1,2)}:
		(B_3\star B_2)\star B_1\longrightarrow B_3\star(B_2\star B_1),
		\]
		with the substitutions of Lemma~\ref{lem:simultaneous-integration}
		\[
		\begin{aligned}
			\mathsf g_{(1,2)}&\colon \mathcal N_2(\mathcal N_2(B_3,B_2),B_1)\to
			\mathcal N_3(B_3,B_2,B_1),\\
			\mathsf g_{(2,1)}&\colon \mathcal N_2(B_3,\mathcal N_2(B_2,B_1))\to
			\mathcal N_3(B_3,B_2,B_1).
		\end{aligned}
		\]  It is
		natural in $B_3,B_2,B_1$.  Since $\mathsf g_{(1,1)}=\operatorname{id}$, the
		definition of $c_P$ gives
		\[
		\mathsf a_{B_3,B_2,B_1}=c_{(B_3,(B_2,B_1))}^{-1}\,c_{((B_3,B_2),B_1)}.
		\]
		
		For the pentagon we must also allow each of the three entries
		to be a product.  We will show that, after comparison with the
		product of all the factors taken at once, changing parentheses
		has no effect on the resulting map.
		
		Let $P_3$, $P_2$, $P_1$ be parenthesizations of consecutive groups of
		inputs of lengths $r_3$, $r_2$, $r_1$, the group of $P_1$ coming first,
		and write $K_i=\star_{P_i}$.  We claim
		\begin{equation}\label{eq:associator-edge}
			c_{(P_3,(P_2,P_1))}\,\mathsf a_{K_3,K_2,K_1}=c_{((P_3,P_2),P_1)}.
		\end{equation}
		By definition,
		\begin{align*}
			c_{(P_3,(P_2,P_1))}&=\mathsf g_{(r_1+r_2,r_3)}\,\mathcal
			N_2\bigl(c_{P_3},\mathsf g_{(r_1,r_2)}\mathcal N_2(c_{P_2},c_{P_1})\bigr),\\
			c_{((P_3,P_2),P_1)}&=\mathsf g_{(r_1,r_2+r_3)}\,\mathcal
			N_2\bigl(\mathsf g_{(r_2,r_3)}\mathcal N_2(c_{P_3},c_{P_2}),c_{P_1}\bigr).
		\end{align*}
		Functoriality of $\mathcal N_2$ and naturality of $\mathsf a$ give
		\begin{align*}
			&c_{(P_3,(P_2,P_1))}\,\mathsf a_{K_3,K_2,K_1} \\
			&\quad =\mathsf g_{(r_1+r_2,r_3)}\,\mathcal N_2(\operatorname{id},\mathsf g_{(r_1,r_2)})\, \\
			&\quad \mathsf a_{\mathcal N_{r_3},\mathcal N_{r_2},\mathcal N_{r_1}}\, \\
			&\quad \mathcal N_2(\mathcal N_2(c_{P_3},c_{P_2}),c_{P_1}).
		\end{align*}
		The substitution identity of Lemma~\ref{lem:simultaneous-integration}
		for $\mathbf r=(r_1+r_2,r_3)$ refined by $((r_1,r_2),(r_3))$, and for
		$\mathbf r=(r_1,r_2+r_3)$ refined by $((r_1),(r_2,r_3))$, gives, with
		$\mathsf g_{(r)}=\operatorname{id}$,
		\begin{align*}
			&\mathsf g_{(r_1+r_2,r_3)}\,\mathcal N_2(\operatorname{id},\mathsf g_{(r_1,r_2)}) \\
			&\quad =\mathsf g_{(r_1,r_2,r_3)}\,\mathsf g_{(2,1)}, \\
			&\mathsf g_{(r_1,r_2+r_3)}\,\mathcal N_2(\mathsf g_{(r_2,r_3)},\operatorname{id}) \\
			&\quad =\mathsf g_{(r_1,r_2,r_3)}\,\mathsf g_{(1,2)},
		\end{align*}
		the inner substitutions being evaluated at
		$(\mathcal N_{r_3},\mathcal N_{r_2},\mathcal N_{r_1})$.  The first
		identity and the definition of $\mathsf a$ at
		$(\mathcal N_{r_3},\mathcal N_{r_2},\mathcal N_{r_1})$ turn the left side
		of \eqref{eq:associator-edge} into
		$\mathsf g_{(r_1,r_2,r_3)}\mathsf g_{(1,2)}\mathcal N_2(\mathcal
		N_2(c_{P_3},c_{P_2}),c_{P_1})$, which is $c_{((P_3,P_2),P_1)}$ by the
		second.  Moreover, if
		$f:\star_{P'}\to\star_{P''}$ satisfies $c_{P''}f=c_{P'}$ and $P_0$ is a
		parenthesization of an adjacent group, functoriality of $\mathcal N_2$
		gives $c_{(P_0,P'')}(\operatorname{id}\star f)=c_{(P_0,P')}$ and
		$c_{(P'',P_0)}(f\star\operatorname{id})=c_{(P',P_0)}$.  By induction on
		the number of whiskerings, every component of $\mathsf a$ whiskered by
		identities satisfies $c_{P'}f=c_P$, and hence so does every composite of
		such maps.
		
		Every edge of the associator pentagon of four kernels is such a map.
		Both paths from $P$ to $P'$ therefore equal $c_{P'}^{-1}c_P$, which
		proves the pentagon.  By the coefficient version of
		Lemma~\ref{lem:simultaneous-integration}, \eqref{eq:associator-edge}
		and the remark after it also hold when the first group is a coefficient
		$M$, so the same argument proves the pentagon for three kernels
		$B_3,B_2,B_1$ and a coefficient $M$.  Put $\chi_{B,A}(M):=\mathsf a_{B,A,M}^{-1}$.
		Since $\operatorname{id}_B\star g=\Phi_B(g)$ and
		$f\star\operatorname{id}_M=\Phi_f(M)$, this pentagon is the
		associativity axiom
		\[
		\Phi_{\mathsf a_{B_3,B_2,B_1}}\,\chi_{B_3\star B_2,B_1}\,
		(\chi_{B_3,B_2}\Phi_{B_1})
		=\chi_{B_3,B_2\star B_1}\,(\Phi_{B_3}\chi_{B_2,B_1}).
		\]
		
		\emph{Unit.}  Let $\Delta_{01},\Delta_{12}:X^2\hookrightarrow X^3$ be
		$\Delta_{01}(x,y)=(x,x,y)$ and $\Delta_{12}(x,y)=(x,y,y)$.  The squares
		$q_{01}\Delta_{01}=\Delta p_0$ and $q_{12}\Delta_{12}=\Delta p_1$ are
		Cartesian.  Indeed, on points with values in a rigid space, a pair
		$((x,y,z),w)\in X^3\times X$ with $(x,y)=(w,w)$ is the same as a pair
		$(x,z)\in X^2$, through $(x,z)\mapsto((x,x,z),x)$; the second square is
		obtained in the same way.  Base change \cite[Theorem~4.10]{BodeHolonomic} applies to
		them: the spaces are smooth, $\Delta$ is projective, $\mathcal O_X$ is a
		$0$-holonomic $\mathcal C$-complex \cite[Proposition~4.3]{BodeHolonomic},
		and $q_{01}^!I$, $q_{12}^!I$ are $0$-holonomic, in particular
		$\mathcal C$-complexes
		\cite[Corollary~4.9 and Proposition~4.11]{BodeHolonomic}.  As $q_{01},q_{12},p_0,p_1$
		have relative dimension $n$, it gives the isomorphism
		\begin{align*}
			&\mathrm{bc}_{01}:q_{01}^\dagger I=(q_{01}^!\Delta_+\mathcal O_X)[-n] \\
			&\quad \xrightarrow{\ \sim\ }(\Delta_{01,+}p_0^!\mathcal O_X)[-n] \\
			&\quad \xrightarrow{\ \sigma^{-1}_{\Delta_{01}}\ }\Delta_{01,+}p_0^\dagger\mathcal O_X \\
			&\quad \xrightarrow{\ \Delta_{01,+}\mathrm{so}_{p_0}\ }\Delta_{01,+}\mathcal O_{X^2},
		\end{align*}
		with the shift isomorphism $\sigma$ of \eqref{eq:direct-shift} and $\mathrm{so}$ of
		Lemma~\ref{lem:analytic-coefficients}, and in the same way
		$\mathrm{bc}_{12}:q_{12}^\dagger I\simeq\Delta_{12,+}\mathcal O_{X^2}$.
		For $A\in\mathscr H_{\rm geom}$, which lies in $\Czero(X^2)$ by
		Lemma~\ref{lem:geometric-exterior-admissibility}, the complexes
		$q_{12}^\dagger A$ and $q_{01}^\dagger A$ lie in $\Czero(X^3)$ by
		\cite[Corollary~4.9]{BodeHolonomic} and Lemma~\ref{lem:bounded-diagrams}.
		Let $\mathsf r^0_A$ and $\mathsf l^0_A$ be the composites
		\begin{align*}
			\mathsf r^0_A:A\star I&\xrightarrow{\ q_{02,+}(1\otimes\mathrm{bc}_{01})\ }
			q_{02,+}\bigl(q_{12}^\dagger A\widetilde\otimes^{\mathbf L}
			\Delta_{01,+}\mathcal O_{X^2}\bigr)\\
			&\xrightarrow{\ q_{02,+}(\mathrm{pf}_{01}\,\mathrm{sym})\ }
			q_{02,+}\Delta_{01,+}\Delta_{01}^\dagger q_{12}^\dagger A\\
			&\xrightarrow{\ \pi_{\Delta_{01},q_{12}}\,u_{q_{02},\Delta_{01}}\ }A,\\
			\mathsf l^0_A:I\star A&\xrightarrow{\ q_{02,+}(\mathrm{bc}_{12}\otimes1)\ }
			q_{02,+}\bigl(\Delta_{12,+}\mathcal O_{X^2}\widetilde\otimes^{\mathbf L}
			q_{01}^\dagger A\bigr)\\
			&\xrightarrow{\ q_{02,+}\mathrm{pf}_{12}\ }
			q_{02,+}\Delta_{12,+}\Delta_{12}^\dagger q_{01}^\dagger A\\
			&\xrightarrow{\ \pi_{\Delta_{12},q_{01}}\,u_{q_{02},\Delta_{12}}\ }A.
		\end{align*}
		Here $\mathrm{sym}$ is the symmetry of the tensor; $\mathrm{pf}_{01}$ and
		$\mathrm{pf}_{12}$ are the identifications
		\eqref{eq:internal-projection-unit} of
		Proposition~\ref{prop:internal-projection} for $f=\Delta_{01},\Delta_{12}$
		and $N=q_{12}^\dagger A,q_{01}^\dagger A$; $u$ is invertible by
		\cite[Lemma~7.8]{BodeSixOps}, since $q_{02}$ and $p_1$ are smooth; $\pi$ is the
		composition isomorphism of Lemma~\ref{lem:analytic-coefficients}; and $q_{02}\Delta_{01}$,
		$q_{12}\Delta_{01}$, $q_{02}\Delta_{12}$ and $q_{01}\Delta_{12}$ are the
		identity of $X^2$.  The natural isomorphisms $\mathsf r^0$ and $\mathsf l^0$
		show that $-\star I$ and $I\star-$ are autoequivalences of
		$\mathscr H_{\rm geom}$. Let us see why one multiplication
		$I\star I\to I$ suffices. Since $I\star(-)$ and $(-)\star I$
		are equivalences, we can recover a map uniquely from either
		of its products with $\operatorname{id}_I$. So $I$ is
		cancellable, and with an isomorphism $I\star I\to I$ it is a
		Saavedra unit \cite[Definitions~2.1 and~2.3]{KockUnits}.  By
		\cite[Proposition~2.9]{KockUnits}, this isomorphism determines
		the left and right unit constraints.
		With $\mathsf m=\mathsf r^0_I:I\star I\to I$, the
		quintuple $(\mathscr H_{\rm geom},\star,\mathsf a,I,\mathsf m)$ is
		therefore a monoidal category in the sense of
		\cite[Definition~2.1.1]{EGNO}.  Its unit constraints $\mathsf l_A$ and
		$\mathsf r_A$ \cite[(2.5)--(2.7) and Definition~2.2.1]{EGNO} are the unique natural
		isomorphisms with
		\[
		\operatorname{id}_I\star\mathsf l_A
		=(\mathsf m\star\operatorname{id}_A)\,\mathsf a^{-1}_{I,I,A},
		\qquad
		\mathsf r_A\star\operatorname{id}_I
		=(\operatorname{id}_A\star\mathsf m)\,\mathsf a_{A,I,I},
		\]
		and \cite[Proposition~2.2.3 and Corollary~2.2.5]{EGNO} give
		\[
		(\operatorname{id}_A\star\mathsf l_B)\,\mathsf a_{A,I,B}
		=\mathsf r_A\star\operatorname{id}_B,
		\qquad
		\mathsf l_I=\mathsf r_I=\mathsf m.
		\]
		
		\emph{The action unit.}  As for $\mathsf l^0$, the composite
		\[
		\Phi_I(M)=p_{1,+}\bigl(\Delta_+\mathcal O_X
		\widetilde\otimes^{\mathbf L}_{\mathcal O_{X^2}}p_0^\dagger M\bigr)
		\xrightarrow{\ p_{1,+}\mathrm{pf}_\Delta\ }p_{1,+}\Delta_+\Delta^\dagger p_0^\dagger M
		\xrightarrow{\ \pi_{\Delta,p_0}\,u_{p_1,\Delta}\ }M,
		\]
		with $\mathrm{pf}_\Delta$ the identification
		\eqref{eq:internal-projection-unit} for $f=\Delta$ and
		$N=p_0^\dagger M\in\Czero(X^2)$, shows that $U=\Phi_I$ is an
		equivalence, hence fully faithful.  Let
		$\nu=\Phi_{\mathsf m}\,\chi_{I,I}:U\circ U\to U$, and let
		$\mathsf u:U\to\operatorname{Id}$ be the unique natural isomorphism with
		$U(\mathsf u_M)=\nu_M$; it exists, is invertible and is natural because $U$ is
		fully faithful and $\nu$ is a natural isomorphism.  We prove the unit axioms
		\[
		\Phi_{\mathsf l_A}\,\chi_{I,A}=\mathsf u\,\Phi_A,\qquad
		\Phi_{\mathsf r_A}\,\chi_{A,I}=\Phi_A\,\mathsf u.
		\]
		For the first, apply $U$.  Naturality of $\chi_{I,-}$, the definition
		of $\mathsf l_A$, the associativity axiom for $(I,I,A)$ and naturality of
		$\chi_{-,A}$ give
		\begin{align*}
			U(\Phi_{\mathsf l_A}\chi_{I,A})
			&=\chi_{I,A}^{-1}\,\Phi_{\operatorname{id}\star\mathsf l_A}\,
			\chi_{I,I\star A}\,(U\chi_{I,A})\\
			&=\chi_{I,A}^{-1}\,\Phi_{\mathsf m\star\operatorname{id}}\,
			\Phi_{\mathsf a_{I,I,A}^{-1}}\,\Phi_{\mathsf a_{I,I,A}}\,
			\chi_{I\star I,A}\,(\chi_{I,I}\Phi_A)\\
			&=(\Phi_{\mathsf m}\Phi_A)\,(\chi_{I,I}\Phi_A)=\nu\,\Phi_A \\
			&=U(\mathsf u\,\Phi_A),
		\end{align*}
		and $U$ is faithful.  For $A=I$ the first axiom and $\mathsf l_I=\mathsf m$
		give $\mathsf u\,U=\nu=U \mathsf u$.  For the second, let $M=U(M')$; the components
		below are taken at $M'$ except the first and the last.  The
		associativity axiom for $(A,I,I)$, the definition of $\mathsf r_A$ and
		naturality of $\chi$ give
		\begin{align*}
			\Phi_A(\mathsf u_{UM'})&=\Phi_A(U(\mathsf u_{M'}))=\Phi_A(\Phi_{\mathsf m}\chi_{I,I})
			=\chi_{A,I}^{-1}\,\Phi_{\operatorname{id}\star\mathsf m}\,
			\chi_{A,I\star I}\,\Phi_A(\chi_{I,I})\\
			&=\chi_{A,I}^{-1}\,\Phi_{\mathsf r_A\star\operatorname{id}}\,
			\chi_{A\star I,I}\,(\chi_{A,I}U)
			=(\Phi_{\mathsf r_A}\chi_{A,I})(UM').
		\end{align*}
		Every $M$ is isomorphic to some $U(M')$, and both sides of the second
		axiom are natural in $M$; so it holds for all $M$.
	\end{proof}
	
	\begin{lemma}[Duality on bounded $\mathcal C$-complexes]
		\label{lem:bounded-duality}
		Let $Y$ be a smooth space.
		\begin{enumerate}
			\item[(i)] The duality $\mathbb D_Y$ maps $D^b_{\mathcal C}(\Dcap_Y)$ to
			itself, and the biduality transformation
			$\mathrm{bd}:\operatorname{Id}\to\mathbb D_Y\mathbb D_Y$ is invertible
			on it.  The map $\varphi\mapsto\mathbb D_Y\varphi$ is a bijection
			$\operatorname{Hom}(M,N)\to\operatorname{Hom}(\mathbb D_YN,\mathbb D_YM)$
			for $M,N\in D^b_{\mathcal C}(\Dcap_Y)$.
			\item[(ii)] For a projective morphism $f:S\to Y$ of smooth spaces,
			$f_+$ maps $D^b_{\mathcal C}(\Dcap_S)$ to $D^b_{\mathcal C}(\Dcap_Y)$.
			\item[(iii)] Let $i:S\hookrightarrow Y$ be a closed immersion of smooth
			spaces and put $i_!=\mathbb D_Yi_+\mathbb D_S$.  For
			$M\in D^b_{\mathcal C}(\Dcap_S)$, the complexes $i_+M$ and $i_!M$ lie in
			$D^b_{\mathcal C}(\Dcap_Y)$ and are supported on $S$.
		\end{enumerate}
	\end{lemma}
	\begin{proof}
		\emph{(i).}  Duality preserves $\mathcal C$-complexes and $\mathrm{bd}$ is
		an isomorphism on them \cite[Theorem~2.6(iv)]{BodeHolonomic}.
		We need a bound independent of the affinoid on which we compute
		the dual. We use the sheaf $\mathcal Ext^j$ here.
		Its vanishing between coadmissible modules for
		$j>\dim Y$ \cite[Corollary~1.2, proved as Corollary~6.24]{BodeAuslander} shows that the dual
		of a coadmissible module has amplitude in $[-\dim Y,0]$.  If $M$ has
		amplitude in $[a,b]$, we apply $\mathbb D_Y$ to the triangles
		\[
		\tau^{\leq k-1}M\longrightarrow\tau^{\leq k}M
		\longrightarrow H^k(M)[-k]\xrightarrow{+1},
		\qquad a\leq k\leq b.
		\]
		As $\mathbb D_Y(H^k(M)[-k])\simeq(\mathbb D_YH^k(M))[k]$
		has amplitude in $[-k-\dim Y,-k]$, we obtain
		\[
		\operatorname{amp}(\mathbb D_YM)\subseteq[-b-\dim Y,-a].
		\]
		For $\varphi:M\to N$, naturality of
		$\mathrm{bd}$ gives
		$\mathbb D_Y\mathbb D_Y(\varphi)\,\mathrm{bd}_M=\mathrm{bd}_N\,\varphi$, so the
		composite
		\[
		\operatorname{Hom}(M,N)\xrightarrow{\ \mathbb D_Y\ }
		\operatorname{Hom}(\mathbb D_YN,\mathbb D_YM)\xrightarrow{\ \mathbb D_Y\ }
		\operatorname{Hom}(\mathbb D_Y\mathbb D_YM,\mathbb D_Y\mathbb D_YN)
		\]
		is $\varphi\mapsto\mathrm{bd}_N\varphi\,\mathrm{bd}_M^{-1}$, a bijection.
		It follows that duality is injective on each Hom set.  To see
		surjectivity, let $\psi:\mathbb D_YN\to\mathbb D_YM$.  By the
		bijection just obtained there is a $\varphi:M\to N$ with
		$\mathbb D_Y\mathbb D_Y(\varphi)=\mathbb D_Y(\psi)$.
		Applying injectivity to the pair $(\mathbb D_YN,\mathbb D_YM)$
		gives $\mathbb D_Y(\varphi)=\psi$.
		
		\emph{(ii).}  Projective direct images preserve $\mathcal C$-complexes
		\cite[Theorem~2.6(iii)]{BodeHolonomic}, and
		Lemma~\ref{lem:bounded-diagrams}(iv) bounds them.
		
		\emph{(iii).}  By (i) and (ii), $\mathbb D_SM$, $i_+M$, $i_+\mathbb D_SM$
		and $i_!M$ lie in $D^b_{\mathcal C}$.  Let $j:U=Y\setminus S\hookrightarrow Y$
		be the complementary open immersion; by
		Lemma~\ref{lem:open-operations}(i), $j^!=j^{-1}$.  For a complex $P$ on
		$S$, $i_+P=\mathbf Ri_*(B_i\widetilde\otimes^{\mathbf L}_{\Dcap_S}P)$ and
		$j^{-1}\mathbf Ri_*=0$, as $i$ is a closed immersion; so
		$j^{-1}i_+P=0$.  The restriction $j^{-1}$ has the exact left adjoint
		$j^{\rm sh}_!$, extension by zero of sheaves, so it preserves
		K-injective complexes.  Restricting a K-injective resolution
		of the second argument of the internal Hom therefore gives
		$j^{-1}\mathbf R\mathcal Hom_{\Dcap_Y}(A,\Dcap_Y)\simeq
		\mathbf R\mathcal Hom_{\Dcap_U}(j^{-1}A,\Dcap_U)$, and with
		$j^{-1}\Omega_Y=\Omega_U$ this gives $j^{-1}\mathbb D_YA\simeq\mathbb D_Uj^{-1}A$.
		Therefore $j^{-1}i_+M=0$ and
		$j^{-1}i_!M\simeq\mathbb D_Uj^{-1}i_+\mathbb D_SM=0$.
	\end{proof}
	
	\begin{lemma}[Duality along closed immersions]
		\label{lem:closed-immersion-duality}
		Let $i:S\hookrightarrow Y$ be a closed immersion of smooth spaces, and put
		$i_!=\mathbb D_Yi_+\mathbb D_S$.
		\begin{enumerate}
			\item[(i)] Let $M\in D^b_{\mathcal C}(\Dcap_S)$, and let
			$N\in D^b_{\mathcal C}(\Dcap_Y)$ with $i^!N\in D^b_{\mathcal C}(\Dcap_S)$.
			The isomorphism
			$\mathbf R\mathcal H om_{\Dcap_Y}(i_!M,N)\simeq
			\mathbf Ri_*\mathbf R\mathcal H om_{\Dcap_S}(M,i^!N)$ of
			\cite[Theorem~6.27]{BodeAuslander} induces a bijection
			$\alpha_{M,N}:\operatorname{Hom}(i_!M,N)\to\operatorname{Hom}(M,i^!N)$,
			natural in $M$ and $N$.  The hypotheses hold for $N\in\Czero(Y)$ and for
			bounded $\mathcal C$-complexes $N$ supported on $S$.
			\item[(ii)] There is an isomorphism $\mathrm{fs}_M:i_+M\to i_!M$, natural
			in $M\in D^b_{\mathcal C}(\Dcap_S)$, such that
			\begin{equation}\label{eq:closed-shriek-comparison}
				\epsilon_i(N)\,i_+\alpha_{M,N}(\varphi)=\varphi\,\mathrm{fs}_M
				\qquad\text{for }N\in\Czero(Y)\text{ and }\varphi:i_!M\to N.
			\end{equation}
			\item[(iii)] With the biduality isomorphism
			$\mathrm{bd}_M:M\to\mathbb D_S\mathbb D_SM$,
			\[
			\mathrm{pd}_M=\mathbb D_Y(i_+\mathrm{bd}_M)\,\mathrm{fs}_{\mathbb D_SM}:
			i_+\mathbb D_SM\longrightarrow\mathbb D_Yi_+M
			\]
			is an isomorphism, natural in $M\in D^b_{\mathcal C}(\Dcap_S)$.
		\end{enumerate}
	\end{lemma}
	\begin{proof}
		Let us first construct the adjunction morphism $\alpha_{M,N}$.
		Since $i$ is projective, it satisfies condition (M1) of
		Lemma~\ref{lem:managable}. Choose the covering $(Y_\alpha)$
		of $Y$ given by part (i) of that lemma and write
		$S_\alpha=i^{-1}Y_\alpha$. The affinoids $Y_\alpha$ are
		D-regular, the spaces $S_\alpha$ have finitely many connected
		components, and the direct images along the projections
		$S_\alpha\times Y_\alpha\to Y_\alpha$ have finite cohomological
		dimension. Thus the separated morphism $i$ satisfies the
		hypotheses of \cite[Theorem~6.27]{BodeAuslander}.
		Since $i_!M\in D^b_{\mathcal C}(\Dcap_Y)$ by
		Lemma~\ref{lem:bounded-duality}(iii), we obtain a natural
		isomorphism
		\[
			\mathbf R\mathcal H om_{\Dcap_Y}(i_!M,N)
			\simeq
			\mathbf Ri_*\mathbf R\mathcal H om_{\Dcap_S}(M,i^!N).
		\]
		Applying $\mathbf R\Gamma(Y,-)$ and using the identification
		$\mathbf R\Gamma(Y,\mathbf Ri_*(-))
		\simeq\mathbf R\Gamma(S,-)$, we obtain
		\[
			\mathbf R\Gamma\bigl(
			Y,\mathbf R\mathcal H om_{\Dcap_Y}(i_!M,N)\bigr)
			\simeq
			\mathbf R\Gamma\bigl(
			S,\mathbf R\mathcal H om_{\Dcap_S}(M,i^!N)\bigr).
		\]
		By the derived tensor--Hom adjunction
		\cite[Proposition~3.35]{BodeSixOps} and the adjunction
		$p^{-1}\dashv\mathbf R\Gamma$ for the structure maps, morphisms
		in $\mathscr D_{\rm amb}$ are the morphisms from $K$ into the
		derived global sections of the internal Hom. Taking morphisms
		from $K$ in the derived category of
		$\mathcal A_{\operatorname{Sp}K}$ therefore gives the natural bijection
		$\alpha_{M,N}$ between the corresponding morphism sets in
		$\mathscr D_{\rm amb}(Y)$ and $\mathscr D_{\rm amb}(S)$.
	
		For $N\in\Czero(Y)$, the complex $i^!N$ belongs to
		$\Czero(S)$ by \cite[Corollary~4.9]{BodeHolonomic} and
		Lemma~\ref{lem:bounded-diagrams}(ii).
		When $N$ is a bounded $\mathcal C$-complex supported on $S$,
		Kashiwara's equivalence
		\cite[Proposition~9.5 and Theorem~9.6]{BodeSixOps},
		\cite[Theorem~2.6(i)]{BodeHolonomic}
		shows that $i^!N$ is a $\mathcal C$-complex, whose boundedness
		follows again from Lemma~\ref{lem:bounded-diagrams}(ii).
		This proves (i).
	
		Let us now restrict the target of the adjunction to the
		category of bounded $\mathcal C$-complexes supported on $S$.
		On this category we also have Kashiwara's adjunction, recalled
		before \eqref{eq:closed-counit}. For an object $R$ of this
		category, the two adjunctions give natural bijections
		\[
			\operatorname{Hom}(i_!M,R)
			\xrightarrow{\ \alpha_{M,R}\ }
			\operatorname{Hom}(M,i^!R)
			\xrightarrow{\ \epsilon^{\rm K}(R)\,i_+(-)\ }
			\operatorname{Hom}(i_+M,R).
		\]
		Denote their composite by $\gamma_{M,R}$.
		By Lemma~\ref{lem:bounded-duality}(iii), both $i_+M$ and
		$i_!M$ belong to the category under consideration.
		We may therefore evaluate $\gamma_{M,-}$ at $i_!M$ and set
		\[
			\mathrm{fs}_M
			:=\gamma_{M,i_!M}(\operatorname{id}_{i_!M})
			:i_+M\longrightarrow i_!M.
		\]
		By the Yoneda lemma, $\mathrm{fs}_M$ is an isomorphism and
		\begin{equation}\label{eq:supported-shriek-comparison}
			\gamma_{M,R}(\varphi)=\varphi\,\mathrm{fs}_M
		\end{equation}
		for every morphism $\varphi:i_!M\to R$.
		The naturality of this construction in $M$ can be read from
		the two expressions for $\gamma_{M',i_!M}(i_!g)$, where
		$g:M'\to M$. Indeed, the naturality of $\gamma$ and
		\eqref{eq:supported-shriek-comparison} give
		\[
			\mathrm{fs}_M\,i_+g
			=\gamma_{M',i_!M}(i_!g)
			=i_!g\,\mathrm{fs}_{M'}.
		\]
		Thus $\mathrm{fs}$ defines a natural isomorphism
		$i_+\xrightarrow{\sim}i_!$.
	
		To relate this isomorphism to the counit $\epsilon_i(N)$
		for an arbitrary $N\in\Czero(Y)$, let us consider the
		part of $N$ supported on $S$. Write
		\[
			R=R\underline\Gamma_SN,\qquad
			\varsigma_N:R\longrightarrow N
		\]
		for the first morphism of the localization triangle
		\eqref{eq:closed-localization-triangle}.
		In the construction of \eqref{eq:closed-counit} we have
		seen that $R$ is $0$-holonomic and supported on $S$,
		that $R\simeq i_+i^!N$ \cite[Corollary~4.13]{BodeHolonomic}, and that $i^!\varsigma_N$ is an
		isomorphism. Moreover, $R$ is bounded by
		Lemma~\ref{lem:bounded-diagrams}(iv).
	
		Let $j$ be the inclusion of the complement of $S$.
		Since $i_!M$ is supported on $S$, we have
		\[
		 \operatorname{Hom}(i_!M,j_+j^!N[k])
		 \simeq\operatorname{Hom}(j^!i_!M,j^!N[k])=0
		 \qquad(k=-1,0).
		\]
		The localization triangle therefore writes every
		$\varphi:i_!M\to N$ uniquely as $\varsigma_N\psi$,
		with $\psi:i_!M\to R$. By naturality,
		\[
		 \alpha_{M,N}(\varphi)
		 =i^!(\varsigma_N)\,\alpha_{M,R}(\psi).
		\]
	
		We can now apply \eqref{eq:supported-shriek-comparison}
		to $\psi$. Together with the definition of $\epsilon_i(N)$
		in \eqref{eq:closed-counit}, it gives
		\begin{align*}
			\varphi\,\mathrm{fs}_M
			&=\varsigma_N\,\psi\,\mathrm{fs}_M\\
			&=\varsigma_N\,\epsilon^{\rm K}(R)\,
			i_+\alpha_{M,R}(\psi)\\
			&=\epsilon_i(N)\,
			i_+\bigl(i^!(\varsigma_N)\,\alpha_{M,R}(\psi)\bigr)\\
			&=\epsilon_i(N)\,i_+\alpha_{M,N}(\varphi).
		\end{align*}
		This is the compatibility \eqref{eq:closed-shriek-comparison}
		of (ii).
	
		Finally, the comparison between $i_+$ and $i_!$ allows
		us to transport duality across the closed immersion.
		By Lemma~\ref{lem:bounded-duality}(i), the complex
		$\mathbb D_SM$ belongs to $D^b_{\mathcal C}(\Dcap_S)$
		and the biduality morphism $\mathrm{bd}_M$ is an
		isomorphism. Applying the comparison constructed in (ii)
		to $\mathbb D_SM$, we obtain
		\[
			\begin{tikzcd}[column sep=huge]
				i_+\mathbb D_SM
				\arrow[r,"\mathrm{fs}_{\mathbb D_SM}","\sim"']
				&
				i_!\mathbb D_SM
				\arrow[d,equal]
				\\
				\mathbb D_Yi_+M
				&
				\mathbb D_Yi_+\mathbb D_S\mathbb D_SM
				\arrow[l,"\mathbb D_Y(i_+\mathrm{bd}_M)","\sim"']
			\end{tikzcd}
		\]
		whose composite defines the isomorphism $\mathrm{pd}_M$.
		Its naturality follows from that of $\mathrm{fs}$ and
		$\mathrm{bd}$, proving (iii).
	\end{proof}
	
	\begin{example}[The two ends of the amplitude interval]\label{ex:point-amplitude}
		Let $q:\mathbb P^1\to\operatorname{Sp}K$, let $i_x$ be the inclusion
		of a rational point and put $\delta_x=i_{x,+}K$.  By
		\eqref{eq:dagger-definition}, Lemma~\ref{lem:analytic-coefficients}
		and closed Kashiwara \cite[Theorem~2.6(i)]{BodeHolonomic},
		\[
		\begin{aligned}
			q^\dagger K&\simeq\mathcal O_{\mathbb P^1},&
			q^!K&\simeq\mathcal O_{\mathbb P^1}[1],\\
			i_x^\dagger\mathcal O_{\mathbb P^1}&\simeq K,&
			i_x^!\mathcal O_{\mathbb P^1}&\simeq K[-1],\\
			i_x^\dagger\delta_x&\simeq(i_x^!\delta_x)[1]\simeq K[1],&
			i_x^!\delta_x&\simeq K.
		\end{aligned}
		\]
		Applying Lemma~\ref{lem:bounded-diagrams}(iv) to $i_x$, regarded as a closed
		immersion into $\mathbb P^0\times\mathbb P^1=\mathbb P^1$, so with $N=0$,
		puts $\delta_x$ in degree zero.  Thus the last two rows
		attain both ends of $[-1,0]$ for
		$i_x^\dagger$ and of $[0,1]$ for $i_x^!$ in
		Lemma~\ref{lem:bounded-diagrams}(ii).
		
		On the analytic affine line take $x_m=\varpi^{-m}$ for $m\geq1$.
		Form the complex with zero differentials and $\delta_{x_m}$ in degree
		$-m$.  On each affinoid the coordinate is bounded, so only finitely
		many terms survive restriction.  These finite sums of shifted point
		modules give a $\mathcal C$-complex locally.  Globally
		$H^{-m}=\delta_{x_m}\ne0$ for every $m\geq1$.  So a $\mathcal C$-complex
		need not be globally bounded.  This is why we impose global boundedness in
		$D^b_{\mathcal C}(\Dcap_Y)$ (Section~\ref{subsec:coefficient-categories}).
	\end{example}
	
	\begin{example}[The order of two steps]\label{ex:order-steps}
		With the notation of Example~\ref{ex:middle-flags}, let $k,k'$
		be the closed inclusions in $X^2$ of
		$F=\{L_2\subset V_0\}$ and $F'=\{L_0\subset V_2\}$, respectively.
		For the word $(t,s)$ the middle flag is $(L_0\subset V_2)$.
		Theorem~\ref{thm:general-gallery-comparison} therefore gives
		\[
		Q_t\star Q_s\simeq Q_{(s,t)}\simeq k_+\mathcal O_F[2],
		\qquad
		Q_s\star Q_t\simeq Q_{(t,s)}\simeq k'_+\mathcal O_{F'}[2].
		\]
		For a basis $e_1,e_2,e_3$ take
		$x_0=(Ke_1\subset Ke_1+Ke_2)$ and $x_2=(Ke_2\subset Ke_2+Ke_3)$.
		Their pair belongs to $F\setminus F'$.  On $X^2\setminus F'$ the
		second product vanishes.  Pulling the first back by the extraordinary
		inverse image along $F\setminus F'\hookrightarrow X^2\setminus F'$
		gives $\mathcal O_{F\setminus F'}[2]$ by restriction and Kashiwara.
		Thus even the two objects obtained by interchanging the factors differ.
	\end{example}
	
	\section{Localization, convolution inverses and projective duality}
	\label{sec:open}
	
	Let us consider a gallery of type $(s)$ and remove the diagonal
	from $Z_s$. The two extensions from the open orbit, with the
	shifts specified below, give the kernels $R_s^+$ and $R_s^-$.
	We shall show that they are inverse to each other under convolution.

	The localization triangles of
	Proposition~\ref{prop:intrinsic-open-triangles} relate these
	extensions to the unit $I$ and to the closed kernel $Q_s$.
	Let us first compute the square of $Q_s$. In a gallery of type
	$(s,s)$ with fixed endpoints, the intermediate flag varies in
	a projective line. The class of $1$ and one half of the first
	Chern class of the relative anticanonical bundle give a decomposition
	\[
	Q_s\star Q_s\simeq Q_s[2]\oplus Q_s
	\]
	(Theorems~\ref{thm:relative-chern-splitting}
	and~\ref{thm:global-simple-quadratic}).  By
	Lemma~\ref{lem:two-arrow-cancellation}, in order to obtain an
	isomorphism $R_s^+\star R_s^-\simeq I$ it suffices to control one
	component of each localization arrow in this decomposition.  In
	Lemma~\ref{lem:normal-gysin-residue} we determine the localization
	arrows along a section of a family of projective lines.  We then
	apply this result to the two sections which repeat one of the
	endpoint flags.  This allows us to normalize the two arrows in
	Theorem~\ref{thm:local-arrows} and to obtain the inverses in
	Theorem~\ref{thm:open-inverses}, the second one by interchanging
	the factors of $X\times X$.
	
	For the remainder of the inversion argument, the reader may pass
	directly from Lemma~\ref{lem:normal-gysin-residue} to
	Section~\ref{subsec:local-arrows}. We shall use the intervening
	comparisons between duality and inverse images in
	Section~\ref{subsec:standard-galleries} to compute products of
	the kernels $R_s^+$ on open galleries. More precisely, we use
	Lemmas~\ref{lem:unshifted-duality-comparison} and
	\ref{lem:transverse-constant-normal}, the latter relying on
	Lemma~\ref{lem:exterior-smooth-pullback}.
	
	Finally, in Section~\ref{subsec:bounded-projective-duality} we prove
	projective duality for globally bounded $\mathcal C$-complexes.  This
	will allow us to identify the standard kernels with the extraordinary
	direct images from the orbits in Corollary~\ref{cor:standard-orbit}.
	We also deduce from it that holonomic coefficients are stable under
	projective direct images, and hence under the action
	(Corollaries~\ref{cor:holonomic-images}
	and~\ref{cor:holonomic-action}).
	
	\subsection{The two extensions from the open orbit}
	\label{subsec:intrinsic-open-kernels}
	
	Fix a simple reflection $s$ and let $Z_s$, $i_s$ and $\delta_s$
	be as in Section~\ref{subsec:flag-galleries}.  Denote by
	$j_s:O_s=Z_s\setminus\delta_s(X)\hookrightarrow Z_s$ the open
	immersion.  Let us make explicit the identification of this open
	set with the corresponding orbit.  For the word $(s)$
	we have $U_{(s)}=O_s$ and $v=j_s$.  By
	Lemma~\ref{lem:open-gallery-orbit}, the restriction of $i_s$
	induces an isomorphism $\beta^\circ$ of $O_s$ onto the Bruhat
	orbit of Section~\ref{subsec:flag-galleries}, and
	$i_sj_s=\jmath_s\beta^\circ$.  From now on we will use
	$\beta^\circ$ to identify the two spaces and write $i_sj_s=\jmath_s$.
	
	Recall that $I=Q_\varnothing$ and
	$Q_s=Q_{(s)}=(i_{s,+}\mathcal O_{Z_s})[1]$ by
	Definition~\ref{def:gallery-kernels}, since $E_{(s)}=Z_s$ and
	$\beta_{(s)}=i_s$.  We put
	\[
	R_s^+=(i_{s,+}j_{s,!}\mathcal O_{O_s})[1],\qquad
	R_s^-=(i_{s,+}j_{s,+}\mathcal O_{O_s})[-1].
	\]
	Here $j_{s,!}=\mathbb D_{Z_s}j_{s,+}\mathbb D_{O_s}$, with $\mathbb D$ the duality of
	Section~\ref{subsec:coefficient-categories}.
	
	\emph{Construction of the two triangles.}  We will apply
	$(i_{s,+}-)[1]$ to the localization triangle for the diagonal
	section $\delta_s$ and to its dual.  We keep track of the
	connecting morphisms since we will later rescale the first map
	of one triangle and the second map of the other.
	
	The first projection $Z_s\to X$ is separated, so its section
	$\delta_s$ is a closed immersion.  The same holds for $i_s$, and
	$i_s\delta_s=\Delta$.  Applying Lemma~\ref{lem:gallery-geometry}
	to the word $(s)$, we see that $Z_s=E_{(s)}$ is smooth of
	dimension $n+1$ and that $\delta_s(X)=D'_1$ is a smooth divisor.
	In particular $O_s$ is smooth of dimension $n+1$.  It is separated
	and quasi-paracompact since it is the analytification of a
	separated $K$-scheme of finite type.  For $T=X,Z_s$ the integrable
	connection $\mathcal O_T$ is $0$-holonomic by
	\cite[Proposition~4.3]{BodeHolonomic}.  Being concentrated in
	degree $0$, it belongs to $\Czero(T)$.
	
	\emph{Triangles.}  We use $\operatorname{Cone}(x)=V[1]\oplus V'$ with
	differential $(v,v')\mapsto(-dv,xv+dv')$ for $x:V\to V'$, with the
	inclusion and the projection as the other two maps.  If $(x,y,z)$ is a
	distinguished triangle, so is $(x[1],y[1],-z[1])$: three rotations give
	$(-x[1],-y[1],-z[1])$, and $(\operatorname{id},-\operatorname{id},
	\operatorname{id})$ is an isomorphism from it to $(x[1],y[1],-z[1])$.
	A direct image $i_+=\mathbf Ri_*(B\widetilde\otimes_{\Dcap}-)$, with $B$
	a homotopically flat representative of $B_i$, is triangulated with the
	shift isomorphisms $\sigma_{i,-,1}$ of \eqref{eq:direct-shift}: the map
	$B\widetilde\otimes_{\Dcap}\operatorname{Cone}(x)\to
	\operatorname{Cone}(B\widetilde\otimes_{\Dcap}x)$ given by
	$b\otimes v\mapsto(-1)^{|b|}b\otimes v$ on
	$B\widetilde\otimes_{\Dcap}V[1]$ and by the identity on
	$B\widetilde\otimes_{\Dcap}V'$ is an isomorphism of complexes (both
	composites with the differential send $b\otimes(v,0)$ to
	$((-1)^{|b|+1}db\otimes v-b\otimes dv,(-1)^{|b|}b\otimes xv)$), and
	$\mathbf Ri_*$ preserves cones.  Hence a distinguished triangle $(x,y,z)$
	with first vertex $V$ gives the distinguished triangle
	\begin{equation}\label{eq:shifted-closed-image}
		\bigl((i_+x)[1],\,(i_+y)[1],\,-(\sigma_{i,V,1}\,i_+z)[1]\bigr).
	\end{equation}
	The functor $\mathbf R\mathcal H om_{\Dcap_T}(-,\Dcap_T)$ is the derived
	functor of \cite[Proposition~3.35]{BodeSixOps}, used in its bimodule form
	in \cite[Section~7.2]{BodeSixOps}; we compute it by the sheaf Hom
	complexes $\mathcal H om^\bullet(-,J)$, for a resolution $J$ of the
	bimodule $I_{\mathcal E}(\Dcap_T)$ that is K-injective as a complex in the
	Grothendieck abelian category $\operatorname{Mod}(I_{\mathcal E}(\Dcap_T))$
	\cite[Proposition~3.8 and Theorem~3.24(iv)]{BodeSixOps}, with differential
	$d\varphi=d_J\varphi-(-1)^{|\varphi|}\varphi d$.
	
	\emph{The bimodule resolution.}  Such a $J$ exists.  Put
	$R=I_{\mathcal E}(\Dcap_T)$ and $R^e=R\widetilde\otimes_{K_T}R^{\rm op}$, so that
	bimodules are left $R^e$-modules, and let
	$\mathrm{fg}:\operatorname{Mod}(R^e)\to\operatorname{Mod}(R)$ forget the
	right action.  It has the left adjoint
	\[
	\mathrm{fr}(M)=M\widetilde\otimes_{K_T}R,\qquad
	a\,(m\otimes b)\,c=am\otimes bc,
	\]
	with the mutually inverse bijections
	\begin{align*}
		&\operatorname{Hom}_{R^e}(\mathrm{fr}(M),N)\to\operatorname{Hom}_R(M,\mathrm{fg}(N)), \\
		&\quad \quad h\mapsto[m\mapsto h(m\otimes1)],\qquad \\
		&\quad f\mapsto[m\otimes b\mapsto f(m)b].
	\end{align*}
	By Lemma~\ref{lem:coefficient-category}(iii) with $h=\operatorname{id}_T$,
	$R$ is flat over $K_T$.  Thus $\mathrm{fr}$ is exact, since exactness
	of a sequence of bimodules can be checked on the underlying sheaves.
	Consequently $\mathrm{fg}$ preserves K-injective complexes.  Indeed,
	for an acyclic complex $A$
	of $R$-modules,
	\[
	\operatorname{Hom}_{\mathrm K(R)}(A,\mathrm{fg}(J))
	=\operatorname{Hom}_{\mathrm K(R^e)}(\mathrm{fr}(A),J)=0,
	\]
	since $\mathrm{fr}(A)$ is acyclic. The category of $R^e$-modules is
	Grothendieck. Indeed the underlying sheaf category is Grothendieck
	\cite[Theorem~3.24(ii)]{BodeSixOps}. The forgetful functor creates kernels,
	cokernels and filtered colimits, since tensoring by $R^e$ preserves
	colimits, and the free modules on a generating set of sheaves generate.
	Take $J$ to be a bounded below injective resolution of $R$ in this
	category. It is
	K-injective there, so $\mathrm{fg}(J)$ is K-injective in
	$\operatorname{Mod}(R)$, and the right action of $R$ on $J$ gives the
	right $\Dcap_T$-module structure of $\mathcal H om^\bullet(M,J)$.
	Restriction to admissible opens preserves K-injective complexes, as its
	left adjoint, extension by zero, is exact; so $J$ computes the local
	duals as well.
	
	Let
	$\mathrm{sh}_M:\mathbb D_T(M[-1])\to(\mathbb D_TM)[1]$ be induced by
	$\varphi\mapsto(-1)^{|\varphi|}\varphi$, where $|\varphi|$ is the degree
	in $\mathcal H om^\bullet(M[-1],J)$.  For $x:V\to V'$ we have the
	isomorphism
	\[
	\begin{aligned}
		\mathcal H om^\bullet(\operatorname{Cone}(x),J)
		&\longrightarrow\operatorname{Cone}(\mathcal H om^\bullet(x,J))[-1],\\
		(\varphi_1,\varphi_2)&\longmapsto(\varphi_2,(-1)^{|\varphi|-1}\varphi_1).
	\end{aligned}
	\]
	For the cone triangle $(x,y,z)$ of $x$, write $H=\mathcal H om^\bullet(-,J)$
	and let $q$ be the degree of $(a,b)$ in $H(\operatorname{Cone}(x))$,
	so that $a\in H(V)^{q-1}$ and $b\in H(V')^q$.
	The source and target differentials are
	\[
	 (a,b)\longmapsto(da-(-1)^qH(x)b,db),\qquad
	 (b,c)\longmapsto(db,-H(x)b-dc).
	\]
	Both composites give $(db,(-1)^qda-H(x)b)$.
	Write $F$ for this isomorphism. In the backward
	rotation of the cone triangle of $H(x)$ the first
	arrow is the negative projection. Identifying
	$H(\operatorname{Cone}(x))$ with that first vertex
	by $-F$ gives the first arrow $H(y)$. On $H(V)^q$
	the last arrow is $a\mapsto((-1)^{q+1}a,0)$.
	Thus the three arrows are
	\[
	 H(y),\qquad H(x),\qquad -H(z)[1]\,\mathrm{sh}_{V[1]}.
	\]
	Transport along isomorphisms of triangles gives
	the same formula for any distinguished triangle.
	The side change adds no sign, and $[m]$, with $m=\dim T$, adds
	$(-1)^m$ by the rule above.  So a distinguished triangle $(x,y,z)$ with
	vertices $V,V',V''$ gives the distinguished triangle
	\begin{equation}\label{eq:dual-triangle}
		\bigl(\mathbb D_Ty,\,\mathbb D_Tx,\,
		(-1)^{m+1}(\mathbb D_Tz)[1]\,\mathrm{sh}_{V[1]}\bigr)
	\end{equation}
	with vertices $\mathbb D_TV'',\mathbb D_TV',\mathbb D_TV$.
	
	\emph{The localization triangle.}  Put $N=\mathcal O_{Z_s}$.  For the
	closed immersion $\delta_s$ with complement $j_s$, the localization
	triangle \eqref{eq:closed-localization-triangle} is
	$(\varsigma_N,\rho_{j_s}(N),w_N)$, with third map
	$w_N:j_{s,+}j_s^!N\to(\mathbf R\Gamma_{\delta_s(X)}N)[1]$, and
	$\epsilon_{\delta_s}(N)=\varsigma_N\mathsf v_N$ by
	\eqref{eq:closed-counit}.  Let
	$\mathrm{so}_{\delta_s}:\delta_s^\dagger N\to\mathcal O_X$ and
	$\mathrm{so}_{j_s}:j_s^\dagger N\to\mathcal O_{O_s}$ be the isomorphisms of
	Lemma~\ref{lem:analytic-coefficients}, and let
	\[
	\vartheta_{\delta_s}=\mathrm{so}_{\delta_s}^{-1}[-1]:\mathcal O_X[-1]
	\longrightarrow(\delta_s^\dagger N)[-1]=\delta_s^!N,
	\]
	with $\delta_s^!=\delta_s^\dagger[-1]$ and $j_s^!=j_s^\dagger$ by
	Definition~\ref{def:analytic-pullback}.  Put
	\begin{align*}
		\mathrm{lc}_s&=\epsilon_{\delta_s}(N)\,\delta_{s,+}\vartheta_{\delta_s}, \\
		\mathrm{res}'_s&=j_{s,+}\mathrm{so}_{j_s}\,\rho_{j_s}(N), \\
		\partial'^-_s&=\bigl((\mathsf v_N\,\delta_{s,+}\vartheta_{\delta_s})[1]\bigr)^{-1}
		\,w_N\,(j_{s,+}\mathrm{so}_{j_s})^{-1}.
	\end{align*}
	The triple $(\mathsf v_N\,\delta_{s,+}\vartheta_{\delta_s},\operatorname{id}_N,
	(j_{s,+}\mathrm{so}_{j_s})^{-1})$ is an isomorphism from
	\begin{equation}\label{eq:diagonal-localization}
		\delta_{s,+}(\mathcal O_X[-1])
		\xrightarrow{\ \mathrm{lc}_s\ }\mathcal O_{Z_s}
		\xrightarrow{\ \mathrm{res}'_s\ }j_{s,+}\mathcal O_{O_s}
		\xrightarrow{\ \partial'^-_s\ }\bigl(\delta_{s,+}(\mathcal O_X[-1])\bigr)[1]
	\end{equation}
	to the localization triangle, so \eqref{eq:diagonal-localization} is
	distinguished.
	
	\emph{The first triangle.}  Apply \eqref{eq:shifted-closed-image} to
	\eqref{eq:diagonal-localization}, with $i=i_s$.  Its third vertex is
	$(i_{s,+}j_{s,+}\mathcal O_{O_s})[1]=R_s^-[2]$.  The isomorphism
	\[
	\begin{aligned}
		\mathrm t_{-1}:\bigl(i_{s,+}\delta_{s,+}(\mathcal O_X[-1])\bigr)[1]
		&\xrightarrow{\ (\sigma_{i_s,\delta_{s,+}\mathcal O_X,-1}\,
			i_{s,+}\sigma_{\delta_s,\mathcal O_X,-1})[1]\ }
		i_{s,+}\delta_{s,+}\mathcal O_X\\
		&\xrightarrow{\ u_{i_s,\delta_s}\ }\Delta_+\mathcal O_X=I,
	\end{aligned}
	\]
	with $u_{i_s,\delta_s}$ invertible by Lemma~\ref{lem:managable}(ii), as
	$\delta_s$ is a closed immersion, identifies the first vertex
	with $I$.  Put
	\begin{align*}
		a_s^{(0)}&=(i_{s,+}\mathrm{lc}_s)[1]\,\mathrm t_{-1}^{-1}, \\
		\mathrm{res}_s&=(i_{s,+}\mathrm{res}'_s)[1], \\
		\partial_s^-&=-\mathrm t_{-1}[1]\,
		(\sigma_{i_s,\delta_{s,+}(\mathcal O_X[-1]),1}\,i_{s,+}\partial'^-_s)[1].
	\end{align*}
	The triple $(\mathrm t_{-1},\operatorname{id},\operatorname{id})$ is an
	isomorphism from \eqref{eq:shifted-closed-image} to
	$(a_s^{(0)},\mathrm{res}_s,\partial_s^-)$, which is therefore
	distinguished.
	
	\emph{The second triangle.}  For $T=X,Z_s,O_s$, let
	$\mathrm{dc}_T:\mathbb D_T\mathcal O_T\to\mathcal O_T$ be an isomorphism;
	it exists by \cite[Proposition~7.3]{BodeSixOps} and
	$\mathcal H om_{\mathcal O_T}(\mathcal O_T,\mathcal O_T)=\mathcal O_T$.
	Lemma~\ref{lem:closed-immersion-duality}(iii), for $\delta_s$ and
	$\mathcal O_X[-1]\in D^b_{\mathcal C}(\Dcap_X)$, gives the isomorphism
	$\mathrm{pd}=\mathrm{pd}_{\mathcal O_X[-1]}:\delta_{s,+}\mathbb D_X(\mathcal O_X[-1])\to
	\mathbb D_{Z_s}\delta_{s,+}(\mathcal O_X[-1])$.  Let
	\begin{align*}
		\mathrm{dp}_s:\mathbb D_{Z_s}\delta_{s,+}(\mathcal O_X[-1])
		&\xrightarrow{\ \mathrm{pd}^{-1}\ }
		\delta_{s,+}\mathbb D_X(\mathcal O_X[-1])
		\xrightarrow{\ \delta_{s,+}\mathrm{sh}_{\mathcal O_X}\ }
		\delta_{s,+}\bigl((\mathbb D_X\mathcal O_X)[1]\bigr)\\
		&\xrightarrow{\ \delta_{s,+}(\mathrm{dc}_X[1])\ }
		\delta_{s,+}(\mathcal O_X[1]),
	\end{align*}
	and write $\partial_s^{\mathbb D}$ for the third map of
	\eqref{eq:dual-triangle} for \eqref{eq:diagonal-localization} and
	$T=Z_s$.  Put
	\begin{gather*}
		\mathrm{ext}'_s=\mathrm{dc}_{Z_s}\,\mathbb D_{Z_s}\mathrm{res}'_s\,
		(\mathbb D_{Z_s}j_{s,+}\mathrm{dc}_{O_s})^{-1},\\
		b'_s=\mathrm{dp}_s\,\mathbb D_{Z_s}\mathrm{lc}_s\,\mathrm{dc}_{Z_s}^{-1},\\
		\partial'^+_s=(\mathbb D_{Z_s}j_{s,+}\mathrm{dc}_{O_s})[1]\,
		\partial_s^{\mathbb D}\,\mathrm{dp}_s^{-1}.
	\end{gather*}
	The triple $(\mathbb D_{Z_s}j_{s,+}\mathrm{dc}_{O_s},\mathrm{dc}_{Z_s},
	\mathrm{dp}_s)$, whose first entry goes from
	$\mathbb D_{Z_s}j_{s,+}\mathcal O_{O_s}$ to
	$\mathbb D_{Z_s}j_{s,+}\mathbb D_{O_s}\mathcal O_{O_s}=j_{s,!}\mathcal
	O_{O_s}$, is an isomorphism from \eqref{eq:dual-triangle} to
	\begin{equation}\label{eq:diagonal-dual-localization}
		j_{s,!}\mathcal O_{O_s}\xrightarrow{\ \mathrm{ext}'_s\ }\mathcal O_{Z_s}
		\xrightarrow{\ b'_s\ }\delta_{s,+}(\mathcal O_X[1])
		\xrightarrow{\ \partial'^+_s\ }(j_{s,!}\mathcal O_{O_s})[1],
	\end{equation}
	which is therefore distinguished.  Apply
	\eqref{eq:shifted-closed-image} to it, with $i=i_s$; the first vertex is
	$R_s^+$.  Let
	\[
	\begin{aligned}
		\mathrm t_1:\bigl(i_{s,+}\delta_{s,+}(\mathcal O_X[1])\bigr)[1]
		&\xrightarrow{\ (\sigma_{i_s,\delta_{s,+}\mathcal O_X,1}\,
			i_{s,+}\sigma_{\delta_s,\mathcal O_X,1})[1]\ }
		(i_{s,+}\delta_{s,+}\mathcal O_X)[2]\\
		&\xrightarrow{\ u_{i_s,\delta_s}[2]\ }I[2],
	\end{aligned}
	\]
	and put
	\begin{align*}
		\mathrm{ext}_s&=(i_{s,+}\mathrm{ext}'_s)[1], \\
		b_s^{(0)}&=\mathrm t_1\,(i_{s,+}b'_s)[1], \\
		\partial_s^+&=-(\sigma_{i_s,j_{s,!}\mathcal O_{O_s},1}\,
		i_{s,+}\partial'^+_s)[1]\,\mathrm t_1^{-1}.
	\end{align*}
	The triple $(\operatorname{id},\operatorname{id},\mathrm t_1)$ is an
	isomorphism from \eqref{eq:shifted-closed-image} to
	$(\mathrm{ext}_s,b_s^{(0)},\partial_s^+)$, which is therefore
	distinguished.
	
	\begin{proposition}[Intrinsic open triangles]
		\label{prop:intrinsic-open-triangles}
		The objects $I,Q_s,R_s^+,R_s^-$ lie in $\mathscr H_{\rm geom}$, hence in
		$\Czero(X\times X)$.  The triangles
		\begin{align*}
			I\xrightarrow{a_s^{(0)}}Q_s&\xrightarrow{\ \mathrm{res}_s\ }R_s^-[2]
			\xrightarrow{\ \partial_s^-\ }I[1],\\
			R_s^+\xrightarrow{\ \mathrm{ext}_s\ }Q_s&\xrightarrow{b_s^{(0)}}I[2] \\
			&\qquad \xrightarrow{\ \partial_s^+\ }R_s^+[1]
		\end{align*}
		constructed above are distinguished.  For $c,d\in K^\times$, the triangles
		\[
		(ca_s^{(0)},\mathrm{res}_s,c^{-1}\partial_s^-),\qquad
		(\mathrm{ext}_s,db_s^{(0)},d^{-1}\partial_s^+)
		\]
		on the same vertices are isomorphic to them and hence distinguished.
	\end{proposition}
	\begin{proof}
		The two triangles are distinguished by the paragraphs \emph{The first
			triangle} and \emph{The second triangle} above.
		
		\emph{Membership.}  As $\mathscr H_{\rm geom}$ is thick and contains $I$
		and $Q_s$, the first triangle gives $R_s^-[2]$, hence $R_s^-$, and the
		second gives $R_s^+$ in $\mathscr H_{\rm geom}$.  By
		Lemma~\ref{lem:geometric-exterior-admissibility} for $r=1$,
		$\mathscr H_{\rm geom}\subset\Czero(X\times X)$.
		
		\emph{Scalars.}  If we multiply the first arrow of the first
		triangle by $c$, the square at the connecting morphism commutes because
		$c(c^{-1}\partial_s^-)=\partial_s^-$.  In the second triangle the
		corresponding equality is $(d^{-1}\partial_s^+)\,d=\partial_s^+$.
		Thus for $c,d\in K^\times$ the triples
		$(c,\operatorname{id},\operatorname{id})$ and
		$(\operatorname{id},\operatorname{id},d)$ are isomorphisms of triangles
		$(ca_s^{(0)},\mathrm{res}_s,c^{-1}\partial_s^-)\to
		(a_s^{(0)},\mathrm{res}_s,\partial_s^-)$ and
		$(\mathrm{ext}_s,b_s^{(0)},\partial_s^+)\to
		(\mathrm{ext}_s,db_s^{(0)},d^{-1}\partial_s^+)$.
	\end{proof}
	
	\subsection{The direct image for a family of projective lines}
	\label{subsec:relative-chern-splitting}
	
	Let $\nu:E\to Z$ be a $\mathbb P^1$-bundle.  On a trivializing
	open subset of $Z$ we can compute $\nu_+\mathcal O_E$ by means
	of Appendix~\ref{app:projective-line}.  In order to obtain the
	two inclusions globally, we need classes defined independently
	of the choice of a coordinate on the fibre.  We will use the
	class of $1$ and the class
	$\tfrac12 c_1^{\mathrm{dR}}(\omega_{E/Z}^{-1})$.  The factor
	one half comes from the degree of the anticanonical bundle on
	the projective line.  Let us explain how each of these de Rham
	classes gives a morphism of complexes of $\Dcap_Z$-modules.
	
	\begin{lemma}[Evaluation by means of the Spencer complex]
		\label{lem:global-spencer-evaluation}
		Let $Z$ be a smooth pure-dimensional rigid space of dimension $m$,
		with structure map $p_Z:Z\to\operatorname{Sp}K$.  For an object $N$
		of the ambient derived category of left $\Dcap_Z$-modules, put
		\[
		\mathscr H_Z(N):=
		\mathbf R\Gamma\!\left(
		Z,\mathbf R\mathcal H om_{\Dcap_Z}(\mathcal O_Z,N)\right).
		\]
		There is an isomorphism in $\mathscr D_{\rm amb}(\operatorname{Sp}K)$,
		natural in $N$,
		\begin{equation}\label{eq:global-spencer-hom}
			\mathscr H_Z(N)\simeq p_{Z,+}N[-m].
		\end{equation}
		It is the composite $\mathrm{gs}_Z^{-1}[-m]\,\mathbf R\Gamma(Z,\mathrm{sp}_N)$ of
		an isomorphism of complexes of sheaves
		\[
		\mathrm{sp}_N\colon\mathbf R\mathcal Hom_{\Dcap_Z}(\mathcal O_Z,N)
		\xrightarrow{\ \sim\ }
		\bigl(\Omega_Z\widetilde\otimes^{\mathbf L}_{\Dcap_Z}N\bigr)[-m],
		\]
		defined and natural for every ambient $N$, with $\Omega_Z$ the sheaf of
		top forms, and the isomorphism
		$\mathrm{gs}_Z\colon p_{Z,+}N\xrightarrow{\sim}
		\mathbf R\Gamma(Z,\Omega_Z\widetilde\otimes^{\mathbf L}_{\Dcap_Z}N)$ of
		\cite[Lemma~7.6]{BodeSixOps}.
		If $\nu:E\to Z$ is a morphism between smooth spaces with
		$E$ pure of dimension $m+1$, then for $N=\nu_+\mathcal O_E$ this gives
		\begin{equation}\label{eq:global-spencer-total}
			\mathscr H_Z(\nu_+\mathcal O_E)
			\simeq \mathbf R\Gamma(E,\Omega^\bullet_{E/K})[1].
		\end{equation}
		For an admissible open $U\subset Z$ with $V=\nu^{-1}U$, restriction of the
		transfer bimodule $\Dcap_{Z\leftarrow E}$ to $U$ gives an isomorphism
		$b:(\nu_+\mathcal O_E)|_U\xrightarrow{\sim}\nu_{V,+}\mathcal O_V$.  The
		comparisons \eqref{eq:global-spencer-hom} for $Z$ and $U$ commute with the restriction
		$\mathscr H_Z(N)\to\mathscr H_U(N|_U)$ and its transport
		$p_{Z,+}N\to p_{U,+}(N|_U)$ along \cite[Lemma~7.6]{BodeSixOps}, and the
		comparisons \eqref{eq:global-spencer-total} for $(Z,E)$ and $(U,V)$
		commute with the restriction
		$\mathscr H_Z(\nu_+\mathcal O_E)\to\mathscr H_U(\nu_{V,+}\mathcal O_V)$,
		formed with $b$, and $\mathbf R\Gamma(E,\Omega^\bullet_{E/K})\to
		\mathbf R\Gamma(V,\Omega^\bullet_{V/K})$.
	\end{lemma}
	\begin{proof}
		Write $\operatorname{DR}_Z(N)$ for the total de Rham complex of $N$,
		with $\Omega^j_Z\otimes_{\mathcal O_Z}N^k$ in degree $j+k$ and
		differential $d(\alpha\otimes n)=d_\nabla(\alpha\otimes n)
		+(-1)^{|\alpha|}\alpha\otimes d_Nn$, where
		$d_\nabla(\alpha\otimes n)=d\alpha\otimes n+\sum_i dz_i\wedge\alpha\otimes
		\partial_in$ in local coordinates.  The left Spencer resolution
		$P^\bullet\to\mathcal O_Z$ of \cite[Theorem~6.12]{BodeSixOps} and its side
		change $\Omega_Z\otimes_{\mathcal O_Z}P^\bullet\to\Omega_Z$
		\cite[Theorem~6.11, Corollary~6.13]{BodeSixOps}, with $\Omega_Z$ the sheaf of top forms,
		are bounded complexes of locally free differential modules
		of finite rank, on the left and on the right respectively.
		For the first one we use the sheaf Hom. Locally, each
		$\mathcal Hom_{\Dcap_Z}(P^{-j},-)$ is a finite sum of copies of
		the forgetful functor. Filtering by the finitely many Spencer
		degrees shows that $\mathcal Hom^\bullet_{\Dcap_Z}(P^\bullet,-)$
		preserves quasi-isomorphisms even on unbounded complexes.
		For a K-injective resolution $N\to J$ we may replace
		$\mathcal O_Z$ by $P^\bullet$ in the internal Hom into $J$.
		Let $C$ be the cone of $P^\bullet\to\mathcal O_Z$, an acyclic
		complex, let $W\subset Z$ be an admissible open and let $G$ be
		a small flat projective of Lemma~\ref{lem:coefficient-category}(i).
		Restriction to $W$ preserves K-injectives, since its left
		adjoint, extension by zero, is exact. As $G$ is flat, the
		complex $G\widetilde\otimes_KC|_W$ is acyclic. Since
		$\operatorname{Hom}_{\mathcal V}(G,-)$ is exact, the tensor--Hom
		adjunction gives, for every $n$,
		\[
		\operatorname{Hom}_{\mathcal V}\bigl(G,
		H^n\Gamma(W,\mathcal Hom^\bullet_{\Dcap_Z}(C,J))\bigr)
		\simeq\operatorname{Hom}_{\mathrm K(\Dcap_W)}
		\bigl(G\widetilde\otimes_KC|_W,J|_W[n]\bigr)=0 .
		\]
		The objects $G$ detect zero objects. So the cohomology presheaves
		of $\mathcal Hom^\bullet_{\Dcap_Z}(C,J)$ vanish, and so do the
		cohomology sheaves.
		On the right the same finite filtration gives homotopical
		flatness of $\Omega_Z\otimes_{\mathcal O_Z}P^\bullet$.
		Let us write out the two identifications.
		Choose local \'etale coordinates $z_1,\ldots,z_m$, with commuting
		derivations $\partial_i$, and put
		$dz=dz_1\wedge\cdots\wedge dz_m$.
		For $I=\{i_1<\cdots<i_j\}$, the left Spencer resolution has
		$P^{-j}=\Dcap_Z\otimes_{\mathcal O_Z}\bigwedge^jT_Z$ and
		\[
		d_P(A\otimes\partial_I)
		=\sum_{r=1}^j(-1)^{r+1}
		A\partial_{i_r}\otimes\partial_{I\setminus i_r}.
		\]
		Use the graded Hom differential
		$d_{\operatorname{Hom}}\varphi=d_N\varphi-(-1)^{|\varphi|}\varphi d_P$.
		A component $\varphi:P^{-j}\to N^k$ has total degree $j+k$.
		Its image in the de Rham double complex is
		\[
		\varphi\longmapsto
		(-1)^{jk+j(j+1)/2}
		\sum_{|I|=j}dz_I\otimes\varphi(1\otimes\partial_I).
		\]
		Indeed, if $\mathrm{sg}_{j,k}=(-1)^{jk+j(j+1)/2}$, then
		\[
		\mathrm{sg}_{j,k+1}=(-1)^j\mathrm{sg}_{j,k},\qquad
		\mathrm{sg}_{j+1,k}(-1)^{j+k+1}=\mathrm{sg}_{j,k}.
		\]
		These are respectively the compatibility identities for the
		coefficient differential and the Spencer differential.
		The latter differential has de Rham coefficient
		$\sum_{r=1}^{j+1}(-1)^{r+1}
		\partial_{i_r}\varphi(1\otimes\partial_{I\setminus i_r})$.
		Thus the image of $d_{\operatorname{Hom}}\varphi$ is the
		differential of $\operatorname{DR}_Z(N)$ applied to the image of
		$\varphi$.  The identification
		\[
		 \mathcal Hom_{\Dcap_Z}(P^{-j},N^k)
		 \simeq\mathcal Hom_{\mathcal O_Z}(\bigwedge^j T_Z,N^k)
		 \simeq\Omega^j_Z\otimes_{\mathcal O_Z} N^k
		\]
		is intrinsic and $\mathrm{sg}_{j,k}$ depends only on the
		degrees. Thus the local identifications glue.
		
		For the derived tensor, use $\Omega_Z\otimes_{\mathcal O_Z}P^\bullet$.
		In the side change $(\omega\otimes m)\xi=\omega\xi\otimes m-\omega\otimes\xi m$,
		and $dz\cdot\partial_i=-L_{\partial_i}dz=0$, so
		$dz\otimes(\partial_i\otimes v)=-(dz\otimes(1\otimes v))\partial_i$.
		Hence, after tensoring with $N$, the exterior-degree-$j$ term is
		$\Omega_Z\otimes_{\mathcal O_Z}\bigwedge^jT_Z
		\otimes_{\mathcal O_Z}N$ in Spencer degree $-j$, and its Spencer
		differential on a coefficient $n$ is
		\[
		\delta(dz\otimes\partial_I\otimes n)
		=\sum_{r=1}^j(-1)^r
		dz\otimes\partial_{I\setminus i_r}
		\otimes\partial_{i_r}n.
		\]
		In passing to right modules we have a top form and $j$ vector
		fields.  Contracting the form successively with these fields
		leaves a form of degree $m-j$.  To make the contraction commute with the shifted
		differential, we put
		\[
		c_j(dz\otimes\partial_I\otimes n)
		=(-1)^{j(m-1)}
		\iota_{\partial_{i_1}}\cdots
		\iota_{\partial_{i_j}}(dz)\otimes n .
		\]
		This maps to the form-degree-$m-j$ term of
		$\operatorname{DR}_Z(N)[m]$, in the same total degree.
		To check the differential, write
		\[
		\iota_{\partial_{i_1}}\cdots
		\iota_{\partial_{i_j}}(dz)
		=(-1)^{t_I}\,dz_{I^c},
		\qquad
		t_I=\textstyle\sum_r(i_r-1).
		\]
		The coefficient of
		$dz_{(I\setminus i_r)^c}\otimes\partial_{i_r}n$
		in $c_{j-1}\delta$ has sign
		$(-1)^{r+(j-1)(m-1)+i_r-1+t_I}$.
		Its sign in $(-1)^m d_\nabla c_j$ is
		$(-1)^{m+j(m-1)+i_r-r+t_I}$.
		Subtracting the second exponent from the first we obtain
		$2r-2m$, so the signs agree.  For the coefficient differential
		we have the sign $(-1)^m(-1)^{m-j}=(-1)^j$ on the target, which
		is the tensor-totalization sign on the source.  We have proved
		that $c_\bullet$ is an isomorphism of complexes in our coordinates.
		Exterior contraction and the identification
		$(\Omega_Z\otimes(\Dcap_Z\otimes\bigwedge^jT_Z))\widetilde\otimes_{\Dcap_Z}N
		\simeq\Omega_Z\otimes\bigwedge^jT_Z\otimes N$ are intrinsic, so these
		local identifications glue.  We obtain
		\[
		\mathbf R\mathcal H om_{\Dcap_Z}(\mathcal O_Z,N)
		\simeq\operatorname{DR}_Z(N),\qquad
		\Omega_Z\widetilde\otimes^{\mathbf L}_{\Dcap_Z}N
		\simeq\operatorname{DR}_Z(N)[m].
		\]
		Write
		$\mathrm{sp}_N\colon\mathbf R\mathcal Hom_{\Dcap_Z}(\mathcal O_Z,N)\xrightarrow{\sim}
		\bigl(\Omega_Z\widetilde\otimes^{\mathbf L}_{\Dcap_Z}N\bigr)[-m]$
		for the composite of the first identification and the inverse of the second,
		shifted by $-m$; it is natural in $N$ and is the sheaf isomorphism
		of the statement.
		By \cite[Lemma~7.6]{BodeSixOps}, with transfer bimodule
		$\Omega_Z$ for $p_Z$, there is an isomorphism
		$\mathrm{gs}_Z\colon p_{Z,+}N\xrightarrow{\sim}
		\mathbf R\Gamma(Z,\Omega_Z\widetilde\otimes^{\mathbf L}_{\Dcap_Z}N)$,
		natural in $N$, and likewise $\mathrm{gs}_W$ for every smooth space $W$.
		The comparison is therefore
		\[
		\mathrm{hc}_N\colon
		\mathscr H_Z(N)
		\xrightarrow{\ \mathbf R\Gamma(Z,\mathrm{sp}_N)\ }
		\mathbf R\Gamma\bigl(Z,\Omega_Z\widetilde\otimes^{\mathbf L}_{\Dcap_Z}N\bigr)[-m]
		\xrightarrow{\ \mathrm{gs}_Z^{-1}[-m]\ }
		p_{Z,+}N[-m].
		\]
		This proves \eqref{eq:global-spencer-hom}; the shift compensates
		for the degrees $j-m$ of the right Spencer tensor.
		
		\emph{Composition.} The transfer bimodules of $p_Z$ and $p_E$ are
		$\Omega_Z$ and $\Omega_E$. Let us construct on $Z$ the comparison
		which enters \cite[Lemma~7.7]{BodeSixOps}. It is the morphism
		\begin{align*}
			&\mathrm{di}_{Z,E}\colon
			\Omega_Z\widetilde\otimes^{\mathbf L}_{\Dcap_Z}\nu_+\mathcal O_E
			\longrightarrow
			\mathbf R\nu_*\bigl(\Omega_E\widetilde\otimes^{\mathbf L}_{\Dcap_E}\mathcal O_E\bigr)
		\end{align*}
		obtained from the projection morphism
		\[
		\Omega_Z\widetilde\otimes^{\mathbf L}_{\Dcap_Z}\mathbf R\nu_*\mathcal M\to
		\mathbf R\nu_*\bigl(\nu^{-1}\Omega_Z\widetilde\otimes^{\mathbf L}_{\nu^{-1}\Dcap_Z}
		\mathcal M\bigr),
		\]
		for
		$\mathcal M=\Dcap_{Z\leftarrow E}\widetilde\otimes^{\mathbf L}_{\Dcap_E}\mathcal O_E$,
		and the transfer isomorphism
		\[
		\nu^{-1}\Omega_Z\widetilde\otimes^{\mathbf L}_{\nu^{-1}\Dcap_Z}
		\Dcap_{Z\leftarrow E}\simeq\Omega_E.
		\]
		To see the last identification, undo the change of side on
		$Z$. The pairing becomes
		\[
		 \Omega_E\otimes_{\mathcal O_E}
		 \bigl(T_\nu\widetilde\otimes^{\mathbf L}_{\nu^{-1}\Dcap_Z}
		               \nu^{-1}\mathcal O_Z\bigr)
		 \xrightarrow{\ 1\otimes\mathrm{so}_\nu\ }\Omega_E
		\]
		with its right action, by Lemma~\ref{lem:analytic-coefficients}.
		For the projection morphism resolve $\Omega_Z$ on the right
		by $\Omega_Z\otimes_{\mathcal O_Z}P^\bullet$. On a coordinate
		open each term is a finite free right module. The projection
		morphism for such a term is the identity on a finite sum of
		copies of $\mathbf R\nu_*\mathcal M$ under the free
		identifications, by adjunction. Filtering the bounded
		resolution by its terms proves that $\mathrm{di}_{Z,E}$ is
		invertible already on $Z$. Since $p_Z$ is smooth, the
		resulting isomorphism of \cite[Lemma~7.8]{BodeSixOps} is
		\[
		\kappa=\mathrm{gs}_E^{-1}\circ\mathrm{cp}\circ
		\mathbf R\Gamma(Z,\mathrm{di}_{Z,E})\circ\mathrm{gs}_Z\colon
		p_{Z,+}\nu_+\mathcal O_E\xrightarrow{\sim}p_{E,+}\mathcal O_E,
		\]
		where $\mathrm{cp}\colon\mathbf R\Gamma(Z,\mathbf R\nu_*-)\simeq
		\mathbf R\Gamma(E,-)$ is the composition isomorphism
		\cite[Lemma~3.45]{BodeSixOps} computed on K-injective resolutions.
		Its naturality gives
		\[
		\mathrm{cp}\,\mathbf R\Gamma(Z,\mathbf R\nu_*\varphi)
		=\mathbf R\Gamma(E,\varphi)\,\mathrm{cp}.
		\]
		
		\emph{Total comparison.}  Let us apply the second identification
		on $E$ itself.  We used only smoothness and purity of dimension
		in its construction, so we may replace $m$ by $m+1$ and take
		$N=\mathcal O_E$.  Since
		$\operatorname{DR}_E(\mathcal O_E)=\Omega^\bullet_{E/K}$, we obtain
		an isomorphism
		$c^E\colon\Omega_E\widetilde\otimes^{\mathbf L}_{\Dcap_E}\mathcal O_E
		\xrightarrow{\sim}\Omega^\bullet_{E/K}[m+1]$.  The comparison
		\eqref{eq:global-spencer-total} is the composite $\mathrm{gc}_{Z,E}$ of
		\begin{align*}
			\mathscr H_Z(\nu_+\mathcal O_E)
			&\xrightarrow{\ \mathrm{hc}_{\nu_+\mathcal O_E}\ }p_{Z,+}\nu_+\mathcal O_E[-m]
			&&\text{by \eqref{eq:global-spencer-hom}}\\
			&\xrightarrow{\ \kappa[-m]\ }p_{E,+}\mathcal O_E[-m]
			&&\text{\cite[Lemma~7.8]{BodeSixOps}}\\
			&\xrightarrow{\ \mathrm{gs}_E[-m]\ }\mathbf R\Gamma\bigl(E,
			\Omega_E\widetilde\otimes^{\mathbf L}_{\Dcap_E}\mathcal O_E\bigr)[-m]
			&&\text{\cite[Lemma~7.6]{BodeSixOps}}\\
			&\xrightarrow{\ \mathbf R\Gamma(E,c^E)[-m]\ }
			\mathbf R\Gamma(E,\Omega^\bullet_{E/K})[m+1][-m]
			&&\text{$c^E$}\\
			&\ =\ \mathbf R\Gamma(E,\Omega^\bullet_{E/K})[1].
		\end{align*}
		Define the isomorphism in the derived category of sheaves on $Z$
		\begin{align*}
			&\mathrm{dh}_{Z,E}=\mathbf R\nu_*(c^E)[-m]\circ\mathrm{di}_{Z,E}[-m]\circ \\
			&\quad \mathrm{sp}_{\nu_+\mathcal O_E}\colon \\
			&\quad \mathbf R\mathcal Hom_{\Dcap_Z}(\mathcal O_Z,\nu_+\mathcal O_E) \\
			&\quad \xrightarrow{\sim}\mathbf R\nu_*\Omega^\bullet_{E/K}[1].
		\end{align*}
		Substituting $\mathrm{hc}_{\nu_+\mathcal O_E}$ and $\kappa$, the factors
		$\mathrm{gs}_Z\mathrm{gs}_Z^{-1}$ and $\mathrm{gs}_E\mathrm{gs}_E^{-1}$ cancel, and
		naturality of $\mathrm{cp}$ gives
		\begin{align*}
			&\mathrm{gc}_{Z,E} \\
			&\quad =\mathbf R\Gamma(E,c^E)[-m]\circ\mathrm{cp}[-m]\circ \\
			&\quad \mathbf R\Gamma(Z,\mathrm{di}_{Z,E})[-m]\circ \\
			&\quad \mathbf R\Gamma(Z,\mathrm{sp}_{\nu_+\mathcal O_E}) \\
			&\quad =\mathrm{cp}\circ\mathbf R\Gamma(Z,\mathrm{dh}_{Z,E}).
		\end{align*}
		
		\emph{Restriction.}  Let $U\subset Z$ be admissible open, $V=\nu^{-1}U$
		and $\nu_V=\nu|_V\colon V\to U$; then $U$ and $V$ are pure of dimensions
		$m$ and $m+1$.  Restriction to an admissible open is exact, commutes with
		$\nu^{-1}$ and with $\widetilde\otimes$, satisfies
		$(\mathbf R\nu_*\mathcal G)|_U=\mathbf R\nu_{V,*}(\mathcal G|_V)$, and
		carries $\Omega_Z$, $P^\bullet$, $\Dcap_{Z\leftarrow E}$ and $\Omega_E$ to
		$\Omega_U$, the Spencer resolution of $\mathcal O_U$,
		$\Dcap_{U\leftarrow V}$ and $\Omega_V$.  Hence
		$\mathbf R\mathcal Hom_{\Dcap_Z}(\mathcal O_Z,N)|_U=
		\mathbf R\mathcal Hom_{\Dcap_U}(\mathcal O_U,N|_U)$, and these
		restriction isomorphisms give the isomorphism $b$ of the statement.
		The identifications $\varphi\mapsto\mathrm{sg}_{j,k}\sum_Idz_I\otimes
		\varphi(1\otimes\partial_I)$ and $c_\bullet$ are given by intrinsic
		formulas, so $\mathrm{sp}_N|_U=\mathrm{sp}_{N|_U}$ and $c^E|_V=c^V$; the projection
		morphism and the transfer isomorphism are built from the restricted data,
		so $\mathrm{di}_{Z,E}|_U=\mathrm{di}_{U,V}\circ(\Omega_U\widetilde\otimes^{\mathbf L}b)$.
		Therefore
		\[
		\mathrm{dh}_{Z,E}|_U=\mathrm{dh}_{U,V}\circ
		\mathbf R\mathcal Hom_{\Dcap_U}(\mathcal O_U,b).
		\]
		Let $\mathrm r_U\colon\mathbf R\Gamma(Z,-)\to\mathbf R\Gamma(U,(-)|_U)$
		and $\mathrm r_V$ be the restriction maps.  They are natural,
		$\mathrm r_U\,\mathbf R\Gamma(Z,\varphi)=\mathbf R\Gamma(U,\varphi|_U)\,\mathrm r_U$,
		and $\mathrm r_V\,\mathrm{cp}=\mathrm{cp}_{U,V}\,\mathrm r_U$.
		Indeed, extension by zero for an admissible open immersion
		is exact. It is left adjoint to restriction and preserves
		monomorphisms, as we may first extend presheaves by zero
		and then sheafify. Thus restriction preserves K-injectives.
		On a K-injective resolution both routes are restriction
		from $E$ to $V$. With $\mathscr H_U(b)=
		\mathbf R\Gamma(U,\mathbf R\mathcal Hom_{\Dcap_U}(\mathcal O_U,b))$,
		\begin{align*}
			\mathrm r_V\,\mathrm{gc}_{Z,E}
			&=\mathrm r_V\,\mathrm{cp}\,\mathbf R\Gamma(Z,\mathrm{dh}_{Z,E})\\
			&=\mathrm{cp}_{U,V}\,\mathrm r_U\,\mathbf R\Gamma(Z,\mathrm{dh}_{Z,E})\\
			&=\mathrm{cp}_{U,V}\,\mathbf R\Gamma(U,\mathrm{dh}_{Z,E}|_U)\,\mathrm r_U\\
			&=\mathrm{cp}_{U,V}\,\mathbf R\Gamma(U,\mathrm{dh}_{U,V})\, \mathscr H_U(b)\,\mathrm r_U \\
			&=\mathrm{gc}_{U,V}\,\mathscr H_U(b)\,\mathrm r_U,
		\end{align*}
		that is, the square
		\[
		\begin{tikzcd}
			\mathscr H_Z(\nu_+\mathcal O_E) \arrow[r,"\mathrm{gc}_{Z,E}"]
			\arrow[d,"\mathscr H_U(b)\,\mathrm r_U"']
			& \mathbf R\Gamma(E,\Omega^\bullet_{E/K})[1] \arrow[d,"\mathrm r_V"] \\
			\mathscr H_U(\nu_{V,+}\mathcal O_V) \arrow[r,"\mathrm{gc}_{U,V}"]
			& \mathbf R\Gamma(V,\Omega^\bullet_{V/K})[1]
		\end{tikzcd}
		\]
		commutes.  For \eqref{eq:global-spencer-hom}, put
		$\mathrm r^{\rm p}_U=\mathrm{gs}_U^{-1}\,\mathrm r_U\,\mathrm{gs}_Z\colon p_{Z,+}N\to
		p_{U,+}(N|_U)$, the transport of $\mathrm r_U$ along
		\cite[Lemma~7.6]{BodeSixOps}.  Then
		\begin{align*}
			&\mathrm r^{\rm p}_U[-m]\,\mathrm{hc}_N \\
			&\quad =\mathrm{gs}_U^{-1}[-m]\,\mathrm r_U\,\mathbf R\Gamma(Z,\mathrm{sp}_N) \\
			&\quad =\mathrm{gs}_U^{-1}[-m]\,\mathbf R\Gamma(U,\mathrm{sp}_{N|_U})\,\mathrm r_U \\
			&\quad =\mathrm{hc}_{N|_U}\,\mathrm r_U,
		\end{align*}
		that is, the square
		\[
		\begin{tikzcd}
			\mathscr H_Z(N) \arrow[r,"\mathrm{hc}_N"] \arrow[d,"\mathrm r_U"']
			& p_{Z,+}N[-m] \arrow[d,"{\mathrm r^{\rm p}_U[-m]}"] \\
			\mathscr H_U(N|_U) \arrow[r,"\mathrm{hc}_{N|_U}"]
			& p_{U,+}(N|_U)[-m]
		\end{tikzcd}
		\]
		commutes.
	\end{proof}
	
	\emph{Morphisms from the unit.}  Let $Z$ be a smooth rigid $K$-space with
	structure map $p_Z$, let $K_Z=p_Z^{-1}K$, and for
	$N\in\mathscr D_{\rm amb}(Z)$ let $\mathscr H_Z(N)$ be as in
	Lemma~\ref{lem:global-spencer-evaluation}.  Let
	$\mathrm{un}_Z:K\to\mathscr H_Z(\mathcal O_Z)$ be the composite of
	$K\to\Gamma(Z,\mathcal Hom_{\Dcap_Z}(\mathcal O_Z,\mathcal O_Z))$,
	$1\mapsto1_{\mathcal O_Z}$, and the canonical map from sections to derived
	sections.  Since $\mathbf R\mathcal Hom_{\Dcap_Z}(\mathcal O_Z,-)$ and
	$\mathbf R\Gamma(Z,-)$ are triangulated,
	$\mathscr H_Z(N[k])=\mathscr H_Z(N)[k]$.
	For every integer $k$ the map
	\begin{equation}\label{eq:hom-from-unit}
		\begin{gathered}
			\mathrm h^Z_k:\operatorname{Hom}_{\mathscr D_{\rm amb}(Z)}(\mathcal O_Z[k],N)
			\longrightarrow
			\operatorname{Hom}_{\mathscr D_{\rm amb}(\operatorname{Sp}K)}
			(K[k],\mathscr H_Z(N)),
			\\
			\varphi\longmapsto\mathscr H_Z(\varphi)\,\mathrm{un}_Z[k],
		\end{gathered}
	\end{equation}
	is bijective.  Indeed, the constant presheaf with value $K$ is the unit for
	presheaves \cite[Lemma~3.19(iii)]{BodeSixOps}, and sheafification is
	strong monoidal \cite[Lemma~3.20]{BodeSixOps}; hence its sheafification
	$K_Z$ is the unit of the closed symmetric monoidal structure on sheaves,
	tensoring with it is the identity functor, and
	$\mathcal O_Z=K_Z\widetilde\otimes_K\mathcal O_Z$.  The derived
	tensor--Hom adjunction \cite[Proposition~3.35]{BodeSixOps} and the
	adjunction $p_Z^{-1}\dashv\mathbf Rp_{Z,*}=\mathbf R\Gamma(Z,-)$, with
	$p_Z^{-1}$ exact, give bijections, natural in $N$,
	\[
	\operatorname{Hom}(\mathcal O_Z[k],N)
	\simeq\operatorname{Hom}\bigl(K_Z[k],
	\mathbf R\mathcal Hom_{\Dcap_Z}(\mathcal O_Z,N)\bigr)
	\simeq\operatorname{Hom}\bigl(K[k],\mathscr H_Z(N)\bigr).
	\]
	For $N=\mathcal O_Z[k]$ the composite sends $1_{\mathcal O_Z[k]}$ to its
	adjunct, which is $\mathrm{un}_Z[k]$ by the definition of $\mathrm{un}_Z$.  For
	$\varphi:\mathcal O_Z[k]\to N$, naturality in $N$ applied to
	$1_{\mathcal O_Z[k]}$ gives $\varphi\mapsto\mathscr H_Z(\varphi)\,\mathrm{un}_Z[k]$,
	so the composite is $\mathrm h^Z_k$.
	
	\emph{The Chern cocycle.}  Let $E$ be a smooth quasi-compact separated
	rigid $K$-space and $\mathfrak E=(E_i)_{i\in I}$ a finite cover of $E$ by
	affinoid subdomains.  Each $E_{i_0\cdots i_p}=E_{i_0}\cap\cdots\cap
	E_{i_p}$ is an intersection of affinoid subdomains of a separated space,
	hence affinoid.  Let $T^\bullet(\mathfrak E)$ be the total complex of
	alternating \v Cech cochains of $\Omega^\bullet_{E/K}$ (cochains with
	$x_{i_{\mathfrak s(0)}\cdots i_{\mathfrak s(p)}}=\operatorname{sgn}(\mathfrak s)\,x_{i_0\cdots
		i_p}$ for every permutation $\mathfrak s$ of $\{0,\ldots,p\}$, and $x=0$ when an index repeats):
	\[
	T^n(\mathfrak E)\subset\bigoplus_{p+q=n}
	\prod_{i_0,\dots,i_p}\Omega^q_{E/K}(E_{i_0\cdots i_p}),
	\qquad
	D=\delta+(-1)^pd\ \text{ on \v Cech degree }p,
	\]
	with $(\delta x)_{i_0\cdots i_{p+1}}
	=\sum_{k=0}^{p+1}(-1)^kx_{i_0\cdots\widehat{i_k}\cdots i_{p+1}}$; thus
	$(\delta f)_{ij}=f_j-f_i$.  Each $\Omega^q_{E/K}$ is coherent, so its
	\v Cech complex for a finite affinoid cover of an affinoid is a strictly
	exact complex of Banach spaces and stays exact after bornologification
	\cite[\S6.2, before Definition~6.2; Lemma~4.4]{BodeSixOps}.
	Let $G$ run through the small projectives of
	Lemma~\ref{lem:coefficient-category}(i). The functors
	$\mathsf h_G$ of the proof of Lemma~\ref{lem:managable}(i)
	are exact and preserve injectives. They carry these augmented
	\v Cech complexes to exact complexes of abelian groups.
	Finite affinoid coverings are cofinal on each affinoid and
	the intersections are affinoid by separatedness. Hence for
	every affinoid $W$ of $E$ and $t>0$, \cite[Tag~03F9]{Stacks}
	gives
	\[
	 \operatorname{Hom}_{\mathcal V}
	 (G,H^t(W,\Omega^q_{E/K}))
	 \simeq H^t(W,\mathsf h_G\Omega^q_{E/K})=0.
	\]
	Since the $G$ detect zero objects, the intersections are
	acyclic for each $\Omega^q_{E/K}$. Applying the augmented
	\v Cech resolution to a resolution by injectives, and
	filtering by the finitely many form degrees, we obtain
	the comparison used in the proof of
	\cite[Lemma~7.10]{BodeSixOps},
	$T^\bullet(\mathfrak E)\simeq\mathbf R\Gamma(E,\Omega^\bullet_{E/K})$ in
	$\mathscr D_{\rm amb}(\operatorname{Sp}K)$.  For a refinement
	$\mathfrak E'$ with refinement map $\mathsf d:I'\to I$, the restriction
	$(\mathsf d^* x)_{k_0\cdots k_p}
	=x_{\mathsf d(k_0)\cdots\mathsf d(k_p)}|_{E'_{k_0\cdots k_p}}$ commutes with
	these isomorphisms, by naturality of the \v Cech comparison.
	
	Let $\mathcal L$ be a line bundle on $E$.  Choose $\mathfrak E$ so that
	$\mathcal L|_{E_i}$ has a frame $\mathfrak f_i$, and write
	$\mathfrak f_j=g_{ij}\mathfrak f_i$ on $E_{ij}$ with
	$g_{ij}\in\mathcal O(E_{ij})^\times$.  Then $g_{ii}=1$; on $E_{ijk}$,
	$\mathfrak f_k=g_{jk}\mathfrak f_j=g_{jk}g_{ij}\mathfrak f_i$, so
	$g_{ik}=g_{ij}g_{jk}$, and $g_{ji}=g_{ij}^{-1}$.  Hence
	\begin{equation}\label{eq:chern-cocycle}
		c_1(\mathfrak E,\mathfrak f)=\bigl(d\log g_{ij}\bigr)_{i,j}
		\in T^2(\mathfrak E)
	\end{equation}
	is alternating, of \v Cech degree one, and
	$Dc_1(\mathfrak E,\mathfrak f)
	=\delta c_1(\mathfrak E,\mathfrak f)-d\,c_1(\mathfrak E,\mathfrak f)=0$:
	\begin{align*}
		\bigl(\delta\,d\log g\bigr)_{ijk}
		&=d\log g_{jk}-d\log g_{ik}+d\log g_{ij}
		=d\log\frac{g_{ij}g_{jk}}{g_{ik}}=0,\\
		d\bigl(d\log g_{ij}\bigr)
		&=d\bigl(g_{ij}^{-1}dg_{ij}\bigr)
		=-g_{ij}^{-2}\,dg_{ij}\wedge dg_{ij}=0.
	\end{align*}
	If $\mathfrak f'_i=w_i\mathfrak f_i$ with $w_i\in\mathcal O(E_i)^\times$,
	then $\mathfrak f'_j=w_jg_{ij}\mathfrak f_i
	=w_i^{-1}g_{ij}w_j\,\mathfrak f'_i$, so $g'_{ij}=w_i^{-1}g_{ij}w_j$.  For
	$y=(d\log w_i)_i\in T^1(\mathfrak E)$, of \v Cech degree zero,
	\[
	c_1(\mathfrak E,\mathfrak f')-c_1(\mathfrak E,\mathfrak f)
	=\bigl(d\log w_j-d\log w_i\bigr)_{i,j}
	=\delta y
	=Dy,
	\]
	since $dy=0$.  For a refinement, $\mathsf d^* c_1(\mathfrak E,\mathfrak f)
	=c_1(\mathfrak E',\mathfrak f')$ with
	$\mathfrak f'_k=\mathfrak f_{\mathsf d(k)}|_{E'_k}$, and two covers have the
	common refinement $(E_i\cap E'_k)_{(i,k)}$.  Let
	$c_1^{\mathrm{dR}}(\mathcal L)$ denote the resulting morphism
	from $K$ to $H^2(\mathbf R\Gamma(E,\Omega^\bullet_{E/K}))$
	in the left heart. Equivalently, it is a morphism
	$K[-2]\to\mathbf R\Gamma(E,\Omega^\bullet_{E/K})$, since
	$K=P_{\{*\}}$ is projective by
	Lemma~\ref{lem:coefficient-category}(i).
	The cochain $y$ above gives a homotopy between the maps
	defined by the two choices of frames. Passage to a common
	refinement proves independence of the covering as well.
	
	\begin{theorem}[Splitting for a $\mathbb P^1$-bundle]
		\label{thm:relative-chern-splitting}
		Let $Z$ be a smooth quasi-compact separated rigid $K$-space, pure of
		dimension $m$, and let $\nu:E\to Z$ be a smooth projective morphism
		such that $Z$ has an admissible cover $\{W_i\}$ with isomorphisms
		over $W_i$ from $\nu^{-1}W_i$ to $W_i\times_K\mathbb P^1_K$.
		Write $N=\nu_+\mathcal O_E$ and
		$\mathsf c_\nu=\tfrac12c_1^{\mathrm{dR}}(\omega_{E/Z}^{-1})$.  Through
		\eqref{eq:global-spencer-total} and \eqref{eq:hom-from-unit}, the classes
		$1$ and $\mathsf c_\nu$ define morphisms in $\mathscr D_{\rm amb}(Z)$
		\[
		\iota_0:\mathcal O_Z[1]\longrightarrow N,
		\qquad
		\iota_2:\mathcal O_Z[-1]\longrightarrow N,
		\]
		and
		\begin{equation}\label{eq:relative-chern-splitting}
			(\iota_0,\iota_2):
			\mathcal O_Z[1]\oplus\mathcal O_Z[-1]
			\xrightarrow{\sim}N
		\end{equation}
		is an isomorphism.  Let $\iota^0:N\to\mathcal O_Z[1]$ and
		$\iota^2:N\to\mathcal O_Z[-1]$ be the components of its inverse, so that
		\[
		\iota^a\iota_b=\delta_{ab}\,1,\qquad
		\iota_0\iota^0+\iota_2\iota^2=1_N\qquad(a,b\in\{0,2\}).
		\]
		For a quasi-compact admissible open $U\subset Z$, with
		$b:N|_U\xrightarrow{\sim}\nu_{U,+}\mathcal O_{\nu^{-1}U}$ the
		identification of Lemma~\ref{lem:global-spencer-evaluation}, the maps
		$\iota^U_a,\iota^{a,U}$ of $(U,\nu^{-1}U)$ satisfy
		$\iota^U_a=b\,\iota_a|_U$ and $\iota^{a,U}=\iota^a|_U\,b^{-1}$.
	\end{theorem}
	
	\begin{proof}
		We will construct the maps globally and check on each product
		chart that they give the required decomposition.  Since $\nu$ is
		projective, it is separated and quasi-compact.  The same is true
		of $E$, as the base has both properties.  Moreover $\nu$ is smooth
		of relative dimension one over the smooth space $Z$ of pure
		dimension $m$.  Thus $E$ is smooth of pure dimension $m+1$, and
		we may apply Lemma~\ref{lem:global-spencer-evaluation} to $\nu$.
		
		\emph{The two maps.}  Choose a finite affinoid cover $\mathfrak E$ of $E$
		trivializing $\omega_{E/Z}^{-1}$, with frames $\mathfrak f$.  The bounded
		chain maps
		\begin{equation}\label{eq:chern-coefficient-maps}
			\mathrm{ch}_0:K\longrightarrow T^\bullet(\mathfrak E),\ 1\mapsto(1)_i,
			\qquad
			\mathrm{ch}_2:K[-2]\longrightarrow T^\bullet(\mathfrak E),\
			1\mapsto\tfrac12c_1(\mathfrak E,\mathfrak f),
		\end{equation}
		define morphisms $\mathrm{ch}_0^E:K\to\mathbf R\Gamma(E,\Omega^\bullet_{E/K})$ and
		$\mathrm{ch}_2^E:K[-2]\to\mathbf R\Gamma(E,\Omega^\bullet_{E/K})$ with classes $1$
		and $\mathsf c_\nu$; by the computations after \eqref{eq:chern-cocycle} they do
		not depend on $\mathfrak E$ and $\mathfrak f$.  Let
		$\mathrm{gc}_{Z,E}:\mathscr H_Z(N)\xrightarrow{\sim}
		\mathbf R\Gamma(E,\Omega^\bullet_{E/K})[1]$ be the comparison
		\eqref{eq:global-spencer-total}, and define
		\[
		\iota_0=(\mathrm h^Z_1)^{-1}\bigl(\mathrm{gc}_{Z,E}^{-1}\,\mathrm{ch}^E_0[1]\bigr),
		\qquad
		\iota_2=(\mathrm h^Z_{-1})^{-1}\bigl(\mathrm{gc}_{Z,E}^{-1}\,\mathrm{ch}^E_2[1]\bigr).
		\]
		
		\emph{Restriction.}  Let $U\subset Z$ be a quasi-compact admissible open
		and $V=\nu^{-1}U$, and let $\mathrm r_U$, $\mathrm r_V$ be the restriction
		maps of Lemma~\ref{lem:global-spencer-evaluation}.  Since $\nu$ is
		quasi-compact, $V$ is a finite union of affinoids $W_b$.  Since $E$ is
		separated, each $E_i\cap W_b$ is affinoid.  So we may cover $E_i\cap V$ by
		finitely many affinoids $V_{i,a}$, and give $V_{i,a}$ the
		frame $\mathfrak f_i|_{V_{i,a}}$.  With the index map $(i,a)\mapsto i$, the \v Cech
		restriction $T^\bullet(\mathfrak E)\to T^\bullet((V_{i,a}))$ computes
		$\mathrm r_V$, by naturality of the \v Cech comparison under the open
		immersion $V\to E$, and sends $c_1(\mathfrak E,\mathfrak f)$ to the cocycle of
		the restricted frames, so
		\[
		\mathrm r_V\,\mathrm{ch}_j^E[1]=\mathrm{ch}_j^V[1]\qquad(j=0,2).
		\]
		Naturality of restriction gives
		$\mathrm r_U\,\mathscr H_Z(\varphi)=\mathscr H_U(\varphi|_U)\,\mathrm r_U$
		and $\mathrm r_U\,\mathrm{un}_Z=\mathrm{un}_U$, hence
		$\mathrm h^U_k(b\,\varphi|_U)=\mathscr H_U(b)\,\mathrm r_U\,\mathrm
		h^Z_k(\varphi)$.  With the restriction square
		$\mathrm r_V\mathrm{gc}_{Z,E}=\mathrm{gc}_{U,V}\,\mathscr H_U(b)\,\mathrm r_U$ of
		Lemma~\ref{lem:global-spencer-evaluation} and $k=1-j$,
		\begin{align*}
			\mathrm h^U_{k}\bigl(b\,\iota_j|_U\bigr)
			&=\mathscr H_U(b)\,\mathrm r_U\,\mathrm{gc}_{Z,E}^{-1}\,\mathrm{ch}_j^E[1]
			=\mathrm{gc}_{U,V}^{-1}\,\mathrm r_V\,\mathrm{ch}_j^E[1]\\
			&=\mathrm{gc}_{U,V}^{-1}\,\mathrm{ch}_j^V[1]
			=\mathrm h^U_k\bigl(\iota^U_j\bigr).
		\end{align*}
		Since $\mathrm h^U_k$ is bijective, $\iota^U_j=b\,\iota_j|_U$ for
		$j=0,2$.
		
		\emph{Product charts.} We refine the trivializing cover of
		$Z$ by coordinate affinoids $U$ and choose an isomorphism
		$\mathsf x:V\xrightarrow{\sim}U\times_K\mathbb P^1_K$ over $U$. The maps
		$\mathrm{sp}$, $\mathrm{di}$, $c^V$ and $\mathrm{cp}_{U,V}$ composing $\mathrm{gc}_{U,V}$ are
		given by intrinsic formulas in the transfer bimodules, the forms and the
		Spencer resolutions, which $\mathsf x$ transports; and $\mathsf x^*$ carries
		the frames and transition units of $\omega^{-1}_{(U\times\mathbb P^1)/U}$
		to those of $\omega^{-1}_{V/U}$.  So we may take
		$V=U\times_K\mathbb P^1_K$ and $\nu_V=f$ the projection.
		
		Cover $V$ by $\mathfrak V=(V_0,V_\infty)$, $V_0=U\times D_0$,
		$V_\infty=U\times D_\infty$, with $D_0$, $D_\infty$ as in
		Appendix~\ref{app:projective-line}, and use the fibre coordinate $t$ on $D_0$
		and $t^{-1}$ on $D_\infty$.  An alternating cochain on $\mathfrak V$ is
		determined by its components on $V_0$, $V_\infty$ and $V_{0\infty}$.  The
		relative anticanonical bundle is $\operatorname{pr}_{\mathbb
			P^1}^*\mathcal O_{\mathbb P^1}(2)$, with frames
		$\mathfrak f_0=\partial_t$ on $V_0$ and $\mathfrak
		f_\infty=\partial_{t^{-1}}$ on $V_\infty$.  For a function $F$ on
		$V_{0\infty}$, $\partial_{t^{-1}}F=\frac{dt}{d(t^{-1})}\partial_tF
		=-t^2\partial_tF$, so $g_{0\infty}=-t^2$ and
		\[
		\tfrac12c_1(\mathfrak V,\mathfrak f)_{0\infty}
		=\tfrac12\,d\log(-t^2)=\frac{dt}{t}.
		\]
		Write $E_{\mathrm{dR}}^\bullet$ for the complex \eqref{eq:cech-complex},
		which is the fibre complex $T^\bullet$ of $(D_0,D_\infty)$, with cocycles
		$e_0=(1,1)$ and $e_2=dt/t$ in degrees $0$ and $2$.
		
		\emph{The chart model.} Let us write $z_1,\ldots,z_m$ for the
		coordinates on $U$ and $dz=dz_1\wedge\cdots\wedge dz_m$. On either
		chart of the fibre let $v$ be its coordinate, $\theta=dv$ and
		$\partial=\partial_v$. We take $dz\wedge\theta$ as volume form on
		the product. Put $D'=f^{-1}\Dcap_U$,
		$\Omega_f^q=\Omega^q_{V/U}$ and let $L$ be the relative
		Spencer resolution of $B_f=\Dcap_{U\leftarrow V}$ used in the
		proof of Lemma~\ref{lem:bounded-diagrams}(iv). In the notation of
		\cite[\S9.3, Theorem~9.12]{BodeSixOps} its two terms are
		$\Omega^{1-r}_f\widetilde\otimes_{\mathcal O_V}\Dcap_V$ in
		degrees $-r$, $r=0,1$. Writing $\lambda_0=\theta\otimes1$ and
		$\lambda_1=1\otimes1$, we have
		\[
		 L^{-r}=\lambda_r\Dcap_V,\qquad
		 d_L\lambda_1=-\lambda_0\partial,\qquad
		 \mathrm{au}(\lambda_0)=(dz\wedge\theta)\otimes1\otimes dz^{-1}.
		\]
		For $A$ in $D'$ the left action is given by
		$A\lambda_r=\lambda_r\,\mathrm{inc}(A)$, where $\mathrm{inc}$
		lifts operators from the first factor. Indeed, let us compute on
		$\mathrm{au}(\lambda_0)=(dz\wedge\theta)\otimes1\otimes dz^{-1}$.
		Coordinate fields kill $dz$ and $dz\wedge\theta$, and
		$\partial_{z_i}(1\otimes1)=1\otimes\partial_i$ in
		$\Dcap_{V\to U}$ by \eqref{eq:transfer-action}. The change of side
		on $V$ gives
		$\mathrm{au}(\lambda_0)\,\partial_{z_i}
		=-(dz\wedge\theta)\otimes(1\otimes\partial_i)\otimes dz^{-1}$.
		The change of side on $U$ gives
		$\partial_i\,\mathrm{au}(\lambda_0)
		=-(dz\wedge\theta)\otimes(1\otimes\partial_i)\otimes dz^{-1}$.
		The two minus signs agree. The lift commutes with $\partial$,
		and the formula extends from finite sums to the series of
		Lemma~\ref{lem:partial-sidechange} by the estimate for
		$\mathrm{inc}_a$ there.

		Tensoring $L$ over $\Dcap_V$ with $\mathcal O_V$ gives
		$\mathcal O_V\xrightarrow{-d_f}\Omega_f^1$ in degrees $-1,0$.
		By Lemma~\ref{lem:product-p1-action}(i) we may therefore compute
		$N_V=f_+\mathcal O_V$ by applying $f_*$ to the total complex of
		the two-chart \v Cech resolution, with \v Cech degree first.
		For any complex $M$ and integer $n$ we use
		\[
		 \operatorname{Tot}\check C(M[n])
		 \xrightarrow{\sim}(\operatorname{Tot}\check C(M))[n],
		 \qquad y\longmapsto(-1)^{np}y
		\]
		in column $p$. Indeed, the differentials on the two sides are
		$\delta+(-1)^{p+n}d$ and $(-1)^n(\delta+(-1)^p d)$, respectively.
		Let
		\[
		\beta:N_V\xrightarrow{\sim}
		(\mathcal O_U\widetilde\otimes_KE_{\mathrm{dR}}^\bullet)[1]
		\]
		be the resulting comparison for $n=1$. In the notation of
		Lemma~\ref{lem:global-spencer-evaluation}, the fibre contraction
		$c^{\mathbb P^1}_r$ sends $\theta\otimes\partial$ to
		$\iota_\partial\theta=1$ and $\theta$ to itself. We thus write
		$\lambda_1$ as $\theta\otimes\partial\otimes1$ and $\lambda_0$
		as $\theta\otimes1\otimes1$. The contraction sign is
		$(-1)^{r(1-1)}=1$. Thus $\beta(y)=(-1)^p c^{\mathbb P^1}(y)$
		on the fibre Spencer model, and $\beta^{-1}(1\otimes e_j)=n_j$, with
		\[
		n_0=\bigl(\theta\otimes\partial\otimes1\bigr)_{i}\ \text{in \v Cech
			degree }0,
		\qquad
		n_2=-\bigl(dt\otimes1\otimes t^{-1}\bigr)_{0\infty}\ \text{in \v Cech
			degree }1,
		\]
		where $\theta\otimes\partial$ is $dt\otimes\partial_t$ on $V_0$ and
		$d(t^{-1})\otimes\partial_{t^{-1}}$ on $V_\infty$, so that
		$c^{\mathbb P^1}_1(\theta\otimes\partial\otimes1)=\iota_\partial\theta=1$
		and $c^{\mathbb P^1}_0(dt\otimes1\otimes t^{-1})=dt/t$.  For
		$j\in\{0,2\}$ let $\iota^{\rm loc}_j:\mathcal O_U[1-j]\to N_V$ be
		$a\mapsto a\,n_j$, so that $\beta\,\iota^{\rm loc}_j=(\operatorname{id}\widetilde\otimes i^j)[1]$, with
		$i^0$, $i^2$ the constant and residue inclusions of \eqref{eq:ip-maps}.  They are
		maps of $\Dcap_U$-complexes by the description of the horizontal
		action in Lemma~\ref{lem:product-p1-action}(i) and $d_Ee_j=0$.
		
		\emph{The signs.}  Let us compare the classes obtained from
		the global construction with the two classes in the chosen
		coordinate on the fibre.  With the left Spencer resolution
		$P_U\xrightarrow{\rm aug}\mathcal O_U$, the map
		$\mathrm h^U_{1-j}(\iota^{\rm loc}_j)$ is represented by
		$\varphi_j:P_U^0=\Dcap_U\to N_V^{j-1}$, $A\mapsto A\,n_j$, with zero
		components on $P_U^{-r}$ for $r>0$. Let us identify the morphism
		$\mathrm{di}_{U,V}$ of Lemma~\ref{lem:global-spencer-evaluation}
		on these resolutions. For $Y=U,V$ write
		$Q_Y=\Omega_Y\otimes_{\mathcal O_Y}P_Y$ for the right Spencer
		resolution and put $u_I=dz\otimes(1\otimes\partial_I)$ in
		$Q_U^{-|I|}$. Consider the right $\Dcap_V$-linear map
		\[
		\begin{aligned}
		 f^{-1}Q_U\widetilde\otimes_{D'}L&\longrightarrow Q_V,\\
		 u_I\otimes\lambda_r&\longmapsto
		 (dz\wedge\theta)\otimes
		 (1\otimes(\partial_I\wedge\partial^{\wedge r})),
		\end{aligned}
		\]
		where $\partial^{\wedge0}=1$. It carries a basis to a basis.
		Deleting the $\ell$-th horizontal vector gives the coefficient
		$(-1)^\ell\mathrm{inc}(\partial_{i_\ell})$ on the right of the
		corresponding generator in either complex. For $r=1$ the remaining
		term in the source is
		\[
		 (-1)^{|I|}u_I\otimes d_L\lambda_1
		 =(-1)^{|I|+1}(u_I\otimes\lambda_0)\partial,
		\]
		which is the term obtained by deleting the last vector in $Q_V$.
		The maps agree on overlaps by exterior multiplication for the
		product tangent bundle. In particular, in $\lambda_1$ the
		changes of $\theta$ and $\partial$ cancel.

		The augmentations send $u_\varnothing\otimes\lambda_0$ to
		$dz\otimes((dz\wedge\theta)\otimes1\otimes dz^{-1})$.
		Pairing $dz$ with $dz^{-1}$ leaves $dz\wedge\theta$, the
		augmentation of its image in $Q_V$. By right linearity the
		square with the transfer contraction commutes. Since $f^{-1}Q_U$
		and $L$ are bounded and locally free on the right, this is a
		lift of the derived contraction used in $\mathrm{di}_{U,V}$.

		Let us tensor with $\mathcal O_V$ and take the \v Cech resolution.
		On each free term of $Q_U$ the projection morphism is given by
		the counit, as in Lemma~\ref{lem:global-spencer-evaluation}.
		For $x$ of degree $|x|$ in $Q_U$ and $y$ in column $p$, moving
		the \v Cech degree to the first position gives
		\[
		 x\otimes y\longmapsto(-1)^{|x|p}\,x\boxtimes y,
		\]
		where $x\boxtimes y$ denotes the image under the preceding
		identification. Indeed, the signs for $d_{Q_U}$, $\delta$ and
		the relative differential are, respectively,
		\[
		 (-1)^{(|x|+1)p},\qquad
		 (-1)^{|x|+|x|(p+1)},\qquad
		 (-1)^{|x|+p+|x|p}.
		\]
		Factoring out $(-1)^{|x|p}$ leaves $(-1)^p$, $1$ and
		$(-1)^{p+|x|}$, as required by the total differential.

		Write $\partial_{[m]}=\partial_1\wedge\cdots\wedge\partial_m$ and
		$(\check p_0,r_0,F_0)=(0,1,1)$, $(\check p_2,r_2,F_2)=(1,0,-t^{-1})$.  The factors of
		$\mathrm{gc}_{U,V}=\mathrm{cp}_{U,V}\,\mathbf R\Gamma(U,\mathrm{dh}_{U,V})$ act on
		$\varphi_j$ by
		\begin{align*}
			\varphi_j
			&\xmapsto{\ \mathrm{sg}_{0,j-1}=1\ }1\otimes n_j
			\xmapsto{\ c_m^{-1}\ }(-1)^{m(m-1)/2}\,dz\otimes\partial_{[m]}\otimes n_j\\
			&\xmapsto{\ \mathrm{di}\ }(-1)^{m(m-1)/2+m\check p_j}\,
			(dz\wedge\theta_j)\otimes(\partial_{[m]}\wedge\partial^{\,r_j})\otimes F_j\\
			&\xmapsto{\ c^V\ }(-1)^{m(m-1)/2+m\check p_j+(m+r_j)m}\,
			\iota_{\partial_1}\cdots\iota_{\partial_m}\iota_{\partial}^{\,r_j}
			(dz\wedge\theta_j)\,F_j\\
			&\xmapsto{\ [m+1]\ }(-1)^{m(m-1)/2+m\check p_j+(m+r_j)m+(m+1)\check p_j}\,
			\iota_{\partial_1}\cdots\iota_{\partial_m}\iota_{\partial}^{\,r_j}
			(dz\wedge\theta_j)\,F_j,
		\end{align*}
		where $\theta_0=\theta$, $\partial^{\,1}=\partial$,
		$\theta_2=dt$, and the last arrow moves the shift $[m+1]$
		through the \v Cech complex. The shift $[-m]$ of
		$\mathrm{di}_{U,V}[-m]$ is already outside this complex.
		Let $k:W\hookrightarrow V$ be the inclusion of either chart
		or of their intersection and put $\mathcal F=k^{-1}\Omega^q_{V/K}$.
		As in the proof of Lemma~\ref{lem:product-p1-action}(i),
		$k_*\mathcal F$ is $f_*$-acyclic and
		$\mathbf R(fk)_*\mathcal F\simeq(fk)_*\mathcal F$. Hence
		\[
		 \mathbf R\Gamma(U,(fk)_*\mathcal F)
		 \simeq\mathbf R\Gamma(W,\mathcal F)
		 \simeq\Gamma(W,\mathcal F),
		\]
		since $W$ is affinoid. Thus the iterated and total
		sections are computed by the same \v Cech complex and
		$\mathrm{cp}_{U,V}$ is the identity on this model.
		The second arrow uses
		$c_m(dz\otimes\partial_{[m]}\otimes n)=
		\iota_{\partial_1}\cdots\iota_{\partial_m}(dz)\,n$ and
		$\iota_{\partial_1}\cdots\iota_{\partial_m}(dz)=(-1)^{m(m-1)/2}$.  The
		contractions in the last line are
		\begin{align*}
			\iota_{\partial_1}\cdots\iota_{\partial_m}\iota_\partial(dz\wedge\theta)
			&=(-1)^m\,\iota_{\partial_1}\cdots\iota_{\partial_m}(dz)
			=(-1)^{m+m(m-1)/2},\\
			\iota_{\partial_1}\cdots\iota_{\partial_m}(dz\wedge dt)
			&=(-1)^{m(m-1)/2}\,dt.
		\end{align*}
		For $j=0$ the exponents add up to $m(m-1)+m(m+1)+m\equiv m$ and
		$F_0=1$.  For $j=2$ they add up to $m(m-1)+m+m^2+(m+1)\equiv m+1$ and
		$F_2=-t^{-1}$.  Hence
		\begin{align*}
			\mathrm{gc}_{U,V}\,\mathrm h^U_1(\iota^{\rm loc}_0)&=(-1)^m\,(1,1)
			=(-1)^m\,\mathrm{ch}^V_0[1](1),\\
			\mathrm{gc}_{U,V}\,\mathrm h^U_{-1}(\iota^{\rm loc}_2)
			&=(-1)^m\Bigl(\frac{dt}{t}\Bigr)_{0\infty}
			=(-1)^m\,\mathrm{ch}^V_2[1](1),
		\end{align*}
		since $\tfrac12c_1(\mathfrak V,\mathfrak f)_{0\infty}=dt/t$.  Since
		$\mathrm h^U_k$ is bijective, $\iota^U_j=(-1)^m\iota^{\rm loc}_j$ for
		$j=0,2$, and Lemma~\ref{lem:product-p1-action}(ii) shows that
		\[
		(\iota^U_0,\iota^U_2)=(-1)^m\,\beta^{-1}\bigl((\operatorname{id}\widetilde\otimes i^0)[1],\,(\operatorname{id}\widetilde\otimes i^2)[1]\bigr)
		\]
		is an isomorphism in $\mathscr D_{\rm amb}(U)$.
		
		\emph{Conclusion.}  Let $C$ be a cone of $(\iota_0,\iota_2)$.  On every
		affinoid $U$ of the product cover,
		$(\iota_0,\iota_2)|_U=b^{-1}(\iota^U_0,\iota^U_2)$ is an isomorphism, so
		$C|_U\simeq0$.  The cohomology sheaves of $C$ vanish on an admissible
		cover, hence $C\simeq0$.  For a quasi-compact admissible open $U$, both
		$(\iota_0,\iota_2)$ and $(\iota^U_0,\iota^U_2)=b\,(\iota_0,\iota_2)|_U$ are
		invertible, and restriction is a functor, so
		\[
		(\iota^U_0,\iota^U_2)^{-1}
		=\bigl(b\,(\iota_0,\iota_2)|_U\bigr)^{-1}
		=\bigl((\iota_0,\iota_2)^{-1}\bigr)\big|_U\,b^{-1},
		\]
		whose components are $\iota^{a,U}=\iota^a|_U\,b^{-1}$.
	\end{proof}
	
	\subsection{The square of the kernel associated to a simple reflection}
	
	Let us apply the preceding calculation to a gallery of type $(s,s)$.
	Once we fix the endpoints $(x_0,x_2)$, the only choice left is
	that of the intermediate flag $x_1$.  It can be any flag in the
	fibre of $X\to X_s$ containing $x_0$ and $x_2$.  This is the
	family of projective lines which occurs in the square of the
	kernel.
	\begin{lemma}[The simple incidence bundles]
		\label{lem:simple-bundles}
		Let $s\in S$, let $p_s:X\to X_s$ be the analytified projection, let
		$\operatorname{pr}_1,\operatorname{pr}_2:Z_s=X\times_{X_s}X\to X$
		be the projections, write $E_{(s,s)}=Z_s\times_X Z_s$, and let
		$\nu:E_{(s,s)}\to Z_s$, $(x_0,x_1,x_2)\mapsto(x_0,x_2)$.
		\begin{enumerate}
			\item[(i)] $X$ and $Z_s$ are quasi-compact, separated and smooth,
			of pure dimensions $n$ and $n+1$.
	
			\item[(ii)] Each of $\nu$, $\operatorname{pr}_1$ and
			$\operatorname{pr}_2$ is projective, and its target has an
			admissible cover $\{W_i\}$ with isomorphisms over $W_i$ from
			the preimage of $W_i$ to $W_i\times_K\mathbb P^1_K$;
			in particular these maps are smooth of relative dimension $1$.
			The diagonal $\delta_s:X\hookrightarrow Z_s$ satisfies
			$\operatorname{pr}_1\delta_s=\operatorname{pr}_2\delta_s
			=\operatorname{id}_X$.
	
			\item[(iii)] $\Gamma(X,\mathcal O_X)
			=\Gamma(Z_s,\mathcal O_{Z_s})=K$, and the rings
			$\Gamma^\nabla$ of functions annihilated by all local vector
			fields (Lemma~\ref{lem:horizontal-functions}) are
			$\Gamma^\nabla(X)=\Gamma^\nabla(Z_s)=K$.
		\end{enumerate}
	\end{lemma}
	
	\begin{proof}
		Let us regard $Z_s$ as the space of galleries $E_{(s)}$.
		Once the first flag $x_0$ is fixed, the second flag varies
		in the fibre of $p_s$ through $x_0$.
		By Lemma~\ref{lem:gallery-geometry}(ii), the projection
		$\operatorname{pr}_1:Z_s\to X$ is a projective
		$\mathbb P^1$-bundle, locally trivial over an admissible cover
		of $X$. Since $X$ is the analytification of a smooth projective
		variety of pure dimension $n$, it follows that $X$ and $Z_s$
		are quasi-compact, separated and smooth, of pure dimensions
		$n$ and $n+1$, respectively.
		Exchanging the two flags defines an involution of $Z_s$
		over $X_s$ which interchanges $\operatorname{pr}_1$ and
		$\operatorname{pr}_2$. Thus the latter is also a projective,
		locally trivial $\mathbb P^1$-bundle.
	
		Consider now a gallery of type $(s,s)$. Its three flags
		have the same image in $X_s$, and hence the fibre product
		defining the space of such galleries can be written as
		\[
			E_{(s,s)}=X\times_{X_s}X\times_{X_s}X.
		\]
		This identification allows us to exchange the second and
		third flags. Writing $q:E_{(s,s)}\to Z_s$ for the map
		forgetting the last flag, we have
		\[
			\tau(x_0,x_1,x_2)=(x_0,x_2,x_1),
			\qquad
			\nu=q\tau.
		\]
		The map $q$ is a projective, locally trivial
		$\mathbb P^1$-bundle by Lemma~\ref{lem:gallery-geometry}(ii),
		now applied to the word $(s,s)$.
		Since $\tau$ is an automorphism, the local trivializations
		of $q$ induce those of $\nu$. In particular, all three
		projections under consideration are smooth of relative
		dimension $1$. The gallery $(x,x)$ gives a common section
		of the two projections of $Z_s$, namely
		\[
			\operatorname{pr}_1\delta_s
			=\operatorname{pr}_2\delta_s
			=\operatorname{id}_X.
		\]
	
		Let us compute the global functions using the same galleries.
		For a finite extension $L/K$, a function on $\mathbb P^1_L$
		is constant. Indeed its two expansions on the standard closed
		discs agree in $L\langle t,t^{-1}\rangle$, where their common
		series has only the constant term.

		Let $x\in X(L)$ and let $w$ be the relative position of $B$ and
		$x$. If $w=1$, then $x=B$. Otherwise a reduced expression of
		$w$ and Lemma~\ref{lem:open-gallery-orbit} give an $L$-valued
		gallery $(x_0=B,\ldots,x_r=x)$. Consecutive flags lie in the same
		fibre of $p_{s_j}$, a projective line over $L$ by
		Lemma~\ref{lem:gallery-geometry}(i). Hence, for
		$h\in\Gamma(X,\mathcal O_X)$,
		\[
		 h(x)=h(x_{r-1})=\cdots=h(B)\in K
		\]
		along every nonempty such gallery. On a reduced affinoid
		a function vanishing at every rigid point is zero, since
		affinoid algebras are Jacobson and their residue fields at
		maximal ideals are finite over $K$. Thus $h=h(B)$ on $X$.
		Likewise, on each fibre of $\operatorname{pr}_1$ the value of
		a function $b$ on $Z_s$ is its value at the diagonal section.
		It follows that $b=\operatorname{pr}_1^*\delta_s^*b$, and
		\[
		 K=\Gamma^\nabla(Y)=\Gamma(Y,\mathcal O_Y)
		 \qquad (Y=X,Z_s).
		\]
		We may also compute the global functions by analytification.
		Indeed, the algebraic varieties giving rise to $X$ and $Z_s$
		are smooth, hence geometrically reduced, and projective. They
		are geometrically connected, since $G/B$ is the image of $G$ and
		$Z_s$ is the image of $G\times P_s$ under $(g,p)\mapsto(gB,gpB)$,
		with $G$ and $P_s$ geometrically connected. Their
		rings of global functions are thus equal to $K$ by
		\cite[Tag~0BUG, part~(7)]{Stacks}. We now apply the GAGA
		comparison isomorphism in \cite[Appendix~A.1, (A.1.1)]{ConradAmpleness}
		to the structure morphism of each variety, with coefficients
		in its structure sheaf and in degree zero. For this projective
		case over a field, B.~Conrad refers to U.~K\"opf
		\cite[pp.~43--53]{Kopf1974}.
	\end{proof}
	
	\begin{theorem}[The simple-incidence quadratic relation]
		\label{thm:global-simple-quadratic}
		Let $s\in S$.  Write $E_{(s,s)}=Z_s\times_XZ_s$ and let
		$\nu:E_{(s,s)}\to Z_s$, $(x_0,x_1,x_2)\mapsto(x_0,x_2)$, forget the
		middle flag, so that $\beta_{(s,s)}=i_s\nu$.  Let $\iota_0,\iota_2$ and
		$\iota^0,\iota^2$ be the maps of Theorem~\ref{thm:relative-chern-splitting} for
		$\nu$, defined by the classes $1$ and
		$\tfrac12c_1^{\mathrm{dR}}(\omega_{E_{(s,s)}/Z_s}^{-1})$, put
		$N=\nu_+\mathcal O_{E_{(s,s)}}$, and let
		\[
		G_s=u_{i_s,\nu}[2]^{-1}\,\Lambda_{Z_s,Z_s}:
		Q_s\star Q_s\xrightarrow{\sim}(i_{s,+}N)[2],
		\]
		with $\Lambda_{Z_s,Z_s}$ the comparison of
		Theorem~\ref{thm:general-gallery-comparison}.  Define
		\begin{align*}
			\mathsf i_0&=G_s^{-1}\,(i_{s,+}\iota_0)[2]\,
			\sigma_{i_s,\mathcal O_{Z_s},1}[2]^{-1}:
			Q_s[2]\longrightarrow Q_s\star Q_s,\\
			\mathsf i_2&=G_s^{-1}\,(i_{s,+}\iota_2)[2]\,
			\sigma_{i_s,\mathcal O_{Z_s},-1}[2]^{-1}:
			Q_s\longrightarrow Q_s\star Q_s,\\
			\mathsf q_0&=\sigma_{i_s,\mathcal O_{Z_s},1}[2]\,(i_{s,+}\iota^0)[2]\,G_s:
			Q_s\star Q_s\longrightarrow Q_s[2],\\
			\mathsf q_2&=\sigma_{i_s,\mathcal O_{Z_s},-1}[2]\,(i_{s,+}\iota^2)[2]\,G_s:
			Q_s\star Q_s\longrightarrow Q_s .
		\end{align*}
		Then $(\mathsf i_0,\mathsf i_2):Q_s[2]\oplus Q_s\to Q_s\star Q_s$ is an
		isomorphism in $\mathscr D_{\rm amb}(X^2)$, its partial side-change is an
		isomorphism for both endpoint actions, and
		\[
		\mathsf q_j\mathsf i_k=\delta_{jk}\,1,\qquad
		\mathsf i_0\mathsf q_0+\mathsf i_2\mathsf q_2=1_{Q_s\star Q_s}
		\qquad(j,k\in\{0,2\}).
		\]
		We call $\mathsf i_0$ and $\mathsf i_2$ the constant and Chern inclusions, and
		$\mathsf q_2$ the second projection.
	\end{theorem}
	\begin{proof}
		Let us first identify the correspondence which computes the
		square.  Applying Lemma~\ref{lem:gallery-geometry} to the word
		$(s)$, we see that $X\xleftarrow{\operatorname{pr}_1}Z_s
		\xrightarrow{\operatorname{pr}_2}X$ is a smooth correspondence
		as in Definition~\ref{def:analytic-convolution}, with
		$\operatorname{pr}_1$ of relative dimension $1$.  Moreover
		$Q_{Z_s}=(i_{s,+}\mathcal O_{Z_s})[1]=Q_s$ by
		Definition~\ref{def:gallery-kernels}.  Taking $C=D=Z_s$ in
		Theorem~\ref{thm:general-gallery-comparison}, we obtain the
		fibre product $Z_s\times_XZ_s=E_{(s,s)}$, with $d_C=d_D=1$ and
		endpoint map $\beta_{(s,s)}=i_s\nu$.  The comparison is therefore
		$\Lambda_{Z_s,Z_s}:Q_s\star Q_s\xrightarrow{\sim}
		(\beta_{(s,s),+}\mathcal O_{E_{(s,s)}})[2]=Q_{(s,s)}$.
		
		\emph{Hypotheses of Theorem~\ref{thm:relative-chern-splitting}.}
		Lemma~\ref{lem:simple-bundles}(i) shows that $Z_s$ is
		quasi-compact, separated and smooth of pure dimension $n+1$.
		By Lemma~\ref{lem:simple-bundles}(ii), $\nu$ is projective and,
		over the sets $W_i$ of an admissible cover of $Z_s$, isomorphic to the
		projection $W_i\times_K\mathbb P^1_K\to W_i$.  We can therefore use the splitting of
		Theorem~\ref{thm:relative-chern-splitting} for $\nu$ with $m=n+1$.
		
		It remains to identify the direct image by the endpoint map
		with the successive direct images.  The space $E_{(s,s)}$ is
		smooth by Lemma~\ref{lem:gallery-geometry}.  Its constant connection
		$\mathcal O_{E_{(s,s)}}$ is $0$-holonomic by
		\cite[Proposition~4.3]{BodeHolonomic} and concentrated in degree $0$.
		It is therefore a bounded $0$-holonomic complex and, in particular,
		a bounded $\mathcal C$-complex.  The inner
		morphism $\nu$ is projective and satisfies (M1) of
		Lemma~\ref{lem:managable}.  By Lemma~\ref{lem:managable}(ii) the map
		\[
		u_{i_s,\nu}:i_{s,+}N\xrightarrow{\sim}
		(i_s\nu)_+\mathcal O_{E_{(s,s)}}=\beta_{(s,s),+}\mathcal O_{E_{(s,s)}}
		\]
		is an isomorphism.  This proves the assertion for $G_s$.
		
		\emph{The splitting.}  The maps $\sigma_{i_s,\mathcal O_{Z_s},\pm1}$ are the
		shift isomorphisms \eqref{eq:direct-shift},
		with targets $(i_{s,+}\mathcal O_{Z_s})[\pm1]$, so that
		$\sigma_{i_s,\mathcal O_{Z_s},1}[2]$ ends in $Q_s[2]$ and
		$\sigma_{i_s,\mathcal O_{Z_s},-1}[2]$ in $Q_s$.  The map $(\mathsf i_0,\mathsf i_2)$
		is the composite of isomorphisms
		\begin{align*}
			Q_s[2]\oplus Q_s
			&\xrightarrow{\ \sigma_{i_s,\mathcal O_{Z_s},1}[2]^{-1}\oplus
				\sigma_{i_s,\mathcal O_{Z_s},-1}[2]^{-1}\ }
			i_{s,+}\bigl(\mathcal O_{Z_s}[1]\bigr)[2]\oplus
			i_{s,+}\bigl(\mathcal O_{Z_s}[-1]\bigr)[2]\\*
			&=i_{s,+}\bigl(\mathcal O_{Z_s}[1]\oplus\mathcal O_{Z_s}[-1]\bigr)[2]\\
			&\xrightarrow{\ (i_{s,+}(\iota_0,\iota_2))[2]\ }(i_{s,+}N)[2]
			\xrightarrow{\ G_s^{-1}\ }Q_s\star Q_s ,
		\end{align*}
		where the equality is additivity of $i_{s,+}$ and the middle arrow is
		invertible by \eqref{eq:relative-chern-splitting}.  With $0'=1$ and
		$2'=-1$, the identities of Theorem~\ref{thm:relative-chern-splitting},
		applied through the additive functor $i_{s,+}(-)[2]$, give
		\begin{align*}
			\mathsf q_j\mathsf i_k
			&=\sigma_{i_s,\mathcal O_{Z_s},j'}[2]\,(i_{s,+}\iota^j)[2]\,G_s\,
			G_s^{-1}\,(i_{s,+}\iota_k)[2]\,\sigma_{i_s,\mathcal O_{Z_s},k'}[2]^{-1}\\
			&=\sigma_{i_s,\mathcal O_{Z_s},j'}[2]\,\bigl(i_{s,+}(\iota^j\iota_k)\bigr)[2]\,
			\sigma_{i_s,\mathcal O_{Z_s},k'}[2]^{-1}
			=\delta_{jk}\,1,\\
			\mathsf i_0\mathsf q_0+\mathsf i_2\mathsf q_2
			&=G_s^{-1}\,\bigl(i_{s,+}(\iota_0\iota^0+\iota_2\iota^2)\bigr)[2]\,G_s
			=1_{Q_s\star Q_s}.
		\end{align*}
		Since $(\mathsf i_0,\mathsf i_2)$ is an isomorphism in
		$\mathscr D_{\rm amb}(X^2)$, Lemma~\ref{lem:partial-sidechange} makes its
		partial side-change an isomorphism for both endpoint actions.
	\end{proof}
	
	\begin{remark}[The closed kernel is not invertible]
		\label{rem:closed-nonunit}
		Suppose that $R\star Q_s\simeq I$ for some $R\in\mathscr H_{\rm geom}$.
		The associator and the unit of Theorem~\ref{thm:monoidal-geometric-action}
		give $R\star(Q_s\star Q_s)\simeq(R\star Q_s)\star Q_s\simeq I\star Q_s\simeq Q_s$.
		Since $R\star-$ is exact, Theorem~\ref{thm:global-simple-quadratic} gives
		$R\star(Q_s\star Q_s)\simeq(R\star Q_s)[2]\oplus R\star Q_s\simeq I[2]\oplus I$.
		Hence $Q_s\simeq I[2]\oplus I$.  Apply
		$i_s^!$ and restrict to $O_s$.  The first object restricts to
		$\mathcal O_{O_s}[1]$ by closed Kashiwara \cite[Theorem~2.6(i)]{BodeHolonomic}.  The second
		restricts to zero.  Indeed $I\simeq i_{s,+}\delta_{s,+}\mathcal O_X$ through
		$u_{i_s,\delta_s}$, so $i_s^!I\simeq\delta_{s,+}\mathcal O_X$, which vanishes on $O_s$.
		This is impossible.  For this reason we work with the open kernels
		$R_s^\pm$.
	\end{remark}
	
	\subsection{A criterion for invertibility under convolution}
	\label{subsec:two-arrow}
	
	Let us return to the two localization triangles.  We know the
	decomposition of the square of the closed kernel.  Which components
	of the localization morphisms do we need to compute in order to
	obtain the inverse?  The following lemma allows us to answer this
	question in an arbitrary triangulated category.
	For comparison, the criterion for spherical DG-functors in
	\cite[Theorem~5.1]{AnnoLogvinenko} relates the invertibility of
	the twist and cotwist to the comparison of the two adjoints.
	Here we have two specified arrows in a triangulated category.
	We shall see how a projection from $Q\star Q$ allows us to
	compare the two triangles directly.
	\begin{lemma}[Cancellation with two specified arrows]
		\label{lem:two-arrow-cancellation}
		Let $\mathscr H$ be a triangulated category with a bifunctor $\star$ that
		is exact in each variable, a unit object $I$, natural isomorphisms
		$\varrho_X:X\star I\to X$, and an isomorphism $\ell_Q:I\star Q\to Q$ for
		an object $Q$.  For $k\geq0$ write
		$\mathsf{sh}^{\rm r}_{X,Y,k}:(X[k])\star Y\xrightarrow{\sim}(X\star Y)[k]$
		and $\mathsf{sh}^{\rm l}_{X,Y,k}:X\star(Y[k])\xrightarrow{\sim}(X\star Y)[k]$
		for the $k$-fold composites of the structure isomorphisms of the exact
		functors $-\star Y$ and $X\star-$.  Let $a:I\to Q$ and $b:Q\to I[2]$ sit
		in distinguished triangles
		\[
		I\xrightarrow{a}Q\xrightarrow{a'}A\xrightarrow{a''}I[1],
		\qquad B\xrightarrow{c}Q\xrightarrow{b}I[2]\xrightarrow{b''}B[1].
		\]
		Put
		\[
		u=(1_Q\star a)\,\varrho_Q^{-1}:Q\to Q\star Q,\qquad
		v=\ell_Q[2]\,\mathsf{sh}^{\rm r}_{I,Q,2}\,(b\star1_Q):
		Q\star Q\to Q[2].
		\]
		Suppose there is a map $p:Q\star Q\to Q$ such that
		\[
		(v,p)^{\mathsf t}:Q\star Q\xrightarrow{\sim}Q[2]\oplus Q
		\qquad\text{and}\qquad pu=1_Q.
		\]
		Then $B\star A\simeq I[2]$.
	\end{lemma}
	\begin{proof}
		Let us convolve the first triangle on the left by $B$.  If we
		can identify its first arrow with $c:B\to Q$, comparison with
		the second triangle will give the desired isomorphism on the
		third terms.  We therefore need an isomorphism from $B\star Q$
		to $Q$ with a prescribed value on the map from $B$.  We construct
		it using the splitting of $Q\star Q$ and then check this value.
		We use the axioms of triangulated categories and
		\cite[Tags~0146, 014A, 05QT]{Stacks}.
		
		\emph{The map $z=p\,(c\star1_Q):B\star Q\to Q$ is an isomorphism.}  The
		exact functor $-\star Q$ carries the second triangle to a distinguished
		triangle; replacing its third vertex through the isomorphism
		$\ell_Q[2]\,\mathsf{sh}^{\rm r}_{I,Q,2}:(I[2])\star Q\to Q[2]$ gives the
		distinguished top row of
		\[
		\begin{tikzcd}[column sep=large]
			B\star Q\arrow[r,"{c\star1_Q}"]\arrow[d,"z"']&
			Q\star Q\arrow[r,"v"]\arrow[d,"{(v,p)^{\mathsf t}}","\sim"']&
			Q[2]\arrow[r,"t"]\arrow[d,equal]&(B\star Q)[1]\arrow[d,"{z[1]}"]\\
			Q\arrow[r,"{(0,1_Q)^{\mathsf t}}"']&
			Q[2]\oplus Q\arrow[r,"{\mathrm{pr}_{Q[2]}}"']&
			Q[2]\arrow[r,"0"']&Q[1].
		\end{tikzcd}
		\]
		The bottom row is a split triangle, hence distinguished
		\cite[Tag~05QT]{Stacks}.  For the first and last squares we use
		the two consecutive composites in the top row, including the
		one obtained by rotating the triangle.  Explicitly,
		\begin{align*}
			(v,p)^{\mathsf t}(c\star1_Q)&=\bigl(v(c\star1_Q),z\bigr)^{\mathsf t}
			=(0,z)^{\mathsf t}=(0,1_Q)^{\mathsf t}z,\\
			\mathrm{pr}_{Q[2]}\,(v,p)^{\mathsf t}&=v,\\
			z[1]\,t&=p[1]\,(c\star1_Q)[1]\,t=0,
		\end{align*}
		since consecutive maps of a distinguished triangle compose to zero
		\cite[Tag~0146]{Stacks}.  This is a morphism of distinguished triangles
		whose second and third components are isomorphisms, so $z$ is an
		isomorphism \cite[Tag~014A]{Stacks}.
		
		\emph{The identity $z\,(1_B\star a)\,\varrho_B^{-1}=c$.}
		Bifunctoriality of $\star$ gives
		$(c\star1_Q)(1_B\star a)=c\star a=(1_Q\star a)(c\star1_I)$, and naturality
		of $\varrho$ gives $(c\star1_I)\varrho_B^{-1}=\varrho_Q^{-1}c$.  Hence
		\[
		z\,(1_B\star a)\,\varrho_B^{-1}
		=p\,(1_Q\star a)(c\star1_I)\,\varrho_B^{-1}
		=p\,(1_Q\star a)\,\varrho_Q^{-1}\,c
		=p\,u\,c=c.
		\]
		
		\emph{The conclusion.}  The exact functor $B\star-$ carries the first
		triangle to a distinguished triangle; replacing its first vertex through
		$\varrho_B:B\star I\to B$ gives the distinguished top row of
		\[
		\begin{tikzcd}[column sep=huge]
			B\arrow[r,"{(1_B\star a)\varrho_B^{-1}}"]
			\arrow[d,equal]&
			B\star Q\arrow[r,"{1_B\star a'}"]\arrow[d,"z","\sim"']&
			B\star A\arrow[r,"{\varrho_B[1]\,\mathsf{sh}^{\rm l}_{B,I,1}(1_B\star a'')}"]
			\arrow[d,dashed,"y"]&[3em]B[1]\arrow[d,equal]\\
			B\arrow[r,"c"']&Q\arrow[r,"b"']&I[2]\arrow[r,"{b''}"']&B[1].
		\end{tikzcd}
		\]
		The first square commutes by the identity just proved.  The morphism
		axiom supplies $y$ making the diagram commute, and $y:B\star
		A\xrightarrow{\sim}I[2]$ is an isomorphism because the other three
		vertical maps are.
	\end{proof}
	
	\subsection{The normal direction and the comparison with duality}
	\label{subsec:normal-duality}
	
	In applying Lemma~\ref{lem:two-arrow-cancellation} to the splitting
	of $Q_s\star Q_s$, we will use the two sections of a
	$\mathbb P^1$-bundle obtained by repeating either the first or the
	last flag.  The components of the localization maps which enter
	the lemma are given locally by horizontal functions.
	
	To recognize the invertible endomorphisms of the trivial
	connection we shall examine the order of vanishing of a
	horizontal function at a closed point.
	
	\begin{lemma}[Horizontal functions]
		\label{lem:horizontal-functions}
		Let $W$ be a smooth rigid $K$-space. We denote by $\Gamma^\nabla(W)$ the set of functions $\mu\in\mathcal O(W)$ such that $\partial(\mu|_V)=0$ for every admissible open $V\subset W$ and every vector field $\partial$ on $V$.
		\begin{enumerate}
			\item[(i)] The set $\Gamma^\nabla(W)$ is a subring of $\mathcal O(W)$, its elements are central in $\Dcap_W$, and multiplication induces a ring isomorphism
			\[
				\Gamma^\nabla(W)\xrightarrow{\sim}
				\operatorname{End}_{\Dcap_W}(\mathcal O_W),
				\qquad
				\mu\longmapsto(a\mapsto\mu a).
			\]
			In particular, $\operatorname{End}_{\Dcap_W}(\mathcal O_W)$ is commutative, and
			\[
				\operatorname{End}(\mathcal O_W[k])=\Gamma^\nabla(W)
			\]
			for every $k\in\mathbb Z$. If multiplication by $\mu\in\Gamma^\nabla(W)$ is invertible on $\mathcal O_W$, then $\mu\in\mathcal O(W)^\times$ and $\mu^{-1}\in\Gamma^\nabla(W)$.
	
			\item[(ii)] If $W$ is a connected smooth affinoid, every nonzero element of $\Gamma^\nabla(W)$ is a unit of $\mathcal O(W)$.
		\end{enumerate}
	\end{lemma}
	
	\begin{proof}
		Let $\varphi$ be a $\Dcap_W$-linear endomorphism of $\mathcal O_W$. By $\mathcal O_W$-linearity, $\varphi$ is multiplication by $\mu=\varphi(1)$. Moreover, for every vector field $\partial$ on an admissible open $V\subset W$, we have
		\[
			\partial(\mu|_V)=\partial\varphi(1)
			=\varphi(\partial1)=0,
		\]
		so $\mu$ is horizontal. Conversely, if $\mu\in\Gamma^\nabla(W)$, the Leibniz rule gives
		\[
			\partial(\mu a)=\mu\partial(a),\qquad
			[\partial,\mu]=0.
		\]
		It follows that $\mu$ commutes with the finite-order
		operators. On each coordinate affinoid $V\subset W$
		the map $P\mapsto P\mu-\mu P$ is continuous in the
		Fr\'echet algebra $\Dcap_W(V)$. It vanishes on a dense
		subalgebra, hence everywhere. Thus $\mu$ is central in
		$\Dcap_W$ and defines a $\Dcap_W$-linear endomorphism
		of $\mathcal O_W$.
	
		The Leibniz rule also shows that $\Gamma^\nabla(W)$ is closed under addition and multiplication. Evaluation at $1$ is inverse to the multiplication map in (i), which is consequently a ring isomorphism. Since $\mathcal O_W$ belongs to the heart, shifting gives
		\[
			\operatorname{End}(\mathcal O_W[k])
			=\operatorname{End}_{\Dcap_W}(\mathcal O_W)
			\simeq\Gamma^\nabla(W).
		\]
		If multiplication by $\mu$ is invertible, its inverse is multiplication by a horizontal function $\nu$, and evaluation of their composite at $1$ gives $\mu\nu=1$. This proves (i).
	
		For (ii), put $A=\mathcal O(W)$. Since $W$ is smooth and connected, $A$ is a connected regular Noetherian ring. It is a domain. Indeed, its local rings are regular, hence domains, so $A$ is reduced and no maximal ideal contains two distinct minimal primes. The finitely many minimal primes are therefore pairwise comaximal, and the Chinese remainder theorem writes $A$ as the product of the quotients by them. As $\operatorname{Sp}A=W$ is connected, $A$ has no nontrivial idempotent, so $0$ is its only minimal prime. Choose a maximal ideal $\mathfrak m$ of $A$, write $k_{\mathfrak m}=k(\mathfrak m)$ for its residue field, and let $t_1,\ldots,t_n$ be a regular system of parameters of $A_{\mathfrak m}$.
	
		The extension $k_{\mathfrak m}/K$ is finite, and separable since $K$ has characteristic zero, so $\Omega^1_{k_{\mathfrak m}/K}=0$. The second fundamental exact sequence for $A\to A/\mathfrak m=k_{\mathfrak m}$ then shows that the conormal map for analytic differentials
		\[
			\mathfrak m/\mathfrak m^2
			\longrightarrow\Omega^1_{A/K}\otimes_A k_{\mathfrak m}
		\]
		is surjective. Both sides have dimension $n$: the source because $A_{\mathfrak m}$ is regular of dimension $n$, the target because $\Omega^1_{A/K}$ is locally free of rank $\dim_{\mathfrak m}W=n$. Hence the classes of $dt_1,\ldots,dt_n$ form a basis of the fibre. By Nakayama's lemma they generate the free $A_{\mathfrak m}$-module $(\Omega^1_{A/K})_{\mathfrak m}$ of rank $n$, so they form a basis of it. Denote the dual derivations by $\partial_1,\ldots,\partial_n$. By finite projectivity of $\Omega^1_{A/K}$, each $\partial_i$ is an $A_{\mathfrak m}$-linear combination of localized analytic derivations on $A$. Consequently,
		\[
			\partial_i(t_j)=\delta_{ij},\qquad
			\partial_i(\mu)=0
		\]
		for every $\mu\in\Gamma^\nabla(W)$.
	
		Put $R=A_{\mathfrak m}$ and $\mathfrak n=\mathfrak mR$.
		Suppose that $0\ne\mu\in\Gamma^\nabla(W)$ belongs to
		$\mathfrak m$. Since $A\to R$ is injective, Krull's
		intersection theorem \cite[Tag~00IP]{Stacks} gives an integer $d\geq1$ such that
		$\mu\in\mathfrak n^d\setminus\mathfrak n^{d+1}$.
		Let $F$ be its initial form in
		\[
		 \operatorname{gr}_{\mathfrak n}R
		 \simeq k_{\mathfrak m}[X_1,\ldots,X_n],\qquad
		 X_j=\operatorname{in}(t_j),
		\]
		by regularity of $R$ \cite[Tag~00NO]{Stacks}.
		As $\partial_i(\mathfrak n^b)\subseteq\mathfrak n^{b-1}$
		for $b\geq1$, $\partial_i$ induces a derivation of
		degree $-1$ on the graded ring. It kills degree zero
		and sends $X_j$ to $\delta_{ij}$. Hence
		\[
		 \frac{\partial F}{\partial X_i}=0,\qquad
		 dF=\sum_{i=1}^n X_i\frac{\partial F}{\partial X_i}=0.
		\]
		This contradicts $F\ne0$ in characteristic zero.
		As $\mathfrak m$ was arbitrary, $\mu$ is a unit in $A$.
		Its inverse is horizontal by the Leibniz rule.
	\end{proof}
	
	\begin{lemma}[The two normal maps]
		\label{lem:normal-gysin-residue}
		Let $Y$ be a smooth rigid $K$-space of dimension $m$,
		let $h:T\hookrightarrow Y$ be a closed immersion of
		a smooth closed subspace of pure codimension one,
		and let $j:Y^\circ=Y\setminus h(T)\hookrightarrow Y$
		be the open complement, with
		$j_!=\mathbb D_Yj_+\mathbb D_{Y^\circ}$.
		Write
		$\Gamma^\nabla(T)=\operatorname{End}_{\Dcap_T}(\mathcal O_T)$
		for the ring of horizontal functions
		(Lemma~\ref{lem:horizontal-functions}(i)), and put
		\[
			\mathcal G_h=
			\operatorname{Hom}
			\bigl(h_+(\mathcal O_T[-1]),\mathcal O_Y\bigr),
			\qquad
			\mathcal R_h=
			\operatorname{Hom}
			\bigl(\mathcal O_Y,h_+(\mathcal O_T[1])\bigr)
		\]
		in $\Czero(Y)$, which contains
		$h_+(\mathcal O_T[\pm1])$, $\mathcal O_Y$,
		$j_+\mathcal O_{Y^\circ}$ and
		$j_!\mathcal O_{Y^\circ}$, with the
		$\Gamma^\nabla(T)$-module structures
		$\gamma\cdot\mu=\gamma\,h_+(\mu)$ and
		$\mu\cdot\zeta=h_+(\mu)\,\zeta$.

		\begin{enumerate}
			\item[(i)] $\mathcal G_h$ and $\mathcal R_h$
			are free of rank one. The generators of
			$\mathcal G_h$ are the localization counits
			$\gamma_\vartheta=
			\epsilon_h(\mathcal O_Y)\,h_+(\vartheta)$,
			with $\epsilon_h$ the counit
			\eqref{eq:closed-counit} and
			$\vartheta:\mathcal O_T[-1]
			\xrightarrow{\sim}h^!\mathcal O_Y$
			a purity isomorphism.
			For $W=T,Y,Y^\circ$ fix isomorphisms
			$\mathrm{dc}_W:\mathbb D_W\mathcal O_W
			\to\mathcal O_W$; they exist by
			\cite[Proposition~7.3]{BodeSixOps} and
			$\mathcal Hom_{\mathcal O_W}
			(\mathcal O_W,\mathcal O_W)=\mathcal O_W$.
			With $\mathrm{pd}=\mathrm{pd}_{\mathcal O_T[-1]}$
			of Lemma~\ref{lem:closed-immersion-duality}(iii)
			and the shift isomorphism
			$\mathrm{sh}_{\mathcal O_T}:
			\mathbb D_T(\mathcal O_T[-1])
			\to(\mathbb D_T\mathcal O_T)[1]$
			of Section~\ref{subsec:intrinsic-open-kernels},
			put
			\begin{align*}
				\mathrm{dp}_h:
				\mathbb D_Yh_+(\mathcal O_T[-1])
				&\xrightarrow{\ \mathrm{pd}^{-1}\ }
				h_+\mathbb D_T(\mathcal O_T[-1])\\
				&\xrightarrow{\ h_+\mathrm{sh}_{\mathcal O_T}\ }
				h_+\bigl((\mathbb D_T\mathcal O_T)[1]\bigr)\\
				&\xrightarrow{\ h_+(\mathrm{dc}_T[1])\ }
				h_+(\mathcal O_T[1]),
			\end{align*}
			and for $\gamma\in\mathcal G_h$
			\begin{equation}\label{eq:proper-dual-arrow}
				\gamma^\vee=
				\mathrm{dp}_h\,(\mathbb D_Y\gamma)\,
				\mathrm{dc}_Y^{-1}:
				\mathcal O_Y\longrightarrow
				h_+(\mathcal O_T[1]).
			\end{equation}
			The generators of $\mathcal R_h$ are the proper
			duals $\gamma_\vartheta^\vee$.
			Let
			$\mathrm{so}_j:j^!\mathcal O_Y
			=j^\dagger\mathcal O_Y
			\xrightarrow{\sim}\mathcal O_{Y^\circ}$
			be the isomorphism of
			Lemma~\ref{lem:analytic-coefficients} and
			$\rho_j$ the unit \eqref{eq:open-unit}, and put
			\[
				\mathrm{res}_h=
				(j_+\mathrm{so}_j)\,\rho_j(\mathcal O_Y):
				\mathcal O_Y\longrightarrow
				j_+\mathcal O_{Y^\circ}.
			\]
			Every generator $\gamma$ of $\mathcal G_h$
			and its dual $\gamma^\vee$ are the first and
			second maps of distinguished triangles
			\begin{equation}\label{eq:normal-map-triangles}
				\begin{gathered}
					h_+(\mathcal O_T[-1])
					\xrightarrow{\ \gamma\ }\mathcal O_Y
					\xrightarrow{\ \mathrm{res}_h\ }
					j_+\mathcal O_{Y^\circ}\xrightarrow{+1},
					\\
					j_!\mathcal O_{Y^\circ}
					\longrightarrow\mathcal O_Y
					\xrightarrow{\ \gamma^\vee\ }
					h_+(\mathcal O_T[1])\xrightarrow{+1}.
				\end{gathered}
			\end{equation}

			\item[(ii)] Let $T$ be quasi-compact.
			Suppose $f:Y\to T$ is projective,
			$fh=\operatorname{id}_T$ and $f$ is isomorphic
			to the projection $T\times_K\mathbb P^1_K\to T$
			locally on an admissible cover of $T$.
			In particular $f$ is smooth.
			Let $\iota_0,\iota_2,\iota^2$ be the maps of
			Theorem~\ref{thm:relative-chern-splitting}
			for $\nu=f$, and let
			$\mathrm{rc}_h=u_{f,h}:f_+h_+
			\xrightarrow{\sim}(fh)_+=\operatorname{Id}$
			be the composition isomorphism of
			Lemma~\ref{lem:closed-exchange-pasting}(v).
			There are unique generators
			$g_h\in\mathcal G_h$ and $r_h\in\mathcal R_h$
			with
			\begin{equation}\label{eq:section-normalizations}
				\begin{aligned}
					\iota^2\,(f_+g_h)\,
					\mathrm{rc}_h(\mathcal O_T[-1])^{-1}
					&=1_{\mathcal O_T[-1]},\\
					\mathrm{rc}_h(\mathcal O_T[1])\,
					(f_+r_h)\,\iota_0
					&=1_{\mathcal O_T[1]}.
				\end{aligned}
			\end{equation}
			They do not depend on the choices of
			$\vartheta$ and $\mathrm{dc}_W$.

			\item[(iii)] In (ii), let $U\subset T$ be a
			quasi-compact admissible open, $Y_U=f^{-1}U$
			and $Y_U^\circ=Y_U\cap Y^\circ$, with
			restrictions $f_U$, $h_U$ and $j_U$, and let
			$\mathrm{rs}_h:(h_+M)|_{Y_U}
			\xrightarrow{\sim}h_{U,+}(M|_U)$,
			for $M\in\Czero(T)$, be the restriction
			isomorphism \eqref{eq:restriction-isos},
			built in the proof from the formula
			$h_+=\mathbf Rh_*
			\bigl(\Dcap_{Y\leftarrow T}
			\widetilde\otimes^{\mathbf L}_{\Dcap_T}-\bigr)$
			of \cite[Lemma~7.6]{BodeSixOps}.
			Then
			\[
				g_{h_U}=g_h|_{Y_U}\,\mathrm{rs}_h^{-1},
				\qquad
				r_{h_U}=\mathrm{rs}_h\,r_h|_{Y_U}.
			\]
		\end{enumerate}
	\end{lemma}

	\begin{proof}
		\emph{(i).}  Let us start with the arrow whose source is
		supported on $T$.  By \eqref{eq:dagger-definition} and
		Lemma~\ref{lem:analytic-coefficients}, we have
		\[
		\vartheta_0=\mathrm{so}_h^{-1}[-1]:
		\mathcal O_T[-1]\xrightarrow{\sim}(h^\dagger\mathcal O_Y)[-1]
		=h^!\mathcal O_Y .
		\]
		The constant connections on $T$ and $Y$ are $0$-holonomic
		\cite[Proposition~4.3]{BodeHolonomic}.  Thus
		Lemma~\ref{lem:closed-exchange-pasting}(i) places
		$h_+(\mathcal O_T[\pm1])$ and
		$j_+\mathcal O_{Y^\circ}\simeq j_+j^!\mathcal O_Y$
		in $\Czero(Y)$.  For any purity isomorphism $\vartheta$,
		the adjunction of the same lemma gives
		\begin{align*}
			\Gamma^\nabla(T)=\operatorname{End}(\mathcal O_T[-1])
			&\xrightarrow{\ \vartheta\,\circ\,-\ }
			\operatorname{Hom}(\mathcal O_T[-1],h^!\mathcal O_Y)
			\xrightarrow{\ \sim\ }\mathcal G_h,\\
			\mu&\longmapsto\vartheta\mu\longmapsto
			\epsilon_h(\mathcal O_Y)\,h_+(\vartheta\mu)
			=\gamma_\vartheta\cdot\mu .
		\end{align*}
		Here we have used Lemma~\ref{lem:horizontal-functions}(i).
		In particular $\mathcal G_h$ is free on $\gamma_\vartheta$.
		As every purity isomorphism is obtained from $\vartheta_0$
		by an automorphism of $\mathcal O_T[-1]$, the formula
		\begin{equation}\label{eq:gamma-change}
			\gamma_{\vartheta\mu}=\gamma_\vartheta\cdot\mu
			\qquad(\mu\in\Gamma^\nabla(T)^\times)
		\end{equation}
		gives all its generators.

		Let us follow such a generator through duality.  By
		Lemmas~\ref{lem:bounded-duality}(i) and~\ref{lem:closed-immersion-duality}(iii),
		\eqref{eq:proper-dual-arrow} gives a bijection
		$\mathcal G_h\to\mathcal R_h$.  For $\mu\in\Gamma^\nabla(T)$,
		multiplication by $\mu$ lifts to the Spencer resolution of
		$\mathcal O_T$, since $\mu$ is central in $\Dcap_T$
		(Lemma~\ref{lem:horizontal-functions}(i)).  On applying
		$\mathcal Hom_{\Dcap_T}(-,\Dcap_T)$, precomposition with this
		lift is again multiplication by $\mu$.  The change of side is
		$\mathcal O_T$-linear. Since $\mu$ is central, every
		$\Dcap_T$-linear map, in particular $\mathrm{dc}_T$, commutes with
		multiplication by $\mu$. Thus naturality of $\mathrm{pd}$ and
		of the shift comparison, followed by $\mathrm{dc}_T[1]$, gives
		\[
		\mathrm{dp}_h\,\mathbb D_Y\bigl(h_+(\mu[-1])\bigr)
		=h_+(\mu[1])\,\mathrm{dp}_h .
		\]
		Consequently
		\begin{equation}\label{eq:dual-linearity}
			(\gamma\cdot\mu)^\vee
			=\mathrm{dp}_h\,\mathbb D_Y\bigl(h_+(\mu[-1])\bigr)
			\,(\mathbb D_Y\gamma)\,\mathrm{dc}_Y^{-1}
			=\mu\cdot\gamma^\vee .
		\end{equation}
		This identifies the generators of $\mathcal R_h$.

		To recover the triangles, write $\gamma=\gamma_\vartheta$ and
		put $v=\mathsf v_{\mathcal O_Y}\,h_+(\vartheta)$,
		$b=j_+\mathrm{so}_j$.  With the notation of
		\eqref{eq:closed-localization-triangle} and \eqref{eq:closed-counit}
		we have
		\[
		\varsigma_{\mathcal O_Y}v=\gamma,\qquad
		b\,\rho_j(\mathcal O_Y)=\mathrm{res}_h,\qquad
		w_\gamma=(v[1])^{-1}w_{\mathcal O_Y}b^{-1}.
		\]
		Thus $(v,1,b^{-1})$ identifies
		$(\gamma,\mathrm{res}_h,w_\gamma)$ with the localization
		triangle.  Dualizing by \eqref{eq:dual-triangle} and applying
		the isomorphisms
		\[
		\bigl(\mathbb D_Y(j_+\mathrm{dc}_{Y^\circ}),\,
		\mathrm{dc}_Y,\,\mathrm{dp}_h\bigr)
		\]
		to the three vertices gives the second triangle of
		\eqref{eq:normal-map-triangles}.  Its first vertex is
		$j_!\mathcal O_{Y^\circ}$ and its second arrow is precisely
		$\gamma^\vee$.  The other two vertices belong to $\Czero(Y)$,
		so the first does as well.

		\emph{(ii).}  Suppose now that $h$ is a section of $f$.
		As $T$ is quasi-compact and, by our conventions, separated
		and of pure dimension $m-1$, we may apply
		Theorem~\ref{thm:relative-chern-splitting} to $f$.
		We shall use the two summands of $N=f_+\mathcal O_Y$ in
		different ways.  For a map into $N$ we project onto
		$\mathcal O_T[-1]$, and for a map out of $N$ we restrict to
		$\mathcal O_T[1]$.  More precisely, put
		\begin{align*}
			\mathrm{cf}_h(\gamma)
			&=\iota^2\,(f_+\gamma)\,\mathrm{rc}_h(\mathcal O_T[-1])^{-1},\\
			\mathrm{cf}'_h(\zeta)
			&=\mathrm{rc}_h(\mathcal O_T[1])\,(f_+\zeta)\,\iota_0 .
		\end{align*}
		Both endomorphisms correspond to elements of $\Gamma^\nabla(T)$.
		By naturality of $\mathrm{rc}_h$ we have
		\begin{equation}\label{eq:functional-linearity}
			\mathrm{cf}_h(\gamma\cdot\mu)=\mathrm{cf}_h(\gamma)\mu,\qquad
			\mathrm{cf}'_h(\mu\cdot\zeta)=\mu\,\mathrm{cf}'_h(\zeta).
		\end{equation}

		\emph{The complement of the section.}  Let $\gamma$ generate
		$\mathcal G_h$.  Applying $f_+$ to the first triangle in
		\eqref{eq:normal-map-triangles} gives, via $\mathrm{rc}_h$,
		\[
		\mathcal O_T[-1]\xrightarrow{\ (f_+\gamma)\,\mathrm{rc}_h^{-1}\ }
		N\longrightarrow f_+j_+\mathcal O_{Y^\circ}\xrightarrow{+1}.
		\]
		We show that $\mathrm{cf}_h(\gamma)$ is a unit of
		$\Gamma^\nabla(T)$.
		Since $H^1(\iota^2)$ is an isomorphism by
		\eqref{eq:relative-chern-splitting}, it suffices to show that
		$H^0$ and $H^1$ of the third term vanish.

		Let $U\subset T$ be a quasi-compact admissible open and use the
		notation of (iii).  Restriction preserves homotopically
		injective complexes since its left adjoint, extension by
		zero, is exact.  It also preserves the homotopically flat
		resolutions of Lemma~\ref{lem:homotopically-flat-resolutions}.
		Indeed, we may extend an acyclic test complex by zero, tensor
		it with the resolution and restrict the resulting acyclic
		complex to the open.  The transfer bimodules
		restrict to those of the induced morphisms.  Hence the formula
		of \cite[Lemma~7.6]{BodeSixOps} gives natural isomorphisms
		\begin{equation}\label{eq:restriction-isos}
			\begin{aligned}
				\mathrm{rs}_f(P):(f_+P)|_U
				&\xrightarrow{\sim}f_{U,+}(P|_{Y_U}),\\
				\mathrm{rs}_h(M):(h_+M)|_{Y_U}
				&\xrightarrow{\sim}h_{U,+}(M|_U).
			\end{aligned}
		\end{equation}
		We have the same comparison for $fj$.  Since $f$ is smooth,
		\cite[Lemma~7.8]{BodeSixOps} gives
		$f_+j_+\mathcal O_{Y^\circ}\simeq(fj)_+\mathcal O_{Y^\circ}$.

		Over a trivializing affinoid $V$ the section is the graph
		of $s:V\to\mathbb P^1_K$.  Intersecting this closed graph
		with the products of $V$ with the two closed coordinate discs
		shows that
		\[
		s^{-1}\{|t|\leq1\},\qquad s^{-1}\{|t^{-1}|\leq1\}
		\]
		form an admissible affinoid covering of $V$.  On the first
		open the change of coordinate $t\mapsto(t-s(x))^{-1}$ sends
		the section to infinity.  On the second we use the same
		construction in the coordinate $t^{-1}$.  Writing $V_0$ for either
		affinoid, we are thus led to the projection $\mathrm{pr}:V_0\times\mathbb A^1_K\to V_0$.

		\emph{Passage to the affine line.}  Put $A=\mathcal O(V_0)$,
		with a Banach algebra norm, and let $\varpi$ be a uniformizer
		of $K$.  For $n\geq0$ put
		\[
		R_n=|\varpi|^{-n},\qquad W_n=V_0\times\mathbb B(R_n),\qquad
		B_n=A\langle R_n^{-1}t\rangle .
		\]
		We first compute derived sections of the relative de Rham
		complex $\Omega^\bullet_{\mathrm{pr}}$ in degrees $0,1$.
		On $W_n$ they are computed by
		\[
		C_n=[B_n\xrightarrow{\,d_t\,}B_n\,dt].
		\]
		Indeed the two terms are coherent and acyclic on affinoids.
		As in the computation of the Chern cocycle preceding
		Theorem~\ref{thm:relative-chern-splitting}, the augmented
		\v Cech complexes for finite affinoid coverings are strictly
		exact and stay exact in the left heart
		\cite[\S6.2, before Definition~6.2, and Lemma~4.4]{BodeSixOps}.
		Applying the projective tests of
		Lemma~\ref{lem:coefficient-category}(i) gives the asserted
		acyclicity by \cite[Tag~03F9]{Stacks}.

		Let us describe the passage to the union for any increasing
		admissible covering $W_\infty=\bigcup_{n\geq0}W_n$.
		Let $J$ be a bounded below complex of injective sheaves with
		values in $\mathcal V$.  For $E\in\mathscr P$ use the
		presheaves $E_W$ of the proof of
		Lemma~\ref{lem:homotopically-flat-resolutions}.  Denoting
		sheafification by $a$, we have an exact sequence
		\[
		0\longrightarrow\bigoplus_n aE_{W_n}
		\xrightarrow{\ 1-\sigma\ }\bigoplus_n aE_{W_n}
		\longrightarrow aE_{W_\infty}\longrightarrow0,
		\]
		where $\sigma$ takes the $n$-th summand to the next by inclusion.
		Indeed, before sheafification, on an open contained in some
		$W_n$ the nonzero summands start at the least such $n$.
		The last arrow is summation, split by the first of these
		summands, and its kernel is the image of $1-\sigma$ by finite
		partial sums.  Those opens form a basis.  Applying
		$\operatorname{Hom}(-,J^k)$, we use
		\[
		\operatorname{Hom}(aE_W,J^k)
		=\operatorname{Hom}_{\mathcal V}(E,J^k(W)).
		\]
		Since the projectives $E$ detect exactness and their Hom
		functors preserve products, we obtain the degreewise exact
		sequence
		\[
		0\longrightarrow J(W_\infty)\longrightarrow\prod_n J(W_n)
		\xrightarrow{\ 1-\operatorname{shift}\ }\prod_n J(W_n)
		\longrightarrow0,
		\qquad (\operatorname{shift}x)_n=x_{n+1}|_{W_n}.
		\]
		The same projective tests show that products in $\mathcal V$
		are exact.  Taking $J$ to be an injective resolution of
		$\Omega^\bullet_{\mathrm{pr}}$ on $V_0\times\mathbb A^1_K$,
		the maps $C_n\to J(W_n)$ are compatible quasi-isomorphisms.
		We conclude that
		\[
		\mathbf R\Gamma(W_\infty,\Omega^\bullet_{\mathrm{pr}})
		\simeq\operatorname{fib}\left(
		1-\operatorname{shift}:\prod_n C_n\longrightarrow\prod_n C_n
		\right).
		\]

		Evaluation at $t=0$ splits off the constant tower,
		\[
		C_n=A\oplus C'_n,\qquad C'_n=[tB_n\xrightarrow{\,d_t\,}B_n\,dt].
		\]
		Let us take a form on the larger disc and compute its
		primitive on the smaller one.  For $F=\sum_{k\geq0}a_kt^k\,dt$
		define the degree $-1$ map $H_n:C'_{n+1}\to C'_n$ by
		\[
		H_n:B_{n+1}\,dt\longrightarrow tB_n,\qquad
		H_nF=\sum_{k\geq0}\frac{a_k}{k+1}t^{k+1}.
		\]
		With $q=R_n/R_{n+1}=|\varpi|<1$, we have
		\[
		\left\|\frac{a_k}{k+1}\right\|R_n^{k+1}
		\leq R_n(k+1)q^k\|a_k\|R_{n+1}^k
		\leq \frac{R_n}{(1-q)^2}\|a_k\|R_{n+1}^k .
		\]
		Indeed $|k+1|^{-1}=p^{v_p(k+1)}\leq k+1$.  The last
		expression tends to zero with $k$ and, on taking suprema,
		gives the bound for $H_n$ in the Gauss norms.  Differentiating
		and integrating term by term gives
		$d_tH_n+H_nd_t=\operatorname{res}_{n+1,n}$ on $C'_{n+1}$.
		On the product of the reduced complexes put
		\[
		\operatorname{pr}_n H=H_n\operatorname{pr}_{n+1}.
		\]
		Each component is bounded, which suffices by the universal
		property of the product.  Hence
		\[
		dH+Hd=\operatorname{shift}
		\quad\text{on }\prod_n C'_n .
		\]
		It follows that $1-\operatorname{shift}$ is homotopic to
		the identity on this summand.  On $\prod_n A$ its kernel
		is the diagonal and it has the section
		$(Sy)_n=-\sum_{i<n}y_i$.  Thus the inclusion of constants
		induces the isomorphism
		$A\xrightarrow{\sim}\mathbf R\Gamma(W_\infty,\Omega^\bullet_{\mathrm{pr}})$.

		The calculation applies on every affinoid subdomain of $V_0$.
		Let us check the horizontal action on a coordinate affinoid.
		In the variable $\varpi^n t$ we have $B_n\simeq c_0(\mathbb N_0,A)$.
		The horizontal lifts of the base derivations kill $t$ and $dt$.
		For $P=\sum_\alpha a_\alpha\partial^\alpha$ and
		$(b_j)_j\in c_0(\mathbb N_0,A)$, take
		$C\geq1$ bounding the norms of the base derivations.  We obtain
		as in the proof of Lemma~\ref{lem:product-p1-action}(i)
		\[
		\sup_j\left\|\sum_{|\alpha|>l}a_\alpha\partial^\alpha b_j\right\|
		\leq\left(\sup_{|\alpha|>l}\|a_\alpha\|C^{|\alpha|}\right)
		\sup_j\|b_j\|\longrightarrow0
		\qquad(l\to\infty).
		\]
		Thus $P$ acts coefficientwise and the inclusion of constants
		is $\Dcap_{V_0}$-linear.  Forgetting the horizontal action
		computes the underlying derived direct image, since induction
		to $\mathrm{pr}^{-1}\Dcap_{V_0}$ is exact by
		Lemma~\ref{lem:coefficient-category}(iii).  We have proved
		\[
		\mathcal O_{V_0}\xrightarrow{\sim}
		\mathbf R\mathrm{pr}_*\Omega^\bullet_{\mathrm{pr}} .
		\]
		For the direct image of the constant connection the relative
		forms occur in degrees $-1,0$ by
		\cite[Theorem~9.12]{BodeSixOps}.  Consequently
		\[
		(f_+j_+\mathcal O_{Y^\circ})|_{V_0}
		\simeq\mathrm{pr}_+\mathcal O_{V_0\times\mathbb A^1_K}
		\simeq\mathcal O_{V_0}[1].
		\]
		In particular the two cohomology sheaves in degrees $0$ and
		$1$ vanish on $T$.  Returning to the triangle above, we obtain
		\[
		0\longrightarrow\mathcal O_T
		\xrightarrow{\ H^1((f_+\gamma)\,\mathrm{rc}_h^{-1})\ }
		H^1(N)\longrightarrow0 .
		\]
		Composing with $H^1(\iota^2)$ shows that multiplication by
		$\mathrm{cf}_h(\gamma)$ is invertible.  By
		Lemma~\ref{lem:horizontal-functions}(i) this element is a unit
		of $\Gamma^\nabla(T)$.  Part (i) and
		\eqref{eq:functional-linearity} now give the bijectivity of
		$\mathrm{cf}_h$.

		\emph{The class of the constant function.}  For the second
		functional we shall show that, for $P\in\Czero(Y)$, the map
		\[
		\operatorname{Hom}(\mathcal O_Y,P)
		\longrightarrow\operatorname{Hom}(\mathcal O_T[1],f_+P),
		\qquad\zeta\longmapsto(f_+\zeta)\,\iota_0
		\]
		is bijective.  Write $p_T$ and $p_Y=p_Tf$ for the structure
		maps.  Denote by $\mathrm{hc}^W$ the comparison
		\eqref{eq:global-spencer-hom} on $W$, and put
		$\kappa_P=u_{p_T,f}(P)$.  We use the projection and transfer
		maps of Lemma~\ref{lem:global-spencer-evaluation}, so that at
		$P=\mathcal O_Y$ this is the morphism $\kappa$ entering
		$\mathrm{gc}_{T,Y}$.  Since $p_T$ is smooth, $\kappa_P$ is
		invertible by \cite[Lemma~7.8]{BodeSixOps}.

		Indeed, by \eqref{eq:hom-from-unit} and
		\eqref{eq:global-spencer-hom}, the two Hom sets identify
		respectively with
		\[
		\operatorname{Hom}(K,p_{Y,+}P[-m]),\qquad
		\operatorname{Hom}(K[1],p_{T,+}f_+P[1-m]).
		\]
		Shifting the first by $[1]$ and using $\kappa_P$ gives a
		natural bijection $\Phi_P$ between the original Hom sets,
		characterized by
		\[
		\kappa_P[1-m]\,\mathrm{hc}^T_{f_+P}\,
		\mathrm h^T_1(\Phi_P(\zeta))
		=\bigl(\mathrm{hc}^Y_P\,\mathrm h^Y_0(\zeta)\bigr)[1].
		\]
		Let $\lambda=\Phi_{\mathcal O_Y}(1_{\mathcal O_Y})$.
		By naturality $\Phi_P(\zeta)=(f_+\zeta)\lambda$.
		To identify $\lambda$, we compose the last equality defining
		$\Phi_{\mathcal O_Y}$ with
		$\mathbf R\Gamma(Y,c^Y)[1-m]\,\mathrm{gs}_Y[1-m]$.  By
		\eqref{eq:global-spencer-total} this gives
		\begin{align*}
			\mathrm{gc}_{T,Y}\,\mathrm h^T_1(\lambda)
			&=\bigl(\mathbf R\Gamma(Y,c^Y)[-m]\,\mathrm{gs}_Y[-m]\,
			\mathrm{hc}^Y_{\mathcal O_Y}\,\mathrm{un}_Y\bigr)[1]\\*
			&=\bigl(\mathbf R\Gamma(Y,c^Y[-m]\,\mathrm{sp}_{\mathcal O_Y})
			\,\mathrm{un}_Y\bigr)[1]
			=\mathrm{ch}_0^Y[1].
		\end{align*}
		In the second line $\mathrm{gs}_Y$ cancels its inverse.
		The composite $c^Y[-m]\,\mathrm{sp}_{\mathcal O_Y}$ is the
		left Spencer identification with the de Rham complex.  The
		identity is represented by the augmentation of the Spencer
		resolution.  Its only component is in bidegree $(0,0)$,
		where the sign is $1$ and the augmentation takes $1$ to $1$.
		On the covering used in \eqref{eq:chern-coefficient-maps}
		this gives the cocycle $(1)_i$.  By the definition of
		$\iota_0$ in Theorem~\ref{thm:relative-chern-splitting},
		we obtain
		\[
		\lambda=\iota_0,\qquad \Phi_P(\zeta)=(f_+\zeta)\iota_0 .
		\]
		In particular, on a product chart $U$ the formula in the
		proof of that theorem reads
		\[
		 b\,\lambda|_U=\iota_0^U=(-1)^{m-1}\iota^{\rm loc}_0,
		\]
		where $b$ is the restriction comparison and $m-1=\dim T$.
		Taking $P=h_+(\mathcal O_T[1])$ and composing $\Phi_P$ with
		$\mathrm{rc}_h(\mathcal O_T[1])$ gives precisely
		$\mathrm{cf}'_h:\mathcal R_h\xrightarrow{\sim}\Gamma^\nabla(T)$.

		We can now take the inverse images of $1$ under the two
		functionals.  Explicitly, for a generator $\gamma$ of $\mathcal G_h$,
		\[
		g_h=\gamma\cdot\mathrm{cf}_h(\gamma)^{-1},\qquad
		r_h=\mathrm{cf}'_h(g_h^\vee)^{-1}\cdot g_h^\vee .
		\]
		Indeed $g_h^\vee$ generates $\mathcal R_h$ by (i), so its
		image under $\mathrm{cf}'_h$ is a unit.  The equations
		\eqref{eq:section-normalizations} characterize $g_h,r_h$
		uniquely and involve neither the choice of purity isomorphism
		nor the identifications $\mathrm{dc}_W$.

		\emph{(iii).}  Let $U$ be as in the statement.  We compare
		the two functionals over $T$ and $U$.  The map
		$b=\mathrm{rs}_f(\mathcal O_Y)$ of \eqref{eq:restriction-isos}
		is the restriction comparison of
		Theorem~\ref{thm:relative-chern-splitting}.  Hence
		\[
		\iota^{2,U}=\iota^2|_U\,b^{-1},\qquad
		\iota_0^U=b\,\iota_0|_U .
		\]
		For the composition morphism $u_{f,h}$ of
		Lemma~\ref{lem:transfer-composition}(ii), the projection
		morphism restricts to the one for $f_U,h_U$ by adjunction.
		The contraction of the transfer bimodules restricts by part
		(i) of that lemma, and the identification of the direct image
		under the identity with the identity functor restricts as well.
		Thus, for $M\in\Czero(T)$,
		\begin{equation}\label{eq:restriction-composition}
			\mathrm{rc}_{h_U}(M|_U)\,
			f_{U,+}\mathrm{rs}_h(M)\,\mathrm{rs}_f(h_+M)
			=\mathrm{rc}_h(M)|_U .
		\end{equation}
		Put $\gamma_U=\gamma|_{Y_U}\,\mathrm{rs}_h^{-1}$ and
		$\zeta_U=\mathrm{rs}_h\,\zeta|_{Y_U}$, using the shifts $[-1]$
		and $[1]$, respectively.  By naturality of $\mathrm{rs}_f$
		and \eqref{eq:restriction-composition},
		\begin{align*}
			(f_{U,+}\gamma_U)\,\mathrm{rc}_{h_U}^{-1}
			&=b\,\bigl((f_+\gamma)\,\mathrm{rc}_h^{-1}\bigr)|_U,\\
			\mathrm{rc}_{h_U}\,(f_{U,+}\zeta_U)
			&=\bigl(\mathrm{rc}_h\,(f_+\zeta)\bigr)|_U\,b^{-1}.
		\end{align*}
		Composing the first equality on the left with $\iota^{2,U}$
		and the second on the right with $\iota_0^U$ gives
		\[
		\mathrm{cf}_{h_U}(\gamma_U)=\mathrm{cf}_h(\gamma)|_U,\qquad
		\mathrm{cf}'_{h_U}(\zeta_U)=\mathrm{cf}'_h(\zeta)|_U .
		\]
		Since $U$ is quasi-compact, (ii) applies to $f_U,h_U$.
		Taking $\gamma=g_h$ and $\zeta=r_h$, both values are $1$,
		and uniqueness gives the two restriction formulas.
	\end{proof}
	
	\emph{Copairings.}  Let $Z$ be a smooth space.
	In this paragraph, in
	Lemmas~\ref{lem:unshifted-duality-comparison}
	and~\ref{lem:exterior-smooth-pullback} and in their proofs, $\otimes$ is the derived completed internal tensor
	$\widetilde\otimes^{\mathbf L}_{\mathcal O}$ over the structure sheaf
	of the space in question, $\mathrm{sym}$ is its Koszul symmetry,
	$\varrho_A:A\otimes\mathcal O\to A$ is its right unit, and morphisms are
	taken in $\mathscr D_{\rm amb}$.  Let $A$ be a bounded
	$\mathcal C$-complex on $Z$.  By \cite[Theorem~2.6(iv)]{BodeHolonomic}
	and \cite[Corollary~1.2]{BodeAuslander}, $\mathbb D_ZA$ is a bounded
	$\mathcal C$-complex and the biduality
	$\mathrm{bd}_A:A\to\mathbb D_Z\mathbb D_ZA$ is an isomorphism.  Thus
	$\mathbb D_Z$ is an anti-equivalence of the category of bounded
	$\mathcal C$-complexes on $Z$.
	
	Let $B$ be a second bounded $\mathcal C$-complex on $Z$ and put
	$C=\mathbb D_ZA\otimes B$, an object of the ambient derived category.
	The second isomorphism of the tensor--Hom comparison
	\cite[Proposition~6.25]{BodeAuslander}, which applies since $A$ lies in
	$D^+_{\mathcal C}$ and $B$ in $D^-_{\mathcal C}$, and the sheaf isomorphism $\mathrm{sp}_C$ of
	Lemma~\ref{lem:global-spencer-evaluation} give, respectively,
	\begin{align*}
		\mathbf R\mathcal H om_{\Dcap_Z}(A,B)
		&\simeq
		\bigl(\Omega_Z\widetilde\otimes^{\mathbf L}_{\Dcap_Z}C\bigr)[-\dim Z],\\
		\mathbf R\mathcal H om_{\Dcap_Z}(\mathcal O_Z,C)
		&\simeq
		\bigl(\Omega_Z\widetilde\otimes^{\mathbf L}_{\Dcap_Z}C\bigr)[-\dim Z].
	\end{align*}
	Composing the first comparison
	with the inverse of the second and taking derived global sections
	gives
	\begin{equation}\label{eq:spencer-copairing}
		\mathbf R\operatorname{Hom}_{\Dcap_Z}(A,B)
		\simeq
		\mathbf R\operatorname{Hom}_{\Dcap_Z}
		\bigl(\mathcal O_Z,\mathbb D_ZA\otimes B\bigr).
	\end{equation}
	Let us see how these comparisons behave under restriction
	to an admissible open.
	In \cite[Proposition~6.25]{BodeAuslander}
	the first map uses the inverse of the evaluation
	map of Proposition~6.22 there. Restriction preserves
	this map, as the internal Hom into a K-injective
	resolution restricts to the internal Hom on the open.
	Here we use the exact left adjoint to restriction
	as in the proof of Lemma~\ref{lem:bounded-duality}(iii).
	The identification of \cite[Lemma~6.7]{BodeAuslander} is induced by
	the balancing relations for the two actions, which
	restrict as well. The Spencer comparison restricts
	term by term. Thus \eqref{eq:spencer-copairing}
	is natural in both variables and is compatible
	with the restriction maps on derived sections.
	Write
	\[
	\mathrm{Cop}_{A,B}:\operatorname{Hom}(A,B)\xrightarrow{\ \sim\ }
	\operatorname{Hom}(\mathcal O_Z,\mathbb D_ZA\otimes B)
	\]
	for the bijection obtained by applying morphisms from $K$ in the
	derived category of $\mathcal A_{\operatorname{Sp}K}$, and put
	$c_A=\mathrm{Cop}_{A,A}(1_A)$.  For
	$a:A\to B$, naturality in the second and in the first variable gives
	\begin{equation}\label{eq:copairing-dinatural}
		\mathrm{Cop}_{A,B}(a)=(1_{\mathbb D_ZA}\otimes a)\,c_A
		=(\mathbb D_Za\otimes 1_B)\,c_B .
	\end{equation}
	Call $k\in\operatorname{Hom}(\mathcal O_Z,\mathbb D_ZA\otimes A)$
	\emph{nondegenerate} if $b\mapsto(1\otimes b)\,k$ is a bijection
	$\operatorname{End}(A)\to\operatorname{Hom}(\mathcal O_Z,
	\mathbb D_ZA\otimes A)$.  Then $k=(1\otimes s)\,c_A$ for an automorphism
	$s$ of $A$.  Indeed, put $s=\mathrm{Cop}_{A,A}^{-1}(k)$; then
	$(1\otimes b)\,k=(1\otimes bs)\,c_A=\mathrm{Cop}_{A,A}(bs)$, so $b\mapsto bs$ is
	a bijection of $\operatorname{End}(A)$.  Choose $s'$ with $s's=1_A$;
	then $(ss')\,s=s=1_A\,s$, so $ss'=1_A$.
	
	The \emph{transposed copairing} is the composite
	\[
	c^{\mathrm t}_A:\mathcal O_Z\xrightarrow{\ c_{\mathbb D_ZA}\ }
	\mathbb D_Z\mathbb D_ZA\otimes\mathbb D_ZA
	\xrightarrow{\ \mathrm{bd}_A^{-1}\otimes1\ }
	A\otimes\mathbb D_ZA
	\xrightarrow{\ \mathrm{sym}\ }\mathbb D_ZA\otimes A .
	\]
	For $b:A\to A'$ it satisfies
	\begin{equation}\label{eq:transposed-dinatural}
		(\mathbb D_Zb\otimes 1_{A'})\,c^{\mathrm t}_{A'}
		=(1_{\mathbb D_ZA}\otimes b)\,c^{\mathrm t}_A .
	\end{equation}
	Indeed, naturality of $\mathrm{bd}$ gives
	$b\,\mathrm{bd}_A^{-1}=\mathrm{bd}_{A'}^{-1}\,\mathbb D_Z\mathbb D_Zb$, and
	\eqref{eq:copairing-dinatural} for
	$\mathbb D_Zb:\mathbb D_ZA'\to\mathbb D_ZA$ gives
	$(\mathbb D_Z\mathbb D_Zb\otimes1)c_{\mathbb D_ZA}
	=(1\otimes\mathbb D_Zb)c_{\mathbb D_ZA'}$; hence
	\begin{align*}
		(1\otimes b)\,c^{\mathrm t}_A
		&=\mathrm{sym}\,(b\otimes1)(\mathrm{bd}_A^{-1}\otimes1)\,c_{\mathbb D_ZA}
		=\mathrm{sym}\,(\mathrm{bd}_{A'}^{-1}\otimes1)
		(\mathbb D_Z\mathbb D_Zb\otimes1)\,c_{\mathbb D_ZA}\\
		&=\mathrm{sym}\,(\mathrm{bd}_{A'}^{-1}\otimes1)
		(1\otimes\mathbb D_Zb)\,c_{\mathbb D_ZA'}
		=(\mathbb D_Zb\otimes1)\,\mathrm{sym}\,
		(\mathrm{bd}_{A'}^{-1}\otimes1)\,c_{\mathbb D_ZA'}\\
		&=(\mathbb D_Zb\otimes1)\,c^{\mathrm t}_{A'} .
	\end{align*}
	For a bounded $\mathcal C$-complex $V$ on $Z$, the map
	\begin{equation}\label{eq:transposed-mate}
		\Psi_{A,V}:\operatorname{Hom}(\mathbb D_ZA,V)\longrightarrow
		\operatorname{Hom}(\mathcal O_Z,V\otimes A),\qquad
		a\longmapsto(a\otimes 1_A)\,c^{\mathrm t}_A,
	\end{equation}
	is bijective.  Indeed, $(a\otimes1_A)\,\mathrm{sym}=\mathrm{sym}\,(1_A\otimes a)$
	and $(1_A\otimes a)(\mathrm{bd}_A^{-1}\otimes1)
	=(\mathrm{bd}_A^{-1}\otimes1)(1\otimes a)$, so
	\begin{equation}\label{eq:transposed-mate-formula}
		\Psi_{A,V}(a)
		=\mathrm{sym}\,(\mathrm{bd}_A^{-1}\otimes1_V)\,
		(1_{\mathbb D_Z\mathbb D_ZA}\otimes a)\,c_{\mathbb D_ZA}
		=\mathrm{sym}\,(\mathrm{bd}_A^{-1}\otimes1_V)\,
		\mathrm{Cop}_{\mathbb D_ZA,V}(a),
	\end{equation}
	and $\mathrm{Cop}_{\mathbb D_ZA,V}$ is bijective.  By
	\eqref{eq:transposed-dinatural} with $A'=A$,
	$(1\otimes b)\,c^{\mathrm t}_A=\Psi_{A,\mathbb D_ZA}(\mathbb D_Zb)$ for
	$b\in\operatorname{End}(A)$; as $b\mapsto\mathbb D_Zb$ and
	$\Psi_{A,\mathbb D_ZA}$ are bijective, $c^{\mathrm t}_A$ is
	nondegenerate.  Hence
	\begin{equation}\label{eq:transposed-twist}
		c^{\mathrm t}_A=(1\otimes\mathrm{ta}_A)\,c_A
	\end{equation}
	for an automorphism $\mathrm{ta}_A$ of $A$.
	
	With the shift identification $\mathrm{sh}$ of
	Section~\ref{subsec:intrinsic-open-kernels}, put
	$\mathrm{sh}'_A=(\mathrm{sh}_{A[1]}[-1])^{-1}:
	\mathbb D_Z(A[1])\simeq(\mathbb D_ZA)[-1]$; it is natural in $A$.  Let
	\[
	\mathrm{kz}_A:\mathbb D_Z(A[1])\otimes A[1]
	\xrightarrow{\ \mathrm{sh}'_A\otimes1\ }
	(\mathbb D_ZA)[-1]\otimes A[1]\simeq\mathbb D_ZA\otimes A
	\]
	be the composite whose second map is the Koszul identification, which
	is natural in both factors.  For $b\in\operatorname{End}(A[1])$,
	\[
	(1\otimes b)\,\mathrm{kz}_A^{-1}c^{\mathrm t}_A
	=\mathrm{kz}_A^{-1}(1\otimes b[-1])\,c^{\mathrm t}_A
	=\mathrm{kz}_A^{-1}\,\Psi_{A,\mathbb D_ZA}\bigl(\mathbb D_Z(b[-1])\bigr),
	\]
	so $\mathrm{kz}_A^{-1}c^{\mathrm t}_A=(1\otimes s)\,c_{A[1]}$ for an
	automorphism $s$ of $A[1]$.  With \eqref{eq:transposed-twist} for $A[1]$,
	the automorphism $\mathrm{sa}_A=\mathrm{ta}_{A[1]}s^{-1}$ of $A[1]$ satisfies
	\begin{equation}\label{eq:copairing-shift}
		c^{\mathrm t}_{A[1]}=(1\otimes\mathrm{sa}_A)\,\mathrm{kz}_A^{-1}c^{\mathrm t}_A .
	\end{equation}
	Finally put
	\begin{equation}\label{eq:constant-self-duality}
		\mathrm{sd}_Z=\varrho_{\mathbb D_Z\mathcal O_Z}\,c^{\mathrm t}_{\mathcal O_Z}:
		\mathcal O_Z\longrightarrow\mathbb D_Z\mathcal O_Z\otimes\mathcal O_Z
		\longrightarrow\mathbb D_Z\mathcal O_Z .
	\end{equation}
	
	Let $f:Y\to Z$ be a morphism of smooth spaces and $R=f^{-1}\mathcal O_Z$.
	On homotopically flat resolutions,
	Lemma~\ref{lem:analytic-coefficients} computes
	$f^\dagger A=\mathcal O_Y\widetilde\otimes_Rf^{-1}A$, with the
	transfer action: a vector field $\partial$ on $Y$ acts by
	$\partial(y\otimes a)=\partial(y)\otimes a+\sum_iy\,\partial(z_i)\otimes
	\partial_{z_i}a$ in local coordinates $z_i$ on $Z$.  The unit identification
	$\mathrm{so}_f:f^\dagger\mathcal O_Z\simeq\mathcal O_Y$ of Lemma~\ref{lem:analytic-coefficients} is
	$\mathcal O_Y\widetilde\otimes_RR\simeq\mathcal O_Y$, and the inverse of the tensor comparison
	$\mathrm{tc}_f$ of \eqref{eq:tensor-comparison},
	\[
	\mathrm{tc}_f^{-1}:f^\dagger(A\otimes B)\simeq f^\dagger A\otimes f^\dagger B,
	\qquad
	y\otimes(a\otimes b)\longmapsto(y\otimes a)\otimes(1\otimes b),
	\]
	is the unshifted form of \cite[Lemma~3.10]{BodeHolonomic}.  For
	$g:X\to Y$, the inverse
	$\pi_{g,f}^{-1}:(fg)^\dagger A\simeq g^\dagger f^\dagger A$ of the composition isomorphism of
	Lemma~\ref{lem:analytic-coefficients} is
	$x\otimes a\mapsto x\otimes(1\otimes a)$.  These formulas are natural,
	are applied termwise, and so commute with the Koszul shift
	identifications.  The first two maps are $\Dcap_Y$-linear and
	$\pi_{g,f}^{-1}$ is $\Dcap_X$-linear.  On
	$y\otimes(a\otimes b)$ the transfer action and the diagonal action on
	$f^\dagger A\otimes f^\dagger B$ both give
	$\partial(y)\otimes(a\otimes b)+\sum_iy\,\partial(z_i)\otimes
	(\partial_{z_i}a\otimes b+a\otimes\partial_{z_i}b)$, and similarly for
	$\mathrm{so}_f$ and $\pi_{g,f}^{-1}$.  Evaluating both sides on elements
	$y\otimes(a\otimes1)$, $x\otimes(a\otimes b)$ and $x\otimes r$ gives
	\begin{equation}\label{eq:dagger-coherence}
		\begin{aligned}
			\varrho_{f^\dagger A}\,(1\otimes\mathrm{so}_f)\,\mathrm{tc}_f^{-1}
			&=f^\dagger\varrho_A,\\
			(\pi_{g,f}^{-1}\otimes\pi_{g,f}^{-1})\,\mathrm{tc}_{fg}^{-1}
			&=\mathrm{tc}_g^{-1}\,g^\dagger(\mathrm{tc}_f^{-1})\,
			\pi_{g,f}^{-1},\\
			\mathrm{so}_{fg}&=\mathrm{so}_g\,g^\dagger(\mathrm{so}_f)\,\pi_{g,f}^{-1}.
		\end{aligned}
	\end{equation}
	We identify $1_Z^\dagger$ with the identity functor by the unit
	isomorphism of the transfer; then $\mathrm{tc}_{1_Z}^{-1}$ and $\mathrm{so}_{1_Z}$ are
	identities, and so is $\pi_{g,f}^{-1}$ when $f$ or $g$ is an identity.
	
	\begin{lemma}[The unshifted duality comparison]
		\label{lem:unshifted-duality-comparison}
		Let $f:Y\to Z$ be a morphism of smooth spaces, with
		$r=\dim Y-\dim Z$.  Let $\mathcal K_f$ be the full subcategory of
		bounded $\mathcal C$-complexes $M$ on $Z$ for which $f^\dagger M$ and
		$f^\dagger\mathbb D_ZM$ are bounded $\mathcal C$-complexes.
		\begin{enumerate}[label=(\roman*)]
			\item For $M\in\mathcal K_f$ there is a unique morphism
			$\mathrm{du}_{f,M}:\mathbb D_Yf^\dagger M\to f^\dagger\mathbb D_ZM$ with
			\begin{equation}\label{eq:unshifted-duality-comparison}
				(\mathrm{du}_{f,M}\otimes 1_{f^\dagger M})\,c^{\mathrm t}_{f^\dagger M}
				=\mathrm{tc}_f^{-1}\,f^\dagger(c^{\mathrm t}_M)\,\mathrm{so}_f^{-1}:
				\mathcal O_Y\longrightarrow
				f^\dagger\mathbb D_ZM\otimes f^\dagger M .
			\end{equation}
			For $u:M\to N$ in $\mathcal K_f$,
			$\mathrm{du}_{f,M}\,\mathbb D_Y(f^\dagger u)=f^\dagger(\mathbb D_Zu)\,\mathrm{du}_{f,N}$.
			If $Y^\circ\subset Y$ and $Z^\circ\subset Z$ are admissible opens with
			$f(Y^\circ)\subset Z^\circ$ and $f^\circ:Y^\circ\to Z^\circ$ is the
			restriction, then $M|_{Z^\circ}\in\mathcal K_{f^\circ}$ and
			$\mathrm{du}_{f,M}|_{Y^\circ}=\mathrm{du}_{f^\circ,M|_{Z^\circ}}$.
			\item $\mathrm{du}_{1_Z,M}=1$.  If $g:X\to Y$, $M\in\mathcal K_f\cap\mathcal K_{fg}$
			and $f^\dagger M\in\mathcal K_g$, then
			\[
			\pi_{g,f}^{-1}\,\mathrm{du}_{fg,M}\,\mathbb D_X(\pi_{g,f}^{-1})
			=(g^\dagger\mathrm{du}_{f,M})\,\mathrm{du}_{g,f^\dagger M}.
			\]
			\item Let $\mathrm{du}^{c}_{f,M}$ be defined by
			\eqref{eq:unshifted-duality-comparison} with $c_M$ in place of
			$c^{\mathrm t}_M$ on the right-hand side.  Then
			$\mathrm{du}_{f,M}=\mathrm{du}^{c}_{f,M}\,\mathbb D_Y(f^\dagger\mathrm{ta}_M)$.  If
			$\mathrm{du}_{f,M}$ is an isomorphism, then with $f^!=f^\dagger[r]$ it
			gives $\mathbb D_Yf^!M\simeq f^!\mathbb D_ZM[-2r]$.
			\item $\mathrm{sd}_Z$ is an isomorphism, $\mathcal O_Z\in\mathcal K_f$, and
			\[
			\mathrm{du}_{f,\mathcal O_Z}\,\mathbb D_Y(\mathrm{so}_f)\,\mathrm{sd}_Y
			=f^\dagger(\mathrm{sd}_Z)\,\mathrm{so}_f^{-1}.
			\]
			In particular $\mathrm{du}_{f,\mathcal O_Z}$ is an isomorphism.
			\item $\mathcal K_f$ is closed under shifts, cones and retracts.  For
			$M\in\mathcal K_f$ there is an automorphism $\zeta$ of
			$f^\dagger(M[1])=(f^\dagger M)[1]$ with
			\[
			\mathrm{du}_{f,M[1]}=f^\dagger(\mathrm{sh}'_M)^{-1}\,
			\mathrm{du}_{f,M}[-1]\,\mathrm{sh}'_{f^\dagger M}\,\mathbb D_Y(\zeta).
			\]
			The invertibility locus of $\mathrm{du}_f$ in $\mathcal K_f$ is thick; by
			(iv) it contains the thick subcategory of $\mathcal K_f$ generated by
			$\mathcal O_Z$.
			\item Let $M$ and $N$ be bounded $\mathcal C$-complexes on $Z$ and $Z'$,
			and let $\mathrm{ic}$ be the interchange
			$(a\otimes b)\boxtimes(a'\otimes b')\mapsto
			(-1)^{|b||a'|}(a\boxtimes a')\otimes(b\boxtimes b')$.  There is a
			unique morphism
			\begin{equation}\label{eq:exterior-duality-comparison}
				\mathrm{du}_{\boxtimes,M,N}:\mathbb D_{Z\times Z'}(M\boxtimes N)
				\longrightarrow\mathbb D_ZM\boxtimes\mathbb D_{Z'}N
			\end{equation}
			with $(\mathrm{du}_{\boxtimes,M,N}\otimes1)\,c^{\mathrm t}_{M\boxtimes N}
			=\mathrm{ic}\,(c^{\mathrm t}_M\boxtimes c^{\mathrm t}_N)\,\xi_{Z,Z'}^{-1}$.  It
			is natural in each variable and compatible with restriction to
			products of admissible opens, and
			$\mathrm{du}_{\boxtimes,M,N}=\mathrm{du}^{c}_{\boxtimes,M,N}\,
			\mathbb D_{Z\times Z'}(\mathrm{ta}_M\boxtimes\mathrm{ta}_N)$, where
			$\mathrm{du}^{c}_\boxtimes$ is defined with $c_M\boxtimes c_N$ in place of
			$c^{\mathrm t}_M\boxtimes c^{\mathrm t}_N$.  Moreover
			\[
			\mathrm{du}_{\boxtimes,\mathcal O_Z,\mathcal O_{Z'}}\,
			\mathbb D_{Z\times Z'}(\xi_{Z,Z'})\,\mathrm{sd}_{Z\times Z'}
			=(\mathrm{sd}_Z\boxtimes\mathrm{sd}_{Z'})\,\xi_{Z,Z'}^{-1}.
			\]
			The invertibility locus of $\mathrm{du}_\boxtimes$ is thick in each variable.
		\end{enumerate}
	\end{lemma}
	\begin{proof}
		Put $U=f^\dagger M$ and $V=f^\dagger\mathbb D_ZM$.  For
		$M\in\mathcal K_f$ these are bounded $\mathcal C$-complexes on $Y$.
		To compare two maps from $\mathbb D_YU$ to $V$ we will compare
		the corresponding copairings.  This allows us to use the
		tensor comparison for $f^\dagger$ before we know whether the
		duality comparison is invertible.
		
		(i) By \eqref{eq:transposed-mate}, $\Psi_{U,V}$ is bijective;
		$\mathrm{du}_{f,M}$ is the preimage of the right-hand side of
		\eqref{eq:unshifted-duality-comparison}.  Thus a morphism
		$a:\mathbb D_YU\to V$ equals $\mathrm{du}_{f,M}$ if and only if
		$\Psi_{U,V}(a)=\mathrm{tc}_f^{-1} f^\dagger(c^{\mathrm t}_M)\mathrm{so}_f^{-1}$.  For
		$u:M\to N$ put $U'=f^\dagger N$.  By \eqref{eq:transposed-dinatural}
		for $f^\dagger u$ and for $u$, and naturality of $\mathrm{tc}_f^{-1}$,
		\begin{align*}
			\Psi_{U',V}\bigl(\mathrm{du}_{f,M}\,\mathbb D_Y(f^\dagger u)\bigr)
			&=(\mathrm{du}_{f,M}\otimes1)(1\otimes f^\dagger u)\,c^{\mathrm t}_U\\
			&=(1\otimes f^\dagger u)\,\mathrm{tc}_f^{-1} f^\dagger(c^{\mathrm t}_M)\,\mathrm{so}_f^{-1}\\
			&=\mathrm{tc}_f^{-1} f^\dagger\bigl((1\otimes u)\,c^{\mathrm t}_M\bigr)\mathrm{so}_f^{-1}\\
			&=\mathrm{tc}_f^{-1} f^\dagger\bigl((\mathbb D_Zu\otimes1)\,c^{\mathrm t}_N\bigr)
			\mathrm{so}_f^{-1}\\
			&=(f^\dagger\mathbb D_Zu\otimes1)\,(\mathrm{du}_{f,N}\otimes1)\, c^{\mathrm t}_{U'} \\
			&=\Psi_{U',V}\bigl(f^\dagger(\mathbb D_Zu)\,\mathrm{du}_{f,N}\bigr).
		\end{align*}
		Injectivity of $\Psi_{U',V}$ gives naturality.  Restriction to
		admissible opens preserves bounded $\mathcal C$-complexes and commutes
		with $f^\dagger$ and $\mathbb D$, so $M|_{Z^\circ}\in\mathcal K_{f^\circ}$.
		The isomorphism \eqref{eq:spencer-copairing} is the derived global
		sections of an isomorphism of internal Hom complexes, so restriction
		to $Z^\circ$ carries $c_M$ to $c_{M|_{Z^\circ}}$; biduality and the
		symmetry commute with restriction, hence so does $c^{\mathrm t}$.  By
		Lemma~\ref{lem:analytic-coefficients}, $\mathrm{so}_f$ and $\mathrm{tc}_f^{-1}$ restrict
		to $\mathrm{so}_{f^\circ}$ and $\mathrm{tc}_{f^\circ}^{-1}$.  Restricting
		\eqref{eq:unshifted-duality-comparison} to $Y^\circ$ therefore gives
		the defining identity of $\mathrm{du}_{f^\circ,M|_{Z^\circ}}$ for
		$\mathrm{du}_{f,M}|_{Y^\circ}$, and injectivity of $\Psi$ on $Y^\circ$
		proves the restriction assertion.
		
		(ii) For $f=1_Z$ the right-hand side of
		\eqref{eq:unshifted-duality-comparison} is $c^{\mathrm t}_M
		=\Psi_{M,\mathbb D_ZM}(1_{\mathbb D_ZM})$, so $\mathrm{du}_{1_Z,M}=1$.  For the
		composition law put $U_1=f^\dagger M$, $V_1=f^\dagger\mathbb D_ZM$,
		$U=(fg)^\dagger M$, $U_2=g^\dagger U_1$ and $V_2=g^\dagger V_1$.  By
		\eqref{eq:unshifted-duality-comparison} for $g$ at $U_1$, naturality
		of $\mathrm{tc}_g^{-1}$, \eqref{eq:unshifted-duality-comparison} for $f$ at $M$,
		naturality of $\pi_{g,f}^{-1}$ and \eqref{eq:dagger-coherence},
		\begin{align*}
			\Psi_{U_2,V_2}\bigl((g^\dagger\mathrm{du}_{f,M})\,\mathrm{du}_{g,U_1}\bigr)
			&=(g^\dagger\mathrm{du}_{f,M}\otimes1)\,
			\mathrm{tc}_g^{-1} g^\dagger(c^{\mathrm t}_{U_1})\,\mathrm{so}_g^{-1}\\
			&=\mathrm{tc}_g^{-1} g^\dagger\bigl((\mathrm{du}_{f,M}\otimes1)\,c^{\mathrm t}_{U_1}\bigr)
			\mathrm{so}_g^{-1}\\
			&=\mathrm{tc}_g^{-1} g^\dagger(\mathrm{tc}_f^{-1})\,g^\dagger f^\dagger(c^{\mathrm t}_M)\,
			g^\dagger(\mathrm{so}_f)^{-1}\mathrm{so}_g^{-1}\\
			&=\mathrm{tc}_g^{-1} g^\dagger(\mathrm{tc}_f^{-1})\,\pi_{g,f}^{-1}\,
			(fg)^\dagger(c^{\mathrm t}_M)\,\mathrm{so}_{fg}^{-1}\\
			&=(\pi_{g,f}^{-1}\otimes\pi_{g,f}^{-1})\,\mathrm{tc}_{fg}^{-1}\, (fg)^\dagger(c^{\mathrm t}_M)\,\mathrm{so}_{fg}^{-1} \\
			&=(\pi_{g,f}^{-1}\otimes\pi_{g,f}^{-1})\, (\mathrm{du}_{fg,M}\otimes1)\,c^{\mathrm t}_U .
		\end{align*}
		By \eqref{eq:transposed-dinatural} for $\pi_{g,f}^{-1}:U\to U_2$,
		\begin{align*}
			\Psi_{U_2,V_2}\bigl(\pi_{g,f}^{-1}\,\mathrm{du}_{fg,M}\,
			\mathbb D_X(\pi_{g,f}^{-1})\bigr)
			&=(\pi_{g,f}^{-1}\mathrm{du}_{fg,M}\otimes1)\,
			(\mathbb D_X(\pi_{g,f}^{-1})\otimes1)\,c^{\mathrm t}_{U_2}\\
			&=(\pi_{g,f}^{-1}\mathrm{du}_{fg,M}\otimes1)\,
			(1\otimes\pi_{g,f}^{-1})\,c^{\mathrm t}_U\\
			&=(\pi_{g,f}^{-1}\otimes\pi_{g,f}^{-1})\,
			(\mathrm{du}_{fg,M}\otimes1)\,c^{\mathrm t}_U .
		\end{align*}
		Injectivity of $\Psi_{U_2,V_2}$ gives the composition law.
		
		(iii) By \eqref{eq:transposed-mate}, $\mathrm{du}^{c}_{f,M}$ is defined.
		Using \eqref{eq:transposed-twist}, naturality of $\mathrm{tc}_f^{-1}$ and
		\eqref{eq:transposed-dinatural} for $f^\dagger\mathrm{ta}_M$,
		\begin{align*}
			\Psi_{U,V}(\mathrm{du}_{f,M})
			&=(1\otimes f^\dagger\mathrm{ta}_M)\,\mathrm{tc}_f^{-1} f^\dagger(c_M)\,\mathrm{so}_f^{-1}
			=(1\otimes f^\dagger\mathrm{ta}_M)\,(\mathrm{du}^{c}_{f,M}\otimes1)\,c^{\mathrm t}_U\\
			&=(\mathrm{du}^{c}_{f,M}\otimes1)\,(\mathbb D_Y(f^\dagger\mathrm{ta}_M)\otimes1)\,
			c^{\mathrm t}_U
			=\Psi_{U,V}\bigl(\mathrm{du}^{c}_{f,M}\,\mathbb D_Y(f^\dagger\mathrm{ta}_M)\bigr).
		\end{align*}
		If $\mathrm{du}_{f,M}$ is an isomorphism, then
		\[
		\mathbb D_Yf^!M=\mathbb D_Y(U[r])\simeq(\mathbb D_YU)[-r]
		\xrightarrow{\ \mathrm{du}_{f,M}[-r]\ }V[-r]=f^!\mathbb D_ZM[-2r].
		\]
		
		(iv) The trivial connection is $0$-holonomic by
		\cite[Proposition~4.3]{BodeHolonomic}. For a bounded
		$\mathcal C$-complex $V$, the composite
		\begin{align*}
		 \operatorname{Hom}(\mathbb D_Z\mathcal O_Z,V)
		 &\xrightarrow{\ \Psi_{\mathcal O_Z,V}\ }
		 \operatorname{Hom}(\mathcal O_Z,V\otimes\mathcal O_Z)
		 \xrightarrow{\ \varrho_V\circ-\ }
		 \operatorname{Hom}(\mathcal O_Z,V)
		\end{align*}
		is bijective. By naturality of $\varrho$ it takes $a$
		to $a\,\mathrm{sd}_Z$. Hence $\mathrm{sd}_Z$ is an
		isomorphism by Yoneda. In particular,
		$f^\dagger\mathbb D_Z\mathcal O_Z\simeq
		 f^\dagger\mathcal O_Z\simeq\mathcal O_Y$, so that
		$\mathcal O_Z\in\mathcal K_f$.
		By \eqref{eq:dagger-coherence},
		\eqref{eq:unshifted-duality-comparison}, naturality of $\varrho$ and
		\eqref{eq:transposed-dinatural} for $\mathrm{so}_f:f^\dagger\mathcal O_Z\to
		\mathcal O_Y$,
		\begin{align*}
			f^\dagger(\mathrm{sd}_Z)\,\mathrm{so}_f^{-1}
			&=\varrho\,(1\otimes\mathrm{so}_f)\,\mathrm{tc}_f^{-1} f^\dagger(c^{\mathrm t}_{\mathcal O_Z})\,
			\mathrm{so}_f^{-1}
			=\varrho\,(1\otimes\mathrm{so}_f)\,(\mathrm{du}_{f,\mathcal O_Z}\otimes1)\,
			c^{\mathrm t}_{f^\dagger\mathcal O_Z}\\
			&=\mathrm{du}_{f,\mathcal O_Z}\,\varrho\,(1\otimes\mathrm{so}_f)\,
			c^{\mathrm t}_{f^\dagger\mathcal O_Z}\\
			&=\mathrm{du}_{f,\mathcal O_Z}\,\varrho\,(\mathbb D_Y(\mathrm{so}_f)\otimes1)\,
			c^{\mathrm t}_{\mathcal O_Y}\\
			&=\mathrm{du}_{f,\mathcal O_Z}\,\mathbb D_Y(\mathrm{so}_f)\,\mathrm{sd}_Y .
		\end{align*}
		Solving for $\mathrm{du}_{f,\mathcal O_Z}$ expresses
		it as a composite of isomorphisms.
		
		(v) The functors $f^\dagger$ and $\mathbb D_Z$ are exact and preserve
		retract diagrams, and bounded $\mathcal C$-complexes are closed under
		shifts, cones and retracts
		(Section~\ref{subsec:coefficient-categories}); hence so is
		$\mathcal K_f$.  Identify $f^\dagger(M[1])$ with $U[1]$, let
		$\mathrm{kz}''$ be the composite of $f^\dagger(\mathrm{sh}'_M)\otimes1$
		with the Koszul identification
		$(f^\dagger\mathbb D_ZM)[-1]\otimes U[1]\simeq V\otimes U$, and put
		$\widetilde{\mathrm{du}}=f^\dagger(\mathrm{sh}'_M)^{-1}\mathrm{du}_{f,M}[-1]\,
		\mathrm{sh}'_U$.  Naturality of the Koszul identification gives
		$\mathrm{kz}''^{-1}(\mathrm{du}_{f,M}\otimes1)
		=(\widetilde{\mathrm{du}}\otimes1)\,\mathrm{kz}_U^{-1}$, and
		$\mathrm{tc}_f^{-1} f^\dagger(\mathrm{kz}_M^{-1})=\mathrm{kz}''^{-1}\mathrm{tc}_f^{-1}$.  By
		\eqref{eq:copairing-shift} on $Z$ and on $Y$,
		\begin{align*}
			\Psi_{U[1],f^\dagger\mathbb D_Z(M[1])}(\mathrm{du}_{f,M[1]})
			&=(1\otimes f^\dagger\mathrm{sa}_M)\,\mathrm{tc}_f^{-1} f^\dagger(\mathrm{kz}_M^{-1})\,
			f^\dagger(c^{\mathrm t}_M)\,\mathrm{so}_f^{-1}
			\\ &=(1\otimes f^\dagger\mathrm{sa}_M)\,\mathrm{kz}''^{-1}
			(\mathrm{du}_{f,M}\otimes1)\,c^{\mathrm t}_U\\
			&=(1\otimes f^\dagger\mathrm{sa}_M)\,(\widetilde{\mathrm{du}}\otimes1)\,
			\mathrm{kz}_U^{-1}c^{\mathrm t}_U
			\\ &=(\widetilde{\mathrm{du}}\otimes1)\,
			\bigl(1\otimes f^\dagger(\mathrm{sa}_M)\,\mathrm{sa}_U^{-1}\bigr)\,
			c^{\mathrm t}_{U[1]}\\
			&=\Psi\bigl(\widetilde{\mathrm{du}}\,
			\mathbb D_Y(f^\dagger(\mathrm{sa}_M)\,\mathrm{sa}_U^{-1})\bigr).
		\end{align*}
		This proves the shift formula with
		$\zeta=f^\dagger(\mathrm{sa}_M)\,\mathrm{sa}_U^{-1}$.  In particular
		$\mathrm{du}_{f,M[1]}$ is an isomorphism if and only if $\mathrm{du}_{f,M}$ is.
		
		Let $M_1\xrightarrow{u}M_2\xrightarrow{v}M_3\xrightarrow{w}M_1[1]$ be a
		distinguished triangle in $\mathcal K_f$ with $\mathrm{du}_{f,M_1}$ and
		$\mathrm{du}_{f,M_2}$ invertible.  Write $F=\mathbb D_Yf^\dagger$ and
		$G=f^\dagger\mathbb D_Z$, and put
		\begin{gather*}
			\partial=F(w)\,(\mathrm{sh}'_{f^\dagger M_1})^{-1},\qquad
			\partial'=G(w)\,f^\dagger(\mathrm{sh}'_{M_1})^{-1},\\
			\varphi_i=f^\dagger(\mathrm{sh}'_{M_i})\,\mathrm{du}_{f,M_i[1]}\,
			(\mathrm{sh}'_{f^\dagger M_i})^{-1}\quad(i=1,2).
		\end{gather*}
		By the shift formula, $\varphi_1$ and $\varphi_2$ are isomorphisms.  The
		functors $F$ and $G$ are exact and contravariant, so for every object $T$
		the rows of
		\[
		\begin{tikzcd}[column sep=1.1em,cells={inner xsep=1.5pt}]
			{(T,(FM_2)[-1])}\ar[r]\ar[d,"\varphi_2"]&{(T,(FM_1)[-1])}\ar[r,"\partial"]
			\ar[d,"\varphi_1"]&{(T,FM_3)}\ar[r]\ar[d,"\mathrm{du}_{f,M_3}"]
			&{(T,FM_2)}\ar[r]\ar[d,"\mathrm{du}_{f,M_2}"]&{(T,FM_1)}\ar[d,"\mathrm{du}_{f,M_1}"]\\
			{(T,(GM_2)[-1])}\ar[r]&{(T,(GM_1)[-1])}\ar[r,"\partial'"]&{(T,GM_3)}\ar[r]
			&{(T,GM_2)}\ar[r]&{(T,GM_1)}
		\end{tikzcd}
		\]
		are exact.  Here $(T,-)=\operatorname{Hom}(T,-)$, the vertical maps are
		composition, and the unlabeled horizontal maps are composition with
		$(Fu)[-1]$, $Fv$, $Fu$ and their analogues for $G$.  Naturality (i) for
		$w$ gives $\mathrm{du}_{f,M_3}F(w)=G(w)\mathrm{du}_{f,M_1[1]}$, hence
		$\mathrm{du}_{f,M_3}\,\partial=\partial'\varphi_1$.  Naturality (i) for $u[1]$
		and naturality of $\mathrm{sh}'$ give
		$\varphi_1\,(Fu)[-1]=(Gu)[-1]\,\varphi_2$, and naturality (i) for $v$
		and $u$ gives the last two squares.  By the five lemma,
		$(\mathrm{du}_{f,M_3})_*$ is bijective for every $T$, so $\mathrm{du}_{f,M_3}$ is an
		isomorphism.  The rotated triangles
		$M_2\to M_3\to M_1[1]\to M_2[1]$ and $M_3[-1]\to M_1\to M_2\to M_3$,
		together with the shift formula, give the other two cases.
		A retract diagram $M\to N\to M$ with composite
		$1_M$ gives, by (i), $\mathrm{du}_{f,M}$ as a retract of $\mathrm{du}_{f,N}$; so the
		locus is closed under retracts.
		
		(vi) Let the cohomology of $M$ and $N$ be concentrated
		in $[a,b]$ and $[d,e]$, respectively. The exterior
		product of two coadmissible modules is coadmissible
		in degree zero by \cite[Lemma~3.5]{BodeHolonomic}.
		The finite truncation towers in the two variables
		therefore place the cohomology of $M\boxtimes N$
		in $[a+d,b+e]$. It is a $\mathcal C$-complex by
		the same lemma. This applies also to
		$\mathbb D_ZM\boxtimes\mathbb D_{Z'}N$ with the
		bounds of Lemma~\ref{lem:bounded-duality}(i).
		Hence $\mathrm{du}_{\boxtimes,M,N}$
		is the preimage of $\mathrm{ic}\,(c^{\mathrm t}_M\boxtimes c^{\mathrm t}_N)\,
		\xi_{Z,Z'}^{-1}$ under
		$\Psi_{M\boxtimes N,\mathbb D_ZM\boxtimes\mathbb D_{Z'}N}$.  For
		$u:M\to M'$, \eqref{eq:transposed-dinatural} for $u\boxtimes1_N$ and
		for $u$, and naturality of $\mathrm{ic}$, give
		\begin{align*}
			\Psi\bigl(\mathrm{du}_{\boxtimes,M,N}\,\mathbb D(u\boxtimes1)\bigr)
			&=(\mathrm{du}_{\boxtimes,M,N}\otimes1)\,(1\otimes(u\boxtimes1))\,
			c^{\mathrm t}_{M\boxtimes N}\\
			&=(1\otimes(u\boxtimes1))\,\mathrm{ic}\,(c^{\mathrm t}_M\boxtimes c^{\mathrm t}_N)\,
			\xi_{Z,Z'}^{-1}\\
			&=\mathrm{ic}\,\bigl((1\otimes u)c^{\mathrm t}_M\boxtimes c^{\mathrm t}_N\bigr)\,
			\xi_{Z,Z'}^{-1}\\
			&=((\mathbb D_Zu\boxtimes1)\otimes1)\,\mathrm{ic}\, (c^{\mathrm t}_{M'}\boxtimes c^{\mathrm t}_N)\,\xi_{Z,Z'}^{-1} \\
			&=\Psi\bigl((\mathbb D_Zu\boxtimes1)\,\mathrm{du}_{\boxtimes,M',N}\bigr),
		\end{align*}
		and the second variable is symmetric.  Restriction is proved as in (i),
		since $\mathrm{ic}$ and $\xi_{Z,Z'}$ commute with restriction to products of
		admissible opens.  By \eqref{eq:transposed-twist},
		$\mathrm{ic}\,(c^{\mathrm t}_M\boxtimes c^{\mathrm t}_N)
		=(1\otimes(\mathrm{ta}_M\boxtimes\mathrm{ta}_N))\,\mathrm{ic}\,(c_M\boxtimes c_N)$, and the
		computation of (iii) gives
		$\mathrm{du}_{\boxtimes,M,N}=\mathrm{du}^{c}_{\boxtimes,M,N}\,
		\mathbb D(\mathrm{ta}_M\boxtimes\mathrm{ta}_N)$.  For the normalization, evaluation on
		elements $(a\otimes1)\boxtimes(b\otimes1)$ gives
		$\varrho\,(1\otimes\xi_{Z,Z'})\,\mathrm{ic}=\varrho\boxtimes\varrho$ on
		$(A\otimes\mathcal O_Z)\boxtimes(B\otimes\mathcal O_{Z'})$.  Applying
		$\varrho\,(1\otimes\xi_{Z,Z'})$ to the defining identity at
		$(\mathcal O_Z,\mathcal O_{Z'})$ and using
		\eqref{eq:transposed-dinatural} for $\xi_{Z,Z'}$, as in (iv), gives
		\[
		\mathrm{du}_{\boxtimes,\mathcal O_Z,\mathcal O_{Z'}}\,
		\mathbb D(\xi_{Z,Z'})\,\mathrm{sd}_{Z\times Z'}
		=(\varrho\boxtimes\varrho)\,(c^{\mathrm t}_{\mathcal O_Z}\boxtimes
		c^{\mathrm t}_{\mathcal O_{Z'}})\,\xi_{Z,Z'}^{-1}
		=(\mathrm{sd}_Z\boxtimes\mathrm{sd}_{Z'})\,\xi_{Z,Z'}^{-1}.
		\]
		The derived exterior product is triangulated in
		each variable and, as just seen, preserves the
		bounded categories under consideration.
		To track the sign of $\mathrm{ic}$,
		let $a,b,c$ be the respective degrees in
		$\mathbb D M,M,\mathbb D N$.  Interchanging the middle entries
		contributes $bc$ to the exponent.  Let us shift $M$ or $N$ and
		compare two composites: $\mathrm{kz}$ in the shifted variable
		followed by $\mathrm{ic}$, and $\mathrm{ic}$ on the shifted entries
		followed by the Koszul identification on the exterior product.
		Their exponents are the left and right sides of the first line
		for a shift of $M$, and of the second line for a shift of $N$:
		\[
		\begin{aligned}
			a+bc&\equiv (b-1)c+a+c,\\
			c+bc&\equiv b(c+1)+a+b+a+c
		\end{aligned}
		\pmod 2 .
		\]
		Thus the interchange contributes no further sign.
		The computation of (v) carries over. Let us write it for a
		shift of $M$. Put $E=M\boxtimes N$ and
		$E'=\mathbb D_ZM\boxtimes\mathbb D_{Z'}N$. Let
		$x:(M[1])\boxtimes N\simeq E[1]$ and
		$y:\mathbb D_Z(M[1])\boxtimes\mathbb D_{Z'}N\simeq E'[-1]$ be
		the shift identifications used above, $y$ through
		$\mathrm{sh}'_M\boxtimes1$, and let
		$\mathrm{kz}^{\boxtimes}:E'[-1]\otimes E[1]\simeq E'\otimes E$
		be the Koszul identification. The sign computation says that
		$\mathrm{ic}\,(\mathrm{kz}_M^{-1}\boxtimes1)
		=(y^{-1}\otimes x^{-1})\,(\mathrm{kz}^{\boxtimes})^{-1}\,\mathrm{ic}$.
		By \eqref{eq:copairing-shift} for $M$ and for $E$, naturality of
		$\mathrm{ic}$ and of the Koszul identification, and
		\eqref{eq:transposed-dinatural}, injectivity of $\Psi$ gives
		\[
		\mathrm{du}_{\boxtimes,M[1],N}
		=y^{-1}\,\mathrm{du}_{\boxtimes,M,N}[-1]\,\mathrm{sh}'_E\,
		\mathbb D_{Z\times Z'}(b),\qquad
		b=(\mathrm{sa}_M\boxtimes1_N)\,x^{-1}\,\mathrm{sa}_E^{-1}.
		\]
		The second variable is treated in the same way.  The triangle
		and retract arguments of (v) then prove thickness in each variable.
	\end{proof}
	
	\begin{unremark}
		Let us check the dimension shift when we compare our
		construction with \cite[Theorem~3.12]{BodeHolonomic}.
		Let $f:Y\to Z$ be smooth of relative dimension $r$. Let us first
		take $M=\mathcal O_Z$. By Lemma~\ref{lem:analytic-coefficients}
		and part~(iv) above we obtain
		\[
		\mathbb D_Y f^!\mathcal O_Z\simeq\mathcal O_Y[-r],
		\qquad f^!\mathbb D_Z\mathcal O_Z\simeq\mathcal O_Y[r].
		\]
		Thus the formula with $f^!$ on both sides and no further shift
		cannot hold in our conventions for $r>0$ and $Y\ne\varnothing$.
		We work with $f^\dagger=f^![-r]$. Whenever $\mathrm{du}_{f,M}$
		is invertible, part~(iii) gives
		\[
		\mathbb D_Y f^!M\simeq f^!\mathbb D_ZM[-2r].
		\]
		In Section~\ref{subsec:standard-galleries} we need the actual
		map induced by \eqref{eq:spencer-copairing}. Its composition law
		will allow us to factor the comparison for a transverse immersion
		through smooth comparisons. We prove the required invertibility
		in Lemma~\ref{lem:transverse-constant-normal}.
	\end{unremark}
	
	\begin{lemma}[Exterior comparison and smooth pullback]
		\label{lem:exterior-smooth-pullback}
		Let $f:U\to Y$ and $g:\widetilde U\to\widetilde Y$ be morphisms of smooth
		spaces and $F=f\times g$.  For $M\in\mathscr D_{\rm amb}(Y)$ and
		$N\in\mathscr D_{\rm amb}(\widetilde Y)$ let
		$\mathrm{ex}_{M,N}:M\boxtimes N\to p_Y^\dagger M\otimes
		p_{\widetilde Y}^\dagger N$ be \eqref{eq:exterior-comparison}, and let $\mathrm{xp}_{M,N}$ be the composite
		\begin{equation}\label{eq:exterior-pullback-nu}
			\begin{aligned}
				F^\dagger(M\boxtimes N)
				&\xrightarrow{F^\dagger(\mathrm{ex}_{M,N})}
				F^\dagger(p_Y^\dagger M\otimes p_{\widetilde Y}^\dagger N)
				\xrightarrow{\ \mathrm{tc}_F^{-1}\ }
				F^\dagger p_Y^\dagger M\otimes F^\dagger p_{\widetilde Y}^\dagger N\\
				&\xrightarrow{\ \kappa\otimes\widetilde\kappa\ }
				p_U^\dagger f^\dagger M\otimes p_{\widetilde U}^\dagger g^\dagger N
				\xrightarrow{\ \mathrm{ex}_{f^\dagger M,g^\dagger N}^{-1}\ }
				f^\dagger M\boxtimes g^\dagger N,
			\end{aligned}
		\end{equation}
		with $\kappa=\pi_{p_U,f}^{-1}\,\pi_{F,p_Y}$, using
		$p_YF=fp_U$ and the composition isomorphisms $\pi$ of
		Lemma~\ref{lem:analytic-coefficients}, and $\widetilde\kappa$ the analogue for $N$.
		\begin{enumerate}[label=(\roman*)]
			\item $\mathrm{xp}$ is a natural isomorphism, and for $A,B\in\mathscr D_{\rm amb}(Y)$
			and $A',B'\in\mathscr D_{\rm amb}(\widetilde Y)$
			\begin{equation}\label{eq:exterior-dagger-coherence}
				\begin{aligned}
					(\mathrm{xp}_{A,A'}\otimes\mathrm{xp}_{B,B'})\,\mathrm{tc}_F^{-1}\,F^\dagger(\mathrm{ic})
					&=\mathrm{ic}\,(\mathrm{tc}_f^{-1}\boxtimes\mathrm{tc}_g^{-1})\,
					\mathrm{xp}_{A\otimes B,A'\otimes B'},\\
					\mathrm{xp}_{\mathcal O_Y,\mathcal O_{\widetilde Y}}\,
					F^\dagger(\xi_{Y,\widetilde Y}^{-1})\,\mathrm{so}_F^{-1}
					&=(\mathrm{so}_f^{-1}\boxtimes\mathrm{so}_g^{-1})\,\xi_{U,\widetilde U}^{-1}.
				\end{aligned}
			\end{equation}
			\item If $M\in\mathcal K_f$, $N\in\mathcal K_g$ and $M\boxtimes N\in
			\mathcal K_F$, then
			\begin{equation}\label{eq:exterior-smooth-pullback}
				(\mathrm{du}_{f,M}\boxtimes\mathrm{du}_{g,N})\,
				\mathrm{du}_{\boxtimes,f^\dagger M,g^\dagger N}
				=\mathrm{xp}_{\mathbb DM,\mathbb DN}\,F^\dagger(\mathrm{du}_{\boxtimes,M,N})\,
				\mathrm{du}_{F,M\boxtimes N}\,\mathbb D(\mathrm{xp}_{M,N}).
			\end{equation}
			\item Under the hypotheses of (ii), suppose that the three comparisons $\mathrm{du}_{f,M}$,
			$\mathrm{du}_{g,N}$ and $\mathrm{du}_{F,M\boxtimes N}$ are invertible.
			If $\mathrm{du}_{\boxtimes,M,N}$ is an isomorphism, then so is
			$\mathrm{du}_{\boxtimes,f^\dagger M,g^\dagger N}$.
		\end{enumerate}
	\end{lemma}
	\begin{proof}
		(i) Each arrow of \eqref{eq:exterior-pullback-nu} is a natural
		isomorphism.  By the formulas of Lemma~\ref{lem:exterior-toolkit}(i),(ii) and
		before \eqref{eq:dagger-coherence}, none of which carries a sign,
		$\mathrm{xp}(x\otimes(m\boxtimes n))=
		x\,((1\otimes m)\boxtimes(1\otimes n))$.  Evaluating on elements
		$x\otimes((a\otimes b)\boxtimes(a'\otimes b'))$, where both sides give
		$(-1)^{|b||a'|}x\,\bigl(((1\otimes a)\boxtimes
		(1\otimes a'))\otimes((1\otimes b)\boxtimes(1\otimes b'))\bigr)$, and on
		$1$, where both sides give $(1\otimes1)\boxtimes(1\otimes1)$, yields the
		two lines of \eqref{eq:exterior-dagger-coherence}.
		
		(ii) Put $E=f^\dagger M\boxtimes g^\dagger N$ and
		$E'=f^\dagger\mathbb DM\boxtimes g^\dagger\mathbb DN$.
		By the hypotheses on $M$ and $N$ the four factors are bounded
		$\mathcal C$-complexes. To see that $E$ and $E'$ are bounded,
		let $A,B$ be two such factors of amplitudes $[a,b]$ and $[c,d]$.
		Applying $\boxtimes$ to the truncation triangles, first in $A$
		and then in $B$, we are reduced to
		\[
		\bigl(H^i(A)\boxtimes H^j(B)\bigr)[-i-j],
		\qquad a\leq i\leq b,\quad c\leq j\leq d.
		\]
		By \cite[Lemma~3.5]{BodeHolonomic} the unshifted products
		are coadmissible modules. Hence $A\boxtimes B$ is a
		$\mathcal C$-complex of amplitude contained in $[a+c,b+d]$.
		By \eqref{eq:transposed-mate},
		$\Psi_{E,E'}$ is injective, so it suffices to compare the images of the two
		sides.  By the definition of $\mathrm{du}_\boxtimes$, naturality of
		$\mathrm{ic}$ and \eqref{eq:unshifted-duality-comparison}, the left-hand
		side has image
		\[
		\mathrm{ic}\,\bigl(\mathrm{tc}_f^{-1} f^\dagger(c^{\mathrm t}_M)\,\mathrm{so}_f^{-1}\boxtimes
		\mathrm{tc}_g^{-1} g^\dagger(c^{\mathrm t}_N)\,\mathrm{so}_g^{-1}\bigr)\,
		\xi_{U,\widetilde U}^{-1}.
		\]
		For the other side we first move $\mathrm{xp}_{M,N}$ across
		the copairing by \eqref{eq:transposed-dinatural} and apply
		\eqref{eq:unshifted-duality-comparison} to $F$.  Naturality of
		$\mathrm{tc}_F^{-1}$ and the definition of $\mathrm{du}_{\boxtimes,M,N}$
		then express the result in terms of the two copairings on the
		original spaces.
		
		It remains to separate the two inverse images.  For this we use
		the first line of \eqref{eq:exterior-dagger-coherence} with
		$(A,B,A',B')=(\mathbb DM,M,\mathbb DN,N)$ and naturality of
		$\mathrm{xp}$ for $c^{\mathrm t}_M\boxtimes c^{\mathrm t}_N$.
		The second line of \eqref{eq:exterior-dagger-coherence} identifies
		the units in the last equality.  We obtain
		\begin{align*}
			&(\mathrm{xp}\,F^\dagger(\mathrm{du}_{\boxtimes,M,N})\,\mathrm{du}_{F,M\boxtimes N}\otimes\mathrm{xp}_{M,N})\,
			c^{\mathrm t}_{F^\dagger(M\boxtimes N)}\\
			&\quad=(\mathrm{xp}\otimes\mathrm{xp})\,(F^\dagger(\mathrm{du}_{\boxtimes,M,N})\otimes1)\,\mathrm{tc}_F^{-1}\,
			F^\dagger(c^{\mathrm t}_{M\boxtimes N})\,\mathrm{so}_F^{-1}\\
			&\quad=(\mathrm{xp}\otimes\mathrm{xp})\,\mathrm{tc}_F^{-1}\,F^\dagger(\mathrm{ic})\,
			F^\dagger(c^{\mathrm t}_M\boxtimes c^{\mathrm t}_N)\,
			F^\dagger(\xi_{Y,\widetilde Y}^{-1})\,\mathrm{so}_F^{-1}\\
			&\quad=\mathrm{ic}\,(\mathrm{tc}_f^{-1}\boxtimes\mathrm{tc}_g^{-1})\,
			\bigl(f^\dagger(c^{\mathrm t}_M)\boxtimes g^\dagger(c^{\mathrm t}_N)\bigr)\,
			\mathrm{xp}_{\mathcal O_Y,\mathcal O_{\widetilde Y}}\,
			F^\dagger(\xi_{Y,\widetilde Y}^{-1})\,\mathrm{so}_F^{-1}\\
			&\quad=\mathrm{ic}\,\bigl(\mathrm{tc}_f^{-1}f^\dagger(c^{\mathrm t}_M)\,\mathrm{so}_f^{-1}\boxtimes \\
			&\qquad \mathrm{tc}_g^{-1}g^\dagger(c^{\mathrm t}_N)\,\mathrm{so}_g^{-1}\bigr)\, \xi_{U,\widetilde U}^{-1}.
		\end{align*}
		This proves (ii).
		
		(iii) We can now read off the assertion from
		\eqref{eq:exterior-smooth-pullback}.  The maps $\mathrm{xp}$ and
		$\mathbb D(\mathrm{xp}_{M,N})$ are invertible by (i).  The three
		maps $\mathrm{du}_{f,M}\boxtimes\mathrm{du}_{g,N}$,
		$F^\dagger(\mathrm{du}_{\boxtimes,M,N})$ and
		$\mathrm{du}_{F,M\boxtimes N}$ are invertible by hypothesis.
		Solving the identity of (ii) for the remaining comparison proves
		the assertion.
	\end{proof}
	
	We now examine the duality comparisons on the direct
	images of trivial connections under closed immersions.
	Their behaviour under inverse images, together with
	the description of their endomorphisms in terms of
	horizontal functions, will allow us to study the
	invertibility of these comparisons locally.
	
	\begin{lemma}[Duality comparisons for closed constant images]
		\label{lem:transverse-constant-normal}
		For a closed immersion $i:S\to Y$ of smooth spaces,
		we call $L=i_+\mathcal O_S$ a \emph{closed constant
		image} and put
		\begin{equation}\label{eq:constant-image-self-duality}
			\delta_L=
			i_+(\mathrm{sd}_S)^{-1}
			\,\mathrm{pd}_{\mathcal O_S}^{-1}:
			\mathbb D_YL
			\longrightarrow i_+\mathbb D_S\mathcal O_S
			\longrightarrow L.
		\end{equation}
		Consider a Cartesian square of smooth spaces
		\[
			\begin{tikzcd}
				Z_T\arrow[r]\arrow[d]&Z\arrow[d,"h"]\\
				T\arrow[r,"e"']&V
			\end{tikzcd}
		\]
		in which $e$ and $h$ are transverse closed
		immersions, and put $H=h_+\mathcal O_Z$.
	
		\begin{enumerate}[label=(\roman*)]
			\item We have $H\in\mathcal K_e$, and the
			comparison
			\[
				\mathrm{du}_{e,H}:
				\mathbb D_Te^\dagger H
				\longrightarrow e^\dagger\mathbb D_VH
			\]
			is an isomorphism.
	
			\item For closed constant images $L$ on $Y$
			and $\widetilde L$ on $\widetilde Y$, the
			exterior comparison
			$\mathrm{du}_{\boxtimes,L,\widetilde L}$
			of \eqref{eq:exterior-duality-comparison}
			is an isomorphism.
	
			\item Every closed constant image
			$L=i_+\mathcal O_S$ lies in $\Czero(Y)$,
			and $\delta_L$ is an isomorphism. In
			particular, $\mathbb D_YL\in\Czero(Y)$.
			Let $g:Y'\to Y$ be a morphism of smooth
			spaces, either smooth or a closed immersion
			transverse to $i$, and let
			$i':S'=g^{-1}(S)\to Y'$ be the base change
			of $i$. Then
			\[
				g^\dagger L\simeq i'_+\mathcal O_{S'},
				\qquad
				g^\dagger\mathbb D_YL\simeq g^\dagger L
			\]
			are isomorphic to closed constant images,
			both lie in $\Czero(Y')$, and
			$L\in\mathcal K_g$.
	
			\item If $f:Y'\to Y$ is a smooth morphism of smooth
			spaces and $L$ is a closed constant image on $Y$,
			then $\mathrm{du}_{f,L}$ is an isomorphism.
		\end{enumerate}
	\end{lemma}
	
	\begin{proof}
		Let us first determine the source and target of the
		comparisons. We shall then follow the copairing of the
		direct image of a point through the two inverse images
		in (i) and (iv) and through the exterior product in (ii).
		We write $\otimes$ for the derived completed tensor product
		over the structure sheaf of the space under consideration.

		\emph{Closed constant images.} The trivial connection $\mathcal O_S$, being concentrated
		in degree zero and $0$-holonomic by
		\cite[Proposition~4.3]{BodeHolonomic}, belongs to
		$\Czero(S)$. By Lemma~\ref{lem:closed-exchange-pasting}(i),
		its direct image $L=i_+\mathcal O_S$ belongs to
		$\Czero(Y)$. The comparisons of
		Lemmas~\ref{lem:closed-immersion-duality}(iii) and
		\ref{lem:unshifted-duality-comparison}(iv) give the
		isomorphisms
		\[
			\mathbb D_YL
			\xrightarrow{\ \mathrm{pd}_{\mathcal O_S}^{-1}\ }
			i_+\mathbb D_S\mathcal O_S
			\xrightarrow{\ i_+(\mathrm{sd}_S)^{-1}\ }L,
		\]
		whose composite is $\delta_L$. In particular,
		$\mathbb D_YL\in\Czero(Y)$.

		Consider now the Cartesian square
		\[
			\begin{tikzcd}
				S'\arrow[r,"g_S"]\arrow[d,"i'"']&
				S\arrow[d,"i"]\\
				Y'\arrow[r,"g"']&Y.
			\end{tikzcd}
		\]
		If $S'$ is empty, $g$ factors through the complement
		of $S$, where both $L$ and $\mathbb D_YL$ vanish.
		Their inverse images are thus the zero object, regarded
		as the closed constant image of the empty space.

		Otherwise, the smoothness of $g$ or the transversality
		of the two closed immersions gives the smoothness of
		$S'$ and, locally on the components under consideration,
		the equality
		\[
			r=\dim Y'-\dim Y=\dim S'-\dim S.
		\]
		For both choices of $g$ we can use
		\cite[Theorem~4.10]{BodeHolonomic}. Indeed, $i$ is
		projective, $\mathcal O_S$ is $0$-holonomic and
		$g^!L$ is a $\mathcal C$-complex by
		\cite[Corollary~4.9]{BodeHolonomic}. The fibre
		product is smooth. Here we need only the resulting
		isomorphism of objects
		$g^!L\simeq i'_+g_S^!\mathcal O_S$.
		Passing to the unshifted inverse images gives
		\[
			g^\dagger L
			=g^!L[-r]
			\simeq i'_+g_S^!\mathcal O_S[-r]
			=i'_+g_S^\dagger\mathcal O_S
			\xrightarrow{\ i'_+(\mathrm{so}_{g_S})\ }
			i'_+\mathcal O_{S'}.
		\]
		Together with $g^\dagger(\delta_L)$, this identifies
		both $g^\dagger L$ and $g^\dagger\mathbb D_YL$ with
		the closed constant image defined by $i'$. Applying
		the preceding argument to $i'$, we obtain
		\[
			g^\dagger L,\ g^\dagger\mathbb D_YL
			\in\Czero(Y'),
			\qquad L\in\mathcal K_g.
		\]
		This proves (iii).

		\emph{Detection on the support.}
		Consider a closed immersion $k:C\to Y$ of smooth spaces
		and put $N=k_+\mathcal O_C$. By closed Kashiwara
		\cite[Theorem~2.6(i)]{BodeHolonomic} and
		Lemma~\ref{lem:horizontal-functions}(i), we have
		\[
			\operatorname{End}(N)
			\simeq\operatorname{End}(\mathcal O_C)
			=\Gamma^\nabla(C).
		\]
		Thus, given a morphism $u:A\to B$ in
		$\mathscr D_{\rm amb}(Y)$ and isomorphisms
		$\alpha:A\xrightarrow{\sim}N$ and
		$\beta:B\xrightarrow{\sim}N$, there is a unique
		horizontal function $\mu$ on $C$ such that
		\[
			\beta u\alpha^{-1}=k_+(\mu).
		\]
		The restriction formula for closed direct images,
		obtained as in \eqref{eq:restriction-isos} from
		\cite[Lemma~7.6]{BodeSixOps}, identifies the restriction
		of $\beta u\alpha^{-1}$ to an admissible open $U\subset Y$
		with $(k|_{C\cap U})_+(\mu|_{C\cap U})$.
		When $C$ is empty both $A$ and $B$ are zero.

		Suppose that $\mu$ vanishes at a rigid point $w\in C$.
		Choose an affinoid neighbourhood $U_0$ of $w$ in $Y$
		and let $C_w$ be the connected component of
		$C\cap U_0$ containing $w$. Since $C\cap U_0$ is
		a closed affinoid subspace of $U_0$, we can lift its
		idempotent defining $C_w$ to a function
		$q\in\mathcal O(U_0)$. The admissible affinoid open
		\[
		U_1=\{|q|\geq1\}\subset U_0
		\]
		then satisfies $C\cap U_1=C_w$. Indeed, the restriction of
		$q$ is one on $C_w$ and zero on the other components. Since $\mu(w)=0$,
		Lemma~\ref{lem:horizontal-functions}(ii) gives
		$\mu|_{C_w}=0$. Consequently,
		\[
			u|_U=0
		\]
		for every affinoid neighbourhood $U\subset U_1$ of $w$.

		On the other hand, suppose that $\mu$ has no zeros. On
		an affinoid open of $C$, the restriction of $\mu$ lies
		in no maximal ideal, so it is a unit. These inverses
		are horizontal by Lemma~\ref{lem:horizontal-functions}(i),
		and they glue to a horizontal inverse on $C$.
		We conclude that $u$ is an isomorphism whenever
		every rigid point of $C$ has arbitrarily small
		affinoid neighbourhoods $U$ in $Y$ with $u|_U\ne0$.
		In particular, this holds if $u$ is invertible on a
		neighbourhood of each such point, since $N|_U\ne0$
		whenever $C\cap U$ is nonempty.

		\emph{The copairing at the origin.}
		Put $\mathrm{pt}=\operatorname{Sp}K$. Let $P=\mathbb B^c_K$,
		with origin
		$o:\mathrm{pt}\hookrightarrow P$, and put
		$Q=o_+\mathcal O_{\mathrm{pt}}$. We allow $c=0$.
		Write $\Delta_P:P\to P\times P$ for the diagonal.
		The exterior direct-image comparisons of
		Lemma~\ref{lem:exterior-toolkit}(iii), applied to
		one factor at a time, and the composition
		isomorphisms of Lemma~\ref{lem:managable}(ii) give
		\[
		 Q\boxtimes Q\simeq(o\times o)_+\mathcal O_{\mathrm{pt}}
		 \simeq\Delta_{P,+}Q .
		\]
		Indeed $o\times o=\Delta_Po$ after identifying the
		product of the two points with $\mathrm{pt}$.
		By (iii), \eqref{eq:diagonal-comparison} and closed
		Kashiwara \cite[Theorem~2.6(i)]{BodeHolonomic}, we
		may therefore choose an isomorphism
		\begin{align*}
		 \rho_P:\mathbb D_PQ\otimes Q
		 &\simeq Q\otimes Q
		 \simeq\Delta_P^\dagger(Q\boxtimes Q)\\
		 &\simeq\Delta_P^!\Delta_{P,+}Q[c]
		 \simeq Q[c].
		\end{align*}
		The shift is the codimension of the diagonal. Put
		\[
		 a_P=\rho_P\,c^{\mathrm t}_Q:
		 \mathcal O_P\longrightarrow Q[c].
		\]
		For every closed polydisc $\Delta$ of positive radius
		centred at $o$ inside $P$, we have $a_P|_\Delta\ne0$.
		In the rest of this proof $\Delta$ alone denotes such a polydisc,
		and the diagonal keeps its subscript, as in $\Delta_P$.
		Indeed $Q|_\Delta$ is the direct image of the
		origin in $\Delta$, hence nonzero. Its transposed
		copairing corresponds under \eqref{eq:transposed-mate}
		to the identity of its dual. By the restriction calculation in the proof of
		Lemma~\ref{lem:unshifted-duality-comparison}(i), this
		copairing is $c^{\mathrm t}_Q|_\Delta$. Composing with
		$\rho_P|_\Delta$ preserves nonvanishing. For $c=0$ we
		take $\Delta=P$.

		\emph{Smooth and transverse inverse images.}
		Let $f:Y'\to Y$ be smooth or a closed immersion
		transverse to $i$. Write $i':S'=f^{-1}(S)\to Y'$ for the
		base change of $i$ and put $L'=i'_+\mathcal O_{S'}$.
		If $S'$ is empty, the comparison is an isomorphism
		between zero objects by (iii).
		By (iii), $L\in\mathcal K_f$, and the two objects
		$f^\dagger L$ and $f^\dagger\mathbb D_YL$ are
		isomorphic to $L'$. Through $\delta_{L'}$, the same
		holds for $\mathbb D_{Y'}f^\dagger L$. We are thus
		led to study the nonvanishing of $\mathrm{du}_{f,L}$
		near the rigid points of $S'$.

		Fix such a point $w$, and write
		\[
			y=f(w),\qquad K'=k(w),\qquad
			c=\operatorname{codim}_y(S,Y).
		\]
		The extension $K'/K$ is finite and separable.
		To describe $L$ near $y$, lift a basis of the conormal
		fibre of $S$ at $y$ to equations $t_1,\ldots,t_c$
		and complete their differentials to a basis by
		differentials of functions on $Y$. By Nakayama's
		lemma, after shrinking to an affinoid neighbourhood
		$V_y$, the functions $t_1,\ldots,t_c$ generate the
		ideal of $S\cap V_y$ and the chosen differentials
		form a basis of $\Omega^1_{V_y}$. Multiplying each
		function by a power of a uniformizer, we may assume
		that all of them have supremum norm at most $1$ on
		$V_y$. They then define a morphism from $V_y$ to a
		closed unit polydisc of dimension $\dim_yY$ whose
		differentials form a basis of $\Omega^1_{V_y}$. By the
		Jacobian criterion this morphism is \'etale. Projection onto the first $c$
		coordinates gives a smooth morphism
		\[
			\theta:V_y\longrightarrow\mathbb B_K^c,
			\qquad
			\theta^{-1}(o)=S\cap V_y,
		\]
		where $o:\mathrm{pt}\hookrightarrow\mathbb B_K^c$
		is the origin. For $c=0$, we take
		$\mathbb B_K^0=\mathrm{pt}$ and $o=1_{\mathrm{pt}}$.

		The composite $\theta f$ is smooth near $w$.
		For a smooth $f$ this follows by composition.
		In the transverse case the kernel of $d\theta_y$
		is $T_yS$. After extension to $k(w)$, the equality
		\[
		 df_w(T_wY')+T_yS=T_yY
		\]
		shows that $d(\theta f)_w$ is surjective. The
		Jacobian criterion gives the assertion on a
		neighbourhood of $w$. Let $U$ be any affinoid
		neighbourhood of $w$ contained in this neighbourhood
		and in $f^{-1}(V_y)$. Write
		\[
		 f_U=f|_U:U\longrightarrow V_y,\qquad
		 \theta_U=\theta f_U,\qquad
		 P=\mathbb B^c_K .
		\]
		The restriction formula for closed direct images
		and (iii) give the isomorphism
		\[
			\tau:L|_{V_y}
			\xrightarrow{\sim}
			(i|_{S\cap V_y})_+\mathcal O_{S\cap V_y}
			\xrightarrow{\sim}\theta^\dagger Q.
		\]
		We shall prove that $\theta_U^\dagger a_P$ is
		nonzero. To do so, let us construct a section over
		a small polydisc after extending scalars to $K'$.
		The point $w$ determines
		a $K'$-rational point $\widetilde w$ of $U_{K'}$
		above the origin. By smoothness, the coordinates of
		$\theta_{U,K'}$ have independent classes in
		$\mathfrak m_{\widetilde w}/
		\mathfrak m_{\widetilde w}^2$.
		Complete them to a basis by functions $z$ vanishing
		at $\widetilde w$.

		Applying the paragraph \emph{Charts} in the proof of
		Lemma~\ref{lem:local-inverse} over $K'$, with a
		uniformizer $\varpi'$ and the coordinates
		$(\theta_{U,K'},z)$, we obtain a Weierstrass
		neighbourhood $X^\circ$ of $\widetilde w$ and an
		isomorphism
		\[
			X^\circ\xrightarrow{\sim}
			\Sigma=
			\{v:|\lambda_k(v)|\leq|\varpi'|^N
			\text{ for all }k\},
		\]
		where the $\lambda_k$ are linear. Write
		$\lambda_k(t,0)=\sum_i a_{ki}t_i$. For a uniformizer
		$\varpi$ of $K$ choose $m\geq0$ such that
		\[
			|a_{ki}|\,|\varpi|^m
			\leq|\varpi'|^N
			\qquad\text{for all }k,i.
		\]
		For $|t_i|\leq|\varpi|^m$, the ultrametric
		inequality gives
		\[
			|\lambda_k(t,0)|
			\leq\max_i|a_{ki}|\,|\varpi|^m
			\leq|\varpi'|^N.
		\]
		Thus, for the closed $K$-polydisc $\Delta$ of
		radius $|\varpi|^m$ centred at $o$, we have
		$\Delta_{K'}\times\{0\}\subseteq\Sigma$.
		For $c=0$, this inclusion follows from the fact
		that the chart contains the origin.

		Write $\iota:\Delta\hookrightarrow P$ for the inclusion.
		Restricting the inverse chart to
		$\Delta_{K'}\times\{0\}$ gives a morphism
		$\widetilde{\mathsf e}:\Delta_{K'}\to U_{K'}$
		satisfying
		$\theta_{U,K'}\widetilde{\mathsf e}=\iota_{K'}$.
		Let $\mathsf e=\mathrm{pr}_U\widetilde{\mathsf e}$,
		where $\mathrm{pr}_U:U_{K'}\to U$ is the projection.
		Writing $\varsigma:\operatorname{Sp}K'\to\mathrm{pt}$
		and $\varsigma_\Delta=\varsigma\times1_\Delta$,
		we obtain the diagram of rigid $K$-spaces
		\[
			\begin{tikzcd}
				\Delta_{K'}=\operatorname{Sp}K'\times_K\Delta
				\arrow[r,"\mathsf e"]
				\arrow[d,"\varsigma_\Delta"']&
				U\arrow[d,"\theta_U"]\\
				\Delta\arrow[r,hook,"\iota"']&
				\mathbb B^c.
			\end{tikzcd}
		\]
		Its commutativity follows from
		\[
			\theta_U\mathsf e
			=\mathrm{pr}_{\mathbb B}
			\theta_{U,K'}\widetilde{\mathsf e}
			=\mathrm{pr}_{\mathbb B}\iota_{K'}
			=\iota\varsigma_\Delta,
		\]
		where $\mathrm{pr}_{\mathbb B}$ is the projection
		from $\mathbb B^c_{K'}$ to $\mathbb B^c$.

		We claim that $\varsigma_\Delta^\dagger$ is faithful on
		morphisms of bounded $\mathcal C$-complexes.
		The morphism $\varsigma$ is finite, hence projective,
		and $\Omega^1_{K'/K}=0$ by separability. Both the
		ring of operators on $\operatorname{Sp}K'$ and
		the transfer for $\varsigma$ are $K'$. Since the
		dimensions agree and sections on a point are exact,
		\[
			\varsigma_+\mathcal O_{\operatorname{Sp}K'}
			=K'[0].
		\]
		For a bounded $\mathcal C$-complex $N$ on $\Delta$,
		Lemma~\ref{lem:exterior-toolkit}(ii),(iii) gives
		the natural isomorphisms
		\[
			\begin{aligned}
				\varsigma_{\Delta,+}
				\varsigma_\Delta^\dagger N
				&\xleftarrow{\ \varsigma_{\Delta,+}\upsilon_N\ }
				\varsigma_{\Delta,+}
				(\mathcal O_{\operatorname{Sp}K'}\boxtimes N)\\
				&\xleftarrow{\ \kappa_\varsigma
				(\mathcal O_{\operatorname{Sp}K'},N)\ }
				(\varsigma_+\mathcal O_{\operatorname{Sp}K'})
				\boxtimes N
				\simeq K'\boxtimes N .
			\end{aligned}
		\]
		Put $d=[K':K]$ and use the bounded $K$-linear maps
		\[
		K\xrightarrow{\ \nu\ }K'
		 \xrightarrow{\ \lambda=d^{-1}\operatorname{Tr}_{K'/K}\ }K,
		\qquad \nu(1)=1,\qquad \lambda\nu=1_K .
		\]
		Here $d$ is invertible in $K$ even if $p$ divides $d$.
		Under the preceding identifications,
		$\varsigma_{\Delta,+}\varsigma_\Delta^\dagger u$ corresponds
		to $1_{K'}\boxtimes u$ for every morphism $u:N\to N'$
		between the indicated complexes. Using the unit isomorphisms,
		we find
		\[
		 (\lambda\boxtimes 1_{N'})(1_{K'}\boxtimes u)
		(\nu\boxtimes 1_N)=u.
		\]
		Thus $\varsigma_\Delta^\dagger$ is faithful on these morphisms.

		In particular,
		$\varsigma_\Delta^\dagger(a_P|_\Delta)\ne0$,
		since both $\mathcal O_\Delta$ and $Q[c]|_\Delta$
		are bounded $\mathcal C$-complexes. By naturality
		of the composition isomorphisms of
		Lemma~\ref{lem:analytic-coefficients}, the equality
		$\theta_U\mathsf e=\iota\varsigma_\Delta$ identifies
		\[
		 \mathsf e^\dagger\theta_U^\dagger(a_P)
		 \quad\text{with}\quad
		 \varsigma_\Delta^\dagger(a_P|_\Delta)
		\]
		up to isomorphisms at the source and target.
		Consequently $\theta_U^\dagger(a_P)\ne0$.

		By (iii) we have $Q\in\mathcal K_\theta
		\cap\mathcal K_{\theta_U}$. Moreover
		$L|_{V_y}\in\mathcal K_{f_U}$ by restriction
		from $L\in\mathcal K_f$, and $\tau$ gives
		$\theta^\dagger Q\in\mathcal K_{f_U}$.
		In the transverse case this use of restriction
		allows us to shrink $U$ without requiring $f_U$
		to be closed in $V_y$.
		Since $\rho_P$ is invertible, the defining identity
		of Lemma~\ref{lem:unshifted-duality-comparison}(i)
		now gives
		\[
		 (\mathrm{du}_{\theta_U,Q}\otimes1)
		 c^{\mathrm t}_{\theta_U^\dagger Q}
		 =
		 \mathrm{tc}_{\theta_U}^{-1}\,
		 \theta_U^\dagger(c^{\mathrm t}_Q)\,
		 \mathrm{so}_{\theta_U}^{-1}
		 \ne0 .
		\]
		In particular $\mathrm{du}_{\theta_U,Q}\ne0$.
		The factorization $\theta_U=\theta f_U$ allows us
		to transport this nonvanishing to the comparison
		for $f_U$. By the composition law of
		Lemma~\ref{lem:unshifted-duality-comparison}(ii),
		\[
			(f_U^\dagger\mathrm{du}_{\theta,Q})
			\,\mathrm{du}_{f_U,\theta^\dagger Q}
			=
			\pi_{f_U,\theta}^{-1}
			\,\mathrm{du}_{\theta_U,Q}
			\,\mathbb D_U(\pi_{f_U,\theta}^{-1})
			\ne0.
		\]
		In particular,
		$\mathrm{du}_{f_U,\theta^\dagger Q}\ne0$.
		Finally, naturality at $\tau$ and compatibility
		with restriction give
		\[
			(\mathrm{du}_{f,L}|_U)
			\,\mathbb D_U(f_U^\dagger\tau)
			=
			f_U^\dagger(\mathbb D_{V_y}\tau)
			\,\mathrm{du}_{f_U,\theta^\dagger Q}
			\ne0.
		\]
		As $U$ may be taken arbitrarily small, the
		criterion on the support proves that
		$\mathrm{du}_{f,L}$ is an isomorphism. This proves
		(iv) for smooth $f$ and (i) on taking $f=e$ and
		$i=h$ in the transverse case.

		\emph{The exterior comparison.}
		Write $L=i_+\mathcal O_S$ and
		$\widetilde L=\widetilde i_+
		\mathcal O_{\widetilde S}$.
		By (iii), both are bounded $\mathcal C$-complexes,
		so their exterior duality comparison is defined.
		The exterior direct-image comparisons of
		Lemma~\ref{lem:exterior-toolkit}, applied in each
		variable, together with the composition isomorphism
		$u_{i\times1,1\times\widetilde i}$ of
		Lemma~\ref{lem:managable}(ii), give
		\[
			L\boxtimes\widetilde L
			\simeq(i\times\widetilde i)_+
			\mathcal O_{S\times\widetilde S}.
		\]
		Thus the exterior product is itself a closed
		constant image. By (iii), the source of
		$\mathrm{du}_{\boxtimes,L,\widetilde L}$ is
		isomorphic to this image, and the same holds
		for its target through
		$\delta_L\boxtimes\delta_{\widetilde L}$.
		By the criterion on the support it suffices to prove
		invertibility on a product neighbourhood of each rigid
		point of $S\times\widetilde S$.

		Let $y\in S$ and $\widetilde y\in\widetilde S$
		be the images of this point. As in the proof
		of (i) and (iv), choose smooth morphisms
		\[
			\theta:V_y\to P=\mathbb B^c,
			\qquad
			\widetilde\theta:V_{\widetilde y}
			\to\widetilde P=\mathbb B^{\widetilde c},
		\]
		for which
		\[
			\theta^{-1}(o)=S\cap V_y,\qquad
			\widetilde\theta^{-1}(\widetilde o)
			=\widetilde S\cap V_{\widetilde y}.
		\]
		Put
		\[
			Q=o_+\mathcal O_{\mathrm{pt}},\qquad
			\widetilde Q=\widetilde o_+
			\mathcal O_{\mathrm{pt}}.
		\]
		By (iii), we have
		\[
			L|_{V_y}\simeq\theta^\dagger Q,\qquad
			\widetilde L|_{V_{\widetilde y}}
			\simeq\widetilde\theta^\dagger\widetilde Q.
		\]
		Since $\mathrm{du}_\boxtimes$ is natural and
		commutes with restriction to products of admissible
		opens by
		Lemma~\ref{lem:unshifted-duality-comparison}(vi),
		we are led to the exterior comparison on these
		two inverse images.

		As above,
		$Q\boxtimes\widetilde Q
		\simeq(o\times\widetilde o)_+
		\mathcal O_{\mathrm{pt}}$
		is a closed constant image. Applying (iii) and (iv)
		to $\theta$, $\widetilde\theta$ and
		$\theta\times\widetilde\theta$, we obtain
		\[
		 Q\in\mathcal K_\theta,\qquad
		 \widetilde Q\in\mathcal K_{\widetilde\theta},\qquad
		 Q\boxtimes\widetilde Q\in
		 \mathcal K_{\theta\times\widetilde\theta}.
		\]
		Moreover, the three comparisons
		\[
			\mathrm{du}_{\theta,Q},\qquad
			\mathrm{du}_{\widetilde\theta,\widetilde Q},
			\qquad
			\mathrm{du}_{\theta\times\widetilde\theta,
			Q\boxtimes\widetilde Q}
		\]
		are defined and invertible.
		Lemma~\ref{lem:exterior-smooth-pullback}(iii)
		then reduces the problem to the invertibility of
		$\mathrm{du}_{\boxtimes,Q,\widetilde Q}$.

		By the self-dualities in (iii), its source and target
		are isomorphic to $(o\times\widetilde o)_+
		\mathcal O_{\mathrm{pt}}$. The endomorphism ring
		of this object is $K$ by closed Kashiwara
		\cite[Theorem~2.6(i)]{BodeHolonomic}.
		It therefore suffices to prove that the comparison
		is nonzero. By
		Lemma~\ref{lem:unshifted-duality-comparison}(vi) we have
		\[
		(\mathrm{du}_{\boxtimes,Q,\widetilde Q}\otimes1)\,
		c^{\mathrm t}_{Q\boxtimes\widetilde Q}
		=\mathrm{ic}\,(c^{\mathrm t}_Q\boxtimes c^{\mathrm t}_{\widetilde Q})
		\,\xi_{P,\widetilde P}^{-1}.
		\]
		Since $\mathrm{ic}$, $\xi_{P,\widetilde P}$ and
		$\rho_P\boxtimes\rho_{\widetilde P}$ are isomorphisms,
		it suffices to show that
		\[
		 a_P\boxtimes a_{\widetilde P}\ne0.
		\]

		Put $X=P\times\widetilde P$ and
		$j=o\times1:\widetilde P\hookrightarrow X$.
		For a bounded $\mathcal C$-complex $G$ on
		$\widetilde P$ there is a natural isomorphism
		\[
		 n_G:Q[c]\boxtimes G
		 \simeq (Q\boxtimes G)[c]\simeq (j_+G)[c]
		\]
		by the suspension and exterior direct-image
		comparisons of Lemma~\ref{lem:exterior-toolkit}.
		Let $p_X$ and $p_{\widetilde P}$ be the structure
		maps. The evaluations \eqref{eq:hom-from-unit}
		and \eqref{eq:global-spencer-hom} yield a bijection
		$\Theta_G$, natural in $G$, given by
		\begin{align*}
		 \operatorname{Hom}(\mathcal O_X,(j_+G)[c])
		 &\simeq
		 \operatorname{Hom}(K,p_{X,+}j_+G[c-\dim X])\\
		 &\simeq
		 \operatorname{Hom}(K,p_{\widetilde P,+}G[-\dim\widetilde P])\\
		 &\simeq\operatorname{Hom}(\mathcal O_{\widetilde P},G).
		\end{align*}
		In the middle we use the shift comparison and
		$c-\dim X=-\dim\widetilde P$. Since $p_X$ is smooth,
		\cite[Lemma~7.8]{BodeSixOps} identifies $p_{X,+}j_+$
		with $(p_Xj)_+=p_{\widetilde P,+}$.
		Take $G=\mathcal O_{\widetilde P}$ and let
		\[
		 \varphi=n_G(a_P\boxtimes1_G)\,\xi_{P,\widetilde P}^{-1}.
		\]
		Under the exterior and unit comparisons,
		$a_P\boxtimes1_G$ identifies with the unshifted
		inverse image of $a_P$ along $X\to P$. Pulling back
		along the section $1_P\times\widetilde o$ recovers
		$a_P\ne0$, so $\varphi\ne0$. Thus $\Theta_G(\varphi)$
		is a nonzero endomorphism of $\mathcal O_{\widetilde P}$.
		It is invertible, since a power series on the polydisc
		annihilated by the coordinate derivations is constant
		in characteristic zero.

		Finally put $G'=\widetilde Q[\widetilde c]$.
		Applying naturality first to $n$ and then to $\Theta$
		for $a_{\widetilde P}:G\to G'$ gives
		\begin{align*}
		 \Theta_{G'}\bigl(n_{G'}(a_P\boxtimes a_{\widetilde P})
		     \,\xi_{P,\widetilde P}^{-1}\bigr)
		 &=\Theta_{G'}\bigl((j_+a_{\widetilde P})[c]\,\varphi\bigr)\\
		 &=a_{\widetilde P}\,\Theta_G(\varphi)\ne0 .
		\end{align*}
		This proves the required nonvanishing. The reduction
		along $\theta$ and $\widetilde\theta$ proves the
		invertibility of $\mathrm{du}_{\boxtimes,L,\widetilde L}$
		on the chosen product neighbourhood. The criterion
		on the support now gives (ii).
	\end{proof}
	
	\subsection{Normalization of the localization maps and inversion}
	\label{subsec:local-arrows}
	
	Fix $s$ and write $Q=Q_s$, $Z=Z_s$, $i=i_s$,
	$E=E_{(s,s)}$ and
	\[
		\nu:E\longrightarrow Z,\qquad
		(x_0,x_1,x_2)\longmapsto(x_0,x_2),
	\]
	as in Theorem~\ref{thm:global-simple-quadratic}.
	The geometry of $\nu$ provides two sections,
	\[
		\mathsf s_0(x_0,x_2)=(x_0,x_0,x_2),
		\qquad
		\mathsf s_2(x_0,x_2)=(x_0,x_2,x_2),
	\]
	whose images are the divisors $D'_1$ and $D'_2$
	of Lemma~\ref{lem:gallery-geometry}.
	Each section is obtained by repeating one of the
	endpoint flags, and hence corresponds to an insertion
	of the diagonal $\delta_s$ in one of the factors
	of the convolution.
	
	For either section $\mathsf s:Z\hookrightarrow E$,
	consider the normalized localization arrows
	\[
		g_{\mathsf s}:
		\mathsf s_+(\mathcal O_Z[-1])
		\longrightarrow\mathcal O_E,
		\qquad
		r_{\mathsf s}:
		\mathcal O_E
		\longrightarrow\mathsf s_+(\mathcal O_Z[1])
	\]
	of Lemma~\ref{lem:normal-gysin-residue},
	applied to $(f,h)=(\nu,\mathsf s)$.
	We will relate these arrows to the maps $u$ and $v$
	of Lemma~\ref{lem:two-arrow-cancellation}, using
	the decomposition of $Q\star Q$ to determine
	their normalization.
	
	\begin{theorem}[Localization arrows and their rescalings]
		\label{thm:local-arrows}
		Let $G_s$, $\mathsf i_0:Q[2]\to Q\star Q$
		and $\mathsf q_2:Q\star Q\to Q$ be the maps of
		Theorem~\ref{thm:global-simple-quadratic},
		$\mathsf r_Q:Q\star I\to Q$ and
		$\mathsf l_Q:I\star Q\to Q$ the unit constraints of
		Theorem~\ref{thm:monoidal-geometric-action},
		$\mathsf{sh}^{\rm r}_{I,Q,2}$ the shift isomorphism of
		Lemma~\ref{lem:two-arrow-cancellation}, and
		$a_s^{(0)}$, $b_s^{(0)}$ the arrows of the triangles of
		Proposition~\ref{prop:intrinsic-open-triangles}.
	
		\begin{enumerate}
			\item[(i)] There are unique $c_s,d_s\in K^\times$
			such that $a_s=c_s^{-1}a_s^{(0)}$ and
			$b_s=d_s^{-1}b_s^{(0)}$ make
			\[
				u=(1_Q\star a_s)\,\mathsf r_Q^{-1}:
				Q\longrightarrow Q\star Q,
				\qquad
				v=\mathsf l_Q[2]\,
				\mathsf{sh}^{\rm r}_{I,Q,2}\,
				(b_s\star1_Q):
				Q\star Q\longrightarrow Q[2]
			\]
			satisfy
			$\mathsf q_2u=1_Q$ and
			$v\mathsf i_0=1_{Q[2]}$.
	
			\item[(ii)] Let
			$\mathrm{rc}_{\mathsf s_0}$ and
			$\mathrm{rc}_{\mathsf s_2}$ be the composition
			isomorphisms $\mathrm{rc}_h$ of
			Lemma~\ref{lem:normal-gysin-residue}(ii)
			for $(f,h)=(\nu,\mathsf s_0)$ and
			$(\nu,\mathsf s_2)$, respectively, and put
			\begin{align*}
				\mathcal E_0
				&=
				\sigma_{i,\mathcal O_Z,-1}[2]\,
				\bigl(i_+\mathrm{rc}_{\mathsf s_0}
				(\mathcal O_Z[-1])\bigr)[2]:
				\\
				&\qquad
				\bigl(i_+\nu_+\mathsf s_{0,+}
				(\mathcal O_Z[-1])\bigr)[2]
				\xrightarrow{\sim}Q,
				\\
				\mathcal E_2
				&=
				\sigma_{i,\mathcal O_Z,1}[2]\,
				\bigl(i_+\mathrm{rc}_{\mathsf s_2}
				(\mathcal O_Z[1])\bigr)[2]:
				\\
				&\qquad
				\bigl(i_+\nu_+\mathsf s_{2,+}
				(\mathcal O_Z[1])\bigr)[2]
				\xrightarrow{\sim}Q[2].
			\end{align*}
			Then
			\[
				G_su=
				(i_+\nu_+g_{\mathsf s_0})[2]\,
				\mathcal E_0^{-1},
				\qquad
				vG_s^{-1}=
				\mathcal E_2\,
				(i_+\nu_+r_{\mathsf s_2})[2].
			\]
	
			\item[(iii)] There are unique
			$g\in\mathcal G_{\delta_s}$ and
			$r\in\mathcal R_{\delta_s}$ such that
			\[
				a_s=(i_+g)[1]\,\mathrm t_{-1}^{-1},
				\qquad
				b_s=\mathrm t_1\,(i_+r)[1],
			\]
			for the isomorphisms $\mathrm t_{\mp1}$ of
			Proposition~\ref{prop:intrinsic-open-triangles}.
			They are nonzero scalar multiples of the arrows
			$g_{\delta_s}$ and $r_{\delta_s}$ of
			Lemma~\ref{lem:normal-gysin-residue}(ii),
			both for $(f,h)=(\mathrm{pr}_1,\delta_s)$
			and for $(f,h)=(\mathrm{pr}_2,\delta_s)$,
			where $\mathrm{pr}_1,\mathrm{pr}_2:Z\to X$
			are the projections.
		\end{enumerate}
	\end{theorem}
	
	\begin{proof}
		Let us follow the two localization morphisms from
		$Z$ to $E$. Each projection of $E$ onto a pair of
		consecutive flags admits a section. We shall use
		these sections to detect the two morphisms on $E$.
		After applying $\nu_+$ we shall compute one component
		of each morphism in the decomposition of $\nu_+\mathcal O_E$
		of Theorem~\ref{thm:relative-chern-splitting}.

		We first examine the geometry underlying the
		two normalizations. By
		Lemma~\ref{lem:simple-bundles}(i),(ii),
		the morphisms $\nu$, $\mathrm{pr}_1$ and
		$\mathrm{pr}_2$ are projective and locally
		trivial with fibre $\mathbb P^1_K$, and their
		bases $Z$ and $X$ are quasi-compact, separated
		and of pure dimension. Since
		\[
			\nu\mathsf s_0=\nu\mathsf s_2=1_Z,
			\qquad
			\mathrm{pr}_1\delta_s
			=\mathrm{pr}_2\delta_s=1_X,
		\]
		we may apply
		Lemma~\ref{lem:normal-gysin-residue}(ii)
		to each of the four pairs.

		Recall that $E$ is smooth of dimension $n+2$
		by Lemma~\ref{lem:gallery-geometry}, whereas
		Lemma~\ref{lem:simple-bundles}(iii) gives
		$\Gamma^\nabla(X)=\Gamma^\nabla(Z)=K$.
		The invertibility of the unit in
		Lemma~\ref{lem:closed-exchange-pasting}(i)
		implies that $i_+$ is fully faithful.
		Consequently, using
		Lemma~\ref{lem:horizontal-functions}(i),
		we obtain
		\begin{equation}\label{eq:End-Q}
			\operatorname{End}(Q[m])
			=\operatorname{End}(\mathcal O_Z)
			=\Gamma^\nabla(Z)=K
			\qquad(m\in\mathbb Z).
		\end{equation}
		Moreover, by
		Lemma~\ref{lem:normal-gysin-residue}(i),
		the spaces $\mathcal G_{\mathsf s_0}$,
		$\mathcal R_{\mathsf s_2}$,
		$\mathcal G_{\delta_s}$ and
		$\mathcal R_{\delta_s}$ are one-dimensional
		over $K$. Thus, once we have identified the
		morphisms induced on $E$ as nonzero elements
		of the corresponding spaces, their remaining
		ambiguity consists of multiplication by a
		nonzero scalar.

		Consider the two insertions of $\delta_s$ in the
		convolution. In the notation preceding
		Lemma~\ref{lem:correspondence-products},
		take $r=2$, $X_0=X$, $C_1=C_2=Z$ and
		$\beta_{C_1}=\beta_{C_2}=i$. Thus
		\[
			F=i\times i,\qquad
			E=Z\times_XZ,\qquad
			j=j_2,\qquad h=h_2,\qquad
			q_{02}h=i\nu.
		\]
		The immersion
		\[
			j:E\longrightarrow Z\times Z,\qquad
			(x_0,x_1,x_2)
			\longmapsto((x_0,x_1),(x_1,x_2))
		\]
		is obtained by pulling back the diagonal
		of $X$ along the smooth morphism which
		retains the two middle flags. In particular,
		it has codimension $n$.

		Inserting $\delta_s$ in the first factor
		imposes the condition $x=z_0$ on a pair
		$(x,(z_0,z_1))\in X\times Z$. Inserting
		it in the second factor imposes $x=z_1$
		on a pair $((z_0,z_1),x)\in Z\times X$.
		Identifying the resulting graphs with $Z$,
		we obtain the Cartesian squares
		\[
			\begin{tikzcd}
				Z\arrow[r,"\mathrm m_0"]
				\arrow[d,"\mathsf s_0"']&
				X\times Z
				\arrow[d,"\delta_s\times\operatorname{id}_Z"]\\
				E\arrow[r,"j"']&Z\times Z
			\end{tikzcd}
			\qquad
			\begin{tikzcd}
				Z\arrow[r,"\mathrm m_2"]
				\arrow[d,"\mathsf s_2"']&
				Z\times X
				\arrow[d,"\operatorname{id}_Z\times\delta_s"]\\
				E\arrow[r,"j"']&Z\times Z.
			\end{tikzcd}
		\]
		Here
		\[
			\mathrm m_0(x_0,x_2)=(x_0,(x_0,x_2)),
			\qquad
			\mathrm m_2(x_0,x_2)=((x_0,x_2),x_2).
		\]
		Indeed, the morphism retaining the two middle flags
		restricts along the two right vertical arrows to
		\[
		 1_X\times\mathrm{pr}_1:X\times Z\longrightarrow X\times X,
		 \qquad
		 \mathrm{pr}_2\times1_X:Z\times X\longrightarrow X\times X.
		\]
		Both are smooth by Lemma~\ref{lem:simple-bundles}(ii).
		Pulling back the diagonal along them gives precisely
		the two graphs $\mathrm m_0$ and $\mathrm m_2$ as rigid
		spaces. They are smooth of codimension $n$ in the
		respective products and have the expected dimension
		\[
		 (n+2)+(2n+1)-(2n+2)=n+1.
		\]
		Thus $j$ is transverse to both
		$\delta_s\times\operatorname{id}_Z$
		and $\operatorname{id}_Z\times\delta_s$.

		To transport morphisms along $G_s$,
		we express this comparison in a form
		adapted to the two Cartesian squares.
		For $M,M'\in\Czero(Z)$, let
		\[
			\kappa^\natural_{M,M'}:
			(i_+M)[1]\boxtimes(i_+M')[1]
			\longrightarrow
			\bigl(F_+(M\boxtimes M')\bigr)[2]
		\]
		be the composite
		$K_{i,i}(M,M')[2]\,\mathrm{su}_{1,1}$
		of the first two arrows of $\kappa_2$
		in \eqref{eq:product-comparison},
		with $(M,M')$ in place of
		$(\mathcal O_{C_1},\mathcal O_{C_2})$.
		Since $i$ is projective,
		Lemma~\ref{lem:closed-exchange-pasting}(v)
		shows that this natural comparison
		is an isomorphism. We also have
		\[
			\kappa_2=
			F_+(\xi_{Z,Z})[2]\,
			\kappa^\natural_{\mathcal O_Z,\mathcal O_Z}.
		\]

		For $A\in\Czero(Z\times Z)$ and
		$L\in\Czero(E)$, consider the natural maps
		\begin{align*}
			\Theta_A
			&=
			q_{02,+}\bigl(
			\sigma_{h,j^!A,n}^{-1}[2]\,
			\mathsf B_{d_2,F}(A)^{-1}[2+n]\,
			\sigma^\dagger_{d_2,F_+A,2}\bigr):
			\\
			&\qquad
			q_{02,+}d_2^\dagger((F_+A)[2])
			\longrightarrow
			q_{02,+}((h_+j^\dagger A)[2]),
			\\
			\mathsf U_L
			&=
			u_{i,\nu}(L)[2]^{-1}\,
			u_{q_{02},h}(L)[2]\,
			\sigma_{q_{02},h_+L,2}:
			\\
			&\qquad
			q_{02,+}((h_+L)[2])
			\longrightarrow(i_+\nu_+L)[2].
		\end{align*}
		For the first isomorphism we use
		Lemma~\ref{lem:closed-exchange-pasting}(ii)
		with $d_2$ closed and $F$ projective.
		The morphism $q_{02}$ is smooth, so
		$u_{q_{02},h}$ is invertible by
		\cite[Lemma~7.8]{BodeSixOps}. The invertibility
		of $u_{i,\nu}$ follows from
		Lemma~\ref{lem:managable}(ii), since $\nu$
		is projective.

		\emph{The three pairs of coefficients.}
		Put $O=\mathcal O_Z$,
		$\mathcal N_\pm=\delta_{s,+}(\mathcal O_X[\pm1])$,
		$H(M)=(i_+M)[1]$ and $\mathsf P(L)=(i_+\nu_+L)[2]$.
		Write
		\[
		 \mathsf L(M,M')=j^\dagger(M\boxtimes M'),\qquad
		 \xi_E=\mathrm{so}_j\,j^\dagger(\xi_{Z,Z}):
		 \mathsf L(O,O)\xrightarrow{\sim}\mathcal O_E .
		\]
		We use the pairs
		\[
		 (\mathcal N_-,O),\qquad (O,O),\qquad(O,\mathcal N_+).
		\]
		For the two outer pairs put
		\begin{align*}
		 k_0&=\delta_s\times1_Z,&
		 P_0&=\mathcal O_X[-1]\boxtimes O,\\
		 k_2&=1_Z\times\delta_s,&
		 P_2&=O\boxtimes\mathcal O_X[1].
		\end{align*}
		By Lemma~\ref{lem:closed-exchange-pasting}(v),
		the exterior products of these pairs identify with
		$k_{0,+}P_0$ and $k_{2,+}P_2$, respectively.
		The $P_a$ are shifted trivial connections.
		All three exterior products thus belong to
		$\Czero(Z\times Z)$ by
		\cite[Propositions~4.3 and~4.11]{BodeHolonomic}
		and Lemma~\ref{lem:bounded-diagrams}(iv).
		As $k_0$ and $k_2$ are closed immersions and the
		two fibre products are smooth, we may apply
		Lemma~\ref{lem:closed-exchange-pasting}(ii) to these
		squares. Since $j^\dagger=j^![n]$, we obtain
		\[
		 \mathsf B_{j,k_a}(P_a)[n]:
		 (\mathsf s_{a,+}\mathrm m_a^!P_a)[n]
		 \xrightarrow{\sim}j^\dagger k_{a,+}P_a,\qquad a=0,2.
		\]
		Since each $\mathrm m_a$ has codimension $n$,
		$\mathrm m_0^!P_0\simeq O[-1-n]$ and
		$\mathrm m_2^!P_2\simeq O[1-n]$.
		Using the direct-image shift comparisons we
		can therefore choose isomorphisms
		\begin{align*}
		 \alpha_0 &: \mathsf s_{0,+}(O[-1])
		        \xrightarrow{\sim} \mathsf L(\mathcal N_-,O),\\*
		 \alpha_2 &: \mathsf L(O,\mathcal N_+)
		        \xrightarrow{\sim} \mathsf s_{2,+}(O[1]).
		\end{align*}
		In particular each $\mathsf L(M,M')$ used below lies
		in $\Czero(E)$.

		For these three pairs let us write out the natural isomorphism
		\[
		 T_{M,M'}: H(M')\star H(M)
		       \xrightarrow{\sim}\mathsf P\bigl(\mathsf L(M,M')\bigr)
		\]
		obtained by composing the preceding comparisons. We have
		\begin{align*}
		 T_{M,M'}={}&
		 \mathsf U_{\mathsf L(M,M')}\,\Theta_{M\boxtimes M'}\\
		 &\quad q_{02,+}d_2^\dagger(\kappa^\natural_{M,M'})\,
		 q_{02,+}\zeta_2(H(M),H(M'))^{-1}.
		\end{align*}
		At $(O,O)$ we have $H(O)=Q$. Moving $F_+(\xi_{Z,Z})[2]$
		through $\Theta$ by naturality and then using naturality
		of $\mathsf U$ for $\mathrm{so}_j\,j^\dagger(\xi_{Z,Z})$,
		we obtain from the definition of $\Lambda_{Z,Z}$
		\begin{equation}\label{eq:G-factorization}
		 G_s=\mathsf P(\xi_E)\,T_{O,O}.
		\end{equation}
		For arrows $x:M\to L$ and $y:M'\to L'$ between
		the indicated pairs we have
		\begin{equation}\label{eq:star-via-zeta}
		 T_{L,L'}\,(H(y)\star H(x))
		 =\mathsf P\bigl(j^\dagger(x\boxtimes y)\bigr)\,T_{M,M'} .
		\end{equation}
		Indeed, $\zeta_2^{-1}$ takes the two inverse
		images in convolution order to the exterior
		product in gallery order. Its naturality and
		that of $\kappa^\natural$, $\Theta$ and $\mathsf U$
		give the equality. Convolution is $K$-linear in
		each variable, as are the functors from which
		it is obtained.

		\emph{The two sections.}
		Write $p_L(x_0,x_1,x_2)=(x_0,x_1)$ and
		$p_R(x_0,x_1,x_2)=(x_1,x_2)$. We have
		\[
		 p_L\mathsf s_2=1_Z,\qquad p_R\mathsf s_0=1_Z.
		\]
		Thus $p_L^\dagger$ and $p_R^\dagger$ are faithful
		on morphisms, since the composition isomorphisms
		of Lemma~\ref{lem:analytic-coefficients} identify
		$\mathsf s_2^\dagger p_L^\dagger$ and
		$\mathsf s_0^\dagger p_R^\dagger$ with the identity.
		By Lemma~\ref{lem:exterior-toolkit}(ii) there are
		natural isomorphisms
		\[
		 \mathsf L(M,O)\simeq p_L^\dagger M,\qquad
		 \mathsf L(O,M)\simeq p_R^\dagger M.
		\]
		For the first we apply $\mathrm{ex}_{M,O}$ and
		trivialize the second factor. For the second
		we use \eqref{eq:exterior-unit}. In both cases we
		compose the inverse images along $j$ and the
		corresponding projection of $Z\times Z$.

		The adjunct of $\mathrm{lc}_s:\mathcal N_-\to O$
		is the isomorphism $\vartheta_{\delta_s}$ with
		nonzero source $\mathcal O_X[-1]$. Hence
		$p_L^\dagger\mathrm{lc}_s\ne0$, and
		\[
		 \xi_E\,j^\dagger(\mathrm{lc}_s\boxtimes1_O)\,\alpha_0
		       =c_0g_{\mathsf s_0}\qquad(c_0\in K^\times)
		\]
		by the dimension of $\mathcal G_{\mathsf s_0}$.
		Put
		\[
		 G_0=\mathsf P(\alpha_0^{-1})\,T_{\mathcal N_-,O}\,
		        (1_Q\star\mathrm t_{-1}^{-1}):
		 Q\star I\xrightarrow{\sim}\mathsf P(\mathsf s_{0,+}(O[-1])).
		\]
		Since $a_s^{(0)}=H(\mathrm{lc}_s)\,\mathrm t_{-1}^{-1}$,
		\eqref{eq:G-factorization} and \eqref{eq:star-via-zeta}
		give the commutative square
		\begin{equation}\label{eq:first-arrow}
		 \begin{tikzcd}[column sep=huge]
		 Q\star I \arrow[r,"1_Q\star a_s^{(0)}"]\arrow[d,"G_0"']&
		 Q\star Q\arrow[d,"G_s"]\\
		 \mathsf P(\mathsf s_{0,+}(O[-1]))
		 \arrow[r,"{c_0\mathsf P(g_{\mathsf s_0})}"']&
		 \mathsf P(\mathcal O_E).
		 \end{tikzcd}
		\end{equation}

		For the second arrow recall that
		$b'_s=\mathrm{dp}_s\,\mathbb D_Z(\mathrm{lc}_s)\,
		\mathrm{dc}_Z^{-1}:O\to\mathcal N_+$.
		As $O$ and $\mathcal N_-$ are bounded $\mathcal C$-complexes,
		Lemma~\ref{lem:bounded-duality}(i)
		gives $\mathbb D_Z(\mathrm{lc}_s)\ne0$. Hence
		$b'_s\ne0$, and under the second projection
		comparison we obtain
		\begin{equation}\label{eq:short-nonvanishing}
		 j^\dagger(1_O\boxtimes b'_s)
		 \quad\longleftrightarrow\quad p_R^\dagger b'_s\ne0 .
		\end{equation}
		It follows that
		\[
		 \alpha_2\,j^\dagger(1_O\boxtimes b'_s)\,\xi_E^{-1}
		          =c_2r_{\mathsf s_2}\qquad(c_2\in K^\times).
		\]
		Put
		\[
		 G_2=\mathsf P(\alpha_2)\,T_{O,\mathcal N_+}\,
		       (\mathrm t_1^{-1}\star1_Q):
		 (I[2])\star Q\xrightarrow{\sim}\mathsf P(\mathsf s_{2,+}(O[1])).
		\]
		Since $b_s^{(0)}=\mathrm t_1H(b'_s)$, we obtain
		from the same naturality identity the square
		\begin{equation}\label{eq:second-arrow}
		 \begin{tikzcd}[column sep=huge]
		 Q\star Q\arrow[r,"b_s^{(0)}\star1_Q"]\arrow[d,"G_s"']&
		 (I[2])\star Q\arrow[d,"G_2"]\\
		 \mathsf P(\mathcal O_E)
		 \arrow[r,"{c_2\mathsf P(r_{\mathsf s_2})}"']&
		 \mathsf P(\mathsf s_{2,+}(O[1])).
		 \end{tikzcd}
		\end{equation}

		\emph{The two components after direct image.}
		To determine the scalars in (i), put
		\[
			u^{(0)}=
			(1_Q\star a_s^{(0)})\mathsf r_Q^{-1},
			\qquad
			v^{(0)}=
			\mathsf l_Q[2]\,
			\mathsf{sh}^{\rm r}_{I,Q,2}
			(b_s^{(0)}\star1_Q).
		\]
		Recall from
		Theorem~\ref{thm:global-simple-quadratic}
		that
		\[
			\mathsf q_2=
			\sigma_{i,\mathcal O_Z,-1}[2]\,
			(i_+\iota^2)[2]\,G_s,
			\qquad
			\mathsf i_0=
			G_s^{-1}(i_+\iota_0)[2]\,
			\sigma_{i,\mathcal O_Z,1}[2]^{-1}.
		\]
		On the other hand, the normalization
		identities \eqref{eq:section-normalizations}
		for $\mathsf s_0$ and $\mathsf s_2$ read
		\[
			\iota^2\,\nu_+(g_{\mathsf s_0})
			=
			\mathrm{rc}_{\mathsf s_0}(\mathcal O_Z[-1]),
			\qquad
			\nu_+(r_{\mathsf s_2})\,\iota_0
			=
			\mathrm{rc}_{\mathsf s_2}(\mathcal O_Z[1])^{-1}.
		\]
		Combining these with
		\eqref{eq:first-arrow} and
		\eqref{eq:second-arrow}, we obtain
		\begin{align*}
			\mathsf q_2u^{(0)}
			&=
			c_0\,\sigma_{i,\mathcal O_Z,-1}[2]\,
			\bigl(i_+(\iota^2\,\nu_+g_{\mathsf s_0})\bigr)[2]\,
			G_0\mathsf r_Q^{-1}
			\\
			&=c_0\,\mathcal E_0G_0\mathsf r_Q^{-1},
			\\
			v^{(0)}\mathsf i_0
			&=
			c_2\,\mathsf l_Q[2]\,
			\mathsf{sh}^{\rm r}_{I,Q,2}\,G_2^{-1}
			\\
			&\quad
			\bigl(i_+(\nu_+(r_{\mathsf s_2})\,\iota_0)\bigr)[2]\,
			\sigma_{i,\mathcal O_Z,1}[2]^{-1}
			\\
			&=
			c_2\,\mathsf l_Q[2]\,
			\mathsf{sh}^{\rm r}_{I,Q,2}\,
			G_2^{-1}\mathcal E_2^{-1}.
		\end{align*}
		Both expressions are automorphisms and,
		by \eqref{eq:End-Q}, are multiplication
		by nonzero scalars. Write
		\[
			\mathsf q_2u^{(0)}=c_s1_Q,
			\qquad
			v^{(0)}\mathsf i_0=d_s1_{Q[2]},
			\qquad c_s,d_s\in K^\times.
		\]
		We can see directly how the choices of $\alpha_0$ and
		$\alpha_2$ disappear. Replacing them by $t_0\alpha_0$
		and $t_2\alpha_2$, with $t_0,t_2\in K^\times$, replaces
		\[
		(c_0,G_0)\ \text{by}\ (t_0c_0,t_0^{-1}G_0),\qquad
		(c_2,G_2)\ \text{by}\ (t_2c_2,t_2G_2).
		\]
		Thus $c_0G_0$ and $c_2G_2^{-1}$ are unchanged.
		Replacing $a_s^{(0)}$ and $b_s^{(0)}$
		by $\mu a_s^{(0)}$ and $\mu'b_s^{(0)}$,
		respectively, multiplies $c_s$ and $d_s$
		by $\mu$ and $\mu'$, since convolution
		is $K$-linear in each variable.
		The two normalization equations are
		therefore independent and have the
		unique solution
		\[
			\mu=c_s^{-1},\qquad
			\mu'=d_s^{-1}.
		\]

		With this choice of scalars, the preceding
		computations also give
		\[
			c_s^{-1}c_0G_0\mathsf r_Q^{-1}
			=\mathcal E_0^{-1},
			\qquad
			d_s^{-1}c_2\mathsf l_Q[2]\,
			\mathsf{sh}^{\rm r}_{I,Q,2}G_2^{-1}
			=\mathcal E_2.
		\]
		Returning to \eqref{eq:first-arrow}
		and \eqref{eq:second-arrow}, we conclude
		that
		\begin{align*}
			G_su
			&=
			c_s^{-1}c_0(i_+\nu_+g_{\mathsf s_0})[2]\,
			G_0\mathsf r_Q^{-1}
			\\
			&=
			(i_+\nu_+g_{\mathsf s_0})[2]\,
			\mathcal E_0^{-1},
			\\
			vG_s^{-1}
			&=
			d_s^{-1}c_2\mathsf l_Q[2]\,
			\mathsf{sh}^{\rm r}_{I,Q,2}G_2^{-1}\,
			(i_+\nu_+r_{\mathsf s_2})[2]
			\\
			&=
			\mathcal E_2(i_+\nu_+r_{\mathsf s_2})[2],
		\end{align*}
		proving (ii).

		Finally, the definitions of the normalized
		arrows give
		\[
			a_s=(i_+(c_s^{-1}\mathrm{lc}_s))[1]\,
			\mathrm t_{-1}^{-1},
			\qquad
			b_s=\mathrm t_1\,
			(i_+(d_s^{-1}b'_s))[1].
		\]
		With the self-dualities $\mathrm{dc}_X$
		and $\mathrm{dc}_Z$ of
		Section~\ref{subsec:intrinsic-open-kernels},
		Lemma~\ref{lem:normal-gysin-residue}(i)
		identifies $\mathrm{lc}_s$ and
		$b'_s=(\mathrm{lc}_s)^\vee$ as generators
		of $\mathcal G_{\delta_s}$ and
		$\mathcal R_{\delta_s}$, for either
		projection of $Z$.
		Thus
		\[
			g=c_s^{-1}\mathrm{lc}_s,
			\qquad
			r=d_s^{-1}b'_s
		\]
		are the required nonzero scalar multiples
		of $g_{\delta_s}$ and $r_{\delta_s}$.
		Their uniqueness follows from the faithfulness
		of $i_+$. In fact, full faithfulness and
		$\mathrm t_{-1},\mathrm t_1$ identify
		\[
		 \operatorname{Hom}(I,Q)\simeq\mathcal G_{\delta_s},
		 \qquad
		 \operatorname{Hom}(Q,I[2])\simeq\mathcal R_{\delta_s}.
		\]
		The two linear maps
		\begin{align*}
		 x&\longmapsto\mathsf q_2(1_Q\star x)\,\mathsf r_Q^{-1},\\
		 y&\longmapsto\mathsf l_Q[2]\,
		       \mathsf{sh}^{\rm r}_{I,Q,2}\,(y\star1_Q)\,\mathsf i_0
		\end{align*}
		therefore identify these lines with
		$\operatorname{End}(Q)$ and $\operatorname{End}(Q[2])$,
		respectively, since their values at
		$a_s^{(0)}$ and $b_s^{(0)}$ are invertible.
		For the fixed splitting and unit constraints
		$a_s$ and $b_s$ are the unique preimages of the
		two identities.
	\end{proof}
	
	\begin{lemma}[The cancellation data]
		\label{lem:residue-components}
		Let $u,v$ be the maps of Theorem~\ref{thm:local-arrows}(i) and
		$\mathsf i_0,\mathsf i_2,\mathsf q_0,\mathsf q_2$ those of
		Theorem~\ref{thm:global-simple-quadratic}.  Then $\mathsf q_2u=1_Q$, and
		\[
		(v,\mathsf q_2)^{\mathsf t}:Q\star Q\longrightarrow Q[2]\oplus Q
		\]
		is an isomorphism in $\mathscr H_{\rm geom}$ with inverse
		$(\mathsf i_0,\mathsf i_2-\mathsf i_0v\mathsf i_2):Q[2]\oplus Q\to Q\star Q$.
	\end{lemma}
	\begin{proof}
		We compute in $\mathscr D_{\rm amb}(X^2)$.  This is enough:
		$Q\star Q$ belongs to $\mathscr H_{\rm geom}$ by
		Theorem~\ref{thm:monoidal-geometric-action}, and the same holds
		for $Q[2]\oplus Q$ by Definition~\ref{def:gallery-kernels}.
		Since this subcategory is full, the inverse we construct below
		is a morphism in $\mathscr H_{\rm geom}$.
		Theorem~\ref{thm:local-arrows}(i) gives $\mathsf q_2u=1_Q$ and
		$v\mathsf i_0=1_{Q[2]}$.  Theorem~\ref{thm:global-simple-quadratic} gives
		$\mathsf q_2\mathsf i_0=0$, $\mathsf q_2\mathsf i_2=1_Q$ and
		$\mathsf i_0\mathsf q_0+\mathsf i_2\mathsf q_2=1_{Q\star Q}$.  Composing the last
		identity with $v$ and using $v\mathsf i_0=1_{Q[2]}$ gives
		\[
		v=v\mathsf i_0\mathsf q_0+v\mathsf i_2\mathsf q_2=\mathsf q_0+v\mathsf i_2\mathsf q_2 .
		\]
		We now seek a second inclusion which is killed by $v$ and is
		still a section of $\mathsf q_2$.  Since $v\mathsf i_0=1_{Q[2]}$,
		we can subtract $\mathsf i_0v\mathsf i_2$ from $\mathsf i_2$.
		The equality $\mathsf q_2\mathsf i_0=0$ ensures that this correction
		does not change the second component.  Let us check both products.
		\begin{align*}
			(v,\mathsf q_2)^{\mathsf t}(\mathsf i_0,\mathsf i_2-\mathsf i_0v\mathsf i_2)
			&=\begin{pmatrix}
				v\mathsf i_0 & v\mathsf i_2-v\mathsf i_0v\mathsf i_2\\
				\mathsf q_2\mathsf i_0 & \mathsf q_2\mathsf i_2-\mathsf q_2\mathsf i_0v\mathsf i_2
			\end{pmatrix}
			=\begin{pmatrix}1_{Q[2]}&0\\0&1_Q\end{pmatrix},\\
			(\mathsf i_0,\mathsf i_2-\mathsf i_0v\mathsf i_2)(v,\mathsf q_2)^{\mathsf t}
			&=\mathsf i_0v+\mathsf i_2\mathsf q_2-\mathsf i_0v\mathsf i_2\mathsf q_2\\
			&=\mathsf i_0(v-v\mathsf i_2\mathsf q_2)+\mathsf i_2\mathsf q_2\\
			&=\mathsf i_0\mathsf q_0+\mathsf i_2\mathsf q_2=1_{Q\star Q}.
		\end{align*}
	\end{proof}
	The following theorem is the analogue, for a simple reflection, of the
	inversion formula for Radon transforms of sheaves on the complex flag
	variety \cite[Section~2.2, Fact~(b)]{BBMTilting}.
	\begin{theorem}[Two-sided invertibility of the intrinsic open kernels]
	\label{thm:open-inverses}
	For every simple reflection $s$ there are isomorphisms in $\mathscr H_{\rm geom}$
	\begin{equation}\label{eq:open-inverses}
	\varepsilon_s^+:R_s^+\star R_s^-\xrightarrow{\sim}I,
	\qquad
	\varepsilon_s^-:R_s^-\star R_s^+\xrightarrow{\sim}I.
	\end{equation}
	Their partial side-changes are isomorphisms for both endpoint actions.
	Consequently $\Phi_{R_s^-}$ and $\Phi_{R_s^+}$ are mutually inverse on $\Czero(X)$.
	\end{theorem}
	
	\begin{proof}
	Let us return to the two localization triangles associated with the
	diagonal in $Z_s$. Their common vertex is $Q=Q_s$, and the
	rescalings $a_s=c_s^{-1}a_s^{(0)}$ and $b_s=d_s^{-1}b_s^{(0)}$
	of Theorem~\ref{thm:local-arrows}(i) give the triangles of
	Proposition~\ref{prop:intrinsic-open-triangles} in the form
	\[
	I\xrightarrow{a_s}Q\xrightarrow{\mathrm{res}_s}R_s^-[2]
	\xrightarrow{c_s\partial_s^-}I[1],
	\qquad
	R_s^+\xrightarrow{\mathrm{ext}_s}Q\xrightarrow{b_s}I[2]
	\xrightarrow{d_s\partial_s^+}R_s^+[1].
	\]
	We shall use the splitting of $Q\star Q$ to compare these triangles
	after convolution. They are distinguished in $\mathscr H_{\rm geom}$, which is a full thick
	subcategory of $\mathscr D_{\rm amb}(X^2)$. Theorem~\ref{thm:monoidal-geometric-action}
	provides the exact bifunctor $\star$ and the unit constraints
	$\varrho=\mathsf r$ and $\ell_Q=\mathsf l_Q$ required in
	Lemma~\ref{lem:two-arrow-cancellation}. The arrows $a_s$ and $b_s$ determine the maps
	\[
	u=(1_Q\star a_s)\mathsf r_Q^{-1},\qquad
	v=\mathsf l_Q[2]\,\mathsf{sh}^{\rm r}_{I,Q,2}\,(b_s\star1_Q).
	\]
	It is here that the normalizations of Theorem~\ref{thm:local-arrows}(i)
	enter the argument: Lemma~\ref{lem:residue-components} gives
	\[
	\mathsf q_2u=1_Q,\qquad (v,\mathsf q_2)^{\mathsf t}\text{ is invertible}.
	\]
	Taking $p=\mathsf q_2$, $A=R_s^-[2]$ and $B=R_s^+$ in the cancellation
	lemma, we obtain $y:R_s^+\star(R_s^-[2])\xrightarrow{\sim}I[2]$.
	The shift comparison therefore gives
	\[
	\varepsilon_s^+=\bigl(y(\mathsf{sh}^{\rm l}_{R_s^+,R_s^-,2})^{-1}\bigr)[-2]:
	R_s^+\star R_s^-\xrightarrow{\sim}I.
	\]
	
	The order of the factors in $\varepsilon_s^+$ reflects the positions
	of the open kernels in the two localization triangles. To obtain the
	opposite order, let us reverse a gallery of three flags. The middle
	flag remains fixed, while the two adjacent pairs exchange their roles
	and the pair of endpoints is transposed. Consider the involutions
	$\tau(x_0,x_1)=(x_1,x_0)$ and
	$\psi(x_0,x_1,x_2)=(x_2,x_1,x_0)$. The identities
	\[
	q_{02}\psi=\tau q_{02},\qquad q_{12}\psi=\tau q_{01},\qquad
	q_{01}\psi=\tau q_{12}
	\]
	allow us to transport the direct image defining convolution along
	$\tau$ to a direct image along the same projection $q_{02}$. For $A,B\in\mathscr H_{\rm geom}$,
	with tensors over $\mathcal O_{X^3}$, they give
	\begin{align*}
	\tau^\dagger(A\star B)
	&\simeq q_{02,+}\psi^\dagger
	(q_{12}^\dagger A\widetilde\otimes^{\mathbf L}q_{01}^\dagger B)\\
	&\simeq q_{02,+}\bigl((q_{12}\psi)^\dagger A
	\widetilde\otimes^{\mathbf L}(q_{01}\psi)^\dagger B\bigr)\\
	&\simeq q_{02,+}(q_{01}^\dagger\tau^\dagger A
	\widetilde\otimes^{\mathbf L}q_{12}^\dagger\tau^\dagger B)\\
	&\simeq q_{02,+}(q_{12}^\dagger\tau^\dagger B
	\widetilde\otimes^{\mathbf L}q_{01}^\dagger\tau^\dagger A)
	=\tau^\dagger B\star\tau^\dagger A.
	\end{align*}
	The first arrow is \eqref{eq:iso-base-change}; the next two use
	$\mathrm{tc}_\psi$ of \eqref{eq:tensor-comparison} and the composition
	comparisons of Lemma~\ref{lem:analytic-coefficients}. The last arrow
	is the Koszul symmetry, with the diagonal actions.
	
	We can therefore use the inverse already constructed if we identify
	the transposes of the two open kernels. For this, let $\tau_s$ exchange the factors of $Z_s=X\times_{X_s}X$.
	Since $\tau_s\delta_s=\delta_s$, it restricts to an involution
	$\tau_s^\circ$ of $O_s$. The identities $i_s\tau_s=\tau i_s$,
	$j_s\tau_s^\circ=\tau_sj_s$ and $\tau\Delta=\Delta$ give, by
	\eqref{eq:iso-base-change},
	\[
	\tau^\dagger i_{s,+}\simeq i_{s,+}\tau_s^\dagger,\qquad
	\tau_s^\dagger j_{s,+}\simeq j_{s,+}\tau_s^{\circ\dagger},\qquad
	\tau^\dagger\Delta_+\simeq\Delta_+.
	\]
	The first two comparisons already describe the transpose of the kernel
	constructed from $j_{s,+}$. To treat the extension $j_{s,!}$, let us
	first compare duality on two spaces related by an isomorphism $f:Y'\to Y$. By Lemma~\ref{lem:iso-operations}(i),
	$f^\dagger$ is the sheaf inverse image with transported actions. Since
	$f$ identifies the differential operators and canonical bundles on
	the two spaces, for $m=\dim Y$ we have
	\[
	f^\dagger\mathbb D_YM\simeq
	\mathbf R\mathcal Hom_{\Dcap_{Y'}}(f^{-1}M,\Dcap_{Y'})
	\widetilde\otimes_{\mathcal O_{Y'}}\Omega_{Y'}^{\otimes-1}[m]
	=\mathbb D_{Y'}f^\dagger M.
	\]
	Applying this identification on $Z_s$ and on $O_s$, together with the
	second comparison above, gives
	\begin{align*}
	\tau_s^\dagger j_{s,!}
	&=\tau_s^\dagger\mathbb D_{Z_s}j_{s,+}\mathbb D_{O_s}\\
	&\simeq\mathbb D_{Z_s}j_{s,+}\tau_s^{\circ\dagger}\mathbb D_{O_s}\\
	&\simeq\mathbb D_{Z_s}j_{s,+}\mathbb D_{O_s}\tau_s^{\circ\dagger}
	=j_{s,!}\tau_s^{\circ\dagger}.
	\end{align*}
	Using $\tau_s^{\circ\dagger}\mathcal O_{O_s}\simeq\mathcal O_{O_s}$
	from Lemma~\ref{lem:analytic-coefficients} and the shift comparisons,
	we obtain
	\begin{align*}
	\tau^\dagger R_s^+&\simeq
	(i_{s,+}j_{s,!}\tau_s^{\circ\dagger}\mathcal O_{O_s})[1]\simeq R_s^+,\\
	\tau^\dagger R_s^-&\simeq
	(i_{s,+}j_{s,+}\tau_s^{\circ\dagger}\mathcal O_{O_s})[-1]\simeq R_s^-,\\
	\tau^\dagger I&\simeq\Delta_+\mathcal O_X=I.
	\end{align*}
	The two kernels are thus individually preserved by transposition.
	We may now reverse the order of their convolution by applying
	$\tau^\dagger$ to the isomorphism constructed from the localization
	triangles:
	\[
	\varepsilon_s^-:R_s^-\star R_s^+
	\simeq\tau^\dagger R_s^-\star\tau^\dagger R_s^+
	\simeq\tau^\dagger(R_s^+\star R_s^-)
	\xrightarrow{\tau^\dagger\varepsilon_s^+}\tau^\dagger I\simeq I.
	\]
	Both endpoints belong to $\mathscr H_{\rm geom}$ by
	Proposition~\ref{prop:intrinsic-open-triangles} and
	Theorem~\ref{thm:monoidal-geometric-action}; fullness therefore gives
	the second isomorphism in \eqref{eq:open-inverses} in that category.
	
	We have constructed both inverses before passing to their action on
	coefficients. Lemma~\ref{lem:partial-sidechange} carries the two
	isomorphisms to isomorphisms for both endpoint actions. Under the
	monoidal action of Theorem~\ref{thm:monoidal-geometric-action}, the
	two identifications with the unit identify the composites of functors
	through the natural isomorphisms
	\begin{align*}
	\Phi_{R_s^+}\Phi_{R_s^-}
	&\xrightarrow{\chi_{R_s^+,R_s^-}}\Phi_{R_s^+\star R_s^-}
	\xrightarrow{\Phi_{\varepsilon_s^+}}\Phi_I\xrightarrow{\mathsf u}\operatorname{Id},\\
	\Phi_{R_s^-}\Phi_{R_s^+}
	&\xrightarrow{\chi_{R_s^-,R_s^+}}\Phi_{R_s^-\star R_s^+}
	\xrightarrow{\Phi_{\varepsilon_s^-}}\Phi_I\xrightarrow{\mathsf u}\operatorname{Id}
	\end{align*}
	on $\Czero(X)$.
	\end{proof}
	
	\subsection{Bounded projective duality}
	\label{subsec:bounded-projective-duality}
	We will use projective duality to identify the standard kernel
	associated to a reduced expression with the extraordinary direct
	image from the corresponding orbit.  In
	\cite[Proposition~3.13]{BodeHolonomic} Bode states the duality
	theorem for $\mathcal C$-complexes and refers to a separate work
	for the proof.  We give here a proof for globally bounded
	$\mathcal C$-complexes.  Let us fix a factorization of the projective
	morphism as a closed immersion followed by the projection
	$q:\mathbb P^d\times Y\to Y$.  In view of
	Lemma~\ref{lem:closed-immersion-duality} it suffices to consider $q$.
	
	The trace on $\mathbb P^d$ gives a morphism $q_+q^!N\to N$.
	For the construction of the morphism $M\to q^!q_+M$,
	we will use the diagonal as a section of each of the projections
	of $\mathbb P^d\times\mathbb P^d\times Y$ onto
	$\mathbb P^d\times Y$.  The resulting endomorphisms of
	$q_+M$ and $q^!N$ turn out to be automorphisms.  Inverting them
	gives the adjunction $q_+\dashv q^!$, which we then compare with
	the adjunction $q_!\dashv q^!$ of \cite[Theorem~6.27]{BodeAuslander}.
	
	For a smooth space $Z$ put $C(Z)=D^b_{\mathcal C}(\Dcap_Z)$.
	For a closed immersion we write
	$\eta^{\rm K}$ for the unit of Kashiwara's adjunction of the paragraph
	\emph{Closed counits} before Lemma~\ref{lem:closed-exchange-pasting};
	$\eta^{\rm K}$ is an isomorphism on $D_{\mathcal C}$ of the closed subspace, and
	$\epsilon^{\rm K}$ on $\mathcal C$-complexes supported on it.  We identify
	$\operatorname{pt}\times Z$ with $Z$, and write $K_{\rm pt}$ for $K$ as an
	object on $\operatorname{pt}$ when it is an argument of a comparison
	$K_{f,g}$.  A complex $M$ is concentrated in
	degree $k$ if $\operatorname{amp}(M)\subseteq[k,k]$, in the notation of
	Lemma~\ref{lem:bounded-diagrams}; a morphism between complexes
	concentrated in degree $k$ is invertible if it is invertible on $H^k$.
	
	\begin{lemma}[Morphisms out of closed images]
		\label{lem:closed-image-maps}
		Let $s:Z\hookrightarrow \widetilde Z$ be a closed immersion of smooth spaces, let
		$M\in C(Z)$, and let $P\in C(\widetilde Z)$ with $s^!P\in C(Z)$.  With $\alpha$ and
		$\mathrm{fs}$ of Lemma~\ref{lem:closed-immersion-duality}(i),(ii), the map
		\[
		\mathrm{cs}_{M,P}:\operatorname{Hom}(s_+M,P)\longrightarrow
		\operatorname{Hom}(M,s^!P),\qquad
		\psi\longmapsto\alpha_{M,P}(\psi\,\mathrm{fs}_M^{-1}),
		\]
		is a bijection, natural in $M$ and $P$, and
		\begin{equation}\label{eq:closed-image-formula}
			\mathrm{cs}_{M,P}(\psi)=s^!(\psi)\,\eta^{\rm K}_M .
		\end{equation}
		If $\psi,\psi':s_+M\to P$ and $s^!(\psi)$ is invertible, then
		$\psi'=\psi\,s_+(v)$ for $v=\mathrm{cs}_{M,P}(\psi)^{-1}\mathrm{cs}_{M,P}(\psi')$,
		and $v$ is an automorphism of $M$ if and only if $s^!(\psi')$ is
		invertible.
	\end{lemma}
	\begin{proof}
		The map $\alpha_{M,P}$ is a bijection natural in $M$ and $P$, and
		$\mathrm{fs}_M$ is an isomorphism natural in $M$
		(Lemma~\ref{lem:closed-immersion-duality}(i),(ii)); so
		$\mathrm{cs}_{M,P}$ is a natural bijection.  To identify it we
		need only compute the image of $1_{s_+M}$.  Indeed, every
		$\psi:s_+M\to P$ is obtained from this identity by composition
		in the target, where we have naturality.
		
		The complex $s_+M$ lies in
		$C(\widetilde Z)$ and is supported on $Z$ (Lemma~\ref{lem:bounded-duality}(iii)),
		and $s^!s_+M\simeq M$ through $\eta^{\rm K}_M$.  For $R=s_+M$ and
		$\varphi=\mathrm{fs}_M^{-1}$, \eqref{eq:supported-shriek-comparison}
		gives
		\[
		\epsilon^{\rm K}(s_+M)\,s_+\bigl(\alpha_{M,s_+M}(\mathrm{fs}_M^{-1})\bigr)
		=\mathrm{fs}_M^{-1}\,\mathrm{fs}_M=1_{s_+M}.
		\]
		The triangle identity gives
		$\epsilon^{\rm K}(s_+M)\,s_+(\eta^{\rm K}_M)=1_{s_+M}$, and
		$x\mapsto\epsilon^{\rm K}(s_+M)\,s_+x$ is injective by Kashiwara's
		adjunction; hence $\mathrm{cs}_{M,s_+M}(1_{s_+M})=\eta^{\rm K}_M$.
		Naturality of $\alpha$ in the target at $\psi:s_+M\to P$ gives
		$\alpha_{M,P}(\psi\varphi)=s^!(\psi)\,\alpha_{M,s_+M}(\varphi)$ for
		$\varphi:s_!M\to s_+M$; with $\varphi=\mathrm{fs}_M^{-1}$ this is
		\eqref{eq:closed-image-formula}.
		
		For $v\in\operatorname{End}(M)$, \eqref{eq:closed-image-formula} and
		naturality of $\eta^{\rm K}$ give
		\[
		\mathrm{cs}_{M,P}(\psi\,s_+(v))
		=s^!(\psi)\,s^!s_+(v)\,\eta^{\rm K}_M
		=s^!(\psi)\,\eta^{\rm K}_M\,v
		=\mathrm{cs}_{M,P}(\psi)\,v .
		\]
		As $\eta^{\rm K}_M$ is invertible, $\mathrm{cs}_{M,P}(\psi)$ is invertible
		exactly when $s^!(\psi)$ is.  For $v$ as in the statement,
		$\mathrm{cs}_{M,P}(\psi\,s_+(v))=\mathrm{cs}_{M,P}(\psi')$, so
		$\psi'=\psi\,s_+(v)$ by injectivity, and $v$ is invertible exactly when
		$\mathrm{cs}_{M,P}(\psi')$, equivalently $s^!(\psi')$, is.
	\end{proof}
	
	\emph{Projective space.}  Fix $d\geq0$.  For $0\leq k\leq d$ let
	$\mathbb P_k\subseteq\mathbb P^d_K$ be the linear subspace
	$\{x_{k+1}=\cdots=x_d=0\}$ in the homogeneous coordinates
	$x_0,\ldots,x_d$, so $\mathbb P_k\simeq\mathbb P^k_K$ and $\mathbb P_0$ is the point
	$o=[1:0:\cdots:0]$.  Write $a_k:\mathbb P_k\to\operatorname{pt}$ for the structure
	map, $L_k=\mathcal O_{\mathbb P_k}[k]$, $\mathrm{dR}_k=a_{k,+}L_k$, and, for
	$1\leq k\leq d$, $i_k:\mathbb P_{k-1}\hookrightarrow \mathbb P_k$ for the hyperplane
	$\{x_k=0\}$ and $j_k:\mathbb P_k\setminus \mathbb P_{k-1}\hookrightarrow \mathbb P_k$ for its
	complement $\{x_k\neq0\}\simeq\mathbb A^k_K$, with the affine coordinates
	$x_i/x_k$, $i<k$.  Let $o_0=1_{\operatorname{pt}}$ and
	$o_k=i_ko_{k-1}:\operatorname{pt}\to \mathbb P_k$.  Write $\mathbb P=\mathbb P_d$, $a=a_d$, $L=L_d$,
	$\mathrm{dR}=\mathrm{dR}_d$ and $o=o_d$.  Composition morphisms $u_{g,f}$ are invertible on
	$\mathcal C$-complexes when $f$ satisfies (M1) or (M2) of
	Lemma~\ref{lem:managable} or $g$ is smooth
	(Lemma~\ref{lem:closed-exchange-pasting}(v)); this covers every
	composition morphism below.
	
	We construct the trace on projective space using the sequence of closed immersions
	\[
		\mathbb P_0\hookrightarrow\mathbb P_1
		\hookrightarrow\cdots\hookrightarrow\mathbb P_d.
	\]
	The localization triangles associated with these immersions give a decomposition of the direct image of the shifted trivial connection. We will identify its degree-zero summand by following the image of the point $o$ through this sequence.
	
	\begin{lemma}[The trace on projective space]
		\label{lem:projective-space-test}
		\begin{enumerate}
			\item[(i)] For $1\leq k\leq d$, let $\iota_k:L_{k-1}\to i_k^!L_k$ be the inverse of the isomorphism
			\[
				\begin{aligned}
					i_k^!L_k
					&=(i_k^\dagger(\mathcal O_{\mathbb P_k}[k]))[-1]\\
					&\xrightarrow{\sigma^\dagger_{i_k}[-1]}
					(i_k^\dagger\mathcal O_{\mathbb P_k})[k-1]\\
					&\xrightarrow{\mathrm{so}_{i_k}[k-1]}
					\mathcal O_{\mathbb P_{k-1}}[k-1]
					=L_{k-1}
				\end{aligned}
			\]
			given by \eqref{eq:inverse-shift} and Lemma~\ref{lem:analytic-coefficients}. Put
			\[
				\ell_k=
				a_{k,+}\bigl(\epsilon_{i_k}(L_k)i_{k,+}(\iota_k)\bigr)
				u_{a_k,i_k}(L_{k-1})^{-1}:
				\mathrm{dR}_{k-1}\longrightarrow\mathrm{dR}_k.
			\]
			There are isomorphisms
			\[
				\mathrm{dR}_k\simeq\bigoplus_{j=0}^kK[2j]
			\]
			under which $\ell_k$ identifies with the inclusion of the summands indexed by $j<k$. In particular, $H^0(\mathrm{dR})$ identifies with the summand $K$ indexed by $j=0$.
	
			\item[(ii)] Starting with $\gamma_0=1_K$, define
			\[
				\gamma_k=
				\epsilon_{i_k}(L_k)i_{k,+}(\iota_k\gamma_{k-1})
				u_{i_k,o_{k-1}}(K)^{-1}:
				o_{k,+}K\longrightarrow L_k
			\]
			for $1\leq k\leq d$, and put $\gamma=\gamma_d$. Then $o^!\gamma$ is invertible and
			\[
				a_+(\gamma)u_{a,o}(K)^{-1}:K\longrightarrow\mathrm{dR}
			\]
			identifies with the inclusion of the summand indexed by $j=0$.
	
			The projection $\mathrm{tr}:\mathrm{dR}\to K$ onto this summand is the unique morphism satisfying
			\begin{equation}\label{eq:projective-test}
				\mathrm{tr}\,a_+(\gamma)u_{a,o}(K)^{-1}=1_K.
			\end{equation}
		\end{enumerate}
	\end{lemma}
	
	\begin{proof}
		The trivial connection $\mathcal O_{\mathbb P_k}$ is $0$-holonomic by \cite[Proposition~4.3]{BodeHolonomic}, so $L_k=\mathcal O_{\mathbb P_k}[k]$ belongs to $\Czero(\mathbb P_k)$. Using the identification $\mathsf v_{L_k}$ in \eqref{eq:closed-counit}, the localization triangle \eqref{eq:closed-localization-triangle} takes the form
		\[
			i_{k,+}i_k^!L_k
			\xrightarrow{\epsilon_{i_k}(L_k)}L_k
			\xrightarrow{\rho_{j_k}(L_k)}j_{k,+}j_k^!L_k
			\xrightarrow{+1}.
		\]
		Applying the exact functor $a_{k,+}$ and identifying the first term through $\iota_k$ and $u_{a_k,i_k}$, we obtain a distinguished triangle
		\[
			\mathrm{dR}_{k-1}\xrightarrow{\ell_k}\mathrm{dR}_k
			\longrightarrow(a_kj_k)_+\mathcal O_{\mathbb A^k}[k]
			\xrightarrow{+1},
		\]
		where we have used the composition isomorphism $u_{a_k,j_k}$ and the identification of the complement of $\mathbb P_{k-1}$ in $\mathbb P_k$ with $\mathbb A^k_K$.
	
		Let $\mathrm{pr}:V\times\mathbb A^1_K\to V$ be the projection,
		with $V$ smooth. We apply \cite[Theorem~9.12]{BodeSixOps}
		to the trivial connection in degree zero. Its relative
		de Rham complex has terms in degrees $-1,0$.
		On each affinoid of $V$ the calculation in the proof of
		Lemma~\ref{lem:normal-gysin-residue} contracts the reduced
		complex on passing from each disc to the preceding one.
		The inclusion of constants induces a quasi-isomorphism
		after taking the homotopy limit. This inclusion commutes
		with restriction and the action of the operators on $V$.
		Hence
		\[
			\mathrm{pr}_+\mathcal O_{V\times\mathbb A^1}
			\simeq\mathcal O_V[1].
		\]
		Writing $\mathbb A^k=\mathbb A^{k-1}\times\mathbb A^1$ and denoting by $a_{\mathbb A^k}$ its structure map, we have
		\[
			\begin{aligned}
				(a_{\mathbb A^k})_+\mathcal O_{\mathbb A^k}
				&\simeq(a_{\mathbb A^{k-1}})_+
				\mathrm{pr}_+\mathcal O_{\mathbb A^k}\\
				&\simeq(a_{\mathbb A^{k-1}})_+
				\mathcal O_{\mathbb A^{k-1}}[1]\\
				&\simeq
				\bigl((a_{\mathbb A^{k-1}})_+
				\mathcal O_{\mathbb A^{k-1}}\bigr)[1].
			\end{aligned}
		\]
		The first isomorphism is the inverse of the composition comparison, which is invertible since $a_{\mathbb A^{k-1}}$ is smooth, and the last is \eqref{eq:direct-shift}. Induction from $\mathbb A^0=\operatorname{pt}$ gives
		\[
			(a_{\mathbb A^k})_+\mathcal O_{\mathbb A^k}\simeq K[k].
		\]
		Thus the preceding localization triangle becomes
		\[
			\mathrm{dR}_{k-1}\xrightarrow{\ell_k}\mathrm{dR}_k
			\longrightarrow K[2k]\xrightarrow{z}\mathrm{dR}_{k-1}[1].
		\]
	
		Starting with $\mathrm{dR}_0=K$, suppose that
		$\mathrm{dR}_{k-1}\simeq\bigoplus_{j=0}^{k-1}K[2j]$. Since $K$ belongs to the heart,
		\[
			\begin{aligned}
				\operatorname{Hom}(K[2k],\mathrm{dR}_{k-1}[1])
				&\simeq\bigoplus_{j=0}^{k-1}
				\operatorname{Hom}(K,K[2j+1-2k])\\
				&=0,
			\end{aligned}
		\]
		since $2j+1-2k<0$. Denote the second arrow of the triangle
		by $\pi_k$. The same calculation without $[1]$ gives
		$\operatorname{Hom}(K[2k],\mathrm{dR}_{k-1})=0$.
		Applying $\operatorname{Hom}(K[2k],-)$ to the triangle,
		we obtain a unique $\sigma_k:K[2k]\to\mathrm{dR}_k$
		with $\pi_k\sigma_k=1$. Thus
		\[
		 (\ell_k,\sigma_k):
		 \mathrm{dR}_{k-1}\oplus K[2k]\xrightarrow{\sim}\mathrm{dR}_k .
		\]
		Iteration gives (i), with $H^0$ coming from the initial
		term $\mathrm{dR}_0=K$.
	
		For (ii), we first examine the extraordinary inverse image of $\gamma_k$. The composition isomorphism identifies $o_k^!$ with $o_{k-1}^!i_k^!$. Moreover, by the triangle identity of Lemma~\ref{lem:closed-exchange-pasting}(i), the morphism
		\[
			i_k^!\epsilon_{i_k}(L_k):
			i_k^!i_{k,+}i_k^!L_k\longrightarrow i_k^!L_k
		\]
		is invertible, since the unit of the closed adjunction is invertible. Naturality of the Kashiwara unit gives
		\[
			i_k^!i_{k,+}(\iota_k\gamma_{k-1})
			\eta^{\rm K}_{o_{k-1,+}K}
			=\eta^{\rm K}_{i_k^!L_k}\iota_k\gamma_{k-1}.
		\]
		Applying $i_k^!$ to the definition of $\gamma_k$ and using these two facts, we obtain
		\[
		i_k^!(\gamma_k)
		=\bigl(i_k^!\epsilon_{i_k}(L_k)\,\eta^{\rm K}_{i_k^!L_k}\bigr)\,
		\iota_k\gamma_{k-1}\,
		(\eta^{\rm K}_{o_{k-1,+}K})^{-1}\,
		i_k^!\bigl(u_{i_k,o_{k-1}}(K)\bigr)^{-1}.
		\]
		The first factor is an isomorphism, and so are the last two. Applying $o_{k-1}^!$ and the composition isomorphism $o_k^!\simeq o_{k-1}^!i_k^!$, we see that $o_k^!\gamma_k$ identifies, up to isomorphisms of its source and target, with the composite
		\[
			o_{k-1}^!o_{k-1,+}K
			\xrightarrow{o_{k-1}^!\gamma_{k-1}}
			o_{k-1}^!L_{k-1}
			\xrightarrow{o_{k-1}^!\iota_k}
			o_{k-1}^!i_k^!L_k.
		\]
		Since $\iota_k$ is invertible, induction from $o_0^!\gamma_0=1_K$ shows that $o^!\gamma$ is invertible.
	
		To identify the direct image of $\gamma$, put
		\[
			b_k=a_{k,+}(\gamma_k)u_{a_k,o_k}(K)^{-1}:
			K\longrightarrow\mathrm{dR}_k.
		\]
		We claim that $b_k=\ell_kb_{k-1}$. Indeed, naturality of $u_{a_k,i_k}$ at $\gamma_{k-1}$ gives
		\[
			\begin{aligned}
				&u_{a_k,i_k}(L_{k-1})^{-1}
				a_{k-1,+}(\gamma_{k-1})\\
				&\qquad=
				a_{k,+}i_{k,+}(\gamma_{k-1})
				u_{a_k,i_k}(o_{k-1,+}K)^{-1}.
			\end{aligned}
		\]
		On the other hand, applying \eqref{eq:direct-image-associativity} to the composite $a_ki_ko_{k-1}$, we obtain
		\[
			u_{a_k,o_k}\,a_{k,+}(u_{i_k,o_{k-1}})
			=u_{a_{k-1},o_{k-1}}\,
			u_{a_k,i_k}(o_{k-1,+}).
		\]
		Substituting this identity into the definition of $b_k$ and using the preceding naturality relation, we find
		\[
			\begin{aligned}
				b_k
				&=a_{k,+}\bigl(\epsilon_{i_k}(L_k)
				i_{k,+}(\iota_k\gamma_{k-1})\bigr)
				u_{a_k,i_k}(o_{k-1,+}K)^{-1}
				u_{a_{k-1},o_{k-1}}(K)^{-1}\\
				&=\ell_k\,a_{k-1,+}(\gamma_{k-1})
				u_{a_{k-1},o_{k-1}}(K)^{-1}\\
				&=\ell_kb_{k-1}.
			\end{aligned}
		\]
		Thus the morphisms $b_k$ are compatible with the inclusions of (i). Since $b_0=1_K$, we have
		\[
			a_+(\gamma)u_{a,o}(K)^{-1}
			=b_d=\ell_d\cdots\ell_1,
		\]
		which identifies with the inclusion of the summand $K$ indexed by $j=0$.
	
		Since $\mathrm{dR}$ lies in degrees at most zero and
		$H^0(b_d)$ is invertible, the morphism
		\[
		 \mathrm{dR}\longrightarrow H^0(\mathrm{dR})
		 \xrightarrow{\ H^0(b_d)^{-1}\ }K
		\]
		given by truncation is the desired projection
		$\mathrm{tr}$. Indeed the composite with $b_d$ is
		$1_K$. Conversely, every morphism from $\mathrm{dR}$
		to $K$ factors uniquely through this truncation by
		orthogonality, so \eqref{eq:projective-test} determines
		$\mathrm{tr}$. For $d=0$ both $b_0$ and the trace
		are the identity.
	\end{proof}
	
	\emph{Exterior pullback and trace.}  For a smooth space $Z$ let
	$p_Z:\mathbb P\times Z\to Z$ be the projection, so $p_Z=a\times1_Z$ and
	$p_Z^!=p_Z^\dagger[d]$.  Let
	\[
	\mathrm{ep}^Z_M:L\boxtimes M\longrightarrow(\mathcal O_{\mathbb P}\boxtimes M)[d]
	\xrightarrow{\ \upsilon^{\mathbb P}_M[d]\ }(p_Z^\dagger M)[d]=p_Z^!M
	\]
	be the shift isomorphism of the exact functor $-\boxtimes M$ followed by
	$\upsilon^{\mathbb P}_M$, the map \eqref{eq:exterior-unit} for $Y=\mathbb P$, and put
	\begin{align*}
		\mathrm{kt}^Z_M&=p_{Z,+}(\mathrm{ep}^Z_M)\,\kappa_a(L,M):
		\mathrm{dR}\boxtimes M\longrightarrow p_{Z,+}p_Z^!M,\\
		\mathrm{ct}^Z_M&=\upsilon_M\,(\mathrm{tr}\boxtimes1_M)\,(\mathrm{kt}^Z_M)^{-1}:
		p_{Z,+}p_Z^!M\longrightarrow M,
	\end{align*}
	where $\upsilon_M:K\boxtimes M\to M$ is \eqref{eq:exterior-unit} for
	$Y=\operatorname{pt}$.  For $M\in C(Z)$, $\mathrm{kt}^Z_M$ is an
	isomorphism by Lemma~\ref{lem:exterior-toolkit}(iii), and $\mathrm{ep}^Z$,
	$\mathrm{kt}^Z$ and $\mathrm{ct}^Z$ are natural in $M$.
	
	The trace constructed above allows us to study the
	morphisms associated with sections of a trivial
	projective bundle. We begin with the constant section
	through $o$, for which the normalization of the trace
	is already known, and use local projective
	transformations to pass to an arbitrary section.
	
	\begin{lemma}[Sections of trivial projective bundles]
		\label{lem:projective-sections}
		Let $Z$ be a smooth space and
		$r:\widetilde Z\to Z$ a morphism admitting an
		isomorphism
		$\theta:\mathbb P\times Z\to\widetilde Z$
		such that $r\theta=p_Z$.
		Let $s$ be a section of $r$, a closed immersion,
		and let $P\in C(Z)$.
	
		\begin{enumerate}
			\item[(i)] If $P$ is concentrated in degree $k$,
			then $H^k(\mathrm{ct}^Z_P)$ is an isomorphism.
			Moreover, for every morphism
			$\phi:s_+P\to r^!P$ such that $s^!(\phi)$
			is invertible, the map
			\[
				H^k\bigl(r_+(\phi)\,u_{r,s}(P)^{-1}\bigr)
			\]
			is an isomorphism.
	
			\item[(ii)] Let $r=p_Z$ and $\theta=1$,
			and suppose that the morphisms
			$\mathrm{sm}_M:s_+M\to p_Z^!M$
			are natural in $M\in C(Z)$, with
			$s^!(\mathrm{sm}_M)$ invertible.
			Then the morphism
			\begin{equation}\label{eq:section-composite}
				\mathrm{sl}_M=
				\mathrm{ct}^Z_M\,
				p_{Z,+}(\mathrm{sm}_M)\,
				u_{p_Z,s}(M)^{-1}:
				M\longrightarrow M
			\end{equation}
			is an isomorphism for every $M\in C(Z)$.
		\end{enumerate}
	\end{lemma}
	
	\begin{proof}
		We first compute the trace on the constant section
		through $o$. To pass to an arbitrary section we shall
		work over an admissible covering of $Z$ on which a
		projective transformation takes it to the constant one.
		In degree $k$ it will suffice to transport the arrow
		coming from the section. We then deduce (ii) by applying (i) to
		the cohomology modules of $M$, placed in their respective degrees.
	
		Write $p=p_Z$ whenever the base $Z$ is fixed.
		By Lemma~\ref{lem:projective-space-test}(i),
		the shift and unit isomorphisms for the
		exterior product give
		\[
			\mathrm{dR}\boxtimes P
			\simeq
			\bigoplus_{j=0}^d(K[2j])\boxtimes P
			\simeq
			\bigoplus_{j=0}^dP[2j],
		\]
		under which the morphism
		$\upsilon_P(\mathrm{tr}\boxtimes1_P)$
		identifies with the projection onto the
		summand indexed by $j=0$.
		If $P$ is concentrated in degree $k$, then
		\[
			H^k(P[2j])=H^{k+2j}(P)=0
			\qquad(j>0).
		\]
		Thus, in degree $k$, this projection is
		an isomorphism. Since $\mathrm{kt}^Z_P$
		is invertible, the definition of
		$\mathrm{ct}^Z_P$ gives the first assertion
		of (i).
	
		Let us now consider the constant section
		$s_0=o\times1_Z$ of $p$. The morphism
		$\gamma:o_+K\to L$ of
		Lemma~\ref{lem:projective-space-test}(ii)
		induces a morphism
		\[
			\begin{tikzcd}[column sep=large]
				s_{0,+}P
				\arrow[r,"s_{0,+}(\upsilon_P^{-1})"]
				&s_{0,+}(K\boxtimes P)
				\arrow[d,"{K_{o,1_Z}(K_{\rm pt},P)^{-1}}"]\\
				p^!P
				&(o_+K)\boxtimes P
				\arrow[d,"\gamma\boxtimes1_P"]\\
				&L\boxtimes P
				\arrow[ul,"\mathrm{ep}^Z_P"']
			\end{tikzcd}
		\]
		which we denote by $\mathrm{sm}^0_P$.
		Here the exterior direct-image comparison
		$K_{o,1_Z}=\kappa_o$ is invertible on bounded
		$\mathcal C$-complexes by
		Lemma~\ref{lem:closed-exchange-pasting}(v)
		and Lemma~\ref{lem:exterior-toolkit}(iii).
	
		To examine the extraordinary inverse image
		of this morphism along $s_0$, we use the
		natural identification
		\[
			s_0^!(A\boxtimes P)
			\simeq o^!A\boxtimes1_Z^!P
			\simeq o^!A\boxtimes P
		\]
		of \cite[Proposition~3.11]{BodeHolonomic},
		valid for arbitrary complexes $A$ on
		$\mathbb P$ and $P$ on $Z$.
		Under this identification,
		$s_0^!(\gamma\boxtimes1_P)$ corresponds to
		$o^!\gamma\boxtimes1_P$, which is invertible
		by Lemma~\ref{lem:projective-space-test}(ii).
		The remaining morphisms in the construction
		of $\mathrm{sm}^0_P$ are isomorphisms.
		Consequently, $s_0^!(\mathrm{sm}^0_P)$
		is invertible.
	
		We next compute the direct image of
		$\mathrm{sm}^0_P$ followed by the trace.
		Since $ao=1_{\operatorname{pt}}$ and
		$ps_0=1_Z$, the exterior composition identity
		\eqref{eq:exterior-direct-composition},
		applied to $(o,a,1_Z,1_Z)$, gives
		\begin{equation}\label{eq:constant-section-composition}
			\begin{aligned}
				u_{a,o}(K)\boxtimes1_P
				={}&
				u_{p,s_0}(K\boxtimes P)\\
				&\quad
				p_+\bigl(K_{o,1_Z}(K_{\rm pt},P)\bigr)
				\kappa_a(o_+K,P).
			\end{aligned}
		\end{equation}
		We have used here the unit compatibility
		of the exterior direct-image comparisons
		established in
		Lemma~\ref{lem:exterior-direct-images}.
	
		Substituting the definitions of
		$\mathrm{ct}^Z_P$ and $\mathrm{sm}^0_P$,
		and using naturality of $\kappa_a$ at
		$\gamma$, we obtain
		\begin{align*}
			&\mathrm{ct}^Z_P\,
			p_+(\mathrm{sm}^0_P)\,
			u_{p,s_0}(P)^{-1}\\
			&\quad=
			\upsilon_P(\mathrm{tr}\boxtimes1_P)
			(a_+(\gamma)\boxtimes1_P)\,
			\kappa_a(o_+K,P)^{-1}\\
			&\qquad\quad
			p_+\bigl(K_{o,1_Z}(K_{\rm pt},P)\bigr)^{-1}
			p_+s_{0,+}(\upsilon_P^{-1})\,
			u_{p,s_0}(P)^{-1}.
		\end{align*}
		The identity
		\eqref{eq:constant-section-composition}
		and naturality of $u_{p,s_0}$ at
		$\upsilon_P^{-1}$ identify the last
		four factors with
		\[
			(u_{a,o}(K)^{-1}\boxtimes1_P)
			\upsilon_P^{-1}.
		\]
		Hence, by the normalization
		\eqref{eq:projective-test},
		\begin{align*}
			&\mathrm{ct}^Z_P\,
			p_+(\mathrm{sm}^0_P)\,
			u_{p,s_0}(P)^{-1}\\
			&\quad=
			\upsilon_P
			\Bigl(
			\bigl(\mathrm{tr}\,a_+(\gamma)\,
			u_{a,o}(K)^{-1}\bigr)\boxtimes1_P
			\Bigr)
			\upsilon_P^{-1}\\
			&\quad=1_P.
		\end{align*}
	
		Suppose now that $\phi:s_{0,+}P\to p^!P$
		is a morphism with $s_0^!(\phi)$ invertible.
		Lemma~\ref{lem:closed-image-maps} identifies
		$\phi$ with
		$\mathrm{sm}^0_P\,s_{0,+}(v)$
		for an automorphism $v$ of $P$.
		By naturality of $u_{p,s_0}$, the preceding
		calculation gives
		\begin{equation}\label{eq:constant-section-result}
			\begin{aligned}
				\mathrm{ct}^Z_P\,
				p_+(\phi)\,u_{p,s_0}(P)^{-1}
				&=
				\mathrm{ct}^Z_P\,
				p_+(\mathrm{sm}^0_P)\,
				u_{p,s_0}(P)^{-1}v\\
				&=v.
			\end{aligned}
		\end{equation}
		Notice that this identity holds for every
		$P\in C(Z)$, without any assumption on
		its cohomological concentration.
	
		In order to pass from the constant section
		to an arbitrary one, we first describe
		the behaviour of the section morphism
		under an isomorphism of projective bundles.
		Let $r$, $\theta$ and $s$ be as in the
		statement, and put $s'=\theta^{-1}s$.
		By Lemma~\ref{lem:iso-operations}(i)
		and the composition isomorphism for
		extraordinary inverse images, we have
		\[
			\mathrm{tz}_P:
			(\theta^{-1})_+r^!P
			\xrightarrow{\sim}\theta^!r^!P
			\xrightarrow{\sim}(r\theta)^!P
			=p^!P.
		\]
		For a morphism $\phi:s_+P\to r^!P$,
		consider its transport
		\[
			\phi'=
			\mathrm{tz}_P\,
			(\theta^{-1})_+(\phi)\,
			u_{\theta^{-1},s}(P)^{-1}:
			s'_+P\longrightarrow p^!P.
		\]
		The natural isomorphisms
		\[
			s'^!(\theta^{-1})_+
			\simeq s'^!\theta^!
			\simeq(\theta s')^!
			=s^!
		\]
		identify $s'^!(\phi')$ with $s^!(\phi)$
		up to isomorphisms of its source and target.
		In particular, invertibility is preserved
		by this transport.
	
		Applying \eqref{eq:direct-image-associativity}
		to $(s,\theta^{-1},p)$ gives
		\[
			u_{p,s'}\,p_+(u_{\theta^{-1},s})
			=
			u_{r,s}\,u_{p,\theta^{-1}}(s_+).
		\]
		Combining this identity with naturality
		of $u_{p,\theta^{-1}}$ at $\phi$, we obtain
		\begin{equation}\label{eq:section-transport}
			\begin{aligned}
				p_+(\phi')\,u_{p,s'}(P)^{-1}
				={}&
				\bigl(
				p_+(\mathrm{tz}_P)\,
				u_{p,\theta^{-1}}(r^!P)^{-1}
				\bigr)\\
				&\quad
				r_+(\phi)\,u_{r,s}(P)^{-1}.
			\end{aligned}
		\end{equation}
		Since the first factor on the right
		is an isomorphism, it suffices to prove
		the remaining assertion of (i) for $r=p$
		and $\theta=1$.
	
		Write $s=(\bar s,1_Z)$, where
		$\bar s:Z\to\mathbb P$.
		We will construct, locally over $Z$,
		an automorphism of $\mathbb P\times Z$
		carrying $s$ to the constant section.
		For $0\leq m\leq d$, consider the standard
		affinoid domains
		\[
			U_m=
			\{|x_m|\geq|x_i|
			\text{ for all }i\}\subseteq\mathbb P.
		\]
		Their inverse images
		$Z_m=\bar s^{-1}(U_m)$ form an admissible
		covering of $Z$.
		On $Z_m$, the section is described by
		the functions
		\[
			w_i=\bar s^*(x_i/x_m)
			\in\mathcal O(Z_m),
			\qquad w_m=1.
		\]
		Let $\mathsf P_m$ be the permutation
		matrix interchanging the coordinates
		$0$ and $m$, and write
		\[
			\mathsf P_m(w_0,\ldots,w_d)^{\mathsf t}
			=(1,z_1,\ldots,z_d)^{\mathsf t},
			\qquad
			z=(z_1,\ldots,z_d)^{\mathsf t}.
		\]
		The matrix
		\[
			\mathsf N_m=
			\begin{pmatrix}
				1&0\\
				-z&I_d
			\end{pmatrix}
			\in\operatorname{GL}_{d+1}(\mathcal O(Z_m))
		\]
		satisfies
		\[
			\mathsf N_m\mathsf P_m
			(w_0,\ldots,w_d)^{\mathsf t}
			=(1,0,\ldots,0)^{\mathsf t}.
		\]
		Thus the action of $\mathsf N_m\mathsf P_m$
		on homogeneous coordinates defines an
		automorphism $g_m$ of $\mathbb P\times Z_m$
		such that
		\[
			p_mg_m=p_m,
			\qquad
			g_ms_m=o\times1_{Z_m},
		\]
		where $p_m=p_{Z_m}$ and $s_m=s|_{Z_m}$.
	
		Put
		\[
			\psi_P=p_+(\phi)\,u_{p,s}(P)^{-1}:
			P\longrightarrow p_+p^!P.
		\]
		To apply the constant-section calculation
		over $Z_m$, we first identify the
		restriction of $\psi_P$ with the
		corresponding morphism for $p_m$ and $s_m$.
	
		For a morphism $f:Y\to W$ and an admissible
		open $V\subseteq W$, write $U=f^{-1}(V)$
		and denote by $f_V:U\to V$ the restriction
		of $f$. The inverse-image sheaves and
		transfer bimodules restrict to those
		associated with $f_V$.
		Using the compatibility with restriction
		of the derived relative tensor products
		in Lemma~\ref{lem:relative-tensor-associativity},
		together with the direct-image formula of
		\cite[Lemma~7.6]{BodeSixOps} and the fact that
		restriction to admissible opens preserves
		K-injective complexes, we obtain
		\[
			(f^!M)|_U\simeq f_V^!(M|_V),
			\qquad
			(f_+N)|_V\simeq f_{V,+}(N|_U).
		\]
		These identifications are compatible with
		the direct-image compositors. Indeed,
		restriction commutes with the sheaf
		counits defining the projection morphisms
		and with the transfer contractions of
		Lemma~\ref{lem:transfer-composition}.
	
		Denote by $\rho_m$ and $\widetilde\rho_m$
		restriction to $Z_m$ and $\mathbb P\times Z_m$,
		respectively, and put
		$P_m=\rho_mP$ and $\phi_m=\widetilde\rho_m\phi$.
		The preceding compatibilities give
		the commutative diagram
		\[
			\begin{tikzcd}[column sep=6em]
				\rho_mP
				\arrow[r,"\rho_m(u_{p,s}(P)^{-1})"]
				\arrow[d,equal]
				&\rho_m p_+s_+P
				\arrow[r,"\rho_m p_+(\phi)"]
				\arrow[d,"\sim"]
				&\rho_m p_+p^!P
				\arrow[d,"\sim"]\\
				P_m
				\arrow[r,"u_{p_m,s_m}(P_m)^{-1}"']
				&p_{m,+}s_{m,+}P_m
				\arrow[r,"p_{m,+}(\phi_m)"']
				&p_{m,+}p_m^!P_m.
			\end{tikzcd}
		\]
		In particular,
		\[
			\rho_m(\psi_P)
			=
			p_{m,+}(\phi_m)\,
			u_{p_m,s_m}(P_m)^{-1},
		\]
		and $s_m^!(\phi_m)$ is invertible.
	
		It remains to compute $H^k(\rho_m\psi_P)$.
		We use the trace for $p_m$ and apply
		\eqref{eq:section-transport} over $Z_m$
		with $r=p_m$ and $\theta=g_m^{-1}$.
		The transported section is
		$g_ms_m=o\times1_{Z_m}$.
		By \eqref{eq:constant-section-result},
		there is an automorphism $v_m$ of $P_m$
		such that
		\[
			\mathrm{ct}^{Z_m}_{P_m}\,
			A_m\,\rho_m(\psi_P)=v_m,
		\]
		where
		\[
			A_m=
			p_{m,+}(\mathrm{tz}_{P_m})\,
			u_{p_m,g_m}(p_m^!P_m)^{-1}
		\]
		is the isomorphism occurring in
		\eqref{eq:section-transport}.
		Since $P_m$ is concentrated in degree $k$,
		the computation of the trace at the
		beginning of the proof gives
		\[
			\rho_m H^k(\psi_P)
			=
			H^k(A_m)^{-1}\,
			H^k(\mathrm{ct}^{Z_m}_{P_m})^{-1}\,
			H^k(v_m).
		\]
		Thus $H^k(\psi_P)$ restricts to an
		isomorphism on each member of an
		admissible covering of $Z$.
		Its kernel and cokernel therefore vanish,
		so $H^k(\psi_P)$ is an isomorphism.
		Together with \eqref{eq:section-transport},
		this proves (i).
	
		\emph{(ii).}
		Suppose first that $M$ is concentrated
		in degree $k$. By (i), both factors
		of the composite
		\[
			H^k(\mathrm{sl}_M)
			=
			H^k(\mathrm{ct}^Z_M)\,
			H^k\bigl(
			p_+(\mathrm{sm}_M)\,
			u_{p,s}(M)^{-1}
			\bigr)
		\]
		are isomorphisms. Since $M$ has no
		cohomology in the remaining degrees,
		$\mathrm{sl}_M$ is invertible.
	
		For an arbitrary $M\in C(Z)$, fix
		$k\in\mathbb Z$ and consider the
		truncation morphisms
		\[
			M
			\xleftarrow{\ \mathrm{ti}_k\ }
			\tau^{\leq k}M
			\xrightarrow{\ \mathrm{th}_k\ }
			H^k(M)[-k].
		\]
		All three objects belong to $C(Z)$
		by the stability of $\mathcal C$-complexes
		under truncations
		\cite[Theorem~8.9(iii)]{BodeSixOps}.
		Moreover, both morphisms induce
		isomorphisms on $H^k$.
	
		Since $\mathrm{sm}$, $\mathrm{ct}^Z$
		and the direct-image compositors are
		natural, $\mathrm{sl}$ is a natural
		endomorphism of the identity functor
		on $C(Z)$. We therefore obtain the
		commutative diagram
		\[
			\begin{tikzcd}[column sep=large]
				H^k(M)
				\arrow[d,"H^k(\mathrm{sl}_M)"']
				&H^k(\tau^{\leq k}M)
				\arrow[l,"H^k(\mathrm{ti}_k)"',"\sim"]
				\arrow[r,"H^k(\mathrm{th}_k)","\sim"']
				\arrow[d,"H^k(\mathrm{sl}_{\tau^{\leq k}M})"]
				&H^k(H^k(M)[-k])
				\arrow[d,"H^k(\mathrm{sl}_{H^k(M)[-k]})"]\\
				H^k(M)
				&H^k(\tau^{\leq k}M)
				\arrow[l,"H^k(\mathrm{ti}_k)","\sim"']
				\arrow[r,"H^k(\mathrm{th}_k)"',"\sim"]
				&H^k(H^k(M)[-k]).
			\end{tikzcd}
		\]
		The right vertical arrow is invertible
		by the case of a complex concentrated
		in one degree. Since the horizontal
		arrows are isomorphisms, so are the
		other two vertical arrows.
		This holds for every $k$, and hence
		$\mathrm{sl}_M$ is an isomorphism.
	\end{proof}
	
	The preceding section calculation allows us to construct
	an adjunction for the projection of a projective space.
	We will obtain its unit from the diagonal and compare
	the resulting adjunction with the one provided by
	duality. This will also give a duality isomorphism
	for a projective morphism presented as the composite
	of a closed immersion and a projection.
	
	\begin{theorem}[Bounded projective duality]
		\label{thm:bounded-projective-duality}
		Let $Y$ be a smooth space,
		$\mathbb P_Y=\mathbb P\times Y$, and
		$q=p_Y:\mathbb P_Y\to Y$.
		\begin{enumerate}
			\item[(i)] There is a bijection
			\[
				\operatorname{Hom}(q_+M,N)
				\xrightarrow{\sim}
				\operatorname{Hom}(M,q^!N),
			\]
			natural in $M\in C(\mathbb P_Y)$ and
			$N\in C(Y)$.
	
			\item[(ii)] There is an isomorphism
			$\mathrm{fs}^q_M:q_+M\to q_!M$,
			natural in $M\in C(\mathbb P_Y)$, where
			$q_!=\mathbb D_Yq_+\mathbb D_{\mathbb P_Y}$.
			The map
			\[
				\mathrm{pd}^q_M=
				\mathbb D_Y(q_+\mathrm{bd}_M)\,
				\mathrm{fs}^q_{\mathbb D_{\mathbb P_Y}M}:
				q_+\mathbb D_{\mathbb P_Y}M
				\longrightarrow\mathbb D_Yq_+M
			\]
			is an isomorphism, natural in
			$M\in C(\mathbb P_Y)$.
	
			\item[(iii)] Let $f:Z\to Y$ be a morphism
			of smooth spaces admitting a factorization
			$f=qi$, where $i:Z\hookrightarrow\mathbb P_Y$
			is a closed immersion. Write
			$\mathrm{pd}^i_M$ for the map $\mathrm{pd}_M$
			of Lemma~\ref{lem:closed-immersion-duality}(iii)
			associated with $i$. Then the map
			\[
				\mathrm{pd}^f_M=
				\mathbb D_Y(u_{q,i}(M))^{-1}\,
				\mathrm{pd}^q_{i_+M}\,
				q_+(\mathrm{pd}^i_M)\,
				u_{q,i}(\mathbb D_ZM)^{-1}:
				f_+\mathbb D_ZM
				\longrightarrow\mathbb D_Yf_+M
			\]
			is an isomorphism, natural in $M\in C(Z)$,
			for each fixed factorization $f=qi$.
		\end{enumerate}
	\end{theorem}
	
	\begin{proof}
		Put $F=q_+$ and $G=q^!$. By
		Lemma~\ref{lem:bounded-duality}(ii), the functor
		$F$ takes $C(\mathbb P_Y)$ to $C(Y)$, whereas
		\cite[Theorem~2.6(ii)]{BodeHolonomic} and
		Lemma~\ref{lem:bounded-diagrams}(i) show that
		$G$ takes $C(Y)$ to $C(\mathbb P_Y)$.
		We begin by constructing natural transformations
		between the identity functors and the two
		composites $GF$ and $FG$.
	
		Consider the space
		$\widetilde Y=\mathbb P'\times\mathbb P''\times Y$,
		where $\mathbb P'=\mathbb P''=\mathbb P$, together
		with the projections
		\[
			p(b_1,b_2,y)=(b_2,y),
			\qquad
			t(b_1,b_2,y)=(b_1,y).
		\]
		The diagonal
		\[
			\delta_{\mathbb P}:\mathbb P_Y
			\hookrightarrow\widetilde Y,\qquad
			(b,y)\longmapsto(b,b,y)
		\]
		is a closed immersion and a section of both
		projections. We have the
		commutative diagram
		\[
			\begin{tikzcd}
				&\mathbb P_Y
				\arrow[d,hook,"\delta_{\mathbb P}"]&\\
				&\widetilde Y
				\arrow[dl,"p"']
				\arrow[dr,"t"]&\\
				\mathbb P_Y\arrow[dr,"q"']&&
				\mathbb P_Y\arrow[dl,"q"]\\
				&Y&
			\end{tikzcd}
		\]
		in which $p=p_{\mathbb P_Y}$ upon identifying
		$\mathbb P_Y$ with $\mathbb P''\times Y$,
		and $t=1_{\mathbb P'}\times q$ upon identifying
		it with $\mathbb P'\times Y$.
	
		For $M\in C(\mathbb P_Y)$, let
		\[
			\mathrm{ri}_M:
			\delta_{\mathbb P}^!p^!M
			\xrightarrow{\sim}M
		\]
		be the composition isomorphism associated with
		$p\delta_{\mathbb P}=1_{\mathbb P_Y}$.
		Since $p$ is smooth of relative dimension $d$,
		$p^!M$ belongs to $C(\widetilde Y)$ by the same argument
		as for $q$, and $\mathrm{ri}_M$ identifies
		$\delta_{\mathbb P}^!p^!M$ with an object of $C(\mathbb P_Y)$.
		Thus Lemma~\ref{lem:closed-image-maps} gives a unique morphism
		\[
			\mathrm{sm}_M:
			\delta_{\mathbb P,+}M\longrightarrow p^!M,
			\qquad
			\mathrm{cs}_{M,p^!M}(\mathrm{sm}_M)
			=\mathrm{ri}_M^{-1}.
		\]
		For $\varphi:M\to M'$, naturality of $\mathrm{cs}$ and
		$\mathrm{ri}$ gives
		\begin{align*}
		 \mathrm{cs}_{M,p^!M'}(\mathrm{sm}_{M'}\delta_{\mathbb P,+}\varphi)
		 &=\mathrm{ri}_{M'}^{-1}\varphi
		 =\delta_{\mathbb P}^!(p^!\varphi)\,\mathrm{ri}_M^{-1}\\
		 &=\mathrm{cs}_{M,p^!M'}(p^!\varphi\,\mathrm{sm}_M).
		\end{align*}
		Hence $\mathrm{sm}$ is natural. Moreover,
		\eqref{eq:closed-image-formula} identifies
		its extraordinary inverse image along the
		diagonal with the isomorphism
		\[
			\delta_{\mathbb P}^!(\mathrm{sm}_M)
			=
			\mathrm{ri}_M^{-1}(\eta^{\rm K}_M)^{-1}.
		\]
	
		Let us now pass from $p^!M$ to $GFM$ along $t$. For $E\in C(\operatorname{pt})$
		put
		\[
		 B_M=K_{1_{\mathbb P},q}(L,M),\qquad
		 J_M(E)=K_{1_{\operatorname{pt}},q}(E,M).
		\]
		Since $\dim Y-\dim\mathbb P_Y=-d$, the two comparisons are
		$(-1)^{d^2}\kappa'_q(L,M)$ and $\kappa'_q(E,M)$, respectively,
		by Lemma~\ref{lem:closed-exchange-pasting}(v). Both are
		isomorphisms, since $q$ is projective and the complexes
		are bounded $\mathcal C$-complexes. Using the exterior
		description of $p^!$ and $q^!$ we obtain
		\[
		\begin{aligned}
		 \mathrm{cm}_M\colon t_+p^!M
		 &\xrightarrow{\ t_+((\mathrm{ep}^{\mathbb P_Y}_M)^{-1})\ }
		 t_+(L\boxtimes M)
		 \xrightarrow{\ B_M^{-1}\ } L\boxtimes FM
		 \xrightarrow{\ \mathrm{ep}^Y_{FM}\ }GFM .
		\end{aligned}
		\]
		Since $t\delta_{\mathbb P}=1_{\mathbb P_Y}$,
		the morphism $\mathrm{sm}_M$ induces
		\[
			\mathrm{qu}_M=
			\mathrm{cm}_M\,t_+(\mathrm{sm}_M)\,
			u_{t,\delta_{\mathbb P}}(M)^{-1}:
			M\longrightarrow GFM.
		\]
		In the other direction, we use the trace
		constructed in the preceding lemmas,
		\[
			\mathrm{qc}_N=\mathrm{ct}^Y_N:
			FGN\longrightarrow N.
		\]
		The two natural transformations give endomorphisms
		\[
		 \mathrm{tf}_M=\mathrm{qc}_{FM}F(\mathrm{qu}_M),\qquad
		 \mathrm{tg}_N=G(\mathrm{qc}_N)\mathrm{qu}_{GN}
		\]
		of $FM$ and $GN$, respectively. We will show that both
		are invertible and use their inverses to determine the
		counit corresponding to $\mathrm{qu}$.

		\emph{The first composite.} The construction of $\mathrm{qu}_M$
		uses $t$, whereas $\mathrm{sm}_M$ takes values in $p^!M$.
		After applying $F$ we can pass from one projection to the
		other by means of the equality $qt=qp$.
		Write $a:\mathbb P\to\operatorname{pt}$ for
		the structure morphism. The two factorizations
		\[
		 a\times q=(a\times1_Y)(1_{\mathbb P}\times q)
		 =(1_{\operatorname{pt}}\times q)(a\times1_{\mathbb P_Y})
		\]
		give, by \eqref{eq:exterior-direct-composition},
		\begin{equation}\label{eq:two-factorizations}
		\begin{aligned}
		 K_{a,q}(L,M)
		 &=u_{q,t}(L\boxtimes M)\,F(B_M)\,\kappa_a(L,FM)\\
		 &=u_{q,p}(L\boxtimes M)\,F(\kappa_a(L,M))\,J_M(\mathrm{dR}).
		\end{aligned}
		\end{equation}
		These are the instances $(f_1,g_1,f_2,g_2)=(1_{\mathbb P},a,q,1_Y)$ and
		$(a,1_{\operatorname{pt}},1_{\mathbb P_Y},q)$ of that identity. We identify
		$\operatorname{id}_+$ with the identity functor as in the proof of
		Lemma~\ref{lem:closed-exchange-pasting}, so that the composition
		morphisms with an identity map are identities.
		Put $\mathrm{wc}=u_{q,p}^{-1}u_{q,t}:Ft_+\xrightarrow{\sim}Fp_+$.
		The projections $p,t$ satisfy (M1) of Lemma~\ref{lem:managable},
		and $L\boxtimes M$ is a bounded $\mathcal C$-complex by
		Lemma~\ref{lem:closed-exchange-pasting}(v). As $a$ is projective,
		both comparisons $\kappa_a$ are invertible. Thus
		\eqref{eq:two-factorizations} gives
		\[
		 \kappa_a(L,FM)^{-1}F(B_M^{-1})
		 =J_M(\mathrm{dR})^{-1}F(\kappa_a(L,M)^{-1})
		 \,\mathrm{wc}(L\boxtimes M).
		\]
		Let us compose on the right with
		$Ft_+((\mathrm{ep}^{\mathbb P_Y}_M)^{-1})$.
		By naturality of $\mathrm{wc}$ and the definition of
		$\mathrm{kt}$ we obtain
		\[
		 (\mathrm{kt}^Y_{FM})^{-1}F(\mathrm{cm}_M)
		 =J_M(\mathrm{dR})^{-1}
		 F((\mathrm{kt}^{\mathbb P_Y}_M)^{-1})\,\mathrm{wc}(p^!M).
		\]
		Now $\mathrm{tr}:\mathrm{dR}\to K_{\rm pt}$ is a morphism
		in $C(\operatorname{pt})$ by Lemma~\ref{lem:projective-space-test}.
		Naturality in the first variable gives
		\[
		 (\mathrm{tr}\boxtimes1_{FM})J_M(\mathrm{dR})^{-1}
		 =J_M(K_{\rm pt})^{-1}F(\mathrm{tr}\boxtimes1_M).
		\]
		Composing with the unit isomorphism $\upsilon_{FM}$ we find
		\begin{align*}
		 \mathrm{qc}_{FM}F(\mathrm{cm}_M)
		 &=\upsilon_{FM}J_M(K_{\rm pt})^{-1}
		 F\bigl((\mathrm{tr}\boxtimes1_M)
		 (\mathrm{kt}^{\mathbb P_Y}_M)^{-1}\bigr)\,\mathrm{wc}(p^!M)\\
		 &=\mathrm{ca}_M\,F(\mathrm{ct}^{\mathbb P_Y}_M)\,\mathrm{wc}(p^!M),
		\end{align*}
		where $\mathrm{ca}_M=\upsilon_{FM}J_M(K_{\rm pt})^{-1}
		F(\upsilon_M^{-1})$ is an automorphism of $FM$.

		It remains to transport the morphism from
		the diagonal through $\mathrm{wc}$.
		Applying \eqref{eq:direct-image-associativity}
		to $(\delta_{\mathbb P},t,q)$ and
		$(\delta_{\mathbb P},p,q)$, and using
		$t\delta_{\mathbb P}=p\delta_{\mathbb P}
		=1_{\mathbb P_Y}$, we obtain
		\begin{align*}
			F(u_{t,\delta_{\mathbb P}})
			&=
			u_{qt,\delta_{\mathbb P}}\,
			u_{q,t}(\delta_{\mathbb P,+}),\\
			F(u_{p,\delta_{\mathbb P}})
			&=
			u_{qt,\delta_{\mathbb P}}\,
			u_{q,p}(\delta_{\mathbb P,+}).
		\end{align*}
		Here we have used the unit compatibility
		$u_{q,1_{\mathbb P_Y}}=1$ and the equality
		$qt=qp$. Consequently,
		\[
			\mathrm{wc}(\delta_{\mathbb P,+}M)\,
			F(u_{t,\delta_{\mathbb P}}(M))^{-1}
			=
			F(u_{p,\delta_{\mathbb P}}(M))^{-1}.
		\]
		Combining this identity with naturality of
		$\mathrm{wc}$ at $\mathrm{sm}_M$ and the
		preceding trace calculation, we find
		\begin{equation}\label{eq:first-triangle-composite}
			\begin{aligned}
				\mathrm{qc}_{FM}F(\mathrm{qu}_M)
				&=
				\mathrm{ca}_M\,
				F\bigl(
				\mathrm{ct}^{\mathbb P_Y}_M\,
				p_+(\mathrm{sm}_M)\,
				u_{p,\delta_{\mathbb P}}(M)^{-1}
				\bigr)\\
				&=
				\mathrm{ca}_M\,F(\mathrm{sl}_M),
			\end{aligned}
		\end{equation}
		where $\mathrm{sl}_M$ is the section composite
		of \eqref{eq:section-composite} for
		$\delta_{\mathbb P}$ and $p=p_{\mathbb P_Y}$.
		By Lemma~\ref{lem:projective-sections}(ii),
		$\mathrm{sl}_M$ is an isomorphism. Hence
		\eqref{eq:first-triangle-composite} exhibits
		the first composite as an automorphism of $FM$.
	
		\emph{The second composite.} Suppose first that $N\in C(Y)$
		is concentrated in degree $k$. By
		Lemma~\ref{lem:bounded-diagrams}(i), $GN$ is
		concentrated in degree $k-d$, and
		$q^\dagger$ preserves the upper and lower
		cohomological bounds of bounded
		$\mathcal C$-complexes. As truncations of bounded
		$\mathcal C$-complexes are again such complexes
		\cite[Theorem~8.9(iii)]{BodeSixOps}, $q^\dagger$ is
		t-exact on them and hence
		commutes with cohomology, so that
		\[
			H^{k-d}(G(\mathrm{qc}_N))
			\simeq q^\dagger H^k(\mathrm{qc}_N).
		\]
		This is an isomorphism by
		Lemma~\ref{lem:projective-sections}(i).
	
		To examine $\mathrm{qu}_{GN}$ in the same
		degree, consider the composition isomorphism
		\[
			\mathrm{xq}_N:
			p^!GN\xrightarrow{\sim}(qp)^!N
			=(qt)^!N\xrightarrow{\sim}t^!GN.
		\]
		The interchange of the two projective factors
		gives an isomorphism
		\[
			\theta:\mathbb P\times\mathbb P_Y
			\longrightarrow\widetilde Y,\qquad
			(b,(b',y))\longmapsto(b',b,y),
		\]
		with $\mathbb P_Y$ identified with
		$\mathbb P'\times Y$, such that
		$t\theta=p_{\mathbb P_Y}$.
		Thus $t$ is a projective-space projection
		with section $\delta_{\mathbb P}$.
	
		The morphism
		\[
			\mathrm{xq}_N\,\mathrm{sm}_{GN}:
			\delta_{\mathbb P,+}GN\longrightarrow t^!GN
		\]
		becomes an isomorphism after applying
		$\delta_{\mathbb P}^!$, by the construction
		of $\mathrm{sm}$ and invertibility of
		$\mathrm{xq}_N$. Applying
		Lemma~\ref{lem:projective-sections}(i) to
		this morphism and to the projection $t$,
		we obtain an isomorphism
		\[
			H^{k-d}\bigl(
			t_+(\mathrm{xq}_N\,\mathrm{sm}_{GN})\,
			u_{t,\delta_{\mathbb P}}(GN)^{-1}
			\bigr).
		\]
		On the other hand,
		\[
			\mathrm{qu}_{GN}
			=
			\mathrm{cm}_{GN}\,
			t_+(\mathrm{xq}_N)^{-1}\,
			t_+(\mathrm{xq}_N\,\mathrm{sm}_{GN})\,
			u_{t,\delta_{\mathbb P}}(GN)^{-1}.
		\]
		Since $\mathrm{cm}_{GN}$ and
		$t_+(\mathrm{xq}_N)$ are isomorphisms,
		$H^{k-d}(\mathrm{qu}_{GN})$ is invertible.
		It follows that the endomorphism
		$G(\mathrm{qc}_N)\mathrm{qu}_{GN}$ of $GN$
		induces an isomorphism on its only nonzero
		cohomology module, and hence is itself an
		isomorphism.
	
		For an arbitrary $N\in C(Y)$ consider the truncation maps
		\[
		 N\xleftarrow{\ \mathrm{ti}_k\ }\tau^{\leq k}N
		 \xrightarrow{\ \mathrm{th}_k\ } H^k(N)[-k]
		\]
		in $C(Y)$, as in the proof of Lemma~\ref{lem:projective-sections}(ii).
		Since $H^{k-d}G\simeq q^\dagger H^k$, both maps become
		isomorphisms on applying $H^{k-d}G$. By naturality of
		$\mathrm{tg}$ these isomorphisms identify
		$H^{k-d}(\mathrm{tg}_N)$ with
		$H^{k-d}(\mathrm{tg}_{H^k(N)[-k]})$. The latter is invertible
		by the preceding calculation. Varying $k$ we conclude that
		$\mathrm{tg}_N$ is an automorphism of $GN$.

		\emph{(i).} For $h:FM\to N$ and $h':M\to GN$ put
		\[
		 \alpha^+(h)=G(h)\,\mathrm{qu}_M,\qquad
		 \alpha^-(h')=\mathrm{qc}_N\,F(h').
		\]
		By naturality of $\mathrm{qc}$ and $\mathrm{qu}$, respectively,
		\begin{align*}
		 \alpha^-\alpha^+(h)
		 &=\mathrm{qc}_N\,FG(h)\,F(\mathrm{qu}_M)=h\,\mathrm{tf}_M,\\
		 \alpha^+\alpha^-(h')
		 &=G(\mathrm{qc}_N)\,GF(h')\,\mathrm{qu}_M=\mathrm{tg}_N\,h'.
		\end{align*}
		The first equality gives a left inverse of $\alpha^+$ and the
		second a right inverse. Hence $\alpha^+$ is a natural bijection
		and
		\[
		 (\alpha^+)^{-1}(h')
		 =\alpha^-(h')\,\mathrm{tf}_M^{-1}
		 =\alpha^-(\mathrm{tg}_N^{-1}h').
		\]
		The unit is $\alpha^+(1_{FM})=\mathrm{qu}_M$. Taking $M=GN$
		and $h'=1_{GN}$ in the two expressions for the inverse gives
		the counit
		\[
		 \epsilon_N=\mathrm{qc}_N\,\mathrm{tf}_{GN}^{-1}
		 =\mathrm{qc}_N\,F(\mathrm{tg}_N^{-1}).
		\]
		Using the first expression and naturality of $\mathrm{tf}$ at
		$\mathrm{qu}_M$, then the second and naturality of $\mathrm{qu}$
		at $\mathrm{tg}_N^{-1}$, we obtain
		\begin{align*}
		 \epsilon_{FM}F(\mathrm{qu}_M)
		 &=\mathrm{qc}_{FM}F(\mathrm{qu}_M)\,\mathrm{tf}_M^{-1}
		 =1_{FM},\\
		 G(\epsilon_N)\mathrm{qu}_{GN}
		 &=G(\mathrm{qc}_N)\mathrm{qu}_{GN}\,\mathrm{tg}_N^{-1}
		 =1_{GN}.
		\end{align*}

		\emph{(ii).}
		Let us compare the adjunction just constructed
		with the one obtained from duality. The projection $q$ is
		separated and projective. For a D-regular affinoid
		$V$ of the covering in Lemma~\ref{lem:managable}(i), we have
		$q^{-1}V=\mathbb P^d\times V$. This space is quasi-compact
		and has finitely many connected components. For the projection
		$\pi_V:q^{-1}V\times V\to V$ the same lemma, in case (M1), gives
		\[
		 \mathbf R^j\pi_{V,*}\mathcal F=0
		 \qquad(j>d+2\dim V)
		\]
		for every $\mathcal V$-valued sheaf $\mathcal F$ on its source.
		These are the two covering conditions of
		\cite[Theorem~6.27]{BodeAuslander}.
		Moreover, Lemma~\ref{lem:bounded-duality}(i),(ii)
		gives $q_!M\in C(Y)$ for $M\in C(\mathbb P_Y)$,
		and we have already seen that
		$q^!N\in C(\mathbb P_Y)$ for $N\in C(Y)$.
	
		Applying $\mathbf R\Gamma(Y,-)$ to the first isomorphism
		of \cite[Theorem~6.27]{BodeAuslander} and taking morphisms
		from $K$, as in Lemma~\ref{lem:closed-immersion-duality}(i),
		we obtain a natural bijection
		\[
		 \alpha^{\rm A}_{M,N}:
		 \operatorname{Hom}(q_!M,N)\xrightarrow{\sim}
		 \operatorname{Hom}(M,q^!N).
		\]
		Let $\rho_M=(\alpha^{\rm A}_{M,FM})^{-1}(\mathrm{qu}_M)$.
		For every $h:FM\to N$ naturality in $N$ gives
		\[
		 \alpha^{\rm A}_{M,N}(h\,\rho_M)
		 =G(h)\,\mathrm{qu}_M=\alpha^+_{M,N}(h).
		\]
		Thus precomposition with $\rho_M:q_!M\to q_+M$ is bijective
		for every $N\in C(Y)$. By Yoneda, $\rho_M$ is an isomorphism,
		natural in $M$ by the naturality of the two bijections.
		Put $\mathrm{fs}^q_M=\rho_M^{-1}$.

		We may now apply $\mathrm{fs}^q$ to
		$\mathbb D_{\mathbb P_Y}M$, which belongs
		to $C(\mathbb P_Y)$ by
		Lemma~\ref{lem:bounded-duality}(i).
		Recalling the definition of $q_!$, we obtain
		the composite
		\[
			\begin{tikzcd}[column sep=large]
				q_+\mathbb D_{\mathbb P_Y}M
				\arrow[r,"\mathrm{fs}^q_{\mathbb D_{\mathbb P_Y}M}"]
				&
				\mathbb D_Yq_+
				\mathbb D_{\mathbb P_Y}
				\mathbb D_{\mathbb P_Y}M
				\arrow[d,"\mathbb D_Y(q_+\mathrm{bd}_M)"]\\
				&\mathbb D_Yq_+M.
			\end{tikzcd}
		\]
		Biduality is invertible on $C(\mathbb P_Y)$
		by the same lemma, so both arrows are
		natural isomorphisms. Their composite is
		precisely $\mathrm{pd}^q_M$.
	
		\emph{(iii).}
		Finally, fix a factorization $f=qi$ as in
		the statement. Since $i$ is a closed immersion,
		it satisfies (M1) of Lemma~\ref{lem:managable}.
		By part (ii) of that lemma the composition morphism $u_{q,i}$
		is invertible at $M$ and at $\mathbb D_ZM$, both of which
		belong to $C(Z)$ by Lemma~\ref{lem:bounded-duality}(i). Moreover,
		Lemma~\ref{lem:bounded-duality}(iii) gives
		$i_+M\in C(\mathbb P_Y)$, so we can apply
		(ii) to $i_+M$. Combining the duality
		isomorphism of
		Lemma~\ref{lem:closed-immersion-duality}(iii)
		with that of the projection gives
		\[
			\begin{tikzcd}[column sep=large]
				f_+\mathbb D_ZM
				\arrow[r,"u_{q,i}(\mathbb D_ZM)^{-1}"]
				&q_+i_+\mathbb D_ZM
				\arrow[d,"q_+(\mathrm{pd}^i_M)"]\\
				&q_+\mathbb D_{\mathbb P_Y}i_+M
				\arrow[d,"\mathrm{pd}^q_{i_+M}"]\\
				\mathbb D_Yf_+M&
				\mathbb D_Yq_+i_+M
				\arrow[l,"\mathbb D_Y(u_{q,i}(M))^{-1}"']
			\end{tikzcd}
		\]
		in which all four arrows are natural
		isomorphisms. Their composite is
		$\mathrm{pd}^f_M$.
	\end{proof}
	
	By the definition of projectivity preceding
	\cite[Corollary~9.16]{BodeSixOps}, a projective
	morphism $f:Z\to Y$ of smooth spaces admits a
	factorization
	\[
		Z\xhookrightarrow{i}\mathbb P^N_K\times Y
		\xrightarrow{q}Y.
	\]
	Thus, for each such factorization,
	Theorem~\ref{thm:bounded-projective-duality}(iii)
	gives a natural isomorphism
	\[
		f_+\mathbb D_ZM
		\xrightarrow{\ \mathrm{pd}^f_M\ }
		\mathbb D_Yf_+M
		\qquad(M\in C(Z)),
	\]
	by taking $d=N$.
	
	Let us return to the locally finite affinoid covering used
	in the proof of Lemma~\ref{lem:managable}(i). There we applied
	it to an open subset of a product in order to bound the
	cohomological dimension of a projection. Applying it now to
	the complement of a closed subvariety in each affinoid of $Y$,
	we obtain a bound for the direct image by the open immersion.
	\begin{lemma}[Open direct images are bounded]
		\label{lem:open-amplitude}
		Let $Y$ be a smooth space whose affinoid opens have dimension at most
		$m$, let $Y_0\subseteq Y$ be Zariski closed, and let
		$j:U=Y\setminus Y_0\hookrightarrow Y$.
		\begin{enumerate}
			\item[(i)] For a sheaf $\mathcal F$ on $U$ with values in $\mathcal V$,
			$\mathbf R^rj_*\mathcal F=0$ for $r>m$.
			\item[(ii)] For a complex $N$ of $\Dcap_U$-modules with
			$\operatorname{amp}(N)\subseteq[a,b]$,
			$\operatorname{amp}(j_+N)\subseteq[a,b+m]$.
		\end{enumerate}
	\end{lemma}
	\begin{proof}
		\emph{(i).}
		For each affinoid open $V$ of $Y$, the complement
		$V\cap U$ of $Y_0\cap V$ in $V$ admits the locally finite
		affinoid covering constructed after
		Lemma~\ref{lem:laurent-exhaustion}. Indeed, we take
		generators of the ideal of $Y_0\cap V$ in $\mathcal O(V)$.
		Thus $V\cap U$ is paracompact in the sense of
		\cite[Definition~2.5.6]{dJvdP}.
		Since $\dim(V\cap U)\leq m$, the comparison of topologies in the proof
		of Lemma~\ref{lem:managable}(i) and \cite[Corollary~2.5.10]{dJvdP} give
		\begin{equation}\label{eq:open-cohomological-dimension}
			H^r(V\cap U,\mathcal G)=0
			\qquad(r>m)
		\end{equation}
		for every abelian sheaf $\mathcal G$ on $V\cap U$.

		Let now $\mathcal F$ be a sheaf on $U$ with values
		in $\mathcal V$, and choose an injective resolution
		$\mathcal F\to\mathcal I^\bullet$.
		The sheaf $\mathbf R^rj_*\mathcal F$ is associated
		to the presheaf
		\[
			V\longmapsto
			H^r\bigl(\mathcal I^\bullet(V\cap U)\bigr).
		\]
		Let $\mathscr P$ be the set of projective generators
		of $\mathcal V$ used in the proof of
		Lemma~\ref{lem:managable}(i).
		For each $P\in\mathscr P$, the functor $\mathsf h_P$
		is exact and preserves injective objects.
		Thus $\mathsf h_P\mathcal I^\bullet$ is an injective
		resolution of $\mathsf h_P\mathcal F$, and for every
		affinoid open $V$ of $Y$ we have
		\[
			\begin{aligned}
				\operatorname{Hom}_{\mathcal V}
				\bigl(P,H^r(\mathcal I^\bullet(V\cap U))\bigr)
				&\simeq
				H^r\bigl(
				(\mathsf h_P\mathcal I^\bullet)(V\cap U)
				\bigr)\\
				&\simeq H^r(V\cap U,\mathsf h_P\mathcal F).
			\end{aligned}
		\]
		For $r>m$, the latter group vanishes by
		\eqref{eq:open-cohomological-dimension}.
		Since $\mathscr P$ generates $\mathcal V$ and the
		affinoids form a basis of $Y$, we obtain
		$\mathbf R^rj_*\mathcal F=0$ for $r>m$.

		\emph{(ii).}
		Let $N\to J_N$ be a K-injective resolution in
		the category of $\Dcap_U$-modules. By
		Lemma~\ref{lem:open-operations}(i), the complex
		$j_*J_N$ represents $j_+N$.
		The forgetful functor
		\[
			\operatorname{For}_U:
			\operatorname{Mod}(\Dcap_U)
			\longrightarrow\operatorname{Shv}(U,\mathcal V)
		\]
		is exact and admits the left adjoint
		\[
			\mathcal E\longmapsto
			\Dcap_U\widetilde\otimes_{K_U}\mathcal E,
		\]
		which is exact by
		Lemma~\ref{lem:coefficient-category}(iii), applied
		to $\operatorname{id}_U$.
		It follows that $\operatorname{For}_U$ preserves
		K-injective complexes. We therefore have, with $\operatorname{For}_Y$ defined in the same way on $Y$,
		\[
			\operatorname{For}_Y(j_+N)
			\simeq
			\mathbf Rj_*\operatorname{For}_U(N).
		\]
		In particular, for a $\Dcap_U$-module $M$ placed
		in degree zero, part~(i) gives
		\[
			\operatorname{amp}(j_+M)\subseteq[0,m].
		\]

		For an arbitrary $N$ of amplitude in $[a,b]$,
		we put $N_k=\tau^{\leq k}N$ and apply $j_+$
		to the truncation triangles:
		\[
			j_+N_{k-1}\longrightarrow j_+N_k
			\longrightarrow j_+\bigl(H^k(N)\bigr)[-k]
			\xrightarrow{+1},
			\qquad a\leq k\leq b.
		\]
		The third vertex has amplitude in
		$[k,k+m]\subseteq[a,b+m]$.
		Starting with $N_{a-1}\simeq0$, the long exact
		cohomology sequences give, by induction,
		\[
			\operatorname{amp}(j_+N_k)\subseteq[a,b+m].
		\]
		As $N_b\simeq N$, this proves (ii).
	\end{proof}
	
	For the next two lemmas and for the smooth test spaces in the
	holonomicity conditions, we allow smooth quasi-separated,
	quasi-paracompact rigid spaces as in the conventions of \cite{BodeHolonomic}.
	Dimension conditions are checked on pure-dimensional charts.
	
	\begin{lemma}[The open form of the holonomic conditions]
		\label{lem:holonomic-open-form}
		Let $f:X'\to X$ be smooth, let $D\subseteq X'$ be Zariski closed with
		complement $j:X'\setminus D\to X'$, let $n\geq1$, and let $M$ be a
		$\mathcal C$-complex on $X$ with $f^!M$ $0$-holonomic and
		$\mathbb Df^!M$ $(n-1)$-holonomic.  Then
		$\mathbb DR\underline\Gamma_D(f^!M)$ is $(n-1)$-holonomic if and only if
		$\mathbb Dj_+j^!f^!M$ is.  In particular, in
		\cite[Definition~5.1]{BodeHolonomic} the condition on
		$\mathbb DR\underline\Gamma_D(f^!M)$ may be replaced by the same condition
		on $\mathbb Dj_+j^!f^!M$, and for $n$-holonomic $M$ the complex
		$\mathbb Dj_+j^!f^!M$ is $(n-1)$-holonomic for every Zariski closed $D$
		\cite[Lemma~5.3]{BodeHolonomic}.
	\end{lemma}
	\begin{proof}
		Put $E=f^!M$.  The localization triangle
		$R\underline\Gamma_DE\to E\to j_+j^!E\to$ of
		Lemma~\ref{lem:open-operations}(iii) and \cite[Proposition~3.2(i)]{BodeHolonomic}
		holds for every Zariski closed $D$, and its vertices are
		$\mathcal C$-complexes, $0$-holonomic by \cite[Corollary~4.13]{BodeHolonomic}.
		Applying duality as in \eqref{eq:dual-triangle} gives the
		distinguished triangle
		\[
		\mathbb D j_+j^!E \longrightarrow \mathbb DE
		\longrightarrow \mathbb D R\underline\Gamma_D E
		\xrightarrow{+1}.
		\]
		The middle term is $(n-1)$-holonomic by hypothesis.  Since the
		$(n-1)$-holonomic complexes form a triangulated subcategory
		\cite[Lemma~5.2]{BodeHolonomic}, either outer term belongs to
		this subcategory as soon as the other does.  This gives the
		equivalence for divisors in \cite[Definition~5.1]{BodeHolonomic}.
		If $M$ is $n$-holonomic, the same definition gives the condition
		on $\mathbb DE$, and \cite[Lemma~5.3]{BodeHolonomic} gives it
		on $\mathbb DR\underline\Gamma_DE$ for every Zariski closed $D$.
		The triangle then gives the assertion for the open complement.
	\end{proof}
	
	\begin{lemma}[Locality of holonomic levels]
		\label{lem:holonomic-locality}
		Let $X$ be a smooth space, $(U_\alpha)$ an admissible covering of $X$ by affinoid subdomains, and
		$n\geq0$.  A $\mathcal C$-complex $M$ on $X$ is $n$-holonomic if and only
		if each $M|_{U_\alpha}$ is $n$-holonomic.
	\end{lemma}
	\begin{proof}
		Restriction to an admissible open is the inverse image along an open
		immersion (Lemma~\ref{lem:open-operations}(i)), which is smooth, so it
		preserves $n$-holonomic complexes \cite[Lemma~5.4]{BodeHolonomic}.  For
		the converse we induct on $n$; the case $n=0$ is
		\cite[Lemma~4.5]{BodeHolonomic}.  Let $n\geq1$ and suppose each
		$M|_{U_\alpha}$ is $n$-holonomic, hence $(n-1)$-holonomic, so $M$ is
		$(n-1)$-holonomic by induction.  We will apply the induction
		hypothesis twice more, this time on the source of a smooth map,
		to the two complexes in the open form of the definition.
		
		Let $f:X'\to X$ be smooth, let
		$D\subseteq X'$ be a divisor with complement $j:X'\setminus D\to X'$, and
		put $X'_\alpha=f^{-1}U_\alpha$, $f_\alpha=f|_{X'_\alpha}$ and
		$j_\alpha=j|_{X'_\alpha\setminus D}$.  Let us check that $X'_\alpha$
		is an admissible test space.  Since $X$ is quasi-separated and
		$U_\alpha$ is affinoid, for every affinoid open $V\subseteq X'$ the
		set $V\cap X'_\alpha=V\times_XU_\alpha$ is quasi-compact, hence
		covered by finitely many affinoids.  Applying this to the members of
		a covering of finite type of $X'$ by affinoids, we obtain such a
		covering of $X'_\alpha$, so $X'_\alpha$ is quasi-separated and
		quasi-paracompact.  Duality, inverse images and
		$j_+=\mathbf Rj_*$ commute with restriction to admissible opens (proof of
		Lemma~\ref{lem:bounded-duality}(iii) and
		Lemma~\ref{lem:analytic-coefficients}; for $\mathbf Rj_*$, restriction
		preserves K-injective complexes, as its left adjoint, extension by zero,
		is exact), so
		\[
		(\mathbb Df^!M)|_{X'_\alpha}\simeq\mathbb Df_\alpha^!(M|_{U_\alpha}),
		\qquad
		(\mathbb Dj_+j^!f^!M)|_{X'_\alpha}\simeq
		\mathbb Dj_{\alpha,+}j_\alpha^!f_\alpha^!(M|_{U_\alpha}),
		\]
		where $D\cap X'_\alpha$ is a divisor or empty. In the latter case
		$j_\alpha$ is the identity and the two right sides agree. They are
		$(n-1)$-holonomic by \cite[Definition~5.1]{BodeHolonomic} and
		Lemma~\ref{lem:holonomic-open-form} for $M|_{U_\alpha}$.
		Both left sides before restriction are $\mathcal C$-complexes by
		\cite[Theorem~2.6(ii),(iv), Corollary~4.13 and Lemma~5.4]{BodeHolonomic}.
		The affinoid coverings of the $X'_\alpha$ obtained above together form an
		admissible covering of $X'$ by affinoid subdomains, and the restrictions of
		the two left sides to its members are $(n-1)$-holonomic
		\cite[Lemma~5.4]{BodeHolonomic}.
		By induction $\mathbb Df^!M$ and $\mathbb Dj_+j^!f^!M$ are
		$(n-1)$-holonomic, so $M$ is
		$n$-holonomic by Lemma~\ref{lem:holonomic-open-form}.
	\end{proof}
	
	The stability of holonomic complexes under inverse
	images and projective direct images is established in
	\cite[Theorem~5.10(ii),(iii)]{BodeHolonomic}.
	For the operations occurring in the galleries, we
	prove this stability with global bounds, using
	the projective duality established above.
	
	\begin{corollary}[Smooth inverse images and projective direct images]
		\label{cor:holonomic-images}
		Let $f:X\to Y$ be a morphism of smooth spaces
		admitting a closed immersion
		$X\hookrightarrow\mathbb P^N_K\times Y$ over $Y$,
		and let $g:Y'\to Y$ be smooth. Then
		\[
			f_+:\Chol(X)\longrightarrow\Chol(Y),
			\qquad
			g^!:\Chol(Y)\longrightarrow\Chol(Y').
		\]
	\end{corollary}
	
	\begin{proof}
		By \cite[Lemma~5.4]{BodeHolonomic}, the functor
		$g^!$ preserves each level of holonomicity.
		The global boundedness of the inverse image
		follows from Lemma~\ref{lem:bounded-diagrams}(i).
	
		For the direct image, we prove by induction on
		$n$ the assertion $(\mathrm H_n)$ that $f_+M$
		is $n$-holonomic for every morphism $f$ as in
		the statement and every globally bounded
		$n$-holonomic complex $M$ on $X$.
		Lemma~\ref{lem:bounded-duality}(ii) gives the
		global boundedness of $f_+M$, and the case
		$n=0$ follows from
		\cite[Proposition~4.11]{BodeHolonomic}.
	
		Let $n\geq1$ and assume $(\mathrm H_{n-1})$.
		Since $M$ is $(n-1)$-holonomic, so is $f_+M$.
		Let $g:Y'\to Y$ be smooth, let $D\subseteq Y'$
		be a divisor, and denote by
		$j:Y'\setminus D\hookrightarrow Y'$ the
		complementary open immersion. Put
		$L=g^!f_+M$.
	
		By \cite[Lemma~5.4 and Corollary~4.13]{BodeHolonomic},
		the complexes $L$ and $j_+j^!L$ are
		$0$-holonomic. Their duals are therefore
		$\mathcal C$-complexes by
		\cite[Theorem~2.6(iv)]{BodeHolonomic}.
		In view of Lemma~\ref{lem:holonomic-open-form},
		it remains to prove that
		\[
			\mathbb D_{Y'}L
			\qquad\text{and}\qquad
			\mathbb D_{Y'}j_+j^!L
		\]
		are $(n-1)$-holonomic.
	
		By Lemma~\ref{lem:holonomic-locality}, we may
		check these two conditions on a connected
		affinoid covering of $Y'$. Indeed, for an affinoid
		$e:V\hookrightarrow Y'$ of this covering, restriction
		commutes with duality and with $j_+j^!$, as in the proof
		of Lemma~\ref{lem:holonomic-locality}, and
		$L|_V\simeq(ge)^!f_+M$ with $ge$ smooth. The restricted
		conditions are thus the same conditions for $ge$ and
		$D\cap V$. We retain the
		notation $Y'$ for one such affinoid and allow
		the restricted divisor $D$ to be empty.
		Consider the Cartesian square
		\[
			\begin{tikzcd}
				X' \arrow[r,"\tilde g"] \arrow[d,"f'"']
				& X \arrow[d,"f"]\\
				Y' \arrow[r,"g"']
				& Y.
			\end{tikzcd}
		\]
		If $X'$ is empty, both duals vanish by the
		base change isomorphism of
		\cite[Theorem~4.10]{BodeHolonomic}, which applies
		since $L$ is a $\mathcal C$-complex.
		Otherwise, $X'$ is closed in
		$\mathbb P^N_K\times Y'$ and $\tilde g$ is
		smooth of constant relative dimension $r$.
		In particular, $X'$ is smooth, separated and
		quasi-compact, so its affinoid opens have
		dimension at most some integer $m$.
	
		Put $P=\tilde g^!M$. If
		$\operatorname{amp}(M)\subseteq[a,b]$, then
		Lemma~\ref{lem:bounded-diagrams}(i) gives
		\[
			\operatorname{amp}(P)
			\subseteq[a-r,b-r].
		\]
		Moreover, $P$ is $n$-holonomic by
		\cite[Lemma~5.4]{BodeHolonomic}.
	
		The base change isomorphism of
		\cite[Theorem~4.10]{BodeHolonomic} identifies
		$L$ with $f'_+P$. Applying
		Theorem~\ref{thm:bounded-projective-duality}(iii)
		to $f'$ and $P$, we obtain
		\[
			\mathbb D_{Y'}L
			\simeq\mathbb D_{Y'}f'_+P
			\simeq f'_+\mathbb D_{X'}P.
		\]
		The complex $\mathbb D_{X'}P$ is globally
		bounded by Lemma~\ref{lem:bounded-duality}(i)
		and is $(n-1)$-holonomic by
		\cite[Definition~5.1]{BodeHolonomic},
		applied to $M$ and $\tilde g$.
		Thus $(\mathrm H_{n-1})$, applied to $f'$,
		gives the first assertion.
	
		For the second assertion, put
		$D'=f'^{-1}(D)$ and consider the Cartesian
		square
		\[
			\begin{tikzcd}
				X'\setminus D'
				\arrow[r,"\tilde j"]
				\arrow[d,"f^\circ"']
				& X' \arrow[d,"f'"]\\
				Y'\setminus D
				\arrow[r,"j"']
				& Y'.
			\end{tikzcd}
		\]
		Since $f'$ is projective and $j^!f'_+P\simeq j^!L$ is the
		restriction of the $\mathcal C$-complex $L$, the same base change
		theorem, applied to $f'$ and $j$, gives
		\[
			j^!f'_+P\simeq f^\circ_+\tilde j^!P.
		\]
		Using the identity
		$jf^\circ=f'\tilde j$, we obtain
		\[
			\begin{aligned}
				j_+j^!f'_+P
				&\simeq j_+f^\circ_+\tilde j^!P\\
				&\xrightarrow{\ u_{j,f^\circ}\ }
				(jf^\circ)_+\tilde j^!P\\
				&=(f'\tilde j)_+\tilde j^!P\\
				&\xleftarrow{\ u_{f',\tilde j}\ }
				f'_+\tilde j_+\tilde j^!P.
			\end{aligned}
		\]
		Both composition morphisms are isomorphisms,
		since $f^\circ$, being projective, satisfies
		{\rm(M1)} and
		$\tilde j$ satisfies {\rm(M2)}.
	
		Let $Q=\tilde j_+\tilde j^!P$.
		By \cite[Corollary~4.13]{BodeHolonomic},
		$Q$ is $0$-holonomic. Since $\tilde j^!$
		is restriction, Lemma~\ref{lem:open-amplitude}(ii)
		gives
		\[
			\begin{aligned}
				\operatorname{amp}(\tilde j^!P)
				&\subseteq[a-r,b-r],\\
				\operatorname{amp}(Q)
				&\subseteq[a-r,b-r+m].
			\end{aligned}
		\]
		We may therefore apply
		Theorem~\ref{thm:bounded-projective-duality}(iii)
		to $f'$ and $Q$. Together with the preceding
		identifications, this gives
		\[
			\begin{aligned}
				\mathbb D_{Y'}j_+j^!L
				&\simeq\mathbb D_{Y'}j_+j^!f'_+P\\
				&\simeq\mathbb D_{Y'}f'_+Q\\
				&\simeq f'_+\mathbb D_{X'}Q.
			\end{aligned}
		\]
		By Lemma~\ref{lem:bounded-duality}(i),
		the complex $\mathbb D_{X'}Q$ is globally
		bounded. Let us examine the restriction to a connected
		affinoid $W$ of $X'$. Put $E=P|_W$.
		If $D'\cap W=\varnothing$, the restriction of $\mathbb D_{X'}Q$
		is $\mathbb D_WE$, which is $(n-1)$-holonomic by the first
		condition applied to the smooth composite $W\to X'\to X$.
		If $W\subseteq D'$, the restriction is zero.
		Otherwise take nonzero generators $a_1,\ldots,a_h$
		of a defining ideal on $W$. The affinoid is smooth and
		connected, so its coordinate ring is a domain. Write
		$Z_i=V(a_i)$. For each $Z_i$, the complex
		$\mathbb D R\underline\Gamma_{Z_i}E$ is
		$(n-1)$-holonomic by \cite[Definition~5.1]{BodeHolonomic}
		applied to $M$ and the smooth composite $W\to X'\to X$.

		We prove by induction on $h$ that
		$\mathbb D R\underline\Gamma_{V(a_1,\ldots,a_h)}E$ is
		$(n-1)$-holonomic for all nonzero $a_1,\ldots,a_h\in\mathcal O(W)$;
		the case $h=1$ is the preceding sentence.
		For $h>1$ write $A=\bigcap_{i<h} Z_i$. Then
		$A\cup Z_h=\bigcap_{i<h} V(a_i a_h)$, and the $a_ia_h$ are nonzero
		since $\mathcal O(W)$ is a domain.
		The induction hypothesis applies both to
		$A$ and to $A\cup Z_h$. The dual of the Mayer--Vietoris
		triangle for $A,Z_h$ in
		\cite[Proposition~3.3]{BodeHolonomic} gives the assertion
		for $A\cap Z_h$. By the localization triangle, the
		restriction of $\mathbb D_{X'}Q$ to $W$ is therefore
		$(n-1)$-holonomic. Lemma~\ref{lem:holonomic-locality}
		now gives the same assertion on $X'$. Applying
		$(\mathrm H_{n-1})$ to $f'$ gives the second assertion.
	
		Both conditions hold on each connected
		affinoid of the covering of $Y'$.
		Lemma~\ref{lem:holonomic-locality} and
		Lemma~\ref{lem:holonomic-open-form} therefore
		give the $n$-holonomicity of $f_+M$.
		This completes the induction.
	
		Applying $(\mathrm H_n)$ for every $n\geq0$,
		we conclude that $f_+M\in\Chol(Y)$ whenever
		$M\in\Chol(X)$.
	\end{proof}
	
	\begin{corollary}[The action on holonomic coefficients]
		\label{cor:holonomic-action}
		The action of Theorem~\ref{thm:monoidal-geometric-action} preserves
		$\Chol(X)$, and so does the braid action of
		Theorem~\ref{thm:normalized-braid-action}.  The twisted actions of
		Theorem~\ref{thm:integral-analytic-convolution} and
		Corollary~\ref{cor:integral-braid-action} preserve the objects isomorphic
		to $\mathsf T_\lambda M$ with $M\in\Chol(X)$.
	\end{corollary}
	\begin{proof}
	We remark for the reader that the actions of
	Theorems~\ref{thm:normalized-braid-action}
	and~\ref{thm:integral-analytic-convolution} and
	Corollary~\ref{cor:integral-braid-action} are constructed later,
	and that their construction does not use this corollary.
	Let $M\in\Chol(X)$.  For a word $\mathbf s$, the endpoints
		$a_{\mathbf s},b_{\mathbf s}$ of $E_{\mathbf s}$ are smooth and projective
		(Lemma~\ref{lem:gallery-geometry}(iii)), $Q_{\mathbf s}$ is the kernel
		$Q_{E_{\mathbf s}}$ of \eqref{eq:geometric-analytic-kernel}, and $b_{\mathbf s}$
		has a closed immersion into $\mathbb P^{N}_K\times X$ over $X$ (the
		factorization following Definition~\ref{def:analytic-convolution}).  As
		$M\in\Czero(X)$, Theorem~\ref{thm:analytic-evaluation} gives
		$\Phi_{Q_{\mathbf s}}(M)\simeq b_{\mathbf s,+}a_{\mathbf s}^!M$, which lies in
		$\Chol(X)$ by Corollary~\ref{cor:holonomic-images}; for the empty word,
		$\Phi_I(M)\simeq M$.
		
		Let us keep $M$ fixed and vary the kernel.  The functor
		$A\mapsto\Phi_A(M)$ of \eqref{eq:analytic-transform} is exact
		and preserves direct summands.  Since $\Chol(X)$ is thick
		(Section~\ref{subsec:coefficient-categories}), its inverse image
		under this functor is a thick subcategory of $\mathscr D_{\rm amb}(X^2)$.
		We have just seen that it contains every $Q_{\mathbf s}$.
		It therefore contains $\mathscr H_{\rm geom}$ by
		Definition~\ref{def:gallery-kernels}.  This applies in particular
		to the kernels $R_s^\pm$ giving the braid action, which lie in
		$\mathscr H_{\rm geom}$ by
		Proposition~\ref{prop:intrinsic-open-triangles}, and to their
		products, since $\mathscr H_{\rm geom}$ is closed under $\star$
		(Theorem~\ref{thm:monoidal-geometric-action}).
		
		For the twisted action take $N=\mathsf T_\lambda M$ in
		\eqref{eq:twisted-evaluation}.  Cancelling the two equivalences
		at the source gives
		\[
		\Phi_{\mathsf M_{\mu,\lambda}(A)}^{\mu\leftarrow\lambda}
		(\mathsf T_\lambda M)
		\simeq \mathsf T_\mu\Phi_A(\mathsf T_\lambda^{-1}\mathsf T_\lambda M)
		\simeq \mathsf T_\mu\Phi_A(M).
		\]
		The coefficient on the right before twisting is holonomic by
		what we have proved.
	\end{proof}
	
	\begin{example}[The two classes on the projective line]\label{ex:line-pairing}
		Let $Y=\mathbb P^1$ and $q:Y\to\operatorname{Sp}K$.  In the coordinates
		$t$ and $u=t^{-1}$ the frames of $\omega_Y^{-1}$ are related by
		$\partial_u=-t^2\partial_t$.  Thus \eqref{eq:chern-cocycle} and
		\eqref{eq:ip-maps} give
		\[
		\mathsf c_q=\left[\tfrac12d\log(-t^2)\right]=[dt/t],
		\qquad p^2(dt/t)=1 .
		\]
		In particular the maps defined by $1,\mathsf c_q$ give, in this order,
		\[
		K\oplus K[-2]\xrightarrow{\sim}\mathscr H_Y(\mathcal O_Y)
		\xrightarrow[\eqref{eq:global-spencer-hom}]{\sim}q_+\mathcal O_Y[-1].
		\]
		Choose $\mathrm{dc}_Y:\mathbb D_Y\mathcal O_Y\simeq\mathcal O_Y$.
		With respect to the ordered summands of $q_+\mathcal O_Y$ and their
		duals, Theorem~\ref{thm:bounded-projective-duality}(ii) takes the form
		\[
		K[1]\oplus K[-1]
		\xrightarrow{\ \mathrm{pd}^q_{\mathcal O_Y}\,q_+(\mathrm{dc}_Y^{-1})\ }
		K[-1]\oplus K[1],\qquad
		\begin{pmatrix}0&b\\ a&0\end{pmatrix},\quad a,b\in K^\times .
		\]
		Indeed $\operatorname{Hom}(K,K[j])=0$ for $j\ne0$, since $K\simeq P_{\{*\}}$ is projective by
		Lemma~\ref{lem:coefficient-category}(i), and invertibility forces both
		remaining entries to be nonzero.  Rescaling $\mathrm{dc}_Y$ by $c$
		multiplies both entries by $c^{-1}$.
		
		The same two classes give a splitting over a point even for a nonsplit
		conic.  Take an unramified quadratic extension $L/K$ and let $C$ be the
		analytic conic in $\mathbb P(L\oplus K)$ given by
		$N_{L/K}(z)=\varpi w^2$.  A nonzero norm has even valuation, so
		$C(K)=\varnothing$.  Over $L$ the equation becomes $z_1z_2=\varpi w^2$,
		a smooth conic parametrized by
		$[r:s]\mapsto[r^2:\varpi s^2:rs]$.  To see the splitting, take a
		finite affinoid cover trivializing $\omega_C^{-1}$ and form its
		\v Cech--de Rham complex $T_C^\bullet$.  The map
		\[
		K\oplus K[-2]\longrightarrow T_C^\bullet,\qquad
		(1,0)\longmapsto 1,\qquad (0,1)\longmapsto
		\tfrac12(d\log g_{ij})_{i,j}
		\]
		uses generators in degrees zero and two.  On each intersection,
		extension to $L$ tensors the affinoid algebra and its differentials
		with $L$.  It carries the transition functions to those of
		$\omega_{C_L}^{-1}$.  Thus the extended map is the preceding
		isomorphism in the derived category, by passage to a common refinement
		with the two standard charts.  As a $K$-complex its cone is a direct
		sum of two copies of the original cone, by a $K$-basis of $L$.
		Hence the original cone vanishes.  Applying
		\eqref{eq:global-spencer-hom} gives $q_{C,+}\mathcal O_C\simeq
		K[1]\oplus K[-1]$ for the structure map $q_C$.
	\end{example}
	
	\begin{example}[Removing one point]\label{ex:line-open}
		Let $i=i_x$ be a rational point of $Y=\mathbb P^1$, let
		$j:U=Y\setminus\{x\}\hookrightarrow Y$ and put $\delta=i_+K$.
		Lemma~\ref{lem:normal-gysin-residue}(i) gives
		\[
		\begin{aligned}
			\delta[-1]&\longrightarrow\mathcal O_Y
			\xrightarrow{\rho}j_+\mathcal O_U\longrightarrow\delta,\\
			j_!\mathcal O_U&\xrightarrow{\tau}\mathcal O_Y
			\longrightarrow\delta[1]\longrightarrow(j_!\mathcal O_U)[1].
		\end{aligned}
		\]
		For $C=\operatorname{Cone}(\rho\tau)$ the octahedral axiom gives
		$\delta[1]\to C\to\delta\to\delta[2]$.  Its last arrow vanishes since
		\[
		\operatorname{Hom}(\delta,\delta[2])
		\simeq\operatorname{Hom}(K,i^!i_+K[2])
		\simeq\operatorname{Hom}(K,K[2])=0 .
		\]
		Consequently $C\simeq\delta[1]\oplus\delta$.  The two extensions can
		also be distinguished after applying $q_+$.  In the splitting of
		Example~\ref{ex:line-pairing}, the normalized maps of
		\eqref{eq:section-normalizations} are
		\[
		K[-1]\xrightarrow{\binom{0}{1}}K[1]\oplus K[-1]
		\xrightarrow{(1\ \ 0)}K[1].
		\]
		The other entries vanish by degree.  Taking the cone of the first
		arrow and the fibre of the second gives
		\[
		q_+j_+\mathcal O_U\simeq K[1],\qquad q_+j_!\mathcal O_U\simeq K[-1].
		\]
		In particular $\mathbb D_Y j_+\mathbb D_U\mathcal O_U$ and
		$j_+\mathcal O_U$ have distinct images under $q_+$.
		
		On a closed coordinate disc $D$ with $t(x)=0$ and radius one,
		write $D^\times=D\setminus\{x\}$. Each class in
		$\mathcal O(D^\times)/\mathcal O(D)$ has a unique negative Laurent part
		\[
		 h=\sum_{r\geq1}a_{-r}t^{-r},\qquad
		 |a_{-r}|\,|\varpi|^{-mr}\longrightarrow0
		 \quad\text{for every integer }m\geq0,
		\]
		by restriction to the annuli $|\varpi|^m\leq|t|\leq1$.
		We can recover $h$ from $t^{-1}$ by setting
		\[
		 P_h=\sum_{k\geq0}c_k\partial_t^k,\qquad
		 c_k=(-1)^k a_{-(k+1)}/k!.
		\]
		Indeed, let $e=v_\varpi(p)$, with $v_\varpi(\varpi)=1$.
		Given $n\geq0$, take an integer $m>n+e/(p-1)$.
		Since $v_\varpi(k!)\leq ek/(p-1)$,
		\[
		 |c_k|\,|\varpi|^{-nk}
		 \leq |a_{-(k+1)}|\,|\varpi|^{-m(k+1)}
		       |\varpi|^{m+(m-n-e/(p-1))k}
		 \longrightarrow0.
		\]
		The coordinate description in
		\cite[proof of Lemma~6.5]{BodeSixOps} gives
		$P_h\in\Dcap_D(D)$. On each annulus the series acts on
		$t^{-1}$ by the convergent sum with terms
		$c_k(-1)^kk!t^{-k-1}$, so $P_h(t^{-1})=h$.
		In particular $a_{-r}=\varpi^{r^2}$ gives an infinite
		principal part. Uniqueness of Laurent coefficients also
		gives uniqueness among operators with constant coefficients.
		For a differential $\sum a_jt^j\,dt$ only $a_{-1}$ contributes to
		the residue.  In \eqref{eq:section-normalizations} this functional
		enters through the projection onto the class $[dt/t]$.
	\end{example}
	
	\section{Standard and costandard kernels and the braid group action}
	\label{sec:braids}
	
	In this section we construct the action of the braid group
	$\Braid$ on $\Czero(X)$
	(Theorem~\ref{thm:normalized-braid-action}).
	By Theorem~\ref{thm:open-inverses}, the kernels $R_s^-$
	and $R_s^+$ associated with a simple reflection are inverse
	to each other. To relate the kernels associated with
	different simple reflections, we compute their products
	along a word $\mathbf s=(s_1,\ldots,s_r)$.

	Theorem~\ref{thm:open-gallery-comparison} identifies the
	product of the kernels $R_{s_j}^-$ with the direct image
	on $X^2$ of the constant connection on the open gallery
	$U_{\mathbf s}$, shifted by $-r$. When $\mathbf s$ is a
	reduced expression of $w$, the endpoint map identifies
	$U_{\mathbf s}$ with the Bruhat orbit $O_w$. The resulting
	kernel therefore depends, up to isomorphism, only on $w$,
	and the comparison of reduced expressions gives the
	positive braid isomorphisms
	(Corollary~\ref{cor:positive-open-braid}).

	For the kernels $R_{s_j}^+$, the ordinary direct image
	from $U_{\mathbf s}$ to $E_{\mathbf s}$ is replaced by the
	extraordinary direct image
	(Theorem~\ref{thm:standard-gallery}). The latter is defined
	by duality. Its passage to the gallery requires a comparison
	with the inverse image along a subspace transverse to the
	boundary divisors
	(Theorem~\ref{thm:localization-cubes}), which we establish
	using the duality comparisons of
	Section~\ref{subsec:normal-duality}.

	These results give a homomorphism from $\Braid$ to the
	group of isomorphism classes of invertible kernels
	(Corollary~\ref{cor:costandard-braids}). To lift this
	homomorphism to a coherent action, we normalize the kernel
	isomorphisms using their action on the constant connection.

	Since $\operatorname{End}(I)=K\cdot1_I$, two isomorphisms
	between the same invertible kernels differ by a nonzero
	scalar. The isomorphisms
	\[
		\Phi_{R_s^\pm}(\mathcal O_X)\simeq\mathcal O_X
	\]
	of Lemma~\ref{lem:constant-normalization} induce corresponding
	identifications for products of these kernels. We normalize
	the comparison isomorphisms by requiring compatibility with
	these identifications. Two composites of normalized
	isomorphisms having the same source and target then induce
	the same morphism on $\mathcal O_X$. Their quotient is
	a scalar that acts as the identity on $\mathcal O_X$. Since
	$\operatorname{End}(\mathcal O_X)=K\cdot1_{\mathcal O_X}$, this scalar is $1$,
	and this gives the required coherence.
	
	\subsection{Costandard kernels and reduced expressions}
	\label{subsec:positive-open-braid}
	
	Let us fix a nonempty word $\mathbf s=(s_1,\ldots,s_r)$.  We
	obtain the open gallery $U_{\mathbf s}$ by removing from
	$E_{\mathbf s}$ the divisors $x_{j-1}=x_j$.  In computing the product of the $R_{s_j}^-$
	we will use two properties of the complex on the gallery, namely
	its restriction to the open set and the vanishing of its extraordinary
	inverse image along each divisor.  The following lemma explains
	why these data determine the extension from $U_{\mathbf s}$.
	
	\begin{lemma}[Localization characterized by restriction and vanishing]
		\label{lem:localization-characterization}
		Let $Y$ be a smooth space, let $i_k:D_k\hookrightarrow Y$
		$(1\leq k\leq r)$ be closed immersions of smooth spaces,
		and let $v:U\hookrightarrow Y$ be the inclusion of the
		complement
		\[
			U=Y\setminus\bigcup_{k=1}^r D_k.
		\]
		If $A\in\Czero(Y)$ satisfies $i_k^!A=0$ for every $k$,
		then the unit
		\[
			\rho_v(A):A\longrightarrow v_+v^!A
		\]
		of the adjunction $v^!\dashv v_+$ of
		Lemma~\ref{lem:open-operations}(i) is an isomorphism.
	\end{lemma}
	\begin{proof}
		We remove the closed subspaces $D_k$ successively,
		proceeding by induction on $r$.

		\emph{The case $r=1$.}
		Put $D=D_1$ and $i=i_1$. If $D=\varnothing$, then
		$v=\operatorname{id}_Y$ and $\rho_v(A)$ is an isomorphism
		by Lemma~\ref{lem:open-operations}(i).
		Otherwise, Lemma~\ref{lem:open-operations}(iii) gives
		the localization triangle
		\[
			R\underline\Gamma_D A\longrightarrow A
			\xrightarrow{\ \rho_v(A)\ }v_+v^!A
			\xrightarrow{+1}.
		\]
		Since $A$ is $0$-holonomic and $D$ is smooth,
		\cite[Corollary~4.13]{BodeHolonomic} gives
		\[
			R\underline\Gamma_D A\simeq i_+i^!A=0.
		\]
		Hence $\rho_v(A)$ is an isomorphism.

		\emph{The induction step.}
		Let $r\geq2$, and suppose that the assertion holds for
		$r-1$ closed immersions. Put
		\[
			Y'=Y\setminus\bigcup_{k=1}^{r-1}D_k
		\]
		and consider the open immersions
		\[
			U\xrightarrow{\ j\ }Y'\xrightarrow{\ u\ }Y,
			\qquad v=uj.
		\]
		By the induction hypothesis, the unit
		\[
			\rho_u(A):A\xrightarrow{\ \sim\ }u_+u^!A
		\]
		is an isomorphism. If $Y'=\varnothing$, then $A=0$
		and the assertion follows. Suppose henceforth that
		$Y'\neq\varnothing$.

		Put $B=u^!A$. By \cite[Corollary~4.9]{BodeHolonomic}
		and Lemma~\ref{lem:bounded-diagrams}(i), we have
		$B\in\Czero(Y')$. The complement of $U$ in $Y'$ is
		$D_r^\circ=D_r\cap Y'$, and we have the Cartesian square
		\[
			\begin{tikzcd}
				D_r^\circ\arrow[r,"i_r^\circ"]
				\arrow[d,"h"']
				&Y'\arrow[d,"u"]\\
				D_r\arrow[r,"i_r"']
				&Y.
			\end{tikzcd}
		\]
		Here $h$ is an open immersion, so that $D_r^\circ$
		is smooth, and $i_r^\circ$ is a closed immersion.

		Using the equality $ui_r^\circ=i_rh$ and the
		composition isomorphisms $\pi$ of
		Lemma~\ref{lem:analytic-coefficients}, shifted by
		\eqref{eq:dagger-definition}, we obtain
		\[
			\begin{aligned}
				i_r^{\circ\,!}B
				&=i_r^{\circ\,!}u^!A\\
				&\xrightarrow{\ \pi_{i_r^\circ,u}\ }
				(ui_r^\circ)^!A=(i_rh)^!A\\
				&\xrightarrow{\ \pi_{h,i_r}^{-1}\ }
				h^!i_r^!A=0.
			\end{aligned}
		\]
		The case $r=1$, applied to $B$ and the closed immersion
		$i_r^\circ$, now gives the isomorphism
		\[
			\rho_j(B):B\xrightarrow{\ \sim\ }j_+j^!B.
		\]

		By \eqref{eq:composite-localization-unit}, the unit
		$\rho_v(A)$ is the composite
		\[
			\begin{aligned}
				A
				&\xrightarrow{\ \rho_u(A)\ }u_+u^!A\\
				&\xrightarrow{\ u_+(\rho_j(B))\ }
				u_+j_+j^!u^!A\\
				&\xrightarrow{\ u_+j_+(\pi_{j,u})\ }
				u_+j_+v^!A\\
				&\xrightarrow{\ \mathrm{cmp}_{u,j}(v^!A)\ }
				v_+v^!A.
			\end{aligned}
		\]
		Here $\pi_{j,u}$ is the identity under the identification of
		Lemma~\ref{lem:open-operations}(i).
		Each arrow is an isomorphism, and hence so is
		$\rho_v(A)$.
	\end{proof}
	
	Let us also observe that the converse holds. Suppose that
	$\rho_v(A)$ is an isomorphism and fix $k$. Put $M=i_k^!A$.
	As $A\in\Czero(Y)$, the complex $M$ is a $\mathcal C$-complex
	and is bounded by Lemma~\ref{lem:bounded-diagrams}(ii).
	By Lemma~\ref{lem:closed-image-maps} and the adjunction for $v$,
	we obtain
	\[
	\begin{aligned}
		\operatorname{End}(M)
		&\simeq\operatorname{Hom}(i_{k,+}M,A)\\
		&\simeq\operatorname{Hom}(i_{k,+}M,v_+v^!A)\\
		&\simeq\operatorname{Hom}(v^!i_{k,+}M,v^!A)=0,
	\end{aligned}
	\]
	since $i_{k,+}M$ is supported on $D_k$. Thus $i_k^!A=0$.

	\emph{Construction of $\mathrm{gal}_{\mathbf s}$.}
	For the word $\mathbf s$ fixed above, we construct an
	isomorphism between the simultaneous product of the kernels
	$R_{s_j}^-$ and a direct image from the open gallery.
	Let $v:U_{\mathbf s}\hookrightarrow E_{\mathbf s}$ be the
	inclusion and let $\beta=\beta_{\mathbf s}$ be the endpoint
	map of Section~\ref{subsec:flag-galleries}.
	We first form the exterior product of the complexes
	$j_{s_j,+}\mathcal O_{O_{s_j}}$ on the product of the spaces
	$Z_{s_j}$, where the pairs of flags vary independently.
	We then impose the matching conditions and identify the
	resulting complex on $E_{\mathbf s}$ with a direct image
	from $U_{\mathbf s}$. Compositions are read from right to left.

	\emph{Spaces.}
	Put
	\[
		V=\prod_{j=1}^r Z_{s_j},\qquad
		W=\prod_{j=1}^r O_{s_j},\qquad
		F=\prod_{j=1}^r i_{s_j}:V\longrightarrow(X^2)^r,
	\]
	with the factors in the order of the word, and let
	$u=\prod_j j_{s_j}:W\hookrightarrow V$ be the open immersion.
	With $d_r$ of \eqref{eq:matching-diagonal} and $b_r=p_{0r}$ of the paragraph \emph{Matching diagonals} before Lemma~\ref{lem:correspondence-products},
	for $X_0=X$, we have the diagram
	\[
		\begin{tikzcd}
			U_{\mathbf s}\arrow[r,"v"]\arrow[d,"e^\circ"']
			&E_{\mathbf s}\arrow[r,"k"]\arrow[d,"e"]
			&X^{r+1}\arrow[r,"b_r"]\arrow[d,"d_r"]
			&X^2\\
			W\arrow[r,"u"']
			&V\arrow[r,"F"']
			&(X^2)^r,
			&
		\end{tikzcd}
		\qquad \beta=b_rk,
	\]
	where $e$ sends a gallery to its successive steps and $k$
	records its flags. The right-hand square is the Cartesian
	square \eqref{eq:composite-square} for the correspondences
	$C_j=Z_{s_j}$, with $\beta_{C_j}=i_{s_j}$ and
	$C_\bullet=E_{\mathbf s}$. The left-hand square is Cartesian
	since a gallery belongs to $U_{\mathbf s}$ precisely when
	none of its steps lies on the diagonal.

	As $d_r$ and $F$ are closed immersions, so are their base
	changes $e$ and $k$. By
	Lemma~\ref{lem:correspondence-products}(iii), the immersion
	$e$ has codimension $c_r$. Its restriction
	$e^\circ:U_{\mathbf s}\hookrightarrow W$ is therefore also
	a closed immersion of codimension $c_r$.

	For each $j$, let $i_j:D_j\hookrightarrow V$ be the base
	change of $\delta_{s_j}:X\hookrightarrow Z_{s_j}$ along
	the $j$th projection, and consider the Cartesian square
	\[
		\begin{tikzcd}
			D'_j\arrow[r,"a_j"]\arrow[d,"e_j"']
			&E_{\mathbf s}\arrow[d,"e"]\\
			D_j\arrow[r,"i_j"']
			&V.
		\end{tikzcd}
	\]
	By Lemma~\ref{lem:gallery-geometry}(iv), $D'_j$ is the smooth
	divisor $\{x_{j-1}=x_j\}$ of $E_{\mathbf s}$. Identifying
	$D_j$ and $D'_j$ with their images, we have
	\[
		W=V\setminus\bigcup_{j=1}^r D_j,\qquad
		U_{\mathbf s}=E_{\mathbf s}\setminus\bigcup_{j=1}^r D'_j.
	\]

	\emph{The complex $N$.}
	Put $M_j=j_{s_j,+}\mathcal O_{O_{s_j}}$ and, for
	$1\leq m\leq r$,
	\[
		V_{\leq m}=Z_{s_1}\times\cdots\times Z_{s_m},
		\qquad
		M_{\leq m}=M_1\boxtimes\cdots\boxtimes M_m.
	\]
	We write $N=M_{\leq r}$ and establish the following
	properties:
	\begin{equation}\label{eq:gallery-exterior-properties}
		N\in\Czero(V),\qquad
		i_j^!N=0\quad(1\leq j\leq r),\qquad
		u^!N\simeq\mathcal O_W.
	\end{equation}

	By \cite[Corollary~4.13]{BodeHolonomic} and
	Lemma~\ref{lem:open-amplitude}, each $M_j$ belongs to
	$\Czero(Z_{s_j})$. The triangle
	\eqref{eq:diagonal-localization} places $M_j$ in the
	triangulated subcategory generated by
	$\mathcal O_{Z_{s_j}}$ and $\delta_{s_j,+}\mathcal O_X$.

	Applying the exactness of the exterior product in each
	variable
	(Lemma~\ref{lem:geometric-exterior-admissibility}(ii))
	successively to these triangles, we see that $M_{\leq m}$
	belongs to the triangulated subcategory generated by the
	products
	\[
		g_{1,+}\mathcal O_{Y_1}\boxtimes\cdots\boxtimes
		g_{m,+}\mathcal O_{Y_m}
		\simeq
		\Bigl(\prod_{j=1}^m g_j\Bigr)_+
		\mathcal O_{\prod_{j=1}^m Y_j},
	\]
	where $g_j:Y_j\to Z_{s_j}$ is either
	$\operatorname{id}_{Z_{s_j}}$ or $\delta_{s_j}$.
	The isomorphism is that of
	Lemma~\ref{lem:correspondence-products}(i).

	Each $\prod_{j=1}^m g_j$ is projective and
	$\mathcal O_{\prod_{j=1}^mY_j}$ is an integrable connection.
	Thus the right-hand side is $0$-holonomic by
	\cite[Propositions~4.3 and~4.11]{BodeHolonomic}
	and bounded by Lemma~\ref{lem:bounded-diagrams}(iv).
	Since $\Czero(V_{\leq m})$ is triangulated
	(Section~\ref{subsec:coefficient-categories}), we obtain
	\[
		M_{\leq m}\in\Czero(V_{\leq m})
		\qquad(1\leq m\leq r).
	\]
	In particular, $N\in\Czero(V)$.

	For the other two properties, applying
	\cite[Proposition~3.11]{BodeHolonomic} successively to the
	factors gives the isomorphism
	\[
		(f_1\times\cdots\times f_r)^!N
		\simeq
		f_1^!M_1\boxtimes\cdots\boxtimes f_r^!M_r.
	\]
	Taking $f_j=\delta_{s_j}$ and
	$f_\ell=\operatorname{id}_{Z_{s_\ell}}$ for $\ell\neq j$,
	we obtain
	\[
		i_j^!N\simeq
		M_1\boxtimes\cdots\boxtimes
		\delta_{s_j}^!M_j
		\boxtimes\cdots\boxtimes M_r.
	\]
	Since $\delta_{s_j}(X)$ is smooth and both
	$\mathcal O_{O_{s_j}}$ and $M_j$ are $\mathcal C$-complexes,
	\cite[Proposition~3.2(ii)]{BodeHolonomic} gives
	\[
		\delta_{s_j}^!M_j
		=\delta_{s_j}^!j_{s_j,+}\mathcal O_{O_{s_j}}
		=0.
	\]
	Consequently, $i_j^!N=0$ for every $j$.

	Taking $f_j=j_{s_j}$ for every $j$, the product is $u$.
	The counits $\mathrm{in}^{-1}$ of
	Lemma~\ref{lem:open-operations}(i) are invertible, and we
	obtain the isomorphism
	\[
		\begin{aligned}
			\mathrm{cst}_W:u^!N
			&\xrightarrow{\ \sim\ }
			\mathop{\boxtimes}_j
			j_{s_j}^!j_{s_j,+}\mathcal O_{O_{s_j}}\\
			&\xrightarrow{\ \boxtimes_j\mathrm{in}^{-1}\ }
			\mathop{\boxtimes}_j\mathcal O_{O_{s_j}}
			\xrightarrow{\ \xi_{O_{s_1},\ldots,O_{s_r}}\ }
			\mathcal O_W.
		\end{aligned}
	\]

	\emph{Restriction to the gallery.}
	By Lemma~\ref{lem:closed-exchange-pasting}(i), the complex
	$e^!N$ belongs to $\Czero(E_{\mathbf s})$.
	We apply Lemma~\ref{lem:localization-characterization}
	to $e^!N$ and the divisors $D'_j$. Since $ea_j=i_je_j$,
	the composition isomorphisms $\pi$ of
	Lemma~\ref{lem:analytic-coefficients}, shifted by
	\eqref{eq:dagger-definition}, give
	\[
		a_j^!e^!N
		\xrightarrow{\ \pi_{a_j,e}\ }
		(ea_j)^!N=(i_je_j)^!N
		\xrightarrow{\ \pi_{e_j,i_j}^{-1}\ }
		e_j^!i_j^!N=0.
	\]
	Hence the unit
	\[
		\rho_v(e^!N):e^!N\longrightarrow v_+v^!e^!N
	\]
	is an isomorphism.

	To compute $v^!e^!N$, we use the equality
	$ev=ue^\circ$ and the isomorphism $\mathrm{cst}_W$.
	As $e^\circ$ is a closed immersion of codimension $c_r$,
	we obtain
	\[
		\begin{aligned}
			\mathrm{cst}_{\mathbf s}:v^!e^!N
			&\xrightarrow{\ \pi_{v,e}\ }
			(ev)^!N=(ue^\circ)^!N\\
			&\xrightarrow{\ \pi_{e^\circ,u}^{-1}\ }
			e^{\circ\,!}u^!N\\
			&\xrightarrow{\ e^{\circ\,!}\mathrm{cst}_W\ }
			e^{\circ\,!}\mathcal O_W\\
			&=(e^{\circ\,\dagger}\mathcal O_W)[-c_r]\\
			&\xrightarrow{\ \mathrm{so}_{e^\circ}[-c_r]\ }
			\mathcal O_{U_{\mathbf s}}[-c_r],
		\end{aligned}
	\]
	where $\mathrm{so}_{e^\circ}$ is the isomorphism of
	Lemma~\ref{lem:analytic-coefficients}.

	Composing with $\rho_v$ and the shift isomorphism
	$\sigma_v$ of \eqref{eq:direct-shift}, we obtain
	\[
		\begin{aligned}
			\mathrm{loc}_{\mathbf s}
			&=\sigma_v\,v_+(\mathrm{cst}_{\mathbf s})\,
			\rho_v(e^!N):\\
			e^!N
			&\xrightarrow{\ \sim\ }
			(v_+\mathcal O_{U_{\mathbf s}})[-c_r].
		\end{aligned}
	\]
	In particular,
	$v_+\mathcal O_{U_{\mathbf s}}\in\Czero(E_{\mathbf s})$.

	\emph{The comparison.}
	We return to the kernels
	$R_{s_j}^-=(i_{s_j,+}M_j)[-1]$, which belong to
	$\mathscr H_{\rm geom}$ by
	Proposition~\ref{prop:intrinsic-open-triangles}, and put
	\[
		E=R_{s_1}^-\boxtimes\cdots\boxtimes R_{s_r}^-.
	\]
	Collecting the shifts by \eqref{eq:iterated-suspension}
	and exchanging the direct images with the exterior
	product by \eqref{eq:iterated-exterior-direct}, we define
	\[
		\mathrm{prod}_N
		=
		K_{i_{s_1},\ldots,i_{s_r}}(M_1,\ldots,M_r)[-r]\,
		\mathrm{su}_{-1,\ldots,-1}.
	\]
	Thus
	\[
		\begin{aligned}
			\mathrm{prod}_N:E
			&\xrightarrow{\ \mathrm{su}_{-1,\ldots,-1}\ }
			\Bigl(\mathop{\boxtimes}_j i_{s_j,+}M_j\Bigr)[-r]\\
			&\xrightarrow{\
			K_{i_{s_1},\ldots,i_{s_r}}(M_1,\ldots,M_r)[-r]\ }
			(F_+N)[-r].
		\end{aligned}
	\]

	In the recursive definition of $K_{i_{s_1},\ldots,i_{s_r}}$,
	the step from $m-1$ to $m$ factors is given by the comparison
	\[
		K_{F_{<m},i_{s_m}}(M_{\leq m-1},M_m),
		\qquad
		F_{<m}=i_{s_1}\times\cdots\times i_{s_{m-1}}.
	\]
	Since $F_{<m}$ and $i_{s_m}$ are projective and
	$M_{\leq m-1}$ and $M_m$ are bounded $0$-holonomic complexes,
	Lemma~\ref{lem:closed-exchange-pasting}(v) shows that
	each such comparison is an isomorphism. Hence
	$\mathrm{prod}_N$ is an isomorphism.

	Since $F$ is projective and $N\in\Czero(V)$, we have
	\[
		F_+N\in\Czero((X^2)^r),\qquad
		d_r^!F_+N\in\Czero(X^{r+1})
	\]
	by \cite[Proposition~4.11 and Corollary~4.9]{BodeHolonomic}
	and the boundedness results of
	Lemma~\ref{lem:bounded-diagrams}.
	Applying Lemma~\ref{lem:closed-exchange-pasting}(ii)
	to the right-hand Cartesian square, we obtain the
	isomorphism
	\[
		\mathsf B_{d_r,F}(N):
		k_+e^!N\xrightarrow{\ \sim\ }d_r^!F_+N.
	\]

	Finally, since $k$ is a closed immersion and
	$v_+\mathcal O_{U_{\mathbf s}}$ is a $\mathcal C$-complex,
	Lemma~\ref{lem:managable}(ii) gives the composition
	isomorphism
	\[
		u_{b_r,k}(v_+\mathcal O_{U_{\mathbf s}}):
		b_{r,+}k_+v_+\mathcal O_{U_{\mathbf s}}
		\xrightarrow{\ \sim\ }
		\beta_+v_+\mathcal O_{U_{\mathbf s}}.
	\]
	We define $\mathrm{gal}_{\mathbf s}$ as the composite
	\begin{equation}\label{eq:open-gallery-chain}
		\begin{aligned}
			\mathcal N_r(R_{s_r}^-,\ldots,R_{s_1}^-)
			&\xrightarrow{\ \mathrm{tm}_r^{-1}\ }
			(b_{r,+}d_r^!E)[c_r]\\
			&\xrightarrow{\ (b_{r,+}d_r^!\mathrm{prod}_N)[c_r]\ }
			\bigl(b_{r,+}d_r^!((F_+N)[-r])\bigr)[c_r]\\
			&\xrightarrow{\ (\sigma_{b_r}\,b_{r,+}\sigma^!_{d_r})[c_r]\ }
			(b_{r,+}d_r^!F_+N)[c_r-r]\\
			&\xrightarrow{\ (b_{r,+}\mathsf B_{d_r,F}(N)^{-1})[c_r-r]\ }
			(b_{r,+}k_+e^!N)[c_r-r]\\
			&\xrightarrow{\ (b_{r,+}k_+\mathrm{loc}_{\mathbf s})[c_r-r]\ }
			\bigl(b_{r,+}k_+((v_+\mathcal O_{U_{\mathbf s}})[-c_r])
			\bigr)[c_r-r]\\
			&\xrightarrow{\ (\sigma_{b_r}\,b_{r,+}\sigma_k)[c_r-r]\ }
			(b_{r,+}k_+v_+\mathcal O_{U_{\mathbf s}})[-r]\\
			&\xrightarrow{\ u_{b_r,k}(v_+\mathcal O_{U_{\mathbf s}})[-r]\ }
			(\beta_+v_+\mathcal O_{U_{\mathbf s}})[-r],
		\end{aligned}
	\end{equation}
	where $\mathcal N_r$ is the simultaneous product of
	Lemma~\ref{lem:simultaneous-integration},
	$\mathrm{tm}_r$ is the isomorphism
	\eqref{eq:simultaneous-model-transport} of
	Lemma~\ref{lem:correspondence-products}(iv), and
	$\sigma^!_{d_r}$ is that of \eqref{eq:inverse-shift}.

	Each arrow in \eqref{eq:open-gallery-chain} is an
	isomorphism, and their composite gives the desired
	isomorphism
	\[
		\mathrm{gal}_{\mathbf s}:
		\mathcal N_r(R_{s_r}^-,\ldots,R_{s_1}^-)
		\xrightarrow{\ \sim\ }
		(\beta_+v_+\mathcal O_{U_{\mathbf s}})[-r].
	\]
	
	\begin{theorem}[Convolution of costandard kernels]
		\label{thm:open-gallery-comparison}
		Let $\mathbf s$, $v$ and $\beta$ be as in the construction above.  For
		every parenthesization $P$
		of $\star$ on $R_{s_r}^-,\ldots,R_{s_1}^-$ there is an
		isomorphism in $\mathscr D_{\rm amb}(X^2)$
		\begin{equation}\label{eq:open-gallery-comparison}
			\mathrm{gal}_P=\mathrm{gal}_{\mathbf s}\,c_P:
			\star_P(R_{s_r}^-,\ldots,R_{s_1}^-)
			\xrightarrow{\ \sim\ }(\beta_+v_+\mathcal O_{U_{\mathbf s}})[-r],
		\end{equation}
		with $c_P$ of Lemma~\ref{lem:simultaneous-integration} and
		$\mathrm{gal}_{\mathbf s}$ the composite \eqref{eq:open-gallery-chain}.  For every composite $f:\star_P\to\star_{P'}$ of components of
		the associator $\mathsf a$ of
		Theorem~\ref{thm:monoidal-geometric-action} whiskered by identities,
		$\mathrm{gal}_{P'}f=\mathrm{gal}_P$.  The partial side-change
		$\operatorname{SC}_0(\mathrm{gal}_P)$ is an isomorphism for both
		endpoint actions (Lemma~\ref{lem:partial-sidechange}).
	\end{theorem}
	\begin{proof}
		The
		comparison \eqref{eq:open-gallery-chain} is made on the gallery
		and uses only the word $\mathbf s$.  Each of its arrows is an
		isomorphism.  The shift $[-c_r]$ from localization
		combines with $[c_r-r]$ to give $[-r]$.  The parenthesization
		enters only through $c_P$, which is invertible by
		Lemma~\ref{lem:simultaneous-integration}.  Thus $\mathrm{gal}_P$
		is an isomorphism.  For $f$ as in the statement,
		Theorem~\ref{thm:monoidal-geometric-action} gives $c_{P'}f=c_P$,
		and we obtain
		\[
		\mathrm{gal}_{P'}f=\mathrm{gal}_{\mathbf s}\,c_{P'}f
		=\mathrm{gal}_{\mathbf s}\,c_P=\mathrm{gal}_P .
		\]
		The last assertion is Lemma~\ref{lem:partial-sidechange} applied to
		$\mathrm{gal}_P$.
	\end{proof}
	
	For a reduced word, the endpoint map identifies the open gallery
	with the corresponding Bruhat orbit. We use this identification
	to compare the direct images associated with different reduced
	expressions of the same element of the Weyl group.
	For sheaves on flag varieties the corresponding length additivity is
	\cite[Section~2.2, Fact~(a)]{BBMTilting} for the Radon transforms and
	\cite[Lemma~3.2.2]{BezrukavnikovYun} for $B$-equivariant standard and
	costandard sheaves. The proof of the latter rests on the isomorphism
	$Bw_1B\times^BBw_2B/B\simeq Bw_1w_2B/B$ for
	$\ell(w_1w_2)=\ell(w_1)+\ell(w_2)$, which plays the role of
	Lemma~\ref{lem:open-gallery-orbit}.

	Let $\mathbf s=(s_1,\ldots,s_r)$ be a reduced expression of
	$w\neq1$, so that $r=\ell(w)$. By
	Lemma~\ref{lem:open-gallery-orbit}, the endpoint map
	$\beta=\beta_{\mathbf s}$ restricts to an isomorphism
	$\beta^\circ:U_{\mathbf s}\xrightarrow{\sim}O_w$, and we have
	the commutative square
	\[
		\begin{tikzcd}
			U_{\mathbf s}\arrow[r,"v"]
			\arrow[d,"\beta^\circ"',"\sim"]
			&E_{\mathbf s}\arrow[d,"\beta"]\\
			O_w\arrow[r,"\jmath_w"']
			&X^2.
		\end{tikzcd}
	\]
	We first transport the constant connection along $\beta^\circ$.
	Applying Lemma~\ref{lem:iso-operations}(i) to
	$\beta^{\circ\,-1}$ and using the identification $\mathrm{so}$ of
	Lemma~\ref{lem:analytic-coefficients}, we obtain
	\[
		\mathrm{tp}_{\beta^\circ}:
		\beta^\circ_+\mathcal O_{U_{\mathbf s}}
		\xrightarrow{\ \sim\ }
		(\beta^{\circ\,-1})^\dagger\mathcal O_{U_{\mathbf s}}
		\xrightarrow{\ \mathrm{so}_{\beta^{\circ\,-1}}\ }
		\mathcal O_{O_w}.
	\]

	By Lemma~\ref{lem:gallery-geometry}, the complement of
	$U_{\mathbf s}$ in $E_{\mathbf s}$ is the finite union of the
	smooth divisors $D'_j$. Thus $v$ satisfies (M2) of
	Lemma~\ref{lem:managable}. Since the integrable connection
	$\mathcal O_{U_{\mathbf s}}$ is $0$-holonomic by
	\cite[Proposition~4.3]{BodeHolonomic}, it is a
	$\mathcal C$-complex, and Lemma~\ref{lem:managable}(ii)
	gives the composition isomorphism
	\[
		u_{\beta,v}(\mathcal O_{U_{\mathbf s}}):
		\beta_+v_+\mathcal O_{U_{\mathbf s}}
		\xrightarrow{\ \sim\ }
		(\beta v)_+\mathcal O_{U_{\mathbf s}}.
	\]
	Similarly, since $\beta^\circ$ is an isomorphism,
	Lemma~\ref{lem:iso-operations}(ii) gives
	\[
		u_{\jmath_w,\beta^\circ}(\mathcal O_{U_{\mathbf s}}):
		(\jmath_w)_+\beta^\circ_+\mathcal O_{U_{\mathbf s}}
		\xrightarrow{\ \sim\ }
		(\jmath_w\beta^\circ)_+\mathcal O_{U_{\mathbf s}}.
	\]

	Using the equality $\beta v=\jmath_w\beta^\circ$, we define,
	for every parenthesization $P$, the composite
	\begin{equation}\label{eq:open-reduced-word}
		\begin{aligned}
			\mathrm{red}_{\mathbf s,P}:
			\star_P(R_{s_r}^-,\ldots,R_{s_1}^-)
			&\xrightarrow{\ \mathrm{gal}_P\ }
			(\beta_+v_+\mathcal O_{U_{\mathbf s}})[-r]\\
			&\xrightarrow{\
			u_{\beta,v}(\mathcal O_{U_{\mathbf s}})[-r]\ }
			\bigl((\jmath_w\beta^\circ)_+
			\mathcal O_{U_{\mathbf s}}\bigr)[-r]\\
			&\xrightarrow{\
			u_{\jmath_w,\beta^\circ}
			(\mathcal O_{U_{\mathbf s}})^{-1}[-r]\ }
			\bigl((\jmath_w)_+
			\beta^\circ_+\mathcal O_{U_{\mathbf s}}\bigr)[-r]\\
			&\xrightarrow{\
			(\jmath_w)_+(\mathrm{tp}_{\beta^\circ})[-r]\ }
			\bigl((\jmath_w)_+\mathcal O_{O_w}\bigr)[-r],
		\end{aligned}
	\end{equation}
	where $\mathrm{gal}_P$ is the isomorphism of
	Theorem~\ref{thm:open-gallery-comparison}. As $r=\ell(w)$,
	the target depends only on $w$, and we put
	\[
		K^-_w
		=\bigl((\jmath_w)_+\mathcal O_{O_w}\bigr)[-\ell(w)].
	\]

	\begin{corollary}[Reduced expressions and positive braid isomorphisms]
		\label{cor:positive-open-braid}
		\begin{enumerate}
			\item[(i)]
			Let $\mathbf s$ be a reduced expression of $w\neq1$,
			with $v$, $\beta$ and $\beta^\circ$ as above.
			For every parenthesization $P$, the composite
			\eqref{eq:open-reduced-word} is an isomorphism
			\[
				\mathrm{red}_{\mathbf s,P}:
				\star_P(R_{s_r}^-,\ldots,R_{s_1}^-)
				\xrightarrow{\ \sim\ }K^-_w
			\]
			in $\mathscr D_{\rm amb}(X^2)$, and
			$K^-_w\in\mathscr H_{\rm geom}$.
			Moreover,
			\[
				\mathrm{red}_{\mathbf s,P'}f
				=\mathrm{red}_{\mathbf s,P}
			\]
			for every $f:\star_P\to\star_{P'}$ as in
			Theorem~\ref{thm:open-gallery-comparison}.

			\item[(ii)]
			Let $s\neq t$ be simple reflections, let $m_{st}$
			be the order of $st$, and let
			$\mathbf s^{st}=(s,t,s,\ldots)$ and
			$\mathbf s^{ts}=(t,s,t,\ldots)$ be the alternating
			words of length $m_{st}$, with letters $s_j^{st}$
			and $s_j^{ts}$, respectively. They are reduced
			expressions of the same element of the Weyl group,
			and for every pair of parenthesizations $P,P'$ we
			have the isomorphism
			\[
				\begin{aligned}
					\mathrm{brd}^{st}_{P,P'}
					&=\mathrm{red}_{\mathbf s^{ts},P'}^{-1}\,
					\mathrm{red}_{\mathbf s^{st},P}:\\
					\star_P(R_{s^{st}_{m_{st}}}^-,\ldots,
					R_{s^{st}_1}^-)
					&\xrightarrow{\ \sim\ }
					\star_{P'}(R_{s^{ts}_{m_{st}}}^-,\ldots,
					R_{s^{ts}_1}^-).
				\end{aligned}
			\]

			\item[(iii)]
			The partial side-changes
			$\operatorname{SC}_0(\mathrm{red}_{\mathbf s,P})$
			and $\operatorname{SC}_0(\mathrm{brd}^{st}_{P,P'})$
			are isomorphisms compatible with both endpoint actions.
		\end{enumerate}
	\end{corollary}
	\begin{proof}
		\emph{(i).}
		Each arrow in \eqref{eq:open-reduced-word} is an
		isomorphism, so their composite
		$\mathrm{red}_{\mathbf s,P}$ is an isomorphism.

		By Proposition~\ref{prop:intrinsic-open-triangles},
		the kernels $R_{s_j}^-$ belong to $\mathscr H_{\rm geom}$.
		Since $\mathscr H_{\rm geom}$ is closed under $\star$
		(Theorem~\ref{thm:monoidal-geometric-action}), we have
		\[
			\star_P(R_{s_r}^-,\ldots,R_{s_1}^-)
			\in\mathscr H_{\rm geom}.
		\]
		The subcategory $\mathscr H_{\rm geom}$ being thick,
		the isomorphism $\mathrm{red}_{\mathbf s,P}$ gives
		$K^-_w\in\mathscr H_{\rm geom}$.

		Only the first arrow of \eqref{eq:open-reduced-word}
		depends on $P$. Writing $\mathrm{red}_{\mathbf s,P}
		=\gamma_{\mathbf s}\,\mathrm{gal}_P$, with
		$\gamma_{\mathbf s}$ the composite of the remaining
		three arrows, we obtain
		\[
			\begin{aligned}
				\mathrm{red}_{\mathbf s,P'}f
				&=\gamma_{\mathbf s}\,\mathrm{gal}_{P'}f\\
				&=\gamma_{\mathbf s}\,\mathrm{gal}_P\\
				&=\mathrm{red}_{\mathbf s,P},
			\end{aligned}
		\]
		where the second equality is that of
		Theorem~\ref{thm:open-gallery-comparison}.

		\emph{(ii).}
		Let $W_{\{s,t\}}=\langle s,t\rangle$ be the standard
		parabolic subgroup generated by $s$ and $t$. By
		\cite[Proposition~2.4.1(i)]{BjornerBrenti}, it is a
		Coxeter group of type $I_2(m_{st})$. Its longest element
		$w_{st}$ admits the two alternating reduced expressions
		\[
			w_{st}
			=s^{st}_1\cdots s^{st}_{m_{st}}
			=s^{ts}_1\cdots s^{ts}_{m_{st}}
		\]
		by \cite[Example~1.2.7]{BjornerBrenti}.
		Indeed, writing $m=m_{st}$, the empty word, the two alternating
		words of each length from $1$ to $m-1$ and one word of length $m$
		exhaust the group by cancellation and the braid relation.
		Since the group has order $2m$, these representatives are distinct.
		In particular neither alternating word of length $m$ can shorten.

		Moreover, the length function of $W_{\{s,t\}}$ is the
		restriction of the length function of the Weyl group
		(\cite[Proposition~2.4.1(ii)]{BjornerBrenti}), so that
		\[
			\ell(w_{st})
			=\ell_{\{s,t\}}(w_{st})
			=m_{st}.
		\]
		Thus both words are reduced in $W$.

		Applying (i) to each expression, we obtain the
		isomorphisms
		\[
			\begin{aligned}
				\mathrm{red}_{\mathbf s^{st},P}:
				\star_P(R_{s^{st}_{m_{st}}}^-,\ldots,
				R_{s^{st}_1}^-)
				&\xrightarrow{\ \sim\ }K^-_{w_{st}},\\
				\mathrm{red}_{\mathbf s^{ts},P'}:
				\star_{P'}(R_{s^{ts}_{m_{st}}}^-,\ldots,
				R_{s^{ts}_1}^-)
				&\xrightarrow{\ \sim\ }K^-_{w_{st}}.
			\end{aligned}
		\]
		The composite of the first with the inverse of the
		second is $\mathrm{brd}^{st}_{P,P'}$.

		\emph{(iii).}
		By Lemma~\ref{lem:partial-sidechange}, the partial
		side-change is a functor with values in complexes
		endowed with the two endpoint actions. Applying it
		to the isomorphisms constructed in (i) and (ii)
		gives the assertion.
	\end{proof}
	
	\subsection{Standard galleries and transverse localization}
	\label{subsec:standard-galleries}
	Suppose first that we have a reduced expression of $w$.  Applying
	Theorem~\ref{thm:open-inverses} to the reversed word, we can
	identify the product of the $R_{s_j}^+$ with an inverse of the
	costandard kernel of $w^{-1}$, as in \eqref{eq:standard-reduced}.
	We would also like to describe this product on the open gallery,
	even when the word is not reduced.
	
	To this end we will compare the successive extraordinary
	extensions from the simple orbits with the extraordinary extension
	from $U_{\mathbf s}$.  Passing from ordinary to extraordinary
	extensions introduces a duality on either side of the inverse
	image by the matching diagonal.  It is here that we will use
	the transversality of the boundary divisors and the comparison
	morphisms of Section~\ref{subsec:normal-duality}.
	
	Let us consider a smooth closed subspace $T$ of a smooth space
	$V$ with a simple normal crossings divisor. At a point of $T$,
	if $z_j=0$ are the local equations of the divisors through
	that point, we need the differentials of the restrictions $z_j|_T$
	to be linearly independent there. Indeed, their common kernel
	is the tangent space of the intersection in $T$. This explains
	why we impose the dimension condition on all the intersections.
	\begin{theorem}[Transverse localization and exterior products]
		\label{thm:localization-cubes}
		Let $e:T\hookrightarrow V$ be a closed immersion of smooth spaces
		of codimension $c$, and let $D_1,\ldots,D_r$ be smooth divisors on $V$
		with simple normal crossings. For $J\subseteq\{1,\ldots,r\}$ put
		$D_J=\bigcap_{j\in J}D_j$ and $T_J=T\times_VD_J$, and suppose that each
		nonempty $T_J$ is smooth of codimension $|J|$ in $T$. For an open
		immersion $\jmath:Y^\circ\hookrightarrow Y$ of smooth spaces put
		$\jmath_!=\mathbb D_Y\jmath_+\mathbb D_{Y^\circ}$, and identify
		$\jmath^!$ with $\jmath^\dagger$ by
		Lemma~\ref{lem:open-operations}(i). For
		$S\subseteq\{1,\ldots,r\}$ let
		$u_S:W_S=V\setminus\bigcup_{j\in S}D_j\hookrightarrow V$ and
		$v_S:U_S=T\cap W_S\hookrightarrow T$ be the inclusions, and put
		\[
		A_S=u_{S,+}\mathcal O_{W_S},\qquad
		\eta_S=u_{S,+}(\mathrm{so}_{u_S})\,\rho_{u_S}(\mathcal O_V):
		\mathcal O_V\longrightarrow u_{S,+}u_S^!\mathcal O_V
		\longrightarrow A_S,
		\]
		with $\rho$ as in \eqref{eq:open-unit} and $\mathrm{so}$ as in
		\eqref{eq:dagger-coherence}; define $A'_S$ and
		$\eta'_S:\mathcal O_T\to A'_S$ on $T$ in the same way with $v_S$. For
		$S=\{1,\ldots,r\}$ drop the index: $u:W\hookrightarrow V$,
		$v:U\hookrightarrow T$, $A$, $\eta$, $A'$, $\eta'$.
		\begin{enumerate}[label=(\roman*)]
			\item The objects $A_S$ and $u_{S,!}\mathcal O_{W_S}$ lie in
			$\Czero(V)$, and $e^\dagger A_S$ and
			$e^\dagger u_{S,!}\mathcal O_{W_S}$ lie in $\Czero(T)$. Moreover
			$A_S\in\mathcal K_e$, and $\mathrm{du}_{e,A_S}$ is an isomorphism
			(Lemma~\ref{lem:unshifted-duality-comparison}). For
			$S\subseteq S'$ there is a unique morphism
			$\ell_{S,S'}:A_S\to A_{S'}$ with $\ell_{S,S'}\eta_S=\eta_{S'}$; define
			$\ell'_{S,S'}:A'_S\to A'_{S'}$ on $T$ in the same way.
			\item There is a unique morphism $b_S:e^\dagger A_S\to A'_S$ with
			\[
			b_S\,e^\dagger(\eta_S)=\eta'_S\,\mathrm{so}_e .
			\]
			It is an isomorphism, and
			$b_{S'}\,e^\dagger(\ell_{S,S'})=\ell'_{S,S'}\,b_S$ for
			$S\subseteq S'$.
			\item With $\mathrm{sd}$ as in \eqref{eq:constant-self-duality}, put
			$\mathrm{ds}_S=\mathbb D_Vu_{S,+}(\mathrm{sd}_{W_S}):
			u_{S,!}\mathcal O_{W_S}\to\mathbb D_VA_S$, define $\mathrm{ds}'_S$ on $T$ in
			the same way, and put
			\[
			d_S=e^\dagger(\mathrm{ds}_S)^{-1}\,\mathrm{du}_{e,A_S}\,\mathbb D_T(b_S)\,
			\mathrm{ds}'_S:
			v_{S,!}\mathcal O_{U_S}\longrightarrow
			e^\dagger u_{S,!}\mathcal O_{W_S}.
			\]
			Then $\mathrm{ds}_S$, $\mathrm{ds}'_S$ and $d_S$ are isomorphisms. With the
			dual units
			$\eta^!_S=\mathrm{sd}_V^{-1}\,\mathbb D_V(\eta_S)\,\mathrm{ds}_S:
			u_{S,!}\mathcal O_{W_S}\to\mathcal O_V$, the dual localization maps
			$\ell^!_{S,S'}=\mathrm{ds}_S^{-1}\,\mathbb D_V(\ell_{S,S'})\,\mathrm{ds}_{S'}:
			u_{S',!}\mathcal O_{W_{S'}}\to u_{S,!}\mathcal O_{W_S}$, and their
			analogues $\eta'^!_S$, $\ell'^!_{S,S'}$ on $T$, one has
			\[
			\mathrm{so}_e\,e^\dagger(\eta^!_S)\,d_S=\eta'^!_S,\qquad
			e^\dagger(\ell^!_{S,S'})\,d_{S'}=d_S\,\ell'^!_{S,S'} .
			\]
			For $S=\{1,\ldots,r\}$, $b$ and $d^{-1}$ are isomorphisms
			\begin{equation}\label{eq:transverse-localization-C}
				e^\dagger u_+\mathcal O_W\simeq v_+\mathcal O_U,
				\qquad e^\dagger u_!\mathcal O_W\simeq v_!\mathcal O_U.
			\end{equation}
			\item Parts (iv) and (v) do not involve $e$. Let
			$\widetilde D_1,\ldots,\widetilde D_{\widetilde r}$ be smooth
			divisors with simple normal crossings on a smooth space
			$\widetilde V$, with complement
			$\widetilde u:\widetilde W\hookrightarrow\widetilde V$,
			$B=\widetilde u_+\mathcal O_{\widetilde W}$ and
			$\widetilde\eta:\mathcal O_{\widetilde V}\to B$ as above. Define
			$\eta_{u\times\widetilde u}:\mathcal O_{V\times\widetilde V}\to
			(u\times\widetilde u)_+\mathcal O_{W\times\widetilde W}$ in the same
			way, use the notation $\mathrm{ds}$, $\eta^!$ of (iii) for $u$,
			$\widetilde u$ and $u\times\widetilde u$, and let
			$\xi_{V,\widetilde V}:\mathcal O_V\boxtimes\mathcal O_{\widetilde V}
			\xrightarrow{\sim}\mathcal O_{V\times\widetilde V}$ be the
			identification of Lemmas~\ref{lem:exterior-toolkit}
			and~\ref{lem:analytic-coefficients}. There is a unique morphism
			$\mathrm{kn}:A\boxtimes B\to(u\times\widetilde u)_+
			\mathcal O_{W\times\widetilde W}$ with
			\[
			\mathrm{kn}\,(\eta\boxtimes\widetilde\eta)
			=\eta_{u\times\widetilde u}\,\xi_{V,\widetilde V},
			\]
			and it is an isomorphism. The comparison $\mathrm{du}_{\boxtimes,A,B}$ is an
			isomorphism, and so is
			\[
			\mathrm{kn}^!=(\mathrm{ds}\boxtimes\widetilde{\mathrm{ds}})^{-1}\,
			\mathrm{du}_{\boxtimes,A,B}\,\mathbb D_{V\times\widetilde V}(\mathrm{kn})\,
			\mathrm{ds}_{u\times\widetilde u}:
			(u\times\widetilde u)_!\mathcal O_{W\times\widetilde W}
			\longrightarrow
			u_!\mathcal O_W\boxtimes\widetilde u_!\mathcal O_{\widetilde W};
			\]
			it satisfies
			$(\eta^!\boxtimes\widetilde\eta^!)\,\mathrm{kn}^!
			=\xi_{V,\widetilde V}^{-1}\,\eta^!_{u\times\widetilde u}$.
			\item Let $V_1,\ldots,V_m$ carry configurations as in (iv), with
			complements $u_i:W_i\hookrightarrow V_i$ and
			$P_i=u_{i,+}\mathcal O_{W_i}$; exterior products are bracketed from the
			left. The divisors pulled back from the factors form such a
			configuration on $\prod_{i<k}V_i$, with complement
			$\prod_{i<k}W_i$. For $2\leq k\leq m$ let $\mathrm{kn}_k$ be the
			isomorphism of (iv) for this configuration and the one on $V_k$, and
			put $\mathrm{Kn}_1=1$,
			$\mathrm{Kn}_k=\mathrm{kn}_k(\mathrm{Kn}_{k-1}\boxtimes1)$, $\mathrm{du}^{(1)}=1$ and
			$\mathrm{du}^{(k)}=(\mathrm{du}^{(k-1)}\boxtimes1)\,
			\mathrm{du}_{\boxtimes,\boxtimes_{i<k}P_i,P_k}$. Then
			\[
			\mathrm{Kn}_m:\mathop{\boxtimes}_{i\leq m}P_i\longrightarrow
			\Bigl(\prod_iu_i\Bigr)_+\mathcal O_{\prod_iW_i},\qquad
			\mathrm{du}^{(m)}:\mathbb D_{\prod_iV_i}\Bigl(\mathop{\boxtimes}_{i\leq m}P_i\Bigr)
			\longrightarrow\mathop{\boxtimes}_{i\leq m}\mathbb D_{V_i}P_i
			\]
			are isomorphisms, and so is, with $\mathrm{ds}_i$ the map $\mathrm{ds}$ of
			(iii) for $u_i$,
			\begin{align*}
				&\mathrm{Kn}^!_m=\Bigl(\mathop{\boxtimes}_i\mathrm{ds}_i\Bigr)^{-1}\mathrm{du}^{(m)}\,
				\mathbb D_{\prod_iV_i}(\mathrm{Kn}_m)\,\mathrm{ds}_{\prod_iu_i}: \\
				&\quad \Bigl(\prod_iu_i\Bigr)_!\mathcal O_{\prod_iW_i}\longrightarrow
				\mathop{\boxtimes}_{i\leq m}u_{i,!}\mathcal O_{W_i}.
			\end{align*}
		\end{enumerate}
	\end{theorem}
	\begin{proof}
		Let us first compare the ordinary extensions. We shall see
		that the unit for $u_S$ pulls back to a localization on $T$.
		To pass to the extraordinary extensions we will then examine
		the comparison with duality on the intersections $D_J$.

		\emph{Extension along an open immersion.} Let
		$\jmath:Y^\circ\hookrightarrow Y$ be open and suppose that
		$\rho_\jmath(Z)$ is invertible. By the adjunction of
		Lemma~\ref{lem:open-operations}(i) we have
		\[
		 \operatorname{Hom}(X,Z)
		 \xrightarrow[\sim]{\ \jmath^!\ }
		 \operatorname{Hom}(\jmath^!X,\jmath^!Z).
		\]
		Indeed, the inverse sends $a$ to
		$\rho_\jmath(Z)^{-1}\jmath_+(a)\rho_\jmath(X)$.
		Thus, if $\psi:X'\to X$ becomes invertible on $Y^\circ$,
		every $\gamma:X'\to Z$ factors uniquely as $f\psi$, with
		\[
		 f=\rho_\jmath(Z)^{-1}
		 \jmath_+\bigl(\jmath^!(\gamma)(\jmath^!\psi)^{-1}\bigr)
		 \rho_\jmath(X).
		\]
		In particular $f$ is invertible if $\rho_\jmath(X)$ and
		$\jmath^!\gamma$ are. The counit $\epsilon^\circ_\jmath$
		is invertible. The triangle identities therefore give
		\[
		 \rho_\jmath(\jmath_+N)=\jmath_+(\epsilon^\circ_\jmath(N))^{-1},
		 \qquad
		 \jmath^!\eta_\jmath
		 =\epsilon^\circ_\jmath(\mathcal O_{Y^\circ})^{-1}\mathrm{so}_\jmath,
		\]
		where $\eta_\jmath=\jmath_+(\mathrm{so}_\jmath)
		\rho_\jmath(\mathcal O_Y)$.

		For $S\subseteq S'$ write $u_{S'}=u_Sw_{S,S'}$. By
		Lemma~\ref{lem:open-operations}(ii),
		$A_{S'}\simeq u_{S,+}w_{S,S',+}\mathcal O_{W_{S'}}$.
		Thus $\rho_{u_S}(A_{S'})$ is invertible. Taking
		$\psi=\eta_S$ and $\gamma=\eta_{S'}$ gives $\ell_{S,S'}$
		of (i). On $T$ the same construction gives $\ell'_{S,S'}$.
		For $S\subseteq S'\subseteq S''$, uniqueness gives
		$\ell_{S',S''}\ell_{S,S'}=\ell_{S,S''}$ and the analogous
		identity on $T$.

		\emph{Ordinary localization.} Let $M\in\Czero(V)$ with
		$\rho_{u_S}(M)$ invertible. Put $L=e^\dagger M=e^!M[c]$,
		which belongs to $\Czero(T)$ by
		Lemma~\ref{lem:closed-exchange-pasting}(i). Consider the
		localization triangle
		\[
		 C\longrightarrow L\xrightarrow{\ \rho_{v_S}(L)\ }
		 v_{S,+}v_S^!L\longrightarrow C[1].
		\]
		By Lemma~\ref{lem:open-operations}(iii) and
		\cite[Corollary~4.13]{BodeHolonomic} the first term is
		$0$-holonomic. It is bounded by the triangle and
		Lemma~\ref{lem:open-amplitude}(ii), since $v_S^!$ is restriction.
		Moreover $v_S^!C=0$ by the triangle identity for $v_S$.

		Write $e_S:U_S\hookrightarrow W_S$ for the restriction of $e$.
		If $U_S$ is empty, $u_S^!e_+C=0$ since $e_+C$ is supported
		on $T$. Otherwise, in the Cartesian square $ev_S=u_Se_S$
		all four spaces are smooth,
		$e$ is projective and $u_S^!e_+C$ is a $\mathcal C$-complex
		by Lemma~\ref{lem:closed-exchange-pasting}(i) and restriction.
		Hence \cite[Theorem~4.10]{BodeHolonomic} gives
		\[
		 u_S^!e_+C\simeq e_{S,+}v_S^!C=0.
		\]
		Using $M\simeq u_{S,+}u_S^!M$ and $L[q]=e^!(M[c+q])$, for every
		integer $q$ the adjunction $e_+\dashv e^!$ on $0$-holonomic complexes
		of Lemma~\ref{lem:closed-exchange-pasting}(i) and the open adjunction
		now give
		\begin{align*}
		 \operatorname{Hom}(C,L[q])
		 &\simeq\operatorname{Hom}(e_+C,M[c+q])\\
		 &\simeq\operatorname{Hom}(u_S^!e_+C,u_S^!M[c+q])=0,\\
		 \operatorname{Hom}(C,v_{S,+}v_S^!L[q])
		 &\simeq\operatorname{Hom}(v_S^!C,v_S^!L[q])=0 .
		\end{align*}
		Applying $\operatorname{Hom}(C,-)$ to the triangle gives
		$\operatorname{End}(C)=0$. Thus $\rho_{v_S}(e^\dagger M)$
		is an isomorphism.

		\emph{The comparison in (ii).} By
		\cite[Proposition~4.3 and Corollary~4.13]{BodeHolonomic}
		and Lemma~\ref{lem:open-amplitude}(ii), the localizations
		$A_S$ and $A'_S$ belong to $\Czero(V)$ and $\Czero(T)$,
		respectively. Applying the preceding argument to $M=A_S$
		we obtain the invertibility of $\rho_{v_S}(e^\dagger A_S)$.
		By Lemma~\ref{lem:analytic-coefficients} we have a natural
		isomorphism
		\[
		 k_S=\pi_{e_S,u_S}^{-1}\pi_{v_S,e}:
		 v_S^\dagger e^\dagger\xrightarrow{\sim}e_S^\dagger u_S^\dagger.
		\]
		Under this identification $v_S^!e^\dagger(\eta_S)$ corresponds
		to $e_S^\dagger(u_S^!\eta_S)$, which is invertible.
		Extension along $v_S$ with $\psi=e^\dagger\eta_S$ and
		$\gamma=\eta'_S\mathrm{so}_e$ therefore gives the unique
		isomorphism $b_S$ of (ii). For $S\subseteq S'$ we have
		\begin{align*}
		 b_{S'}e^\dagger(\ell_{S,S'})e^\dagger(\eta_S)
		 &=b_{S'}e^\dagger(\eta_{S'})=\eta'_{S'}\mathrm{so}_e\\
		 &=\ell'_{S,S'}b_S e^\dagger(\eta_S).
		\end{align*}
		Since $v_{S'}$ factors through $v_S$, the restriction of
		$e^\dagger(\eta_S)$ to $U_{S'}$ is invertible. Uniqueness
		along $v_{S'}$ gives the required equality.

		\emph{The generators in (i).} Write $h_J:D_J\hookrightarrow V$,
		$H_J=h_{J,+}\mathcal O_{D_J}$, with
		$H_\varnothing=\mathcal O_V$ and $H_J=0$ for $D_J=\varnothing$.
		Let $\mathcal T_V$ be the full triangulated subcategory generated
		by the $H_J$ and closed under isomorphisms. By
		Lemma~\ref{lem:transverse-constant-normal}(iii) each $H_J$
		belongs to $\Czero(V)$ and $\mathbb D_VH_J\simeq H_J$.
		Thus $\mathcal T_V\subseteq\Czero(V)$, and exactness of
		$\mathbb D_V$ gives $\mathbb D_V\mathcal T_V\subseteq\mathcal T_V$.

		We claim that $A_S\in\mathcal T_V$. For a nonempty $D_J$,
		\cite[Corollary~4.13]{BodeHolonomic},
		\eqref{eq:dagger-definition} and $\mathrm{so}_{h_J}$ give
		\[
		 R\underline\Gamma_{D_J}\mathcal O_V
		 \simeq h_{J,+}h_J^!\mathcal O_V
		 \simeq H_J[-|J|].
		\]
		Both sides vanish for an empty intersection. Let
		$P=\bigcup_{a<n}D_{J_a}$ and $Q=D_{J_n}$. Then
		$P\cap Q=\bigcup_{a<n}D_{J_a\cup J_n}$. Applying the
		Mayer--Vietoris triangle of \cite[Proposition~3.3]{BodeHolonomic},
		\[
		 R\underline\Gamma_{P\cap Q}\mathcal O_V
		 \longrightarrow R\underline\Gamma_P\mathcal O_V\oplus
		 R\underline\Gamma_Q\mathcal O_V
		 \longrightarrow R\underline\Gamma_{P\cup Q}\mathcal O_V
		 \xrightarrow{+1},
		\]
		we obtain by induction on $n$ that local cohomology with
		support in any finite union of these intersections belongs to
		$\mathcal T_V$. The empty union gives zero. Taking the union
		of the $D_j$ for $j\in S$ and using the localization triangle
		of Lemma~\ref{lem:open-operations}(iii) proves the claim.

		\emph{Transversality.} Let $x\in T_J$ with residue field $k(x)$.
		Choose local equations $z_j$ for $D_j$, $j\in J$. The ideal of the fibre product
		$T_J$ in $T$ is generated by the $z_j|_T$. Thus
		\[
		 T_xT_J=\ker\bigl(T_xT\longrightarrow k(x)^J,\quad
		 v\longmapsto(d(z_j|_T)_x(v))_{j\in J}\bigr).
		\]
		Smoothness and the codimension hypothesis give this map
		rank $|J|$. Since the $dz_j$ identify $T_xV/T_xD_J$ with
		$k(x)^J$, we have $T_xT+T_xD_J=T_xV$.
		Lemma~\ref{lem:transverse-constant-normal}(i) now gives
		$H_J\in\mathcal K_e$ and the invertibility of
		$\mathrm{du}_{e,H_J}$. For $J=\varnothing$ this is also
		Lemma~\ref{lem:unshifted-duality-comparison}(iv).

		If $T_J=\varnothing$, then $e$ factors through $V\setminus D_J$.
		Both $H_J$ and $\mathbb D_VH_J$ restrict to zero there, so
		$e^\dagger H_J=e^\dagger\mathbb D_VH_J=0$ by
		Lemma~\ref{lem:analytic-coefficients}. Hence the same conclusions
		hold. By Lemma~\ref{lem:unshifted-duality-comparison}(v)
		the invertibility locus in $\mathcal K_e$ is thick. It follows
		that $\mathcal T_V\subseteq\mathcal K_e$ and
		$\mathrm{du}_{e,A_S}$ is invertible. Finally
		$\mathrm{ds}_S$ identifies $u_{S,!}\mathcal O_{W_S}$ with
		$\mathbb D_VA_S\in\mathcal T_V$, since $\mathrm{sd}_{W_S}$
		is invertible. Applying $e^\dagger=e^![c]$ and
		Lemma~\ref{lem:closed-exchange-pasting}(i) proves the remaining
		assertions of (i).

		\emph{Proof of (iii).} By Lemma~\ref{lem:unshifted-duality-comparison}(iv)
		we have the isomorphisms $\mathrm{sd}_{W_S}$ and $\mathrm{sd}_{U_S}$.
		It follows that $\mathrm{ds}_S$ and $\mathrm{ds}'_S$ are invertible.
		Since $b_S$ and $\mathrm{du}_{e,A_S}$ are isomorphisms, so is $d_S$.
		
		We next check the compatibility with the arrow to the constant
		connection.  Before dualizing, the arrow we need to follow is
		$\eta_S:\mathcal O_V\to A_S$.  By naturality of $\mathrm{du}_e$
		in part~(i) of the same lemma we have
		$e^\dagger(\mathbb D_V\eta_S)\,\mathrm{du}_{e,A_S}
		=\mathrm{du}_{e,\mathcal O_V}\,\mathbb D_T(e^\dagger\eta_S)$, and
		Lemma~\ref{lem:unshifted-duality-comparison}(iv) gives
		$\mathrm{du}_{e,\mathcal O_V}\,\mathbb D_T(\mathrm{so}_e)
		=e^\dagger(\mathrm{sd}_V)\,\mathrm{so}_e^{-1}\,\mathrm{sd}_T^{-1}$. Hence
		\begin{align*}
			\mathrm{so}_e\,e^\dagger(\eta^!_S)\,d_S
			&=\mathrm{so}_e\,e^\dagger(\mathrm{sd}_V)^{-1}\,
			e^\dagger(\mathbb D_V\eta_S)\,\mathrm{du}_{e,A_S}\,
			\mathbb D_T(b_S)\,\mathrm{ds}'_S\\
			&=\mathrm{so}_e\,e^\dagger(\mathrm{sd}_V)^{-1}\,\mathrm{du}_{e,\mathcal O_V}\,
			\mathbb D_T\bigl(b_S\,e^\dagger(\eta_S)\bigr)\,\mathrm{ds}'_S\\
			&=\mathrm{so}_e\,e^\dagger(\mathrm{sd}_V)^{-1}\,\mathrm{du}_{e,\mathcal O_V}\,
			\mathbb D_T(\mathrm{so}_e)\,\mathbb D_T(\eta'_S)\,\mathrm{ds}'_S\\
			&=\mathrm{sd}_T^{-1}\,\mathbb D_T(\eta'_S)\,\mathrm{ds}'_S
			=\eta'^!_S .
		\end{align*}
		Naturality of $\mathrm{du}_e$ applied to $\ell_{S,S'}$ and (ii) give
		\begin{align*}
			e^\dagger(\ell^!_{S,S'})\,d_{S'}
			&=e^\dagger(\mathrm{ds}_S)^{-1}\,e^\dagger(\mathbb D_V\ell_{S,S'})\,
			\mathrm{du}_{e,A_{S'}}\,\mathbb D_T(b_{S'})\,\mathrm{ds}'_{S'}\\
			&=e^\dagger(\mathrm{ds}_S)^{-1}\,\mathrm{du}_{e,A_S}\,
			\mathbb D_T\bigl(b_{S'}\,e^\dagger(\ell_{S,S'})\bigr)\,
			\mathrm{ds}'_{S'}\\
			&=e^\dagger(\mathrm{ds}_S)^{-1}\,\mathrm{du}_{e,A_S}\,\mathbb D_T(b_S)\,
			\mathbb D_T(\ell'_{S,S'})\,\mathrm{ds}'_{S'}
			=d_S\,\ell'^!_{S,S'} .
		\end{align*}
		
		\emph{Proof of (iv).} The divisors $D_j\times\widetilde V$
		and $V\times\widetilde D_k$ have simple normal crossings.
		Their intersections are $D_J\times\widetilde D_K$, of
		codimension $|J|+|K|$ when nonempty. Let us write
		$\widetilde h_K:\widetilde D_K\hookrightarrow\widetilde V$
		and $\widetilde H_K=\widetilde h_{K,+}\mathcal O_{\widetilde D_K}$.
		For nonempty strata the two closed immersions are projective.
		Thus Lemma~\ref{lem:closed-exchange-pasting}(v) gives
		\[
		\begin{aligned}
		 H_J\boxtimes\widetilde H_K
		 &\xrightarrow[\sim]{\ K_{h_J,\widetilde h_K}\ }
		 (h_J\times\widetilde h_K)_+
		 (\mathcal O_{D_J}\boxtimes\mathcal O_{\widetilde D_K})\\
		 &\xrightarrow[\sim]{\ (h_J\times\widetilde h_K)_+
		 \xi_{D_J,\widetilde D_K}\ }
		 (h_J\times\widetilde h_K)_+\mathcal O_{D_J\times\widetilde D_K}.
		\end{aligned}
		\]
		This is a closed constant image. If either stratum is empty
		the product is zero. Fixing $\widetilde H_K$ and using exactness
		in the first variable (Lemma~\ref{lem:geometric-exterior-admissibility}(ii))
		we obtain $A\boxtimes\widetilde H_K\in
		\mathcal T_{V\times\widetilde V}$. Fixing $A$ and arguing in
		the second variable gives
		\[
		 A\boxtimes B\in\mathcal T_{V\times\widetilde V}
		 \subseteq\Czero(V\times\widetilde V).
		\]

		Let $h_j=h_{\{j\}}$ and $\widetilde h_k=\widetilde h_{\{k\}}$.
		The units $\rho_u(A)$ and $\rho_{\widetilde u}(B)$ are invertible.
		By the converse following Lemma~\ref{lem:localization-characterization},
		$h_j^!A=0$ for every $j$ and $\widetilde h_k^!B=0$ for every $k$.
		The product inverse-image comparison $\mathsf p$ of
		\cite[Proposition~3.11]{BodeHolonomic} therefore gives
		\[
		(h_j\times1)^!(A\boxtimes B)\simeq h_j^!A\boxtimes B=0,
		\qquad
		(1\times\widetilde h_k)^!(A\boxtimes B)\simeq
		A\boxtimes\widetilde h_k^!B=0,
		\]
		so Lemma~\ref{lem:localization-characterization} makes
		$\rho_{u\times\widetilde u}(A\boxtimes B)$ invertible. Naturality of
		$\mathsf p$ in both variables gives
		\[
		(u\times\widetilde u)^!(\eta\boxtimes\widetilde\eta)
		=\mathsf p_{A,B}^{-1}\,
		(u^!\eta\boxtimes\widetilde u^!\widetilde\eta)\,
		\mathsf p_{\mathcal O_V,\mathcal O_{\widetilde V}},
		\]
		which is invertible. Extension along $u\times\widetilde u$, with
		$\psi=\eta\boxtimes\widetilde\eta$,
		$Z=(u\times\widetilde u)_+\mathcal O_{W\times\widetilde W}$ and
		$\gamma=\eta_{u\times\widetilde u}\xi_{V,\widetilde V}$, gives the
		unique $\mathrm{kn}$, and $\mathrm{kn}$ is invertible.
		
		Lemma~\ref{lem:transverse-constant-normal}(ii), with
		$h_\varnothing=1_V$ and $\widetilde h_\varnothing=1_{\widetilde V}$,
		makes $\mathrm{du}_{\boxtimes}$ invertible on every pair
		$(H_J,\widetilde H_K)$; when $D_J$ or $\widetilde D_K$ is empty, the
		pair contains $0$.  We apply
		Lemma~\ref{lem:unshifted-duality-comparison}(vi) twice.  Keeping
		$\widetilde H_K$ fixed, we obtain invertibility at
		$(A,\widetilde H_K)$ for every $K$.  We can now keep $A$ fixed
		and apply the same argument in the second variable to obtain
		invertibility at $(A,B)$.  It follows that $\mathrm{kn}^!$ is
		an isomorphism.  Naturality of $\mathrm{du}_\boxtimes$ in each variable gives
		$(\mathbb D_V\eta\boxtimes\mathbb D_{\widetilde V}\widetilde\eta)\,
		\mathrm{du}_{\boxtimes,A,B}
		=\mathrm{du}_{\boxtimes,\mathcal O_V,\mathcal O_{\widetilde V}}\,
		\mathbb D_{V\times\widetilde V}(\eta\boxtimes\widetilde\eta)$, and the normalization in
		Lemma~\ref{lem:unshifted-duality-comparison}(vi) gives
		$\mathrm{du}_{\boxtimes,\mathcal O_V,\mathcal O_{\widetilde V}}\,
		\mathbb D_{V\times\widetilde V}(\xi_{V,\widetilde V})
		=(\mathrm{sd}_V\boxtimes\mathrm{sd}_{\widetilde V})\,
		\xi_{V,\widetilde V}^{-1}\,\mathrm{sd}_{V\times\widetilde V}^{-1}$.
		Hence
		\begin{align*}
			(\eta^!\boxtimes\widetilde\eta^!)\,\mathrm{kn}^!
			&=(\mathrm{sd}_V\boxtimes\mathrm{sd}_{\widetilde V})^{-1}\,
			\mathrm{du}_{\boxtimes,\mathcal O_V,\mathcal O_{\widetilde V}}\,
			\mathbb D_{V\times\widetilde V}\bigl(\mathrm{kn}\,(\eta\boxtimes\widetilde\eta)\bigr)\,
			\mathrm{ds}_{u\times\widetilde u}\\
			&=(\mathrm{sd}_V\boxtimes\mathrm{sd}_{\widetilde V})^{-1}\,
			\mathrm{du}_{\boxtimes,\mathcal O_V,\mathcal O_{\widetilde V}}\,
			\mathbb D_{V\times\widetilde V}(\xi_{V,\widetilde V})\,
			\mathbb D_{V\times\widetilde V}(\eta_{u\times\widetilde u})\,\mathrm{ds}_{u\times\widetilde u}\\
			&=\xi_{V,\widetilde V}^{-1}\,\mathrm{sd}_{V\times\widetilde V}^{-1}\,
			\mathbb D_{V\times\widetilde V}(\eta_{u\times\widetilde u})\,\mathrm{ds}_{u\times\widetilde u}
			=\xi_{V,\widetilde V}^{-1}\,\eta^!_{u\times\widetilde u}.
		\end{align*}
		
		\emph{Proof of (v).} For $1\leq k\leq m$ put
		\[
		 U_k=\prod_{i\leq k}u_i,\qquad
		 A_k=U_{k,+}\mathcal O_{\prod_{i\leq k}W_i},\qquad
		 Q_k=\mathop{\boxtimes}_{i\leq k}P_i .
		\]
		The intersections on the product are products of intersections
		in the factors. Their codimensions add, so (i) for the identity
		immersion gives $A_k,U_{k,!}\mathcal O_{\prod_{i\leq k}W_i}
		\in\Czero(\prod_{i\leq k}V_i)$. Starting with $Q_1=A_1$ we obtain
		inductively
		\[
		 Q_k\xrightarrow[\sim]{\ \mathrm{Kn}_{k-1}\boxtimes1\ }
		 A_{k-1}\boxtimes P_k
		 \xrightarrow[\sim]{\ \mathrm{kn}_k\ }A_k .
		\]
		In particular each $Q_k$ is bounded and $0$-holonomic.

		Let us write $\mathbb D$ for duality on the respective products.
		Naturality in the first variable gives
		\begin{align*}
		 &\mathrm{du}_{\boxtimes,Q_{k-1},P_k}\,
		 \mathbb D(\mathrm{Kn}_{k-1}\boxtimes1)\\
		 &\qquad=(\mathbb D(\mathrm{Kn}_{k-1})\boxtimes1)\,
		 \mathrm{du}_{\boxtimes,A_{k-1},P_k}.
		\end{align*}
		The last factor is invertible by (iv). Hence the first factor
		on the left is invertible, and so is $\mathrm{du}^{(k)}$ by
		induction. Let $\mathrm{kn}^!_k$ be the comparison of (iv)
		for $U_{k-1}$ and $u_k$. Expanding
		$(\mathrm{Kn}^!_{k-1}\boxtimes1)\,\mathrm{kn}^!_k$ cancels
		$\mathrm{ds}_{U_{k-1}}$ with its inverse. The preceding
		naturality identity and the definition of $\mathrm{Kn}_k$
		then give
		\[
		 \mathrm{Kn}^!_1=1,\qquad
		 \mathrm{Kn}^!_k=(\mathrm{Kn}^!_{k-1}\boxtimes1)\,\mathrm{kn}^!_k .
		\]
		This proves (v). Applying the identity for the dual units in
		(iv) first to the last factor and the preceding block, and then
		successively to that block, we obtain
		\[
		 \Bigl(\mathop{\boxtimes}_{i\leq k}\eta^!_{u_i}\Bigr)\,
		 \mathrm{Kn}^!_k=\xi_{\leq k}^{-1}\eta^!_{U_k},
		\]
		where $\xi_{\leq 1}=1$ and
		$\xi_{\leq k}=\xi_{\prod_{i<k}V_i,V_k}(\xi_{\leq k-1}\boxtimes1)$.
		In particular the successive exterior products of the
		extraordinary extensions belong to
		$\Czero(\prod_{i\leq k}V_i)$, via $\mathrm{Kn}^!_k$.
	\end{proof}
	
	\begin{remark}[The shift in transverse duality]
		\label{rem:transverse-shift}
		Since $e^!=e^\dagger[-c]$, for $M\in\mathcal K_e$ the map
		$\mathrm{du}_{e,M}[c]$ gives
		\[
		\mathbb D_Te^!M=\mathbb D_T\bigl(e^\dagger M[-c]\bigr)
		\simeq(\mathbb D_Te^\dagger M)[c]
		\xrightarrow{\ \mathrm{du}_{e,M}[c]\ }(e^\dagger\mathbb D_VM)[c]
		=(e^!\mathbb D_VM)[2c],
		\]
		an isomorphism when $\mathrm{du}_{e,M}$ is one, for instance for $M=A_S$ by
		Theorem~\ref{thm:localization-cubes}(i). The isomorphism $d^{-1}$ of
		Theorem~\ref{thm:localization-cubes}(iii) gives
		\[
		e^!u_!\mathcal O_W=\bigl(e^\dagger u_!\mathcal O_W\bigr)[-c]
		\xrightarrow{\ d^{-1}[-c]\ }v_!\mathcal O_U[-c].
		\]
		Example~\ref{ex:self-restriction} shows that the codimension hypothesis of Theorem~\ref{thm:localization-cubes} cannot be omitted.
	\end{remark}
	
	\emph{Construction of $\mathrm{gal}^+_{\mathbf s}$.}  Let
	$\mathbf s=(s_1,\ldots,s_r)$ be a word in simple reflections,
	with $r\geq1$.  We return to the inclusion $v:U_{\mathbf s}\to E_{\mathbf s}$
	and the endpoint map $\beta=\beta_{\mathbf s}$ of the construction
	before Theorem~\ref{thm:open-gallery-comparison}.  Put
	$v_!=\mathbb D_{E_{\mathbf s}}v_+\mathbb D_{U_{\mathbf s}}$.
	We read compositions from right to left.
	
	We keep the notation of the paragraph \emph{Spaces} before
	Theorem~\ref{thm:open-gallery-comparison} for $V$, $W$ and the maps
	$u$, $F$, $e$, $k$, $d_r$, $b_r$.  In particular we identify the
	divisors $D_j$ with their images $i_j(D_j)\subset V$ and write
	$D'_j=E_{\mathbf s}\times_VD_j$.  Recall that the codimension of
	the matching immersion is $c_r=(r-1)n$, the square $Fe=d_rk$ is
	Cartesian, $\beta=b_rk$ is projective and $e^{-1}(W)=U_{\mathbf s}$.
	
	\emph{Transverse hypotheses.}  On each $Z_{s_j}$ we have a
	single smooth divisor $\delta_{s_j}(X)$ with complementary open
	immersion $j_{s_j}$.  This is the case of one divisor in
	Theorem~\ref{thm:localization-cubes}.  Since $D_j$ is the inverse
	image of $\delta_{s_j}(X)$ by the $j$th projection, the divisors
	$D_1,\ldots,D_r$ on $V$ are those of
	Theorem~\ref{thm:localization-cubes}(v), with complement
	$u:W\hookrightarrow V$.  For $J\subseteq\{1,\ldots,r\}$ put
	$D_J=\bigcap_{j\in J}D_j$, with $D_\varnothing=V$.
	The transversality we need now follows from the geometry of the
	gallery.  Indeed $E_{\mathbf s}\times_VD_J=\bigcap_{j\in J}D'_j$
	is smooth of codimension $|J|$ in $E_{\mathbf s}$ by
	Lemma~\ref{lem:gallery-geometry}.  We may therefore apply
	Theorem~\ref{thm:localization-cubes} to $e$ and $D_1,\ldots,D_r$,
	with complements $u$ and $v$.
	
	\emph{The complex $N^+$.}  Put $L_j=j_{s_j,!}\mathcal O_{O_{s_j}}$,
	\[
	V_{\leq a}=Z_{s_1}\times\cdots\times Z_{s_a},\qquad
	N^+_{\leq a}=L_1\boxtimes\cdots\boxtimes L_a\ \text{on }V_{\leq a},
	\qquad N^+=N^+_{\leq r}.
	\]
	Theorem~\ref{thm:localization-cubes}(i), for $e=\operatorname{id}_{Z_{s_j}}$
	and the divisor $\delta_{s_j}(X)$, gives $L_j\in\Czero(Z_{s_j})$.  For
	$1\leq a\leq r$, Theorem~\ref{thm:localization-cubes}(v) for
	$Z_{s_1},\ldots,Z_{s_a}$ gives an isomorphism
	\[
	\mathrm{Kn}^!_a:\Bigl(\prod_{j\leq a}j_{s_j}\Bigr)_!
	\mathcal O_{\prod_{j\leq a}O_{s_j}}\longrightarrow N^+_{\leq a},
	\]
	whose source lies in $\Czero(V_{\leq a})$ by
	Theorem~\ref{thm:localization-cubes}(i) for
	$e=\operatorname{id}_{V_{\leq a}}$; hence
	$N^+_{\leq a}\in\Czero(V_{\leq a})$, and $N^+\in\Czero(V)$.
	
	\emph{Transverse localization.}  Let
	$d_{\mathbf s}:v_!\mathcal O_{U_{\mathbf s}}\to e^\dagger u_!\mathcal O_W$
	be the isomorphism $d_S$ of Theorem~\ref{thm:localization-cubes}(iii) for
	$S=\{1,\ldots,r\}$.  By Theorem~\ref{thm:localization-cubes}(i),
	$e^\dagger u_!\mathcal O_W\in\Czero(E_{\mathbf s})$, hence
	$v_!\mathcal O_{U_{\mathbf s}}\in\Czero(E_{\mathbf s})$.  As
	$e^!=e^\dagger[-c_r]$ (Definition~\ref{def:analytic-pullback}), put
	\[
	\mathrm{loc}^+_{\mathbf s}:e^!N^+
	\xrightarrow{\ e^!\bigl((\mathrm{Kn}^!_r)^{-1}\bigr)\ }
	e^!u_!\mathcal O_W=(e^\dagger u_!\mathcal O_W)[-c_r]
	\xrightarrow{\ d_{\mathbf s}^{-1}[-c_r]\ }(v_!\mathcal O_{U_{\mathbf s}})[-c_r],
	\]
	whose second arrow is that of Remark~\ref{rem:transverse-shift}.
	
	\emph{The comparison.}  Write $E^+=R_{s_1}^+\boxtimes\cdots\boxtimes
	R_{s_r}^+$, with $R_{s_j}^+=(i_{s_j,+}L_j)[1]\in\mathscr H_{\rm geom}$
	(Proposition~\ref{prop:intrinsic-open-triangles}).  The iterated comparison
	$K_{i_{s_1},\ldots,i_{s_r}}(L_1,\ldots,L_r)$ of
	\eqref{eq:iterated-exterior-direct} is an isomorphism: its $a$th factor
	$K_{F_{<a},i_{s_a}}(N^+_{\leq a-1},L_a)$, with
	$F_{<a}=i_{s_1}\times\cdots\times i_{s_{a-1}}$ projective and
	$N^+_{\leq a-1},L_a\in\Czero$, is one by
	Lemma~\ref{lem:closed-exchange-pasting}(v).  Put
	\begin{align*}
		&\mathrm{prod}_{N^+}=K_{i_{s_1},\ldots,i_{s_r}}(L_1,\ldots,L_r)[r]\,
		\mathrm{su}_{1,\ldots,1}: \\
		&\quad E^+\longrightarrow\Bigl(\mathop{\boxtimes}_ji_{s_j,+}L_j\Bigr)[r]
		\longrightarrow(F_+N^+)[r],
	\end{align*}
	with $\mathrm{su}_{1,\ldots,1}$ the iterated suspension identification
	\eqref{eq:iterated-suspension}; on
	$x_1\otimes\cdots\otimes x_r$, with $|x_i|$ the degree of $x_i$ in
	$i_{s_i,+}L_i$, it is multiplication by $(-1)^{\sum_{i<j}|x_i|}$.  As
	$N^+\in\Czero(V)$, the closed exchange
	$\mathsf B_{d_r,F}(N^+):k_+e^!N^+\to d_r^!F_+N^+$ of
	Lemma~\ref{lem:closed-exchange-pasting}(ii) is an isomorphism.  As $k$
	is a closed immersion and $v_!\mathcal O_{U_{\mathbf s}}$ is a
	$\mathcal C$-complex, $u_{b_r,k}(v_!\mathcal O_{U_{\mathbf s}})$ is an
	isomorphism by Lemma~\ref{lem:managable}(ii).  Define
	$\mathrm{gal}^+_{\mathbf s}$ as the composite
	\begin{equation}\label{eq:standard-gallery-chain}
		\begin{aligned}
			\mathcal N_r(R_{s_r}^+,\ldots,R_{s_1}^+)
			&\xrightarrow{\ \mathrm{tm}_r^{-1}\ }
			(b_{r,+}d_r^!E^+)[c_r]\\
			&\xrightarrow{\ (b_{r,+}d_r^!\mathrm{prod}_{N^+})[c_r]\ }
			\bigl(b_{r,+}d_r^!((F_+N^+)[r])\bigr)[c_r]\\
			&\xrightarrow{\ (\sigma_{b_r}\,b_{r,+}\sigma^!_{d_r})[c_r]\ }
			(b_{r,+}d_r^!F_+N^+)[c_r+r]\\
			&\xrightarrow{\ (b_{r,+}\mathsf B_{d_r,F}(N^+)^{-1})[c_r+r]\ }
			(b_{r,+}k_+e^!N^+)[c_r+r]\\
			&\xrightarrow{\ (b_{r,+}k_+\mathrm{loc}^+_{\mathbf s})[c_r+r]\ }
			\bigl(b_{r,+}k_+((v_!\mathcal O_{U_{\mathbf s}})[-c_r])\bigr)[c_r+r]\\
			&\xrightarrow{\ (\sigma_{b_r}\,b_{r,+}\sigma_k)[c_r+r]\ }
			(b_{r,+}k_+v_!\mathcal O_{U_{\mathbf s}})[r]\\
			&\xrightarrow{\ u_{b_r,k}(v_!\mathcal O_{U_{\mathbf s}})[r]\ }
			(\beta_+v_!\mathcal O_{U_{\mathbf s}})[r],
		\end{aligned}
	\end{equation}
	with $\mathrm{tm}_r$ of \eqref{eq:simultaneous-model-transport}, $\sigma_f$ and $\sigma^!_{d_r}$ the
	shift isomorphisms \eqref{eq:direct-shift} and \eqref{eq:inverse-shift}.
	
	\begin{theorem}[The standard open-gallery comparison]
		\label{thm:standard-gallery}
		Let $\mathbf s$, $v$, $\beta$ and $v_!$ be as in the construction
		above.  For every
		parenthesization $P$ of $\star$ on $R_{s_r}^+,\ldots,R_{s_1}^+$
		there is an isomorphism in $\mathscr D_{\rm amb}(X^2)$
		\begin{equation}\label{eq:standard-gallery}
			\mathrm{gal}^+_P=\mathrm{gal}^+_{\mathbf s}\,c_P:
			\star_P(R_{s_r}^+,\ldots,R_{s_1}^+)
			\xrightarrow{\ \sim\ }(\beta_+v_!\mathcal O_{U_{\mathbf s}})[r],
		\end{equation}
		with $c_P$ of Lemma~\ref{lem:simultaneous-integration} and
		$\mathrm{gal}^+_{\mathbf s}$ the composite
		\eqref{eq:standard-gallery-chain}.  For every parenthesization
		$P'$ and every composite $f:\star_P\to\star_{P'}$ of components of the
		associator $\mathsf a$ of Theorem~\ref{thm:monoidal-geometric-action}
		whiskered by identities, $\mathrm{gal}^+_{P'}f=\mathrm{gal}^+_P$.
		If $\mathbf s$ is a reduced
		expression of $w$, then, with $K^-_{w^{-1}}$ of
		Corollary~\ref{cor:positive-open-braid},
		$\star_P(R_{s_r}^+,\ldots,R_{s_1}^+)$ is a two-sided convolution
		inverse of $K^-_{w^{-1}}$: there are isomorphisms
		\begin{equation}\label{eq:standard-reduced}
			\begin{gathered}
				\eta^+_{\mathbf s,P}:\star_P(R_{s_r}^+,\ldots,R_{s_1}^+)\star K^-_{w^{-1}}
				\xrightarrow{\ \sim\ }I,
				\\
				\eta^-_{\mathbf s,P}:K^-_{w^{-1}}\star\star_P(R_{s_r}^+,\ldots,R_{s_1}^+)
				\xrightarrow{\ \sim\ }I,
			\end{gathered}
		\end{equation}
		with
		$\eta^+_{\mathbf s,P'}(f\star\operatorname{id})=\eta^+_{\mathbf s,P}$ and
		$\eta^-_{\mathbf s,P'}(\operatorname{id}\star f)=\eta^-_{\mathbf s,P}$ for
		every $f$ as above.
	\end{theorem}
	\begin{proof}
		The isomorphism $\mathrm{gal}^+_{\mathbf s}$ constructed in
		\eqref{eq:standard-gallery-chain} has the simultaneous product
		as its source.  Thus every $\mathrm{gal}^+_P$ is obtained by
		precomposing the same isomorphism with $c_P$.  Since $c_P$ is
		invertible, so is $\mathrm{gal}^+_P$.  For $f$ as in the statement,
		Theorem~\ref{thm:monoidal-geometric-action} gives $c_{P'}f=c_P$,
		whence
		\[
		\mathrm{gal}^+_{P'}f=\mathrm{gal}^+_{\mathbf s}\,c_{P'}f
		=\mathrm{gal}^+_{\mathbf s}\,c_P=\mathrm{gal}^+_P .
		\]
		
		\emph{Reduced words.}  Let $\mathbf s$ be a reduced expression of $w$,
		so $r=\ell(w)$.  To construct the two inverse maps we pair
		each standard factor with the costandard factor for the same
		reflection.  We reverse the word so that we can cancel these pairs
		from the inside out.  We use
		Theorem~\ref{thm:open-inverses} and
		Corollary~\ref{cor:positive-open-braid}.  The reversed word
		$\overline{\mathbf s}=(s_r,\ldots,s_1)$ has product $w^{-1}$ and length
		$\ell(w^{-1})=\ell(w)$, so it is a reduced expression of $w^{-1}$.  For $1\leq a\leq r$ put
		\[
		R^+_{\leq 1}=R^+_{s_1},\quad R^+_{\leq a}=R^+_{s_a}\star R^+_{\leq a-1},\qquad
		R^-_{\leq 1}=R^-_{s_1},\quad R^-_{\leq a}=R^-_{\leq a-1}\star R^-_{s_a},
		\]
		so $R^+_{\leq r}=\star_{P_+}(R_{s_r}^+,\ldots,R_{s_1}^+)$ and
		$R^-_{\leq r}=\star_{P_-}(R_{s_1}^-,\ldots,R_{s_r}^-)$ for parenthesizations
		$P_+$ and $P_-$.  With the associator $\mathsf a$, the unit constraint
		$\mathsf l$ of Theorem~\ref{thm:monoidal-geometric-action} and the
		isomorphisms $\varepsilon^\pm_s$ of Theorem~\ref{thm:open-inverses}, put
		$\varepsilon^+_{\leq1}=\varepsilon^+_{s_1}$, $\varepsilon^-_{\leq1}=\varepsilon^-_{s_1}$ and, for
		$a\geq2$,
		\[
		\begin{aligned}
			\varepsilon^+_{\leq a}:R^+_{\leq a}\star R^-_{\leq a}
			&\xrightarrow{\ \mathsf a_{R^+_{s_a},R^+_{\leq a-1},R^-_{\leq a-1}\star R^-_{s_a}}\ }
			R^+_{s_a}\star\bigl(R^+_{\leq a-1}\star(R^-_{\leq a-1}\star R^-_{s_a})\bigr)\\
			&\xrightarrow{\ \operatorname{id}\star\mathsf a^{-1}_{R^+_{\leq a-1},R^-_{\leq a-1},R^-_{s_a}}\ }
			R^+_{s_a}\star\bigl((R^+_{\leq a-1}\star R^-_{\leq a-1})\star R^-_{s_a}\bigr)\\
			&\xrightarrow{\ \operatorname{id}\star(\varepsilon^+_{\leq a-1}\star\operatorname{id})\ }
			R^+_{s_a}\star(I\star R^-_{s_a})\\
			&\xrightarrow{\ \operatorname{id}\star\mathsf l_{R^-_{s_a}}\ }
			R^+_{s_a}\star R^-_{s_a}
			\xrightarrow{\ \varepsilon^+_{s_a}\ }I,\\
			\varepsilon^-_{\leq a}:R^-_{\leq a}\star R^+_{\leq a}
			&\xrightarrow{\ \mathsf a_{R^-_{\leq a-1},R^-_{s_a},R^+_{s_a}\star R^+_{\leq a-1}}\ }
			R^-_{\leq a-1}\star\bigl(R^-_{s_a}\star(R^+_{s_a}\star R^+_{\leq a-1})\bigr)\\
			&\xrightarrow{\ \operatorname{id}\star\mathsf a^{-1}_{R^-_{s_a},R^+_{s_a},R^+_{\leq a-1}}\ }
			R^-_{\leq a-1}\star\bigl((R^-_{s_a}\star R^+_{s_a})\star R^+_{\leq a-1}\bigr)\\
			&\xrightarrow{\ \operatorname{id}\star(\varepsilon^-_{s_a}\star\operatorname{id})\ }
			R^-_{\leq a-1}\star(I\star R^+_{\leq a-1})\\
			&\xrightarrow{\ \operatorname{id}\star\mathsf l_{R^+_{\leq a-1}}\ }
			R^-_{\leq a-1}\star R^+_{\leq a-1}
			\xrightarrow{\ \varepsilon^-_{\leq a-1}\ }I .
		\end{aligned}
		\]
		In the first composite we cancel the two products of length
		$a-1$ before cancelling the factors indexed by $s_a$.  In the
		second we do this in the opposite order.  For instance, for two
		steps $\varepsilon^+_{\leq2}$ first contracts the two factors indexed
		by $s_1$ in $(R_{s_2}^+\star R_{s_1}^+)\star(R_{s_1}^-\star R_{s_2}^-)$,
		while $\varepsilon^-_{\leq2}$ first contracts those indexed by $s_2$.
		Each arrow is an
		isomorphism, so $\varepsilon^+_{\leq r}$ and $\varepsilon^-_{\leq r}$
		are isomorphisms.
		
		To reach the right comb $P_+$, apply $(xy)z\to x(yz)$ at the
		outermost product until its left factor is a single entry.
		Each move decreases the number of entries in that factor.
		Repeating the argument on the right factor gives a composite
		$f_P:\star_P\to\star_{P_+}$ of components of $\mathsf a$ whiskered by
		identities.  It is unique: $c_{P_+}f_P=c_P$ by
		Theorem~\ref{thm:monoidal-geometric-action} and $c_{P_+}$ is invertible, so
		$f_P=c_{P_+}^{-1}c_P$; in particular $f_{P_+}=\operatorname{id}$.  Let
		$\mathrm{red}_{\overline{\mathbf s},P_-}:R^-_{\leq r}\to K^-_{w^{-1}}$ be the
		isomorphism \eqref{eq:open-reduced-word} of
		Corollary~\ref{cor:positive-open-braid} for $\overline{\mathbf s}$.  Put
		\[
		\eta^+_{\mathbf s,P}=\varepsilon^+_{\leq r}\,
		\bigl(f_P\star\mathrm{red}_{\overline{\mathbf s},P_-}^{-1}\bigr),
		\qquad
		\eta^-_{\mathbf s,P}=\varepsilon^-_{\leq r}\,
		\bigl(\mathrm{red}_{\overline{\mathbf s},P_-}^{-1}\star f_P\bigr).
		\]
		These are the isomorphisms \eqref{eq:standard-reduced}.  Let
		$f:\star_P\to\star_{P'}$ be as in the statement.  Then $f_{P'}f$ is a
		composite $\star_P\to\star_{P_+}$ of components of $\mathsf a$ whiskered by
		identities, so $f_{P'}f=f_P$ by uniqueness, and bifunctoriality of $\star$
		gives
		\begin{align*}
			&\eta^+_{\mathbf s,P'}(f\star\operatorname{id}) \\
			&\quad =\varepsilon^+_{\leq r}\,
			\bigl(f_{P'}f\star\mathrm{red}_{\overline{\mathbf s},P_-}^{-1}\bigr) \\
			&\quad =\eta^+_{\mathbf s,P}, \\
			&\eta^-_{\mathbf s,P'}(\operatorname{id}\star f) \\
			&\quad =\varepsilon^-_{\leq r}\,
			\bigl(\mathrm{red}_{\overline{\mathbf s},P_-}^{-1}\star f_{P'}f\bigr) \\
			&\quad =\eta^-_{\mathbf s,P}.\qedhere
		\end{align*}
	\end{proof}
	
	\begin{corollary}[Positive braid relations and invertible classes]
		\label{cor:costandard-braids}
		For simple reflections $s\neq t$, with $m_{st}$, $\mathbf s^{st}$ and
		$\mathbf s^{ts}$ as in Corollary~\ref{cor:positive-open-braid}, and for
		all parenthesizations $P,P'$, there are isomorphisms in
		$\mathscr H_{\rm geom}$
		\begin{align*}
			\mathrm{brd}^{st}_{P,P'}:\star_P(R^-_{s^{st}_{m_{st}}},\ldots,R^-_{s^{st}_1})
			&\xrightarrow{\ \sim\ }\star_{P'}(R^-_{s^{ts}_{m_{st}}},\ldots,R^-_{s^{ts}_1}),\\
			\mathrm{brd}^{st,+}_{P,P'}:\star_P(R^+_{s^{st}_{m_{st}}},\ldots,R^+_{s^{st}_1})
			&\xrightarrow{\ \sim\ }\star_{P'}(R^+_{s^{ts}_{m_{st}}},\ldots,R^+_{s^{ts}_1}),
		\end{align*}
		the first being that of Corollary~\ref{cor:positive-open-braid}.  For all
		composites $f:\star_P\to\star_{P_1}$ and $f':\star_{P'}\to\star_{P'_1}$ of
		components of $\mathsf a$ whiskered by identities, evaluated on the
		respective lists,
		\[
		\mathrm{brd}^{st}_{P_1,P'_1}f=f'\,\mathrm{brd}^{st}_{P,P'},
		\qquad
		\mathrm{brd}^{st,+}_{P_1,P'_1}f=f'\,\mathrm{brd}^{st,+}_{P,P'}.
		\]
		The isomorphism classes of $\star$-invertible objects of
		$\mathscr H_{\rm geom}$ form a group $\operatorname{Pic}(\mathscr H_{\rm geom})$
		with product $[N][M]=[N\star M]$ and unit $[I]$.  There is a
		unique group homomorphism $\Braid\to\operatorname{Pic}(\mathscr H_{\rm geom})$
		sending $\mathsf b_s$ to $[R_s^-]$ for every simple reflection $s$; it
		sends $\mathsf b_s^{-1}$ to $[R_s^+]$.
	\end{corollary}
	\begin{proof}
		The category $\mathscr H_{\rm geom}$ is a
		full subcategory of $\mathscr D_{\rm amb}(X^2)$ containing $R_s^\pm$ and
		closed under $\star$, so the isomorphism $\mathrm{brd}^{st}_{P,P'}$ of
		Corollary~\ref{cor:positive-open-braid} is the first isomorphism.  By
		that corollary, $\mathrm{red}_{\mathbf s^{st},P_1}f=\mathrm{red}_{\mathbf s^{st},P}$
		and $\mathrm{red}_{\mathbf s^{ts},P'_1}f'=\mathrm{red}_{\mathbf s^{ts},P'}$, so
		\[
		\mathrm{brd}^{st}_{P_1,P'_1}f
		=\mathrm{red}_{\mathbf s^{ts},P'_1}^{-1}\,\mathrm{red}_{\mathbf s^{st},P}
		=f'\,\mathrm{red}_{\mathbf s^{ts},P'}^{-1}\,\mathrm{red}_{\mathbf s^{st},P}
		=f'\,\mathrm{brd}^{st}_{P,P'}.
		\]
		
		As $\star$ is a bifunctor, $[N][M]=[N\star M]$ is well defined on the set
		of isomorphism classes of objects of $\mathscr H_{\rm geom}$, which is
		essentially small. Indeed, by Definition~\ref{def:gallery-kernels} it is the
		thick closure of the set of kernels $Q_{\mathbf s}$. This closure is the
		union of an increasing sequence of full subcategories, each obtained from
		the previous one by adding shifts, cones and direct summands of its
		objects. Each step adds only a set of isomorphism classes, since the
		morphisms between two objects form a set and a direct summand is
		determined up to isomorphism by an idempotent endomorphism.  By
		Theorem~\ref{thm:monoidal-geometric-action}, the associator $\mathsf a$
		makes this product associative and the unit constraints $\mathsf l,\mathsf r$
		make $[I]$ a two-sided unit.  An object $M$ is $\star$-invertible if
		$N\star M\simeq I\simeq M\star N$ for some $N$; the classes of these
		objects are the units of this monoid, hence form the group
		$\operatorname{Pic}(\mathscr H_{\rm geom})$.  By induction on $P$,
		$[\star_P(M_r,\ldots,M_1)]=[M_r]\cdots[M_1]$.
		
		By Corollary~\ref{cor:positive-open-braid}(ii), the words
		$\mathbf s^{st}$ and $\mathbf s^{ts}$ are reduced expressions of the
		same element.  We denote it by $w_{st}$ and put
		\[
		A=\star_P(R^+_{s^{st}_{m_{st}}},\ldots,R^+_{s^{st}_1}),\qquad
		A'=\star_{P'}(R^+_{s^{ts}_{m_{st}}},\ldots,R^+_{s^{ts}_1}),\qquad
		B=K^-_{w_{st}^{-1}}.
		\]
		We can now compare $A$ and $A'$ by using the same costandard
		kernel $B$.  We insert $B\star A'$ on the right of $A$, then
		cancel $A\star B$ on the left.  The isomorphisms \eqref{eq:standard-reduced}
		$\eta^+_{\mathbf s^{st},P}:A\star B\to I$ and
		$\eta^-_{\mathbf s^{ts},P'}:B\star A'\to I$ of
		Theorem~\ref{thm:standard-gallery} define the second isomorphism
		\begin{align*}
			&\mathrm{brd}^{st,+}_{P,P'}: \\
			&\quad A\xrightarrow{\ \mathsf r_A^{-1}\ }A\star I \\
			&\quad \xrightarrow{\ \operatorname{id}\star(\eta^-_{\mathbf s^{ts},P'})^{-1}\ }A\star(B\star A') \\
			&\quad \xrightarrow{\ \mathsf a_{A,B,A'}^{-1}\ }(A\star B)\star A' \\
			&\quad \xrightarrow{\ \eta^+_{\mathbf s^{st},P}\star\operatorname{id}\ }I\star A' \\
			&\quad \xrightarrow{\ \mathsf l_{A'}\ }A'.
		\end{align*}
		Let $A_1=\star_{P_1}(R^+_{s^{st}_{m_{st}}},\ldots,R^+_{s^{st}_1})$ and
		$A'_1=\star_{P'_1}(R^+_{s^{ts}_{m_{st}}},\ldots,R^+_{s^{ts}_1})$.  By
		Theorem~\ref{thm:standard-gallery},
		$\eta^+_{\mathbf s^{st},P_1}(f\star\operatorname{id}_B)=\eta^+_{\mathbf s^{st},P}$
		and $(\eta^-_{\mathbf s^{ts},P'_1})^{-1}=(\operatorname{id}_B\star f')\,
		(\eta^-_{\mathbf s^{ts},P'})^{-1}$.  Naturality of $\mathsf r$, $\mathsf a$ and
		$\mathsf l$ and bifunctoriality of $\star$ give
		\[
		\begin{aligned}
			\mathrm{brd}^{st,+}_{P_1,P'_1}f
			&=\mathsf l_{A'_1}\,(\eta^+_{\mathbf s^{st},P_1}\star\operatorname{id}_{A'_1})\,
			\mathsf a_{A_1,B,A'_1}^{-1}\,
			(\operatorname{id}_{A_1}\star(\eta^-_{\mathbf s^{ts},P'_1})^{-1})\,
			(f\star\operatorname{id}_I)\,\mathsf r_A^{-1}\\
			&=\mathsf l_{A'_1}\,(\eta^+_{\mathbf s^{st},P_1}(f\star\operatorname{id}_B)\star\operatorname{id}_{A'_1})\,
			\mathsf a_{A,B,A'_1}^{-1}\,
			(\operatorname{id}_A\star(\eta^-_{\mathbf s^{ts},P'_1})^{-1})\,\mathsf r_A^{-1}\\
			&=\mathsf l_{A'_1}\,(\eta^+_{\mathbf s^{st},P}\star\operatorname{id}_{A'_1})\,
			\mathsf a_{A,B,A'_1}^{-1}\,\\
			&\qquad (\operatorname{id}_A\star(\operatorname{id}_B\star f'))\,
			(\operatorname{id}_A\star(\eta^-_{\mathbf s^{ts},P'})^{-1})\,\mathsf r_A^{-1}\\
			&=\mathsf l_{A'_1}\,(\operatorname{id}_I\star f')\,
			(\eta^+_{\mathbf s^{st},P}\star\operatorname{id}_{A'})\,
			\mathsf a_{A,B,A'}^{-1}\,
			(\operatorname{id}_A\star(\eta^-_{\mathbf s^{ts},P'})^{-1})\,\mathsf r_A^{-1}\\
			&=f'\,\mathrm{brd}^{st,+}_{P,P'}.
		\end{aligned}
		\]
		
		For every simple reflection $s$, Theorem~\ref{thm:open-inverses} gives
		$[R_s^+][R_s^-]=[R_s^-][R_s^+]=[I]$, so $[R_s^-]$ lies in
		$\operatorname{Pic}(\mathscr H_{\rm geom})$ with inverse $[R_s^+]$.  For
		$s\neq t$ the first isomorphism gives
		\[
		[R^-_{s^{st}_{m_{st}}}]\cdots[R^-_{s^{st}_1}]
		=[R^-_{s^{ts}_{m_{st}}}]\cdots[R^-_{s^{ts}_1}].
		\]
		The reversed word $(s^{st}_{m_{st}},\ldots,s^{st}_1)$ is $\mathbf s^{st}$
		if $m_{st}$ is odd and $\mathbf s^{ts}$ if $m_{st}$ is even, and
		symmetrically for $\mathbf s^{ts}$; so the display is the Artin relation
		between $s$ and $t$ for $[R_s^-]$ and $[R_t^-]$.  The Artin presentation
		of $\Braid$ gives the homomorphism and its uniqueness.
	\end{proof}
	
	\begin{corollary}[Standard orbit kernels]
		\label{cor:standard-orbit}
		Let $w\neq1$, let $\mathbf s$ be a reduced
		expression of $w$, fix a parenthesization $P$ of $\star$ on
		$R^+_{s_r},\ldots,R^+_{s_1}$, and put
		$(\jmath_w)_!=\mathbb D_{X^2}(\jmath_w)_+\mathbb D_{O_w}$ and
		$K^+_w=\bigl((\jmath_w)_!\mathcal O_{O_w}\bigr)[\ell(w)]$.  Then
		$\star_P(R_{s_r}^+,\ldots,R_{s_1}^+)\simeq K^+_w$, and $K^+_w$ is a
		two-sided convolution inverse of $K^-_{w^{-1}}$.
	\end{corollary}
	\begin{proof}
		This is the analogue of \cite[Section~2.2, Fact~(b)]{BBMTilting}, where
		$R^!_w\circ R^*_{w^{-1}}\simeq\operatorname{id}\simeq R^*_{w^{-1}}\circ R^!_w$
		for the Radon transforms on the complex flag variety.
		We first identify the ordinary direct images.  Duality reverses
		the resulting arrow, so we will need its dual in the inverse
		direction to pass from the gallery to the orbit.  Let $v$,
		$\beta$ and $\beta^\circ$ be as in
		Corollary~\ref{cor:positive-open-braid}, and put
		\[
		\omega=(\jmath_w)_+(\mathrm{tp}_{\beta^\circ})\,
		u_{\jmath_w,\beta^\circ}(\mathcal O_{U_{\mathbf s}})^{-1}\,
		u_{\beta,v}(\mathcal O_{U_{\mathbf s}}):
		\beta_+v_+\mathcal O_{U_{\mathbf s}}\longrightarrow
		(\jmath_w)_+\mathcal O_{O_w},
		\]
		whose shift by $[-\ell(w)]$ is the composite of the last three arrows of
		\eqref{eq:open-reduced-word}.  We have seen before
		Corollary~\ref{cor:positive-open-braid} that these arrows are
		isomorphisms, and thus so is $\omega$.
		
		\emph{Duality for $\beta$.}  The spaces $E_{\mathbf s}$ and $X^2$ are
		smooth and the last endpoint $b=b_{\mathbf s}$ is projective
		(Lemma~\ref{lem:gallery-geometry}(iii)).  By the factorization following
		Definition~\ref{def:analytic-convolution}, $\beta$ is a closed immersion
		into $X\times\mathbb P^{N_b}_K\times X$ followed by
		$\operatorname{pr}_{13}$.  Composing the closed immersion with the factor
		swap $X\times\mathbb P^{N_b}_K\times X\simeq\mathbb P^{N_b}_K\times X^2$
		over $X^2$ writes $\beta=qi$ as in
		Theorem~\ref{thm:bounded-projective-duality}(iii), with
		$q:\mathbb P^{N_b}_K\times X^2\to X^2$ the projection.  That theorem gives
		the isomorphism $\mathrm{pd}^\beta_M:
		\beta_+\mathbb DM\to\mathbb D\beta_+M$, natural in
		$M\in D^b_{\mathcal C}(\Dcap_{E_{\mathbf s}})$.  The complex
		$v_+\mathcal O_{U_{\mathbf s}}$ lies in $\Czero(E_{\mathbf s})$ (paragraph
		\emph{Restriction to the gallery} before
		Theorem~\ref{thm:open-gallery-comparison}), a full subcategory of
		$D^b_{\mathcal C}(\Dcap_{E_{\mathbf s}})$.  Put
		$\mathrm{pd}^\beta=\mathrm{pd}^\beta_{v_+\mathcal O_{U_{\mathbf s}}}$.
		
		\emph{The standard orbit kernel.}  Here $r=\ell(w)$, as $\mathbf s$ is
		reduced.  With $\mathrm{ds}'=\mathrm{ds}'_S$
		the isomorphism of Theorem~\ref{thm:localization-cubes}(iii) for $e$,
		the divisors $D_1,\ldots,D_r$ and $S=\{1,\ldots,r\}$, as in the construction before
		Theorem~\ref{thm:standard-gallery}, and $\mathrm{sd}_{O_w}$ invertible
		(Lemma~\ref{lem:unshifted-duality-comparison}(iv)), the composite
		\[
		\begin{aligned}
			\mathrm{st}_{\mathbf s}:\beta_+v_!\mathcal O_{U_{\mathbf s}}
			&\xrightarrow{\ \beta_+\mathrm{ds}'\ }
			\beta_+\mathbb D_{E_{\mathbf s}}v_+\mathcal O_{U_{\mathbf s}}
			\xrightarrow{\ \mathrm{pd}^\beta\ }
			\mathbb D_{X^2}\beta_+v_+\mathcal O_{U_{\mathbf s}}\\
			&\xrightarrow{\ (\mathbb D_{X^2}(\omega))^{-1}\ }
			\mathbb D_{X^2}(\jmath_w)_+\mathcal O_{O_w}
			\xrightarrow{\ \bigl(\mathbb D_{X^2}(\jmath_w)_+(\mathrm{sd}_{O_w})\bigr)^{-1}\ }
			(\jmath_w)_!\mathcal O_{O_w}
		\end{aligned}
		\]
		is an isomorphism, as each of its four arrows is.  Hence
		\[
		\mathrm{std}_{\mathbf s,P}=\mathrm{st}_{\mathbf s}[\ell(w)]\,\mathrm{gal}^+_P:
		\star_P(R_{s_r}^+,\ldots,R_{s_1}^+)\longrightarrow
		(\beta_+v_!\mathcal O_{U_{\mathbf s}})[\ell(w)]\longrightarrow K^+_w
		\]
		is an isomorphism, and with $\eta^\pm_{\mathbf s,P}$ of
		\eqref{eq:standard-reduced} the maps
		\begin{align*}
			&\eta^+_{\mathbf s,P}\,(\mathrm{std}_{\mathbf s,P}^{-1}\star\operatorname{id}_{K^-_{w^{-1}}}):
			K^+_w\star K^-_{w^{-1}}\longrightarrow I, \\
			&\eta^-_{\mathbf s,P}\,(\operatorname{id}_{K^-_{w^{-1}}}\star\mathrm{std}_{\mathbf s,P}^{-1}):
			K^-_{w^{-1}}\star K^+_w\longrightarrow I
		\end{align*}
		are isomorphisms, so $K^+_w$ is a two-sided convolution inverse of
		$K^-_{w^{-1}}$.
	\end{proof}
	
	The comparison just constructed uses the chosen factorization of
	$\beta$. One such comparison suffices to identify the inverse
	up to isomorphism. How can we choose the comparison maps
	compatibly for all products?

	\subsection{The constant connection and the braid group action}
	\label{subsec:normalized-coherence}
	
	Let us consider the isomorphisms of
	Corollary~\ref{cor:costandard-braids}. For complexes of
	bimodules, Rouquier
	\cite[Section~3.3.1, Theorem~3.5]{RouquierBraid} passes
	from the homotopy category to the derived category in order to
	select an isomorphism in a one-dimensional space of morphisms.
	For Rouquier complexes, Elias and Krasner
	\cite[Lemma~12 and Corollary~13]{EliasKrasner} detect a scalar
	by restricting to a homotopically isolated summand.
	In our setting, let $f:A\to B$ be an isomorphism of invertible
	kernels. Convolution with an inverse of $B$ identifies
	$\operatorname{End}(B)$ with $\operatorname{End}(I)$. Once we
	know that the latter is $K$, any other isomorphism has the
	form $cf$. To determine $c$ we may evaluate both morphisms on
	any object on which $\Phi_f$ is nonzero. Let us take
	$\mathcal O_X$ and first identify $\Phi_{R_s^-}(\mathcal O_X)$
	and $\Phi_{R_s^+}(\mathcal O_X)$ with the constant connection.
	
	\emph{Comparison on the constant connection.}  For
	$A\in\mathscr D_{\rm amb}(X^2)$ let
	\begin{align*}
		&\mathrm{cc}_A:\Phi_A(\mathcal O_X) \\
		&\quad =p_{1,+}\bigl(A\widetilde\otimes^{\mathbf L}_{\mathcal O_{X^2}}
		p_0^\dagger\mathcal O_X\bigr) \\
		&\quad \xrightarrow{\ p_{1,+}(1\otimes\mathrm{so}_{p_0})\ }
		p_{1,+}\bigl(A\widetilde\otimes^{\mathbf L}_{\mathcal O_{X^2}}
		\mathcal O_{X^2}\bigr) \\
		&\quad \xrightarrow{\ p_{1,+}\mathrm{cu}_A\ }p_{1,+}A,
	\end{align*}
	with $\mathrm{so}_{p_0}$ of Lemma~\ref{lem:analytic-coefficients} and
	$\mathrm{cu}_A:A\widetilde\otimes^{\mathbf L}_{\mathcal O_{X^2}}\mathcal O_{X^2}\to A$
	the unit isomorphism of the tensor product; $\mathrm{cc}_A$ is an isomorphism,
	natural in $A$.
	Let $s$ be a simple reflection and put $\mathrm{pr}_2=p_1i_s:Z_s\to X$, so
	that $\mathrm{pr}_2\delta_s=p_1\Delta=\operatorname{id}_X$.  By
	Lemma~\ref{lem:simple-bundles}(i) and~(ii), Lemma~\ref{lem:normal-gysin-residue}(ii)
	applies to $(f,h)=(\mathrm{pr}_2,\delta_s)$, with $Y=Z_s$, $T=X$,
	$Y^\circ=O_s$ and $j=j_s$.  Let $\iota_0,\iota_2,\iota^0,\iota^2$ be the maps of
	Theorem~\ref{thm:relative-chern-splitting} for $\nu=\mathrm{pr}_2$, with
	$N=\mathrm{pr}_{2,+}\mathcal O_{Z_s}$, let $g_s=g_{\delta_s}$ and
	$\mathrm{rc}_s=\mathrm{rc}_{\delta_s}=u_{\mathrm{pr}_2,\delta_s}$, and put
	$J_s=\mathrm{pr}_{2,+}j_{s,+}\mathcal O_{O_s}$ and
	\[
	\ell_s=(\mathrm{pr}_{2,+}\mathrm{res}_{\delta_s})\,\iota_0:
	\mathcal O_X[1]\longrightarrow J_s .
	\]
	The complex $j_{s,+}\mathcal O_{O_s}$ lies in $\Czero(Z_s)$ by Lemma~\ref{lem:normal-gysin-residue}, and
	$i_s$ is a closed immersion, so
	$u_{p_1,i_s}(j_{s,+}\mathcal O_{O_s}):p_{1,+}i_{s,+}j_{s,+}\mathcal O_{O_s}
	\to J_s$ is an isomorphism by Lemma~\ref{lem:managable}(ii).
	
	\begin{lemma}[The constant connection and endomorphisms of the unit]
		\label{lem:constant-normalization}
		\begin{enumerate}
			\item[(i)] $\operatorname{End}(\mathcal O_X)=K\cdot1_{\mathcal O_X}$,
			$\operatorname{End}(I)=K\cdot1_I$, and $\operatorname{Hom}(I,I[-j])=0$ for
			$j>0$.
			\item[(ii)] For $c\in K$, $B\in\mathscr H_{\rm geom}$ and a morphism $f$
			of $\mathscr H_{\rm geom}$,
			$\operatorname{id}_B\star(cf)=c(\operatorname{id}_B\star f)$ and
			$\Phi_{cf}=c\,\Phi_f$.  In particular
			$\mathsf u_{\mathcal O_X}\Phi_{c1_I}(\mathcal O_X)=c\,\mathsf u_{\mathcal O_X}$.
			\item[(iii)] For every simple reflection $s$, $\ell_s$ is an isomorphism,
			and so are the composites
			\begin{align*}
				\mathsf n_s^-:\Phi_{R_s^-}(\mathcal O_X)
				&\xrightarrow{\ \mathrm{cc}_{R_s^-}\ }p_{1,+}R_s^-
				\xrightarrow{\ \sigma_{p_1,i_{s,+}j_{s,+}\mathcal O_{O_s},-1}\ }
				(p_{1,+}i_{s,+}j_{s,+}\mathcal O_{O_s})[-1]\\
				&\xrightarrow{\ u_{p_1,i_s}(j_{s,+}\mathcal O_{O_s})[-1]\ }J_s[-1]
				\xrightarrow{\ \ell_s[-1]^{-1}\ }\mathcal O_X,\\
				\mathsf n_s^+:\Phi_{R_s^+}(\mathcal O_X)
				&\xrightarrow{\ \Phi_{R_s^+}(\mathsf n_s^-)^{-1}\ }
				\Phi_{R_s^+}\Phi_{R_s^-}(\mathcal O_X)
				\xrightarrow{\ \chi_{R_s^+,R_s^-}(\mathcal O_X)\ }
				\Phi_{R_s^+\star R_s^-}(\mathcal O_X)\\
				&\xrightarrow{\ \Phi_{\varepsilon_s^+}(\mathcal O_X)\ }\Phi_I(\mathcal O_X)
				\xrightarrow{\ \mathsf u_{\mathcal O_X}\ }\mathcal O_X,
			\end{align*}
			with $\chi$, $\mathsf u$ of Theorem~\ref{thm:monoidal-geometric-action} and
			$\varepsilon_s^+$ of Theorem~\ref{thm:open-inverses}.
		\end{enumerate}
	\end{lemma}
	\begin{proof}
		\emph{(i).}  The diagonal $\Delta:X\hookrightarrow X^2$ is a closed immersion
		of smooth spaces and $I=\Delta_+\mathcal O_X$.  Let
		$\mathrm{ad}(\psi)=\Delta^!(\psi)\,\eta_\Delta(\mathcal O_X)$ be the
		adjunction bijection
		$\operatorname{Hom}(\Delta_+\mathcal O_X,\Delta_+L)\to
		\operatorname{Hom}(\mathcal O_X,\Delta^!\Delta_+L)$ of
		Lemma~\ref{lem:closed-exchange-pasting}(i).  For
		$\varphi:\mathcal O_X\to L$, naturality of $\eta_\Delta$ gives
		\[
		\mathrm{ad}(\Delta_+\varphi)
		=\Delta^!\Delta_+(\varphi)\,\eta_\Delta(\mathcal O_X)
		=\eta_\Delta(L)\,\varphi .
		\]
		As $\eta_\Delta(L)$ is invertible (Lemma~\ref{lem:closed-exchange-pasting}(i)), $\varphi\mapsto\Delta_+\varphi$ is the
		bijection $\mathrm{ad}^{-1}(\eta_\Delta(L)\,-)$.  For $L=\mathcal O_X[k]$,
		$k\in\mathbb Z$, composing with the shift isomorphism
		$\sigma_{\Delta,\mathcal O_X,k}:\Delta_+(\mathcal O_X[k])\to I[k]$ gives the
		bijection
		\[
		\operatorname{Hom}(\mathcal O_X,\mathcal O_X[k])
		\xrightarrow{\ \varphi\mapsto\sigma_{\Delta,\mathcal O_X,k}\,\Delta_+\varphi\ }
		\operatorname{Hom}(I,I[k]).
		\]
		For $k=0$, $\sigma_{\Delta,\mathcal O_X,0}=1$.
		If $S$ is empty, $G$ is a torus and $X=\operatorname{Sp}K$.
		Otherwise Lemma~\ref{lem:simple-bundles}(iii) gives
		$\Gamma^\nabla(X)=K$. In either case
		Lemma~\ref{lem:horizontal-functions}(i) gives
		$\operatorname{End}(\mathcal O_X)=K\cdot1_{\mathcal O_X}$,
		and $\Delta_+(c1_{\mathcal O_X})=c1_I$, so
		$\operatorname{End}(I)=K\cdot1_I$.  For $k=-j<0$, $\mathcal O_X$ lies in the
		heart, so $\mathcal O_X\in D^{\leq0}$ and $\mathcal O_X[-j]\in
		D^{\geq j}\subset D^{\geq1}$; the orthogonality axiom of the
		$t$-structure gives $\operatorname{Hom}(\mathcal O_X,\mathcal O_X[-j])=0$,
		hence $\operatorname{Hom}(I,I[-j])=0$.
		
		\emph{(ii).}  The functors $q_{12}^\dagger$, $q_{01}^\dagger$,
		$q_{02,+}$, $p_{1,+}$ and the bifunctor $\widetilde\otimes^{\mathbf L}$ are
		$K$-linear on morphisms in each variable.  By
		\eqref{eq:analytic-convolution} and \eqref{eq:analytic-transform},
		\begin{gather*}
			\operatorname{id}_B\star(cf)
			=q_{02,+}\bigl(q_{12}^\dagger1_B\widetilde\otimes^{\mathbf L}
			q_{01}^\dagger(cf)\bigr)
			=c\,(\operatorname{id}_B\star f),\\
			\Phi_{cf}(M)=p_{1,+}\bigl((cf)\widetilde\otimes^{\mathbf L}
			1_{p_0^\dagger M}\bigr)=c\,\Phi_f(M).
		\end{gather*}
		For
		$f=1_I$, $\Phi_{c1_I}(\mathcal O_X)=c\,\Phi_{1_I}(\mathcal O_X)
		=c\,1_{\Phi_I(\mathcal O_X)}$, so
		$\mathsf u_{\mathcal O_X}\Phi_{c1_I}(\mathcal O_X)=c\,\mathsf u_{\mathcal O_X}$.
		
		\emph{(iii).  The triangle.}  The first triangle of
		\eqref{eq:normal-map-triangles} for $(h,\gamma)=(\delta_s,g_s)$ is
		distinguished.  Applying the triangulated functor $\mathrm{pr}_{2,+}$ and
		precomposing with $\mathrm{rc}_s(\mathcal O_X[-1])^{-1}$ gives a distinguished
		triangle
		\[
		\mathcal O_X[-1]\xrightarrow{\ g\ }N
		\xrightarrow{\ \mathrm{pr}_{2,+}\mathrm{res}_{\delta_s}\ }J_s
		\xrightarrow{\ \kappa\ }\mathcal O_X,
		\qquad g=(\mathrm{pr}_{2,+}g_s)\,\mathrm{rc}_s(\mathcal O_X[-1])^{-1},
		\]
		for a map $\kappa$.  By \eqref{eq:relative-chern-splitting},
		$g=\iota_0a+\iota_2c$ with $a=\iota^0g$ and $c=\iota^2g$, and $c=1$ by
		\eqref{eq:section-normalizations}.  Put $\mathsf w=1-\iota_0a\,\iota^2$.  Since
		$\iota^2\iota_0=0$,
		\[
		(1-\iota_0a\,\iota^2)(1+\iota_0a\,\iota^2)=1-\iota_0a\,(\iota^2\iota_0)\,a\,\iota^2=1
		=(1+\iota_0a\,\iota^2)(1-\iota_0a\,\iota^2),
		\]
		and
		\[
		\mathsf w g=g-\iota_0a\,\iota^2g=\iota_0a+\iota_2-\iota_0a=\iota_2,
		\qquad
		\mathsf w\iota_0=\iota_0-\iota_0a\,\iota^2\iota_0=\iota_0 .
		\]
		Equivalently, the two columns $(g,\iota_0)$ form an isomorphism
		with inverse given by the rows $\iota^2$ and
		$\iota^0-(\iota^0g)\iota^2$. Indeed, the second row kills $g$
		and restricts to the identity on $\iota_0$, while
		$g\iota^2+\iota_0(\iota^0-(\iota^0g)\iota^2)=1_N$.

		With $y=(\mathrm{pr}_{2,+}\mathrm{res}_{\delta_s})\,\mathsf w^{-1}$, the triple
		$(1,\mathsf w,1)$ is an isomorphism from $(g,\mathrm{pr}_{2,+}\mathrm{res}_{\delta_s},\kappa)$
		to $(\iota_2,y,\kappa)$, so the triangle
		\[
		\mathcal O_X[-1]\xrightarrow{\ \iota_2\ }N\xrightarrow{\ y\ }J_s
		\xrightarrow{\ \kappa\ }\mathcal O_X
		\]
		is distinguished, and $y\iota_0=(\mathrm{pr}_{2,+}\mathrm{res}_{\delta_s})\,
		\mathsf w^{-1}\iota_0=\ell_s$.
		
		\emph{The map $\ell_s$.}  We will obtain an inverse to $\ell_s$
		by choosing a section of $y$ and projecting it onto the first
		summand of $N$.  Let us first prove that such a section exists.
		Consecutive maps of the rotated triangle
		$J_s[-1]\xrightarrow{-\kappa[-1]}\mathcal O_X[-1]\xrightarrow{\iota_2}N$ compose to
		zero, so $\kappa[-1]=\iota^2\iota_2\,\kappa[-1]=0$ and $\kappa=0$.  The exact sequence
		$\operatorname{Hom}(J_s,N)\xrightarrow{y\,-}\operatorname{End}(J_s)
		\xrightarrow{\kappa\,-}\operatorname{Hom}(J_s,\mathcal O_X)$ then gives
		$t:J_s\to N$ with $yt=1_{J_s}$.  As $y\iota_2=0$,
		\[
		y=y(\iota_0\iota^0+\iota_2\iota^2)=y\iota_0\,\iota^0=\ell_s\,\iota^0 .
		\]
		The map $k=1_N-ty$ satisfies $yk=y-yty=0$, so the exact sequence
		$\operatorname{Hom}(N,\mathcal O_X[-1])\xrightarrow{\iota_2\,-}\operatorname{End}(N)
		\xrightarrow{y\,-}\operatorname{Hom}(N,J_s)$ gives $k=\iota_2k'$, and
		$\iota^0k=\iota^0\iota_2k'=0$, that is, $\iota^0=\iota^0ty$.  Hence
		\[
		\ell_s\,(\iota^0t)=y\,t=1_{J_s},
		\qquad
		(\iota^0t)\,\ell_s=\iota^0t\,y\iota_0=\iota^0\iota_0=1_{\mathcal O_X[1]},
		\]
		so $\ell_s$ is an isomorphism with inverse $\iota^0t$.
		
		By Lemma~\ref{lem:managable}(ii) the composition morphism
		$u_{p_1,i_s}(j_{s,+}\mathcal O_{O_s})$ is invertible.  Together
		with $\mathrm{cc}_{R_s^-}$, $\sigma$ and $\ell_s[-1]^{-1}$ this gives
		the isomorphism $\mathsf n_s^-$.  Applying $\Phi_{R_s^+}$ to its
		inverse and composing with $\chi_{R_s^+,R_s^-}$,
		$\Phi_{\varepsilon_s^+}$ and $\mathsf u$ at $\mathcal O_X$ gives
		the isomorphism $\mathsf n_s^+$.
	\end{proof}
	
	Deligne \cite[Section~1.3 and Theorem~1.5]{Deligne1997} describes
	the compatibilities required of the isomorphisms for length-additive
	products.  In our situation these compatibilities follow from the
	uniqueness of the normalized isomorphism between two isomorphic
	products.  To prove this, we keep track of the identification with
	$\mathcal O_X$ as part of the object.
	
	Let $\mathscr P_{\mathcal O}$ be the category whose objects are pairs
	$(A,\mathsf n_A)$, where $A\in\mathscr H_{\rm geom}$ is isomorphic to
	$\star_P(R^{\pm}_{s_r},\ldots,R^{\pm}_{s_1})$ for some simple reflections
	$s_1,\ldots,s_r$, signs and parenthesization $P$ (with $I$ for $r=0$), and
	$\mathsf n_A:\Phi_A(\mathcal O_X)\to\mathcal O_X$ is an isomorphism.  By
	Corollary~\ref{cor:costandard-braids}, $A$ is $\star$-invertible.
	A morphism $f:(A,\mathsf n_A)\to(B,\mathsf n_B)$ is an isomorphism
	$f:A\to B$ in $\mathscr H_{\rm geom}$ with
	$\mathsf n_B\,\Phi_f(\mathcal O_X)=\mathsf n_A$; since
	$\mathsf n_A\,\Phi_{f^{-1}}(\mathcal O_X)=\mathsf n_B$, the category
	$\mathscr P_{\mathcal O}$ is a groupoid.
	
	Let $\chi$ and $\mathsf u$ be the action comparison and action unit of
	Theorem~\ref{thm:monoidal-geometric-action}.  As $\mathsf a$ is natural
	in its three variables and $\Phi_f(M)=f\star\operatorname{id}_M$,
	$\chi_{B,A}$ is natural in $B$ and $A$ as well, and the associativity and
	unit axioms proved there say that $A\mapsto\Phi_A$, with comparisons
	$\chi$ and $\mathsf u^{-1}:\operatorname{Id}\to\Phi_I$, is a monoidal functor from
	$\mathscr H_{\rm geom}$ to the endofunctors of $\Czero(X)$ under
	composition.  Put
	\begin{gather*}
		(B,\mathsf n_B)\star(A,\mathsf n_A)
		=(B\star A,\ \mathsf n_B\star\mathsf n_A),\\
		\mathsf n_B\star\mathsf n_A:\Phi_{B\star A}(\mathcal O_X)
		\xrightarrow{\ \chi_{B,A}(\mathcal O_X)^{-1}\ }\Phi_B\Phi_A(\mathcal O_X)
		\xrightarrow{\ \Phi_B(\mathsf n_A)\ }\Phi_B(\mathcal O_X)
		\xrightarrow{\ \mathsf n_B\ }\mathcal O_X,
	\end{gather*}
	with unit $(I,\mathsf u_{\mathcal O_X})$; concatenating words shows that
	$B\star A$ is again isomorphic to a product of the $R_s^\pm$.  For
	morphisms $f:(A,\mathsf n_A)\to(A',\mathsf n_{A'})$ and
	$g:(B,\mathsf n_B)\to(B',\mathsf n_{B'})$, naturality of $\chi$ gives the
	first equality below, and $\mathsf n_{A'}\Phi_f(\mathcal O_X)=\mathsf n_A$,
	naturality of $\Phi_g$ at $\mathsf n_A$ and
	$\mathsf n_{B'}\Phi_g(\mathcal O_X)=\mathsf n_B$ give the others:
	\begin{align*}
		(\mathsf n_{B'}\star\mathsf n_{A'})\,\Phi_{g\star f}(\mathcal O_X)
		&=\mathsf n_{B'}\,\Phi_{B'}\bigl(\mathsf n_{A'}\Phi_f(\mathcal O_X)\bigr)\,
		\Phi_g(\Phi_A\mathcal O_X)\,\chi_{B,A}(\mathcal O_X)^{-1}\\
		&=\mathsf n_{B'}\,\Phi_g(\mathcal O_X)\,\Phi_B(\mathsf n_A)\,
		\chi_{B,A}(\mathcal O_X)^{-1}
		=\mathsf n_B\star\mathsf n_A,
	\end{align*}
	so $g\star f$ is a morphism.  For objects $(A,\mathsf n_A)$,
	$(B,\mathsf n_B)$, $(C,\mathsf n_C)$, the definition, with naturality of
	$\chi_{C,B}$ at $\mathsf n_A$ in the first line and functoriality of
	$\Phi_C$ in the second, gives
	\begin{align*}
		(\mathsf n_C\star\mathsf n_B)\star\mathsf n_A
		&=\mathsf n_C\,\Phi_C(\mathsf n_B)\,\Phi_C\Phi_B(\mathsf n_A)\,
		\bigl(\chi_{C\star B,A}\,(\chi_{C,B}\Phi_A)\bigr)(\mathcal O_X)^{-1},\\
		\mathsf n_C\star(\mathsf n_B\star\mathsf n_A)
		&=\mathsf n_C\,\Phi_C(\mathsf n_B)\,\Phi_C\Phi_B(\mathsf n_A)\,
		\bigl(\chi_{C,B\star A}\,(\Phi_C\chi_{B,A})\bigr)(\mathcal O_X)^{-1},
	\end{align*}
	and the associativity axiom
	$\Phi_{\mathsf a_{C,B,A}}\chi_{C\star B,A}(\chi_{C,B}\Phi_A)
	=\chi_{C,B\star A}(\Phi_C\chi_{B,A})$ gives
	$\bigl(\mathsf n_C\star(\mathsf n_B\star\mathsf n_A)\bigr)\,
	\Phi_{\mathsf a_{C,B,A}}(\mathcal O_X)=(\mathsf n_C\star\mathsf n_B)\star\mathsf n_A$.
	Naturality of $\mathsf u$ at $\mathsf n_A$ and the unit axioms
	$\Phi_{\mathsf l_A}\chi_{I,A}=\mathsf u\,\Phi_A$ and
	$\Phi_{\mathsf r_A}\chi_{A,I}=\Phi_A\,\mathsf u$ give
	\begin{gather*}
		\mathsf n_A\,\Phi_{\mathsf l_A}(\mathcal O_X)
		=\mathsf n_A\,\mathsf u_{\Phi_A\mathcal O_X}\,\chi_{I,A}(\mathcal O_X)^{-1}
		=\mathsf u_{\mathcal O_X}\,\Phi_I(\mathsf n_A)\,\chi_{I,A}(\mathcal O_X)^{-1}
		=\mathsf u_{\mathcal O_X}\star\mathsf n_A,\\
		\mathsf n_A\,\Phi_{\mathsf r_A}(\mathcal O_X)
		=\mathsf n_A\,\Phi_A(\mathsf u_{\mathcal O_X})\,\chi_{A,I}(\mathcal O_X)^{-1}
		=\mathsf n_A\star \mathsf u_{\mathcal O_X}.
	\end{gather*}
	Hence $\mathsf a$, $\mathsf l$ and $\mathsf r$ are morphisms of
	$\mathscr P_{\mathcal O}$.  As the forgetful functor to
	$\mathscr H_{\rm geom}$ is faithful, the pentagon and triangle of
	Theorem~\ref{thm:monoidal-geometric-action} make $\mathscr P_{\mathcal O}$
	a monoidal groupoid and the forgetful functor strict monoidal.  For every
	simple reflection $s$ let
	$\mathsf n_s^\pm:\Phi_{R_s^\pm}(\mathcal O_X)\to\mathcal O_X$ be the
	isomorphisms of Lemma~\ref{lem:constant-normalization}(iii).  A relation map is an isomorphism in
	$\mathscr H_{\rm geom}$ between iterated $\star$-products of the
	$R_s^\pm$ and $I$.  Each such product, indexed by its word, signs and
	parenthesization, carries the iterated product of the $\mathsf n_s^\pm$
	and $\mathsf u_{\mathcal O_X}$, and we call a relation map normalized if it is a
	morphism of $\mathscr P_{\mathcal O}$ for these normalizations.
	
	\begin{theorem}[The normalized braid group action]
		\label{thm:normalized-braid-action}
		\begin{enumerate}
			\item[(i)] Between two objects of $\mathscr P_{\mathcal O}$ whose
			underlying kernels are isomorphic there is exactly one morphism.
			\item[(ii)] Every relation map $f$, in particular every isomorphism of
			Corollary~\ref{cor:costandard-braids} and every $\varepsilon_s^\pm$ of
			Theorem~\ref{thm:open-inverses}, has exactly one normalized scalar
			multiple $cf$, $c\in K^\times$.  Any two composites of normalized relation
			maps, components of $\mathsf a$, $\mathsf l$, $\mathsf r$, their inverses and
			their $\star$-products are equal if they have the same source and
			target in $\mathscr P_{\mathcal O}$.
			\item[(iii)] There is a monoidal functor $\mathsf F$ from $\Braid$, viewed
			as a discrete monoidal category, to $\mathscr P_{\mathcal O}$ with
			$\mathsf F(\mathsf b_s)=(R_s^-,\mathsf n_s^-)$ and
			$\mathsf F(\mathsf b_s^{-1})=(R_s^+,\mathsf n_s^+)$ for every simple
			reflection $s$.  Composed with the forgetful functor and the action, it
			is a monoidal functor from $\Braid$ to the autoequivalences of
			$\Czero(X)$ under composition, that is, a coherent ordinary action of
			$\Braid$ on $\Czero(X)$.
		\end{enumerate}
	\end{theorem}
	\begin{proof}
		\emph{(i).}  Let us first compute the endomorphisms of the
		underlying kernel of a pair $(A,\mathsf n_A)$.
		Choose a $\star$-inverse $N$ of $A$ and an isomorphism
		$\varphi:N\star A\to I$.  The functor $N\star(-)$ is an
		autoequivalence of $\mathscr H_{\rm geom}$.  Indeed, $\mathsf a$,
		$\mathsf l$ and the isomorphisms $N\star A\simeq I\simeq A\star N$
		give natural isomorphisms
		\[
		A\star(N\star C)\simeq C,\qquad N\star(A\star C)\simeq C .
		\]
		By Lemma~\ref{lem:constant-normalization}(ii),
		$\operatorname{id}_N\star(cu)=c(\operatorname{id}_N\star u)$ and
		$\Phi_{cf}=c\,\Phi_f$.  Hence
		\[
		\operatorname{End}(A)\xrightarrow{\ u\mapsto\varphi(\operatorname{id}_N\star u)\varphi^{-1}\ }
		\operatorname{End}(I)=K
		\]
		is a $K$-linear bijection carrying $\operatorname{id}_A$ to $1$,
		where we have used Lemma~\ref{lem:constant-normalization}(i).
		It follows that $\operatorname{End}(A)=K\operatorname{id}_A$.

		Let $(B,\mathsf n_B)$ be a second pair and suppose that
		$f_0:A\to B$ is an isomorphism.  Composition with $f_0$ gives
		$\operatorname{Hom}_{\mathscr H_{\rm geom}}(A,B)=Kf_0$.
		By Lemma~\ref{lem:constant-normalization}(i) we can write
		\[
		\mathsf n_B\,\Phi_f(\mathcal O_X)\,\mathsf n_A^{-1}
		=c_f\,1_{\mathcal O_X},\qquad f:A\longrightarrow B .
		\]
		As $c_{tf_0}=t c_{f_0}$ for $t\in K$ and $\Phi_{f_0}(\mathcal O_X)$
		is invertible, we obtain an isomorphism
		\[
		\operatorname{Hom}_{\mathscr H_{\rm geom}}(A,B)
		\xrightarrow{\ \sim\ }K,\qquad f\longmapsto c_f .
		\]
		The inverse image of $1$ is the required morphism of
		$\mathscr P_{\mathcal O}$.  Thus, starting with any isomorphism
		$f:A\to B$, we obtain the same morphism $c_f^{-1}f$.
		Notice that replacing $\mathsf n_A$ and $\mathsf n_B$ by
		$a\mathsf n_A$ and $b\mathsf n_B$, with $a,b\in K^\times$,
		replaces $c_f$ by $(b/a)c_f$.  We refer to
		Example~\ref{ex:even-braids} for the role of the equality
		$\operatorname{End}(\mathcal O_X)=K$.

		\emph{(ii).}  Let us apply (i) to the products occurring in a
		relation map, with their product normalizations.  For composable
		isomorphisms $f,h$ of the underlying kernels we have
		$c_{hf}=c_hc_f$ by cancellation of the intermediate
		trivialization.  To compute the scalar of a product, let
		$f:A\to A'$ and $g:B\to B'$ be isomorphisms.  By naturality of
		$\chi$ in the two kernels and of $\Phi_g$ at $\mathsf n_A$ we have
		\begin{align*}
			&(\mathsf n_{B'}\star\mathsf n_{A'})\,\Phi_{g\star f}(\mathcal O_X)\\
			&\quad=\mathsf n_{B'}\,\Phi_{B'}\bigl(\mathsf n_{A'}\Phi_f(\mathcal O_X)\bigr)\,
			\Phi_g(\Phi_A\mathcal O_X)\,\chi_{B,A}(\mathcal O_X)^{-1}\\
			&\quad=c_f\,\mathsf n_{B'}\,\Phi_g(\mathcal O_X)\,\Phi_B(\mathsf n_A)\,
			\chi_{B,A}(\mathcal O_X)^{-1}\\
			&\quad=c_gc_f\,(\mathsf n_B\star\mathsf n_A),
		\end{align*}
		where we used the $K$-linearity of $\Phi_{B'}$ in the second
		equality.  Hence $c_{g\star f}=c_gc_f$.  The components of
		$\mathsf a$, $\mathsf l$ and $\mathsf r$ have scalar $1$ by the
		computation preceding the theorem.  Each of the composites in
		(ii) therefore has scalar $1$, and (i) gives their equality
		whenever the source and target pairs agree.

		\emph{(iii).}  We are now free to choose a representative
		for each braid.  Indeed, once we know that two products have
		the same class, (i) supplies the unique isomorphism respecting
		their normalizations.  Let
		$\mathrm{cl}:\Braid\to\operatorname{Pic}(\mathscr H_{\rm geom})$
		be the homomorphism of Corollary~\ref{cor:costandard-braids}.  Write
		$g=\mathsf b_{s_r}^{e_r}\cdots\mathsf b_{s_1}^{e_1}$, with $e_j=\pm1$,
		and put
		\[
		(M_j,\mathsf n_j)=
		\begin{cases}
			(R_{s_j}^-,\mathsf n_{s_j}^-),&e_j=1,\\
			(R_{s_j}^+,\mathsf n_{s_j}^+),&e_j=-1.
		\end{cases}
		\]
		For any parenthesization $P$ the product of these pairs has underlying
		kernel of class
		\[
		[\star_P(M_r,\ldots,M_1)]
		=[M_r]\cdots[M_1]
		=\mathrm{cl}(\mathsf b_{s_r})^{e_r}\cdots
		\mathrm{cl}(\mathsf b_{s_1})^{e_1}=\mathrm{cl}(g).
		\]
		We choose one such object $\mathsf F(g)$ for each $g$.  To see
		that we can prescribe the choices for the unit and the generators,
		consider the homomorphisms $\Braid\to\mathbb Z$, $\mathsf b_s\mapsto1$,
		and $\Braid\to W$, $\mathsf b_s\mapsto s$, to the Weyl group $W$.  The first takes the values
		$0$, $1$ and $-1$ on the unit, the generators and their inverses,
		respectively.  For a fixed sign the second distinguishes the
		simple reflections.  We can therefore take
		$\mathsf F(1)=(I,\mathsf u_{\mathcal O_X})$,
		$\mathsf F(\mathsf b_s)=(R_s^-,\mathsf n_s^-)$ and
		$\mathsf F(\mathsf b_s^{-1})=(R_s^+,\mathsf n_s^+)$.

		For $g,h\in\Braid$ the kernels of
		$\mathsf F(g)\star\mathsf F(h)$ and $\mathsf F(gh)$ lie in $\mathrm{cl}(gh)$, and
		(i) gives a unique morphism
		$\mathsf J_{g,h}:\mathsf F(g)\star\mathsf F(h)\to\mathsf F(gh)$.
		Let us determine the two morphisms so obtained for a generator
		and its inverse.  Fix $s$ and write $P=R_s^+$ and $M=R_s^-$.
		By the definition of $\mathsf n_s^+$ in
		Lemma~\ref{lem:constant-normalization}(iii),
		\[
		\mathsf n_s^+\star\mathsf n_s^-
		=\mathsf n_s^+\,\Phi_P(\mathsf n_s^-)\,\chi_{P,M}(\mathcal O_X)^{-1}
		=\mathsf u_{\mathcal O_X}\,\Phi_{\varepsilon_s^+}(\mathcal O_X).
		\]
		Thus $\mathsf J_{\mathsf b_s^{-1},\mathsf b_s}=\varepsilon_s^+$.
		To obtain the other morphism, we contract the first two or
		the last two factors of $(P\star M)\star P$.  Put
		\[
		L=\mathsf l_P\,(\varepsilon_s^+\star 1_P),\qquad
		R=\mathsf r_P\,(1_P\star\varepsilon_s^-)\,\mathsf a_{P,M,P}.
		\]
		Both maps take values in $P$.  Write $RL^{-1}=\mu_s\,1_P$
		with $\mu_s\in K^\times$ by (i).  Since $c_L=1$ and
		$c_R=c_{\varepsilon_s^-}$ by (ii), we obtain
		\[
		\mu_s=c_{RL^{-1}}=c_{\varepsilon_s^-},\qquad
		\mathsf J_{\mathsf b_s,\mathsf b_s^{-1}}
		=\widehat\varepsilon_s^-:=\mu_s^{-1}\varepsilon_s^- .
		\]
		Replacing $\varepsilon_s^-$ by $\widehat\varepsilon_s^-$
		in $R$ gives $\mu_s^{-1}R=L$.  On $(M\star P)\star M$
		the two contractions now have scalar $1$, so (i) gives
		\[
		\mathsf l_M\,(\widehat\varepsilon_s^-\star1_M)
		=\mathsf r_M\,(1_M\star\varepsilon_s^+)\,\mathsf a_{M,P,M}.
		\]

		Let us check associativity.  For $g,h,k\in\Braid$ both
		composites from $(\mathsf F(g)\star\mathsf F(h))\star\mathsf F(k)$
		to $\mathsf F(ghk)$ are morphisms of $\mathscr P_{\mathcal O}$.
		By (i) we have
		\[
		\begin{aligned}
			&\mathsf J_{gh,k}\,(\mathsf J_{g,h}\star 1_{\mathsf F(k)})\\
			&\quad =\mathsf J_{g,hk}\,(1_{\mathsf F(g)}\star\mathsf J_{h,k})\,
			\mathsf a_{\mathsf F(g),\mathsf F(h),\mathsf F(k)} .
		\end{aligned}
		\]
		Taking the identity as unit comparison, we have for the same
		reason $\mathsf J_{1,g}=\mathsf l_{\mathsf F(g)}$ and
		$\mathsf J_{g,1}=\mathsf r_{\mathsf F(g)}$.  This proves that
		$(\mathsf F,\mathsf J)$ is monoidal.

		Let $\mathsf F'$ be obtained from a second choice of products
		and let $\theta_g:\mathsf F(g)\to\mathsf F'(g)$ be the unique
		morphism of $\mathscr P_{\mathcal O}$.  Applying (i) to the
		two morphisms from $\mathsf F(g)\star\mathsf F(h)$ to
		$\mathsf F'(gh)$ gives
		\[
		\theta_{gh}\,\mathsf J_{g,h}
		=\mathsf J'_{g,h}\,(\theta_g\star\theta_h).
		\]
		As $\theta_1=1$ for our choice of the unit, we obtain a unique
		monoidal isomorphism in $\mathscr P_{\mathcal O}$.

		Finally, writing $A_g$ for the underlying kernel of $\mathsf F(g)$,
		we compose with the action of
		Theorem~\ref{thm:monoidal-geometric-action}.  The product and unit
		comparisons are
		\[
		\Phi_{A_g}\Phi_{A_h}\xrightarrow{\ \chi_{A_g,A_h}\ }
		\Phi_{A_g\star A_h}\xrightarrow{\ \Phi_{\mathsf J_{g,h}}\ }
		\Phi_{A_{gh}},\qquad
		\operatorname{Id}\xrightarrow{\ \mathsf u^{-1}\ }\Phi_I .
		\]
		Taking $(g,h)=(g,g^{-1})$ and $(g^{-1},g)$ and composing
		the product comparison with $\mathsf u$ exhibits
		$\Phi_{A_{g^{-1}}}$ as a quasi-inverse of $\Phi_{A_g}$.
	\end{proof}
	
	\begin{example}[Restriction to the divisor itself]\label{ex:self-restriction}
		Let $V$ be the closed bidisc with coordinates $x,y$, let
		$e:D=\{y=0\}\hookrightarrow V$ and $u:W=V\setminus D\hookrightarrow V$.
		To see why the codimension hypothesis in
		Theorem~\ref{thm:localization-cubes} is necessary, take $T=D$.
		Then $T\times_VD=T$ has codimension zero in $T$.  Put $A=u_+\mathcal O_W$.
		The unit $A\to u_+u^!A$ is invertible since the counit of
		$u^!\dashv u_+$ is invertible.  By Theorem~\ref{thm:localization-cubes}(i), applied with $T=V$ and the identity of $V$ in place of $e$, the complexes $A$ and $u_!\mathcal O_W$ lie in $\Czero(V)$. Lemma~\ref{lem:open-operations}(iii) and \cite[Corollary~4.13]{BodeHolonomic} then give $e_+e^!A\simeq R\underline\Gamma_DA=0$,
		whence $e^!A=0$ by Kashiwara.  In particular
		\[
		e^\dagger A=0,\qquad
		e^\dagger e_+\mathcal O_D=(e^!e_+\mathcal O_D)[1]\simeq\mathcal O_D[1].
		\]
		Applying $e^\dagger$ to the second triangle of
		Lemma~\ref{lem:normal-gysin-residue}(i) now gives
		\[
		e^\dagger u_!\mathcal O_W\longrightarrow\mathcal O_D
		\longrightarrow\mathcal O_D[2]\xrightarrow{+1}.
		\]
		Thus $e^\dagger u_!\mathcal O_W$ is bounded with
		$H^0(e^\dagger u_!\mathcal O_W)\simeq\mathcal O_D$.  Both
		$A$ and $\mathbb D_V A\simeq u_!\mathcal O_W$ lie in $\Czero(V)$, which
		$e^\dagger$ carries into $\Czero(D)$ by
		Lemma~\ref{lem:closed-exchange-pasting}(i).  Hence $A\in\mathcal K_e$,
		and the comparison of Lemma~\ref{lem:unshifted-duality-comparison}
		has the form
		\[
		\mathrm{du}_{e,A}:0=\mathbb D_D e^\dagger A
		\longrightarrow e^\dagger\mathbb D_V A\ne0 .
		\]
	\end{example}
	
	\begin{example}[Alternating words and the normalizing scalar]\label{ex:even-braids}
		Suppose that $G$ has type $C_2$ or $G_2$, and put $d=2$ or $d=3$, respectively.
		The alternating word beginning with $s$ and of length $2d$ ends
		with $t$.  Reading the first step as the rightmost factor, Corollary~\ref{cor:positive-open-braid} gives
		\[
		(R_t^-\star R_s^-)^{\star d}
		\xrightarrow{\ \mathrm{red}\ }K^-_{w_0}
		\xleftarrow{\ \mathrm{red}\ }(R_s^-\star R_t^-)^{\star d},
		\qquad w_0=(st)^d=(ts)^d ,
		\]
		with any fixed parenthesizations.  For the resulting isomorphism
		$f:A\to B$ and the induced trivializations $\mathsf n_A,\mathsf n_B$,
		write
		\[
		\mathsf n_B\Phi_f(\mathcal O_X)\mathsf n_A^{-1}
		=\lambda\,1_{\mathcal O_X}.
		\]
		By Lemma~\ref{lem:constant-normalization}(i)--(ii) one has
		$\lambda\in K^\times$ and the required multiple is $\lambda^{-1}f$.
		
		Rescale the trivializations of $R_s^-$ and $R_t^-$ by
		$x_s,x_t\in K^\times$, keeping the underlying map fixed.
		Both sides acquire the same factor $(x_sx_t)^d$, so $\lambda$
		is unchanged. By contrast, for a relation of odd length $2e+1$, as
		in type $A_2$ with $e=1$, the source word starting with $s$ has
		$e+1$ letters $s$ and the target has $e+1$ letters $t$. The
		corresponding scalar is then multiplied by $x_t/x_s$.

		The field of horizontal constants matters in this last step.
		For $Y=\operatorname{Sp}L$ with $L/K$ finite separable,
		$\Omega^1_{L/K}=0$ and $\Gamma^\nabla(Y)=L$.
		On $Y$, multiplication by $\lambda\in L^\times\setminus K^\times$
		cannot be normalized by any $c\in K^\times$, since $c\lambda=1$
		would give $\lambda=c^{-1}\in K$.
	\end{example}
	
	\section{Twists by algebraic characters and examples}
	\label{sec:integral}
	
	Let $\lambda\in X^*(T)$. Tensoring with the line bundle
	$\mathcal L_\lambda$ gives an equivalence between the categories
	of modules over $\Dcap_X$ and over the sheaf $\Dcap_X^\lambda$
	of twisted differential operators. Applying the corresponding
	equivalences at the two endpoints of a
	kernel, we reduce the convolution of twisted kernels to the untwisted
	case (Theorem~\ref{thm:integral-analytic-convolution}).  We obtain in
	Corollary~\ref{cor:integral-braid-action} the inversion formulas between
	two characters and the braid group action for each of them.
	
	We then compute the action of the kernels on modules supported at a
	point in ranks one and two.  Finally, in
	Section~\ref{subsec:closed-braid-obstruction} we compare the closed
	kernels attached to the two reduced expressions of the longest element
	in type $A_2$.  They are not isomorphic, so the braid relations hold for
	the kernels $R_s^\pm$ but not for the kernels $Q_s$.
	
	\subsection{Convolution of twisted kernels}
	\label{subsec:integral-analytic-transport}
	
	In \cite[Section~3, proof of Proposition~3.13]{SarrazolaPadova} we considered twists on formal models
	of the flag variety arising from algebraic characters.  We will
	use the same characters here.  For $\lambda\in X^*(T)$ let
	$\mathcal L_\lambda$ be the associated line bundle on $X$.
	Changing a local frame of $\mathcal L_\lambda$ gives the transition
	maps for the sheaf of twisted differential operators.
	
	On $X\times X$ we may choose a character for each factor.  This
	allows us to consider an intertwining functor from one category
	of twisted modules to another.  In composing two such functors
	we will see that the line bundles at the intermediate flag are
	dual to one another.  Their evaluation leaves precisely the
	twists at the two endpoints.
	
	We use the natural identifications
	$\mathcal L_{\lambda+\mu}\simeq\mathcal L_\lambda\otimes\mathcal L_\mu$
	and put
	\[
	\Dcap_X^{\lambda}=\mathcal L_\lambda\otimes_{\mathcal O_X}
	\Dcap_X\otimes_{\mathcal O_X}\mathcal L_\lambda^{-1}.
	\]
	The multiplication uses the two $\mathcal O_X$-actions on
	$\Dcap_X$. For local sections $l,m$ of $\mathcal L_\lambda$,
	$\alpha,\beta$ of its dual and $D,D'$ of $\Dcap_X$, it is
	\[
	(l\otimes D\otimes\alpha)(m\otimes D'\otimes\beta)
	=l\otimes D\,\alpha(m)\,D'\otimes\beta.
	\]
	Here $\alpha(m)$ acts as a multiplication operator between $D$
	and $D'$. A frame $l$ with dual $l^\vee$ identifies
	$l\otimes D\otimes l^\vee$ with $D$. Since
	$gl\otimes D\otimes(gl)^\vee=l\otimes gDg^{-1}\otimes l^\vee$,
	the identification for $gl$ is the one for $l$ followed by
	$D\mapsto g^{-1}Dg$.
	These conjugations define the completed sheaf of operators on
	$\mathcal L_\lambda$.
	
	For a line $\mathcal P$ on a smooth space $V$ put
	$\mathsf T_{\mathcal P}=\mathcal P\otimes_{\mathcal O_V}(-)$ and
	$\Dcap_V^{\mathcal P}=\mathcal P\otimes_{\mathcal O_V}\Dcap_V\otimes_{\mathcal O_V}\mathcal P^{-1}$,
	with the multiplication above, so that
	$\Dcap_X^\lambda=\Dcap_X^{\mathcal L_\lambda}$.  It acts on
	$\mathsf T_{\mathcal P}M$ by
	$(x\otimes D\otimes\alpha)(y\otimes m)=x\otimes D\,\alpha(y)\,m$.
	The functor $\mathsf T_{\mathcal P}$ is an exact equivalence from
	$\Dcap_V$-modules to $\Dcap_V^{\mathcal P}$-modules, with quasi-inverse
	$\mathsf T_{\mathcal P^{-1}}$ through the evaluation
	$\mathrm{ev}_{\mathcal P}:\mathcal P^{-1}\otimes \mathcal P\to\mathcal O_V$.  An isomorphism of lines
	$f:\mathcal P\to \mathcal P'$ induces the ring isomorphism
	$x\otimes D\otimes\alpha\mapsto f(x)\otimes D\otimes\alpha f^{-1}$
	from $\Dcap_V^{\mathcal P}$ to $\Dcap_V^{\mathcal P'}$.  Write $f^\natural$ for regarding a
	$\Dcap_V^{\mathcal P}$-module as a $\Dcap_V^{\mathcal P'}$-module through it; then
	$\mathsf T_f:f^\natural\mathsf T_{\mathcal P}\to\mathsf T_{\mathcal P'}$ is an isomorphism
	of $\Dcap_V^{\mathcal P'}$-modules. To keep track of the direction of
	the change of frame, put $\iota_l(D)=l\otimes D\otimes l^\vee$.
	For a vector field $v$ and a unit $g$, we have
	\[
	 \iota_l^{-1}\iota_{gl}(v)=gvg^{-1}=v-g^{-1}v(g),\qquad
	 \iota_{gl}^{-1}\iota_l(v)=g^{-1}vg=v+g^{-1}v(g).
	\]
	For a second line $\mathcal Q$ with transition unit $h$, the Leibniz rule gives
	\[
	(gh)^{-1}v(gh)=g^{-1}v(g)+h^{-1}v(h).
	\]
	Hence the frame-wise diagonal actions on
	$\mathsf T_{\mathcal P}M\widetilde\otimes^{\mathbf L}_{\mathcal O_V}\mathsf T_{\mathcal Q}N$
	agree, on $\mathcal O_V$ and on vector fields, with the
	$\Dcap_V^{\mathcal P\otimes \mathcal Q}$-action on
	$\mathsf T_{\mathcal P\otimes \mathcal Q}(M\widetilde\otimes^{\mathbf L}_{\mathcal O_V}N)$.
	We take this action as the definition: for a
	$\Dcap_V^{\mathcal P}$-complex $M'$ and a $\Dcap_V^{\mathcal Q}$-complex $N'$
	put
	\[
	M'\widetilde\otimes^{\mathbf L}_{\mathcal O_V}N'
	=\mathsf T_{\mathcal P\otimes\mathcal Q}\bigl(\mathsf T_{\mathcal P}^{-1}M'
	\widetilde\otimes^{\mathbf L}_{\mathcal O_V}\mathsf T_{\mathcal Q}^{-1}N'\bigr),
	\]
	a $\Dcap_V^{\mathcal P\otimes\mathcal Q}$-complex.  Its underlying
	$\mathcal O_V$-complex is the tensor product of $M'$ and $N'$, through
	associativity, the symmetry and the evaluations of the lines, which sit
	in degree $0$; on a frame its action is the diagonal action above.  For
	$M'=\mathsf T_{\mathcal P}M$ and $N'=\mathsf T_{\mathcal Q}N$ the
	evaluations give the identification
	\begin{equation}\label{eq:twisted-tensor-identification}
		\mathsf T_{\mathcal P}M\widetilde\otimes^{\mathbf L}_{\mathcal O_V}
		\mathsf T_{\mathcal Q}N
		\xrightarrow{\ \sim\ }
		\mathsf T_{\mathcal P\otimes\mathcal Q}\bigl(M
		\widetilde\otimes^{\mathbf L}_{\mathcal O_V}N\bigr),
	\end{equation}
	which is $\mathsf T_{\mathcal P\otimes\mathcal Q}(\mathrm{ev}\otimes\mathrm{ev})$,
	hence $\Dcap_V^{\mathcal P\otimes\mathcal Q}$-linear by construction.
	For $q:V\to Y$ and a line $L$ on
	$Y$ the twisted transfers are
	\[
	q^{\dagger,L}=\mathsf T_{q^*L}\,q^\dagger\,\mathsf T_L^{-1},
	\qquad
	q_+^L=\mathsf T_L\,q_+\,\mathsf T_{q^*L}^{-1}.
	\]
	On line bundles, stars denote the ordinary analytic extension of scalars.
	
	For $\lambda,\mu\in X^*(T)$ and the initial and final projections
	$p_0,p_1:X^2\to X$, put
	\[
	\mathcal L_{\mu,\lambda}
	=p_1^*\mathcal L_\mu\otimes_{\mathcal O_{X^2}}
	p_0^*\mathcal L_\lambda^{-1},
	\qquad
	\mathsf M_{\mu,\lambda}=\mathsf T_{\mathcal L_{\mu,\lambda}},
	\qquad
	\mathsf T_\lambda=\mathsf T_{\mathcal L_\lambda}.
	\]
	We call $\mathsf M_{\mu,\lambda}$ and $\mathsf T_\lambda$ the endpoint
	Morita equivalences.  Let $\mathscr H^{\mu\leftarrow\lambda}$ be the
	full subcategory of $\Dcap_{X^2}^{\mathcal L_{\mu,\lambda}}$-module
	complexes on the objects isomorphic to $\mathsf M_{\mu,\lambda}(A)$ with
	$A\in\mathscr H_{\rm geom}$; let $\mathscr C_\lambda$ be the full
	subcategory of $\Dcap_X^\lambda$-module complexes on the objects
	isomorphic to $\mathsf T_\lambda M$ with $M\in\Czero(X)$; and put $I_\lambda=\mathsf M_{\lambda,\lambda}(I)$.
	For $A'\in\mathscr H^{\mu\leftarrow\lambda}$ put
	$\check A'=\mathcal L_{\mu,\lambda}^{-1}\otimes A'$, which lies in
	$\mathscr H_{\rm geom}$, and let
	$\mathsf k_{A'}:\mathsf M_{\mu,\lambda}(\check A')\to A'$ be the
	evaluation of $\mathcal L_{\mu,\lambda}\otimes
	\mathcal L_{\mu,\lambda}^{-1}$; for the units put instead
	$\check I_\lambda=I$ and $\mathsf k_{I_\lambda}=\operatorname{id}$.  On a
	morphism $f:A'\to B'$ let $\check f$ be the unique map with
	$\mathsf M_{\mu,\lambda}(\check f)=\mathsf k_{B'}^{-1}f\mathsf k_{A'}$.
	Thus $A'\mapsto\check A'$ is a functor to $\mathscr H_{\rm geom}$ and
	$\mathsf k$ is a natural isomorphism.  For $N\in\mathscr C_\lambda$ put
	likewise $\check N=\mathsf T_\lambda^{-1}N$, with $\mathsf k_N$ the
	evaluation of $\mathcal L_\lambda\otimes\mathcal L_\lambda^{-1}$.
	
	For $\nu,\mu,\lambda\in X^*(T)$, on $X^3$ the two pulled-back lines
	have the evaluation
	\begin{align*}
		\mathrm{ev}:q_{12}^*\mathcal L_{\nu,\mu}
		\otimes q_{01}^*\mathcal L_{\mu,\lambda}
		&=p_2^*\mathcal L_\nu\otimes p_1^*\mathcal L_\mu^{-1}
		\otimes p_1^*\mathcal L_\mu\otimes p_0^*\mathcal L_\lambda^{-1}\\
		&\longrightarrow
		p_2^*\mathcal L_\nu\otimes p_0^*\mathcal L_\lambda^{-1}
		=q_{02}^*\mathcal L_{\nu,\lambda}.
	\end{align*}
	For $B'\in\mathscr H^{\nu\leftarrow\mu}$ and
	$A'\in\mathscr H^{\mu\leftarrow\lambda}$ define the twisted convolution
	\[
	B'\star^{\rm tw} A'
	=q_{02,+}^{\mathcal L_{\nu,\lambda}}\,\mathrm{ev}^\natural\bigl(
	q_{12}^{\dagger,\mathcal L_{\nu,\mu}}B'
	\widetilde\otimes^{\mathbf L}_{\mathcal O_{X^3}}
	q_{01}^{\dagger,\mathcal L_{\mu,\lambda}}A'\bigr).
	\]
	As in Lemma~\ref{lem:simultaneous-integration}, take $X_0$ to be a
	point: then $q_{12}$, $q_{01}$ and $q_{02}$ become $\operatorname{id}$,
	$p_0$ and $p_1$, a coefficient $N\in\mathscr C_\lambda$ takes the place
	of a kernel with line $\mathcal L_\lambda$, and the same formula, with
	the evaluation
	$\mathrm{ev}':\mathcal L_{\mu,\lambda}\otimes p_0^*\mathcal L_\lambda
	\to p_1^*\mathcal L_\mu$, defines the twisted transform
	\[
	\Phi^{\mu\leftarrow\lambda}_{A'}(N)=A'\star^{\rm tw} N
	=p_{1,+}^{\mathcal L_\mu}\,\mathrm{ev}'^\natural\bigl(
	A'\widetilde\otimes^{\mathbf L}_{\mathcal O_{X^2}}
	p_0^{\dagger,\mathcal L_\lambda}N\bigr).
	\]
	
	Let us now convolve two twisted kernels. At the intermediate
	flag we use the evaluation $\mathrm{ev}$ above to transport
	convolution and its coherence isomorphisms under the Morita
	equivalences associated with characters of $T$.
	
	\begin{theorem}[Analytic convolution and integral endpoint cancellation]
		\label{thm:integral-analytic-convolution}
		\begin{enumerate}
			\item[(i)] Fix three characters $\nu,\mu,\lambda$ of $T$. For $B\in\mathscr H_{\rm geom}$ and either a kernel $A\in\mathscr H_{\rm geom}$ or a coefficient $A\in\Czero(X)$, there is a natural isomorphism
			\begin{equation}\label{eq:twisted-convolution}
				\mathsf J_{B,A}:
				\mathsf M_{\nu,\mu}(B)\star^{\rm tw}\mathsf M_{\mu,\lambda}(A)
				\xrightarrow{\sim}\mathsf M_{\nu,\lambda}(B\star A),
			\end{equation}
			where, for a coefficient, $\mathsf M_{\mu,\lambda}$ and $\mathsf M_{\nu,\lambda}$ stand for $\mathsf T_\mu$ and $\mathsf T_\nu$, respectively.
	
			For $A\in\mathscr H_{\rm geom}$ and $N\in\mathscr C_\lambda$, the composite $\mathsf J_{A,\check N}(\operatorname{id}\star^{\rm tw}\mathsf k_N^{-1})$ gives a natural isomorphism
			\begin{equation}\label{eq:twisted-evaluation}
				\Phi_{\mathsf M_{\mu,\lambda}(A)}^{\mu\leftarrow\lambda}(N)
				\xrightarrow{\sim}
				\mathsf T_\mu\Phi_A\mathsf T_\lambda^{-1}(N).
			\end{equation}
			In particular, the twisted convolution and the associated transforms restrict to
			\[
				\begin{aligned}
					\star^{\rm tw}:&
					\mathscr H^{\nu\leftarrow\mu}\times
					\mathscr H^{\mu\leftarrow\lambda}
					\longrightarrow\mathscr H^{\nu\leftarrow\lambda},\\
					\Phi^{\mu\leftarrow\lambda}:&
					\mathscr H^{\mu\leftarrow\lambda}\times\mathscr C_\lambda
					\longrightarrow\mathscr C_\mu.
				\end{aligned}
			\]
	
			\item[(ii)] Given a parenthesization $P$ of a sequence of composable twisted kernels $A'_r,\ldots,A'_1$, possibly ending with a coefficient, we define an isomorphism
			\[
				c^{\rm tw}_P:\star^{\rm tw}_P(A'_r,\ldots,A'_1)
				\longrightarrow
				\mathsf M\bigl(\star_P(\check A'_r,\ldots,\check A'_1)\bigr)
			\]
			recursively by
			\[
				c^{\rm tw}_{A'}=\mathsf k_{A'}^{-1},
				\qquad
				c^{\rm tw}_{(\bar P,P)}
				=\mathsf J(c^{\rm tw}_{\bar P}\star^{\rm tw}c^{\rm tw}_P),
			\]
			where $\mathsf M$ denotes the Morita equivalence associated with the outer characters. Put
			\begin{equation}\label{eq:twisted-associator}
				\begin{aligned}
					\mathsf a^{\rm tw}_{C',B',A'}
					&=(c^{\rm tw}_{(C',(B',A'))})^{-1}
					\mathsf M(\mathsf a_{\check C',\check B',\check A'})
					c^{\rm tw}_{((C',B'),A')},\\
					\mathsf l^{\rm tw}_{A'}
					&=\mathsf k_{A'}\mathsf M(\mathsf l_{\check A'})
					c^{\rm tw}_{(I_\mu,A')},\\
					\mathsf r^{\rm tw}_{A'}
					&=\mathsf k_{A'}\mathsf M(\mathsf r_{\check A'})
					c^{\rm tw}_{(A',I_\lambda)},
				\end{aligned}
			\end{equation}
			for $A'\in\mathscr H^{\mu\leftarrow\lambda}$. We define $\mathsf a^{\rm tw}_{C',B',N}$ in the same way when the last factor is a coefficient $N$, taking $c^{\rm tw}_N=\mathsf k_N^{-1}$.
	
			These natural isomorphisms satisfy the pentagon identity for four composable twisted kernels and for three twisted kernels followed by a coefficient, as well as the triangle identity
			\[
				(\operatorname{id}\star^{\rm tw}\mathsf l^{\rm tw})
				\mathsf a^{\rm tw}
				=\mathsf r^{\rm tw}\star^{\rm tw}\operatorname{id}.
			\]
			For a fourth character $\kappa$ of $T$, kernels $C,B\in\mathscr H_{\rm geom}$ and $A$ as in (i), write
			\[
				\mathsf MC=\mathsf M_{\kappa,\nu}(C),\qquad
				\mathsf MB=\mathsf M_{\nu,\mu}(B),\qquad
				\mathsf MA=\mathsf M_{\mu,\lambda}(A).
			\]
			Then
			\begin{equation}\label{eq:twisted-hexagon}
				\begin{gathered}
					\mathsf M_{\kappa,\lambda}(\mathsf a_{C,B,A})
					\mathsf J_{C\star B,A}
					(\mathsf J_{C,B}\star^{\rm tw}\operatorname{id})\\
					=\mathsf J_{C,B\star A}
					(\operatorname{id}\star^{\rm tw}\mathsf J_{B,A})
					\mathsf a^{\rm tw}_{\mathsf MC,\mathsf MB,\mathsf MA},\\
					\mathsf l^{\rm tw}_{\mathsf MA}
					=\mathsf M_{\mu,\lambda}(\mathsf l_A)\mathsf J_{I,A}.
				\end{gathered}
			\end{equation}
			Here $\mathsf l$ and $\mathsf r$ are the unit constraints of Theorem~\ref{thm:monoidal-geometric-action}. When $A$ is a coefficient, the endpoint equivalences are understood as in (i), and $\mathsf l_A$ and $\mathsf l^{\rm tw}_{\mathsf MA}$ stand for the action units $\mathsf u_A$ and $\mathsf u^{\rm tw}_{\mathsf T_\mu A}$ of (iii).
	
			\item[(iii)] For each $\lambda\in X^*(T)$, put
			\[
				\mathsf m_\lambda
				=\mathsf M_{\lambda,\lambda}(\mathsf m)\mathsf J_{I,I}:
				I_\lambda\star^{\rm tw}I_\lambda\longrightarrow I_\lambda,
			\]
			where $\mathsf m$ is the unit of Theorem~\ref{thm:monoidal-geometric-action}. The quintuple
			\[
				(\mathscr H^{\lambda\leftarrow\lambda},
				\star^{\rm tw},\mathsf a^{\rm tw},I_\lambda,\mathsf m_\lambda)
			\]
			is a monoidal category with unit constraints $\mathsf l^{\rm tw}$ and $\mathsf r^{\rm tw}$, and $(\mathsf M_{\lambda,\lambda},\mathsf J)$ is a monoidal equivalence from $\mathscr H_{\rm geom}$ to $\mathscr H^{\lambda\leftarrow\lambda}$.
	
			The functors $\Phi^{\lambda\leftarrow\lambda}$ define an action on $\mathscr C_\lambda$, with associativity and unit isomorphisms
			\[
				\begin{aligned}
					\chi^{\rm tw}_{B',A'}(N)
					&=(\mathsf a^{\rm tw}_{B',A',N})^{-1},\\
					\mathsf u^{\rm tw}_N
					&=\mathsf k_N\mathsf T_\lambda(\mathsf u_{\check N})
					c^{\rm tw}_{(I_\lambda,N)}:
					I_\lambda\star^{\rm tw}N\longrightarrow N,
				\end{aligned}
			\]
			where $\mathsf u$ is the action unit of Theorem~\ref{thm:monoidal-geometric-action}. Moreover, $(\mathsf T_\lambda,\mathsf J)$ is an equivalence of module categories over $(\mathsf M_{\lambda,\lambda},\mathsf J)$. More precisely, $\mathsf T_\lambda:\Czero(X)\to\mathscr C_\lambda$ is an equivalence, the isomorphisms $\mathsf J_{B,M}$ satisfy the first identity of \eqref{eq:twisted-hexagon} for $C,B\in\mathscr H_{\rm geom}$, $A=M\in\Czero(X)$ and $\kappa=\nu=\mu=\lambda$, and
			\[
				\mathsf u^{\rm tw}_{\mathsf T_\lambda M}
				=\mathsf T_\lambda(\mathsf u_M)\mathsf J_{I,M}.
			\]
		\end{enumerate}
	\end{theorem}
	
	\begin{proof}
		We first recall the local description of the Morita equivalence associated with a line bundle $\mathcal P$. On an affinoid $U$ on which $\mathcal P$ admits a frame $l$, the maps
		\[
			m\longmapsto l\otimes m,\qquad
			\iota_l:D\longmapsto l\otimes D\otimes l^\vee
		\]
		identify $M|_U$ with $(\mathsf T_{\mathcal P}M)|_U$ and $\Dcap_U$ with $\Dcap_U^{\mathcal P}$, respectively. The compatibility with the operator actions follows from
		\[
			\iota_l(D)(l\otimes m)=l\otimes Dm.
		\]
		In these frames, the twisted transfers identify with the untwisted transfers, and the Morita equivalence identifies the corresponding bornological models, left-heart presentations and complexes.
	
		If $g\in\mathcal O(U)^\times$, changing the frame from $l$ to $gl$ gives
		\[
			gl\otimes m=l\otimes gm,\qquad
			\iota_{gl}(D)=\iota_l(gDg^{-1}),\qquad
			\iota_{gl}^{-1}\iota_l(D)=g^{-1}Dg.
		\]
		Multiplication by $g$ and by $g^{-1}$ is bounded. The changes of
		frame therefore preserve strict exactness and induce inverse maps on the completed
		tensors. In the $gl$-coordinates, an operator written as $D$ in the
		$l$-coordinates acts by $g^{-1}Dg$. Multiplication by $g$ intertwines
		this action with the original one. Thus the two presentations are
		isomorphic as modules over the same untwisted sheaf. In particular,
		coadmissibility read in one frame does not depend on the frame. We may now compute the transported
		operations in either frame.
	
		For (i), put $L=\mathcal L_{\nu,\lambda}$, $q=q_{02}$ and
		\[
			P=q_{12}^*\mathcal L_{\nu,\mu},\qquad
			Q=q_{01}^*\mathcal L_{\mu,\lambda},\qquad
			E=q_{12}^\dagger B\widetilde\otimes^{\mathbf L}_{\mathcal O_{X^3}}
			q_{01}^\dagger A.
		\]
		By \eqref{eq:analytic-convolution}, we have $B\star A=q_+E$. The evaluation of the two line factors attached to the intermediate flag gives the isomorphism
		\[
			\mathrm{ev}:P\otimes Q\xrightarrow{\sim}q^*L.
		\]
		We construct $\mathsf J_{B,A}$ before taking the direct image, using this evaluation together with the definition of the twisted inverse images.
	
		More precisely, the source of $\mathsf J_{B,A}$ identifies with
		\[
			\begin{aligned}
				q_+^L\mathrm{ev}^\natural\bigl(
				&\mathsf T_Pq_{12}^\dagger
				\mathsf T_{\mathcal L_{\nu,\mu}}^{-1}
				\mathsf T_{\mathcal L_{\nu,\mu}}B\\
				&\widetilde\otimes^{\mathbf L}
				\mathsf T_Qq_{01}^\dagger
				\mathsf T_{\mathcal L_{\mu,\lambda}}^{-1}
				\mathsf T_{\mathcal L_{\mu,\lambda}}A\bigr).
			\end{aligned}
		\]
		Evaluating the two pairs of mutually inverse Morita equivalences gives the isomorphism
		\[
			\mathsf e_{B,A}:
			\mathsf M_{\nu,\mu}(B)\star^{\rm tw}\mathsf M_{\mu,\lambda}(A)
			\xrightarrow{\sim}
			q_+^L\mathrm{ev}^\natural
			\bigl(\mathsf T_Pq_{12}^\dagger B
			\widetilde\otimes^{\mathbf L}
			\mathsf T_Qq_{01}^\dagger A\bigr).
		\]
		Here $\mathsf e_{B,A}$ is induced by the tensor product of
		\[
			\mathsf T_Pq_{12}^\dagger
			(\mathrm{ev}_{\mathcal L_{\nu,\mu}}\otimes1_B),
			\qquad
			\mathsf T_Qq_{01}^\dagger
			(\mathrm{ev}_{\mathcal L_{\mu,\lambda}}\otimes1_A).
		\]
		We can now bring the line factors together by means of \eqref{eq:twisted-tensor-identification}, and subsequently evaluate their product. This gives the composite
		\[
			\begin{aligned}
				&q_+^L\mathrm{ev}^\natural
				\bigl(\mathsf T_Pq_{12}^\dagger B
				\widetilde\otimes^{\mathbf L}
				\mathsf T_Qq_{01}^\dagger A\bigr)\\
				&\quad\xrightarrow{q_+^L\mathrm{ev}^\natural\mathrm{sym}}
				q_+^L\mathrm{ev}^\natural\mathsf T_{P\otimes Q}E\\
				&\quad\xrightarrow{q_+^L\mathsf T_{\mathrm{ev}}}
				q_+^L\mathsf T_{q^*L}E\\
				&\quad=\mathsf T_Lq_+
				\mathsf T_{q^*L}^{-1}\mathsf T_{q^*L}E\\
				&\quad\xrightarrow{\mathsf T_Lq_+\mathrm{ev}_{q^*L}}
				\mathsf T_Lq_+E
				=\mathsf M_{\nu,\lambda}(B\star A).
			\end{aligned}
		\]
		The map $\mathrm{sym}$ is the identification \eqref{eq:twisted-tensor-identification} for $M=q_{12}^\dagger B$ and $N=q_{01}^\dagger A$; on the underlying $\mathcal O_{X^3}$-complexes it moves the line $Q$ past $q_{12}^\dagger B$. Since $Q$ is concentrated in degree zero, this introduces no Koszul sign. Its linearity follows from the definition of the twisted tensor product. All the arrows are natural isomorphisms over the corresponding target operator sheaves, and their composite with $\mathsf e_{B,A}$ is the required $\mathsf J_{B,A}$.
	
		When the last factor is a coefficient $M$, we take $X_0=\operatorname{pt}$ and replace $\mathrm{ev}$ by $\mathrm{ev}'$. The same construction gives, by \eqref{eq:analytic-transform},
		\[
			\begin{aligned}
				\mathsf M_{\nu,\mu}(B)\star^{\rm tw}\mathsf T_\mu M
				&\xrightarrow{\mathsf J_{B,M}}
				\mathsf T_\nu p_{1,+}
				(B\widetilde\otimes^{\mathbf L}p_0^\dagger M)\\
				&=\mathsf T_\nu\Phi_B(M).
			\end{aligned}
		\]
		Taking $\mu,\lambda,A$ and $\check N$ in place of $\nu,\mu,B$ and $M$, and precomposing with $\operatorname{id}\star^{\rm tw}\mathsf k_N^{-1}$ gives \eqref{eq:twisted-evaluation}.
	
		For arbitrary twisted kernels $B'$ and $A'$, the isomorphism
		\[
			\mathsf J_{\check B',\check A'}
			(\mathsf k_{B'}^{-1}\star^{\rm tw}\mathsf k_{A'}^{-1})
		\]
		identifies $B'\star^{\rm tw}A'$ with $\mathsf M_{\nu,\lambda}(\check B'\star\check A')$. The closure of $\mathscr H_{\rm geom}$ under convolution, established in Theorem~\ref{thm:monoidal-geometric-action}, therefore gives the first restriction in (i). The same theorem, together with \eqref{eq:twisted-evaluation}, gives the restriction of the associated transforms.
	
		We turn to (ii). The maps $c^{\rm tw}_P$ are natural isomorphisms by induction on the number of factors, using (i). Hence the associators and unit constraints of \eqref{eq:twisted-associator} are natural isomorphisms. Before considering their coherence, let us examine their compatibility with $\mathsf J$.
	
		For $A'=\mathsf MA$, full faithfulness gives a unique isomorphism
		$\mathrm{ev}_A:\check A'\to A$ such that
		\[
		 \mathsf M(\mathrm{ev}_A)=\mathsf k_{A'} .
		\]
		With the tensor presentation of $\check A'$ this is the evaluation of
		$\mathcal L_{\mu,\lambda}^{-1}\otimes\mathcal L_{\mu,\lambda}$,
		since $\alpha(l)m=\alpha(m)l$ for two sections of a line and a
		section $\alpha$ of its dual. With the chosen presentation
		$\check I_\lambda=I$ we obtain $\mathrm{ev}_I=1_I$. For a coefficient
		the same calculation gives $\mathsf k_{\mathsf T_\mu A}=
		\mathsf T_\mu(\mathrm{ev}_A)$.
	
		Applying the naturality of $\mathsf J$ to these evaluation isomorphisms, we obtain
		\[
			\begin{aligned}
				c^{\rm tw}_{((\mathsf MC,\mathsf MB),\mathsf MA)}
				&=
				\mathsf M\bigl((\mathrm{ev}_C^{-1}\star\mathrm{ev}_B^{-1})
				\star\mathrm{ev}_A^{-1}\bigr)
				\mathsf J_{C\star B,A}
				(\mathsf J_{C,B}\star^{\rm tw}\operatorname{id}),\\
				c^{\rm tw}_{(\mathsf MC,(\mathsf MB,\mathsf MA))}
				&=
				\mathsf M\bigl(\mathrm{ev}_C^{-1}\star
				(\mathrm{ev}_B^{-1}\star\mathrm{ev}_A^{-1})\bigr)
				\mathsf J_{C,B\star A}
				(\operatorname{id}\star^{\rm tw}\mathsf J_{B,A}).
			\end{aligned}
		\]
		On the other hand, naturality of the untwisted associator gives
		\[
			\begin{aligned}
				&(\mathrm{ev}_C\star(\mathrm{ev}_B\star\mathrm{ev}_A))
				\mathsf a_{\check C',\check B',\check A'}
				((\mathrm{ev}_C^{-1}\star\mathrm{ev}_B^{-1})
				\star\mathrm{ev}_A^{-1})\\
				&\qquad=\mathsf a_{C,B,A}.
			\end{aligned}
		\]
		Substituting these three identities into the definition of $\mathsf a^{\rm tw}$ gives the first identity of \eqref{eq:twisted-hexagon}. When $A$ is a coefficient, the same three identities hold with $\mathsf T_\mu(\mathrm{ev}_A)$ in place of $\mathsf M(\mathrm{ev}_A)$, by naturality of $\mathsf J$ and of the untwisted associator $\mathsf a_{C,B,A}$ in its coefficient variable. So the first identity of \eqref{eq:twisted-hexagon} also holds for a coefficient. Likewise,
		\[
			c^{\rm tw}_{(I_\mu,\mathsf MA)}
			=\mathsf M(\operatorname{id}\star\mathrm{ev}_A^{-1})
			\mathsf J_{I,A},
		\]
		and naturality of $\mathsf l$ yields
		\[
			\begin{aligned}
				\mathsf l^{\rm tw}_{\mathsf MA}
				&=\mathsf M\bigl(\mathrm{ev}_A\mathsf l_{\check A'}
				(\operatorname{id}\star\mathrm{ev}_A^{-1})\bigr)
				\mathsf J_{I,A}\\
				&=\mathsf M(\mathsf l_A)\mathsf J_{I,A}.
			\end{aligned}
		\]
		This proves the second identity for kernels. On the other side we get
		\[
		 \mathsf r^{\rm tw}_{\mathsf MA}
		 =\mathsf M\bigl(\mathrm{ev}_A\,\mathsf r_{\check A'}
		   (\mathrm{ev}_A^{-1}\star\operatorname{id})\bigr)\mathsf J_{A,I}
		 =\mathsf M(\mathsf r_A)\mathsf J_{A,I}.
		\]
		The coefficient identity will follow from the construction of the
		action unit in (iii).
	
		We now use the maps $c^{\rm tw}_P$ to compare the twisted coherence diagrams with the untwisted ones. For a component $f$ of $\mathsf a^{\rm tw}$, $\mathsf l^{\rm tw}$, $\mathsf r^{\rm tw}$ or $\mathsf m_\lambda$, denote by $\hat f$ the corresponding untwisted component. By construction,
		\[
			c^{\rm tw}_{P'}f=\mathsf M(\hat f)c^{\rm tw}_P.
		\]
		This also holds for $\mathsf m_\lambda$, since $\mathsf k_{I_\lambda}=\operatorname{id}$.
	
		If we convolve $f$ with an identity morphism, the recursive definition of $c^{\rm tw}$ and naturality of $\mathsf J$ give
		\[
			\begin{aligned}
				c^{\rm tw}_{(\bar P,P')}
				(\operatorname{id}\star^{\rm tw}f)
				&=\mathsf J(c^{\rm tw}_{\bar P}
				\star^{\rm tw}c^{\rm tw}_{P'}f)\\
				&=\mathsf J(c^{\rm tw}_{\bar P}
				\star^{\rm tw}\mathsf M(\hat f)c^{\rm tw}_P)\\
				&=\mathsf M(\operatorname{id}\star\hat f)
				c^{\rm tw}_{(\bar P,P)}.
			\end{aligned}
		\]
		The corresponding identity for $f\star^{\rm tw}\operatorname{id}$ follows in the same way.
	
		It remains to consider an associator whose arguments are themselves parenthesized products. Let $P_3,P_2,P_1$ be three consecutive blocks of factors, and write $X_a$ and $Y_a$ for their twisted and untwisted products, respectively. Put $u_a=c^{\rm tw}_{P_a}:X_a\to\mathsf MY_a$. The recursive construction gives
		\[
			\begin{aligned}
				c^{\rm tw}_{((P_3,P_2),P_1)}
				&=\mathsf J_{Y_3\star Y_2,Y_1}
				(\mathsf J_{Y_3,Y_2}\star^{\rm tw}\operatorname{id})
				((u_3\star^{\rm tw}u_2)\star^{\rm tw}u_1),\\
				c^{\rm tw}_{(P_3,(P_2,P_1))}
				&=\mathsf J_{Y_3,Y_2\star Y_1}
				(\operatorname{id}\star^{\rm tw}\mathsf J_{Y_2,Y_1})
				(u_3\star^{\rm tw}(u_2\star^{\rm tw}u_1)).
			\end{aligned}
		\]
		By naturality of $\mathsf a^{\rm tw}$ in the $u_a$ and the first identity of \eqref{eq:twisted-hexagon}, we therefore have
		\[
			\begin{aligned}
				&c^{\rm tw}_{(P_3,(P_2,P_1))}
				\mathsf a^{\rm tw}_{X_3,X_2,X_1}\\
				&\quad=
				\mathsf J_{Y_3,Y_2\star Y_1}
				(\operatorname{id}\star^{\rm tw}\mathsf J_{Y_2,Y_1})
				\mathsf a^{\rm tw}_{\mathsf MY_3,\mathsf MY_2,\mathsf MY_1}
				((u_3\star^{\rm tw}u_2)\star^{\rm tw}u_1)\\
				&\quad=
				\mathsf M(\mathsf a_{Y_3,Y_2,Y_1})
				c^{\rm tw}_{((P_3,P_2),P_1)}.
			\end{aligned}
		\]
		In particular, the three edges of the pentagon corresponding to blocks of sizes $(2,1,1)$, $(1,2,1)$ and $(1,1,2)$ satisfy the same comparison identity as the two edges obtained by convolving a single associator with an identity. This remains valid when the last factor is a coefficient.
	
		Thus, for the two paths $f_1,f_2:\star^{\rm tw}_P\to\star^{\rm tw}_{P'}$ in either the pentagon or the triangle, we obtain
		\[
			c^{\rm tw}_{P'}f_1
			=\mathsf M(\hat f_1)c^{\rm tw}_P
			=\mathsf M(\hat f_2)c^{\rm tw}_P
			=c^{\rm tw}_{P'}f_2.
		\]
		The middle equality is the corresponding coherence identity of Theorem~\ref{thm:monoidal-geometric-action}, including the pentagon with a coefficient and the triangle of \cite[Proposition~2.2.3]{EGNO}. Since $c^{\rm tw}_{P'}$ is invertible, the two paths coincide.
	
		For (iii), the comparison $c^{\rm tw}_{(I_\lambda,A')}$ identifies $I_\lambda\star^{\rm tw}-$ with
		\[
			\mathsf M_{\lambda,\lambda}\circ(I\star-)
			\circ\mathsf M_{\lambda,\lambda}^{-1}.
		\]
		The analogous description holds for $-\star^{\rm tw}I_\lambda$. Both functors are therefore autoequivalences of $\mathscr H^{\lambda\leftarrow\lambda}$. Together with the pentagon of (ii) and the isomorphism $\mathsf m_\lambda$, this gives a monoidal category in the sense of \cite[Definition~2.1.1]{EGNO}.
	
		Its unit constraints are characterized by the identities
		\[
			\begin{aligned}
				\operatorname{id}\star^{\rm tw}\mathsf l'_{A'}
				&=(\mathsf m_\lambda\star^{\rm tw}\operatorname{id})
				(\mathsf a^{\rm tw})^{-1},\\
				\mathsf r'_{A'}\star^{\rm tw}\operatorname{id}
				&=(\operatorname{id}\star^{\rm tw}\mathsf m_\lambda)
				\mathsf a^{\rm tw}.
			\end{aligned}
		\]
		The comparisons established in (ii) carry these identities, with $\mathsf l^{\rm tw}$ and $\mathsf r^{\rm tw}$ in place of $\mathsf l'$ and $\mathsf r'$, to the images under $\mathsf M_{\lambda,\lambda}$ of the corresponding identities for $\mathsf l$ and $\mathsf r$. Since $I_\lambda\star^{\rm tw}-$ and $-\star^{\rm tw}I_\lambda$ are autoequivalences, hence faithful, these identities determine the unit constraints, and we obtain
		$\mathsf l'=\mathsf l^{\rm tw}$ and $\mathsf r'=\mathsf r^{\rm tw}$. The first identity of \eqref{eq:twisted-hexagon} and the definition of $\mathsf m_\lambda$ now show that $(\mathsf M_{\lambda,\lambda},\mathsf J)$ is a monoidal functor in the sense of \cite[Definition~2.4.1]{EGNO}, with $\mathsf M_{\lambda,\lambda}(I)=I_\lambda$. Since $\mathsf M_{\lambda,\lambda}$ is an equivalence of categories, it is a monoidal equivalence in the sense of the paragraph after that definition.
	
		Let us extend this construction to the action on $\mathscr C_\lambda$. The morphism $\mathsf u^{\rm tw}_N$ is a natural isomorphism by construction. To compare it with the untwisted action unit, take $M\in\Czero(X)$, put $N=\mathsf T_\lambda M$, and denote by
		\[
			\mathrm{ev}_M:\check N
			=\mathcal L_\lambda^{-1}\otimes\mathcal L_\lambda\otimes M
			\xrightarrow{\sim}M
		\]
		the evaluation isomorphism. As observed in (ii), $\mathsf k_N=\mathsf T_\lambda(\mathrm{ev}_M)$. Since $c^{\rm tw}_{I_\lambda}=\operatorname{id}$, naturality of $\mathsf J_{I,-}$ gives
		\[
			\begin{aligned}
				c^{\rm tw}_{(I_\lambda,N)}
				&=\mathsf J_{I,\check N}
				(\operatorname{id}\star^{\rm tw}
				\mathsf T_\lambda(\mathrm{ev}_M^{-1}))\\
				&=\mathsf T_\lambda(\operatorname{id}\star\mathrm{ev}_M^{-1})
				\mathsf J_{I,M}.
			\end{aligned}
		\]
		Using the naturality of $\mathsf u$ at $\mathrm{ev}_M$, we obtain
		\begin{equation}\label{eq:twisted-action-unit}
			\begin{aligned}
				\mathsf u^{\rm tw}_{\mathsf T_\lambda M}
				&=\mathsf T_\lambda\bigl(
				\mathrm{ev}_M\mathsf u_{\check N}
				(\operatorname{id}\star\mathrm{ev}_M^{-1})\bigr)
				\mathsf J_{I,M}\\
				&=\mathsf T_\lambda(\mathsf u_M)\mathsf J_{I,M}.
			\end{aligned}
		\end{equation}
		The same calculation with $\mu$ in place of $\lambda$ proves the coefficient version of the second identity in \eqref{eq:twisted-hexagon}.
	
		Since $\chi^{\rm tw}_{B',A'}(N)=(\mathsf a^{\rm tw}_{B',A',N})^{-1}$, the associativity axiom for the action is precisely the pentagon of (ii) for three kernels followed by a coefficient. We examine the two unit axioms
		\[
			\begin{aligned}
				\Phi^{\lambda\leftarrow\lambda}_{\mathsf l^{\rm tw}_{A'}}
				\chi^{\rm tw}_{I_\lambda,A'}
				&=\mathsf u^{\rm tw}\Phi^{\lambda\leftarrow\lambda}_{A'},\\
				\Phi^{\lambda\leftarrow\lambda}_{\mathsf r^{\rm tw}_{A'}}
				\chi^{\rm tw}_{A',I_\lambda}
				&=\Phi^{\lambda\leftarrow\lambda}_{A'}\mathsf u^{\rm tw}.
			\end{aligned}
		\]
		At $N$, write
		\[
			P_1=(I_\lambda,(A',N)),\qquad
			P_2=(A',(I_\lambda,N)),\qquad P'=(A',N).
		\]
		The left-hand sides of the two identities are composites of associators and unit constraints, so the comparison of (ii) applies to them. For the action unit itself, its definition gives
		\[
			c^{\rm tw}_N\mathsf u^{\rm tw}_N
			=\mathsf T_\lambda(\mathsf u_{\check N})
			c^{\rm tw}_{(I_\lambda,N)}.
		\]
		Hence the same comparison applies to
		$\operatorname{id}\star^{\rm tw}\mathsf u^{\rm tw}_N$, viewed as a map from $P_2$ to $P'$.
	
		Finally, naturality of $\mathsf u^{\rm tw}$ at $c^{\rm tw}_{P'}$, followed by \eqref{eq:twisted-action-unit}, gives
		\[
			\begin{aligned}
				c^{\rm tw}_{P'}\mathsf u^{\rm tw}_{A'\star^{\rm tw}N}
				&=
				\mathsf u^{\rm tw}_{\mathsf T_\lambda(\check A'\star\check N)}
				(\operatorname{id}\star^{\rm tw}c^{\rm tw}_{P'})\\
				&=
				\mathsf T_\lambda(\mathsf u_{\check A'\star\check N})
				\mathsf J(\operatorname{id}\star^{\rm tw}c^{\rm tw}_{P'})\\
				&=
				\mathsf T_\lambda(\mathsf u_{\check A'\star\check N})
				c^{\rm tw}_{P_1}.
			\end{aligned}
		\]
		Thus postcomposition with $c^{\rm tw}_{P'}$ carries both unit axioms to the images under $\mathsf T_\lambda$ of the untwisted unit axioms of Theorem~\ref{thm:monoidal-geometric-action}. Invertibility of $c^{\rm tw}_{P'}$ proves the required identities.
	
		By definition of $\mathscr C_\lambda$ and the Morita equivalence associated with $\mathcal L_\lambda$, the functor $\mathsf T_\lambda:\Czero(X)\to\mathscr C_\lambda$ is an equivalence, with quasi-inverse induced by $\mathcal L_\lambda^{-1}$. Together with \eqref{eq:twisted-action-unit} and the first identity of \eqref{eq:twisted-hexagon} for a coefficient, this proves that $(\mathsf T_\lambda,\mathsf J)$ is an equivalence of module categories.
	\end{proof}
	
	\begin{corollary}[Integral inverses, braid actions and parameter changes]
		\label{cor:integral-braid-action}
		For $\lambda,\mu\in X^*(T)$ put
		$R_s^{\pm,\mu\leftarrow\lambda}=\mathsf M_{\mu,\lambda}(R_s^\pm)$.  For
		kernels $A_r,\ldots,A_1\in\mathscr H_{\rm geom}$, characters
		$\lambda_r,\ldots,\lambda_0$ and a parenthesization $P$, let
		\[
		\mathsf J_P:\star^{\rm tw}_P\bigl(\mathsf M_{\lambda_r,\lambda_{r-1}}(A_r),\ldots,
		\mathsf M_{\lambda_1,\lambda_0}(A_1)\bigr)\longrightarrow
		\mathsf M_{\lambda_r,\lambda_0}\bigl(\star_P(A_r,\ldots,A_1)\bigr)
		\]
		be given by $\mathsf J_\emptyset=1_{I_{\lambda_0}}$ for the empty product,
		which is $I_{\lambda_0}=\mathsf M_{\lambda_0,\lambda_0}(I)$ on both sides,
		$\mathsf J_P=\operatorname{id}$ for a single factor and
		$\mathsf J_{(\bar P,P)}=\mathsf J\,(\mathsf J_{\bar P}\star^{\rm tw}\mathsf J_P)$, with
		$\mathsf J$ of Theorem~\ref{thm:integral-analytic-convolution}(i).
		\begin{enumerate}
			\item[(i)] The maps
			\begin{align*}
				\varepsilon_s^{+,\mu\leftarrow\lambda}
				&=\mathsf M_{\mu,\mu}(\varepsilon_s^+)\,\mathsf J_{R_s^+,R_s^-}:
				R_s^{+,\mu\leftarrow\lambda}\star^{\rm tw} R_s^{-,\lambda\leftarrow\mu}
				\longrightarrow I_\mu,\\
				\varepsilon_s^{-,\lambda\leftarrow\mu}
				&=\mathsf M_{\lambda,\lambda}(\varepsilon_s^-)\,\mathsf J_{R_s^-,R_s^+}:
				R_s^{-,\lambda\leftarrow\mu}\star^{\rm tw} R_s^{+,\mu\leftarrow\lambda}
				\longrightarrow I_\lambda
			\end{align*}
			are isomorphisms.
			\item[(ii)] Let $f:\star^{\rm tw}_P\to\star^{\rm tw}_{P'}$ be a composite of components
			of $\mathsf a^{\rm tw}$ whiskered by identities, and $\hat f$ the
			corresponding composite of components of $\mathsf a$.  Then
			$\mathsf J_{P'}f=\mathsf M_{\lambda_r,\lambda_0}(\hat f)\,\mathsf J_P$.
			Consequently:
			\begin{enumerate}
				\item[(a)] if isomorphisms $g_P:\star_P(A_r,\ldots,A_1)\to Y$, with
				$Y\in\mathscr D_{\rm amb}(X^2)$, satisfy $g_{P'}\hat f=g_P$, then
				$g^{\rm tw}_P=\mathsf M_{\lambda_r,\lambda_0}(g_P)\,\mathsf J_P$
				satisfy $g^{\rm tw}_{P'}f=g^{\rm tw}_P$.  This applies to
				$\mathrm{gal}_P$ of Theorem~\ref{thm:open-gallery-comparison}, to
				$\mathrm{gal}^+_P$ of Theorem~\ref{thm:standard-gallery},
				and to $\mathrm{red}_{\mathbf s,P}$ of
				Corollary~\ref{cor:positive-open-braid};
				\item[(b)] for kernels $B_{r'},\ldots,B_1\in\mathscr H_{\rm geom}$ with
				characters $\lambda'_{r'},\ldots,\lambda'_0$, where
				$\lambda'_{r'}=\lambda_r$ and $\lambda'_0=\lambda_0$, an isomorphism
				\[
				h:\star_{P_1}(A_r,\ldots,A_1)\longrightarrow
				\star_{P_2}(B_{r'},\ldots,B_1)
				\]
				induces the isomorphism
				\[
				h^{\rm tw}=\mathsf J_{P_2}^{-1}\,\mathsf M_{\lambda_r,\lambda_0}(h)\,
				\mathsf J_{P_1}
				\]
				between the twisted products.  Suppose that
				\[
				h':\star_{P'_1}(A_r,\ldots,A_1)\longrightarrow
				\star_{P'_2}(B_{r'},\ldots,B_1)
				\]
				is another isomorphism.  If
				$f:\star^{\rm tw}_{P_1}\to\star^{\rm tw}_{P'_1}$,
				$f':\star^{\rm tw}_{P_2}\to\star^{\rm tw}_{P'_2}$ are maps as in (ii)
				with $h'\hat f=\hat f'h$, then $h'^{\rm tw}f=f'h^{\rm tw}$.
				This applies to the isomorphisms of Corollary~\ref{cor:costandard-braids}
				and to the isomorphisms \eqref{eq:standard-reduced}.  For the latter,
				the $R^+_{s_j}$ carry the characters $\lambda_r,\ldots,\lambda_0$, and we
				add the factor $\mathsf M_{\lambda_0,\lambda_r}(K^-_{w^{-1}})$, where
				$K^-_{w^{-1}}\in\mathscr H_{\rm geom}$ by
				Corollary~\ref{cor:positive-open-braid}.  We apply (b) to the list of
				$r+1$ factors so obtained.  Its two outer characters are equal, and
				the target $I$ is the empty product, which becomes $I_{\lambda_r}$ for
				$\eta^+$ and $I_{\lambda_0}$ for $\eta^-$. For costandard products
				the required square follows from Corollary~\ref{cor:costandard-braids}.
				For the two contractions in \eqref{eq:standard-reduced} we use
				Theorem~\ref{thm:standard-gallery}, with $\hat f'=\operatorname{id}$ and
				$\hat f=g\star\operatorname{id}$ for $\eta^+_{\mathbf s,P_{\mathbf s}}$,
				$\hat f=\operatorname{id}\star g$ for $\eta^-_{\mathbf s,P_{\mathbf s}}$, where
				$g:\star_{P_{\mathbf s}}\to\star_{P'_{\mathbf s}}$ is a map $f$ of that theorem, renamed $g$, with its
				parenthesizations $P,P'$ renamed $P_{\mathbf s},P'_{\mathbf s}$.
			\end{enumerate}
			\item[(iii)] Fix $\lambda$.  For an object $(A,\mathsf n_A)$ of
			$\mathscr P_{\mathcal O}$ put
			\[
			\mathsf n^\lambda_A=\mathsf T_\lambda(\mathsf n_A)\,
			\mathsf J_{A,\mathcal O_X}:
			\Phi^{\lambda\leftarrow\lambda}_{\mathsf M_{\lambda,\lambda}(A)}
			(\mathsf T_\lambda\mathcal O_X)\longrightarrow\mathsf T_\lambda\mathcal O_X.
			\]
			Let $\mathscr P_\lambda$ be defined as $\mathscr P_{\mathcal O}$ with
			$\mathscr H^{\lambda\leftarrow\lambda}$, $\star^{\rm tw}$, $\mathsf a^{\rm tw}$,
			$\mathsf l^{\rm tw}$, $\mathsf r^{\rm tw}$, the
			$R_s^{\pm,\lambda\leftarrow\lambda}$, $I_\lambda$,
			$\mathsf T_\lambda\mathcal O_X$, $\Phi^{\lambda\leftarrow\lambda}$,
			$\chi^{\rm tw}$, $\mathsf u^{\rm tw}$ and the $\mathsf n^\lambda_{R_s^\pm}$ of the
			pairs $(R_s^\pm,\mathsf n_s^\pm)$ in place of $\mathscr H_{\rm geom}$,
			$\star$, $\mathsf a$, $\mathsf l$, $\mathsf r$, the
			$R_s^\pm$, $I$, $\mathcal O_X$, $\Phi$, $\chi$, $\mathsf u$ and the
			$\mathsf n_s^\pm$.  By Theorem~\ref{thm:integral-analytic-convolution}(ii)
			and~(iii), the computation after the definition of
			$\mathscr P_{\mathcal O}$ makes $\mathscr P_\lambda$ a monoidal groupoid.
			Then
			\[
			(A,\mathsf n_A)\longmapsto\bigl(\mathsf M_{\lambda,\lambda}(A),\
			\mathsf n^\lambda_A\bigr),\qquad
			f\longmapsto\mathsf M_{\lambda,\lambda}(f),
			\]
			with structure maps $\mathsf J_{B,A}$, is a monoidal equivalence
			$\mathscr P_{\mathcal O}\to\mathscr P_\lambda$.  Hence
			Theorem~\ref{thm:normalized-braid-action}(i) and~(ii) hold in
			$\mathscr P_\lambda$, with the $\varepsilon_s^{\pm,\lambda\leftarrow\lambda}$
			of (i), the relation isomorphisms transported in (ii) between
			products of the indicated invertible generators with all characters
			equal to $\lambda$, and the components of
			$\mathsf a^{\rm tw}$, $\mathsf l^{\rm tw}$, $\mathsf r^{\rm tw}$ in place of
			the $\varepsilon_s^\pm$, the isomorphisms of
			Corollary~\ref{cor:costandard-braids} and the components of $\mathsf a$,
			$\mathsf l$, $\mathsf r$.  For a normalized relation map $f$ of
			$\mathscr P_{\mathcal O}$, $f^{\rm tw}$ is normalized; in particular
			$\varepsilon_s^{\pm,\lambda\leftarrow\lambda}$ is normalized exactly when
			$\varepsilon_s^\pm$ is.
			\item[(iv)] The composite of $\mathsf F$ of
			Theorem~\ref{thm:normalized-braid-action}(iii), the equivalence of (iii),
			the forgetful functor and the action
			$(\Phi^{\lambda\leftarrow\lambda},\chi^{\rm tw},\mathsf u^{\rm tw})$ is a coherent
			ordinary action of $\Braid$ on $\mathscr C_\lambda$, with $\mathsf b_s$
			acting by $\Phi^{\lambda\leftarrow\lambda}_{R_s^{-,\lambda\leftarrow\lambda}}$
			and $\mathsf b_s^{-1}$ by
			$\Phi^{\lambda\leftarrow\lambda}_{R_s^{+,\lambda\leftarrow\lambda}}$.  The
			isomorphisms
			$\mathsf J_{A,M}:\Phi^{\lambda\leftarrow\lambda}_{\mathsf M_{\lambda,\lambda}(A)}
			(\mathsf T_\lambda M)\to\mathsf T_\lambda\Phi_A(M)$, with $A$ the kernel of
			$\mathsf F(g)$ and $M\in\Czero(X)$, make $\mathsf T_\lambda$ an
			equivariant equivalence. On $N\in\mathscr C_\lambda$ the comparison
			with the conjugate action of Theorem~\ref{thm:normalized-braid-action}(iii)
			is \eqref{eq:twisted-evaluation} with $\mu=\lambda$.
			\item[(v)] For $N\in\mathscr C_\lambda$, with $\check N$ and
			$\mathsf k_N$ as in Section~\ref{subsec:integral-analytic-transport}, the
			composite
			\[
			\Phi^{\mu\leftarrow\lambda}_{\mathsf M_{\mu,\lambda}(I)}(N)
			\xrightarrow{\ \operatorname{id}\star^{\rm tw}\mathsf k_N^{-1}\ }
			\mathsf M_{\mu,\lambda}(I)\star^{\rm tw}\mathsf T_\lambda\check N
			\xrightarrow{\ \mathsf J_{I,\check N}\ }
			\mathsf T_\mu\Phi_I(\check N)
			\xrightarrow{\ \mathsf T_\mu(\mathsf u_{\check N})\ }
			\mathsf T_\mu\mathsf T_\lambda^{-1}N
			\]
			is a natural isomorphism.  Thus
			$\Phi^{\mu\leftarrow\lambda}_{\mathsf M_{\mu,\lambda}(I)}$ is isomorphic to
			the exact equivalence $\mathsf T_\mu\mathsf T_\lambda^{-1}:
			\mathscr C_\lambda\to\mathscr C_\mu$.
		\end{enumerate}
	\end{corollary}
	\begin{proof}
		We write $\mathsf M$ for the Morita equivalence corresponding to
		the two outer characters.
		
		\emph{(i).}  The maps $\mathsf J$ are isomorphisms by
		Theorem~\ref{thm:integral-analytic-convolution}(i), and the maps
		$\varepsilon_s^\pm$ are isomorphisms by
		Theorem~\ref{thm:open-inverses}.  The assertion follows on
		identifying $\mathsf M_{\mu,\mu}(I)=I_\mu$.
		
		\emph{(ii).}  We first consider a single change of parentheses.
		By induction on the number of times we convolve with identities,
		it suffices to treat a component of $\mathsf a^{\rm tw}$.
		The assertion for a composite will then follow by concatenation.
		Let $C'$, $B'$, $A'$ be the twisted products of three consecutive
		blocks of factors, with parenthesizations $P_3$, $P_2$, $P_1$,
		untwisted counterparts $C$, $B$, $A$,
		comparisons $\mathsf J_3=\mathsf J_{P_3}$, $\mathsf J_2$, $\mathsf J_1$, and targets
		$\mathsf MC$, $\mathsf MB$, $\mathsf MA$.  The definition of the
		$\mathsf J_P$ and functoriality of $\star^{\rm tw}$ give
		\begin{align*}
			\mathsf J_{((P_3,P_2),P_1)}
			&=\mathsf J_{C\star B,A}\,\bigl(\mathsf J_{C,B}(\mathsf J_3\star^{\rm tw}
			\mathsf J_2)\star^{\rm tw}\mathsf J_1\bigr)\\
			&=\mathsf J_{C\star B,A}\,(\mathsf J_{C,B}\star^{\rm tw}\operatorname{id})\,
			\bigl((\mathsf J_3\star^{\rm tw}\mathsf J_2)\star^{\rm tw}\mathsf J_1\bigr),\\
			\mathsf J_{(P_3,(P_2,P_1))}
			&=\mathsf J_{C,B\star A}\,\bigl(\mathsf J_3\star^{\rm tw}
			\mathsf J_{B,A}(\mathsf J_2\star^{\rm tw}\mathsf J_1)\bigr)\\
			&=\mathsf J_{C,B\star A}\,(\operatorname{id}\star^{\rm tw}\mathsf J_{B,A})\,
			\bigl(\mathsf J_3\star^{\rm tw}(\mathsf J_2\star^{\rm tw}\mathsf J_1)\bigr).
		\end{align*}
		Naturality of $\mathsf a^{\rm tw}$ and \eqref{eq:twisted-hexagon} give
		\begin{align*}
			\mathsf J_{(P_3,(P_2,P_1))}\,\mathsf a^{\rm tw}_{C',B',A'}
			&=\mathsf J_{C,B\star A}\,(\operatorname{id}\star^{\rm tw}\mathsf J_{B,A})\,
			\mathsf a^{\rm tw}_{\mathsf MC,\mathsf MB,\mathsf MA}\,
			\bigl((\mathsf J_3\star^{\rm tw}\mathsf J_2)\star^{\rm tw}\mathsf J_1\bigr)\\
			&=\mathsf M(\mathsf a_{C,B,A})\,\mathsf J_{C\star B,A}\,
			(\mathsf J_{C,B}\star^{\rm tw}\operatorname{id})\,
			\bigl((\mathsf J_3\star^{\rm tw}\mathsf J_2)\star^{\rm tw}\mathsf J_1\bigr)\\
			&=\mathsf M(\mathsf a_{C,B,A})\,\mathsf J_{((P_3,P_2),P_1)}.
		\end{align*}
		The change of parentheses may also occur inside a longer
		product.  Starting with the three blocks just considered,
		we convolve successively with the identities on the remaining
		blocks.  This gives an induction on the parenthesization $P$.
		For the induction step let
		$f:\star^{\rm tw}_P\to\star^{\rm tw}_{P'}$ satisfy
		$\mathsf J_{P'}f=\mathsf M(\hat f)\,\mathsf J_P$, and let $D$, $E$, $E_1$
		be the untwisted products for $\bar P$, $P$, $P'$, so that
		$\hat f:E\to E_1$.  Functoriality of $\star^{\rm tw}$ and naturality of
		$\mathsf J_{D,-}$ at $\hat f$ give
		\begin{align*}
			\mathsf J_{(\bar P,P')}(\operatorname{id}\star^{\rm tw} f)
			&=\mathsf J_{D,E_1}\,(\mathsf J_{\bar P}\star^{\rm tw}\mathsf J_{P'}f)
			=\mathsf J_{D,E_1}\,\bigl(\mathsf J_{\bar P}\star^{\rm tw}
			\mathsf M(\hat f)\,\mathsf J_P\bigr)\\
			&=\mathsf J_{D,E_1}\,\bigl(\operatorname{id}\star^{\rm tw}
			\mathsf M(\hat f)\bigr)\,(\mathsf J_{\bar P}\star^{\rm tw}\mathsf J_P)
			=\mathsf M(\operatorname{id}\star\hat f)\,\mathsf J_{D,E}\,
			(\mathsf J_{\bar P}\star^{\rm tw}\mathsf J_P)\\
			&=\mathsf M(\operatorname{id}\star\hat f)\,\mathsf J_{(\bar P,P)},
		\end{align*}
		and likewise for $f\star^{\rm tw}\operatorname{id}$.  For (a),
		\[
		g^{\rm tw}_{P'}f=\mathsf M(g_{P'})\,\mathsf J_{P'}f
		=\mathsf M(g_{P'})\,\mathsf M(\hat f)\,\mathsf J_P
		=\mathsf M(g_{P'}\hat f)\,\mathsf J_P=\mathsf M(g_P)\,\mathsf J_P
		=g^{\rm tw}_P.
		\]
		For (b), $h^{\rm tw}$ is a composite of isomorphisms, and the first
		assertion for $f'$ gives
		$\mathsf J_{P'_2}f'=\mathsf M(\hat f')\,\mathsf J_{P_2}$, that is,
		$\mathsf J_{P'_2}^{-1}\mathsf M(\hat f')=f'\mathsf J_{P_2}^{-1}$; hence
		\begin{align*}
			h'^{\rm tw}f
			&=\mathsf J_{P'_2}^{-1}\,\mathsf M(h')\,\mathsf J_{P'_1}f
			=\mathsf J_{P'_2}^{-1}\,\mathsf M(h'\hat f)\,\mathsf J_{P_1}
			=\mathsf J_{P'_2}^{-1}\,\mathsf M(\hat f')\,\mathsf M(h)\,\mathsf J_{P_1}\\
			&=f'\,\mathsf J_{P_2}^{-1}\,\mathsf M(h)\,\mathsf J_{P_1}=f'h^{\rm tw}.
		\end{align*}
		The gallery comparisons and the $\mathrm{red}_{\mathbf s,P}$ satisfy
		$g_{P'}\hat f=g_P$ by the cited statements.
		
		\emph{(iii).}  If $A\simeq\star_P(R^\pm_{s_r},\ldots,R^\pm_{s_1})$, then
		$\mathsf J_P$ gives
		\[
		\mathsf M_{\lambda,\lambda}(A)\simeq
		\star^{\rm tw}_P(R^{\pm,\lambda\leftarrow\lambda}_{s_r},\ldots,
		R^{\pm,\lambda\leftarrow\lambda}_{s_1}),
		\]
		so
		$(\mathsf M_{\lambda,\lambda}(A),\mathsf n^\lambda_A)$ is an object of
		$\mathscr P_\lambda$.  It remains to see how the condition on
		a morphism changes when we replace the constant connection by
		its twist.  For an isomorphism $f:A\to B$ we use naturality of
		$\mathsf J_{-,\mathcal O_X}$ at $f$ to obtain
		\begin{align*}
			\mathsf n^\lambda_B\,
			\Phi^{\lambda\leftarrow\lambda}_{\mathsf M f}(\mathsf T_\lambda\mathcal O_X)
			&=\mathsf T_\lambda(\mathsf n_B)\,\mathsf J_{B,\mathcal O_X}\,
			(\mathsf Mf\star^{\rm tw}\operatorname{id})
			=\mathsf T_\lambda(\mathsf n_B)\,
			\mathsf T_\lambda(f\star\operatorname{id})\,\mathsf J_{A,\mathcal O_X}\\
			&=\mathsf T_\lambda\bigl(\mathsf n_B\,\Phi_f(\mathcal O_X)\bigr)\,
			\mathsf J_{A,\mathcal O_X}.
		\end{align*}
		As $\mathsf T_\lambda$ is faithful and $\mathsf J_{A,\mathcal O_X}$ is
		invertible, $\mathsf Mf$ is a morphism of $\mathscr P_\lambda$ exactly
		when $f$ is a morphism of $\mathscr P_{\mathcal O}$; as
		$\mathsf M_{\lambda,\lambda}$ is fully faithful, the functor is fully
		faithful.  Let $(A',\mathsf n')$ be an object of $\mathscr P_\lambda$, with
		$A=\star_P(R^\pm_{s_r},\ldots,R^\pm_{s_1})$ and
		$\psi:\mathsf M_{\lambda,\lambda}(A)\to A'$ the composite of
		$\mathsf J_P^{-1}$ and an isomorphism
		$\star^{\rm tw}_P(R^{\pm,\lambda\leftarrow\lambda}_{s_r},\ldots,
		R^{\pm,\lambda\leftarrow\lambda}_{s_1})\to A'$.  As $\mathsf T_\lambda$ is
		fully faithful,
		$\mathsf n'\,\Phi^{\lambda\leftarrow\lambda}_\psi(\mathsf T_\lambda
		\mathcal O_X)\,\mathsf J_{A,\mathcal O_X}^{-1}=\mathsf T_\lambda(\mathsf n_A)$
		for a unique map $\mathsf n_A$, invertible because $\mathsf T_\lambda$ is
		an equivalence, and $\psi$ is then a morphism
		$(\mathsf M_{\lambda,\lambda}(A),\mathsf n^\lambda_A)\to(A',\mathsf n')$.
		So the functor is an equivalence.
		
		It is monoidal: the structure maps $\mathsf J_{B,A}$ satisfy the coherence of
		Theorem~\ref{thm:integral-analytic-convolution}(iii), and they are
		morphisms of $\mathscr P_\lambda$.  For the latter, let
		$(B,\mathsf n_B)$, $(A,\mathsf n_A)$ be objects, so that
		$B\star A$ carries
		$\mathsf n_B\star\mathsf n_A=\mathsf n_B\,\Phi_B(\mathsf n_A)\,
		\mathsf a_{B,A,\mathcal O_X}$, since
		$\chi_{B,A}(\mathcal O_X)^{-1}=\mathsf a_{B,A,\mathcal O_X}$.  The
		coefficient case of \eqref{eq:twisted-hexagon}, with
		\[
		\chi^{\rm tw}_{\mathsf MB,\mathsf MA}(\mathsf T_\lambda\mathcal O_X)^{-1}
		=\mathsf a^{\rm tw}_{\mathsf MB,\mathsf MA,\mathsf T_\lambda\mathcal O_X},
		\]
		naturality of $\mathsf J_{B,-}$ at $\mathsf n_A$ and functoriality of
		$\star^{\rm tw}$ give
		\begin{align*}
			&(\mathsf n_B\star\mathsf n_A)^\lambda\,
			\Phi^{\lambda\leftarrow\lambda}_{\mathsf J_{B,A}}(\mathsf T_\lambda\mathcal O_X)\\
			&\quad =\mathsf T_\lambda\bigl(\mathsf n_B\,\Phi_B(\mathsf n_A)\,
			\mathsf a_{B,A,\mathcal O_X}\bigr)\,\mathsf J_{B\star A,\mathcal O_X}\,
			(\mathsf J_{B,A}\star^{\rm tw}\operatorname{id})\\
			&\quad =\mathsf T_\lambda\bigl(\mathsf n_B\,\Phi_B(\mathsf n_A)\bigr)\,
			\mathsf J_{B,\Phi_A\mathcal O_X}\,(\operatorname{id}\star^{\rm tw}
			\mathsf J_{A,\mathcal O_X})\,
			\mathsf a^{\rm tw}_{\mathsf MB,\mathsf MA,\mathsf T_\lambda\mathcal O_X}\\
			&\quad =\mathsf T_\lambda(\mathsf n_B)\,\mathsf J_{B,\mathcal O_X}\,
			\bigl(\operatorname{id}\star^{\rm tw}\mathsf T_\lambda(\mathsf n_A)\bigr)\,
			(\operatorname{id}\star^{\rm tw}\mathsf J_{A,\mathcal O_X})\,
			\mathsf a^{\rm tw}_{\mathsf MB,\mathsf MA,\mathsf T_\lambda\mathcal O_X}\\
			&\quad =\mathsf n^\lambda_B\,
			\Phi^{\lambda\leftarrow\lambda}_{\mathsf MB}(\mathsf n^\lambda_A)\,
			\chi^{\rm tw}_{\mathsf MB,\mathsf MA}(\mathsf T_\lambda\mathcal O_X)^{-1}\\
			&\quad=\mathsf n^\lambda_B\star^{\rm tw}\mathsf n^\lambda_A.
		\end{align*}
		On units, \eqref{eq:twisted-action-unit} gives
		$\mathsf n^\lambda_I=\mathsf T_\lambda(\mathsf u_{\mathcal O_X})\,
		\mathsf J_{I,\mathcal O_X}=\mathsf u^{\rm tw}_{\mathsf T_\lambda\mathcal O_X}$.
		
		The equivalence is bijective on morphism sets, and
		$\mathsf M_{\lambda,\lambda}(A)\simeq\mathsf M_{\lambda,\lambda}(B)$ forces
		$A\simeq B$; so Theorem~\ref{thm:normalized-braid-action}(i) transports.
		As $\mathsf M_{\lambda,\lambda}$ and $\mathsf T_\lambda$ are $K$-linear and
		fully faithful, each $(A',\mathsf n_{A'})$ in $\mathscr P_\lambda$ satisfies
		\[
		 \operatorname{End}_{\mathscr H^{\lambda\leftarrow\lambda}}(A')
		 =K\operatorname{id}_{A'},\qquad
		 \operatorname{End}_{\mathscr C_\lambda}(\mathsf T_\lambda\mathcal O_X)=K .
		\]
		Only the identity automorphism preserves the given normalization.
		Thus Theorem~\ref{thm:normalized-braid-action}(ii) transports as well. For
		objects $(A',\mathsf n_{A'})$, $(B',\mathsf n_{B'})$ of $\mathscr P_\lambda$
		and an isomorphism $f:A'\to B'$, the automorphism
		$\mathsf n_{B'}\Phi^{\lambda\leftarrow\lambda}_f(\mathsf T_\lambda\mathcal
		O_X)\mathsf n_{A'}^{-1}$ is $c_f\operatorname{id}$ for a unique
		$c_f\in K^\times$, and $\Phi^{\lambda\leftarrow\lambda}_{cf}
		=c\,\Phi^{\lambda\leftarrow\lambda}_f$, so $c_f^{-1}f$ is the only
		normalized multiple of $f$; two composites of morphisms of the monoidal
		groupoid $\mathscr P_\lambda$ with the same source and target are equal by
		the transported (i).  Each $\mathsf J_P$ is a composite of
		structure maps and their $\star^{\rm tw}$-products, hence a morphism of
		$\mathscr P_\lambda$ for the product normalizations; so
		$f^{\rm tw}=\mathsf J_{P'}^{-1}\mathsf M_{\lambda,\lambda}(f)\mathsf J_P$ is a
		morphism of $\mathscr P_\lambda$ exactly when $f$ is one of
		$\mathscr P_{\mathcal O}$. More precisely, for any isomorphism $f$
		between the underlying products with their prescribed normalizations,
		$c_f^{-1}f$ is normalized. Its image $c_f^{-1}f^{\rm tw}$ is normalized
		by $K$-linearity and the compatibility just proved. Uniqueness gives
		\[
		 c_{f^{\rm tw}}=c_f.
		\]
		For $\varepsilon_s^{\pm,\lambda\leftarrow\lambda}
		=\mathsf M(\varepsilon_s^\pm)\mathsf J_{R_s^\pm,R_s^\mp}$ the same applies,
		with target $(I_\lambda,\mathsf u^{\rm tw}_{\mathsf T_\lambda\mathcal O_X})$, the
		image of $(I,\mathsf u_{\mathcal O_X})$.
		
		\emph{(iv).}  The composite of monoidal functors is monoidal.  The kernel
		assigned to $g\in\Braid$ is $\mathsf F^\lambda(g)=
		\mathsf M_{\lambda,\lambda}(A)$, with $A$ the kernel of $\mathsf F(g)$.  Let $A^-$ be the kernel of
		$\mathsf F(g^{-1})$ and $j_g:A\star A^-\to I$ the underlying map of
		$\mathsf J_{g,g^{-1}}$.  Writing $\mathsf M$ for $\mathsf M_{\lambda,\lambda}$,
		the composite
		\[
		\Phi^{\lambda\leftarrow\lambda}_{\mathsf MA}\Phi^{\lambda\leftarrow\lambda}_{\mathsf MA^-}
		\xrightarrow{\ \chi^{\rm tw}_{\mathsf MA,\mathsf MA^-}\ }
		\Phi^{\lambda\leftarrow\lambda}_{\mathsf MA\star^{\rm tw}\mathsf MA^-}
		\xrightarrow{\ \Phi^{\lambda\leftarrow\lambda}_{\mathsf M(j_g)\mathsf J_{A,A^-}}\ }
		\Phi^{\lambda\leftarrow\lambda}_{I_\lambda}
		\xrightarrow{\ \mathsf u^{\rm tw}\ }\operatorname{Id}
		\]
		is an isomorphism, and so is the same composite with $g$ and $g^{-1}$
		exchanged.  Hence
		$\Phi^{\lambda\leftarrow\lambda}_{\mathsf F^\lambda(g)}$ is an
		autoequivalence with quasi-inverse
		$\Phi^{\lambda\leftarrow\lambda}_{\mathsf F^\lambda(g^{-1})}$.  The forgetful
		functor of $\mathscr P_\lambda$ composed with the equivalence of (iii) is
		$(\mathsf M_{\lambda,\lambda},\mathsf J)$ composed with the forgetful
		functor of $\mathscr P_{\mathcal O}$.  For $g,h\in\Braid$ let $B$, $A$,
		$C$ be the kernels of $\mathsf F(g)$, $\mathsf F(h)$, $\mathsf F(gh)$ and
		$j:B\star A\to C$ the underlying map of $\mathsf J_{g,h}$.  The comparisons
		of the two actions at $(g,h)$ are
		$\Phi^{\lambda\leftarrow\lambda}_{\mathsf M(j)\mathsf J_{B,A}}\,
		\chi^{\rm tw}_{\mathsf MB,\mathsf MA}$ and
		$\mathsf T_\lambda\,\Phi_j\,\chi_{B,A}\,\mathsf T_\lambda^{-1}\,
		\mathsf T_\lambda\Phi_B\bigl(\mathrm{ev}_{\Phi_A\mathsf T_\lambda^{-1}(-)}\bigr)$,
		where $\mathrm{ev}:\mathsf T_\lambda^{-1}\mathsf T_\lambda\to\operatorname{Id}$
		is the evaluation of $\mathcal L_\lambda^{-1}\otimes\mathcal L_\lambda$, so
		that the second composite starts at
		$\mathsf T_\lambda\Phi_B\mathsf T_\lambda^{-1}\,\mathsf T_\lambda\Phi_A\mathsf T_\lambda^{-1}$.  At
		$\mathsf T_\lambda M$, naturality of $\mathsf J_{-,M}$ at $j$ and the
		first identity of \eqref{eq:twisted-hexagon} for the coefficient $M$ give
		\begin{align*}
			&\mathsf J_{C,M}\,\bigl(\mathsf M(j)\,\mathsf J_{B,A}\star^{\rm tw}
			\operatorname{id}\bigr)\,
			(\mathsf a^{\rm tw}_{\mathsf MB,\mathsf MA,\mathsf T_\lambda M})^{-1}\\
			&\quad =\mathsf T_\lambda(j\star\operatorname{id})\,\mathsf J_{B\star A,M}\,
			(\mathsf J_{B,A}\star^{\rm tw}\operatorname{id})\,
			(\mathsf a^{\rm tw}_{\mathsf MB,\mathsf MA,\mathsf T_\lambda M})^{-1}\\
			&\quad =\mathsf T_\lambda\bigl((j\star\operatorname{id})\,\mathsf a_{B,A,M}^{-1}\bigr)\,\mathsf J_{B,\Phi_AM}\, \\
			&\qquad (\operatorname{id}\star^{\rm tw}\mathsf J_{A,M}),
		\end{align*}
		since $\operatorname{id}\star^{\rm tw}\mathsf J_{A,M}=\Phi^{\lambda\leftarrow\lambda}_{\mathsf MB}(\mathsf J_{A,M})$, this says that $\mathsf J_{C,M}$ composed with the twisted comparison at $(g,h)$ equals $\mathsf T_\lambda\bigl(\Phi_j\chi_{B,A}(M)\bigr)\,\mathsf J_{B,\Phi_AM}\,\Phi^{\lambda\leftarrow\lambda}_{\mathsf MB}(\mathsf J_{A,M})$. This is the compatibility of the $\mathsf J_{-,M}$ with the comparisons,
		as $\Phi_j\chi_{B,A}(M)=(j\star\operatorname{id})\,\mathsf a_{B,A,M}^{-1}$.
		The unit comparison of $\mathsf F$ is the identity of $(I,\mathsf u_{\mathcal O_X})$,
		and $\mathsf u^{\rm tw}_{\mathsf T_\lambda M}=\mathsf T_\lambda(\mathsf u_M)\,\mathsf J_{I,M}$
		is the compatibility with the units.

		Let us write the comparison on an arbitrary twisted coefficient.
		Put $T=\mathsf T_\lambda$, $S=T^{-1}$, $e=\mathrm{ev}:ST\to1$
		and $k=\mathsf k:TS\to1$. For the kernel $A_g$ of $\mathsf F(g)$ write
		$F_g=\Phi_{A_g}$, $D_g=\Phi^{\lambda\leftarrow\lambda}_{\mathsf M A_g}$
		and $z_{g,M}=\mathsf J_{A_g,M}$. Denote the two multiplication maps
		by $m_{g,h}:F_g F_h\to F_{gh}$ and $d_{g,h}:D_g D_h\to D_{gh}$.
		With this notation the preceding computation gives
		\[
		 z_{gh,M}d_{g,h,TM}
		 =T(m_{g,h,M})\,z_{g,F_h M}\,D_g(z_{h,M}).
		\]
		By \eqref{eq:twisted-evaluation}, the map to the conjugate functor is
		\[
		 \Theta_{g,N}=z_{g,SN}\,D_g(k_N^{-1}):D_gN\longrightarrow TF_gSN.
		\]
		Its compatibility with multiplication follows by evaluating the preceding
		identity at $SN$. Indeed, the conjugate multiplication is
		$\bar m_{g,h,N}=T(m_{g,h,SN})\,TF_g(e_{F_hSN})$. Naturality of $k^{-1}$
		at $\Theta_{h,N}$ and $k_{TP}=T(e_P)$ give
		\[
		 T\bigl(e_{F_hSN}\,S(\Theta_{h,N})\bigr) k_{D_hN}^{-1}
		 =\Theta_{h,N}.
		\]
		Consequently, we use in turn the preceding identity with
		naturality of $z_g$ at $e_{F_hSN}S(\Theta_{h,N})$, then
		$D_g(\Theta_{h,N})=D_g(z_{h,SN})\,D_gD_h(k_N^{-1})$ with the
		identity for $z_{gh}$ at $M=SN$, and finally naturality of
		$d_{g,h}$ at $k_N^{-1}$:
		\[
		 \begin{aligned}
		 \bar m_{g,h,N}\,TF_g S(\Theta_{h,N})\,\Theta_{g,D_hN}
		 &=T(m_{g,h,SN})\,z_{g,F_h SN}\,D_g(\Theta_{h,N})\\
		 &=z_{gh,SN}\,d_{g,h,TSN}\,D_gD_h(k_N^{-1})\\
		 &=\Theta_{gh,N}\,d_{g,h,N}.
		 \end{aligned}
		\]
		At the identity we obtain
		$k_N\,T(\mathsf u_{SN})\,\Theta_{1,N}
		=k_N\,\mathsf u^{\rm tw}_{TSN}\,D_1(k_N^{-1})=\mathsf u^{\rm tw}_N$.
		
		\emph{(v).}  The first two arrows compose to
		\eqref{eq:twisted-evaluation} for $A=I$, and $\mathsf u$ is a natural isomorphism
		by Theorem~\ref{thm:monoidal-geometric-action}.  As $\mathsf T_\lambda$
		and $\mathsf T_\mu$ are exact equivalences, so is
		$\mathsf T_\mu\mathsf T_\lambda^{-1}:\mathscr C_\lambda\to\mathscr C_\mu$,
		with quasi-inverse $\mathsf T_\lambda\mathsf T_\mu^{-1}$.
	\end{proof}
	
	\subsection{Examples in ranks one and two}
	
	Let us illustrate the preceding results by computing the effect
	of the kernels on a module supported at a point.  In this case
	one of the two flags is fixed, and the calculation reduces to
	an inverse image on the corresponding fibre.
	
	\emph{Evaluation on a point module.}
	For $x\in X(K)$ write $i_x:\operatorname{Sp}K\to X$,
	$\delta_x=i_{x,+}K$ and $h_x(z)=(x,z)$.  Consider the Cartesian square
	\[
	\begin{tikzcd}
		X\arrow[r,"h_x"]\arrow[d,"q"'] & X^2\arrow[d,"p_0"]\\
		\operatorname{Sp}K\arrow[r,"i_x"'] & X .
	\end{tikzcd}
	\]
	Here $q$ is the structure map.  The immersion $i_x$ is projective and
	$K$ is $0$-holonomic \cite[Proposition~4.3]{BodeHolonomic}.  The
	complex $p_0^!\delta_x$ is $0$-holonomic
	\cite[Proposition~4.11 and Corollary~4.9]{BodeHolonomic}, hence a
	$\mathcal C$-complex.  Base change \cite[Theorem~4.10]{BodeHolonomic}
	and \eqref{eq:dagger-definition} give
	\[
	p_0^\dagger\delta_x=(p_0^!i_{x,+}K)[-n]
	\simeq h_{x,+}(q^!K)[-n]\simeq h_{x,+}\mathcal O_X .
	\]
	For $A\in\mathscr H_{\rm geom}\subset\Czero(X^2)$, symmetry and
	\eqref{eq:internal-projection-unit} for the closed immersion $h_x$
	give, naturally in $A$,
	\[
	\begin{aligned}
		\Phi_A(\delta_x)
		&\simeq p_{1,+}\bigl((h_{x,+}\mathcal O_X)
		\widetilde\otimes^{\mathbf L}_{\mathcal O_{X^2}}A\bigr)\\
		&\xrightarrow{\ p_{1,+}\mathrm{pf}_{h_x,A}\ }
		p_{1,+}h_{x,+}h_x^\dagger A
		\xrightarrow[\ p_1h_x=1_X\ ]{\ \sim\ }h_x^\dagger A .
	\end{aligned}
	\]
	In particular, for $y\in X(K)$ and $\xi=h_xi_y$,
	\[
	i_y^!\Phi_A(\delta_x)\simeq i_y^!h_x^!A[n]\simeq\xi^!A[n].
	\]
	
	\begin{example}[One simple reflection]
		\label{ex:one-simple-reflection}
		Let $G=\mathrm{SL}_2$.  Then $X=\mathbb P^1$, $X_s$ is a point,
		$Z_s=X^2$ and $i_s=\operatorname{id}_{X^2}$, so $Q_s=\mathcal O_{X^2}[1]$,
		$\delta_s=\Delta$ and $O_s=X^2\setminus\Delta(X)$.
		
		\emph{The quadratic relation.}  For the word $(s,s)$ one has
		$E_{(s,s)}=X^3$, with points $(x_0,x_1,x_2)$, and $\beta_{(s,s)}=q_{02}$
		forgets the middle point.  Through $X^3\simeq X^2\times\mathbb P^1$,
		$(x_0,x_1,x_2)\mapsto((x_0,x_2),x_1)$, the map $q_{02}$ is the projection
		$f$ of Lemma~\ref{lem:product-p1-action} for $Z=X^2$.  The comparison of
		Theorem~\ref{thm:general-gallery-comparison}, followed by the shift by $[2]$
		of the isomorphism of Lemma~\ref{lem:product-p1-action}, is
		\[
		Q_s\star Q_s
		\xrightarrow{\ \Lambda_{Z_s,Z_s}\ }
		\bigl(q_{02,+}\mathcal O_{X^3}\bigr)[2]
		\xrightarrow{\ \sim\ }
		\mathcal O_{X^2}[3]\oplus\mathcal O_{X^2}[1]
		=Q_s[2]\oplus Q_s .
		\]
		This recovers the objects of the decomposition of
		Theorem~\ref{thm:global-simple-quadratic}.
		
		\emph{The open kernels.}  Here $R_s^+=(j_{s,!}\mathcal O_{O_s})[1]$ and
		$R_s^-=(j_{s,+}\mathcal O_{O_s})[-1]$.  The first two arrows of the
		localization triangle \eqref{eq:diagonal-localization} and of its dual
		\eqref{eq:diagonal-dual-localization} are
		\[
		\Delta_+(\mathcal O_X[-1])\to\mathcal O_{X^2}\to j_{s,+}\mathcal O_{O_s},
		\qquad
		j_{s,!}\mathcal O_{O_s}\to\mathcal O_{X^2}\to\Delta_+(\mathcal O_X[1]).
		\]
		After the shift by $[1]$ and the identifications $\mathrm t_{\mp1}$ of
		$\bigl(\Delta_+(\mathcal O_X[\mp1])\bigr)[1]$ with $I$ and $I[2]$, they are
		the first two arrows $I\to Q_s\to R_s^-[2]$ and $R_s^+\to Q_s\to I[2]$ of
		Proposition~\ref{prop:intrinsic-open-triangles}.  Here $\Braid=\mathbb Z$,
		generated by $\mathsf b_s$.  By Theorem~\ref{thm:normalized-braid-action}(iii),
		through the monoidal structure of $\mathsf F$, the maps $\chi$ and, for
		$k=0$, the unit $\mathsf u$, the element $\mathsf b_s^k$ acts by
		$\Phi_{R_s^-}^{\circ k}$ for $k\ge0$ and by $\Phi_{R_s^+}^{\circ(-k)}$ for
		$k<0$.
		
		\emph{The constant connection.}  By $\mathrm{cc}_{Q_s}$ and
		Lemma~\ref{lem:product-p1-action},
		\[
		\Phi_{Q_s}(\mathcal O_X)
		\simeq (p_{1,+}\mathcal O_{X^2})[1]
		\simeq(\mathcal O_X[1]\oplus\mathcal O_X[-1])[1]
		=\mathcal O_X[2]\oplus\mathcal O_X .
		\]
		If $\Phi_{Q_s}$ were an equivalence, it would induce a ring
		isomorphism from $\operatorname{End}(\mathcal O_X)=K$ onto
		$\operatorname{End}(\mathcal O_X[2]\oplus\mathcal O_X)$.  The field $K$
		has no idempotents other than $0$ and $1$, whereas the projection onto
		the first summand followed by its inclusion is a third one.  Thus
		$\Phi_{Q_s}$ is not an equivalence.  For the open kernel, identify
		$\Phi_{R_s^-}(\mathcal O_X)$ with $J_s[-1]$ as in
		Lemma~\ref{lem:constant-normalization}(iii).  Under this identification
		\[
		\mathcal O_X\xrightarrow{\ \iota_0[-1]\ }
		(p_{1,+}\mathcal O_{X^2})[-1]
		\xrightarrow{\ (p_{1,+}\mathrm{res}_{\Delta})[-1]\ }
		J_s[-1]\xrightarrow{\ \mathsf n_s^-\ }\mathcal O_X
		\]
		is $\ell_s[-1]^{-1}\ell_s[-1]=1$.  Here $\iota_0$ is the global
		class of $1$.  In the relative \v Cech complex the constant
		cocycle $(1,1)$ represents $\iota_0^{\rm loc}$.  The base has
		dimension one, so the comparison in the proof of
		Theorem~\ref{thm:relative-chern-splitting} gives
		$\iota_0^U=-\iota_0^{\rm loc}$.  As $\iota_0^U=b\,\iota_0|_U$ by
		Theorem~\ref{thm:relative-chern-splitting}, the
		restriction of the global class $\iota_0$ to a chart $U$ is
		represented in that complex by $(-1,-1)$.
		
		Let us isolate the estimate for primitives on the affine line that
		occurs in the fibre calculation for $\ell_s$ of
		Lemma~\ref{lem:constant-normalization}(iii). For the passage from
		discs to the full line in the derived calculation we refer to the
		proof of Lemma~\ref{lem:normal-gysin-residue}(ii).
		On the complement of the distinguished point in a fibre,
		a differential $\sum_{k\ge0}a_kt^k\,dt$ has the
		entire primitive $\sum_{k\ge0}a_kt^{k+1}/(k+1)$.  Indeed $|k+1|^{-1}=p^{v_p(k+1)}\leq k+1$, since the absolute value of $K$ extends that of $\mathbb Q_p$, and $|a_k|(R')^k\to0$, since the series converges on the disc of radius $R'$. Hence for radii
		$R'>R>0$,
		\[
		\left|\frac{a_k}{k+1}\right|R^{k+1}
		\leq R(k+1)(R/R')^k\,|a_k|(R')^k\longrightarrow0 .
		\]
		The use of a larger radius explains the difference with
		Example~\ref{ex:disc-heart}.
		
		\emph{A point module.}  We have $\mathbb D_X\delta_x\simeq
		i_{x,+}\mathbb D_{\operatorname{Sp}K}K\simeq\delta_x$ by
		Lemma~\ref{lem:closed-immersion-duality}(iii).  Write
		$j_x:U_x=X\setminus\{x\}\hookrightarrow X$.  On the slice $h_x$
		a local equation $t_1-t_0$ of the diagonal becomes $t-t(x)$.
		Thus $h_x^{-1}\Delta$ is a smooth divisor, and
		\eqref{eq:transverse-localization-C} gives
		\[
		\begin{aligned}
			\Phi_{Q_s}(\delta_x)&\simeq h_x^\dagger\mathcal O_{X^2}[1]
			\simeq\mathcal O_X[1],\\
			\Phi_{R_s^-}(\delta_x)&\simeq h_x^\dagger j_{s,+}\mathcal O_{O_s}[-1]
			\simeq j_{x,+}\mathcal O_{U_x}[-1],\\
			\Phi_{R_s^+}(\delta_x)&\simeq h_x^\dagger j_{s,!}\mathcal O_{O_s}[1]
			\simeq j_{x,!}\mathcal O_{U_x}[1].
		\end{aligned}
		\]
		For the localization arrows the compatibilities of
		Theorem~\ref{thm:localization-cubes}(ii)--(iii) give the commutative
		diagram, with the self-dualities of that theorem,
		\[
		\begin{tikzcd}[column sep=large]
			h_x^\dagger j_{s,!}\mathcal O_{O_s}
			\arrow[r,"h_x^\dagger\eta^!"]\arrow[d,"d^{-1}"']&
			h_x^\dagger\mathcal O_{X^2}
			\arrow[r,"h_x^\dagger\eta"]\arrow[d,"\mathrm{so}_{h_x}"]&
			h_x^\dagger j_{s,+}\mathcal O_{O_s}\arrow[d,"b"]\\
			j_{x,!}\mathcal O_{U_x}\arrow[r,"\eta'^!"']&
			\mathcal O_X\arrow[r,"\eta'"']& j_{x,+}\mathcal O_{U_x}.
		\end{tikzcd}
		\]
		The two arrows involving $\delta_x$ in the evaluated triangles of
		Proposition~\ref{prop:intrinsic-open-triangles},
		$\delta_x\to\mathcal O_X[1]$ and $\mathcal O_X[1]\to\delta_x[2]$,
		are nonzero.  If the first vanished, the split triangle would give
		$\Phi_{R_s^-}(\delta_x)\simeq\mathcal O_X[-1]\oplus\delta_x[-1]$.
		If the second vanished, it would give
		$\Phi_{R_s^+}(\delta_x)\simeq\mathcal O_X[1]\oplus\delta_x[1]$.
		Either splitting contradicts $\operatorname{End}(\delta_x)=K$ by
		Kashiwara's equivalence \cite[Theorem~2.6(i)]{BodeHolonomic}, which gives $\operatorname{End}(\delta_x)=\operatorname{End}(i_{x,+}K)\simeq\operatorname{End}_K(K)=K$, and the equivalences of Theorem~\ref{thm:open-inverses}. Indeed $\Phi_{R_s^\mp}$ is an equivalence, so $\operatorname{End}(\Phi_{R_s^\mp}(\delta_x))\simeq K$ has no idempotents other than $0$ and $1$. In the split sum $\mathcal O_X[\mp1]\oplus\delta_x[\mp1]$ both summands are nonzero, and the projection onto $\mathcal O_X[\mp1]$ followed by its inclusion is a third idempotent.
		In each order the chosen inverse isomorphism gives a return map
		\[
		\Phi_{R_s^\pm}\Phi_{R_s^\mp}(\delta_x)
		\xrightarrow{\ \chi_{R_s^\pm,R_s^\mp}(\delta_x)\ }
		\Phi_{R_s^\pm\star R_s^\mp}(\delta_x)
		\xrightarrow{\ \Phi_{\varepsilon_s^\pm}(\delta_x)\ }
		\Phi_I(\delta_x)\xrightarrow{\ \mathsf u_{\delta_x}\ }\delta_x .
		\]
		For the normalized comparison, replace $\varepsilon_s^\pm$ in this
		display by $c_{\varepsilon_s^\pm}^{-1}\varepsilon_s^\pm$.
		Here $c_{\varepsilon_s^+}=1$ by the choice of the normalization.
	\end{example}
	
	\begin{example}[A reduced type-$A_2$ gallery]
		\label{ex:reduced-A2}
		Let $G=\mathrm{SL}_3$ with simple reflections $s,t$, so $m_{st}=3$.  The
		words $\mathbf s^{st}=(s,t,s)$ and $\mathbf s^{ts}=(t,s,t)$ are reduced
		expressions of the longest element $w_0$.  Corollary~\ref{cor:positive-open-braid} gives, for every parenthesization $P$, isomorphisms
		\begin{align*}
			&\star_P(R_s^-,R_t^-,R_s^-) \\
			&\quad \xrightarrow{\ \mathrm{red}_{\mathbf s^{st},P}\ }
			\bigl((\jmath_{w_0})_+\mathcal O_{O_{w_0}}\bigr)[-3]=K^-_{w_0} \\
			&\quad \xleftarrow{\ \mathrm{red}_{\mathbf s^{ts},P}\ }
			\star_P(R_t^-,R_s^-,R_t^-),
		\end{align*}
		and $\mathrm{brd}^{st}_{P,P}=
		\mathrm{red}_{\mathbf s^{ts},P}^{-1}\,\mathrm{red}_{\mathbf s^{st},P}$ of
		the same corollary is the first isomorphism of
		Corollary~\ref{cor:costandard-braids}.  By
		Theorem~\ref{thm:normalized-braid-action}(ii) it has exactly one
		normalized scalar multiple.  Since $w_0^{-1}=w_0$,
		\eqref{eq:standard-reduced} for both words makes
		$\star_P(R_s^+,R_t^+,R_s^+)$ and $\star_P(R_t^+,R_s^+,R_t^+)$ two-sided
		convolution inverses of $K^-_{w_0}$, and $\eta^+_{\mathbf s^{st},P}$ and
		$\eta^-_{\mathbf s^{ts},P}$ define the second isomorphism
		$\mathrm{brd}^{st,+}_{P,P}$ of Corollary~\ref{cor:costandard-braids}.
	\end{example}
	
	\begin{example}[Integral parameter change]
		\label{ex:parameter-change}
		Let $\lambda,\mu\in X^*(T)$.  By
		Corollary~\ref{cor:integral-braid-action}(v),
		$\Phi^{\mu\leftarrow\lambda}_{\mathsf M_{\mu,\lambda}(I)}$ is isomorphic to
		$N\mapsto\mathcal L_\mu\otimes_{\mathcal O_X}
		(\mathcal L_\lambda^{-1}\otimes_{\mathcal O_X}N)$.  With
		$\mathsf m=\mathsf l_I=\mathsf r_I:I\star I\to I$ of
		Theorem~\ref{thm:monoidal-geometric-action}, the composites
		\[
		\begin{aligned}
			\mathsf M_{\lambda,\mu}(I)\star^{\rm tw}\mathsf M_{\mu,\lambda}(I)
			&\xrightarrow{\ \mathsf J_{I,I}\ }\mathsf M_{\lambda,\lambda}(I\star I)
			\xrightarrow{\ \mathsf M_{\lambda,\lambda}(\mathsf m)\ }I_\lambda,\\
			\mathsf M_{\mu,\lambda}(I)\star^{\rm tw}\mathsf M_{\lambda,\mu}(I)
			&\xrightarrow{\ \mathsf J_{I,I}\ }\mathsf M_{\mu,\mu}(I\star I)
			\xrightarrow{\ \mathsf M_{\mu,\mu}(\mathsf m)\ }I_\mu
		\end{aligned}
		\]
		are isomorphisms by Theorem~\ref{thm:integral-analytic-convolution}(i).
		For $\mu=\lambda$ both are $\mathsf m_\lambda$ of
		Theorem~\ref{thm:integral-analytic-convolution}(iii).

		For $G=\mathrm{SL}_2$ index the characters by the degree of the
		associated line bundle, so $\mathcal L_\lambda=\mathcal O(a)$ and
		$\mathcal L_\mu=\mathcal O(b)$.  In \eqref{eq:twisted-evaluation} the functor
		$\mathsf T_\lambda^{-1}$ removes the input twist.
		For instance, take $N=\mathsf T_\lambda M$ with $M\in\Czero(X)$.
		For $A=I$ the target of \eqref{eq:twisted-evaluation} is
		$\mathsf T_\mu\Phi_I(\check N)$. We first apply
		$\mathsf T_\mu(\mathsf u_{\check N})$ as in
		Corollary~\ref{cor:integral-braid-action}(v) and then
		$\mathsf T_\mu(\mathrm{ev}_M)$, given by
		\[
		\mathcal O(b)\otimes\mathcal O(-a)\otimes
		\bigl(\mathcal O(a)\otimes M\bigr)
		\longrightarrow\mathcal O(b)\otimes M,\qquad
		v\otimes\phi\otimes u\otimes m\longmapsto v\otimes\phi(u)m ,
		\]
		where all tensor products are over $\mathcal O_X$.  It is the
		evaluation of $\mathcal O(-a)\otimes\mathcal O(a)$, so it is defined on
		all of $X$. For $A=R_s^-$ we instead apply
		$\mathsf T_\mu\Phi_{R_s^-}(\mathrm{ev}_M)$ after
		\eqref{eq:twisted-evaluation}. Taking $M=\delta_x$ gives
		\[
		\Phi^{\mu\leftarrow\lambda}_{\mathsf M_{\mu,\lambda}(R_s^-)}
		(\mathcal O(a)\otimes\delta_x)
		\simeq \mathcal O(b)\otimes j_{x,+}\mathcal O_{U_x}[-1]
		\]
		by Example~\ref{ex:one-simple-reflection}.
	\end{example}
	\subsection{\texorpdfstring{Closed correspondences in type $A_2$}{Closed correspondences in type A2}}
	\label{subsec:closed-braid-obstruction}
	
	Let us return to the failure of the braid relation for $C'_s$
	and $C'_t$ in the introduction. For closed kernels we can detect
	the failure of the same relation on a single fibre.
	In Example~\ref{ex:reduced-A2} the two reduced expressions of the
	longest element of the Weyl group of $\mathrm{SL}_3$ give isomorphic
	products of open kernels.  Let us compare the two products obtained
	by allowing consecutive flags to coincide.
	
	Let $G=\mathrm{SL}_3$ with $B$ the upper triangular Borel subgroup, so
	$X=(G/B)^{\rm rig}$ is the rigid flag variety of $K^3$ and $n=3$.
	Write a flag as $(L\subset V)$, with $L$ a line and $V$ a plane.  Let
	$s,t$ be the simple reflections for which $X_s$ is the variety of planes
	and $X_t$ the variety of lines.  Thus $(x_0,x_1)\in Z_s$ when $x_0,x_1$
	have the same plane, and $(x_0,x_1)\in Z_t$ when they have the same
	line.  For the words $\mathbf u=(s,t,s)$ and $\mathbf v=(t,s,t)$,
	Definition~\ref{def:gallery-kernels} gives
	\[
	Q_{\mathbf u}=\beta_{\mathbf u,+}\mathcal O_{E_{\mathbf u}}[3],\qquad
	Q_{\mathbf v}=\beta_{\mathbf v,+}\mathcal O_{E_{\mathbf v}}[3].
	\]
	For $\mathbf w\in\{\mathbf u,\mathbf v\}$, let $E^{\rm alg}_{\mathbf w}$
	be the same fibre product of the schemes $G/B\times_{G/P_{w_j}}G/B$, one
	for each letter $w_j$ of $\mathbf w$, with
	endpoint morphism $\beta^{\rm alg}_{\mathbf w}$ to $(G/B)^2$.
	Analytification preserves fibre products by its universal property, so
	$E_{\mathbf w}$ and $\beta_{\mathbf w}$ are the analytifications of
	$E^{\rm alg}_{\mathbf w}$ and $\beta^{\rm alg}_{\mathbf w}$.  By
	Lemma~\ref{lem:gallery-geometry}, $E_{\mathbf w}$ is smooth of dimension
	$n+3=6$, its first endpoint is smooth and its last endpoint is
	projective; the factorization following
	Definition~\ref{def:analytic-convolution} shows that
	$\beta_{\mathbf w}$ is projective.
	
	\begin{proposition}[Closed kernels fail the type-$A_2$ braid relation]
		\label{prop:closed-A2-failure}
		The kernels $Q_{\mathbf u}$ and $Q_{\mathbf v}$ are not isomorphic in
		$\mathscr D_{\rm amb}(X^2)$.  Consequently, for all parenthesizations
		$P,P'$, $\star_P(Q_s,Q_t,Q_s)\not\simeq\star_{P'}(Q_t,Q_s,Q_t)$.
	\end{proposition}
	\begin{proof}
		\emph{The fibres.}  We want the intermediate line to vary in
		one gallery while the intermediate plane is forced in the
		other.  For this it suffices to take two flags with the same
		plane and distinct lines, since the two lines span the plane.
		Choose distinct $K$-rational lines $L_0,L_3$ in a
		$K$-rational plane $V_0$, so $V_0=L_0\oplus L_3$, and let
		\[
		\xi=\bigl((L_0\subset V_0),(L_3\subset V_0)\bigr)
		\colon\operatorname{Sp}K\longrightarrow X^2 .
		\]
		Let $R$ be a $K$-algebra and write $M_R=M\otimes_KR$.  An $R$-point of
		$(\beta^{\rm alg}_{\mathbf u})^{-1}(\xi)$ is a chain of flags of direct
		summands of $R^3$
		\[
		(L_{0,R}\subset V_{0,R}),\ (L_1\subset V_1),\ (L_2\subset V_2),\
		(L_{3,R}\subset V_{0,R})
		\]
		with $V_1=V_{0,R}$ (first step $s$), $L_2=L_1$ (step $t$) and
		$V_2=V_{0,R}$ (last step $s$).  Since $V_{0,R}$ is a direct summand of
		$R^3$, a submodule of $V_{0,R}$ is a direct summand of $V_{0,R}$ if and
		only if it is one of $R^3$.  The chain is therefore determined by the
		rank-one direct summand $L_1$ of $V_{0,R}$, and every such $L_1$ gives
		the chain $(L_{0,R}\subset V_{0,R}),(L_1\subset V_{0,R}),
		(L_1\subset V_{0,R}),(L_{3,R}\subset V_{0,R})$.  Functorially in $R$,
		the fibre is the scheme of lines in $V_0$, and $L_0,L_3$ identify it with
		$\mathbb P^1_K$:
		\[
		(\beta^{\rm alg}_{\mathbf u})^{-1}(\xi)\simeq\mathbb P^1_K .
		\]
		An $R$-point of $(\beta^{\rm alg}_{\mathbf v})^{-1}(\xi)$ is such a
		chain with $L_1=L_{0,R}$ (first step $t$), $V_2=V_1$ (step $s$) and
		$L_2=L_{3,R}$ (last step $t$).  Then $V_1$ contains
		$L_{0,R}\oplus L_{3,R}=V_{0,R}$.  Both are rank-two direct summands of
		$R^3$, so $V_1/V_{0,R}$ is a rank-zero direct summand of
		$R^3/V_{0,R}$, hence zero, and $V_1=V_{0,R}$.  The chain
		$(L_{0,R}\subset V_{0,R}),(L_{0,R}\subset V_{0,R}),
		(L_{3,R}\subset V_{0,R}),(L_{3,R}\subset V_{0,R})$ is the only one, so
		\[
		(\beta^{\rm alg}_{\mathbf v})^{-1}(\xi)\simeq\operatorname{Spec}K .
		\]
		Analytification preserves fibre products, so
		$\beta_{\mathbf u}^{-1}(\xi)\simeq(\mathbb P^1_K)^{\rm rig}$ and
		$\beta_{\mathbf v}^{-1}(\xi)\simeq\operatorname{Sp}K$.
		
		\emph{Base change.}  Let us now determine in which degree we
		can distinguish the two kernels.  We must keep track of the
		dimension of the fibre when taking the extraordinary inverse
		image of the constant connection on the gallery.
		For $\mathbf w\in\{\mathbf u,\mathbf v\}$ put
		$E=E_{\mathbf w}$, $\beta=\beta_{\mathbf w}$, $F=\beta^{-1}(\xi)$ and
		$d=\dim F$; let $g\colon F\hookrightarrow E$ be the base change of $\xi$
		and $p_F\colon F\to\operatorname{Sp}K$ the structure map.  The spaces
		$E$, $X^2$, $F$, $\operatorname{Sp}K$ are smooth and $\beta$ is
		projective.  The integrable connection $\mathcal O_E$ is $0$-holonomic
		\cite[Proposition~4.3]{BodeHolonomic}, and $\xi^!\beta_+\mathcal O_E$ is
		$0$-holonomic \cite[Proposition~4.11 and Corollary~4.9]{BodeHolonomic},
		hence a $\mathcal C$-complex.  Base change \cite[Theorem~4.10]{BodeHolonomic}
		gives $\xi^!\beta_+\mathcal O_E\simeq p_{F,+}g^!\mathcal O_E$.  As
		$\dim F-\dim E=d-6$, \eqref{eq:dagger-definition} and
		Lemma~\ref{lem:analytic-coefficients} give
		$g^!\mathcal O_E=g^\dagger\mathcal O_E[d-6]\simeq\mathcal O_F[d-6]$, so
		\[
		\xi^!Q_{\mathbf w}\simeq p_{F,+}\mathcal O_F[d-3].
		\]
		For $\mathbf w=\mathbf u$ we have $d=1$, $F\simeq\mathbb P^1$, and
		Lemma~\ref{lem:product-p1-action} over the base $\operatorname{Sp}K$
		gives $p_{F,+}\mathcal O_F\simeq K[1]\oplus K[-1]$.  For
		$\mathbf w=\mathbf v$ we have $d=0$ and $p_F$ is the identity.
		Therefore
		\begin{align*}
			\xi^!Q_{\mathbf u}&\simeq(K[1]\oplus K[-1])[-2]=K[-1]\oplus K[-3],\\
			\xi^!Q_{\mathbf v}&\simeq K[-3].
		\end{align*}
		Thus $H^1(\xi^!Q_{\mathbf u})=K$ and $H^1(\xi^!Q_{\mathbf v})=0$, so
		$Q_{\mathbf u}\not\simeq Q_{\mathbf v}$.
		
		\emph{Triple products.}  By Definition~\ref{def:gallery-kernels},
		$Q_{(s)}=Q_s$ and $Q_{(t)}=Q_t$.  For words $\mathbf a,\mathbf b$ let
		$\Lambda_{\mathbf a,\mathbf b}\colon Q_{\mathbf b}\star
		Q_{\mathbf a}\xrightarrow{\sim}Q_{\mathbf a\mathbf b}$ be the
		isomorphism of Theorem~\ref{thm:general-gallery-comparison}.  The two
		parenthesizations of $(Q_s,Q_t,Q_s)$ are identified with
		$Q_{\mathbf u}$ by
		\begin{align*}
			&Q_s\star(Q_t\star Q_s)
			\xrightarrow{\ \operatorname{id}\star\Lambda_{(s),(t)}\ }
			Q_s\star Q_{(s,t)}
			\xrightarrow{\ \Lambda_{(s,t),(s)}\ }Q_{\mathbf u},\\
			&(Q_s\star Q_t)\star Q_s
			\xrightarrow{\ \Lambda_{(t),(s)}\star\operatorname{id}\ }
			Q_{(t,s)}\star Q_s
			\xrightarrow{\ \Lambda_{(s),(t,s)}\ }Q_{\mathbf u}.
		\end{align*}
		Exchanging $s$ and $t$ identifies both parenthesizations of
		$(Q_t,Q_s,Q_t)$ with $Q_{\mathbf v}$.
	\end{proof}
	
	\begin{example}[Opposite flags and a point module]\label{ex:point-A2}
		Write $x=(L_0\subset V_0)$ and $y=(L_3\subset V_0)$ for the flags of
		Proposition~\ref{prop:closed-A2-failure}.  Evaluation at $\delta_x$
		followed by $i_y^!$ detects the difference between the two functors.
		Indeed, $n=3$ and the fibre calculation gives
		\[
		\begin{aligned}
			i_y^!\Phi_{Q_{\mathbf u}}(\delta_x)
			&\simeq \xi^!Q_{\mathbf u}[3]\simeq(K[-1]\oplus K[-3])[3]
			\simeq K[2]\oplus K,\\
			i_y^!\Phi_{Q_{\mathbf v}}(\delta_x)
			&\simeq \xi^!Q_{\mathbf v}[3]\simeq K.
		\end{aligned}
		\]
		Their cohomology in degree $-2$ is $K$ and $0$, respectively.
		
		For the open products of Example~\ref{ex:reduced-A2} let
		$C_x=\{(L\subset V):L\not\subset V_0,\ L_0\not\subset V\}$
		and let $v:C_x\hookrightarrow X$.  We have $C_x=h_x^{-1}(O_{w_0})$.
		Both sides are analytifications of open subschemes of $G/B$, so we
		may compare their points over an algebraic closure $\overline K$.
		Read as conditions on a pair of flags, the conditions defining $C_x$
		are invariant under $G$. They hold for the flag
		$(\overline Ke_1\subset\overline Ke_1+\overline Ke_2)$ and its image
		$(\overline Ke_3\subset\overline Ke_3+\overline Ke_2)$ under $\dot w_0$.
		Conversely, let $(L\subset V)$ satisfy them. Then $V\neq V_0$, so
		$V\cap V_0$ is a line. We choose nonzero vectors $e'_1\in L_0$,
		$e'_2\in V\cap V_0$ and $e'_3\in L$. Since $e'_1\notin V$ and
		$e'_3\notin V_0$, they form a basis, with $V_0=\overline Ke'_1+\overline Ke'_2$
		and $V=\overline Ke'_3+\overline Ke'_2$. After scaling $e'_3$, the
		matrix with columns $e'_1,e'_2,e'_3$ lies in $\mathrm{SL}_3(\overline K)$
		and carries this pair to $(x,(L\subset V))$.  Both products of costandard
		kernels act on $\delta_x$ by the same object
		\[
		h_x^\dagger K^-_{w_0}\simeq v_+\mathcal O_{C_x}[-3].
		\]
		To verify the last isomorphism, put $B=h_x^\dagger K^-_{w_0}$, which lies in $\Czero(X)$ by \cite[Corollary~4.9]{BodeHolonomic} and Lemma~\ref{lem:bounded-diagrams}(ii).
		On $C_x$ the slice factors as $h_xv=\jmath_{w_0}h'$, with
		$h':C_x\to O_{w_0}$.  The composition isomorphism of
		Lemma~\ref{lem:analytic-coefficients}, the invertible counit of
		$\jmath_{w_0}^!\dashv(\jmath_{w_0})_+$ of
		Lemma~\ref{lem:open-operations}(i) and $\mathrm{so}_{h'}$ give
		$v^!B\simeq h'^\dagger\mathcal O_{O_{w_0}}[-3]\simeq\mathcal O_{C_x}[-3]$.
		The two closed loci $L\subset V_0$ and $L_0\subset V$ are smooth,
		each a projective line bundle over a projective line.  For either
		inclusion $k$ put $a=h_xk$ and $N=a^!K^-_{w_0}$.  This belongs to
		$\Czero$ on the source of $a$ by \cite[Corollary~4.9]{BodeHolonomic}
		and Lemma~\ref{lem:bounded-diagrams}(ii).
		The adjunction $a_+\dashv a^!$ of Lemma~\ref{lem:closed-exchange-pasting}(i) and the adjunction $\jmath_{w_0}^!\dashv(\jmath_{w_0})_+$ of Lemma~\ref{lem:open-operations}(i) give the two isomorphisms below. By the same lemma $\jmath_{w_0}^!a_+N=(a_+N)|_{O_{w_0}}$, and this restriction vanishes because $a_+N$ is supported on the image of $a$, which is disjoint from $O_{w_0}$. Hence
		\[
		\begin{aligned}
			\operatorname{End}(N)
			&\simeq\operatorname{Hom}(a_+N,K^-_{w_0})\\
			&\simeq\operatorname{Hom}(\jmath_{w_0}^!a_+N,
			\mathcal O_{O_{w_0}}[-3])=0.
		\end{aligned}
		\]
		Hence $k^!B\simeq N[3]=0$ for both inclusions.  The unit of
		Lemma~\ref{lem:localization-characterization} identifies $B$ with
		$v_+v^!B$, as claimed.
	\end{example}
	
	\begin{unremark}[The split hypothesis]
		Let $L/K$ be quadratic and take $G=\operatorname{Res}_{L/K}\mathrm{SL}_2$.
		Over $L$ its flag variety is $\mathbb P^1\times\mathbb P^1$.
		The two simple correspondences require equality in the second
		and the first coordinate, respectively.  The nontrivial Galois
		automorphism interchanges them.  Each is distinct from its conjugate,
		so neither descends individually to $K$.  Likewise the two degree
		characters are interchanged, and the invariant bidegrees are $(a,a)$.
	\end{unremark}
	\section{Kummer connections and the two categories of coefficients}
	\label{sec:kummer}
	
	To compare the two categories of coefficients, let us first
	consider the closed unit disc $D=\operatorname{Sp}K\langle t\rangle$ and put
	$U=D\setminus\{0\}$.  Denote the two inclusions by
	$i:\{0\}\hookrightarrow D$ and $j:U\hookrightarrow D$.
	We will study the extensions to $D$ of the left $\Dcap_U$-module
	\[
	L_\mu=(\mathcal O_U e,\ \nabla e=\mu\,dt/t\otimes e),
	\qquad \mu\in K .
	\]
	Throughout this section $\lambda$ and $\mu$ denote elements
	of $K$. We write $J_\mu=j_+L_\mu$. Among bounded $\mathcal C$-complexes
	extending this connection, does $0$-holonomicity depend on the
	choice of extension at the origin?  We will see that it depends
	only on the exponent.  This will allow us to pass from the disc
	to the projective line and then to a Schubert curve.
	
	\subsection{A criterion on the disc}
	\label{subsec:kummer-disc}
	
	Following \cite[Definition~3.1]{BitounBode}, write
	$\mathrm P(\mu)$ if $\mu$ is of positive type.  Every element of
	$\mathbb Z_{\geq0}$ has positive type by that definition.  For
	$\mu\notin\mathbb Z_{\geq0}$, \cite[Definition~B.1 and Lemma~B.2]{BitounBode}
	show that $\mu$ has positive type if and only if the series below has
	positive radius of convergence.  For $\mu\in\mathbb Z_{\geq0}$ both
	conditions below hold as well, since $v_p(\mu-n)\leq\log_p(n+\mu)$ for
	$n\ne\mu$.  With $v_p(p)=1$, the formula for the radius of
	convergence gives
	\[
	\begin{aligned}
		\mathrm P(\mu)
		&\iff \sum_{\substack{n\geq0\\ n\ne\mu}}\frac{z^n}{\mu-n}
		\text{ has positive radius of convergence}\\
		&\iff \limsup_{\substack{n\to\infty\\n\ne\mu}}
		\frac{v_p(\mu-n)}{n}<\infty .
	\end{aligned}
	\]
	An integral translation of $\mu$ shifts the indices by a fixed
	integer, hence preserves this condition.  All integers have positive
	type.  Indeed, if $\mu\in\mathbb Z$ and $n\ne\mu$, then
	$v_p(\mu-n)\leq\log_p|\mu-n|_\infty$, where $|\cdot|_\infty$ is the
	ordinary absolute value, so the limit superior above is zero.
	
	For the test at level zero in
	\cite[Definition~4.1]{BodeHolonomic}, we are free to choose an
	arbitrary divisor on the source of a smooth morphism to $D$.
	We must therefore allow poles both along this divisor and along
	the inverse image of the origin.  We treat the two loci together
	in the following lemma.
	
	\begin{lemma}[Extension across an additional divisor]
		\label{lem:kummer-extension}
		Suppose $\mathrm P(m\mu)$ for every integer $m\geq1$.  Let $Y$ be
		smooth, $g\in\mathcal O(Y)$ a function which vanishes identically on
		no component, and $Z$ a divisor, possibly empty.  Set
		$W=Y\setminus(V(g)\cup Z)$ and let $w:W\hookrightarrow Y$.  Then
		\[
		w_+\bigl(\mathcal O_W e,\ \nabla e=\mu\,dg/g\otimes e\bigr)
		\ \in D_{\mathcal C}(\Dcap_Y).
		\]
	\end{lemma}
	
	\begin{proof}
		Write $E$ for the connection in the statement.  The proof has three
		steps.  We first reduce to a boundary with simple normal crossings by an
		embedded resolution.  We then show that $\widetilde w_+E=\widetilde w_*E$.
		Finally we descend along the resolution.  Since the assertion
		is local on $Y$, we may assume that $Y$ is affinoid.  The local rings
		of $Y$ are regular, hence factorial.  After shrinking $Y$ further, the
		divisor $Z$ is therefore the zero locus of one function, and we may
		assume that $Z$ is principal.  We will first reduce to the case of a divisor with
		simple normal crossings.  The embedded resolution of
		\cite[Sections~9.2 and~10.4]{ABWIII} gives a diagram
		\[
		\begin{tikzcd}
			W\arrow[r,hook,"\widetilde w"]\arrow[dr,hook,"w"']&
			\widetilde Y\arrow[d,"\rho"]\\
			&Y
		\end{tikzcd}
		\]
		where $\rho$ is projective and is an isomorphism over $W$,
		$\widetilde Y$ is smooth, and the reduced boundary has simple normal
		crossings.  On an admissible affinoid covering there are coordinates
		$z_1,\ldots,z_d$ whose differentials form a basis, with
		\[
		h=z_1\cdots z_r,\qquad
		\widetilde Y\setminus W=V(h),\qquad
		\rho^*g=u\prod_{\nu=1}^r z_\nu^{m_\nu},\qquad
		u\in\mathcal O^\times,\quad m_\nu\geq0 .
		\]
		We state these formulas on a chart which meets the boundary.
		For the last equality, work first on the regular scheme over the
		affinoid algebra in the embedded resolution.  In a regular local
		ring the only possible prime factors of the pullback of $g$ are the
		boundary parameters.  Factor there, extend the unit and the equality
		to a Zariski neighbourhood, and analytify and refine by affinoids as
		in \cite[Section~9.2]{ABWIII}.  Components coming only
		from $Z$ have order zero.
		
		We can separate the contribution of the unit $u$ from that
		of the boundary parameters at the level of differential
		operators.  Let $\partial_\nu$ be dual to $dz_\nu$.  On the
		meromorphic line with basis $e$ and poles along $h=0$, we put
		\[
		P_\nu=\partial_\nu-\mu\,\frac{\partial_\nu u}{u}.
		\]
		Then $P_\nu e=m_\nu\mu z_\nu^{-1}e$ for $1\leq\nu\leq r$.
		For $\nu>r$ we have $P_\nu e=0$. As at the start of
		\cite[Section~4]{BitounBode}, we replace the generator by a power of
		$h^{-1}$ times it.  Choose an integer $N\geq1$
		so large that $m_\nu\mu-N\notin\mathbb Z_{\geq0}$ for all $\nu$.
		We will see that the $b$-function of the generator $e_N=h^{-N}e$
		then has no zero in $\mathbb Z_{\geq0}$, as needed for the
		denominators $b(0)\cdots b(j-1)$ in
		\cite[Lemma~4.1]{BitounBode}.  For $1\leq\nu\leq r$ we have
		\[
		\begin{aligned}
			P_\nu\left(h^{-s}e_N\prod_{\ell<\nu}z_\ell^{-1}\right)
			&=\left(-\frac{s+N}{z_\nu}
			+\frac{m_\nu\mu}{z_\nu}\right)
			h^{-s}e_N\prod_{\ell<\nu}z_\ell^{-1},\\
			P_r\cdots P_1(h^{-s}e_N)
			&=\prod_{\nu=1}^r(m_\nu\mu-N-s)\,h^{-s-1}e_N .
		\end{aligned}
		\]
		Here each differentiation leaves the preceding factors
		unchanged, since $\partial_\nu z_\ell=0$ for $\ell<\nu$.
		Put $b(s)=\prod_{\nu=1}^r(s+N-m_\nu\mu)$.  The display gives
		$(-1)^rP_r\cdots P_1(h^{-s}e_N)=b(s)\,h^{-s-1}e_N$, which is a relation
		of the form used in \cite[Section~4]{BitounBode}.  The monic
		$b$-function of $e_N$ divides $b$.  The roots are therefore among the numbers
		$m_\nu\mu-N$, none of which lies in $\mathbb Z_{\geq0}$ by the
		choice of $N$.  For $m_\nu>0$ we have $\mathrm P(m_\nu\mu)$ by
		hypothesis, and integral translation gives
		$\mathrm P(m_\nu\mu-N)$.  For $m_\nu=0$ we have the integer
		root $-N$, and all integers have positive type.  This accounts
		also for the components coming only from $Z$. In particular, evaluation
		at $s=j$ and division by $b(j)$ give $h^{-j-1}e_N$ from $h^{-j}e_N$
		by a finite-order operator for every $j\geq0$. Thus $e_N$ generates
		the meromorphic line even over the ring of finite-order operators.
		Let us take the charts connected, refining the covering if
		necessary. On a chart meeting the boundary, $h$ vanishes at
		some point and is nonzero as a function, since it is a product
		of local boundary parameters. The tangent sheaf is free, and
		the meromorphic line is generated over $\mathcal O[1/h]$ by
		$e_N$. Thus \cite[Theorem~1.2]{BitounBode} applies to this
		single generator and gives the coadmissibility of
		$\widetilde w_*E$ on the chart. Here we use the sheaf
		statement of that theorem, whose proof passes through
		\cite[Theorem~4.2]{BitounBode}. On a chart disjoint from
		the boundary we simply have the connection $E$.
		On a polydisc the result
		also follows from the logarithmic criterion of A.~Bode and
		F.~Wiersig \cite[Corollary~3.5]{BodeWiersig}.
		
		\emph{Direct image in the left heart.}
		We verify the equality $\widetilde w_+ E=\widetilde w_* E$ in the
		coefficient category of Section~\ref{subsec:coefficient-categories}.
		For the acyclicity on a principal open see
		\cite[Section~10.1]{ABWIII} and the proof of
		\cite[Corollary~4.5]{BodeWiersig}.  We give the bounded lifting
		argument because passage from Fr\'echet spaces to bornological
		spaces preserves limits but need not preserve cokernels
		\cite[Lemma~4.4 and the preceding paragraph]{BodeSixOps}.
		
		On any affinoid subdomain $V=\operatorname{Sp}A$ of our chart let
		$\varpi$ be a uniformizer and put
		\[
		V_n=\{x\in V:|h(x)|\geq|\varpi|^n\},\qquad
		B_n=\mathcal O(V_n)=A\langle T\rangle/(hT-\varpi^n)
		\]
		with the quotient norm.  The domains $V_n$ exhaust $V\cap W$
		admissibly by Lemma~\ref{lem:laurent-exhaustion}.  In the frame $e$
		the sections over $V_n$ form the Banach space $B_n$.
		Affinoid acyclicity and the injective resolution argument for
		increasing admissible covers in the proof of
		Lemma~\ref{lem:normal-gysin-residue}(ii) give
		\[
		\mathbf R\Gamma(V\cap W,E)\simeq
		\left[\prod_{n\geq0} B_n
		\xrightarrow{\ 1-\operatorname{shift}\ }
		\prod_{n\geq0} B_n\right],
		\qquad
		(1-\operatorname{shift})(x)_k=x_k-x_{k+1}|_{V_k}
		\]
		in degrees zero and one.  We view the $B_n$ in the left heart
		through the embedding $I_{\mathcal E}$ of Section~\ref{sec:categories}.
		
		To prove surjectivity, test with each projective generator
		$I_{\mathcal E}(c_0(S))$.  A morphism to the product gives a family
		$y_{n,s}\in B_n$ for $s\in S$, bounded in $s$ for each $n$.
		Choose Gauss-norm lifts in $A\langle T\rangle$ with norms at
		most twice the quotient norms, choosing zero for the zero element.
		For every $n$ this gives
		\[
		y_{n,s}=\sum_{j\geq0}a_{n,s,j}(\varpi^n/h)^j,\qquad
		\sup_{s,j}\|a_{n,s,j}\|\leq C_n .
		\]
		We need estimates uniform in $s$, although the bounds $C_n$
		may grow with $n$.  We can obtain them by separating a polynomial
		which extends to every $V_k$ from a tail which is small on
		the earlier domains.  Choose $N_n$ with
		$C_n|\varpi|^{N_n+1}\leq|\varpi|^n$.  Let $Q_{n,s}$ denote the
		polynomial obtained by truncating at $N_n$ and put
		$u_{n,s}=y_{n,s}-Q_{n,s}$ in $B_n$.
		For $k<n$ we have $\varpi^n/h=\varpi^{n-k}(\varpi^k/h)$ on $V_k$,
		whence
		\[
		\|u_{n,s}|_{V_k}\|_{B_k}
		\leq C_n|\varpi|^{(n-k)(N_n+1)}\leq|\varpi|^n .
		\]
		The estimate is uniform in $s$ for $k<n$. At $k=n$ we only have
		$\|u_{n,s}\|_{B_n}\leq C_n$. On the other hand $Q_{n,s}$ is a
		polynomial in $h^{-1}$ on $V\cap W$, bounded in $s$ on each fixed
		$V_k$ for fixed $n$.
		We sum these polynomials only for $n<k$.  In the other sum
		we keep the single term $u_{k,s}$ and use the preceding estimate
		for all $n>k$.  In this way the expression
		\[
		x_{k,s}=-\sum_{n<k}Q_{n,s}|_{V_k}
		+\sum_{n\geq k}u_{n,s}|_{V_k}
		\]
		converges in $B_k$. Let us give the bound that will allow
		us to lift the entire family. Since
		$\|\varpi^k/h\|_{B_k}\leq1$, we have, for $n<k$,
		\[
		 \|Q_{n,s}|_{V_k}\|_{B_k}
		 \leq C_n|\varpi|^{-(k-n)N_n}.
		\]
		The tail beginning at $n=k+1$ has norm at most
		$|\varpi|^{k+1}$ and $\|u_{k,s}\|_{B_k}\leq C_k$. Thus
		\[
		 \sup_s\|x_{k,s}\|_{B_k}\leq
		 \max\!\left\{|\varpi|^{k+1},\,
		 \max_{0\leq n\leq k} C_n|\varpi|^{-(k-n)N_n}\right\}.
		\]
		The bound may depend on $k$, as we are mapping into a product.
		Subtracting the formula for $k+1$ restricted to $V_k$ gives
		\[
		x_{k,s}-x_{k+1,s}|_{V_k}=Q_{k,s}+u_{k,s}=y_{k,s}.
		\]
		Consequently the maps
		\[
		 c_0(S)\longrightarrow B_k,\qquad
		 (a_s)_s\longmapsto\sum_{s\in S}a_s x_{k,s}
		\]
		are bounded. Indeed the sums over finite subsets of $S$ form
		a Cauchy net by the displayed bound and the definition of
		$c_0(S)$. On the coordinate vectors their composite with
		$1-\operatorname{shift}$ recovers the given family. Density of
		the finitely supported vectors gives equality on $c_0(S)$.
		We have proved surjectivity after applying every projective
		test in Lemma~\ref{lem:coefficient-category}(i), so the cokernel
		in the left heart vanishes.
		It remains to identify the bornology of the kernel.  Put
		$F=\widetilde w_*E$, with its coadmissible topology on affinoids.
		For each nonempty $V_n$ the map
		\[
		B_n\longrightarrow F(V_n),\qquad a\longmapsto ae,
		\]
		is bijective since $V_n\subset W$.  It is continuous by the continuous
		inclusion of functions in $\Dcap_{\widetilde Y}(V_n)$ and the
		continuous action on $F(V_n)$.  Both spaces are Fr\'echet, so the
		open mapping theorem makes this a topological isomorphism.  The
		same assertion holds trivially when $V_n$ is empty.  Now consider
		\[
		F(V)\longrightarrow\varprojlim_n F(V_n)
		\xrightarrow{\ \sim\ }\varprojlim_n B_n .
		\]
		The first map is continuous by continuity of restriction for
		coadmissible modules.  It is bijective since $F(V)=E(V\cap W)$ and
		the $V_n$ cover $V\cap W$ admissibly.  The limit is a closed subspace
		of a countable product of Fr\'echet spaces.  The open mapping theorem
		therefore applies once more.  By \cite[Lemma~4.4]{BodeSixOps} passage
		to the associated bornological spaces preserves this limit.  This
		identifies the kernel with $F(V)$ in the left heart, compatibly
		with restriction to smaller affinoids.
		
		We have computed derived sections on an affinoid basis of
		$\widetilde Y$. By sheafification the higher direct images
		vanish, and the degree-zero identification is the restriction
		map in the frame $e$. It respects the differential action
		since each restriction to $V_n$ does. As in the proof of
		Lemma~\ref{lem:open-amplitude}(ii), forgetting this action
		computes the underlying derived direct image. Thus
		$\widetilde w_+E\simeq F[0]$ as a differential complex.

		\emph{Descent.} The inner map $\widetilde w$ satisfies (M2)
		of Lemma~\ref{lem:managable}, and $E$ is a connection on $W$.
		Part (ii) of that lemma gives the isomorphism
		\[
		 \rho_+F\simeq \rho_+\widetilde w_+E
		 \xrightarrow{\ u_{\rho,\widetilde w}(E)\ } w_+E .
		\]
		Since $F$ is coadmissible and $\rho$ is projective,
		\cite[Theorem~2.6(iii)]{BodeHolonomic} places the left side in
		$D_{\mathcal C}(\Dcap_Y)$.
		At the level of the cohomology sheaves this is the proposition at the
		end of \cite[Section~10.4]{ABWIII}, which deduces the coadmissibility of
		every $\mathbf R^iw_*E$ from that of $\widetilde w_*E$.
	\end{proof}
	
	\begin{proposition}[The Kummer test at level zero]
		\label{prop:kummer-criterion}
		Let $M\in D^b_{\mathcal C}(\Dcap_D)$ with $j^!M\simeq L_\mu$.  Then
		\[
		M\in\Czero(D)\quad\Longleftrightarrow\quad
		\mathrm P(m\mu)\ \text{for every integer }m\geq1.
		\]
		If $M$ is $1$-holonomic, then $\mathrm P(-m\mu)$ also holds for
		every integer $m\geq1$.
	\end{proposition}
	
	\begin{proof}
		\emph{Necessity.}
		We will use the ramification argument of
		\cite[Lemma~6.2]{BodeHolonomic} for every positive integer $m$.
		Let $D_m=\operatorname{Sp}K\langle x\rangle$ be a second
		copy of the disc, $U_m=D_m\setminus\{0\}$ and
		$j_m:U_m\hookrightarrow D_m$.  Consider the morphism
		$r_m:D_m\to D$ given by $t=x^m$.  On $U_m$ it is \'etale
		and we obtain
		\[
		j_m^!r_m^!M\simeq r_{m,U}^! L_\mu\simeq L_{m\mu},
		\qquad \mu\,d\log(x^m)=m\mu\,dx/x .
		\]
		Here $r_{m,U}$ is the restriction to the punctured disc.  If $M$
		is $0$-holonomic, then $r_m^!M$ is $0$-holonomic by
		\cite[Corollary~4.9]{BodeHolonomic}, even though $r_m$ can ramify
		at zero.  We apply \cite[Definition~4.1]{BodeHolonomic} with the
		identity of the disc as smooth morphism and the divisor $\{0\}$.  It
		shows that $\mathbf R\underline\Gamma_{\{0\}}(r_m^!M)$ is a
		$\mathcal C$-complex.  The triangle of
		\cite[Proposition~3.2(i)]{BodeHolonomic} then gives
		$j_{m,+}j_m^!r_m^!M\simeq j_{m,+}L_{m\mu}\in D_{\mathcal C}$.
		By Lemma~\ref{lem:open-operations}(i) its cohomology sheaf
		in degree zero is $j_{m,*}L_{m\mu}$.  Taking sections of this
		coadmissible sheaf on the affinoid $D_m$ gives the coadmissible
		$\Dcap(D_m)$-module
		\[
		\Gamma(D_m,j_{m,*}L_{m\mu})=\Gamma(U_m,L_{m\mu}).
		\]
		Bitoun and Bode denote this module by $M_{m\mu}$ in
		\cite[Section~5]{BitounBode}.  Their Proposition~5.1 now
		gives $\mathrm P(m\mu)$.

		\emph{The localized extension.}
		Suppose conversely that $\mathrm P(m\mu)$ holds for every $m\geq1$.
		Let us first treat $J_\mu=j_+L_\mu$.  We apply
		Lemma~\ref{lem:kummer-extension} with $Y=D$, $g=t$ and
		$Z=\varnothing$.  Here the boundary already consists of the
		smooth divisor $\{0\}$, so we may take the identity for the
		resolution.  On each affinoid of the disc the complex of
		derived sections in the proof of that lemma has terms in
		degrees $0$ and $1$, and $1-\operatorname{shift}$ is an
		epimorphism in the left heart.  Thus
		\[
		\mathbf R^qj_*L_\mu=0\quad(q>0),\qquad
		J_\mu\simeq (j_*L_\mu)[0]\in D^b_{\mathcal C}(\Dcap_D).
		\]
		As $L_\mu$ and $J_\mu$ are both $\mathcal C$-complexes,
		\cite[Proposition~3.2(ii)]{BodeHolonomic} gives $i^!J_\mu=0$.

		Let $f:Y\to D$ be any smooth morphism.  The condition of being a
		$\mathcal C$-complex is local.  We may therefore work on an affinoid
		of $Y$ on which the relative dimension is constant, say $d$.
		Put $g=f^*t$, $T=V(g)$, $i_T:T\hookrightarrow Y$,
		$j_T:Y\setminus T\hookrightarrow Y$ and $F=f^!J_\mu$.
		By flatness of $f$, multiplication by $g$ on $\mathcal O_Y$
		is injective.  In particular $g$ vanishes identically on no
		component of $Y$.  The fibre $T$ is smooth over $K$ by base
		change, and $F$ is a $\mathcal C$-complex by
		\cite[Theorem~2.6(ii)]{BodeHolonomic}.  If $T$ is nonempty,
		composition of extraordinary inverse images in the square
		\[
		\begin{tikzcd}
			T\arrow[r,"i_T",hook]\arrow[d,"f_T"']&Y\arrow[d,"f"]\\
			\{0\}\arrow[r,"i"',hook]&D
		\end{tikzcd}
		\qquad\text{gives}\qquad
		i_T^!F\simeq(f i_T)^!J_\mu\simeq f_T^!i^!J_\mu=0 .
		\]
		On the complement of $T$ we have
		\[
		j_T^!F\simeq E_g[d],\qquad
		E_g=(\mathcal O_{Y\setminus T}e,\ \nabla e=\mu\,dg/g\otimes e).
		\]
		Applying Lemma~\ref{lem:kummer-extension} to $g$ on $Y$ with
		$Z=\varnothing$ gives $j_{T,+}E_g[d]\in D_{\mathcal C}(\Dcap_Y)$.
		Thus for $T\ne\varnothing$ we may use
		\cite[Proposition~3.2(iii)]{BodeHolonomic} to obtain the triangle
		\[
		i_{T,+}i_T^!F\longrightarrow F\longrightarrow
		j_{T,+}E_g[d]\xrightarrow{+1}.
		\]
		Its first term vanishes, so $F\simeq j_{T,+}E_g[d]$.
		For $T=\varnothing$ this follows directly from $j_T=1_Y$.

		\emph{The second divisor.}
		Let $Z$ be any divisor on $Y$, $k:Y\setminus Z\hookrightarrow Y$,
		$W=Y\setminus(T\cup Z)$, $v:W\hookrightarrow Y\setminus Z$ and
		$w=kv$.  Restricting $\mathbf Rj_{T,*}$ to $Y\setminus Z$
		and then composing the two open direct images as in
		Lemma~\ref{lem:open-operations}(i),(ii), we obtain
		\[
		k^!F\simeq v_+(E_g|_W)[d],\qquad
		k_+k^!F\simeq (kv)_+(E_g|_W)[d]=w_+(E_g|_W)[d].
		\]
		Lemma~\ref{lem:kummer-extension} applied to $g$ and $Z$
		places the last term in $D_{\mathcal C}(\Dcap_Y)$, also
		when $Z$ and $T$ have a common component.  In the triangle
		of \cite[Proposition~3.2(i)]{BodeHolonomic}
		\[
		\mathbf R\underline\Gamma_Z F\longrightarrow F
		\longrightarrow k_+k^!F\xrightarrow{+1}
		\]
		the last two terms are therefore $\mathcal C$-complexes.
		So is the first, which proves $J_\mu\in\Czero(D)$ by
		\cite[Definition~4.1]{BodeHolonomic}.

		\emph{Other extensions and duality.}
		Let us return to $M$.  Since $M$ and $j_+j^!M\simeq J_\mu$
		are $\mathcal C$-complexes, \cite[Proposition~3.2(iii)]{BodeHolonomic}
		gives a distinguished triangle
		\[
		i_+i^!M\longrightarrow M\longrightarrow J_\mu\xrightarrow{+1}.
		\]
		Hence $i_+i^!M\in D_{\mathcal C}(\Dcap_D)$.  Applying
		\cite[Proposition~2.9]{BodeHolonomic} to the closed immersion
		$i$ and the complex $i^!M$ on the point, we obtain
		$i^!M\in D_{\mathcal C}(\Dcap_{\{0\}})$.  Moreover, if
		$\operatorname{amp}(M)\subseteq[a,b]$, then
		Lemma~\ref{lem:bounded-diagrams}(ii) gives
		$\operatorname{amp}(i^!M)\subseteq[a,b+1]$.
		There $\Dcap_{\{0\}}=K$, so each cohomology space is finite-dimensional
		and hence a finite sum of copies of the constant connection.
		The truncation triangles of $i^!M$ and \cite[Lemma~4.2 and
		Proposition~4.3]{BodeHolonomic} show that $i^!M$ is $0$-holonomic.
		Consequently the first term is $0$-holonomic by
		\cite[Corollary~4.12]{BodeHolonomic}.  Closure under triangles
		\cite[Lemma~4.2]{BodeHolonomic} proves the assertion for $M$.
		
		If $M$ is $1$-holonomic, Definition~5.1 of \cite{BodeHolonomic}
		with $f=1_D$ requires $\mathbb D_DM$ to be $0$-holonomic.  Duality
		commutes with restriction to open subspaces, as in the proof of
		Lemma~\ref{lem:bounded-duality}(iii), and
		\cite[Proposition~7.3]{BodeSixOps} identifies
		\[
		j^!\mathbb D_DM\simeq\mathbb D_U L_\mu\simeq L_{-\mu},
		\qquad
		0=d\langle e^\vee,e\rangle
		=\langle\nabla e^\vee,e\rangle+\mu\,dt/t .
		\]
		By Lemma~\ref{lem:bounded-duality}(i), $\mathbb D_DM$ is a bounded
		$\mathcal C$-complex.  It is $0$-holonomic, and $j^!\mathbb D_DM\simeq L_{-\mu}$.
		The necessity argument applied to $\mathbb D_DM$ therefore gives
		$\mathrm P(-m\mu)$ for every $m\geq1$.
	\end{proof}
	
	\begin{unremark}
		Consider the cyclic module of \cite[Question~6.3]{BodeHolonomic},
		\[
		M_\mu=\Dcap_D/\Dcap_D(t\partial_t-\mu).
		\]
		Right multiplication by $t\partial_t-\mu$ gives a morphism
		of coadmissible left $\Dcap_D$-modules
		$\Dcap_D\to\Dcap_D$.  Its cokernel $M_\mu$ is therefore
		coadmissible.  On $U$ put
		$P_\mu=\partial_t-\mu/t$.  Since $t$ is a unit there,
		\[
		\begin{aligned}
			j^!M_\mu
			&\simeq\Dcap_U/\Dcap_U P_\mu\\
			&\simeq\Dcap_U\otimes_{\sD_U}
			(\sD_U/\sD_U P_\mu)
			\simeq L_\mu .
		\end{aligned}
		\]
		The second isomorphism follows from right exactness of extension
		of scalars.  For the last one, division by the monic operator $P_\mu$
		in the ring of finite-order operators gives a unique remainder of
		order zero.  Thus the finite-order quotient is the free line with
		connection $L_\mu$.  On each coordinate affinoid in $U$ it is finite
		over the coefficient algebra, so the natural map to its extension
		of scalars is an isomorphism by \cite[Section~7.2, Proposition~(b),
		and Section~7.3]{AWII}; see also \cite[Theorem~B]{AWII}.  Hence Proposition~\ref{prop:kummer-criterion}
		answers the level-zero part of the question for every $\mu\in K$,
		including integral exponents.
		
		For holonomicity, the last assertion of
		Proposition~\ref{prop:kummer-criterion} shows that $\mathrm P(-m\mu)$
		must also hold for every $m\geq1$.  Whether the two conditions
		suffice for every $\mu\in K$ is the remaining part of the question.
		Rational exponents satisfy both conditions.  Indeed, for any
		$\nu=a/m\in\mathbb Q$ in lowest terms and $n\geq0$, $n\ne\nu$, we have
		\[
		\begin{aligned}
			p\nmid m&\quad\Longrightarrow\quad
			v_p(\nu-n)=v_p(a-nm)\leq\log_p|a-nm|_\infty,\\
			p\mid m&\quad\Longrightarrow\quad v_p(\nu-n)=v_p(\nu).
		\end{aligned}
		\]
		Here $|\cdot|_\infty$ is the ordinary absolute value.
		Apply this to $\nu=\pm k\mu$ for each $k\geq1$.
		We return to the holonomicity of $M_\mu$ in
		Example~\ref{ex:rational-kummer}.
	\end{unremark}
	
	\subsection{Three residues on a Schubert curve}
	\label{subsec:schubert-residues}
	
	On a flag variety of positive dimension we can use any of the
	Schubert curves associated to the simple reflections.  The point
	is to find on the projective line a connection for which the
	criterion just proved holds at every pole and fails at one of
	them after dualizing.
	\begin{proposition}[Strict inclusion on a flag variety]
		\label{prop:schubert-coefficient}
		If $\dim X>0$, then
		\[
		\Chol(X)\subsetneq\Czero(X).
		\]
		For each simple reflection $s$, the direct image of a rank-one
		connection from a three-point complement in $P_s/B$ gives a
		$0$-holonomic module on $X$ whose dual fails to be $0$-holonomic.
	\end{proposition}
	
	\begin{proof}
		\emph{The sign of the exponent.}
		We use the number of Le Bras given in the example following
		\cite[Definition~3.1]{BitounBode}.  Put
		\[
		a_1=p,\qquad a_{r+1}=p^{2a_r},\qquad
		S_r=\sum_{k=1}^r p^{a_k},\qquad \alpha=\lim_r S_r,\qquad
		\lambda=-\alpha .
		\]
		Since $S_r\leq2p^{a_r}$ and $v_p(\alpha-S_r)=a_{r+1}$, we have
		\[
		\frac{v_p(\alpha-S_r)}{S_r}\geq \frac{p^{a_r}}{2}
		\longrightarrow\infty .
		\]
		The subsequence $n=S_r$ therefore rules out $\mathrm P(\alpha)$, as in
		the example following \cite[Definition~3.1]{BitounBode}.
		Let us see why we cannot obtain the same approximation for
		$m\lambda=-m\alpha$.  We will replace $\alpha$ by $S_r$ so
		that the error has valuation strictly greater than that of
		the positive integer $n+mS_r$.  For fixed $m\geq1$ and large
		$n$ choose $r$ by $a_r\leq4\log_p n<a_{r+1}$.  We have
		\[
		\begin{aligned}
			v_p(n+mS_r)&\leq\log_p(n+mS_r)
			\leq\max(\log_p n,a_r)+\log_p(1+2m)<a_{r+1},\\
			v_p(m\alpha-mS_r)&=a_{r+1}+v_p(m).
		\end{aligned}
		\]
		Indeed $\log_p n<a_{r+1}/4$ and $a_r/a_{r+1}\to0$, so the
		first valuation is strictly smaller than the second for large
		$n$.  In the sum $n+m\alpha=(n+mS_r)+m(\alpha-S_r)$ the smaller
		valuation therefore determines the valuation of the sum.  Using $a_r\leq4\log_p n$
		we obtain $v_p(n+m\alpha)=v_p(n+mS_r)=O_m(\log n)$.
		This proves $\mathrm P(m\lambda)$ for every positive $m$.
		The calculation of the localized extension in the proof of
		Proposition~\ref{prop:kummer-criterion} gives
		$J_\lambda\simeq(j_*L_\lambda)[0]$ with $j_*L_\lambda$
		coadmissible. Applying the proposition, we obtain
		\[
		J_\lambda\in\Czero(D),\qquad
		\mathbb D_DJ_\lambda\ \text{is not }0\text{-holonomic}.
		\]
		Indeed, $\mathbb D_DJ_\lambda$ is a bounded $\mathcal C$-complex by
		Lemma~\ref{lem:bounded-duality}(i), and its restriction to $U$ is
		$L_{-\lambda}=L_\alpha$, as in the proof of
		Proposition~\ref{prop:kummer-criterion}.  If it were $0$-holonomic,
		the first assertion of that proposition would give $\mathrm P(\alpha)$.
		We have just excluded this.
		
		\emph{Two further residues.}
		A logarithmic form with just the poles $0,\infty$ and residue
		$\lambda$ at zero would have residue $\alpha$ at infinity.  To
		avoid this, take $b\in\mathbb Z_p$ with $b^2=1+p^4$.  Hensel's lemma
		at $1$ applies since $4>2v_p(2)$, also for $p=2$.  Moreover
		$p^4<1+p^4<(p^2+1)^2$, so $b\notin\mathbb Q$.
		Put $c=\alpha-b$.  We claim that $\mathrm P(mb)$ and
		$\mathrm P(mc)$ hold for all $m\geq1$.
		
		We need a common bound for $n-mb$ and for
		$n-mS_r+mb$.  For any integer $A$,
		$(A-mb)(A+mb)=A^2-m^2(1+p^4)\ne0$ since $b\notin\mathbb Q$.
		Both factors belong to $\mathbb Z_p$, so the valuation of
		either is bounded by the valuation of their product.  We get
		\[
		v_p(A\pm mb)
		\leq v_p\bigl(A^2-m^2(1+p^4)\bigr)
		\leq\log_p\!\bigl(A^2+m^2(1+p^4)\bigr).
		\]
		We remark for the reader that the irrationality of $b$ is
		used here even when $A$ depends on $r$. It rules out a zero
		factor for every one of the integers $A=n-mS_r$.
		Taking $A=n$ gives $\mathrm P(mb)$.  For $A=n-mS_r$, with $r$ as
		above, the bound is at most
		$2\max(\log_p n,a_r)+O_m(1)$.
		It is $O_m(\log n)$ and is strictly less than $a_{r+1}$ for large $n$,
		since $2\log_p n<a_{r+1}/2$ and $2a_r=o(a_{r+1})$.
		Since $c=\alpha-b$, we have
		\[
		n-mc=(n-mS_r+mb)-m(\alpha-S_r).
		\]
		The last term has valuation $a_{r+1}+v_p(m)$.  By the strict
		inequality just proved we obtain
		\[
		v_p(n-mc)=v_p(n-mS_r+mb)=O_m(\log n).
		\]
		This proves the claim.  Notice that $\lambda+b+c=0$.
		
		\emph{The projective line.}  Let us recall what we have so far.  We have
		$\lambda=-\alpha$, the numbers $m\lambda$, $mb$ and $mc$ have positive
		type for every $m\geq1$, and $\alpha$ does not.
		Let $P=\mathbb P^{1,\mathrm{rig}}_K$,
		$V=P\setminus\{0,1,\infty\}$ and $l:V\hookrightarrow P$.
		Set
		\[
		E=\mathcal O_V e,\qquad
		\nabla e=\left(\lambda\,\frac{dt}{t}
		+b\,\frac{dt}{t-1}\right)\otimes e,\qquad
		M=l_+E .
		\]
		Let us compute the residue at infinity.  In the coordinate
		$z=t^{-1}$ we have $t-1=(1-z)/z$, whence
		\[
		\lambda\,d\log t+b\,d\log(t-1)
		=-(\lambda+b)\,d\log z+b\,d\log(1-z).
		\]
		Since $-(\lambda+b)=c$, we obtain the following forms and
		changes of frame in the three coordinates.
		\[
		\begin{array}{c|l|c}
			\text{coordinate}&\text{form}&\text{new frame}\\ \hline
			z=t &\lambda\,d\log z+b\,d\log(1-z)&(1-z)^{-b}e\\
			z=t-1 &b\,d\log z+\lambda\,d\log(1+z)&(1+z)^{-\lambda}e\\
			z=t^{-1} &c\,d\log z+b\,d\log(1-z)&(1-z)^{-b}e .
		\end{array}
		\]
		Since $\lambda,b\in\mathbb Z_p$, the coefficients $\binom{a}{k}$ of
		$(1+u)^a=\sum_k\binom{a}{k}u^k$ for $a=\pm\lambda,\pm b$ lie in
		$\mathbb Z_p$, as limits of binomial coefficients of integers.  Hence
		each binomial series for the frame and its inverse converges for
		$|u|<1$, in particular for $u=\pm z$ on $|z|\leq|\varpi|$.  For example,
		$d\log(1-z)^{-b}=-b\,d\log(1-z)$ cancels the regular term at zero.
		After $z=\varpi x$ the remaining form is $\mu\,dx/x$
		for $\mu=\lambda,b,c$, respectively.
		Restriction of $\mathbf Rl_*$ to the discs therefore identifies
		$M$ with $J_\lambda,J_b,J_c$ on the three rescaled discs.
		Together with the locus outside the three open discs of radius
		$|\varpi|$ these give an admissible cover.  On the last domain
		$M$ is a connection. As for $J_\lambda$, the conditions on
		$b$ and $c$ put $J_b$ and $J_c$ in degree zero with coadmissible
		cohomology. Proposition~\ref{prop:kummer-criterion} and
		\cite[Proposition~4.3 and Lemma~4.5]{BodeHolonomic} show that
		$M\in\Czero(P)$, concentrated in degree zero.  Duality commutes with
		restriction to the disc, as in the proof of
		Lemma~\ref{lem:bounded-duality}(iii), so
		the restriction of $\mathbb D_PM$ to the disc at zero is
		$\mathbb D_DJ_\lambda$, which is not $0$-holonomic.  By
		\cite[Lemma~4.5]{BodeHolonomic}, $\mathbb D_PM$ is not $0$-holonomic.
		Taking $f=1_P$ in \cite[Definition~5.1]{BodeHolonomic}, we see that
		$M$ is not $1$-holonomic.
		
		\emph{The flag variety.}
		Fix a simple reflection $s$.  Let $k:P\simeq P_s/B\hookrightarrow X$
		be the fibre over the standard point of $X_s$, with analytification
		understood.  By Lemma~\ref{lem:gallery-geometry}(i)
		the fibre is a projective line.  It is closed as the inverse image
		of a closed point.  By
		\cite[Corollary~4.12]{BodeHolonomic}, $k_+M$ is $0$-holonomic.
		Lemma~\ref{lem:bounded-diagrams}(iv) with $N=0$ puts it in degree
		zero.  Suppose $\mathbb D_X k_+M$ were $0$-holonomic.  By
		\cite[Corollary~4.9]{BodeHolonomic} the same would hold for its
		extraordinary inverse image along $k$.  But
		Lemma~\ref{lem:closed-immersion-duality}(iii) and Kashiwara's equivalence
		\cite[Theorem~2.6(i)]{BodeHolonomic} give
		\[
		\mathbb D_P M
		\xrightarrow{\ \sim\ } k^!k_+\mathbb D_P M
		\xrightarrow{\ k^!\mathrm{pd}_M\ } k^!\mathbb D_X k_+M .
		\]
		Both arrows are isomorphisms.  This contradicts the calculation
		at zero and proves that $k_+M$ fails $1$-holonomicity.
	\end{proof}
	
	\subsection{Exterior products of two coefficients}
	\label{subsec:two-coefficients}
	
	In \cite[Remark~5.14]{Agrawal}, S.~Agrawal observed that strict
	differential modules over the Robba ring need not be stable under
	tensor products.  The example there uses two $p$-adic non-Liouville
	exponents whose sum is Liouville.  In our situation we can use the two
	residues at one and at infinity on the projective line.
	Indeed, for $b,c$ as in Proposition~\ref{prop:schubert-coefficient}
	we have
	\[
	\mathrm P(mb),\ \mathrm P(mc)\quad(m\geq1),\qquad
	b+c=\alpha,\qquad \neg\mathrm P(\alpha).
	\]
	Pullback along the diagonal will turn this equality into an
	obstruction to $0$-holonomicity of an exterior product.
	
	\begin{corollary}[Two arbitrary coefficients]
		\label{cor:two-coefficients}
		On $P=\mathbb P^{1,\mathrm{rig}}_K$ there are $A,B\in\Czero(P)$
		for which $A\boxtimes B$ fails to be $0$-holonomic on $P^2$.
		Moreover, for the first projection $p_0:P^2\to P$, the kernel
		$C=p_0^\dagger A$ belongs to $\Czero(P^2)$ while $C\boxtimes B$
		fails to be $0$-holonomic on $P^3$.
	\end{corollary}
	
	\begin{proof}
		In the construction of Proposition~\ref{prop:schubert-coefficient}
		use the ordered triples $(b,\lambda,c)$
		and $(c,b,\lambda)$ at $(0,1,\infty)$, respectively, and denote the
		resulting direct images by $A$ and $B$.  All residues lie in
		$\mathbb Z_p$, their sum is zero and every positive integer multiple
		of each has positive type.  The proof on the three discs therefore
		applies to both triples, namely the paragraph \emph{The projective line}
		of the proof of Proposition~\ref{prop:schubert-coefficient}.  On the rescaled punctured disc about zero
		the connections are $L_b$ and $L_c$.
		
		Suppose $A\boxtimes B$ were $0$-holonomic.  By
		\cite[Corollary~4.9]{BodeHolonomic} so would be its inverse image
		under the diagonal, shifted by $[1]$.  On the disc about zero put
		$H=(\Delta_P^!(A\boxtimes B)[1])|_D$.  On the punctured disc the
		two factors are locally free lines, so \eqref{eq:diagonal-comparison}
		gives
		\[
		j^!H\simeq L_b\otimes_{\mathcal O_U}L_c
		\simeq L_{b+c}=L_\alpha,\qquad
		\nabla(e_b\otimes e_c)=(b+c)\frac{dx}{x}\otimes(e_b\otimes e_c).
		\]
		We can now use the argument for necessity in
		Proposition~\ref{prop:kummer-criterion} with $m=1$.  Since $H$
		would be $0$-holonomic, localization at zero would give
		$j_+j^!H\simeq j_+L_\alpha\in D_{\mathcal C}$.  In degree zero
		this says that $j_*L_\alpha$ is coadmissible, which would imply
		$\mathrm P(\alpha)$, contrary to the choice of $\alpha$.
		
		For the assertion about kernels we insert a factor on which
		the connection is constant.  Since $p_0$ is smooth, Lemma~\ref{lem:bounded-diagrams}(i) gives
		$C\in\Czero(P^2)$.  Let $\delta:P\to P^3$ be the small diagonal.
		Its source has dimension one and its target dimension three,
		so $\delta^\dagger=\delta^![2]$.
		Let $\pi_{12}:P^3\to P^2$ and $\pi_3:P^3\to P$ be the projections, so
		that $\pi_{12}\delta=\Delta_P$ and $\pi_3\delta=1_P$.  We use
		\eqref{eq:exterior-comparison} for $P^3=P^2\times P$, the tensor
		comparison \eqref{eq:tensor-comparison} for $\delta$, the composition of
		inverse images and $p_0\Delta_P=1_P$.  We obtain
		\[
		\begin{aligned}
		\delta^\dagger(C\boxtimes B)
		&\simeq\delta^\dagger\pi_{12}^\dagger C
		\widetilde\otimes^{\mathbf L}_{\mathcal O_P}\delta^\dagger\pi_3^\dagger B
		\simeq\Delta_P^\dagger p_0^\dagger A
		\widetilde\otimes^{\mathbf L}_{\mathcal O_P}B\\
		&\simeq A\widetilde\otimes^{\mathbf L}_{\mathcal O_P}B
		\simeq\Delta_P^\dagger(A\boxtimes B),
		\end{aligned}
		\]
		the last isomorphism by \eqref{eq:diagonal-comparison}.  Thus
		$\delta^!(C\boxtimes B)[2]\simeq\Delta_P^!(A\boxtimes B)[1]$.  If
		$C\boxtimes B$ were $0$-holonomic, then by
		\cite[Corollary~4.9]{BodeHolonomic} so would be this complex, and
		with it its restriction $H$ to the disc about zero.  We have just seen
		that this is impossible.
		Here $P$ is the flag variety of $\mathrm{SL}_2$.  Thus the second assertion of
		Lemma~\ref{lem:geometric-exterior-admissibility}(i) fails for $r=1$ if
		one replaces $\mathscr H_{\rm geom}$ by $\Czero(P^2)$.
	\end{proof}
	
	In this example $A$ has residue $\lambda$ at $1$ and $B$ has
	residue $\lambda$ at $\infty$.  Thus both fail the level-one
	condition, by the same calculation as in
	Proposition~\ref{prop:schubert-coefficient}.
	
	\emph{From a Schubert curve to $X$.}
	Suppose $\dim X>0$ and let $i:P\hookrightarrow X$ be the inclusion
	used in Proposition~\ref{prop:schubert-coefficient}. Let us first
	take any $A,B\in\Czero(P)$ and put
	\[
	 A_X=i_+A,\qquad B_X=i_+B,\qquad F=i\times i.
	\]
	By Lemma~\ref{lem:bounded-diagrams}(iv) with $N=0$, both $A_X$
	and $B_X$ belong to $\Czero(X)$. Since $i$ is projective,
	Lemma~\ref{lem:closed-exchange-pasting}(v) gives an isomorphism
	of bounded $\mathcal C$-complexes
	\[
	 K_{i,i}(A,B):A_X\boxtimes B_X
	 \xrightarrow{\ \sim\ } F_+(A\boxtimes B).
	\]
	As $F$ is a closed immersion of smooth spaces,
	\cite[Corollary~4.12]{BodeHolonomic} yields
	\[
	 A_X\boxtimes B_X\in\Czero(X^2)
	 \quad\Longleftrightarrow\quad
	 A\boxtimes B\in\Czero(P^2).
	\]
	In particular, the modules of Corollary~\ref{cor:two-coefficients}
	give two $0$-holonomic modules on $X$ whose exterior product
	fails to be $0$-holonomic.

	For the assertion about kernels, put $C_X=p_0^\dagger A_X$,
	where $p_0:X^2\to X$ is the first projection. By
	Lemma~\ref{lem:bounded-diagrams}(i), $C_X\in\Czero(X^2)$.
	Let $p_{02}=p_0\times 1_X:X^3\to X^2$ and let
	$\sigma(x,y)=(x,x,y)$. Applying
	Lemma~\ref{lem:exterior-smooth-pullback}(i) and using
	$p_{02}\sigma=1_{X^2}$, we get
	\[
	 \sigma^\dagger(C_X\boxtimes B_X)
	 \simeq \sigma^\dagger p_{02}^\dagger(A_X\boxtimes B_X)
	 \simeq A_X\boxtimes B_X .
	\]
	Since $\sigma^\dagger=\sigma^![\dim X]$, it follows from
	\cite[Corollary~4.9]{BodeHolonomic} that $C_X\boxtimes B_X$
	fails to be $0$-holonomic for the same choice of $A,B$.
	Consequently, for $\dim X>0$ and $r=1$, replacing
	$\mathscr H_{\rm geom}$ by $\Czero(X^2)$ in
	Lemma~\ref{lem:geometric-exterior-admissibility}(i) makes its
	second assertion false.

	\subsection{Rational exponents on the disc}
	\begin{example}[Rational exponents]\label{ex:rational-kummer}
		Let $\mu=a/m$ with $a\in\mathbb Z$ and $m\geq1$.  We show that
		$J_\mu$ and $M_\mu$ are holonomic.  On a second disc
		$D'=\operatorname{Sp}K\langle x\rangle$ consider $r:D'\to D$,
		$t=x^m$.  Put $U'=r^{-1}(U)$ and let $r_U:U'\to U$ be the
		restriction of $r$.  We have
		\[
		r_{U,*}\mathcal O_{U'}
		=\mathcal O_U[x]/(x^m-t)
		=\bigoplus_{k=0}^{m-1}\mathcal O_U x^k .
		\]
		On every affinoid annulus of $U$ bounded away from zero the
		monic equation gives a finite free algebra of rank $m$ and
		$(mx^{m-1})^{-1}=x/(mt)$ in this algebra. Hence $r_U$ is finite
		\'etale, also when $p$ divides $m$. In particular it is proper
		and smooth. Its relative de Rham complex is concentrated in degree
		zero.  The Gauss--Manin connection on
		$E^0=r_{U,*}\mathcal O_{U'}$ is given by the unique lift of
		$\partial_t$ to $U'$.  Differentiating $x^m=t$ gives
		\[
		mx^{m-1}\partial_t x=1,\qquad
		\partial_t(x^k)=\frac{kx^{k-1}}{mx^{m-1}}
		=\frac{k}{m}\frac{x^k}{t}.
		\]
		The projections onto the lines $\mathcal O_U x^k$ are therefore
		horizontal. We thus obtain, over $K$ itself, the decompositions
		\[
		E^0\simeq\bigoplus_{k=0}^{m-1}L_{k/m},\qquad
		j_+E^0\simeq\bigoplus_{k=0}^{m-1}J_{k/m}.
		\]
		Let us apply \cite[Theorem~C]{BodeWiersig} with $q=0$.
		The base $D$ is smooth, $U$ is the complement of the origin in
		$D$, and $r_U$ is proper and smooth. Thus $j_+E^0$ is holonomic.
		The displayed decomposition also puts each $J_{k/m}$ in the
		category of $\mathcal C$-complexes, and
		Lemma~\ref{lem:open-amplitude}(ii) bounds all of them in degrees
		$0,1$. Since $\Chol(D)$ is closed under direct summands
		(Section~\ref{subsec:coefficient-categories}), each $J_{k/m}$ is
		holonomic.  Write $a=dm+k$ with
		$0\leq k<m$.  The isomorphism $L_\mu\to L_{k/m}$ given by
		$e_\mu\mapsto t^d e_{k/m}$ is horizontal since
		\[
		t\partial_t(t^d e_{k/m})=(d+k/m)t^d e_{k/m}=\mu t^d e_{k/m}.
		\]
		Hence $J_\mu\simeq J_{k/m}$ is holonomic.
		
		Finally $j^!M_\mu\simeq L_\mu$ by the calculation following
		Proposition~\ref{prop:kummer-criterion}.  Since $J_\mu$ is a
		$\mathcal C$-complex, \cite[Proposition~3.2(iii)]{BodeHolonomic}
		gives the triangle
		\[
		i_+i^!M_\mu\longrightarrow M_\mu\longrightarrow J_\mu
		\xrightarrow{+1}.
		\]
		As $M_\mu$ and $J_\mu$ are $\mathcal C$-complexes, so is
		$i_+i^!M_\mu$. Hence \cite[Proposition~2.9]{BodeHolonomic} gives
		$i^!M_\mu\in D_{\mathcal C}(\Dcap_{\{0\}})$. Its cohomology spaces
		are finite-dimensional and, by Lemma~\ref{lem:bounded-diagrams}(ii),
		vanish outside degrees $0,1$. Each of them is a finite sum of copies of the constant
		connection, which is holonomic by \cite[Theorem~5.12]{BodeHolonomic}.
		The truncation triangles and \cite[Lemma~5.2]{BodeHolonomic} show that
		$i^!M_\mu$ is holonomic.  Its direct image is holonomic by
		Corollary~\ref{cor:holonomic-images}, applied to the closed immersion
		$i$ with $N=0$. The triangle
		and \cite[Lemma~5.2]{BodeHolonomic} prove the assertion for $M_\mu$.
	\end{example}
	
	\appendix
	
	\section{The de Rham complex of the projective line}
	\label{app:projective-line}
	
	In computing the direct image $f_+\mathcal O_{Z\times\mathbb P^1}$
	for the projection $f:Z\times\mathbb P^1\to Z$ we need to know how
	the differential operators on the base act on the two summands.
	For this purpose we will give an explicit homotopy for the
	\v Cech--de Rham complex of $\mathbb P^1_K$ by separating the
	positive and negative powers of a Laurent series.  Its boundedness
	will allow us to tensor the calculation with the algebra of an
	affinoid subdomain of $Z$.
	
	Cover $\mathbb P^1_K$ by
	\[
	D_0=\operatorname{Sp}K\langle t\rangle,\qquad
	D_\infty=\operatorname{Sp}K\langle t^{-1}\rangle,\qquad
	D_{0\infty}=D_0\cap D_\infty=\operatorname{Sp}K\langle t,t^{-1}\rangle.
	\]
	Put $R_0=\mathcal O(D_0)$, $R_\infty=\mathcal O(D_\infty)$,
	$R_{0\infty}=\mathcal O(D_{0\infty})$, $\Omega_0=R_0\,dt$,
	$\Omega_\infty=R_\infty\,d(t^{-1})$ and $\Omega_{0\infty}=R_{0\infty}\,dt$.
	Since $t^{-k}\,d(t^{-1})=-t^{-k-2}\,dt$, restriction to $D_{0\infty}$
	identifies
	\begin{align*}
		R_0&=\Bigl\{\textstyle\sum_{j\ge0}a_jt^j\Bigr\},&
		R_\infty&=\Bigl\{\textstyle\sum_{j\le0}a_jt^j\Bigr\},&
		R_{0\infty}&=\Bigl\{\textstyle\sum_{j\in\mathbb Z}a_jt^j\Bigr\},\\
		\Omega_0&=\Bigl\{\textstyle\sum_{j\ge0}b_jt^j\,dt\Bigr\},&
		\Omega_\infty&=\Bigl\{\textstyle\sum_{j\le-2}b_jt^j\,dt\Bigr\},&
		\Omega_{0\infty}&=\Bigl\{\textstyle\sum_{j\in\mathbb Z}b_jt^j\,dt\Bigr\},
	\end{align*}
	with coefficients tending to $0$.  We give each of these spaces the Gauss
	norm $\sup_j|a_j|$, resp.\ $\sup_j|b_j|$, each finite direct sum the
	maximum of the norms of its summands, and $K$ its absolute value.  On
	$R_0$ and $R_\infty$ these are the defining Tate algebra norms.
	For the intersection we shall also need the calculation with
	coefficients in an affinoid algebra $A$ endowed with a quotient
	norm. With the supremum norm on the families tending to zero,
	consider
	\[
	 A\langle t,u\rangle\longrightarrow c_0(\mathbb Z,A),
	 \qquad \sum_{i,j\geq0}a_{ij}t^iu^j
	 \longmapsto\Bigl(\sum_{i-j=k}a_{ij}\Bigr)_{k\in\mathbb Z}.
	\]
	It is contractive and has a contractive linear section, obtained
	by lifting $t^k$ to $t^k$ for $k\geq0$ and to $u^{-k}$ otherwise.
	For $m=\min(i,j)$, the difference between $t^iu^j$ and the lift
	of its image is
	\[
	 (tu-1)t^{i-m}u^{j-m}\sum_{\ell=0}^{m-1}(tu)^\ell .
	\]
	The factor multiplying $tu-1$ has norm at most one. Hence we
	may sum these identities with coefficients $a_{ij}$. The kernel
	is exactly $(tu-1)$, and the section identifies the quotient
	norm with the supremum norm. Taking $A=K$ gives the claimed
	norm on $R_{0\infty}$.

	The components on $D_{0\infty}$
	are those of alternating cochains for the order $0<\infty$, so the \v Cech
	differentials are $\delta_R(f_0,f_\infty)=f_\infty-f_0$ and
	$\delta_\Omega(\omega_0,\omega_\infty)=\omega_\infty-\omega_0$.  The
	\v Cech--de Rham double complex
	\[
	\begin{tikzcd}[column sep=large]
		R_0\oplus R_\infty\arrow[r,"\delta_R"]\arrow[d,"d"']&R_{0\infty}\arrow[d,"d"]\\
		\Omega_0\oplus\Omega_\infty\arrow[r,"\delta_\Omega"]&\Omega_{0\infty}
	\end{tikzcd}
	\]
	commutes, and its total complex $(E_{\mathrm{dR}}^\bullet,d_E)$, with
	differential $\delta+d$ on \v Cech degree~$0$ and $\delta-d$ on \v Cech
	degree~$1$, is
	\begin{align}\label{eq:cech-complex}
		E_{\mathrm{dR}}^0&=R_0\oplus R_\infty,\qquad
		E_{\mathrm{dR}}^1=R_{0\infty}\oplus\Omega_0\oplus\Omega_\infty,\qquad
		E_{\mathrm{dR}}^2=\Omega_{0\infty},\\
		d_E^0(f_0,f_\infty)
		&=\bigl(f_\infty-f_0,df_0,df_\infty\bigr),\nonumber\\
		d_E^1(g,\omega_0,\omega_\infty)
		&=\omega_\infty-\omega_0-dg.\nonumber
	\end{align}
	To compare the two totalizations, let $p$ denote the \v Cech degree.
	In the \v Cech--Spencer calculation of the proof of
	Lemma~\ref{lem:bounded-diagrams}(iv), with $N=1$, the differential is
	$\delta+(-1)^{p+1}d$, whereas the differential of
	$E_{\mathrm{dR}}^\bullet[1]$ is $-\delta+(-1)^{p+1}d$.
	The map $S_p=(-1)^p$ intertwines them, since
	\[
	S_{p+1}\delta=-\delta S_p,\qquad
	S_p(-1)^{p+1}d=(-1)^{p+1}d S_p.
	\]
	It fixes the constant in column zero and sends the representative
	$dt/t$ in column one to $-dt/t$.  The residue below is taken in the
	convention of \eqref{eq:cech-complex}.
	Every $g\in R_{0\infty}$ and every $\omega\in\Omega_{0\infty}$ have unique
	decompositions
	\begin{equation}\label{eq:laurent-decomposition}
		\begin{gathered}
			g=g_++g_-,\qquad
			\omega=\omega_++\operatorname{Res}(\omega)\frac{dt}{t}+\omega_-,\\
			\begin{aligned}
				g_+&=\textstyle\sum_{j\ge0}a_jt^j\in R_0,&
				g_-&=\textstyle\sum_{j\le-1}a_jt^j\in R_\infty,\\
				\omega_+&=\textstyle\sum_{j\ge0}b_jt^j\,dt\in\Omega_0,&
				\omega_-&=\textstyle\sum_{j\le-2}b_jt^j\,dt\in\Omega_\infty,
			\end{aligned}
		\end{gathered}
	\end{equation}
	with $\operatorname{Res}(\omega)=b_{-1}$.  Define
	$\operatorname{sp}_R:R_{0\infty}\to R_0\oplus R_\infty$ and
	$\operatorname{sp}_\Omega:\Omega_{0\infty}\to\Omega_0\oplus\Omega_\infty$ by
	\begin{equation}\label{eq:split-maps}
		\operatorname{sp}_R(g)=(-g_+,g_-),\qquad
		\operatorname{sp}_\Omega(\omega)=(-\omega_+,\omega_-).
	\end{equation}
	Define $i:K\oplus K[-2]\to E_{\mathrm{dR}}^\bullet$ and
	$p:E_{\mathrm{dR}}^\bullet\to K\oplus K[-2]$ by
	\begin{equation}\label{eq:ip-maps}
		i^0(a)=(a,a),\qquad
		i^2(c)=c\,\frac{dt}{t},\qquad
		p^0(f_0,f_\infty)=f_\infty(\infty),\qquad
		p^2(\omega)=\operatorname{Res}(\omega),
	\end{equation}
	with zero components in degree one; here $f_\infty(\infty)=a_0$ is the
	constant coefficient of $f_\infty$.  Define
	$h^1:E_{\mathrm{dR}}^1\to E_{\mathrm{dR}}^0$ and
	$h^2:E_{\mathrm{dR}}^2\to E_{\mathrm{dR}}^1$ by
	\begin{equation}\label{eq:h-maps}
		h^1(g,\omega_0,\omega_\infty)=\operatorname{sp}_R(g),\qquad
		h^2(\omega)=\bigl(0,\operatorname{sp}_\Omega(\omega)\bigr),
	\end{equation}
	and $h^0=h^3=0$.
	
	\begin{lemma}[An explicit bounded retract for the projective-line fibre]
		\label{lem:cech-retract}
		The maps $i$ and $p$ are chain maps, and
		\begin{equation}\label{eq:cech-sdr}
			pi=\operatorname{id},\qquad
			d_Eh+hd_E=\operatorname{id}-ip.
		\end{equation}
		The maps $d_E$, $i$, $p$ and $h$ have norm at most one.
		For every Banach space $L$ over $K$, the maps
		$\operatorname{id}_L\widehat\otimes_Ki$,
		$\operatorname{id}_L\widehat\otimes_Kp$ and
		$\operatorname{id}_L\widehat\otimes_Kh$ satisfy
		\eqref{eq:cech-sdr} for
		$L\widehat\otimes_KE_{\mathrm{dR}}^\bullet$,
		have norm at most one, and are natural in $L$.
		The identities \eqref{eq:cech-sdr} and the naturality in $L$ also hold
		for $L\widetilde\otimes_KE_{\mathrm{dR}}^\bullet$.
	\end{lemma}

	\begin{proof}
		Let us consider the two rows of the \v Cech--de Rham
		double complex in terms of the Laurent expansions on
		$D_{0\infty}$. For $(f_0,f_\infty)\in R_0\oplus R_\infty$,
		put $a_0=f_\infty(\infty)$. The nonnegative and negative
		parts of $f_\infty-f_0$ are
		\[
			(f_\infty-f_0)_+=a_0-f_0,\qquad
			(f_\infty-f_0)_-=f_\infty-a_0.
		\]
		Thus
		\[
			\operatorname{sp}_R\delta_R(f_0,f_\infty)
			=(f_0,f_\infty)-(a_0,a_0).
		\]
		In the row of differential forms, the Laurent exponents
		of $\Omega_0$ and $\Omega_\infty$ account for all the
		exponents except $-1$, corresponding to the form $dt/t$.
		From \eqref{eq:laurent-decomposition} and
		\eqref{eq:split-maps} we obtain
		\begin{equation}\label{eq:splitting-identities}
			\begin{aligned}
				\delta_R\operatorname{sp}_R
				&=\operatorname{id},
				&\qquad
				\operatorname{sp}_R\delta_R
				&=\operatorname{id}-i^0p^0,\\
				\delta_\Omega\operatorname{sp}_\Omega
				&=\operatorname{id}-i^2p^2,
				&\qquad
				\operatorname{sp}_\Omega\delta_\Omega
				&=\operatorname{id}.
			\end{aligned}
		\end{equation}
		The constants and the form $dt/t$ thus give the
		two summands retained by the rowwise splittings.

		To pass to the total complex, let us examine the
		behaviour of these splittings under differentiation.
		For $j\in\mathbb Z$, we have
		\[
			d(t^j)=jt^{j-1}\,dt.
		\]
		The positive powers of $t$ give forms in $\Omega_0$,
		the negative powers give forms in $\Omega_\infty$,
		and the constants are annihilated by $d$. Hence, for
		$g\in R_{0\infty}$,
		\[
			(dg)_+=d(g_+),\qquad
			(dg)_-=d(g_-),\qquad
			\operatorname{Res}(dg)=0.
		\]
		In particular, the splittings of the two rows satisfy
		\begin{equation}\label{eq:derivative-parts}
			d\operatorname{sp}_R=\operatorname{sp}_\Omega d.
		\end{equation}

		The same description shows that $i$ and $p$ are
		chain maps. Indeed,
		\[
			d_E^0i^0(a)=(a-a,0,0)=0,
		\]
		while the absence of a term in $dt/t$ in $\Omega_0$,
		$\Omega_\infty$ and $dR_{0\infty}$ gives
		\[
			p^2d_E^1(g,\omega_0,\omega_\infty)
			=\operatorname{Res}(\omega_\infty-\omega_0-dg)=0.
		\]
		By \eqref{eq:ip-maps}, we also have
		$pi=\operatorname{id}$.

		Recall that the homotopy $h$ of \eqref{eq:h-maps}
		vanishes on the terms of \v Cech degree zero and
		coincides with the corresponding splitting
		$\operatorname{sp}_R$ or $\operatorname{sp}_\Omega$
		on the terms of \v Cech degree one. We denote either
		splitting by $\operatorname{sp}$.
		For an element $x$ of \v Cech degree zero,
		\[
			(d_Eh+hd_E)x
			=h(\delta x+dx)
			=\operatorname{sp}\delta x.
		\]
		For an element $y$ of \v Cech degree one,
		the sign of the de Rham differential in the total
		complex gives
		\begin{align*}
			(d_Eh+hd_E)y
			&=(\delta+d)\operatorname{sp}y-\operatorname{sp}dy\\
			&=\delta\operatorname{sp}y,
		\end{align*}
		where the last equality follows from
		\eqref{eq:derivative-parts}. Substituting the
		identities \eqref{eq:splitting-identities}, we obtain
		\[
			d_Eh+hd_E=
			\begin{cases}
				\operatorname{id}-i^0p^0 & \text{in degree }0,\\
				\operatorname{id} & \text{in degree }1,\\
				\operatorname{id}-i^2p^2 & \text{in degree }2.
			\end{cases}
		\]
		Since $i$ and $p$ vanish in degree one, this is
		precisely the second identity of \eqref{eq:cech-sdr}.

		Let us now endow the complex with the norms induced
		by the Laurent expansions. Restriction to
		$D_{0\infty}$, projection onto the positive or
		negative parts, extraction of the residue and
		evaluation at infinity do not increase the
		supremum of the coefficients. Moreover,
		differentiation multiplies the coefficient of
		$t^j$ by $j$, with $|j|\leq1$. As the direct sums
		carry the maximum norm, we obtain
		\[
			\|d_E\|\leq1,\qquad
			\|i\|\leq1,\qquad
			\|p\|\leq1,\qquad
			\|h\|\leq1.
		\]

		For a Banach space $L$ over $K$, the functor
		$L\widehat\otimes_K-$ is $K$-linear on bounded
		maps and satisfies
		\[
			\|\operatorname{id}_L\widehat\otimes_Kf\|
			\leq\|f\|
		\]
		by the definition of the projective tensor norm
		\cite[Section~2.1.7]{BGR}. Indeed, for each representation
		$\sum_j x_j\otimes y_j$ of a tensor, the norm of its image
		is at most $\|f\|\max_j\|x_j\|\|y_j\|$. We take the infimum
		and pass to the completion.
		Applying it to \eqref{eq:cech-sdr} gives the
		corresponding identities on
		$L\widehat\otimes_KE_{\mathrm{dR}}^\bullet$,
		with the same norm bounds. These maps are natural
		in $L$ by functoriality of the completed tensor
		product.

		Finally, the tensor product of
		$\operatorname{Ind}(\operatorname{Ban}_K)$ restricts
		to $\widehat\otimes_K$ on Banach spaces. Through the
		strong monoidal equivalence of
		Lemma~\ref{lem:coefficient-category}, the same
		construction gives the bounded retract on
		$L\widetilde\otimes_KE_{\mathrm{dR}}^\bullet$.
	\end{proof}
	
	We now extend the calculation of the preceding lemma to the
	relative de Rham complex of a product with $\mathbb P^1$.
	The product structure separates the differential along the
	fibre from the action of the differential operators on the
	base. We will use this separation to extend the retract
	\eqref{eq:cech-sdr} to a retract of complexes of
	$\Dcap_Z$-modules.
	
	\begin{lemma}[The product direct image with its horizontal action]
		\label{lem:product-p1-action}
		Let $Z$ be smooth, $f:Z\times\mathbb P^1\to Z$ the projection,
		$\Omega^\bullet_f=\Omega^\bullet_{Z\times\mathbb P^1/Z}$, and
		$\mathfrak V_Z=(Z\times D_0,Z\times D_\infty)$. Put
		\[
			\mathcal O_Z\widetilde\otimes_KE_{\mathrm{dR}}^\bullet
			:=f_*\operatorname{Tot}\check C(\mathfrak V_Z,\Omega^\bullet_f),
		\]
		with total differential $\delta+(-1)^p d_f$ on \v Cech degree $p$,
		and endow this complex with the horizontal $\Dcap_Z$-action
		induced by the one on $\Omega^\bullet_f$.
	
		\begin{enumerate}
			\item[(i)] For every affinoid $U\subset Z$, we have
			\[
				\Gamma\bigl(U,\mathcal O_Z\widetilde\otimes_K
				E_{\mathrm{dR}}^\bullet\bigr)
				=\mathcal O(U)\widehat\otimes_KE_{\mathrm{dR}}^\bullet,
			\]
			on which $P\in\Dcap_Z(U)$ acts by
			$P_{\mathcal O(U)}\widehat\otimes\operatorname{id}$.
			Moreover, the \v Cech comparison gives an isomorphism
			\[
				\mathcal O_Z\widetilde\otimes_KE_{\mathrm{dR}}^\bullet
				\simeq\mathbf Rf_*\Omega^\bullet_f
			\]
			in $\mathscr D_{\rm amb}(Z)$.
	
			\item[(ii)] The maps $\operatorname{id}\widetilde\otimes i$ and
			$\operatorname{id}\widetilde\otimes p$ of \eqref{eq:ip-maps},
			\[
				\begin{tikzcd}[column sep=large]
					\mathcal O_Z\oplus\mathcal O_Z[-2]
					\arrow[r,shift left,"\operatorname{id}\widetilde\otimes i"]
					&\mathcal O_Z\widetilde\otimes_KE_{\mathrm{dR}}^\bullet
					\arrow[l,shift left,"\operatorname{id}\widetilde\otimes p"]
				\end{tikzcd}
			\]
			and the homotopy $\operatorname{id}\widetilde\otimes h$ of
			\eqref{eq:h-maps} are $\Dcap_Z$-linear and satisfy
			\eqref{eq:cech-sdr}. The first two are maps of complexes,
			and all three commute with restriction to admissible opens of $Z$.
		\end{enumerate}
	
		Together with \cite[Theorem~9.12]{BodeSixOps}, these identifications
		give isomorphisms
		\[
			f_+\mathcal O_{Z\times\mathbb P^1}
			\simeq\mathbf Rf_*\Omega^\bullet_f[1]
			\simeq\bigl(\mathcal O_Z\widetilde\otimes_K
			E_{\mathrm{dR}}^\bullet\bigr)[1]
			\xrightarrow{(\operatorname{id}\widetilde\otimes p)[1]}
			\mathcal O_Z[1]\oplus\mathcal O_Z[-1]
		\]
		in $\mathscr D_{\rm amb}(Z)$, compatible with restriction on $Z$.
		The inverse of the last isomorphism is
		$(\operatorname{id}\widetilde\otimes i)[1]$.
	\end{lemma}
	
	\begin{proof}
		Let $U\subset Z$ be affinoid. The product covering of
		$U\times\mathbb P^1$ consists of the affinoids $U\times D_0$
		and $U\times D_\infty$, whose intersection is
		$U\times D_{0\infty}$. Put $u=t^{-1}$ and $A=\mathcal O(U)$, with a quotient
		Banach algebra norm. For an index set $J$, write $c_0(J,A)$ for the
		families in $A$ tending to zero, with the supremum norm. We have
		\[
		 A\widehat\otimes_K c_0(J,K)\xrightarrow{\sim}c_0(J,A),
		 \qquad a\otimes e_j\longmapsto a e_j .
		\]
		Indeed, on finite sums the projective norm is at most the maximum
		of the coefficient norms. Applying each coordinate projection gives
		the reverse inequality. These sums are dense on both sides.
		Adjoining the bounded coordinates $t$, $u$, or both with
		$tu=1$, gives the three algebras $A\langle t\rangle$,
		$A\langle u\rangle$ and $A\langle t,u\rangle/(tu-1)$.
		For the last algebra we apply the reduction of monomials
		with coefficients in $A$ given at the start of the appendix.
		Thus for $D=D_0,D_\infty,D_{0\infty}$ we obtain
		\[
		 \mathcal O(U\times D)=A\widehat\otimes_K\mathcal O(D)
		 \simeq c_0(J,A),
		\]
		where $J=\mathbb N_0$ for the powers of $t$ on $D_0$ and of
		$u$ on $D_\infty$, and $J=\mathbb Z$ for the Laurent powers
		of $t$ on $D_{0\infty}$.
		On these affinoids, $\Omega^1_f$ is free with respective
		bases $dt$, $d(t^{-1})$ and $dt$, and the relative differential
		is given by $d_f=\operatorname{id}\widehat\otimes d$.
		Applying $\mathcal O(U)\widehat\otimes_K-$ to
		\eqref{eq:cech-complex}, we therefore obtain
		\[
			\Gamma\bigl(U,f_*\operatorname{Tot}
			\check C(\mathfrak V_Z,\Omega^\bullet_f)\bigr)
			=\mathcal O(U)\widehat\otimes_KE_{\mathrm{dR}}^\bullet,
		\]
		with differential $\operatorname{id}\widehat\otimes d_E$.
		Since $\mathcal O(U)$ and the terms of $E_{\mathrm{dR}}^\bullet$
		are Banach spaces, the completed tensor product here agrees
		with the tensor product $\widetilde\otimes_K$, by the strong
		monoidal embedding used in the proof of
		Lemma~\ref{lem:coefficient-category}(i).
	
		Let us describe the horizontal action in these coordinates.
		Use first a coordinate affinoid $U=\operatorname{Sp} A$ with
		derivations $\partial_1,\ldots,\partial_m$. The product lift
		of each $\partial_i$ kills the fibre coordinate and its differential.
		Thus on a function or form, written as a family $(b_j)_{j\in J}$
		in one of the three frames, a finite-order operator acts
		coefficient by coefficient.

		Put $C=\max(\{1\}\cup\{\|\partial_i\|:1\leq i\leq m\})$.
		For $P=\sum_\alpha a_\alpha\partial^\alpha\in\Dcap_Z(U)$, the
		coordinate description in the proofs of
		Lemmas~\ref{lem:analytic-coefficients} and~\ref{lem:partial-sidechange}
		gives
		\[
		 \sup_j\left\|\sum_{|\alpha|>N}a_\alpha\partial^\alpha b_j\right\|
		 \leq
		 \left(\sup_{|\alpha|>N}\|a_\alpha\|C^{|\alpha|}\right)
		 \sup_j\|b_j\|.
		\]
		The factor in parentheses tends to zero. On a product chart the
		horizontal lift has this same series with pulled back coefficients
		and base derivations, by the construction of $\mathrm{inc}_a$
		in Lemma~\ref{lem:partial-sidechange}. The partial sums therefore
		converge in operator norm to $(b_j)\mapsto(P_A b_j)$,
		where $P_A$ denotes the action of $P$ on $A$.
		This action preserves $c_0(J,A)$ and equals
		$P_A\widehat\otimes\operatorname{id}$.

		For an arbitrary affinoid $U$, take a finite coordinate cover
		$(U_i)_i$. Restriction identifies $A$ with the closed equalizer
		of the two maps from $\prod_i\mathcal O(U_i)$ to
		$\prod_{i,j}\mathcal O(U_i\cap U_j)$, topologically by the open
		mapping theorem. Hence $P_A$ is bounded by the local calculation and
		compatibility with restriction. On the cover its tensor with the
		identity agrees with the horizontal action, so the sheaf property
		gives the assertion on $U$.
	
		We next check the derived comparison over each affinoid $U$ of
		the base. Work on the separated space $U\times\mathbb P^1$.
		For each form degree $q$, the sheaf $\Omega_f^q$ is coherent.
		On an affinoid subdomain its augmented \v Cech complex for a
		finite affinoid covering is strictly exact and remains exact
		on passage to the left heart
		\cite[\S6.2, before Definition~6.2, and Lemma~4.4]{BodeSixOps}.
		For each $G$ in the generating family $\mathscr P$ of
		Lemma~\ref{lem:coefficient-category}(i), apply the functor
		$\mathsf h_G$ of the proof of Lemma~\ref{lem:managable}(i).
		It is exact, preserves injectives and commutes with taking
		sections in the sense that
		$\Gamma(V,\mathsf h_G\mathcal F)=
		\operatorname{Hom}_{\mathcal V}(G,\Gamma(V,\mathcal F))$. Finite affinoid coverings
		are cofinal on affinoids, with affinoid intersections.
		Thus \cite[Tag~03F9]{Stacks} gives vanishing of the higher
		cohomology of $\mathsf h_G\Omega_f^q$ on affinoids. For an affinoid
		subdomain $W$ and $t>0$ we obtain
		\[
		 \operatorname{Hom}_{\mathcal V}(G,H^t(W,\Omega_f^q))
		 \simeq H^t(W,\mathsf h_G\Omega_f^q)=0.
		\]
		As $G$ varies, this gives $H^t(W,\Omega_f^q)=0$.

		Let $j$ be the inclusion of either chart over $U$ or of
		their intersection and put $\mathcal F=j^{-1}\Omega_f^q$.
		The domain of $j$ meets each affinoid subdomain in an affinoid
		by separatedness. The inverse image under $fj$ of an affinoid
		of $U$ is again affinoid. Applying the vanishing just proved
		to these two families, as in Lemma~\ref{lem:managable}(i), gives
		\[
		 \mathbf Rj_*\mathcal F\simeq j_*\mathcal F,\qquad
		 \mathbf Rf_*j_*\mathcal F\simeq\mathbf R(fj)_*\mathcal F
		 \simeq(fj)_*\mathcal F.
		\]
		Thus each $j_*\mathcal F$ is $f_*$-acyclic. We may check this on the underlying sheaves,
		since induction to $f^{-1}\Dcap_Z$ is exact by
		Lemma~\ref{lem:coefficient-category}(iii), so forgetting
		the action preserves injectives.

		The augmented two-chart \v Cech resolution is exact, as one sees
		by restricting to each member of the covering. Its maps and $d_f$
		commute with the horizontal action. Applying $f_*$ to this bounded
		resolution by acyclic terms gives the comparison
		\[
		 f_*\operatorname{Tot}\check C(\mathfrak V_Z,\Omega^\bullet_f)
		 \xrightarrow{\sim}\mathbf Rf_*\Omega^\bullet_f
		\]
		in $\mathscr D_{\rm amb}(Z)$. This proves (i).
	
		We can now apply Lemma~\ref{lem:cech-retract} with
		$L=\mathcal O(U)$. On every affinoid $U\subset Z$ we obtain the
		maps of complexes
		\[
			\begin{tikzcd}[column sep=large]
				\mathcal O(U)\oplus\mathcal O(U)[-2]
				\arrow[r,shift left,"\operatorname{id}\widehat\otimes i"]
				&\mathcal O(U)\widehat\otimes_KE_{\mathrm{dR}}^\bullet
				\arrow[l,shift left,"\operatorname{id}\widehat\otimes p"]
			\end{tikzcd}
		\]
		together with the homotopy $\operatorname{id}\widehat\otimes h$.
		The identities \eqref{eq:cech-sdr} give
		\begin{align*}
			(\operatorname{id}\widehat\otimes p)
			(\operatorname{id}\widehat\otimes i)
			&=\operatorname{id},\\
			(\operatorname{id}\widehat\otimes d_E)
			(\operatorname{id}\widehat\otimes h)
			+(\operatorname{id}\widehat\otimes h)
			(\operatorname{id}\widehat\otimes d_E)
			&=\operatorname{id}-
			(\operatorname{id}\widehat\otimes i)
			(\operatorname{id}\widehat\otimes p).
		\end{align*}
		By (i), the operators of $\Dcap_Z(U)$ act on the first tensor
		factor, whereas the three maps of the retract act on the second.
		They are therefore $\Dcap_Z(U)$-linear. Moreover, naturality of
		the construction in the Banach space $L$ makes them compatible
		with the restriction maps $\mathcal O(U)\to\mathcal O(U')$ for
		affinoids $U'\subset U$. Thus they glue to $\Dcap_Z$-linear
		maps on $Z$, and the identities \eqref{eq:cech-sdr} hold for the
		resulting maps of sheaves. This proves (ii).
	
		For the comparison of \cite[Theorem~9.12]{BodeSixOps} use the
		relative Spencer resolution in the proof of
		Lemma~\ref{lem:bounded-diagrams}(iv). In a fibre coordinate $v$
		its right-linear differential is $Q\mapsto-dv\otimes\partial_v Q$.
		Tensoring with the structure sheaf gives $-d_f$ in degrees
		$-1,0$. In the product frame the base derivations commute with
		$\partial_v$ and act on the coefficients. The two changes of
		side use the same base volume and give the original left action
		on these coefficients. Thus the horizontal action is the one
		computed in (i). Passing the shift through the \v Cech complex
		multiplies column $p$ by $(-1)^p$, as in the comparison following
		\eqref{eq:cech-complex}. In particular, with this convention,
		\[
		 f_+\mathcal O_{Z\times\mathbb P^1}
		 \simeq(\mathbf Rf_*\Omega^\bullet_f)[1].
		\]
	
		Let us verify that this identification is compatible with
		restriction. Write $Y=Z\times\mathbb P^1$ and, for an admissible
		open $U\subset Z$, put $Y_U=f^{-1}(U)$ and $f_U=f|_{Y_U}$.
		Restriction commutes with derived direct images over such opens:
		\[
			(\mathbf Rf_*\mathcal F)|_U
			\simeq\mathbf Rf_{U,*}(\mathcal F|_{Y_U}).
		\]
		Indeed, restriction preserves K-injective complexes, since its
		left adjoint, extension by zero, is exact. For a K-injective
		resolution $J$ of $\mathcal F$, both sides are represented over
		an admissible open $V\subset U$ by $J(f^{-1}V)$.
	
		Using the identification $B_f|_{Y_U}=B_{f_U}$, the compatibility
		of derived relative tensor products with restriction established
		in the proof of Lemma~\ref{lem:relative-tensor-associativity}, and the
		description of the direct image in
		\cite[Lemma~7.6]{BodeSixOps}, we obtain
		\begin{align*}
			(f_+\mathcal O_Y)|_U
			&\simeq\mathbf Rf_{U,*}
			\left(\left.(B_f\widetilde\otimes^{\mathbf L}_{\Dcap_Y}
			\mathcal O_Y)\right|_{Y_U}\right)\\
			&\simeq\mathbf Rf_{U,*}
			\left(B_{f_U}\widetilde\otimes^{\mathbf L}_{\Dcap_{Y_U}}
			\mathcal O_{Y_U}\right)
			=f_{U,+}\mathcal O_{Y_U}.
		\end{align*}
		The relative Spencer complex restricts term by term to the
		relative Spencer complex of $f_U$, preserving both the vertical
		differential and the horizontal action. Under the preceding
		identification, its comparison with the relative de Rham complex
		therefore restricts to the comparison for $f_U$.
	
		Finally, shifting the comparison of (i) by $[1]$ and applying
		the retract of (ii), we obtain
		\[
			f_+\mathcal O_Y
			\simeq\bigl(\mathcal O_Z\widetilde\otimes_K
			E_{\mathrm{dR}}^\bullet\bigr)[1]
			\simeq\mathcal O_Z[1]\oplus\mathcal O_Z[-1].
		\]
		The identities of the retract identify the last isomorphism
		and its inverse with $(\operatorname{id}\widetilde\otimes p)[1]$
		and $(\operatorname{id}\widetilde\otimes i)[1]$, respectively.
		Their compatibility with restriction follows from (ii).
		On the shifted complex the homotopy in degree $a$ is
		$-\operatorname{id}\widetilde\otimes h^{a+1}$, since shifting
		by one negates the differential.
	\end{proof}
	
	\section{Local inverses at rational points}
	\label{app:local-inverses}
	
	In Section~\ref{subsec:normal-duality} we use local coordinates
	at a point after extending the ground field to its residue field.
	An \'etale morphism is locally quasi-finite. For the local
	isomorphism criterion at a rational point of an
	\'etale morphism, see C.~Johansson and J.~Ludwig
	\cite[Proposition~A.3.2]{JohanssonLudwig}. Let us give the
	coordinate construction, keeping track of the prescribed
	parameters and of the polydisc on which they can be inverted.
	
	\begin{lemma}[Local inverses of \'etale morphisms]
		\label{lem:local-inverse}
		Let $f:Y'\to Y$ be an \'etale morphism of smooth rigid $K$-spaces, $W\subset
		Y'$ an affinoid subdomain and $\xi\in W$ a $K$-rational point.  There is an
		affinoid subdomain $U\subset W$ containing $\xi$ such that $f(U)$ is an
		affinoid subdomain of $Y$ and $f$ restricts to an isomorphism $U\to f(U)$.
	\end{lemma}
	
	\begin{proof}
		Put $y=f(\xi)$. Since $K\subseteq k(y)\subseteq k(\xi)=K$,
		both points are rational. We first construct coordinates with
		prescribed linear parts at such a point.
		
		\emph{Charts.}  Let $x$ be a rational point of a smooth affinoid
		$X$ of dimension $n$ at $x$.  Suppose we have prescribed functions
		$w_1,\ldots,w_n$ on $X$ whose classes form a basis of
		$\mathfrak m_x/\mathfrak m_x^2$.  We shall describe the image of a
		neighbourhood of $x$ under $w$ by finitely many linear inequalities.
		
		Write $\mathcal O(X)=A/I$ with $A=K\langle T_1,\ldots,T_m\rangle$,
		taking $m\geq1$ by adjoining a redundant coordinate if necessary.
		Translation by $T(x)$ preserves the unit polydisc and puts $x$ at
		the origin. Lift each $w_k$ to $\widetilde w_k\in A$. To complete
		these lifts to a system of parameters of the ambient polydisc,
		we use the exact sequence
		\[
		0\longrightarrow (I+\mathfrak m_0^2)/\mathfrak m_0^2
		\longrightarrow\mathfrak m_0/\mathfrak m_0^2
		\longrightarrow\mathfrak m_x/\mathfrak m_x^2\longrightarrow0 .
		\]
		Choose $g_1,\ldots,g_{m-n}\in I$ representing a basis of the first
		term.  We claim that these very functions cut out $X$ near $x$.
		
		Indeed, put $R=A_{\mathfrak m_0}$ and $B=R/(g)R$.
		The surjection $B\to R/IR$ gives the lower bound in
		\[
		 n=\dim(R/IR)\leq\dim B
		 \leq\dim_K\mathfrak m_B/\mathfrak m_B^2\leq n.
		\]
		The last inequality follows from the images of the
		$\widetilde w_k$, which span the cotangent space of $B$.
		Thus $B$ is regular local and hence a domain. A nonzero kernel
		would allow us to extend a chain of primes of length $n$ in
		$R/IR$ by adjoining $(0)$ below its inverse image in $B$.
		It follows that $IR=(g)R$. Clearing denominators for a finite set of
		generators of $I$, we find $s\in A$ with $s(0)\ne0$ and $sI\subset(g)$.
		
		We now choose a single polydisc on which $s$ is invertible and
		the change of coordinates
		\[
		F=(g_1,\ldots,g_{m-n},\widetilde w_1,\ldots,\widetilde w_n)
		\]
		admits an analytic inverse onto its image.  Its linear part $\ell$
		is invertible by our choice of the $g_j$.  Write
		$\widehat F=\ell^{-1}F=T+G$.  Each $G_k$ has order at least two.
		For a uniformizer $\varpi$ of $K$ take $N\geq0$ so large that
		\[
		|\varpi|^N\|s-s(0)\|<|s(0)|,\qquad
		c=|\varpi|^N\max(1,\max_k\|G_k\|)<1
		\]
		in the Gauss norm.  On $D_N=\{\max_j|T_j|\leq|\varpi|^N\}$
		the first inequality gives $\|s/s(0)-1\|_{D_N}<1$.  To use the
		second one, substitute $T=\varpi^NT'$ and write
		\begin{align*}
			\varpi^{-N}\widehat F_k(\varpi^NT')&=T'_k+H_k(T'),\\
			H_k(T')&=\sum_{|\nu|\geq2}
			\varpi^{N(|\nu|-1)}G_{k,\nu}T'^\nu .
		\end{align*}
		In particular $\|H_k\|\leq c$.  Give the target polydisc $P_N$
		of the same radius coordinates $S=\varpi^NS'$.  The homomorphism
		induced by $\widehat F$ sends $S'_k$ to $T'_k+H_k$.  Identifying
		the two Tate algebras by $S'_k\mapsto T'_k$, write this homomorphism
		as $\sigma=1+\delta$.  In the difference
		\[
		\delta(T'^\nu)=\prod_k(T'_k+H_k)^{\nu_k}-T'^\nu
		\]
		every remaining term contains at least one $H_k$.  Hence
		$\|\delta(T'^\nu)\|\leq c$ uniformly in $\nu$.  By the ultrametric
		inequality and density of the polynomials,
		$\|\delta(b)\|\leq c\|b\|$ on the Tate algebra.  The series
		$\sum_{q\geq0}(-\delta)^q$ converges in operator norm and inverts
		$\sigma$.  Being the inverse of a bijective algebra homomorphism,
		it is multiplicative as well.
		
		It follows that $F$ identifies $D_N$ with $\ell(P_N)$.  On $D_N$
		we have $(g)=I\mathcal O(D_N)$ since $s$ is a unit.  Consequently
		$F$ carries $X^\circ=X\cap D_N$ onto the section of $\ell(P_N)$
		by the subspace on which the first $m-n$ coordinates vanish.
		Reading off the last $n$ coordinates gives
		\[
		w:X^\circ\xrightarrow{\ \sim\ }\Sigma,\qquad
		\Sigma=\{v:\max_k|\lambda_k(v)|\leq|\varpi|^N\},
		\qquad \lambda(v)=\ell^{-1}(0,v).
		\]
		The map $\lambda$ is injective. For a linear left inverse $B_0$
		we have $\|v\|_\infty\leq\|B_0\|\,|\varpi|^N$ on $\Sigma$.
		Hence $\Sigma$ is a Weierstrass domain in a sufficiently large
		closed polydisc. The domain $X^\circ$ is Weierstrass in $X$.
		In particular, if $r\in |K^\times|$ is small enough that
		$r\|\lambda\|\leq|\varpi|^N$, the entire closed polydisc of
		radius $r$ about zero lies in $\Sigma$. If $n=0$ this is the point.

		\emph{The local inverse.} Choose an affinoid neighbourhood $V_1$
		of $y$ and functions $z_1,\ldots,z_n$ on it whose classes form
		a basis at $y$ of $\mathfrak m_y/\mathfrak m_y^2$.
		Apply \emph{Charts} first to $z$ and obtain $z:V_2\simeq\Sigma_2$.
		Now take an affinoid neighbourhood $U_1$ of $\xi$ in
		$W\cap f^{-1}(V_2)$. Since $f$ is \'etale and the two residue
		fields are $K$, pullback identifies the cotangent spaces at
		$y$ and $\xi$. Applying \emph{Charts} to $w=f^*z$ on $U_1$
		gives $w:U_2\simeq\Sigma_1$.

		Choose a common closed polydisc $\Delta$ about zero of positive
		radius inside both images. The inverse images $U=(w|_{U_2})^{-1}\Delta$
		and $V=(z|_{V_2})^{-1}\Delta$ are affinoid subdomains.
		As $f(U_2)\subseteq V_2$, the identity $w=zf$ gives
		\[
		 f|_U=(z|_V)^{-1}\circ(w|_U)\colon U\xrightarrow{\sim}\Delta
		       \xrightarrow{\sim}V .
		\]
		In particular $U\subseteq W$ and $V=f(U)$.
	\end{proof}
	
	\begin{example}[A change of residue field]\label{ex:residue-field}
		For a finite separable extension $L/K$ of degree greater than one,
		$\operatorname{Sp}L\to\operatorname{Sp}K$ is \'etale.  The only
		affinoid neighbourhood of the source point is the whole source.
		An inverse as in Lemma~\ref{lem:local-inverse} would induce a
		$K$-algebra map $L\to K$ splitting $K\to L$.  Such a map would
		embed a $K$-vector space of dimension $[L:K]$ in one of dimension one.
	\end{example}
	
	\section*{Future work}
	\markboth{Future work}{Future work}
	\addcontentsline{toc}{section}{Future work}

	\emph{Translation through a wall.}
	Let us return to the projection $\pi_s:X\to X_s$ associated with a
	simple reflection $s$. Write $a,b:Z_s=X\times_{X_s}X\to X$ for the
	initial and final projections. Theorem~\ref{thm:analytic-evaluation}
	identifies the transform of the closed correspondence with
	\[
	\Phi_{Q_s}(M)\simeq b_+a^!M.
	\]
	Applying the action on $\Czero(X)$ to the triangles of
	Proposition~\ref{prop:intrinsic-open-triangles}, we obtain
	\begin{align*}
	 M&\longrightarrow\Phi_{Q_s}(M)\longrightarrow
	 \Phi_{R_s^-}(M)[2]\longrightarrow M[1],\\
	 \Phi_{R_s^+}(M)&\longrightarrow\Phi_{Q_s}(M)\longrightarrow
	 M[2]\longrightarrow\Phi_{R_s^+}(M)[1].
	\end{align*}
	Thus the two inverse braid generators are recovered, up to the
	indicated shifts, from the closed correspondence and its two maps
	to or from the diagonal kernel. Let us examine how these maps might
	be expressed on the representation-theoretic side of localization.

	Let us first take $M\in\Czero(X)$ in the untwisted setting.
	The Cartesian square defining $Z_s$ gives
	\[
	 \pi_s^!\pi_{s,+}M\simeq b_+a^!M .
	\]
	Indeed, $\pi_s$ is projective, all four spaces are smooth and
	$\pi_s^!\pi_{s,+}M$ is $0$-holonomic by
	\cite[Proposition~4.11 and Corollary~4.9]{BodeHolonomic}.
	We can thus apply \cite[Theorem~4.10]{BodeHolonomic}.

	Choose compatible weights $\lambda,\mu$ in the sense of
	Jena, Lahiri and Strauch
	\cite[\S2.4.3, Definition~2.4.5 and Theorem~2.4.7 of the preprint]{JLSTranslation},
	with $\lambda$ regular and $\mu$ on the $s$-wall for the dot action.
	We keep this notation for the two weights throughout the comparison.
	Write $T_\lambda^\mu$ and $T_\mu^\lambda$ for translation onto
	and out of the wall. Their two adjunctions give maps
	\[
	 \operatorname{id}\longrightarrow
	 \Theta_s^{\mathrm{alg}}=T_\mu^\lambda T_\lambda^\mu
	 \longrightarrow\operatorname{id}
	\]
	on the regular block. On the geometric side the second map
	in the corresponding pair has target $\operatorname{id}[2]$.
	How should one normalize the two adjunctions under localization
	to account for this shift?

	This question requires compatible twisting data and transfer
	bimodules on $X$ and $X_s$, as well as a choice of categories
	and completed algebras at the singular character. For a normalized
	geometric composite $\Theta_s^{\mathrm{geom}}$ one would seek a
	comparison
	\[
	 \mathbf R\Gamma_\lambda\Theta_s^{\mathrm{geom}}
	 \simeq\Theta_s^{\mathrm{alg}}\mathbf R\Gamma_\lambda
	\]
	together with a description of both arrows. A common shift of
	the middle functor alone cannot remove the difference between
	the two end terms. To compare the open transforms one would
	also need compatible cones in an enhancement and, for galleries,
	compatibility with the composition isomorphisms.

	\emph{Residues of logarithmic connections.}
	Let us now return to the Kummer connections on the punctured
	disc $U$. For their exponents, put
	\[
	\mathcal S=\{\mu\in K:\ \mathrm P(m\mu)\text{ for every integer }m\geq1\}.
	\]
	Proposition~\ref{prop:kummer-criterion} identifies membership in
	$\mathcal S$ with $0$-holonomicity for a bounded $\mathcal C$-complex
	extending the Kummer connection $L_\mu$ on the punctured disc.
	Under ramification $t=x^m$ the residue becomes $m\mu$, whereas on
	the punctured disc the tensor product satisfies
	\[
	L_\mu\otimes_{\mathcal O_U}L_\nu\simeq L_{\mu+\nu}.
	\]
	The residues $b,c$ of Corollary~\ref{cor:two-coefficients} belong
	to $\mathcal S$, whereas $b+c$ does not. Thus multiplication by
	a positive integer preserves $\mathcal S$ and addition need not
	do so. Which conditions on the residues of a family of logarithmic
	connections ensure that the sums arising from tensor products and
	the multiples arising from ramification all belong to $\mathcal S$?

	Let us consider, for instance, a logarithmic form
	$\sum_{i=1}^r\mu_i\,d\log t_i$. Under the monomial substitution
	$t_i=x^{n_i}$, with each $n_i$ a positive integer, the residue on
	the punctured disc is $\sum_i n_i\mu_i$. Whenever the corresponding
	inverse image, with the appropriate shift, is a bounded
	$\mathcal C$-complex extending this Kummer connection, we may
	apply Proposition~\ref{prop:kummer-criterion}. Requiring
	$0$-holonomicity for all these inverse images leads to the condition
	\[
	\sum_{i=1}^r n_i\mu_i\in\mathcal S
	\qquad(n_i\geq1).
	\]
	Under what hypotheses does this condition suffice in several
	variables? In particular, one must determine when the extension
	across an intersection of logarithmic divisors is coadmissible
	and how this property behaves under inverse images.

	\section*{AI disclosure}
	ChatGPT Astra 6.3 (OpenAI) was used to conduct an in-depth review
	of the literature related to the present work and to assist in the
	mathematical and editorial revision of the manuscript. In particular,
	it helped identify three inconsistencies in the proofs of
	Lemmas~\ref{lem:normal-gysin-residue} and~\ref{lem:transverse-constant-normal}
	and Theorem~\ref{thm:local-arrows}, and assisted in rewriting these
	proofs. The author reviewed and corrected the arguments prior to the
	release of this preprint and takes full responsibility for the contents
	of the manuscript.


\begin{thebibliography}{99}\raggedright
	\markboth{\refname}{\refname}
	\interlinepenalty=10000
	\addcontentsline{toc}{section}{\refname}
		
		\bibitem{Agrawal}
		S.~Agrawal,
		\textit{Deformations of overconvergent isocrystals on the projective line},
		J. Number Theory \textbf{237} (2022), 167--241,
		doi: \href{https://doi.org/10.1016/j.jnt.2019.11.013}{10.1016/j.jnt.2019.11.013}.
		Numbering follows \href{https://arxiv.org/abs/1710.03404v3}{arXiv:1710.03404v3}.
		\bibitem{ABLRS}
		J.~Ansch\"utz, G.~Bosco, A.-C.~Le~Bras, J.~E.~Rodr\'iguez Camargo and
		P.~Scholze,
		\textit{Analytic de Rham stacks of Fargues--Fontaine curves},
		\href{https://arxiv.org/abs/2510.15196v2}{arXiv:2510.15196v2} (2026).
		
		\bibitem{AnnoLogvinenko}
		R.~Anno and T.~Logvinenko,
		\textit{Spherical DG-functors},
		J. Eur. Math. Soc. \textbf{19} (2017), no.~9, 2577--2656,
		doi: \href{https://doi.org/10.4171/JEMS/724}{10.4171/JEMS/724},
		\href{https://arxiv.org/abs/1309.5035v2}{arXiv:1309.5035v2}.
		\bibitem{ArdakovEquivariant}
		K.~Ardakov,
		\textit{Equivariant $\mathcal D$-modules on rigid analytic spaces},
		Ast\'erisque \textbf{423} (2021),
		doi: \href{https://doi.org/10.24033/ast.1145}{10.24033/ast.1145}.
		
		\bibitem{ABWIII}
		K.~Ardakov, A.~Bode and S.~J.~Wadsley,
		\textit{$\widehat{\mathcal D}$-modules on rigid analytic spaces III:
			weak holonomicity and operations},
		Compos. Math. \textbf{157} (2021), no.~12, 2553--2584,
		doi: \href{https://doi.org/10.1112/S0010437X21007521}{10.1112/S0010437X21007521}.
		Numbering follows \href{https://arxiv.org/abs/1904.13280v3}{arXiv:1904.13280v3}.
		
		\bibitem{ArdakovSchmidtInd}
        K.~Ardakov and T.~Schmidt,
        \textit{Irreducibility results for equivariant $\mathcal D$-modules on rigid analytic spaces},
        \href{https://arxiv.org/abs/2501.07667}{arXiv:2501.07667} (2025).

		\bibitem{AWI}
		K.~Ardakov and S.~J.~Wadsley,
		\textit{$\widehat{\mathcal D}$-modules on rigid analytic spaces I},
		J. Reine Angew. Math. \textbf{747} (2019), 221--275,
		doi: \href{https://doi.org/10.1515/crelle-2016-0016}{10.1515/crelle-2016-0016}.
		Preprint \href{https://arxiv.org/abs/1501.02215v1}{arXiv:1501.02215v1}.
		
		\bibitem{AWII}
		K.~Ardakov and S.~J.~Wadsley,
		\textit{$\widehat{\mathcal D}$-modules on rigid analytic spaces II:
			Kashiwara's equivalence},
		J. Algebraic Geom. \textbf{27} (2018), no.~4, 647--701,
		doi: \href{https://doi.org/10.1090/jag/709}{10.1090/jag/709}.
		Numbering follows \href{https://arxiv.org/abs/1502.01273v2}{arXiv:1502.01273v2}.
		
		\bibitem{BeilinsonBernstein1981}
		A.~Beilinson and J.~Bernstein,
		\textit{Localisation de $\mathfrak g$-modules},
		C. R. Acad. Sci. Paris S\'er. I Math. \textbf{292} (1981), no.~1, 15--18.
		
		\bibitem{BeilinsonBernstein1983}
		A.~Beilinson and J.~Bernstein,
		\textit{A generalization of Casselman's submodule theorem},
		in: P.~C.~Trombi (ed.), Representation theory of reductive groups,
		Progr. Math. \textbf{40}, Birkh\"auser, Boston, 1983, 35--52,
		doi: \href{https://doi.org/10.1007/978-1-4684-6730-7_3}{10.1007/978-1-4684-6730-7\_3}.
		
		\bibitem{BBMTilting}
		A.~Beilinson, R.~Bezrukavnikov and I.~Mirkovi\'c,
		\textit{Tilting exercises},
		Mosc. Math. J. \textbf{4} (2004), no.~3, 547--557,
		doi: \href{https://doi.org/10.17323/1609-4514-2004-4-3-547-557}{10.17323/1609-4514-2004-4-3-547-557}.
		
		\bibitem{BMRSingular}
		R.~Bezrukavnikov, I.~Mirkovi\'c and D.~Rumynin,
		\textit{Singular localization and intertwining functors for reductive
			Lie algebras in prime characteristic},
		Nagoya Math. J. \textbf{183} (2006), 1--55,
		doi: \href{https://doi.org/10.1017/S0027763000009302}{10.1017/S0027763000009302}.
		
		\bibitem{BezrukavnikovRiche}
		R.~Bezrukavnikov and S.~Riche,
		\textit{Affine braid group actions on derived categories of Springer
			resolutions},
		Ann. Sci. \'Ec. Norm. Sup\'er. (4) \textbf{45} (2012), no.~4, 535--599,
		doi: \href{https://doi.org/10.24033/asens.2173}{10.24033/asens.2173}.
		
		\bibitem{BezrukavnikovYun}
		R.~Bezrukavnikov and Z.~Yun,
		\textit{On Koszul duality for Kac--Moody groups},
		Represent. Theory \textbf{17} (2013), 1--98,
		doi: \href{https://doi.org/10.1090/S1088-4165-2013-00421-1}{10.1090/S1088-4165-2013-00421-1}.
		
		\bibitem{BitounBode}
		T.~Bitoun and A.~Bode,
		\textit{Extending meromorphic connections to coadmissible
			$\widehat{\mathcal D}$-modules},
		J. Reine Angew. Math. \textbf{778} (2021), 97--118,
		doi: \href{https://doi.org/10.1515/crelle-2021-0025}{10.1515/crelle-2021-0025}.
		Numbering follows \href{https://arxiv.org/abs/1812.05000v3}{arXiv:1812.05000v3}.
		
		\bibitem{BjornerBrenti}
		A.~Bj\"orner and F.~Brenti,
		\textit{Combinatorics of Coxeter groups},
		Graduate Texts in Mathematics \textbf{231}, Springer, New York, 2005,
		doi: \href{https://doi.org/10.1007/3-540-27596-7}{10.1007/3-540-27596-7}.
		
		\bibitem{BodeAuslander}
		A.~Bode,
		\textit{Auslander regularity of completed rings of $p$-adic
			differential operators},
		\href{https://arxiv.org/abs/2505.08001v2}{arXiv:2505.08001v2} (2025).
		
		\bibitem{BodeHolonomic}
		A.~Bode,
		\textit{Holonomic $\widehat{\mathcal D}$-modules on rigid analytic spaces},
		\href{https://arxiv.org/abs/2512.08838v1}{arXiv:2512.08838v1} (2025).
		
		\bibitem{BodeSixOps}
		A.~Bode,
		\textit{Six operations for $\widehat{\mathcal D}$-modules on rigid analytic spaces},
		Selecta Math. (N.S.) \textbf{32} (2026), no.~2, Article~31,
		doi: \href{https://doi.org/10.1007/s00029-026-01138-w}{10.1007/s00029-026-01138-w}.
		
		\bibitem{BodeWiersig}
		A.~Bode and F.~Wiersig,
		\textit{Gauss--Manin connections extend to holonomic coadmissible
			$\widehat{\mathcal D}$-modules},
		\href{https://arxiv.org/abs/2609.34312v1}{arXiv:2609.34312v1} (2026).
		
		\bibitem{BGR}
		S.~Bosch, U.~G\"untzer and R.~Remmert,
		\textit{Non-Archimedean analysis. A systematic approach to rigid analytic geometry},
		Grundlehren der Mathematischen Wissenschaften \textbf{261},
		Springer, Berlin, 1984,
		doi: \href{https://doi.org/10.1007/978-3-642-52229-1}{10.1007/978-3-642-52229-1}.
		
		\bibitem{BourbakiLie}
		N.~Bourbaki,
		\textit{Lie groups and Lie algebras. Chapters 4--6},
		Elements of Mathematics, Springer, Berlin, 2002,
		doi: \href{https://doi.org/10.1007/978-3-540-89394-3}{10.1007/978-3-540-89394-3}.
		
		\bibitem{BrionLectures}
		M.~Brion,
		\textit{Lectures on the geometry of flag varieties},
		\href{https://arxiv.org/abs/math/0410240v1}{arXiv:math/0410240v1} (2004).
		
		\bibitem{CaroTsuzuki}
        D.~Caro and N.~Tsuzuki,
        \textit{Overholonomicity of overconvergent $F$-isocrystals over smooth varieties},
        Ann. of Math. (2) \textbf{176} (2012), no.~2, 747--813,
        doi: \href{https://doi.org/10.4007/annals.2012.176.2.2}{10.4007/annals.2012.176.2.2}.

		\bibitem{ConradAnalytification}
		B.~Conrad,
		\textit{Irreducible components of rigid spaces},
		Ann. Inst. Fourier \textbf{49} (1999), no.~2, 473--541,
		doi: \href{https://doi.org/10.5802/aif.1681}{10.5802/aif.1681}.
		
		\bibitem{ConradAmpleness}
		B.~Conrad,
		\textit{Relative ampleness in rigid geometry},
		Ann. Inst. Fourier \textbf{56} (2006), no.~4, 1049--1126,
		doi: \href{https://doi.org/10.5802/aif.2207}{10.5802/aif.2207}.
		
		\bibitem{Deligne1997}
		P.~Deligne,
		\textit{Action du groupe des tresses sur une cat\'egorie},
		Invent. Math. \textbf{128} (1997), no.~1, 159--175,
		doi: \href{https://doi.org/10.1007/s002220050138}{10.1007/s002220050138}.
		
		\bibitem{DigneMichelRouquier}
        F.~Digne, J.~Michel and R.~Rouquier,
        \textit{Cohomologie des vari\'et\'es de Deligne--Lusztig},
        Adv. Math. \textbf{209} (2007), no.~2, 749--822,
        doi: \href{https://doi.org/10.1016/j.aim.2006.06.001}{10.1016/j.aim.2006.06.001}.
        Numbering follows \href{https://arxiv.org/abs/math/0410454}{arXiv:math/0410454}.

        \bibitem{DingWallCrossing}
        Y.~Ding,
        \textit{Towards the wall-crossing of locally $\mathbb Q_p$-analytic representations of $\mathrm{GL}_n(K)$ for a $p$-adic field $K$},
        \href{https://arxiv.org/abs/2404.06315}{arXiv:2404.06315} (2024).

		\bibitem{EliasKrasner}
		B.~Elias and D.~Krasner,
		\textit{Rouquier complexes are functorial over braid cobordisms},
		\href{https://arxiv.org/abs/0906.4761v3}{arXiv:0906.4761v3} (2009).
		\bibitem{EliasWilliamsonBraid}
        B.~Elias and G.~Williamson,
        \textit{Diagrammatics for Coxeter groups and their braid groups},
        Quantum Topol. \textbf{8} (2017), no.~3, 413--457,
        doi: \href{https://doi.org/10.4171/QT/94}{10.4171/QT/94}.

		\bibitem{EGNO}
		P.~Etingof, S.~Gelaki, D.~Nikshych and V.~Ostrik,
		\textit{Tensor categories},
		Mathematical Surveys and Monographs \textbf{205},
		American Mathematical Society, Providence, RI, 2015,
		doi: \href{https://doi.org/10.1090/surv/205}{10.1090/surv/205}.
		
		\bibitem{HazratpourRiehl}
		S.~Hazratpour and E.~Riehl,
		\textit{A 2-categorical proof of Frobenius for fibrations defined
		from a generic point},
		Math. Structures Comput. Sci. \textbf{34} (2024), no.~4, 258--280,
		doi: \href{https://doi.org/10.1017/S0960129524000094}{10.1017/S0960129524000094}.
		\bibitem{HinichDK2016}
		V.~Hinich,
		\textit{Dwyer--Kan localization revisited},
		Homology Homotopy Appl. \textbf{18} (2016), no.~1, 27--48,
		doi: \href{https://doi.org/10.4310/HHA.2016.v18.n1.a3}{10.4310/HHA.2016.v18.n1.a3}.
		
		\bibitem{HPSS}
		C.~Huyghe, D.~Patel, T.~Schmidt and M.~Strauch,
		\textit{$\mathcal D^\dagger$-affinity of formal models of flag varieties},
		Math. Res. Lett. \textbf{26} (2019), no.~6, 1677--1745,
		doi: \href{https://doi.org/10.4310/MRL.2019.v26.n6.a5}{10.4310/MRL.2019.v26.n6.a5}.
		
		\bibitem{HuygheSchmidtKashiwara}
		C.~Huyghe and T.~Schmidt,
		\textit{Kashiwara's theorem for twisted arithmetic differential operators},
		Ann. Fac. Sci. Toulouse Math. (6) \textbf{33} (2024), no.~2, 311--347,
		doi: \href{https://doi.org/10.5802/afst.1772}{10.5802/afst.1772}.
		
		\bibitem{JLSTranslation}
		A.~Jena, A.~Lahiri and M.~Strauch,
		\textit{Translation functors for locally analytic representations},
		Int. J. Number Theory \textbf{20} (2024), no.~10, 2611--2640,
		doi: \href{https://doi.org/10.1142/S1793042124501252}{10.1142/S1793042124501252}.
		Preprint \href{https://arxiv.org/abs/2107.08493}{arXiv:2107.08493}.

		\bibitem{JohanssonLudwig}
		C.~Johansson and J.~Ludwig,
		\textit{Endoscopy on $\mathrm{SL}_2$-eigenvarieties},
		J. Reine Angew. Math. \textbf{813} (2024), 1--79,
		doi: \href{https://doi.org/10.1515/crelle-2024-0026}{10.1515/crelle-2024-0026}.
		Preprint \href{https://arxiv.org/abs/2205.03103}{arXiv:2205.03103}.

		\bibitem{dJvdP}
		A.~J.~de Jong and M.~van der Put,
		\textit{\'Etale cohomology of rigid analytic spaces},
		Doc. Math. \textbf{1} (1996), 1--56,
		doi: \href{https://doi.org/10.4171/DM/1}{10.4171/DM/1}.
		
		\bibitem{KazhdanLusztig1979}
		D.~Kazhdan and G.~Lusztig,
		\textit{Representations of Coxeter groups and Hecke algebras},
		Invent. Math. \textbf{53} (1979), no.~2, 165--184,
		doi: \href{https://doi.org/10.1007/BF01390031}{10.1007/BF01390031}.
		
		\bibitem{KellyStreet}
		G.~M.~Kelly and R.~Street,
		\textit{Review of the elements of 2-categories},
		in \textit{Category Seminar}, Lecture Notes in Math. \textbf{420},
		Springer, Berlin, 1974, 75--103.
		\bibitem{KhovanovThomas}
		M.~Khovanov and R.~Thomas,
		\textit{Braid cobordisms, triangulated categories, and flag varieties},
		Homology Homotopy Appl. \textbf{9} (2007), no.~2, 19--94,
		doi: \href{https://doi.org/10.4310/HHA.2007.v9.n2.a2}{10.4310/HHA.2007.v9.n2.a2}.
		Preprint \href{https://arxiv.org/abs/math/0609335v2}{arXiv:math/0609335v2}.
		
		\bibitem{KockUnits}
		J.~Kock,
		\textit{Elementary remarks on units in monoidal categories},
		Math. Proc. Cambridge Philos. Soc. \textbf{144} (2008), no.~1, 53--76,
		doi: \href{https://doi.org/10.1017/S0305004107000679}{10.1017/S0305004107000679}.
		Preprint \href{https://arxiv.org/abs/math/0507349v2}{arXiv:math/0507349v2}.
		\bibitem{Kopf1974}
		U.~K\"opf,
		\textit{\"Uber eigentliche Familien algebraischer Variet\"aten \"uber affinoiden R\"aumen},
		Schr. Math. Inst. Univ. M\"unster (2), Heft~7, 1974.
		
		\bibitem{MathersThesis}
		R.~Mathers,
		\textit{Twisted coadmissible equivariant $\mathcal D$-modules on
			rigid analytic spaces},
		DPhil thesis, University of Oxford, 2019,
		\href{https://ora.ox.ac.uk/objects/uuid:c701b0d8-7709-4577-8127-582e8b6ba6ea}{Oxford University Research Archive}.
		
		\bibitem{MilneGroups2022}
		J.~S.~Milne,
		\textit{Algebraic groups. The theory of group schemes of finite type
			over a field},
		Cambridge Studies in Advanced Mathematics \textbf{170},
		Cambridge University Press, Cambridge, 2017.
		We cite the \href{https://www.jmilne.org/math/Books/iAG2022.pdf}{corrected
			paperback edition} (2022).
			
		\bibitem{Reichardt}
		J.~Reichardt,
		\textit{On $\widehat{\mathcal D}$-modules of finite length on rigid
			analytic spaces},
		\href{https://arxiv.org/abs/2604.24173v2}{arXiv:2604.24173v2} (2026).
		
		\bibitem{Rinehart}
		G.~S.~Rinehart,
		\textit{Differential forms on general commutative algebras},
		Trans. Amer. Math. Soc. \textbf{108} (1963), 195--222,
		doi: \href{https://doi.org/10.1090/S0002-9947-1963-0154906-3}{10.1090/S0002-9947-1963-0154906-3}.
		
		\bibitem{RodriguezCamargoDeRham}
		J.~E.~Rodr\'iguez Camargo,
		\textit{The analytic de Rham stack in rigid geometry},
		\href{https://arxiv.org/abs/2401.07738v1}{arXiv:2401.07738v1} (2024).
		
		\bibitem{OWRArcStacks}
		J.~E.~Rodr\'iguez Camargo (joint with J.~Ansch\"utz, G.~Bosco,
		A.-C.~Le~Bras and P.~Scholze),
		\textit{$\mathcal D$-modules on arc-stacks},
		in: Non-Archimedean geometry and applications, Oberwolfach Rep.
		\textbf{22} (2025), Report No.~29/2025, 1537--1542,
		doi: \href{https://doi.org/10.4171/OWR/2025/29}{10.4171/OWR/2025/29}.
		
		\bibitem{RouquierBraid}
		R.~Rouquier,
		\textit{Categorification of the braid groups},
		\href{https://arxiv.org/abs/math/0409593v1}{arXiv:math/0409593v1} (2004).
		
		\bibitem{SarrazolaPadova}
		A.~Sarrazola Alzate,
		\textit{$G$-equivariance of formal models of flag varieties},
		Rend. Sem. Mat. Univ. Padova \textbf{150} (2023), 1--79,
		doi: \href{https://doi.org/10.4171/RSMUP/104}{10.4171/RSMUP/104}.
		
		\bibitem{SarrazolaBB}
		A.~Sarrazola-Alzate,
		\textit{A Beilinson--Bernstein theorem for twisted arithmetic differential
			operators on the formal flag variety},
		J. Th\'eor. Nombres Bordeaux \textbf{36} (2024), no.~1, 1--43,
		doi: \href{https://doi.org/10.5802/jtnb.1272}{10.5802/jtnb.1272}.
		
		\bibitem{Schneiders1999}
		J.-P.~Schneiders,
		\textit{Quasi-abelian categories and sheaves},
		M\'em. Soc. Math. Fr. (N.S.), No.~76 (1999),
		doi: \href{https://doi.org/10.24033/msmf.389}{10.24033/msmf.389}.
		
		\bibitem{SerreBanach}
		J.-P.~Serre,
		\textit{Endomorphismes compl\`etement continus des espaces de
		Banach $p$-adiques},
		Publ. Math. Inst. Hautes \'Etudes Sci. \textbf{12} (1962), 69--85,
		doi: \href{https://doi.org/10.1007/BF02684276}{10.1007/BF02684276}.
		
		\bibitem{SoorDescent2025}
		A.~Soor,
		\textit{$\widehat{\mathcal D}$-modules are quasi-coherent sheaves on an analytic stack},
		\href{https://arxiv.org/abs/2511.07792v1}{arXiv:2511.07792v1} (2025).
		
		\bibitem{Stacks}
		The Stacks Project Authors,
		\textit{The Stacks Project},
		\url{https://stacks.math.columbia.edu}.
		
		\bibitem{TaoTravkin}
        J.~Tao and R.~Travkin,
        \textit{Homotopical presentations of braid groups via reduced lifts},
        \href{https://arxiv.org/abs/2103.13543}{arXiv:2103.13543} (2021).

		\bibitem{TaylorTilting}
		J.~Taylor,
		\textit{Universal monodromic tilting sheaves},
		Represent. Theory \textbf{29} (2025), 871--892,
		doi: \href{https://doi.org/10.1090/ert/705}{10.1090/ert/705}.
		Preprint \href{https://arxiv.org/abs/2305.03033}{arXiv:2305.03033}.
		
		\bibitem{Yahiro2017}
		K.~Yahiro,
		\textit{Radon transforms of twisted $\mathcal D$-modules on partial flag varieties},
		Publ. Res. Inst. Math. Sci. \textbf{53} (2017), no.~4, 597--627,
		doi: \href{https://doi.org/10.4171/PRIMS/53-4-5}{10.4171/PRIMS/53-4-5}.
		
	\end{thebibliography}
\end{document}